\documentclass[11pt,oneside,openany]{book}
\ifdefined\pdftrailerid\pdftrailerid{}\fi
\usepackage[T1]{fontenc}
\usepackage{lmodern,microtype}
\usepackage[paperwidth=7.5in,paperheight=10in,left=.9in,right=.85in,top=.85in,bottom=.85in,headheight=15pt,headsep=16pt]{geometry}
\usepackage{amsmath,amssymb,amsthm,mathtools,mathrsfs,bm}
\usepackage{enumitem,booktabs,array,needspace,etoolbox}
\usepackage{longtable,tabularx,makeidx,tikz,float}
\usetikzlibrary{arrows.meta,positioning}
\makeindex
\renewcommand{\indexname}{Subject Index}
\usepackage{xcolor,fancyhdr}
\definecolor{linkblue}{HTML}{193F68}
\usepackage[unicode,colorlinks,linkcolor=linkblue,citecolor=linkblue,urlcolor=linkblue,bookmarksnumbered]{hyperref}
\newcommand{\FirstBookAuthor}{Zhiwu Lin}
\newcommand{\SecondBookAuthor}{Yucong Wang}
\newcommand{\BookAuthors}{\FirstBookAuthor\space and \SecondBookAuthor}
\newcommand{\BookEmail}[1]{\href{mailto:#1}{\texttt{#1}}}
\title{Binding Energy and Radial Stability in the Einstein--Vlasov System}
\author{\BookAuthors}
\hypersetup{pdftitle={Binding Energy and Radial Stability in the Einstein--Vlasov System},pdfauthor={\BookAuthors},pdfsubject={First binding maxima, the fixed-number conjecture and mass turning points}}
\newtheorem{theorem}{Theorem}[chapter]
\newtheorem{lemma}[theorem]{Lemma}
\newtheorem{proposition}[theorem]{Proposition}
\newtheorem{corollary}[theorem]{Corollary}
\newtheorem{conjecture}[theorem]{Conjecture}
\theoremstyle{definition}
\newtheorem{definition}[theorem]{Definition}
\theoremstyle{remark}
\newtheorem{remark}[theorem]{Remark}
\numberwithin{equation}{chapter}
\newcommand{\dd}{\mathrm{d}}
\newcommand{\epsv}{\epsilon_v}
\newcommand{\sph}{\mathrm{sph}}
\newcommand{\rad}{\operatorname{rad}}
\newcommand{\Ran}{\operatorname{Ran}}

\newcommand{\Bop}{\mathcal B}

\definecolor{EVaccent}{HTML}{914223}
\colorlet{EVguide}{black!55}
\colorlet{EVpale}{linkblue!11}
\colorlet{EVwarm}{EVaccent!15}

\usepackage{indentfirst,multicol}
\makeatletter
\renewcommand{\@makechapterhead}[1]{%
 \vspace*{29pt}
 {\parindent\z@\raggedright\normalfont
  {\normalsize\textls[120]{\MakeUppercase{\@chapapp}}\kern.65em\thechapter\par}
  \nobreak\vskip 10pt
  {\fontsize{18}{22}\selectfont\bfseries\hyphenpenalty\@M #1\par}
  \nobreak\vskip 24pt}}
\renewcommand\section{\@startsection{section}{1}{\z@}%
 {-2.0ex \@plus -.3ex \@minus -.2ex}{1.1ex \@plus .2ex}%
 {\normalfont\raggedright\fontsize{12}{15}\selectfont\bfseries\hyphenpenalty\@M}}
\renewcommand\@seccntformat[1]{\csname the#1\endcsname\hspace{.6em}}

\def\@part[#1]#2{%
  \refstepcounter{part}%
  \addcontentsline{toc}{part}{\thepart\hspace{1em}#1}%
  \markboth{}{}%
  {\centering\interlinepenalty\@M\normalfont
    {\large\textls[120]{\MakeUppercase{\partname}}\kern.65em\thepart\par}
    \nobreak\vskip 16pt
    {\huge\bfseries\hyphenpenalty\@M #2\par}}%
  \@endpart}
\renewcommand\@makeschapterhead[1]{%
  \vspace*{29pt}%
  {\parindent\z@\raggedright\normalfont
    \fontsize{18}{22}\selectfont\bfseries\hyphenpenalty\@M #1\par
    \nobreak\vskip 24pt}}
\renewcommand\subsection{\@startsection{subsection}{2}{\z@}%
 {-1.8ex \@plus -.3ex \@minus -.2ex}{.9ex \@plus .2ex}%
 {\normalfont\raggedright\normalsize\bfseries\hyphenpenalty\@M}}
\renewcommand\subsubsection{\@startsection{subsubsection}{3}{\z@}%
 {-1.6ex \@plus -.3ex \@minus -.2ex}{.8ex \@plus .2ex}%
 {\normalfont\raggedright\normalsize\bfseries\itshape\hyphenpenalty\@M}}

\patchcmd{\LT@output}{\copy\LT@foot\vss}{\copy\LT@foot\vfil}{}{}
\patchcmd{\LT@output}{\copy\LT@foot\vss}{\copy\LT@foot\vfil}{}{}
\makeatother
\renewcommand{\sectionmark}[1]{}
\hypersetup{bookmarksdepth=2}
\begin{document}
\lefthyphenmin=2\relax
\righthyphenmin=3\relax
\frontmatter
\thispagestyle{empty}
\vspace*{.105\textheight}
\noindent{\color{linkblue}\LARGE\bfseries Binding Energy and Radial Stability\par}
\vspace{.4em}
\noindent{\color{linkblue}\LARGE\bfseries in the Einstein--Vlasov System\par}
\vspace{2em}
\noindent{\color{EVaccent}\rule{3em}{1pt}}\par
\vspace{1.2em}
\noindent{\large First binding maxima, number constraints\\[.18em]and mass turning points\par}
\vspace{3.3em}
\begingroup
\raggedright
{\Large\FirstBookAuthor}\par
\vspace{.55em}
School of Mathematical Sciences\\
Fudan University, Shanghai 200433, China\par
\vspace{.35em}
\BookEmail{zwlin@fudan.edu.cn}\par
\vspace{1.9em}
{\Large\SecondBookAuthor}\par
\vspace{.55em}
School of Mathematics and Computational Science\\
Xiangtan University, Xiangtan, Hunan 411105, China\par
\vspace{.35em}
\BookEmail{yucongwang666@163.com}\par
\endgroup
\clearpage
\pdfbookmark[0]{Preface}{frontpreface}
\chapter*{Preface}
Why does angular momentum matter for the radial stability of a spherical star? The total angular momentum of a spherically symmetric cluster vanishes, yet almost all the particles may move on nonradial orbits. Each particle conserves its angular momentum even when the spherical gravitational field varies with time. If we count the particles whose angular momenta lie in any given range of magnitudes, we obtain the same number at every instant.

In our work on slowly rotating gaseous stars, the validity of a mass turning-point principle depended on what we prescribed along the sequence of equilibria. Fixing the angular velocity profile and fixing the distribution of angular momentum led to different conclusions. Over several years of joint work on the Einstein--Vlasov system, we came to appreciate how much this choice matters even in spherical symmetry. A variation along a sequence of equilibria may preserve both mass and particle number to first order and still change a conserved integral involving the phase density and the angular momentum of the particles. Such a variation is dynamically inaccessible.

A turning-point principle is appealing because it promises to answer a question about the motion of a star by solving the equations of equilibrium alone. At an extremum of the mass or the fractional binding energy, is the tangent to the sequence dynamically accessible? This question has guided our choice of material throughout the book.

We have in mind graduate students and researchers in kinetic theory, partial differential equations, and mathematical relativity. We assume
some familiarity with the method of characteristics, Hilbert spaces, and the spectral theory of self-adjoint operators. We derive the
relativistic equations in the coordinates we use. For the
computer-assisted parts of the proofs, Appendices~C--E give the
estimates and arithmetic assumptions needed to check the calculations.

How can the energy lose a positive lower bound at a turning point while the linearized evolution stays bounded? Figure~\ref{var:accessible-crossing} illustrates the question in two dimensions. For the star, the key observation in Theorem~\ref{lin:stability-levels} is that the increment $U(t)g-g$ is dynamically accessible for every initial perturbation $g$. We suggest reading Sect.~\ref{intro:mechanism} and this proof before following the argument for the linear polytrope in Sect.~\ref{fp:k1-example}.

For readers interested in stellar dynamics, the two terms in~\eqref{geo:eq-binding} give the contributions of spatial curvature and particle motion to the binding energy. Table~\ref{king:curve-comparison} and Figure~\ref{king:evidence-axis} compare stability tests on King models. Tables~\ref{guide:symbols} and~\ref{hist:family-table} give our notation and the sequences used in earlier work, respectively.

\par\bigskip
\noindent\begin{tabular*}{\linewidth}{@{}l@{\extracolsep{\fill}}r@{}}
& \FirstBookAuthor\\
& \SecondBookAuthor
\end{tabular*}\par

\clearpage
\pdfbookmark[0]{Abstract and scope}{frontabstract}
\chapter*{Abstract and scope}
For spherical Einstein--Vlasov equilibria the first maximum of the fractional binding energy can precede or follow the onset of radial instability. For unit rest mass the binding fraction is $b=1-M/N$, with ADM mass~$M$ and particle number~$N$. We define onset as the infimum of central depths admitting an exponentially growing radial mode. At this threshold the linearized group can be unbounded even without such a mode.

Below the cutoff energy~$E_0$, write $f=A_0\Phi(a(1-E/E_0))$. At fixed profile~$\Phi$ and amplitude~$A_0$ we vary the dimensionless parameter~$a$ to keep~$N$ constant. If $\Phi$ is analytic near the cutoff with a simple zero there, we construct such a sequence for every sufficiently large~$N$. At the first strict maximum of~$b$, the mass has a strict minimum. The tangent spans the kernel of the energy form under the mass and number constraints. It changes an integral of~$\chi(f,L)$ conserved by the spherical flow, where $L$ is squared angular momentum. The tangent is thus dynamically inaccessible. Coercivity on the accessible subspace bounds the full radial evolution uniformly through and beyond the peak. For arbitrary prescribed~$N$, continuation to a peak remains open even for the King law.

On a fixed-$a$ sequence only the central depth varies. For the King law \mbox{$\Phi(s)=e^s-1$} the first binding maximum is nondegenerate for every~$a>0$. Stability persists beyond it over an interval of central depths whose length is uniform in $a$ and~$A_0$. Growing modes occur later. For some polynomial~$\Phi$ with $\Phi'>0$ on $[0,1]$, the sequence at $a=1$ has a growing mode before the first maximum. For the same profile at fixed, sufficiently large~$N$, stability persists beyond the maximum.

For kinetic polytropes with $0<k<3/2$ at fixed~$a$, the first mass maximum precedes the first binding maximum, which precedes the onset of instability at finite depth. For~$3/2\leqslant k<7/2$, if the component issuing from the Newtonian limit has a first binding maximum, the mass decreases strictly up to it. Stability persists beyond the peak whenever it exists. Onset is finite up to and slightly above~$k=3/2$, and a first peak exists up to and slightly above~$k=2$. For $k$ sufficiently close to $7/2$ from below, the binding fraction increases throughout that component.

At a critical star with $k=5/4$, both $M$ and $b$ decrease along the fixed-$a$ sequence. Rescaling the orbital actions gives a second family on which both attain nondegenerate maxima as the mode count rises from zero to one. Just below the maximum scale, two nearby stars share the same distribution function in physical actions. Only the heavier star has a growing mode. At the critical star the group norm grows linearly in $|t|$ on the accessible space and quadratically on the full space of radial perturbations. Interval estimates certify the numerical signs.
\clearpage

\begingroup
\makeatletter
\renewcommand*\l@section{\@dottedtocline{1}{1.5em}{2.95em}}
\patchcmd{\l@chapter}{\vskip 1.0em \@plus\p@}{\vskip .53em \@plus\p@}{}{}
\makeatother
\linespread{.92}\selectfont
\tableofcontents
\endgroup
\mainmatter
\pretolerance=-1\tolerance=600\hyphenpenalty=85
\chapter*{The Binding-Energy Question}
\addcontentsline{toc}{chapter}{The Binding-Energy Question}
\markboth{The Binding-Energy Question}{The Binding-Energy Question}
\begingroup
\setcounter{section}{0}
\renewcommand{\thesection}{I.\arabic{section}}
\renewcommand{\theHsection}{intro.\arabic{section}}
\renewcommand{\thefigure}{I.\arabic{figure}}
\renewcommand{\theHfigure}{intro.\arabic{figure}}
\renewcommand{\thetable}{I.\arabic{table}}
\renewcommand{\theHtable}{intro.\arabic{table}}

\section{Strong and weak binding-energy hypotheses}
\index{binding energy!strong and weak hypotheses}

Consider a spherical cluster of identical particles of unit rest mass. If the particles were at rest and infinitely far apart, their total energy would equal their number \(N\). In equilibrium the mass measured at infinity is the ADM mass \(M\). The total rest mass is \(M_0=N\), the total binding energy is \(M_0-M\), and the fractional binding energy is \(b=1-M/M_0\).

During a regular isolated evolution both \(N\) and \(M\) are conserved. Along a sequence of equilibria both quantities can vary. What can a maximum of \(b\) along the sequence tell us about the motion of a single star? To answer this question we must distinguish what we choose to hold fixed along the sequence from what the dynamics conserve.

Even among isotropic stars, the choice matters. On every King sequence with a fixed dimensionless parameter~$a$, radial linear stability persists on an interval beyond the first binding maximum. For a different microscopic law we find a growing mode before the first maximum. With this same law, if we vary~$a$ to keep a sufficiently large particle number fixed, stability on the dynamically accessible space persists beyond the first maximum of the resulting sequence.

A single critical star illustrates the role of the tangent to the sequence. On a polytropic sequence with $k=5/4$ at fixed~$a$, the number of growing modes changes in an interval where both the mass and the binding fraction decrease strictly. Rescaling the orbital actions gives a second sequence. At the common star both observables attain strict local maxima along this second sequence, and the number of growing modes rises from zero to one. The linearized equations at the common star are the same. Only the tangent to the second sequence is dynamically accessible.

Suppose a sequence starts at a weakly relativistic end, and that \(b\) initially increases. The strong binding-energy hypothesis predicts stability up to the first maximum and instability beyond it. The weak hypothesis predicts stability at least up to that maximum. We follow the terminology of G\"unther, Straub, and Rein~\cite[Sect.~1.1, pp.~1--2]{GSRbinding2021}. In their formulation the central redshift parametrizes the sequence, and the particle number may vary. Ipser's sufficient criterion prescribes a common rest-mass spectrum and boundary phase density along its sequence~\cite[p.~1108, Sect.~V(b)]{Ipser80}. In Sect.~\ref{ip:sources}, we compare the two prescriptions. For each stability test we distinguish the stellar model, the sequence through it, and the class of perturbations.

\section{What is held fixed along a sequence?}\label{intro:paths}
\index{microscopic law!fixed amplitude}\index{fixed-a sequence@fixed-$a$ sequence}\index{fixed-number graph}

Write \(E\) for a particle's conserved energy in a static metric, \(E_0\) for the cutoff energy, and \(\eta=1-E/E_0\). We compare isotropic stars with distributions of the form
\[
 f_{\kappa,a}=A_0\Phi(a\eta)\quad(\eta>0), \qquad
 f_{\kappa,a}=0\quad(\eta\leqslant0).
\]
The central potential depth relative to the cutoff is \(\kappa=\log E_0-\mu(0)\), where \(e^{\mu(0)}\) is the central lapse with unit lapse at infinity. The redshift from centre to surface is \(e^\kappa-1\). From centre to infinity it is \(z_c=e^{-\mu(0)}-1=e^\kappa/E_0-1\). Once \(\kappa\) and \(a>0\) are prescribed, the static field equations determine the metric and the cutoff for a regular finite star. The dimensionless parameter~$a$ dilates the energy deficit~$\eta$ in the argument of the microscopic profile~$\Phi$. In the notation of~\eqref{co:energy-family}, $a=E_0/T$, where $T$ has units of energy.

We hold $\Phi$ and its amplitude~$A_0$ fixed. On a \emph{fixed-$a$ sequence} we vary only the central depth~$\kappa$. The cutoff~$E_0$ and the energy scale~$T$ can both vary along this sequence. To keep the particle number equal to a prescribed value~$N_*$, we instead solve~$N(\kappa,a)=N_*$ for~$a=a(\kappa)$. We call this curve a \emph{fixed-number graph} and denote the binding fraction on it by~$\widehat b$. Write~$J=M_\kappa N_a-M_aN_\kappa$. Differentiating first at fixed~$a$ and then along the graph where $N_a\ne0$ gives
\begin{align*}
 (\partial_\kappa b)_a&=\frac{MN_\kappa-NM_\kappa}{N^2}\,,\\
 \frac{dN}{d\kappa}&=N_\kappa+N_a a'=0\,,\\
 a'&=-\frac{N_\kappa}{N_a}\qquad (N_a\ne0)\,,\\
 \widehat b'&=-\frac{M_\kappa+M_a a'}{N_*}
              =-\frac{J}{N_*N_a}\,.
\end{align*}
Along a differentiable path, \(b'=(MN'-M'N)/N^2\). On \(N=N_*\), a maximum of \(b\) is a minimum of \(M\). If \(N\) varies, the stationarity condition becomes \(M'N=MN'\). Two paths through the same star can have different slopes there.

In a $C^1$ family of regular equilibria with compact matter support, fix the star with parameters $(\kappa_0,1)$ and put $N_*=N(\kappa_0,1)$. One sequence through this star keeps $a=1$. If $N_a\ne0$ there, a second sequence keeps $N=N_*$ by adjusting $a=a(\kappa)$. Differentiating the constraint gives $a'(\kappa_0)=-N_\kappa/N_a$. Figure~\ref{intro:two-tangents} shows the two directions in which the binding fraction $b$ is sampled. Evaluating at the common star gives
\begin{equation*}
 \left.\frac{\dd b}{\dd\kappa}\right|_{a=1}=b_\kappa,\qquad
 \left.\frac{\dd b}{\dd\kappa}\right|_{N=N_*}
       =b_\kappa-b_a\frac{N_\kappa}{N_a}\,.
\end{equation*}
If $b_\kappa=0$ at this star, the derivative of~$b$ along the fixed-number graph vanishes precisely when $b_aN_\kappa=0$.

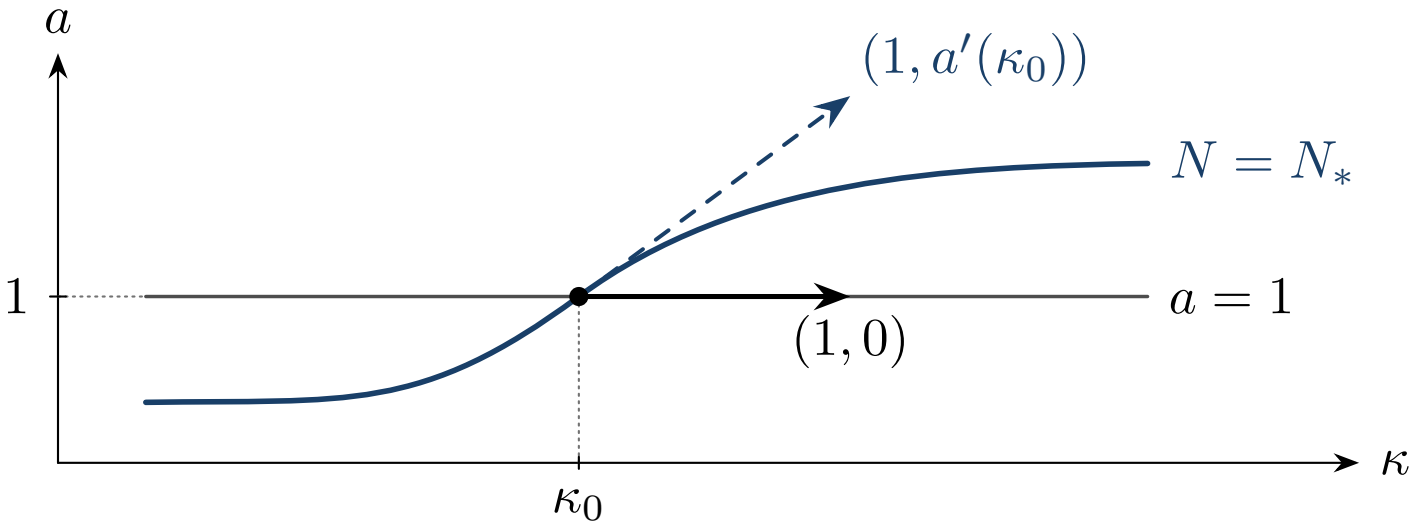
\begin{figure}[H]
\centering
\begin{tikzpicture}[x=1.32cm,y=1cm,font=\small,>=Stealth,
                    line cap=round,line join=round]
  \coordinate (star) at (2.85,1.28);
  \draw[->,thin] (.24,.18) -- (6.76,.18) node[right] {$\kappa$};
  \draw[->,thin] (.24,.18) -- (.24,2.89) node[above] {$a$};
  \draw[densely dotted,black!55] (2.85,.18) -- (star);
  \draw[thin] (2.85,.22) -- (2.85,.14) node[below] {$\kappa_0$};
  \draw[densely dotted,black!55] (.24,1.28) -- (.68,1.28);
  \draw[thin] (.28,1.28) -- (.20,1.28) node[left] {$1$};
  \draw[black!70,line width=.65pt] (.68,1.28) -- (5.7,1.28)
       node[right,text=black] {$a=1$};
  \draw[linkblue,line width=1.05pt] (.68,.58)
       .. controls (1.70,.60) and (2.05,.50) .. (star)
       .. controls (3.65,2.06) and (4.68,2.14) .. (5.7,2.16)
       node[right] {$N=N_*$};
  \draw[linkblue,dashed,-{Stealth[length=2.4mm]},line width=.75pt]
       (star) -- (4.21,2.606) node[above right,inner sep=1.5pt]
       {$(1,a'(\kappa_0))$};
  \draw[-{Stealth[length=2.4mm]},line width=.95pt]
       (star) -- (4.21,1.28) node[below,inner sep=3pt] {$(1,0)$};
  \fill[black] (star) circle[radius=1.8pt];
\end{tikzpicture}
\caption{Two equilibrium sequences through $(\kappa_0,1)$ at fixed~$A_0$ and~$\Phi$. The arrows give tangent directions for increasing $\kappa$. The curve of constant particle number is schematic. At the common star its slope is \mbox{$a'(\kappa_0)=-N_\kappa/N_a$}.}
\label{intro:two-tangents}
\end{figure}

For a power law $\Phi(s)=s^k$, the multiplier $a^k$ pulls out of $\Phi(a\eta)$. Exact spatial scaling then makes $b$ independent of $a$ at fixed $\kappa$, and the two derivatives agree. For the King law $\Phi(s)=e^s-1$, take two occupied relative energies $\eta$ and $2\eta$ on the same star. The ratio of their phase densities, $\Phi(2a\eta)/\Phi(a\eta)=e^{a\eta}+1$, varies with $a$. For the power law the same ratio is $2^k$ at every scale. To locate the peak at fixed particle number for the King law we therefore need a separate calculation. We derive the required mass and number derivatives in Sect.~\ref{co:number-level}.

For \(s>0\), the scaling \(f^s(t,x,v)=s^2f(st,sx,v)\) divides \(M,N,R\) by \(s\), preserves \(\kappa,E_0,z_c,b\), and rescales the time of a radial perturbation. Setting \(s=N/N_*\) at each star gives a curve on \(N=N_*\) with the same \(b(\kappa)\) and the same linear stability at corresponding stars. The phase-density multiplier then generally varies along the curve (Proposition~\ref{co:homology}). Now keep the amplitude \(A_0\) and the microscopic law \(\Phi\) fixed. For a strictly increasing law on the occupied range with \(\Phi(0)=0\), these data determine the same function
\[
 C_{A_0}(u)=A_0\int_0^{u/A_0}\Phi^{-1}(s)\,\dd s
\]
on the occupied range at every star. The corresponding Casimir functional uses this density and the proper volume element. Its numerical value may vary along the sequence. Chapter~\ref{ch:conservation} derives its first variation and shows how the gravitational variation of the volume element enters.

\section{Why the first maximum can precede instability}\label{intro:mechanism}
\index{Casimir functional!angular momentum dependence}\index{angular Casimir}

Consider a regular fixed-number graph and let \(g\) be its tangent at the first maximum of \(\widehat b\). Differentiating \(N=N_*\) and \(M=N_*(1-\widehat b)\) gives
\[
 DN[g]=0,\qquad DM[g]=0 .
\]
A turning-point argument must now decide whether the star can move in this direction under a collisionless perturbation. The two scalar equalities place \(g\) in \(V_\kappa=\ker DM\cap\ker DN\). The evolution also preserves the distribution of angular momentum. More generally, write \(L=|x\times v|^2\) and let \(\chi(u,L)\) be continuously differentiable, with \(\chi(0,L)=0\) and bounded first derivatives on the occupied range. The spherical flow conserves the integral of \(\chi(f,L)\) with respect to the proper phase volume. We call such an invariant an \emph{angular Casimir} when we allow dependence on the squared angular momentum~$L$ (Sect.~\ref{co:casimirs}). Its first variation vanishes on every dynamically accessible perturbation.

Write $X_\kappa$ for the space of spherical perturbations of finite kinetic norm, $H_\kappa$ for its closed subspace of dynamically accessible perturbations, and $Q_\kappa$ for the conserved quadratic energy of the linearized motion. We have $H_\kappa\subset V_\kappa$. What happens to the energy on these two spaces at the maximum?

For the graph constructed in Theorem~\ref{fp:main}, we prove that $Q_\kappa$ is nonnegative on $V_\kappa$ at the maximum. The two derivatives of the equilibrium with respect to $\kappa$ and $a$ determine its radical there. It is precisely the line spanned by $g$. We find an angular Casimir $\mathcal C_\chi$ for which $D\mathcal C_\chi[g]\ne0$. Thus $H_\kappa$ meets this line only at the origin. Figure~\ref{var:accessible-crossing} illustrates the effect of one such constraint.

Why does this give a bound in the kinetic norm? In this norm the operator of the form is the identity minus a compact operator. Once the radical is excluded, the form has a positive lower bound on the unit sphere of $V_\kappa\cap\ker D\mathcal C_\chi$. We can keep the same function $\chi$ at nearby stars. The bound persists, with a smaller constant, on the corresponding subspaces, each of which contains $H_\kappa$. Immediately beyond the maximum, $Q_\kappa$ already has a negative direction in $V_\kappa$, while on $H_\kappa$ it still controls the kinetic norm.

\section{The fixed-number conjecture and the principal theorem}
\index{fixed-number conjecture}

We call the following version of the weak binding-energy hypothesis the \emph{fixed-number conjecture}. Fix \(A_0,N_*>0\) and \(0<S\leqslant\infty\). Assume \(\Phi\) is continuous on \([0,S)\), twice continuously differentiable on \((0,S)\), vanishes at zero, and has positive derivative on the occupied positive arguments. Consider a regular \(C^1\) fixed-number graph \(a=a(\kappa)>0\) of compact, asymptotically flat isotropic stars with \(a\eta<S\) on the occupied set. Follow the graph from its weak-field end \(\kappa\downarrow0\), and write \(\widehat b(\kappa)=1-M(\kappa,a(\kappa))/N_*\). Assume \(\widehat b'(\kappa)>0\) for all sufficiently small positive \(\kappa\) and that the graph extends beyond the first strict local maximum of \(\widehat b\), attained at a finite parameter \(\kappa_b\). At each star let \(H_\kappa\) be its closed space of dynamically accessible spherical perturbations, with the kinetic norm of Chapter~\ref{fp:chapter}. Assume that the spherical linearized evolution on this space defines a group \(U_\kappa(t)\). Conjecture~\ref{fp:conjecture} asserts that for every \(0<\kappa\leqslant\kappa_b\) the operators \(U_\kappa(t)|_{H_\kappa}\) are bounded uniformly in \(t\in\mathbb R\). The bound in this formulation may depend on the star. If \(\widehat b\) has an earlier horizontal tangent but continues to increase, the conjecture still requires boundedness up to the first maximum.

For a class of microscopic laws, Theorem~\ref{fp:main} gives both the existence of the graph and a bound uniform in the choice of star. Suppose \(\Phi\) is real analytic near zero, \(\Phi(0)=0\), and \(c_1=\Phi'(0)>0\). For each pair \(A_0,N_*>0\) with \(A_0c_1N_*^2>C_\Phi\), it constructs a regular graph from the weak-field end to a finite parameter \(K\). The number equation determines \(a\) uniquely within a fixed small interval, with \(N_a<0\) on the graph. The parameter $a$ is analytic for \(\kappa>0\) and approaches zero as a positive multiple of \(\sqrt{\kappa}\) at the weak-field end. The graph has a first strict binding maximum in \(0<\kappa_b<K\). There are \(\delta,\gamma>0\) for this graph such that its conserved quadratic energy satisfies
\[
 Q_\kappa[g]\geqslant\gamma\|g\|_{X_\kappa}^{\,2}
 \qquad(g\in H_\kappa,\quad 0<\kappa\leqslant\kappa_b+\delta).
\]
The radial evolution preserves $H_\kappa$ and its quadratic energy. Applying the lower estimate to the evolved perturbation gives
\[
 \gamma\|U_\kappa(t)g\|_{X_\kappa}^2
 \leqslant Q_\kappa[U_\kappa(t)g]=Q_\kappa[g]\leqslant\|g\|_{X_\kappa}^2 .
\]
Thus $\|U_\kappa(t)|_{H_\kappa}\|\leqslant\gamma^{-1/2}$ throughout the stated interval for every real $t$. Theorem~\ref{lin:stability-levels} also bounds the full group by
$1+2\|\mathcal L_\kappa\|/\gamma$. Lemma~\ref{lin:field-uniform}
bounds this expression uniformly on the finite strip.
In the units of this book, the combination $A_0c_1N_*^2$ is preserved by the exact amplitude scaling. When this product is large, the arguments of the microscopic law throughout the occupied region remain close to the cutoff, even at the reference star used to locate the maximum. In Sect.~\ref{ip:scale}, we derive this fact from the number equation. Weak-field analysis supplies initial positivity. To establish that the graph reaches a maximum, the proof first finds a negative binding-energy slope on a reference polytrope and then transfers that sign to the constructed graph. For the King law the local construction at the weak-field end also works at and below this threshold. Continuation of that local graph through a first maximum for \emph{every} positive pair \(A_0,N_*\) is Conjecture~\ref{fp:king-conjecture}.

\paragraph{Plan of the book.}
Chapters~\ref{ch:spherical}--\ref{ch:conservation} derive the first variations of the mass, particle number, and Casimir functionals. Chapter~\ref{ch:variations} derives the quadratic energy in variables adapted to the conserved volume. Chapters~\ref{ch:evolution} and~\ref{ch:responses} identify the evolution it controls and the static responses that can make it degenerate. Chapter~\ref{ch:weak-backgrounds} finds a finite reference star at which the binding fraction decreases with central depth. Chapter~\ref{fp:chapter} uses this star to locate the first maximum on the fixed-number graph and proves a uniform bound on the full radial evolution up to and beyond that maximum.

In Chapters~\ref{mod:polytropes} and~\ref{mod:king} we study kinetic polytropes and follow the fixed-$a$ King sequences past their first maxima. In Chapter~\ref{ch:early} we superpose two layers in the energy profile to obtain a star at which the binding fraction is increasing and the energy form has a negative direction on the dynamically accessible subspace. Chapter~\ref{mod:continuation} returns to fixed-number graphs and the constraints needed for other cutoff laws and for a prescribed mixture of particle masses.

In Chapter~\ref{ch:optimal-lift} we minimize the kinetic norm at prescribed density. In Chapter~\ref{ch:actions} we use orbital actions to construct a different class of sequences. The two curves through one star in Chapter~\ref{ch:critical} show how an accessible null vector can become tangent to an equilibrium family. In this construction $N$ varies, so the mass maximum has a different meaning from the mass minimum on the fixed-number graph.

\clearpage
\section*{Equilibrium families and their first binding maxima}
\addcontentsline{toc}{section}{Equilibrium families and their first binding maxima}
\label{intro:result-map}
\small
For spherical collisionless perturbations of one species,
the dynamically accessible subspace is $H_\kappa=\overline{\Ran\mathcal B_\kappa}^{\,X_\kappa}$.
Coercivity of $Q_\kappa$ on $H_\kappa$ is equivalent
to uniform boundedness in time on the full space $X_\kappa$ (Table~\ref{lin:tests}). Write $n^-$ for the negative index. On each connected component~$I$ of compactly supported equilibria set
\[
 \kappa_*^I=\inf\{\kappa\in I:n^-(Q_\kappa|_{H_\kappa})>0\},
 \qquad \inf\varnothing=+\infty .
\]
On a polytropic or King sequence at fixed~$a$, the star at a finite interior threshold has no exponentially growing mode, yet the group is unbounded (Theorem~\ref{lift:onset-field}). The infimum need not belong to the set. A \emph{delay} means that coercivity persists beyond the first binding maximum.

\medskip
\renewcommand{\arraystretch}{1.2}
\noindent\begin{tabularx}{\textwidth}{@{}>{\raggedright\arraybackslash}p{.25\textwidth}X@{}}
\toprule
Family and fixed data & Location of the peak and stability\\ \midrule
Profile analytic near the cutoff with a simple zero there, fixed $A_0,\Phi,N_*$ &
Theorem~\ref{fp:main} constructs a graph on a finite strip if
$A_0\Phi'(0)N_*^2>C_\Phi$. The graph is unique in this strip. The full group is uniformly bounded up to and just beyond the first strict maximum. The theorem leaves the question of later instability open.\\
General fixed-number graph &
Conjecture~\ref{fp:conjecture} assumes a graph reaching a peak and asks
for bounded evolution up to it. Theorem~\ref{mod:thm:conditional-general}
continues the gap on regular level arcs with the stated response and
initial positivity hypotheses. Stationary points may accumulate, and the level curve may turn.\\
Polytropes, fixed $A_0,a$, $0<k<3/2$ &
On the component issuing from the Newtonian limit, the first mass maximum, the first binding maximum, and the onset of instability satisfy~$\kappa_M<\kappa_b<\kappa_*^I<\infty$.
Homogeneity gives the same binding curve at fixed particle number.
See Corollary~\ref{mod:poly-ranges}.\\
Polytropes, fixed $A_0,a$, $k=3/2$ &
$\kappa_b<\kappa_*^I<\infty$ on the Newtonian component.
Proposition~\ref{pol:mass-slope} gives~$M'<0$ throughout~$(0,\kappa_b]$.\\
Polytropes, fixed $A_0,a$, $3/2<k\leqslant2+\varepsilon_2$ &
The first peak is finite, $M'<0$ through the peak and~$\kappa_b<\kappa_*^I$. Onset is finite for~$k\leqslant3/2+\varepsilon_1$. The extensions in Corollary~\ref{mod:poly-ranges} are qualitative.\\
Polytropes, fixed $A_0,a$, $2+\varepsilon_2<k<7/2$ &
If the Newtonian component has a first peak, then~$M'<0$ through the peak and~$\kappa_b<\kappa_*^I$. Near $7/2$ the binding fraction increases throughout the first component. On the accessible space the group is bounded there and on any prescribed finite number of subsequent components for sufficiently small~$7/2-k$ (Theorem~\ref{pol:successive-components}). Here the number of components is fixed before taking the limit in~$k$.\\ \bottomrule
\end{tabularx}

\medskip
\noindent\textbf{The first maximum.} For the linear polytrope, Sect.~\ref{fp:k1-example} gives the fixed-number graph explicitly. The same binding curve occurs at fixed $a$. For general $k$, Figure~\ref{pol:orders} gives the ranges of $k$ for each comparison. Section~\ref{guide:proofs} gives the dependencies of the proofs.

\clearpage
\section*{What changes with the sequence?}
\noindent\begin{tabularx}{\textwidth}{@{}>{\raggedright\arraybackslash}p{.255\textwidth}X@{}}
\toprule
Fixed data & Result in the direction of increasing $\kappa$ or $\zeta$\\ \midrule
King, fixed $A_0,a>0$ &
Theorem~\ref{king:all-shapes} gives $b''(\kappa_b)<0$ and
$\kappa_b<\kappa_*<\infty$. The delay and the bound on $X$ can be chosen uniformly
(Corollary~\ref{kingall:uniform}). For $|a-1|\leqslant2^{-10}$ the gap $\kappa_*-\kappa_b$ exceeds $4\cdot10^{-5}$ (Corollary~\ref{king:nearby-shape}).\\
King, fixed $A_0,N_*$ &
For each positive pair a local family exists near the Newtonian limit by
Proposition~\ref{mod:gen:prop:king-arbitrary-local}. Continuation to a
peak for arbitrary data is Conjecture~\ref{fp:king-conjecture}.\\
A fixed increasing law, $a=1$ &
A growing radial mode exists at~$\kappa=0.3765$. The first maximum
lies in $(0.377779750,0.377779770)$. Theorem~\ref{early:main}
disproves the weak binding-energy hypothesis for fixed-$a$ sequences in the radial linear problem.\\
The same law, fixed $A_0,N_*$ &
For sufficiently large $N_*$, Corollary~\ref{early:twopaths} gives
bounded evolution on the accessible space up to and just beyond the first peak at fixed particle number.\\
Polytrope, $k=5/4$, fixed $A_0,a$ &
Theorem~\ref{act:ordinary-counter} locates a short interval on which $M$ and $b$ decrease. There are no growing modes at the left endpoint and one at the right. This need not be the first transition on the sequence.\\
Profile in rescaled actions at that star &
Rescale $\mathcal I$ and $\sqrt L$ together. Theorem~\ref{act:realized} gives a mass maximum and a simple spectral crossing. Theorem~\ref{actnew:split} gives a maximum of~$b$ and a mass difference of order~$(1-\alpha)^{3/2}$ at a common scale. At the turn the group norm grows linearly on $H$ and quadratically on $X$ (Corollary~\ref{actnew:chain}).\\
Prescribed species &
A common profile in specific momentum permits the aggregate and
composition splitting of Sect.~\ref{mix:mass-law}. Two overlapping
energy layers in Chapter~\ref{ch:early} belong to a single species.\\
\bottomrule
\end{tabularx}

\medskip
\noindent\textbf{Locating the onset of instability.}
Chapter~\ref{ch:optimal-lift} reduces the computation of the negative index to a problem for the density and constructs a field operator continuous in trace norm
(Theorem~\ref{lift:onset-field}). Chapters~\ref{ch:actions} and~\ref{ch:critical} construct local families through a weakly relativistic star and a critical star, respectively.
Appendices~\ref{mod:certificate}, \ref{app:layers-check}, and~\ref{app:action-check} give the computer-assisted estimates for the
three examples. Appendix~\ref{app:guide} distinguishes these estimates
from numerical observations in the literature.
\normalsize
\clearpage

\paragraph{Interpreting earlier stability tests.}
In a search of ADS, journal archives, and arXiv completed on 24 November 2026, we found no independent computation of the radial spectrum or time evolution that located the onset of instability at the first ADM mass maximum of the fixed-amplitude isotropic family \(f=A_0(1-E/E_0)_+^k\). The electronic
supplement to Table~\ref{hist:family-table} records the search terms,
citation chains, and gaps in full-text coverage.
For \(0<k<3/2\) on the branch of compactly supported equilibria issuing from the Newtonian limit,
Corollary~\ref{mod:poly-ranges} separates the first mass maximum, the
first fractional binding maximum and the onset threshold for growing radial modes
in that order. At~$k=3/2$ the mass decreases strictly up to the first binding maximum by Proposition~\ref{pol:mass-slope}. To compare these results with a numerical stability test, we first identify which sequence was computed and how each star was perturbed.

\subsection*{From a cluster sequence to a pulsation test}
\addcontentsline{toc}{subsection}{From a cluster sequence to a pulsation test}
\index{binding energy!historical criteria}\index{radial perturbations!pulsation principle}

The binding-energy hypothesis arose in part from a question about stellar evolution. What
happens to a dense star cluster as escaping stars carry energy away and the
core becomes increasingly relativistic? Zel'dovich and Podurets~\cite[pp.~743--745, eqs.~(1.10)--(1.13), and Appendix,
pp.~748--749]{ZeldoPodurets1965} constructed
isotropic equilibria with a Maxwell distribution cut off at the escape
energy. In their model the energy \(E\) is measured at infinity and the
cutoff is tied to the temperature \(T\), in energy units, by
\[
 F(E)=A e^{-E/T}\mathbf1_{\{E\leqslant E_{\rm cut}\}},\qquad
 E_{\rm cut}=mc^2-\tfrac{1}{2} T .
\]
The distribution has a jump at the cutoff, and evaporation allows the
particle number to change. The authors located a maximum of the
\emph{temperature} at infinity, \(T/(mc^2)\simeq0.273\). They suggested
a change of radial stability there by analogy with the mass maximum of
an isentropic gas sphere. Podurets~\cite[p.~94, n.~1, and Fig.~3]{Podurets1969} later distinguished the highest
equilibrium temperature from the endpoint of evaporation, which he
placed at the maximum specific binding, \(T/(mc^2)\simeq0.22\).
He also corrected the central number-density column of the original
Table~1. Neither temperature was obtained from a growing radial
mode.

In a cold fluid the mass turn has a different basis.
Oppenheimer and Volkoff~\cite[pp.~378--380, Figs.~1 and~3]{OV1939} found a maximum of about \(0.71\) solar masses
along their sequence of zero-temperature ideal neutron-fluid spheres
and examined the energy at fixed particle number. Thorne~\cite[pp.~1676--1677, Figs.~4 and~6]{Thorne1965} compared a
cold-matter mass curve with the squared radial frequencies as the
central density varied. The lowest mode crosses zero at the appropriate
turn on the initially stable branch. Zel'dovich and Novikov
gave the fixed-baryon-number argument for a zero-frequency fluid
displacement at a mass extremum. Their paper refers back to
Zel'dovich's 1963 discussion, for which the original pages were
unavailable in this survey~\cite[Sect.~10, pp.~776--777,
eqs.~(10.4)--(10.7)]{ZN1965}.

Ipser and Thorne addressed the dynamics at a single equilibrium. They
allowed a distribution \(F(m,E,J)\), where \(J\) denotes the magnitude
of angular momentum (\(J^2=L\) in this book). Separating the perturbation
into its even and odd parts in radial momentum led to a pulsation equation
and a variational principle for its squared frequencies. They also asked
when a displacement between neighbouring equilibria could be a
zero-frequency motion. Their condition tests an integral along each
particle orbit and includes the change of the metric. Consequently the
proximity of two static models, even with the same binding energy, leaves
a further orbit condition to check~\cite[Sect.~IV, especially
Sect.~IV(f), eqs.~(30;R)--(34b;R)]{IpserThorne1968}.

Two uses of the variational principle give information on opposite sides
of a proposed stability boundary. For an isotropic distribution decreasing
with energy, Ipser compared the cluster to a gas sphere with the same
profiles \(p(r)\) and \(\rho(r)\). In units \(c=1\), the gas perturbation
must have adiabatic index
\[
 \Gamma_1(r)=\frac{\rho+p}{p}\frac{dp}{d\rho}
\]
along the background profile. Stability of this particular gas sphere
under radial perturbations supplies a sufficient condition for the
cluster's radial stability~\cite[Sect.~III]{Ipser1969a}. Had\v{z}i\'c and
Lin proved a precise form of this implication. Their turning-point theorem counts changes in the number of unstable modes of an Einstein--Euler star.
For the corresponding isotropic Vlasov family, under their assumptions
on the microscopic law and its induced equation of state, their
comparison gives spectral stability on the open interval preceding the
first mass maximum. The comparison leaves open when the first growing mode appears in the kinetic problem~\cite[Theorems~1.13 and~4.1]{HL2021}.

The choice of sequence also matters in Newtonian fluid models. Lin and Zeng proved a turning-point theorem for nonrotating Euler--Poisson stars~\cite[Thm.~1.1]{LinZeng2022Sep}. For slowly rotating stars, Lin and Wang distinguished the sequence with prescribed angular velocity from the sequence with prescribed angular momentum distribution~\cite[Thms.~3.4 and~3.6]{LW2023rot}. For non-isentropic stars the corresponding distinction is between prescribing entropy as a function of density and prescribing it as a function of enclosed mass~\cite[Thm.~1.2]{LWZ2026}. Cheng, Lin, and Wang followed the first nondegenerate mass maximum of the spherical sequence into the regime of slow rigid rotation. For viscous stars at fixed total angular momentum they proved that the number of unstable axisymmetric modes changes at this maximum~\cite[Thm.~1.2]{CLW2026}. At the critical polytropic exponent~$\gamma=4/3$, where the nonrotating mass curve is constant, Wang proved axisymmetric spectral stability for sufficiently slow uniform rotation~\cite[Thm.~1.1]{WangRotation2026}.

Several studies of star clusters used a mass maximum as a stability criterion. Merafina and Ruffini compared the mass maximum of lowered isothermal
spheres with an adiabatic displacement for particles undergoing
collisions. Chapter~\ref{mod:king} identifies one of their tabulated
stars on our collisionless King sequence~\cite[Sect.~7, Table~1 and
Figs.~1 and~11]{MR1989}. Bisnovatyi-Kogan, Merafina, Ruffini, and
Vesperini constructed three paths through hard-cutoff Maxwell reference
stars. One held the central cutoff depth \(W_0\) fixed, a second held
the entropy per particle fixed, and a third transported the central
momentum distribution with the approximate invariant \(p\,n_c^{-1/3}\),
where \(n_c\) is central number density. The mass maximum along each
path supplied their approximate adiabatic criterion. They compared it
with published collapse calculations on the reference sequence. The authors reported no independent computation of radial modes or time evolutions along these three paths~\cite[Sects.~3--5, Tables~2--4]{BMRV1993} and~\cite[Sects.~3.1--3.3, Tables~1--3]{BMRV1998}.

To establish collisionless instability one can instead exhibit a trial perturbation with a negative squared-frequency
quotient. Ipser used radial trial functions on sequences of truncated
isothermal clusters and on isotropic models specified by macroscopic
polytropic relations. Tables~1--3 and~4--6 of that study concern these
two different constructions. The second specifies pressure and density
first and recovers a mass-weighted distribution by inversion. The index in the macroscopic pressure law plays a different role from the microscopic cutoff exponent
\(k\) in Chapter~\ref{mod:polytropes}~\cite[Sects.~III--V, especially
eqs.~(30), (40)--(52)]{Ipser1969b}.

Fackerell optimized the radial factor within the chosen momentum
dependence by solving a Sturm--Liouville problem. A node of its regular
zero-frequency trial solution implies that the lowest squared frequency
in the trial space is negative. Enlarging the space can only lower the
infimum, so the test certifies instability of the cluster. A positive
restricted minimum leaves open the possibility of a negative direction
elsewhere~\cite[Sect.~III(c), pp.~864--865]{Fackerell1970}.
Ipser~\cite[pp.~25--36,
Tables~1--6]{Ipser1969b} reported a correlation between maximum binding and the trial
estimate of onset for his three isothermal sequences and close agreement
for his macroscopic polytropes. Fackerell, Ipser, and Thorne~\cite[pp.~136--137, Fig.~1]{FIT1969} summarized the agreement as within ``a few percent'',
using the same trial-function calculations.
Suffern and Fackerell subsequently plotted this test for truncated
isothermal clusters in the plane of temperature at infinity and central
redshift. In part of that plane the detected instability lay close to the
ridge of maximum binding. In the cold core--halo region the test separated
from the ridge, leaving the location of onset uncertain~\cite[Fig.~1 and pp.~477--479]{SuffernFackerell1976}. Their longer
study also treated selected stellar mass spectra, for which a prescribed
particle number alone does not specify the total rest mass~\cite[pp.~312--314,
318--322]{FackerellSuffern1976}.

\subsection*{The sequence in Ipser's criterion}
\addcontentsline{toc}{subsection}{The sequence in Ipser's criterion}
\index{microscopic law!historical variational criterion}

A ridge in a two-parameter plot leaves a choice of curve through each
point. Ipser's 1980 criterion made this choice explicit. One selects
a common phase-space functional \(W\) and fixes the stellar rest-mass
distribution \(dN/dm\) and the phase density \(F_{\rm cut}\) on the
boundary of the occupied region. At \emph{one} equilibrium the
sufficient stability test is a local maximum of \(W\) at fixed
mass-energy, \(dN/dm\), and \(F_{\rm cut}\). The mass-energy may vary \emph{along} the sequence of extrema. Under the turning-point
assumptions, including the absence of spherical bifurcations and the
relevant eigenvalue nondegeneracy, a sequence issuing from a local
maximum of \(W\) retains the sufficient stability criterion up to its
first binding-energy extremum. Ipser conjectured from model comparisons that instability begins
precisely at the first maximum on a suitably constructed sequence. The sufficient criterion leaves the behaviour beyond that point open~\cite[Sects.~III--V
and VI(a)]{Ipser80}.

Ipser revisited his own tables to illustrate the distinction. For the
polytropic examples a density scale can be chosen to keep the prescribed
rest mass fixed. For his earlier truncated isothermal examples, which
held a cutoff coefficient constant, rescaling the stars cannot in general
preserve both \(F_{\rm cut}\) and \(dN/dm\). Two shape parameters must vary together~\cite[Sect.~VI(a),
especially p.~1109]{Ipser80}. For the single species of unit rest mass
used here the rest-mass constraint reduces to fixing \(N\), and
\(N-M=N b\). On such a sequence the first maxima of total and fractional
binding agree. In Sect.~\ref{ip:variational}, we express Ipser's second variation in our notation for a lowered King star. In Sect.~\ref{ip:comparison}, we test whether the neutral direction at the first turn is dynamically accessible.

\subsection*{Testing the first maximum by time evolution}
\addcontentsline{toc}{subsection}{Testing the first maximum by time evolution}
\index{binding energy!numerical evidence}
\phantomsection\label{hist:evolution-tests}
Shapiro and Teukolsky~\cite{ST1985a} followed particles along geodesics and used their
distribution to compute the evolving metric. On Ipser's single-mass
hard-cutoff Maxwell sequence they held \(E_{\max}=m-T/2\) (\(c=1\)) and
varied the central potential, with \(T\) matched at each star.
They attributed the initial disturbances to roundoff. Here \(z_c\) measures redshift from the centre to infinity. In their simulations~\cite[pp.~59--63, Table~1 and Fig.~1]{ST1985b}, the model at central redshift \(z_c=0.391\) remained near equilibrium,
whereas those at \(0.423\) and \(0.459\) collapsed. The largest tabulated
fractional binding energy occurred at \(0.517\). They concluded that the onset of instability ``certainly lies close'' to maximum binding.
Rasio, Shapiro, and Teukolsky later used phase-space characteristics and
placed the transition near \(0.42\) on this same sequence~\cite[pp.~153--154, Fig.~7]{RST1989kinetic}. A floating-point
recalculation of the continuous equilibrium curve gives a first maximum at
\(z_c\simeq0.49289\) (Table~\ref{hist:family-table}). Thus both models that collapsed in the earlier calculation lie below the recalculated peak. Agreement across the two
evolution methods weighs against attributing the discrepancy to the
particle algorithm alone. The positive phase density at the cutoff also
places this sequence outside the lowered King theorem.

Shapiro and Teukolsky~\cite[pp.~68--70, eq.~(9), Table~3 and Fig.~11]{ST1985b} identified the onset of instability with the peak for their
monoenergetic sequence and for Fackerell's isotropic \(n=4\) sphere. Here \(n\) labels a macroscopic polytrope. Inversion gives
the fixed shape \(f=K[(E_{\max}/E)^2-1]_+^{5/2}\). Decreasing
\(y_c=e^{-2\kappa}\) varies the central potential. The recomputed first
peak is at \(z_c\simeq0.40345\). Shapiro and Teukolsky's model with
\(\alpha=0.082\), reported stable, has \(z_c\simeq0.41081\) (printed
\(0.411\)). Their next model, at \(0.500\), collapsed. The recalculated binding fraction at the peak and at the stable star
rounds to \(0.0302\) in both cases. Fackerell~\cite[Table~1]{Fackerell1970} tabulated
that value at \(z_c=0.4015\) and \(0.4108\). Rasio, Shapiro, and Teukolsky~\cite[p.~156, Fig.~11]{RST1989kinetic} concluded that
onset occurred ``precisely at the first fractional binding energy
maximum''. The four
discernible trajectories in their Fig.~11 start near \(0.21,0.41\)
(nearly level) and \(0.50,0.73\) (rising), to about \(0.01\) by eye.
The authors placed the transition near \(0.42\). The four trajectories alone leave the linear threshold unresolved. Table~\ref{hist:family-table}
gives the other spheres in the series.

A different sequence constructed by the same three authors illustrates how much
rests on the choice of energy variable. Starting with a distribution inspired by
the Newtonian gravothermal problem, they made a redshift-dependent affine
change of the particle energy and held the resulting profile fixed in that variable.
The computed fractional binding energy rose out to $z_c\simeq30$. The six
configurations marked in their figure, spanning $0.123\leqslant z_c\leqslant3.75$, were
each evolved for more than fifteen dynamical times and retained their density profiles
to within the reported accuracy. The larger redshift range thus describes the
equilibrium curve, while the dynamical test covered only the six marked configurations~\cite[Eq.~(5) and Fig.~3]{RST1989}.

Andr\'easson and Rein~\cite[Sect.~4, Tables~1--4]{AR2006} studied four families of shells of the form
$f_s=(E_0-E)_+^k(L-L_0)_+^\ell$ with~$L_0=0.1$. They varied the central redshift for each of four choices of~$(k,\ell)$, namely $(0,0)$, $(0,1/2)$, $(1,1/2)$ and $(0,3/2)$. Zero powers denote cutoffs.
They perturbed each equilibrium by multiplying \(f_s\) by \(A\) and found numerical agreement with the peak criterion. G\"unther and collaborators~\cite[Sect.~4.2, Figs.~1--2]{Gnumerical} later reported agreement with the
first binding maximum in their power-law, King and shell experiments.
For the fixed-$a$ King family they separately compared the mass--radius
turn and found stable evolutions past the first mass maximum.
Chapters~\ref{mod:polytropes} and~\ref{mod:king} compare the individual
samples with the kinetic theorems.

G\"unther, Straub, and Rein then varied the microscopic profile. For
\(0<i<1000\), their isotropic \(\Phi_i(\eta)\) vanishes at
\(\eta=1-E/E_0\leqslant0\), equals \(\eta/10\) up to \(i/1000\), and is
affine from there to \(\Phi_i(1)=10\). At fixed \(i=200\) the first
static binding peak lies near \(z_c=0.394\). Section~5.1 of the published article reports stability up to about \(z_c=0.787\) and instability from about \(z_c=0.806\) onwards. The last stable and first unstable marks
in the journal Figs.~4 and~5 instead lie near \(0.8055\) and \(0.8234\).
The published record leaves the correspondence to individual runs unresolved. Either reading places observed
stable stars well beyond the first peak. At \(i=250\) two low-redshift
unstable marks in the first preprint are absent from the published
figure. At \(i=270\) the published experiments recover a second group
of stable stars beyond a group marked unstable. The authors applied a small inward radial perturbation and followed each model
for up to \(1000M\), using trapped-surface formation in maximal areal
coordinates and a sufficiently small central lapse in Schwarzschild coordinates.
Table~\ref{hist:family-table} records the version and reading precision
for each group~\cite[Sects.~5.1--5.2, Figs.~4--6, journal version]{GSRbinding2021}.

Straub and Wolfschmidt tested the weak hypothesis with a classifier on
\(2{,}000\) randomly generated energy profiles. In the sixteen cases
where the classifier predicted instability just before the first
maximum, follow-up particle evolutions were consistent with stability.
These discrepancies measure how well the classifier reproduces the outcomes of the particle simulations. Boundedness of the linearized evolution for all time is a separate question~\cite[Sect.~4]{StraubWolfschmidt2024}.

\subsection*{Comparing stability tests on the same sequence}
\addcontentsline{toc}{subsection}{Comparing stability tests on the same sequence}
\label{hist:matched-readouts}
The fixed-$a$ sequence with $k=1$ allows us to compare several tests on the same equilibria. The microscopic law is fixed and vanishes at the cutoff, and the theorem on stability beyond the first maximum applies. We parametrize this sequence by~$\kappa$. Several numerical studies used the redshift~$z_c$ from the centre to infinity. The conversion
$1+z_c=e^\kappa/E_0(\kappa)$ uses the surface lapse of the same
computed equilibrium. Table~\ref{hist:matched-table} keeps the
result of that conversion separate from the original measurement.
The adjacent King rows use $a=1$. Amplitude similarity preserves
their dimensionless static curves but does not turn either curve
into a fixed-number path on the two-parameter King family.

\begingroup\small
\setlength{\tabcolsep}{4pt}
\begin{longtable}{@{}>{\raggedright\arraybackslash}p{.20\linewidth}>{\raggedright\arraybackslash}p{.25\linewidth}p{.49\linewidth}@{}}
\caption{Comparison of equilibrium, evolution and spectral results.
For the normalized King sequence the exact value~$K=1044/3125$ separates the first binding maximum from the onset of instability. The numerical estimates alone leave the onset unresolved.}\label{hist:matched-table}\\
\toprule
Family and test & Parameter values & Method and interpretation\\
\midrule\endfirsthead
\toprule
Family and test & Parameter values & Method and interpretation (continued)\\
\midrule\endhead
\bottomrule\endfoot
$k=1$: static ODE
 & $\kappa_b\simeq0.330615$
 & We locate the static maximum on four successively finer grids (\path{static_peaks.csv}). The finest uses a logarithmic radial step of~$0.0025$ and 128 velocity intervals.\\[.5em]
$k=1$: classifier
 & $0.3246/0.3248$
 & The classifier changes its prediction between the two values on the notebook's~$j/999$ grid with parameter step~$0.0002$. On the published~$j/1000$ grid the change occurs at~$0.3242/0.3244$~\cite[Table~1, Sects.~2.3 and~4]{StraubWolfschmidt2024}.\\[.5em]
$k=1$: collapse samples
 & $\begin{aligned}[t]
 z_c&\simeq0.505453,\\[-2pt]
    &\phantom{\simeq}0.508872\\
 \kappa&\simeq0.327992,\\[-2pt]
    &\phantom{\simeq}0.330032
 \end{aligned}$
 & In Fig.~1 of~\cite{GSRbinding2021} an inward force applied for about~$10M$ changed the central lapse by order~$10^{-4}$. The authors followed the evolution to~$1000M$. The file \path{k1_redshifts.csv} gives the converted values for this perturbation.\\[.5em]
$k=1$, sign of the Ritz value
 & $\kappa\simeq0.338$, graphical uncertainty about $\pm0.001$
 & Trial indices $(9,4,4)$ with radial separation, thesis
 Fig.~8.6~\cite[p.~241]{Wolfschmidt2023}. The error in reading the graph gives no bound on the difference between the Ritz value and the bottom of the spectrum.\\[.5em]
King $a=1$: static ODE
 & $\kappa_b\simeq0.33403218$
 & The four grids estimate the static peak. Table~\ref{kc:peak-brackets} certifies the displayed value to within $10^{-8}$.\\[.5em]
King $a=1$: rigorous bounds
 & $K=0.33408$
 & Appendix~\ref{mod:certificate} proves~$J>0$ on the specified strip and~$b_\kappa(K,1)<0$. Together with the weak-field estimate and continuation, these bounds place~$K$ strictly between the peak and onset. No neutral mode is inferred at~$K$.\\[.5em]
King $a=1$: PIC
 & $0.3325$ survives; $0.335$ collapses
 & Inward force; maximal-areal lapse and trapped-surface diagnostic,
 thesis Fig.~7.12 (shown to $1000M$, stable runs continued longer)
 and Fig.~8.2~\cite[pp.~213, 234--235]{Wolfschmidt2023}.
 Both the static peak and $K$ lie between these sampled stars.\\
\end{longtable}
\endgroup

\Needspace{12\baselineskip}
To generate training labels, Straub and Wolfschmidt evolved~$1.0001f_0$ in Schwarzschild coordinates with roughly~$7\cdot10^7\kappa^{3/2}$ numerical particles and monitored the central lapse up to~$500M$~\cite[Sect.~2.3]{StraubWolfschmidt2024}.
This amplitude perturbation changes the particle number and Casimirs.
The training labels therefore describe a different test from the sign of the energy on accessible perturbations. The published data contain no individual trajectories for the nearby parameter values queried in the table. For the force experiments the published method
specifies time and radial steps of order $10^{-3}$ and $10^7$--$10^8$
particles. The published description does not give the step sizes and force amplitudes for the two individual $k=1$ simulations in the table~\cite[Sect.~3]{GSRbinding2021}.

The sources of uncertainty differ from one calculation to another. Locating the static maximum requires control of the ODE error and the parameter spacing. The classifier is sensitive to the input grid. A collapse test uses a finite perturbation and a finite observation time, while a Ritz approximation omits part of the spectrum. These errors give no common bound on the onset parameter~$\kappa_*$. In particular, even when~$\kappa_b<\kappa_*$, the outcome of a finite-amplitude experiment may change at a different parameter from~$\kappa_*$. Appendix~\ref{app:guide} identifies the sources and versions of the numerical results.

\endgroup

\part{Steady States and Conservation Laws}
\chapter[The Einstein--Vlasov System in Spherical Symmetry]{The Einstein--Vlasov System\\in Spherical Symmetry}\label{ch:spherical}

How do the ADM mass and the particle number of a collisionless star depend on the particle distribution? A distant observer infers the ADM mass~$M$ from the exterior metric. To find the particle number~$N$, we count the world lines crossing a spacelike slice. Even when each particle has unit rest mass, the two integrals involve different volume elements. We derive their integral representations from the mass-shell measure and the radial field equations. This fixes the normalization of the fractional binding energy \(1-M/N\) used throughout the book. For the mass shell and the choice of spherical coordinates see Andr\'easson~\cite[Sects.~2 and~3.1]{AndreassonReview}.

\section{The mass shell and the Vlasov equation}\label{geo:sec-shell}
\index{mass shell}

We set $G=c=1$, take the cosmological constant to be zero, and use
metric signature \((-+++)\). The particles all have unit rest mass.
At a spacetime point \(X\), the admissible four-momenta form the future
mass shell
\[
  \mathcal P_X=\{p\in T_X\mathcal M:
                    g_X(p,p)=-1,\ p\text{ future directed}\}.
\]
The distribution \(f\) is a nonnegative scalar on
\(\mathcal P=\bigcup_X\mathcal P_X\). Greek indices run from zero to
three and Latin spatial indices from one to three. We work with
classical solutions. The metric is at least \(C^2\) and \(f\) is
\(C^1\). For the integral identities below we assume compact support
in position and momentum on each compact time interval. This allows
us to take momentum derivatives under the integral and evaluate the
spatial fluxes on a sphere outside the matter.

Along a particle trajectory parameterized by proper time \(\tau\), the
four-momentum is the unit tangent. The geodesic equations are
\begin{equation}\label{geo:eq-geodesic}
  \frac{dx^\alpha}{d\tau}=p^\alpha,\qquad
  \frac{dp^\alpha}{d\tau}=-\Gamma^\alpha_{\beta\gamma}p^\beta p^\gamma,
  \qquad
  \frac{dp_\alpha}{d\tau}
       =\tfrac{1}{2}(\partial_\alpha g_{\beta\gamma})p^\beta p^\gamma .
\end{equation}
Indeed, differentiating \(p_\alpha=g_{\alpha\beta}p^\beta\) gives
\[
 \frac{dp_\alpha}{d\tau}
 =(\partial_\gamma g_{\alpha\beta}-g_{\alpha\nu}\Gamma^\nu_{\gamma\beta})
       p^\gamma p^\beta
 =\tfrac{1}{2}(\partial_\alpha g_{\gamma\beta})p^\gamma p^\beta .
\]
In the last equality the terms with $\partial_\gamma g_{\alpha\beta}$ and
$\partial_\beta g_{\alpha\gamma}$ cancel after interchanging the two dummy indices. Metric
compatibility gives \(d\,g(p,p)/d\tau=2g(\nabla_p p,p)=0\), so the
geodesic vector field is tangent to \(\mathcal P\). In the covariant
momentum coordinates \(p_\alpha\), the same equations are Hamilton's
equations for \(H=\tfrac{1}{2}g^{\alpha\beta}p_\alpha p_\beta\) on
\(H=-\tfrac{1}{2}\).

Choose a time coordinate \(x^0=t\) with spacelike slices and
future timelike coordinate vector \(\partial_t\). Then \(p^0>0\) and
\(p_0<0\). On each fibre of the future mass shell, \(p^0\) is determined by \(X\) and
\((p^1,p^2,p^3)\). Free transport means that the derivative of \(f\)
along \eqref{geo:eq-geodesic} vanishes. Using the coordinate time as
parameter gives the Vlasov equation
\begin{equation}\label{geo:eq-vlasov}
  \partial_t f+\frac{p^i}{p^0}\partial_{x^i} f
    -\frac{\Gamma^i_{\beta\gamma}p^\beta p^\gamma}{p^0}
          \partial_{p^i}f=0 .
\end{equation}
All base derivatives in this formula hold the three independent
contravariant momentum components fixed.

The metric induces a measure on each such fibre. To see its density,
start with \(\sqrt{|\det g|}\,d^4p\) on \(T_X\mathcal M\), restrict to
future momenta, and integrate against \(2\delta(g(p,p)+1)\). At the
future root the derivative of the argument with respect to \(p^0\)
is \(2p_0\). In the above coordinates and in an orthonormal frame with
spatial momentum \(v\), respectively, the result is
\begin{equation}\label{geo:eq-fibre}
 d\varpi_X=\frac{\sqrt{|\det g|}}{-p_0}\,dp^1\,dp^2\,dp^3,
 \qquad
 d\varpi_X=\frac{dv}{\epsilon_v},\qquad
 \epsilon_v=\sqrt{1+|v|^2}.
\end{equation}
In the latter frame \(p^{\hat 0}=\epsilon_v\). The particle current
and stress--energy tensor are the first and second moments
\begin{equation}\label{geo:eq-current}
 J^\alpha=\int_{\mathcal P_X}p^\alpha f\,d\varpi_X,\qquad
 T^{\alpha\beta}=\int_{\mathcal P_X}p^\alpha p^\beta f\,d\varpi_X .
\end{equation}
These moments transform as tensors by the invariance of \(d\varpi_X\).
If \(u\) is the future unit normal of a slice with proper volume
\(dV\), the number of particles crossing a slice element is
\(-g(J,u)dV\). In the frame of this observer the temporal momentum
in \(J^{\hat0}\) cancels the denominator in \eqref{geo:eq-fibre}.
The observer's number and energy densities are therefore
\(\int f\,dv\) and \(\int\epsilon_v f\,dv\).

Sarbach and Zannias derived the invariant mass-shell measure and the divergence identities from the Liouville flow~\cite[Thm.~2 and Prop.~6]{SarbachZannias}. For the local conservation laws below, compact momentum support over each compact spacetime region suffices.

\begin{proposition}\label{geo:prop-div}
A classical solution of \eqref{geo:eq-vlasov} satisfies
\(\nabla_\alpha J^\alpha=0\) and \(\nabla_\alpha T^{\alpha\beta}=0\).
\end{proposition}
\begin{proof}
At the point in question choose time-oriented normal coordinates.
There the Christoffel symbols and the first derivatives of the
metric vanish. At fixed \(p^i\), differentiation of the mass-shell
identity gives \(\partial_{x^\alpha}p^0=0\) at this point, and
\eqref{geo:eq-fibre} gives \(\partial_{x^\alpha}d\varpi_X=0\).
After differentiation of \eqref{geo:eq-current}, the integrands for the
two divergences are \(p^\alpha\partial_{x^\alpha}f\) and
\(p^\beta p^\alpha\partial_{x^\alpha}f\), respectively. Both vanish
by \eqref{geo:eq-vlasov} in normal coordinates. The two divergences
are tensorial, so the conclusion holds in every frame.
\end{proof}

A continuous distribution that is piecewise \(C^1\) across a smooth
energy cutoff and solves transport on each side satisfies the same
identities in the weak sense. In local phase coordinates write the interface as $\psi=0$, with
$d\psi\ne0$, and denote the geodesic transport field by $Z$. For
$f=f_-\mathbf 1_{\psi<0}+f_+\mathbf 1_{\psi>0}$ its distributional derivative is
\[
 Zf=(Zf_-)\mathbf 1_{\psi<0}+(Zf_+)\mathbf 1_{\psi>0}
       +(f_+-f_-)|_{\psi=0}\,(Z\psi)\,\delta(\psi).
\]
Continuity gives $(f_+-f_-)|_{\psi=0}=0$. This observation applies to the simple cutoffs used later.

The system closes with the Einstein equation \(G_{\alpha\beta}
=8\pi T_{\alpha\beta}\). The metric determines the geodesics along which the particles move. In turn, the second moment of the particle distribution gives the stress tensor in the Einstein equation. We now write the coupled equations in spherical coordinates, using the radial gauge and matter normalization of~\cite[Sects.~1.1 and~2]{HLR2021}.

\section{Schwarzschild coordinates and spherical moments}\label{geo:sec-frame}
\index{Schwarzschild coordinates}

We use polar time slices and the areal radius \(r\), so that a sphere
of symmetry has area \(4\pi r^2\). In a regular region covered by
these coordinates, the metric has the form
\begin{equation}\label{geo:eq-metric}
 ds^2=-e^{2\mu(t,r)}dt^2+e^{2\lambda(t,r)}dr^2
                              +r^2(d\theta^2+\sin^2\theta\,d\varphi^2).
\end{equation}
Regularity at the centre gives \(\lambda(t,0)=0\).
Asymptotic flatness gives \(\lambda(t,r)\to0\), and we normalize
the time coordinate by \(\mu(t,r)\to0\) as \(r\to\infty\).
The normal observer has four-velocity \(e^{-\mu}\partial_t\)
and radial unit vector \(e^{-\lambda}\partial_r\).

Write \(x=r\omega\) in the associated Cartesian position coordinates
and let \(\boldsymbol p=(p^1,p^2,p^3)\) be the spatial contravariant
coordinate momentum. For \(r>0\), set
\begin{equation}\label{geo:eq-wL}
 v=\boldsymbol p+(e^\lambda-1)(\omega\cdot\boldsymbol p)\omega ,
 \qquad w=\omega\cdot v,\qquad L=|x\times v|^2 .
\end{equation}
The spatial metric in these coordinates is the Euclidean metric on
the tangent plane to the sphere and is \(e^{2\lambda}\) times the
Euclidean metric in the radial direction. Thus \(v\) gives the spatial
orthonormal momentum, \(w=e^\lambda p^r\), and
\begin{equation}\label{geo:eq-energy}
 \epsilon_v=\sqrt{1+w^2+L/r^2},\qquad
 p^0=e^{-\mu}\epsilon_v,\qquad -p_0=e^\mu\epsilon_v .
\end{equation}
The three-velocity measured in this frame is $v/\epsv$. Thus a bound on the momentum support is stronger than the pointwise speed limit $|v|/\epsv<1$. An orthonormal triple may be chosen independently at the centre.
Every formula containing \(\omega\) below is used at \(r>0\), with
scalar moments at the centre obtained by continuity.

A spherically symmetric distribution obeys
\(f(t,Ax,Av)=f(t,x,v)\) for \(A\in SO(3)\). For \(r>0\) the three
scalars \(r,w,L\) determine the rotation orbit of \((x,v)\), since
rotations fixing \(x\) act transitively on transverse momentum
directions of a given length. We denote the reduced distribution by~\(f(t,r,w,L)\).

\Needspace{8\baselineskip}
\begin{proposition}\label{geo:prop-flow}
With coordinate time as parameter the projected particle paths satisfy
\begin{align}
 \dot r&=e^{\mu-\lambda}\frac{w}{\epsilon_v},\qquad
       \dot L=0,\label{geo:eq-rdot}\\
 \dot w&=-\lambda_t w-e^{\mu-\lambda}\mu_r\epsilon_v
                       +e^{\mu-\lambda}\frac{L}{r^3\epsilon_v}.
       \label{geo:eq-wdot}
\end{align}
Along these paths the energy \(E=-p_0\) satisfies
\begin{equation}\label{geo:eq-edot}
 \dot E=e^\mu\bigl(\mu_t\epsilon_v-\lambda_t w^2/\epsilon_v\bigr).
\end{equation}
\end{proposition}
\begin{proof}
In canonical spherical momenta, write
\(L=p_\theta^2+p_\varphi^2/\sin^2\theta\). Reducing the canonical
action \(p_\alpha dx^\alpha\) to a time slice gives
\(p_i dx^i-\mathcal H\,dt\), where
\[
 \mathcal H=-p_0=e^\mu\sqrt{1+e^{-2\lambda}p_r^2+L/r^2}.
\]
The angular variables enter \(\mathcal H\) only through \(L\), so their
contribution to \(\{L,\mathcal H\}\) is zero. The radial variables do
not enter the canonical expression for \(L\), hence \(\dot L=0\).
Hamilton's equation for \(r\), with \(p_r=e^\lambda w\), gives
\eqref{geo:eq-rdot}. At fixed canonical momenta one has
\[
 \partial_r\mathcal H=e^\mu\left(\mu_r\epsilon_v-
         \frac{\lambda_r w^2+L/r^3}{\epsilon_v}\right).
\]
Since \(w=e^{-\lambda}p_r\), its derivative is
\(-e^{-\lambda}\partial_r\mathcal H-w(\lambda_t+\lambda_r\dot r)\).
Substituting $\dot r=e^{\mu-\lambda}w/\epsilon_v$ makes the cancellation explicit,
\begin{align*}
 \dot w={}&-\lambda_t w-e^{\mu-\lambda}\mu_r\epsilon_v
     +\frac{e^{\mu-\lambda}}{\epsilon_v}
        \left(\lambda_r w^2+L/r^3-\lambda_r w^2\right),\\
 \dot E={}&\partial_t\mathcal H
       = e^\mu\mu_t\epsilon_v+
          \frac{e^\mu}{2\epsilon_v}\partial_t(e^{-2\lambda}p_r^2)
       =e^\mu\bigl(\mu_t\epsilon_v-\lambda_t w^2/\epsilon_v\bigr).
\end{align*}
Along the Hamiltonian path, $\dot{\mathcal H}=\partial_t\mathcal H$ with $p_r,L$ fixed in the partial derivative.
\end{proof}

For a static metric both \(E\) and \(L\) are first integrals. Thus
\(f=\Phi(E,L)\) solves the stationary transport equation wherever the
composition is differentiable. The converse can fail. Schaeffer constructed spherical steady states for which no single function of~$(E,L)$ describes the distribution globally~\cite{Schaeffer1999}. A stationary solution of the coupled
system must also generate the same metric through the field
equations. For radial free streaming in Minkowski space,
\(\lambda=\mu=L=0\) gives \(\dot w=0\) until the centre is reached.
For a straight line with \(L>0\), even in flat space \(\dot w>0\).
The centrifugal term accounts for the change in the radial unit vector along the straight line.

On spherical functions, the transport has the Cartesian representation
\begin{equation}\label{geo:eq-vector}
 \partial_t f+X\cdot\nabla_x f+V\cdot\nabla_v f=0,\qquad
 X=e^{\mu-\lambda}v/\epsilon_v,\quad
 V=-(\lambda_t w+e^{\mu-\lambda}\mu_r\epsilon_v)\omega .
\end{equation}
Indeed \(X\cdot\nabla_x r=e^{\mu-\lambda}w/\epsilon_v\) and
\(\nabla_x w=(v-w\omega)/r\), \(\nabla_v w=\omega\). Differentiating
\(L=|x\times v|^2\) in the direction \((X,V)\) gives zero because \(X\)
is parallel to \(v\) and \(V\) is parallel to \(x\). The chain rule therefore recovers~\eqref{geo:eq-rdot}--\eqref{geo:eq-wdot}, verifying~\eqref{geo:eq-vector} for spherical functions.

Denote the number density by \(n\), the energy density by \(\rho\),
the outward number flux in the normal frame by \(k\), and the outward
energy flux by \(j\). The radial pressure \(p\) and the pressure
\(p_T\) in either tangential direction need not agree. In this frame
\eqref{geo:eq-current} gives
\begin{alignat}{2}
 n&=\int f\,dv,  &\qquad \rho&=\int\epsilon_v f\,dv,
       \label{geo:eq-nrho}\\
 k&=\int\frac{w}{\epsilon_v} f\,dv, & j&=\int w f\,dv,
       \label{geo:eq-kj}\\
 p&=\int\frac{w^2}{\epsilon_v}f\,dv, &
 p_T&=\frac{1}{2}\int\frac{L}{r^2\epsilon_v}f\,dv .
       \label{geo:eq-press}
\end{alignat}
Every momentum integral here is over \(\mathbb R^3\).
The two transverse directions have equal second moments after
averaging over rotations about \(\omega\), giving the factor
\(1/2\) in \(p_T\).
In particular, \(J^{\hat0}=n\), \(J^{\hat r}=k\),
\(T^{\hat0\hat0}=\rho\), and \(T^{\hat0\hat r}=j\).
The mass-shell identity gives
\[
  \rho-p-2p_T=\int f/\epsilon_v\,dv,\qquad
  |j|\leqslant \rho,\qquad |k|\leqslant n .
\]
If \(f\) depends on \(v\) only through \(|v|\) at a given radius,
then \(j=k=0\) by parity and \(p=p_T\) by rotational symmetry.

For a spherical integrand \(F(r,w,L)\) the momentum integral reduces to
\begin{equation}\label{geo:eq-spherical-volume}
 \int_{\mathbb R^3}F\,dv
  =\frac{\pi}{r^2}\int_{\mathbb R}\int_0^\infty F(r,w,L)\,dL\,dw .
\end{equation}
To check the normalization, take polar coordinates in the momentum
plane perpendicular to \(\omega\), with transverse radius \(s\).
Then \(L=r^2s^2\), and integration over the transverse angle gives
\(2\pi s\,ds=\pi\,dL/r^2\). After integration in \(x\), the full
Euclidean measure on spherical integrands is thus
\(4\pi^2\,dr\,dw\,dL\).

\section{Field constraints, ADM mass and particle number}\label{geo:sec-charges}
\index{ADM mass}\index{particle number!proper volume}

The radial Einstein equations determine the metric on each polar
slice. Introduce the Misner--Sharp mass~\cite{MisnerSharp1964} inside the sphere of radius \(r\) by
\begin{equation}\label{geo:eq-massdef}
 m(t,r)=\tfrac{r}{2}(1-e^{-2\lambda(t,r)}).
\end{equation}
This definition is geometric within spherical symmetry since
\(e^{-2\lambda}=g(\nabla r,\nabla r)\). Our coordinate region
satisfies \(2m(t,r)<r\) for \(r>0\).

\begin{proposition}\label{geo:prop-fields}
For a regular spherical solution of the Einstein equations in
\eqref{geo:eq-metric},
\begin{alignat}{2}
 m_r&=4\pi r^2\rho,&\qquad
 \mu_r&=\frac{m+4\pi r^3p}{r(r-2m)},\label{geo:eq-constraints}\\
 \lambda_t&=-4\pi r e^{\lambda+\mu}j,&\qquad
 m_t&=-4\pi r^2 e^{\mu-\lambda}j .\label{geo:eq-mflux}
\end{alignat}
In particular \(m(t,r)=4\pi\int_0^r s^2\rho(t,s)\,ds\).
\end{proposition}
\begin{proof}
Write \(h=-e^{2\mu}dt^2+e^{2\lambda}dr^2\) for the metric on the
two-dimensional quotient and \(\sigma\) for the unit round metric.
For $r>0$ each point $(t,r)$ of the quotient represents a sphere of area $4\pi r^2$. Its radius enters the angular metric through the factor $r^2$, so the derivatives of $r$ on the quotient enter the curvature of the four-dimensional metric. Use \(a,b\) for quotient indices and \(A,B\) for angular indices.
In the metric \(h+r^2\sigma\), the mixed Christoffel symbols that
can be nonzero are
\(\Gamma^a_{AB}=-r D^a r\,\sigma_{AB}\) and
\(\Gamma^A_{bB}=r^{-1}(\partial_b r)\delta^A_B\), where \(D\) is
the connection of \(h\). Substitution gives the warped-product Ricci identities~\cite[Chap.~7, Cor.~43]{ONeill1983}
\[
 \operatorname{Ric}_{ab}=\operatorname{Ric}(h)_{ab}
                                 -2r^{-1}D_aD_b r,\qquad
 \operatorname{Ric}_{AB}=(1-|Dr|_h^2-r\Box_h r)\sigma_{AB}.
\]
The identity \(\operatorname{Ric}(h)=\tfrac{1}{2} R(h)h\) in two
dimensions cancels the terms in $R(h)$ in the quotient components of the Einstein tensor. We obtain
\[
 G_{ab}=-\frac{2}{r}D_aD_b r+
 \left(\frac{2}{r}\Box_h r-\frac{1-|Dr|_h^2}{r^2}\right)h_{ab}.
\]
Here \(D_aD_b r=-\Gamma^r_{ab}(h)\),
\(\Gamma^r_{tt}=e^{2\mu-2\lambda}\mu_r\),
\(\Gamma^r_{tr}=\lambda_t\), and \(\Gamma^r_{rr}=\lambda_r\).
In the normal observer's orthonormal frame the three resulting
equations are
\begin{align*}
 1-e^{-2\lambda}+2re^{-2\lambda}\lambda_r&=8\pi r^2\rho,\\
 e^{-2\lambda}(1+2r\mu_r)-1&=8\pi r^2p,\\
 2e^{-\lambda-\mu}\lambda_t/r&=-8\pi j .
\end{align*}
The sign in the last line comes from \(T_{\hat0\hat r}=-j\).
By \eqref{geo:eq-massdef} the left side of the first line is
\(2m_r\), and the second gives the stated formula for \(\mu_r\).
The last line gives \(\lambda_t\), hence also
\(m_t=r e^{-2\lambda}\lambda_t\). Finally \(m(t,0)=0\) by
regularity at the centre.
\end{proof}

The angular Einstein equation, in the same conventions, reads
\begin{equation}\label{geo:eq-angular}
 e^{-2\lambda}\bigl[\mu_{rr}+(\mu_r-\lambda_r)(\mu_r+1/r)\bigr]
 -e^{-2\mu}\bigl[\lambda_{tt}+\lambda_t(\lambda_t-\mu_t)\bigr]
 =8\pi p_T .
\end{equation}
The first two radial equations in the proof also give the identity
\begin{equation}\label{geo:eq-lapse}
 \mu_r+\lambda_r=4\pi r e^{2\lambda}(\rho+p).
\end{equation}
Hence \(m\) and \(\mu\) are nondecreasing in \(r\), and
\(\mu+\lambda\leqslant0\) in our normalization at infinity.
In a vacuum exterior, \(m(t,r)=M\) is independent of \(r\) and
\(t\), and \(\mu+\lambda=0\). There the metric coefficients are
\(e^{2\mu}=e^{-2\lambda}=1-2M/r\). We shall identify this exterior mass parameter with the ADM mass by evaluating the surface integral at infinity.

The number current gives a second flux law. Its coordinate components
are \(J^t=e^{-\mu}n\) and \(J^r=e^{-\lambda}k\). The spacetime
volume density in polar coordinates is
\(e^{\mu+\lambda}r^2\sin\theta\). Proposition~\ref{geo:prop-div}
therefore gives
\begin{equation}\label{geo:eq-nflux}
 \partial_t(r^2 e^\lambda n)+\partial_r(r^2 e^\mu k)=0 .
\end{equation}
Thus a particle crossing a sphere contributes one unit of particle
number, while the mass flux \eqref{geo:eq-mflux} weights the crossing
by energy and by the metric. The same factor \(e^\lambda\) in the
number density can be checked directly in canonical spatial momenta
\(P=(p_1,p_2,p_3)\) relative to the Cartesian position \(x\).
Expressing the spatial covector $P_i=g_{ij}p^j$ in terms of $v$ gives
\[
 P=v+(e^\lambda-1)w\omega,\qquad d^3P=e^\lambda dv .
\]
The radial eigenvalue of this map is \(e^\lambda\) and the two
transverse eigenvalues are one. Hence the canonical phase volume
\(dx\,d^3P\) on a time slice is \(e^\lambda dx\,dv\), in agreement
with the volume element obtained from the particle current.

\begin{theorem}\label{geo:thm-MN}
On each time slice of a regular asymptotically flat spherical solution
with the support specified above, the ADM mass and the total particle
number are
\begin{align}
 M&=\lim_{r\to\infty}m(t,r)
   =4\pi\int_0^\infty r^2\rho(t,r)\,dr
   =\iint \epsilon_v f(t,x,v)\,dx\,dv,\label{geo:eq-M}\\
 N&=4\pi\int_0^\infty r^2e^{\lambda(t,r)} n(t,r)\,dr
   =\iint e^{\lambda(t,|x|)}f(t,x,v)\,dx\,dv .\label{geo:eq-N}
\end{align}
Both quantities are independent of \(t\).
\end{theorem}
\begin{proof}
In asymptotically Cartesian coordinates the spatial metric
is \(h_{ij}=\delta_{ij}+a\,\omega_i\omega_j\), where
\(a=e^{2\lambda}-1\). Since
\(\partial_j\omega_i=(\delta_{ij}-\omega_i\omega_j)/r\), we find
\(\partial_j h_{ij}-\partial_i h_{jj}=2a\omega_i/r\).
In our units the surface integral of Arnowitt, Deser and Misner~\cite[Eq.~(5.1)]{ADM1962} is
\[
 \frac{1}{16\pi}\lim_{r\to\infty}
  \int_{|x|=r}(\partial_j h_{ij}-\partial_i h_{jj})\omega_i\,dS
 =\lim_{r\to\infty}\frac{ra}{2}
 =\lim_{r\to\infty}\frac{m(t,r)}{1-2m(t,r)/r}.
\]
Outside the matter \(m\) is constant in \(r\), so the last limit
is the limiting mass in \eqref{geo:eq-M}. Integrating
\(m_r=4\pi r^2\rho\) from the centre gives the volume expressions.
The particle count is the integral of the normal density \(n\)
against the induced volume \(e^\lambda dx\), proving
\eqref{geo:eq-N}.

Fix a compact time interval and a radius \(R\) outside the matter
throughout that interval. Equation~\eqref{geo:eq-mflux} gives
\(\partial_t m(t,R)=0\). Integration of \eqref{geo:eq-nflux} from
zero to \(R\) gives the derivative of the enclosed particle count as
\(-4\pi R^2e^{\mu(t,R)}k(t,R)=0\). The inner boundary term vanishes
by regularity. Since the interval was arbitrary, both integrals are
conserved.
\end{proof}

\Needspace{23\baselineskip}
For \(N>0\), the fractional binding energy is \(b=1-M/N\).
Equations~\eqref{geo:eq-M}--\eqref{geo:eq-N} give the exact identity
\begin{equation}\label{geo:eq-binding}
 N-M=\int_{\mathbb R^3}(e^\lambda-1)n\,dx
                -\iint\frac{|v|^2}{\epsilon_v+1}\,f\,dx\,dv .
\end{equation}
The first integral records the enlargement of spatial volume by
curvature. The second is the kinetic energy above rest energy in
the normal frame. For example, on any slice with \(0\leqslant m/r\leqslant1/4\)
and \(|v|\leqslant1\) on the support, Taylor's theorem~\cite[Thm.~5.15]{RudinPMA} gives
\[
 \begin{aligned}
  N-M&=\int_{\mathbb R^3}\frac{m}{r}n\,dx
          -\frac{1}{2}\iint |v|^2 f\,dx\,dv+\mathcal R,\\
  |\mathcal R|&\leqslant C\iint\bigl((m/r)^2+|v|^4\bigr)f\,dx\,dv
 \end{aligned}
\]
with a numerical \(C\). In fact, writing \(u=m/r\) and \(z=|v|^2\), the integrand of the remainder against \(f\,dx\,dv\) is
\[
 \big[(1-2u)^{-1/2}-1-u\big]-
 \big[(1+z)^{1/2}-1-z/2\big].
\]
For $0\leqslant u\leqslant1/4$ the absolute value of the first bracket is bounded by
$\tfrac{3}{2}(1-2u)^{-5/2}u^2$. The absolute value of the second is
$z^2/[2(1+\sqrt{1+z})^2]\leqslant z^2/8$. Even in this weak-field regime, the sign of the binding energy depends on the balance between the increase in proper volume and the kinetic energy. To study its extrema we must specify how the distribution and the metric vary from one star to the next. In Chapter~\ref{ch:steady} we construct families of stars with a common normalization of time at infinity.

\chapter{Isotropic Steady States and Their Families}
\label{ch:steady}

The static equations are most easily integrated from the centre outwards, but the clock is normalized at infinity. How can we prescribe central data before we know the cutoff energy? The matter moments depend only on the potential relative to the cutoff. We prescribe this difference at the centre, integrate to the surface, and recover the cutoff energy by matching the metric to the vacuum exterior. We then use the same central depth to compare stars with different cutoffs, first at fixed dilation parameter~$a$ and then at fixed particle number.

\section{Energy cutoffs and isotropic distribution laws}
\index{cutoff energy}

\label{st:sec:energy}

In the static metric of Chapter~\ref{ch:spherical}, let $v$ be the spatial momentum in the orthonormal frame of a static observer. For a particle of unit rest mass this observer measures the local energy $\epsv=\sqrt{1+|v|^2}$. The conserved particle energy is
\[
 E=-p_t=e^{\mu(r)}\epsv .
\]
Indeed, if $K=\partial_t$ and $p$ is the geodesic tangent, then
$p^\alpha\nabla_\alpha(p_\beta K^\beta)=p^\alpha p^\beta\nabla_{(\alpha}K_{\beta)}=0$.
A distribution depending only on $E$ is consequently constant along the static particle trajectories. At fixed $r$ it depends only on $|v|$, so its three principal pressures coincide.

Let $E_0>0$ and let $G$ be a nonnegative profile, extended by zero to nonpositive arguments. We take
\begin{equation}
 y=\log E_0-\mu,\qquad \eta=1-E/E_0=1-e^{-y}\epsv,\qquad
 f=G(\eta).
 \label{st:ansatz}
\end{equation}
We call $\kappa=y(0)$ the central depth relative to the energy cutoff. We assume that $G$ is positive almost everywhere for sufficiently small positive arguments. Particles can occur at a given radius precisely when $y(r)>0$. Their momenta then lie in the open ball $|v|<\sqrt{e^{2y(r)}-1}$. The largest argument sampled there is $1-e^{-y(r)}$. The distribution may be nonsmooth at the boundary of this ball even when both the density and pressure are continuously differentiable.

Let $n_G,\rho_G,p_G$ denote the local particle density, matter energy density and isotropic pressure at a prescribed $y$. On writing $u=\epsv$, angular integration gives, for $y>0$,
\begin{align}
 n_G(y)&=4\pi\int_1^{e^y} u\sqrt{u^2-1}\,G(1-e^{-y}u)\,\dd u,\nonumber\\
 \rho_G(y)&=4\pi\int_1^{e^y} u^2\sqrt{u^2-1}\,G(1-e^{-y}u)\,\dd u,\label{st:moments}\\
 p_G(y)&=\frac{4\pi}{3}\int_1^{e^y}(u^2-1)^{3/2}G(1-e^{-y}u)\,\dd u.\nonumber
\end{align}
All three moments vanish for $y\leqslant0$. The factor $1/3$ comes from averaging the squared radial component of $v$ over the unit sphere. In particular $n_G<\rho_G$ and $0<3p_G<\rho_G$ in matter.

\begin{lemma}[Pressure derivative]\label{st:pressure}
Suppose $G$ is integrable near zero and locally bounded on the occupied positive arguments. For $y>0$ the moments satisfy
\begin{equation}
 p_G'(y)=\rho_G(y)+p_G(y).
 \label{st:pressure-identity}
\end{equation}
\end{lemma}

\begin{proof}
Set $d=1-e^{-y}$ and $D=(1-\eta)^2-e^{-2y}$. The substitution $\eta=1-e^{-y}u$ in \eqref{st:moments} gives
\begin{align*}
 \rho_G(y)&=4\pi e^{4y}\int_0^d (1-\eta)^2\sqrt D\,G(\eta)\,\dd\eta,\\
 p_G(y)&=\frac{4\pi}{3}e^{4y}\int_0^d D^{3/2}G(\eta)\,\dd\eta.
\end{align*}
The pressure kernel and its first $y$-derivative vanish at $\eta=d$. On any compact interval of positive $y$ we may differentiate its zero extension under the integral sign by dominated convergence~\cite[Thms.~2.24 and~2.27]{FollandRA}. This yields
\[
 p_G'=4p_G+4\pi e^{2y}\int_0^d\sqrt D\,G(\eta)\,\dd\eta .
\]
Subtracting the two moment integrals gives the same term,
\[
 \rho_G-3p_G
 =4\pi e^{4y}\int_0^d\bigl((1-\eta)^2-D\bigr)\sqrt D\,G(\eta)\,\dd\eta
 =4\pi e^{2y}\int_0^d\sqrt D\,G(\eta)\,\dd\eta .
\]
It follows that $p_G'=4p_G+(\rho_G-3p_G)=\rho_G+p_G$.
\end{proof}

The behaviour of~$G$ near the cutoff determines how rapidly the moments vanish at the surface. For a fixed profile the same asymptotics describe the central moments as the central potential depth tends to zero.

\begin{lemma}[Moments at a power cutoff]\label{st:cutoff-powers}
Suppose $G(s)=c s^k(1+o(1))$ as $s\downarrow0$, with $c>0$ and $k>-1$. Put $C_k=4\pi\sqrt{2}\,c\int_0^1 z^k(1-z)^{1/2}\,\dd z$. As $y\downarrow0$,
\begin{equation}
 n_G(y)\sim\rho_G(y)\sim C_k y^{k+3/2},\qquad
 p_G(y)\sim\frac{C_k}{k+5/2}y^{k+5/2}.
 \label{st:cutoff-estimates}
\end{equation}
\end{lemma}

\begin{proof}
In the density integral of the preceding proof, substitute $\eta=dz$ and factor
\[
 D=d(1-z)(1-dz+e^{-y}).
\]
In particular the density quotient is
\[
 \frac{\rho_G(y)}{d^{k+3/2}}
 =4\pi e^{4y}\int_0^1 (1-dz)^2(1-dz+e^{-y})^{1/2}
   \frac{G(dz)}{(dz)^k}\,z^k(1-z)^{1/2}\,\dd z .
\]
For $0<z<1$ and sufficiently small $d$, the ratio $G(dz)/(dz)^k$ is bounded by $2c$ and tends to $c$ as $d\downarrow0$. The remaining factor before the weight tends to $\sqrt2$ and stays bounded. Since $k>-1$, integration against $z^k(1-z)^{1/2}$ gives $\rho_G(y)/d^{k+3/2}\to C_k$. Also $d/y\to1$. On the momentum ball we have $1\leqslant u\leqslant e^y$, so $n_G\leqslant\rho_G\leqslant e^y n_G$. Finally the moments tend to zero and \eqref{st:pressure-identity} gives $p_G(y)=e^y\int_0^y e^{-s}\rho_G(s)\,\dd s$. With $s=yt$ this gives
\[
 \frac{p_G(y)}{y^{k+5/2}}
 =\int_0^1 e^{y(1-t)}
       \frac{\rho_G(yt)}{(yt)^{k+3/2}}\,t^{k+3/2}\,\dd t
 \longrightarrow C_k\int_0^1 t^{k+3/2}\,\dd t
 =\frac{C_k}{k+5/2}.\qedhere
\]
\end{proof}

For a simple cutoff with $G(s)/s\to1$ one obtains $C_1=16\pi\sqrt{2}/15$. Thus the density exponent is $5/2$ even though the microscopic law vanishes linearly. The additional $3/2$ comes from the volume of the shrinking momentum ball. In a family where $G$ varies, the dependence of the coefficient and of the error on the family parameter must also be controlled.

\section{The regular centre, the matter surface and the vacuum exterior}
\index{matter surface!vacuum matching}

\label{st:sec:centre}

Let $m$ be the enclosed mass, so that $e^{-2\lambda}=1-2m/r$. With $G$ fixed, write $\rho=\rho_G$ and $p=p_G$ as functions of $y$. The static field equations reduce to
\begin{equation}
 m'=4\pi r^2\rho(y),\qquad
 y'=-\frac{m/r^2+4\pi r p(y)}{1-2m/r},\qquad
 m(0)=0,\quad y(0)=\kappa>0 .
 \label{st:static-system}
\end{equation}
By Lemma~\ref{st:pressure}, the radial pressure gradient is $(\rho+p)y'=-(\rho+p)\mu'$. This is the Tolman--Oppenheimer--Volkoff equation~\cite{OV1939,Tolman1939} with the pressure law supplied by the kinetic ansatz.

\begin{proposition}[The central initial value problem]\label{st:local}
Assume $\rho,p$ are locally Lipschitz on an open interval of positive $y$ containing $\kappa$. Equation~\eqref{st:static-system} has a unique regular solution near $r=0$. If $\rho_c=\rho(\kappa)$ and $p_c=p(\kappa)$, it satisfies
\begin{align}
 m(r)&=\tfrac{4\pi}{3}\rho_c r^3+O(r^5),\nonumber\\
 y(r)&=\kappa-2\pi(\rho_c/3+p_c)r^2+O(r^4).
 \label{st:centre-expansion}
\end{align}
At positive radii it continues uniquely while $y$ stays in the domain of these locally Lipschitz moments and $2m<r$.
\end{proposition}

\begin{proof}
Choose a compact interval $I$ with $\kappa$ in its interior on which both moments are bounded and Lipschitz. For a continuous function $Y$ valued in $I$, set
\[
 m_Y(s)=4\pi\int_0^s t^2\rho(Y(t))\,\dd t,\qquad
 T[Y](r)=\kappa-\int_0^r
 \frac{m_Y(s)/s^2+4\pi s p(Y(s))}{1-2m_Y(s)/s}\,\dd s .
\]
Let $M_\rho,M_p$ bound $|\rho|,|p|$ on $I$, and let $L_\rho,L_p$ be Lipschitz constants there. Put $B=4\pi M_\rho/3$ and $K=B+4\pi M_p$. For $0<s\leqslant h$ one has
\[
 |m_Y(s)|\leqslant Bs^3,\qquad
 \left|m_Y(s)/s^2+4\pi s p(Y(s))\right|\leqslant Ks,\qquad
 1-2m_Y(s)/s\geqslant1-2Bh^2 .
\]
Choose $2Bh^2\leqslant1/2$. Then $|T[Y](r)-\kappa|\leqslant\int_0^r2Ks\,\dd s=Kr^2$. Taking $Kh^2<\operatorname{dist}(\kappa,\partial I)$ ensures that $T$ maps $C([0,h],I)$ into itself.

For $Y_1,Y_2$ in this closed set write $m_i=m_{Y_i}$ and $\Delta=\|Y_1-Y_2\|_\infty$. In the mass equation,
\[
 |m_1(s)-m_2(s)|
 \leqslant 4\pi\int_0^s t^2 L_\rho |Y_1(t)-Y_2(t)|\,\dd t
 \leqslant \tfrac{4\pi}{3}L_\rho s^3\Delta .
\]
For the two integrands of $T$, write $U_i=m_i(s)/s^2+4\pi s p(Y_i(s))$ and $D_i=1-2m_i(s)/s$. Then
\begin{align*}
 |U_1-U_2|
 &\leqslant\frac{|m_1(s)-m_2(s)|}{s^2}
     +4\pi s\,|p(Y_1(s))-p(Y_2(s))|\\
 &\leqslant 4\pi(L_\rho/3+L_p)s\Delta,\\
 |D_1^{-1}-D_2^{-1}|
 &=\frac{2|m_1(s)-m_2(s)|}{s D_1D_2}
 \leqslant \tfrac{32\pi}{3}L_\rho s^2\Delta .
\end{align*}
Split $U_1/D_1-U_2/D_2=(U_1-U_2)/D_1+U_2(D_1^{-1}-D_2^{-1})$. Since $D_1\geqslant1/2$ and $|U_2|\leqslant Ks$, integration gives
\[
 \|T[Y_1]-T[Y_2]\|_\infty
 \leqslant \left[4\pi(L_\rho/3+L_p)h^2
       +\tfrac{8\pi}{3}K L_\rho h^4\right]\Delta .
\]
Decrease $h$ until the bracket is less than one. The contraction principle~\cite[Thm.~2.1]{TeschlODE} now gives a unique $y$ in $C([0,h],I)$. Differentiating its integral equation at $r>0$ recovers \eqref{st:static-system} with $m=m_y$; the integrand is $O(r)$ at the centre. Conversely, integrating both differential equations with their central data gives $y=T[y]$ for every regular solution, after restricting its interval so that $y$ takes values in $I$.

The fixed point gives $y-\kappa=O(r^2)$. Lipschitz continuity now yields $\rho(y)=\rho_c+O(r^2)$ and $p(y)=p_c+O(r^2)$. The remainder in $m$ is $4\pi\int_0^r s^2(\rho(y(s))-\rho_c)\,\dd s=O(r^5)$. Consequently
\[
 y'(r)=-\frac{4\pi(\rho_c/3+p_c)r+O(r^3)}{1+O(r^2)}
      =-4\pi(\rho_c/3+p_c)r+O(r^3).
\]
Integration from $0$ to $r$ gives \eqref{st:centre-expansion}. Away from the centre the right-hand side of \eqref{st:static-system} is locally Lipschitz in $(m,y)$ wherever $2m<r$, which gives the continuation assertion.
\end{proof}

While $y>0$ the mass is increasing and $y$ strictly decreases for $r>0$. We call an equilibrium a \emph{compact star} if the matter has compact support. For a regular compact star, $y$ has a finite first zero~$R$ and $2m(r)<r$ throughout $0<r\leqslant R$. Local uniqueness alone gives no bound for $R$. Rein and Rendall constructed compact stars near the Newtonian limit~\cite[Thm.~3.2]{RR1993Static} and later gave a finite-extension criterion in terms of the behaviour at the cutoff~\cite[Thm.~3.1(b)]{RR2000}. For a fixed profile we use the following global existence theorem of Had\v{z}i\'c, Lin, and Rein~\cite[assumption $(\Phi1)$ and Proposition~3.2(a)]{HLR2021}. Suppose the nonnegative measurable profile $G$ vanishes on $(-\infty,0]$, is locally essentially bounded on~$(0,\infty)$, and obeys
\begin{equation}
 c_-s^k\leqslant G(s)\leqslant c_+s^k
 \quad(0<s<s_0),\qquad -\tfrac{1}{2}<k<\tfrac{3}{2} ,
 \label{st:global-cutoff}
\end{equation}
for some $c_\pm,s_0>0$. For each central value $\kappa>0$ the regular radial construction then gives a global asymptotically flat steady state of finite radius and mass. The moments and metric are classical radial functions. If $G$ lacks pointwise smoothness, its phase density still solves the transport equation along characteristics. The theorem applies to the linear polytrope~$G(s)=s_+$ for every admissible~$\kappa$. Prescribing the particle number poses a further problem, since we can compute~$N$ only after solving the radial equations.

Andr\'easson and Rein~\cite{AR2007struct} described the geometry of the mass--radius curve at high redshift under their assumptions on the isotropic cutoff. The roles of particle rest mass and exterior geometry can also be seen in the numerical study of shell formation by Ben-Dayan et al.~\cite[Sect.~3]{PhotonShells2026}, who considered massless particles with a nonzero cosmological constant.

\begin{proposition}[Surface and normalization of the clock]\label{st:surface}
Suppose \eqref{st:static-system} reaches such a first zero $R$ with $M=m(R)>0$. Assume the moments are continuous at $y=0$ and vanish there. Then the matter surface is transverse and the normalized extension to $r\geqslant R$ is
\begin{equation}
 \begin{alignedat}{2}
 y'(R)&=-\frac{M}{R(R-2M)},\qquad&
 E_0&=\sqrt{1-2M/R},\label{st:surface-data}\\
 m(r)&=M,\qquad& e^{2\mu(r)}&=e^{-2\lambda(r)}=1-2M/r.
 \end{alignedat}
\end{equation}
\end{proposition}

\begin{proof}
At the first zero the pressure vanishes, so the second equation of \eqref{st:static-system} gives the stated negative slope. Continue with $m=M$ and $\mu'=M/[r(r-2M)]$ in the vacuum. Integrating with $\mu(\infty)=0$ gives $\mu(r)=\frac{1}{2}\log(1-2M/r)$. Continuity and $y(R)=0$ require $\log E_0=\mu(R)$. For $r>R$, $\mu$ increases, so $y=\mu(R)-\mu(r)<0$ and the proposed extension indeed carries zero matter. The interior and exterior agree in $m,\mu$ and their first radial derivatives at $R$, by vanishing of $\rho$ and $p$ there. The radial mass equation and the asymptotic normalization determine the extension uniquely.
\end{proof}

We can therefore start the integration at~$y(0)=\kappa$ without specifying~$E_0$. We recover~$E_0$ at the surface and set $\mu=\log E_0-y$ throughout the interior. An additive change in $\mu$ before normalization would multiply every energy, including $E_0$, by the same factor. It would leave $y$ and the occupied momenta unchanged.

\section{Dilation of the energy deficit}
\index{energy deficit!dilation}

\label{st:sec:family}

Fix an amplitude $A_0>0$ and a microscopic law $\Phi$ on $[0,S)$, where $S$ may be infinite. For this construction take $\Phi(0)=0$ and $\Phi$ strictly increasing on the occupied positive arguments. We dilate the dimensionless energy deficit by a factor~$a>0$ and set
\begin{equation}
 G_a(s)=
 \begin{cases}
 A_0\Phi(as),&0<s,\quad as<S,\\
 0,&s\leqslant0 .
 \end{cases}
 \label{st:family}
\end{equation}
Since $y$ decreases from $\kappa$, the largest sampled argument of $\Phi$ is $a(1-e^{-\kappa})$. Thus a law given only in a neighbourhood of the origin suffices wherever
\[
 a(1-e^{-\kappa})<S .
\]
For $(\kappa,a)$ that give a regular compact solution, write $y_{\kappa,a},m_{\kappa,a}$ for the radial fields and $R(\kappa,a),M(\kappa,a),N(\kappa,a)$ for its radius, mass and number. On a fixed-$a$ sequence the central depth varies and the profile~$G_a$ remains fixed. Prescribing $N=N_*$ instead selects a level set in the $(\kappa,a)$ plane. Both constructions use the same radial equations and the same amplitude~$A_0$. In the $(\kappa,a)$ plane their tangents agree at a point of the level set with $N_a\ne0$ precisely when $N_\kappa=0$, by~\eqref{st:graph-slope}.

A parameter variation affects the distribution through~$y$, which depends on the metric and the cutoff. Varying~$a$ also changes the distribution at fixed~$y$. To separate these contributions, fix a phase point in the interior of the occupied region and assume that~$\Phi$ is differentiable at the corresponding argument. For a given star define
\begin{equation}
 q=-\partial_E\bigl[A_0\Phi(a(1-E/E_0))\bigr]
   =\frac{A_0a}{E_0}\Phi'(a\eta).
 \label{st:energy-weight}
\end{equation}
In this derivative $a$ and $E_0$ are held fixed. Along a differentiable family the chain rule at fixed $(x,v)$ gives
\begin{align}
 \partial_\kappa f&=qE\,\partial_\kappa y,\nonumber\\
 \partial_a f&=qE\,\partial_a y+q\,\frac{E_0-E}{a}.
 \label{st:family-responses}
\end{align}
Here $\partial_y\eta=e^{-y}\epsv=E/E_0$, with the variation of $E_0$ already included in $\partial_i y$. When~$\Phi$ has a bounded one-sided derivative at zero, the trace of~$f$ vanishes at the cutoff. The first derivative of the zero extension therefore has no measure supported on the moving boundary. The interior derivative may nevertheless have a nonzero trace there. The weight $q$, in particular, can have a jump at the cutoff of a linear law.

\paragraph{The power law.}
Let $\Phi(s)=s^k$ for $s>0$ with $0<k<3/2$. Now $G_a=A_0a^k G_{\rm ref}$, where $G_{\rm ref}(s)=s_+^k$. In this case varying~$a$ multiplies the whole profile by one constant. Write $\zeta=A_0a^k$. Starting from the reference star at $\kappa$, set
\[
 y_\zeta(r)=y_{\rm ref}(\sqrt\zeta\,r),\qquad
 m_\zeta(r)=\zeta^{-1/2}m_{\rm ref}(\sqrt\zeta\,r).
\]
Put $u=\sqrt\zeta\,r$ and evaluate the reference moments at $y_{\rm ref}(u)$. Since every moment of $G_a$ is $\zeta$ times its reference value at the same $y$,
\begin{align*}
 m_\zeta'(r)&=m_{\rm ref}'(u)=4\pi r^2\zeta\rho_{\rm ref},\\
 y_\zeta'(r)&=-\sqrt\zeta\,\frac{m_{\rm ref}(u)/u^2+4\pi u p_{\rm ref}}{1-2m_{\rm ref}(u)/u}
     =-\frac{m_\zeta(r)/r^2+4\pi r\zeta p_{\rm ref}}{1-2m_\zeta(r)/r}.
\end{align*}
The central depth is unchanged and $R_\zeta=R_{\rm ref}/\sqrt\zeta$, so $M_\zeta=M_{\rm ref}/\sqrt\zeta$. Also $\lambda_\zeta(r)=\lambda_{\rm ref}(u)$ and
\[
 N_\zeta
 =4\pi\int_0^{R_{\rm ref}}
       \frac{u^2\,\dd u}{\zeta^{3/2}}e^{\lambda_{\rm ref}(u)}
           \zeta n_{\rm ref}(y_{\rm ref}(u))
 =\zeta^{-1/2}N_{\rm ref}.
\] Thus $b$ and $2M/R$ depend only on $\kappa$ for this particular law. Every level $N_*>0$ has the explicit graph
\begin{equation}
 a(\kappa)=
 \left(\frac{N_{\rm ref}(\kappa)^2}{A_0N_*^2}\right)^{1/k}.
 \label{st:power-graph}
\end{equation}
A star on the fixed-number graph and one on a fixed-$a$ sequence can thus have the same~$\kappa$ but different masses and radii.

\paragraph{The King law.}
For $\Phi(s)=e^s-1$ on $s\geqslant0$, two dilations with~$a_1\ne a_2$ change the shape of the profile. For small~$s>0$ the ratio of the two profiles is
\[
 \frac{G_{a_2}(s)}{G_{a_1}(s)}
 =\frac{a_2s+a_2^2s^2/2+O(s^3)}{a_1s+a_1^2s^2/2+O(s^3)}
 =\frac{a_2}{a_1}\left(1+\frac{a_2-a_1}{2}s+O(s^2)\right).
\] No common multiplicative factor absorbs this change on an interval of positive length. Each fixed-$a$ King profile satisfies \eqref{st:global-cutoff} with $k=1$ and hence gives compact individual stars. To follow $N=N_*$ one must solve the number equation for $a$ with this change in shape included. Theorem~\ref{fp:main} obtains such a fixed-number graph for the King law and for other analytic simple cutoffs in its stated parameter regime.

\section{Redshift, mass, radius and fractional binding energy}
\index{redshift!central}

\label{st:sec:observables}

Two static observers at~$r_i$ and~$r_j$ measure frequencies of the same radial light signal in the ratio $\nu_i/\nu_j=e^{\mu(r_j)-\mu(r_i)}$. Indeed the Killing energy of the photon is conserved, and a static observer's four-velocity is $e^{-\mu}\partial_t$. For a compact star we compare the frequencies measured at the centre, at the surface and at infinity. The three ratios are
\begin{equation}
 1+z_{cR}=e^\kappa,\qquad
 1+z_{R\infty}=E_0^{-1},\qquad
 1+z_{c\infty}=e^\kappa/E_0 .
 \label{st:redshifts}
\end{equation}
The first compares the centre with the matter surface, the second compares the surface with infinity, and the third compares the centre with infinity. Thus $\kappa$ is exactly the logarithm of $1+z_{cR}$. A plot against $z_{cR}$ preserves the ordering of points by $\kappa$. A plot against $z_{c\infty}$ also involves the changing surface compactness through $E_0=\sqrt{1-2M/R}$. Along any differentiable curve parameterized by $\kappa$ one has $\dd\log(1+z_{c\infty})/\dd\kappa=1-(\dd E_0/\dd\kappa)/E_0$.

The areal radius $R$ gives the surface area $4\pi R^2$, and the ADM mass is the exterior parameter $M$. With unit particle rest mass, the total rest mass equals the particle number $N$. In the static variables of this chapter, their defining integrals read
\begin{align}
 M&=4\pi\int_0^R r^2\rho_{G_a}(y(r))\,\dd r,\nonumber\\
 N&=4\pi\int_0^R r^2 e^{\lambda(r)}n_{G_a}(y(r))\,\dd r,\qquad
 b=1-\frac{M}{N}.
 \label{st:binding}
\end{align}
The proper volume of a radial shell is $4\pi e^\lambda r^2\dd r$. The mass equation absorbs the radial metric factor into the definition of $m$. In particular, the balance~\eqref{geo:eq-binding} of Chapter~\ref{ch:spherical} takes the radial form
\begin{equation}
 N-M=4\pi\int_0^R r^2
 \bigl[(e^\lambda-1)n_{G_a}-(\rho_{G_a}-n_{G_a})\bigr]\,\dd r .
 \label{st:balance}
\end{equation}
The local kinetic energy density~$\rho_{G_a}-n_{G_a}$ lowers the binding energy, whereas the increase in proper volume raises it. Their magnitudes, and hence the fractional binding energy, depend on the whole interior.

When differentiating the observables along a sequence, we must account for the motion of the surface. For example, suppose the moments and their zero extensions are $C^1$ in $(y,a)$ in a neighbourhood of a regular compact solution. Then parameter-dependent solutions of \eqref{st:static-system} are $C^1$ near this star. At the centre one differentiates the integral operator in the proof of Proposition~\ref{st:local}. On a common short interval its derivative in $Y$ has norm less than one. The Banach space implicit function theorem~\cite[Sect.~15.1, Thm.~15.1 and Cor.~15.1]{DeimlingNFA} applied to~$Y-T[Y]=0$ gives differentiable dependence on the parameters near the centre. The theorem on~$C^1$ dependence for ordinary differential equations~\cite[Thm.~2.11]{TeschlODE} extends this conclusion across the reference surface since~$2M<R$. By \eqref{st:surface-data} the implicit function theorem applied to $y(R)=0$ gives, for $i=\kappa,a$,
\[
 R_i=-\frac{\partial_i y(R)}{y'(R)},\qquad
 M_i=\partial_i m(R)+4\pi R^2\rho_{G_a}(0)R_i
     =\partial_i m(R).
\]
Here $\partial_i y$ and $\partial_i m$ are taken at fixed radius. Write $n=n_{G_a}(y(r))$ and let $\partial_i n$ include both the $y$ response and any explicit dependence on $a$, at fixed $r$. Leibniz's rule and $\partial_i\lambda=e^{2\lambda}\partial_i m/r$ give
\[
 N_i=4\pi R^2 e^{\lambda(R)}n_{G_a}(0)R_i
      +4\pi\int_0^R r^2 e^\lambda
           \left(\partial_i n+n\,\frac{e^{2\lambda}}{r}\,\partial_i m\right)\dd r .
\]
The first term vanishes since $n_{G_a}(0)=0$.

Finally consider any regular part of $N=N_*$ on which $N_a\ne0$. Hats denote restriction to the locally unique graph $a=a(\kappa)$. Differentiating the constraint and \eqref{st:binding} gives
\begin{equation}
 a'=-\frac{N_\kappa}{N_a},\qquad
 \widehat M'=\frac{M_\kappa N_a-M_a N_\kappa}{N_a},\qquad
 \widehat b'=-\frac{\widehat M'}{N_*}.
 \label{st:graph-slope}
\end{equation}
A strict binding maximum is a strict mass minimum on this graph.
On a fixed-$a$ curve the derivative of the fractional binding energy with respect to central depth is $(MN_\kappa-NM_\kappa)/N^2$.

\Needspace{15\baselineskip}
\paragraph{Three choices of family.}
On a fixed-$a$ sequence we hold $A_0,\Phi,a$ fixed. With $A_0,\Phi$ fixed, a regular fixed-number graph solves
$N(\kappa,a)=N_*$ and has slope~\eqref{st:graph-slope}. A third family fixes a
profile in the radial action and $\sqrt L$ up to a common dilation
(Chapter~\ref{ch:actions}). It allows anisotropy and variable $N$.

To represent the profile as a superposition of momentum balls, take~$a=1$ and a nondecreasing law with $\Phi(0)=0$. Extend it by
zero to the negative axis and by a constant above the largest sampled
argument. Let $\beta$ be its Stieltjes measure on $[0,1]$, including any
jump at zero. We use the right-continuous representative to define the measure~\cite[Thm.~1.16]{FollandRA}. At continuity points,
$\Phi(\eta)=\int\mathbf1_{\eta>\xi}\,\dd\beta(\xi)$. Each threshold fills a
momentum ball of radius $u_\xi=\sqrt{[(1-\xi)^2e^{2y}-1]_+}$.
Tonelli's theorem~\cite[Thm.~2.37]{FollandRA} gives~$n=(4\pi A_0/3)\int u_\xi^3\,\dd\beta(\xi)$.
Chapter~\ref{ch:early} exploits these layers.

\chapter[Conserved Quantities and the Choice of a Sequence]{Conserved Quantities\\and the Choice of a Sequence}
\label{ch:conservation}

Two stars can have the same particle number and very different distributions of angular momentum. Even within a fixed range of angular momenta, the phase density can take different values in the two stars. Spherical collisionless evolution preserves the joint distribution of phase density and angular momentum. A curve of equilibria on which the particle number is constant may therefore have a tangent that the dynamics cannot produce. We derive the conservation laws, examine the freedom left by the number constraint, and then compute the first variation along curves with a common microscopic law and a fixed amplitude.

\section{Angular Casimirs and the proper volume measure}
\index{Casimir functional!spherical conservation}\index{angular Casimir!definition}

\label{co:casimirs}

Use the units and Schwarzschild coordinates of Chapter~\ref{ch:spherical}. At $r=|x|>0$ write $w=x\cdot v/r$, $L=|x\times v|^2$ and $\epsv=\sqrt{1+|v|^2}$. Here $v$ is the momentum in a spatial orthonormal frame. For a regular spherically symmetric Vlasov distribution $f$ put
\begin{equation}
 n=\int f\,dv,\qquad
 \rho=\int\epsv f\,dv,\qquad
 p=\int\frac{w^2}{\epsv} f\,dv .
 \label{co:moments}
\end{equation}
We work with asymptotically flat configurations, regular at the centre, with compact matter support. In transport identities we assume sufficient regularity and bounded support on each time interval under consideration to justify the flux integrations. In first variations we state separately which phase coordinates are held fixed.

For test functions depending only on the phase density, the conserved integral below reduces to the relativistic Casimir in~\cite[Eq.~(4.2)]{HLR2021}. Spherical symmetry permits the additional dependence on~$L$ because each particle retains its angular momentum. Throughout this book, \emph{angular Casimirs} are the invariants~\eqref{co:angular} of the spherically symmetric flow, with test functions allowed to depend on the squared angular momentum~$L$.

\begin{proposition}[Angular Casimirs]
\label{co:transport}
Let $\chi(u,L)$ be continuously differentiable, with $\chi(0,L)=0$ and bounded first derivatives on the occupied ranges. Along a spherical Einstein--Vlasov evolution the quantity
\begin{equation}
 \mathcal C_\chi[f]=\iint e^{\lambda(t,|x|)}
                   \chi\bigl(f(t,x,v),|x\times v|^2\bigr)\,dx\,dv
 \label{co:angular}
\end{equation}
is constant. In particular, the choice $\chi(u,L)=u$ gives the particle number $N$.
\end{proposition}

\begin{proof}
Write $e_r=x/r$, $\pi_\parallel=\pi\cdot e_r$ and $\pi_\perp=\pi-\pi_\parallel e_r$ for the coordinate components of the canonical spatial covector. The conversion from orthonormal momentum gives
\[
 \pi=v+(e^\lambda-1)w e_r,\qquad
 \pi_\parallel=e^\lambda w,\qquad |\pi_\perp|^2=|v|^2-w^2 .
\]
Indeed the radial unit covector for the spatial metric is $e^\lambda dr$, and the tangential metric is the Euclidean one on the sphere of areal radius $r$. At each fixed $x$ the momentum Jacobian is $e^\lambda$, while $|x\times\pi|^2=L$. Hence $dx\,d\pi=e^\lambda dx\,dv$.

In canonical coordinates the future unit mass shell gives the time Hamiltonian
\[
 \mathscr H(t,x,\pi)
 =e^{\mu(t,r)}
       \sqrt{1+|\pi_\perp|^2+e^{-2\lambda(t,r)}\pi_\parallel^2}.
\]
Its Hamiltonian vector field has zero divergence in $(x,\pi)$ at every $t$. Rotational invariance gives $\{L,\mathscr H\}=0$, where the bracket here is canonical in $(x,\pi)$. If $F(t,x,\pi)=f(t,x,v(t,x,\pi))$, the Vlasov equation is $\partial_t F+\{F,\mathscr H\}=0$. With $Z=(\nabla_\pi\mathscr H,-\nabla_x\mathscr H)$, the chain and product rules give
\begin{align*}
 \partial_t\chi(F,L)+\operatorname{div}_{x,\pi}\!\big(\chi(F,L)Z\big)
 &=\chi_u\big(\partial_t F+\{F,\mathscr H\}\big)
       +\chi_L\{L,\mathscr H\}=0 .
\end{align*}
Integration in $x,\pi$ kills the divergence because $\chi(0,L)=0$ and $F$ is compactly supported. The momentum Jacobian now gives~\eqref{co:angular}.
\end{proof}

The radial conservation law makes the role of proper volume explicit. A characteristic has $\dot r=e^{\mu-\lambda}w/\epsv$. Integrating the canonical transport equation over a spatial ball and using its boundary flux gives, for $r>0$,
\[
 \partial_t\!\left(r^2 e^\lambda\int\chi(f,L)\,dv\right)
 +\partial_r\!\left(r^2 e^\mu\int \frac{w}{\epsv}\chi(f,L)\,dv\right)=0 .
\]
The factor $4\pi$ from the spatial angles cancels between the two terms. Taking $\chi(u,L)=u\psi(L)$ measures the particle number with an angular-momentum weight $\psi$. Allowing a general dependence on $u$ also detects rearrangements that change the occupied density values at the same $L$.

We next compare neighbouring initial data on a fixed Schwarzschild time slice. Let $g$ denote the derivative of $f$ at fixed $(x,v)$ along a differentiable family satisfying the radial mass constraint. Write
\begin{equation}
 m_g(r)=\iint_{|x|<r}\epsv g(x,v)\,dx\,dv,\qquad
 \delta\lambda_g(r)=e^{2\lambda(r)}\,\frac{m_g(r)}{r} .
 \label{co:metric}
\end{equation}
The second formula follows by differentiating $e^{-2\lambda}=1-2m/r$. The ADM mass $M=m(\infty)$ has derivative $DM[g]=\iint\epsv g\,dx\,dv$. For the other invariants the derivative also involves $\delta\lambda_g$.

\begin{lemma}[Variation in orthonormal momentum]
\label{co:variation}
Let $R$ enclose the spatial support of the background. For differentiable data for which the following integrals can be differentiated under the integral sign,
\begin{align}
 D\mathcal C_\chi[g]
   &=\iint\bigl(e^\lambda\chi_u(f,L)+\epsv V_\chi(r)\bigr)g\,dx\,dv,
        \label{co:gradient}\\
 V_\chi(r)
   &=4\pi\int_r^R s e^{3\lambda(s)}
               \int\chi(f(s,v),L)\,dv\,ds,\quad 0\leqslant r\leqslant R .
        \label{co:potential}
\end{align}
Here $L$ in the inner integral is evaluated at radius $s$, and $V_\chi=0$ for $r\geqslant R$. We write $V_N$ for the potential with $\chi(u,L)=u$.
\end{lemma}

\begin{proof}
Differentiating $e^\lambda\chi(f,L)$ gives its direct term $e^\lambda\chi_u(f,L)g$ and its volume term $e^\lambda\chi(f,L)\delta\lambda_g$. Angular integration in $x$ turns the integral of the second term into
\[
 4\pi\int_0^R s e^{3\lambda(s)}
               \left(\int\chi(f(s,v),L)\,dv\right)m_g(s)\,ds .
\]
Insert the integral over $|x|<s$ from~\eqref{co:metric}. Writing $n_\chi(s)=\int\chi(f(s,v),L)\,dv$ and reversing the order gives
\[
 \iint_{|x|<R}\epsv g(x,v)
      \left(4\pi\int_{|x|}^R s e^{3\lambda(s)} n_\chi(s)\,ds\right)dx\,dv
 =\iint \epsv V_\chi(|x|)\,g(x,v)\,dx\,dv .\qedhere
\]
\end{proof}

For example, $DN[g]=\iint(e^\lambda+\epsv V_N)g\,dx\,dv$. Particles added near the centre contribute to the proper-volume variation at every larger occupied radius. This accounts for the upper limit in~\eqref{co:potential}. At a compact isotropic equilibrium with $q=-\partial_E f>0$ on the occupied set $\Omega$, the natural kinetic norm is
\[
 \|g\|_X^2=\iint_\Omega e^\lambda |g|^2/q\,dx\,dv .
\]
For $D_\chi=e^\lambda\chi_u(f,L)+\epsv V_\chi$, weighted Cauchy--Schwarz gives
\[
 |D\mathcal C_\chi[g]|
 \leqslant\left(\iint_\Omega q e^{-\lambda}|D_\chi|^2\,dx\,dv\right)^{1/2}\|g\|_X .
\]
The coefficient $D_\chi$ is bounded on the compact background, so the integral is finite whenever $q$ is integrable there. This applies in particular to the simple cutoffs of Theorem~\ref{fp:main}. In this space perturbations are extended by zero off $\Omega$.

\section{Amplitude scaling and number normalization}
\index{amplitude scaling}

\label{co:scaling}

Amplitude scaling acts on the spacetime solution as well as on the initial distribution. Its effect on mass and particle number explains why the value of~$N$ alone leaves the microscopic law undetermined~\cite[Sect.~2.3]{GSRbinding2021}.

\begin{proposition}[Amplitude scaling]
\label{co:homology}
Let $\zeta>0$ and $s=\sqrt\zeta$. A spherical solution gives another solution by
\begin{align}
 f^\zeta(t,x,v)&=\zeta f(st,sx,v),\nonumber\\
 \mu^\zeta(t,r)&=\mu(st,sr),\qquad
 \lambda^\zeta(t,r)=\lambda(st,sr).
 \label{co:dynamical-scaling}
\end{align}
At corresponding times the two solutions satisfy
\begin{equation}
 m^\zeta(t,r)=s^{-1}m(st,sr),\qquad
 M^\zeta=s^{-1}M,\quad N^\zeta=s^{-1}N,\quad R^\zeta=s^{-1}R ,
 \label{co:global-scaling}
\end{equation}
where $R$ is the outer support radius. For a compact isotropic cutoff star of Chapter~\ref{ch:steady} with $y(R)=0$, the central parameter $\kappa$, the cutoff energy $E_0$, the surface compactness $2M/R$ and the fractional binding energy $b=1-M/N$ are invariant.
\end{proposition}

\begin{proof}
Set $r'=sr$ and $t'=st$. The matter moments $n,\rho,p$ and the radial energy flux $j=\int wf\,dv$ are all multiplied by $s^2$ at $(t',r')$. Integrating the density in the mass constraint gives $m^\zeta(t,r)=s^{-1}m(t',r')$, so that $2m^\zeta/r=2m(t',r')/r'$. The equation for $\mu_r$ is preserved because both its derivative and the expression $e^{2\lambda}(m/r^2+4\pi rp)$ acquire a factor $s$. The equation $\lambda_t=-4\pi r e^{\lambda+\mu}j$ scales by the same factor. Each term on the left of~\eqref{geo:eq-angular} acquires the factor $s^2$, as does the tangential pressure. The central and asymptotic normalizations are preserved. In $(x,v)$ the spatial streaming velocity depends on the metric values and $v$, and the radial force is proportional to $\lambda_t w+e^{\mu-\lambda}\mu_r\epsv$. In the notation of~\eqref{geo:eq-vector}, $X^\zeta=X(st,sx,v)$ and $V^\zeta=sV(st,sx,v)$. Hence
\[
 (\partial_t+X^\zeta\!\cdot\nabla_x+V^\zeta\!\cdot\nabla_v)f^\zeta(t,x,v)
 =s\zeta\,\big[(\partial_t+X\!\cdot\nabla_x+V\!\cdot\nabla_v)f\big](st,sx,v)=0 .
\]
This proves~\eqref{co:dynamical-scaling}.

In $N^\zeta$ the phase density contributes $\zeta$ and $dx$ contributes $s^{-3}$. The support scales in $x$ alone. For the indicated isotropic star, matching at its cutoff surface gives $E_0=\sqrt{1-2M/R}$ and $\kappa=\log E_0-\mu(0)$. The transformation laws for $M,N,R,\mu$ give the stated invariances.
\end{proof}

Consider a sequence of stars with~$N(\tau)>0$. If we rescale each star by~\eqref{co:dynamical-scaling} with the factor
\begin{equation}
 \zeta(\tau)=\bigl(N(\tau)/N_*\bigr)^2 ,
 \label{co:normalizing-factor}
\end{equation}
then the rescaled sequence satisfies~$N=N_*$ and has the same binding curve~$b(\tau)$. To compare the linearized evolutions, we must also account for the change of time scale. For a perturbation $g$ set $T_\zeta g(x,v)=\zeta g(sx,v)$. Differentiating the scaling relation conjugates the two linearized evolutions, with~$st$ as the time variable in the original system. The weights at corresponding equilibria satisfy~$q^\zeta(x,v)=\zeta q(sx,v)$, whence
\[
 \|T_\zeta g\|_{X^\zeta}^2=s^{-1}\|g\|_X^2 .
\]
For the correction in~\eqref{fp:transport} the radial pressure and radial energy flux of $T_\zeta g$ are $\zeta p_g(sr)$ and $\zeta j_g(sr)$. With~$r'=sr$, the combination of pressure and energy flux in the correction transforms as
\[
 r q^\zeta\!\left(wp_{T_\zeta g}-\frac{w^2}{\epsv}j_{T_\zeta g}\right)
 =s\zeta\,r' q(sx,v)\!\left(wp_g(r')-\frac{w^2}{\epsv}j_g(r')\right).
\] The streaming bracket obeys
$\{T_\zeta g,E^\zeta\}(x,v)=s\zeta\{g,E\}(sx,v)$ by the chain rule in $x$. The same change of variables in the weak bracket, with inverse scaling $1/\zeta$, takes the maximal domains onto one another. Thus
\[
 \Bop^\zeta T_\zeta=sT_\zeta\Bop
 \qquad\text{and}\qquad
 T_\zeta\overline{\Ran\Bop}^{\,X}=\overline{\Ran\Bop^\zeta}^{\,X^\zeta}.
\]
For the gravitational integral in~\eqref{var:energy-form},
\begin{align*}
 m^\zeta_{T_\zeta g}(r)&=s^{-1}m_g(sr),\qquad
 c_{\rm grav}^\zeta(r)=s^2 c_{\rm grav}(sr),\\
 \int_0^\infty c_{\rm grav}^\zeta |m^\zeta_{T_\zeta g}|^2\,dr
   &=s^{-1}\int_0^\infty c_{\rm grav}|m_g|^2\,dr .
\end{align*}
Here the radial change of variable also covers the exterior. Together with the kinetic norm identity this gives $Q^\zeta[T_\zeta g]=s^{-1}Q[g]$. By polarization the constrained bilinear form scales by the same positive factor, so its negative index is unchanged. The time rescaling and the common norm factor give the same uniform-in-time operator bound at corresponding stars.

The full angular Casimir has a different scaling law. Under $x'=sx$, the squared angular momentum at~$(x,v)$ is~$s^{-2}|x'\times v|^2$. Relabelling the integration variables gives
\begin{equation}
 \mathcal C_\chi[f^\zeta]
  =s^{-3}\iint e^\lambda\chi\bigl(\zeta f,s^{-2}L\bigr)\,dx\,dv .
 \label{co:casimir-scaling}
\end{equation}
For $\chi=u^2$ the multiplier is $s$, whereas for $\chi=Lu$ it is $s^{-3}$. If every star in the initial sequence has the same outer coefficient $A_0$, the normalized stars have outer coefficients $\zeta(\tau)A_0$. In particular $A_0N^2$ is constant on each scaling orbit. If $N$ varies on the reference sequence, constructing a fixed-number graph while keeping $A_0$ fixed calls for another adjustable parameter in the distribution law.

\section{The first law for a fixed Casimir functional}
\index{first law!fixed Casimir functional}

\label{co:functional}

Consider the isotropic stars of Chapter~\ref{ch:steady}. Fix $\Phi(0)=0$ and $A_0>0$. Assume that $\Phi$ is continuous at zero, $C^1$ and strictly increasing with $\Phi'>0$ on the positive occupied arguments. For each star let $E=e^\mu\epsv$, let $E_0$ denote its cutoff energy and take $T>0$. The distribution is
\begin{equation}
 f=F(E)=
 \begin{cases}
  A_0\Phi\bigl((E_0-E)/T\bigr),&E<E_0,\\
  0,&E\geqslant E_0 .
 \end{cases}
 \qquad a=\frac{E_0}{T},\qquad \eta=1-\frac{E}{E_0}.
 \label{co:energy-family}
\end{equation}
Thus the occupied argument of $\Phi$ is $a\eta$. The parameters $E_0$ and $T$ are constant in a given equilibrium and can change between equilibria. The scale $T$ has energy units. For the classical relativistic King law it equals the redshifted energy parameter when the local particle energy and the local cutoff are both converted to energy at infinity.

The energy--Casimir construction uses the inverse of the equilibrium law~\cite[p.~535, Eqs.~(2.17)--(2.20)]{HR2013}. To keep track of the two multipliers~$E_0$ and~$T$ along the sequence, we separate the linear particle-number term. The fixed data~$\Phi,A_0$ determine a density on the occupied value range by
\begin{equation}
 C_{A_0}(u)=A_0\int_0^{u/A_0}\Phi^{-1}(z)\,dz,\qquad
 \mathcal C_{A_0}[f]=\iint e^{\lambda[f]} C_{A_0}(f)\,dx\,dv .
 \label{co:fixed-density}
\end{equation}
Here $\lambda[f]$ is given by the radial mass constraint, and $\Phi^{-1}(0)=0$. The integrand $C_{A_0}$ is strictly convex and $C_{A_0}'(u)=\Phi^{-1}(u/A_0)$. Its derivative at the equilibrium therefore satisfies
\begin{equation}
 T C_{A_0}'(F(E))=E_0-E,\qquad E<E_0 .
 \label{co:cutoff-identity}
\end{equation}
For every star in~\eqref{co:energy-family} we use the same functional~\eqref{co:fixed-density}. Its value is conserved in time but may vary from one equilibrium to the next. Its derivative along a differentiable sequence enters the first law below. Keeping the functional fixed in this way implements Ipser's variational prescription for one species~\cite{Ipser80}.

\begin{proposition}[First law at a fixed microscopic law and amplitude]
\label{co:first-law}
Let $f$ be a regular compact isotropic equilibrium of~\eqref{co:energy-family}, with a Schwarzschild exterior and time normalized at infinity. On spherical first variations supported in $\Omega=\{E<E_0\}$,
\begin{equation}
 DM[g]=E_0 DN[g]-T D\mathcal C_{A_0}[g] .
 \label{co:first-law-eq}
\end{equation}
The identity holds for integrable perturbations for which the first variations of Lemma~\ref{co:variation} exist, and by continuity in $X$ whenever those variations are continuous there. In particular it applies to the tangent of a differentiable sequence of such equilibria with fixed $\Phi,A_0$ and a moving zero-trace cutoff, provided the moments differentiate under the integral sign.
\end{proposition}

\begin{proof}
Set $C=C_{A_0}$ and $n_C(r)=\int C(f(r,v))\,dv$. First we compute $n_C$ in terms of the three densities in~\eqref{co:moments}. On occupied energies put
\[
 h(E)=T C(F(E))-(E_0-E)F(E).
\]
On differentiating,
\[
 h'(E)=\big[T C'(F(E))-(E_0-E)\big]F'(E)+F(E)=F(E),
 \qquad h(E_0)=0 .
\] Extend $h$ by zero for $E\geqslant E_0$. At fixed $r$, hold the two tangential momentum components fixed and integrate by parts in $w$. Since $\partial_w E=e^\mu w/\epsv$ and $h$ vanishes at the cutoff, this yields
\[
 \int h(E)\,dv=-\int w\,\partial_w h(E)\,dv=-e^\mu p .
\]
The identity uses only the integral primitive $h(E)=-\int_E^{E_0}F(z)\,dz$ on the occupied energy interval, so no derivative across the boundary is required. Since $\int E f\,dv=e^\mu\rho$ we obtain
\begin{equation}
 T n_C=E_0 n-e^\mu(\rho+p).
 \label{co:pressure}
\end{equation}

Next insert~\eqref{co:pressure} into~\eqref{co:potential}, writing $V_C$ for the potential defined by the density $C$. The static field equations give
\[
 (e^{\mu+\lambda})'=4\pi r e^{\mu+3\lambda}(\rho+p).
\]
The Schwarzschild matching value is $e^{\mu(R)+\lambda(R)}=1$. In the potential difference the integrand is
$4\pi s e^{3\lambda}(Tn_C-E_0n)=-4\pi s e^{\mu+3\lambda}(\rho+p)=-(e^{\mu+\lambda})'$.
Integrating from $r$ to $R$ gives
\begin{equation}
 T V_C(r)-E_0 V_N(r)=e^{\mu(r)+\lambda(r)}-1 .
 \label{co:volume-cancel}
\end{equation}
The matching condition incorporates the normalization of time at infinity.

Finally~\eqref{co:cutoff-identity} gives $e^\lambda(T C'(f)-E_0)=-e^\lambda E$ throughout $\Omega$. Combining the direct and volume terms in~\eqref{co:gradient}, the coefficient of $g$ in $T D\mathcal C_{A_0}-E_0DN$ is
\[
 -e^\lambda E+\epsv(e^{\mu+\lambda}-1)=-\epsv .
\]
Integration proves~\eqref{co:first-law-eq}. For a moving cutoff, differentiation of $F(E)\mathbf{1}_{E<E_0}$ has boundary coefficient $F(E_0)=0$ with the occupied trace understood. Its tangent is therefore carried by $\overline\Omega$ with no surface term. The cutoff surface has phase volume zero for a regular compact star, so the same computation applies to that tangent.
\end{proof}

To see the dependence on the microscopic law explicitly, consider first $\Phi(z)=z^k$, $k>0$, on a regular compact star. On $\Omega$ one has
\begin{equation}
 C_{A_0}(u)=\frac{k A_0}{k+1}
                \left(\frac{u}{A_0}\right)^{1+1/k},\qquad
 q=\frac{k A_0 a^k}{E_0}\eta^{k-1},\qquad
 \frac{f}{q}=\frac{E_0-E}{k}.
 \label{co:polytrope-density}
\end{equation}
For the classical King law $\Phi(z)=e^z-1$ the corresponding formulas are
\begin{equation}
 C_{A_0}(u)=(A_0+u)\log(1+u/A_0)-u,\qquad
 q=\frac{a A_0}{E_0}e^{a\eta},\qquad
 \frac{f}{q}=\frac{E_0}{a}(1-e^{-a\eta}).
 \label{co:king-density}
\end{equation}
For a power law, dilating the argument of the profile multiplies the coefficient of~$\eta^k$ by~$a^k$. For the King law, varying~$a$ changes the shape of the profile on the occupied interval even after we factor out the amplitude~$A_0$. This difference matters when we differentiate along a level set of the particle number.

\section{Derivatives of the binding fraction at fixed particle number}
\index{binding energy!derivative at fixed particle number}

\label{co:number-level}

Let $M(\kappa,a)$ and $N(\kappa,a)>0$ be the mass and number of a $C^1$ sheet of compact regular stars~\eqref{co:energy-family} with fixed $\Phi,A_0$. Every partial derivative below includes the induced changes of the metric and of $E_0$. At a point with $N=N_*>0$ and $N_a\ne0$, the implicit function theorem~\cite[Thm.~9.28]{RudinPMA} gives a local graph~$a=a(\kappa)$. For a quantity $P$ write $\widehat P(\kappa)=P(\kappa,a(\kappa))$. Introduce the oriented Jacobian of mass and number,
\[
 J=M_\kappa N_a-M_a N_\kappa .
\]

\begin{proposition}[Derivatives at fixed particle number]
\label{co:level-derivative}
On the graph just defined,
\begin{align}
 a'&=-\frac{N_\kappa}{N_a},\qquad
 \widehat M'=\frac{J}{N_a},\qquad
 \widehat b'=-\frac{J}{N_*N_a},
 \label{co:jacobian}\\[2pt]
 \widehat b'&=\frac{T}{N_*}\frac{d}{d\kappa}
                   \mathcal C_{A_0}[f_{\kappa,a(\kappa)}] .
 \label{co:casimir-slope}
\end{align}
Thus the stationary points of $\widehat b$, $\widehat M$ and the distinguished Casimir value coincide on this graph. A strict local maximum of $\widehat b$ is a strict local minimum of $\widehat M$.
\end{proposition}

\begin{proof}
Along the graph $0=N_\kappa+N_a a'$. Substitution of $a'=-N_\kappa/N_a$ into the mass derivative gives
\[
 N_a\widehat M'=N_a(M_\kappa+M_a a')
 =N_aM_\kappa-M_aN_\kappa=J,\qquad
 N_*\widehat b'=-\widehat M' .
\] Apply~\eqref{co:first-law-eq} at the current star to the tangent of the graph. Its number derivative is zero, so $\widehat M'=-T\,d\mathcal C_{A_0}/d\kappa$. This proves~\eqref{co:casimir-slope}. The coefficients $E_0,T$ in the first law are evaluated at this star. Their derivatives do not enter the evaluation of a first variation. The assertions about stationary points and extrema follow from $T>0$ and the exact affine relation between $\widehat b$ and $\widehat M$.
\end{proof}

The derivative along a curve of constant $a$ has a different expression. Substitution of $M=N(1-b)$ in the Jacobian gives
\begin{equation}
 J=N\bigl(N_\kappa b_a-N_a b_\kappa\bigr),\qquad
 \widehat b'=b_\kappa-\frac{N_\kappa}{N_a}b_a .
 \label{co:fixed-a-derivative}
\end{equation}
For a pure power of exponent $k>0$, the fixed-number graph on a regular branch of compactly supported stars is given by~\eqref{st:power-graph}. At fixed $\kappa$ we have $N\propto a^{-k/2}$ and $b$ is independent of $a$. Thus $N_a=-kN/(2a)$ and $b_a=0$, so
\[
 J=\frac{kN^2}{2a}\, b_\kappa,\qquad \widehat b'=b_\kappa .
\]
Thus for a power law the Jacobian vanishes precisely at a stationary point of the binding curve at fixed~$a$.
For the King law the change in shape in~\eqref{co:king-density} requires us to evaluate the correction to the derivative of~$b$ at fixed~$a$ in~\eqref{co:fixed-a-derivative} from the response of the star. Chapter~\ref{fp:chapter} relates $J$ to the determinant of two such static responses.

At a stationary point we must distinguish the two scalar constraints from dynamical accessibility. In the kinetic space $X$, the mass and number constraints define
\[
 V=\ker DM\cap\ker DN .
\]
The first variation at fixed $\Phi,A_0$ implies $D\mathcal C_{A_0}|_V=0$. Let $t=\partial_\kappa f$, $t_a=\partial_a f$ in fixed physical phase coordinates. At a zero of $J$ on the graph, $u=t+a't_a$ belongs to $V$ by~\eqref{co:jacobian}. Thus stationarity of the mass and particle number already implies stationarity of the distinguished Casimir.

Dynamical accessibility requires further information. In the closed spherical linearization the accessible space is $H=\overline{\Ran\Bop}^{\,X}$, where $\Bop$ is the transport operator with the metric correction of~\eqref{fp:transport}. The angular Casimir gradients annihilate this range, and so do the mass and number gradients, as proved in \eqref{var:physical-constraints} and Sect.~\ref{lin:accessible-section} on the domain specified in Proposition~\ref{ops:core}. In particular
\[
 H\subset V,\qquad D\mathcal C_\chi[g]=0\quad(g\in H)
\]
for every admissible smooth test function $\chi(u,L)$ for which $D\mathcal C_\chi$ is continuous on~$X$. A single such test with $D\mathcal C_\chi[u]\ne0$ suffices to exclude $u$ from $H$. In the analytic simple-cutoff setting, Lemma~\ref{resp:detect} supplies precisely such a test for every nonzero vector in $\operatorname{span}(t,t_a)$. The first-peak proof uses this extra constraint when the quadratic form on $V$ acquires a radical. Equations~\eqref{co:jacobian} and~\eqref{co:casimir-slope} locate a stationary point on the chosen sequence. Controlling the linearized dynamics there requires the estimate on $H$ in Theorem~\ref{fp:main}.

In the next chapter we compute the second variation of mass along particle rearrangements, keeping track of the changes in proper volume and the motion of the boundary of the support.

\section{What changes when the speed of light changes?}\label{speed:scaling}
\index{speed of light!similarity}
We restore $c>0$ temporarily and keep $G=m_0=1$. A change of units takes a given solution and each of its linearized modes to a solution and a mode at a different speed of light. We compare this scaling with the requirement that the physical distribution in orbital actions remain fixed as~$c$ varies.

Following the parametrization in~\cite[Sect.~2]{HR2013}, write~$\gamma=c^{-2}$ and use the metric
$-c^2 e^{2\mu}\dd t^2+e^{2\lambda}\dd r^2+r^2\dd\omega^2$.
With $v$ the orthonormal momentum per unit rest mass, set
\[
 \epsilon_c=(1+\gamma |v|^2)^{1/2},\quad
 (\rho,j,p_r,p_T)=\int
 \left(\epsilon_c,w,\frac{w^2}{\epsilon_c},
                   \frac{L}{2r^2\epsilon_c}\right) f\,\dd v .
\]
Here $p_T$ is one tangential component. The mass and number are measured in units of rest mass. In a static field $E=e^\mu\epsilon_c$ is the energy divided by $c^2$. The equations in these variables are
\begin{equation}\label{speed:field}
 \begin{aligned}
  m_r&=4\pi r^2\rho,\qquad e^{-2\lambda}=1-2\gamma m/r,
  \qquad \lambda_t=-4\pi\gamma r e^{\mu+\lambda}j,\\
  \mu_r&=\gamma e^{2\lambda}(m/r^2+4\pi\gamma r p_r),\\
  0&=f_t+e^{\mu-\lambda}\frac{w}{\epsilon_c}f_r+
  \left[e^{\mu-\lambda}\left(\frac{L}{r^3\epsilon_c}
  -\frac{\mu_r\epsilon_c}{\gamma}\right)-\lambda_t w\right]f_w .
 \end{aligned}
\end{equation}

\begin{proposition}[Similarity for different values of the speed of light]\label{speed:finite}
Let $\ell,h>0$. At corresponding arguments put
\begin{alignat*}{2}
 \widetilde c&=hc,\qquad&
 (\widetilde t,\widetilde x,\widetilde v)&=(\ell t/h,\ell x,hv),\\
 \widetilde f&=f/(\ell^2h),\qquad&
 (\widetilde\mu,\widetilde\lambda)&=(\mu,\lambda).
\end{alignat*}
This is an invertible transformation of the field and transport equations. On static solutions it gives
\begin{equation}\label{speed:units}
 (\widetilde M,\widetilde N)=\ell h^2(M,N),\qquad
 \widetilde b=b,\qquad
 (\widetilde{\mathcal I},\sqrt{\widetilde L})
     =\ell h\,(\mathcal I,\sqrt L),
\end{equation}
where $\mathcal I=(2\pi)^{-1}\oint e^\lambda w\,\dd r$ along a bound orbit of the reduced radial motion. The redshifts are unchanged. In the corresponding radial linearized spaces the growth exponent $\sigma$ becomes $h\sigma/\ell$ with its multiplicity preserved.
\end{proposition}

\begin{proof}
The particle factor $\epsilon_c$ stays fixed. Integration in momentum space multiplies $\rho,j,p_r$ by $h^2/\ell^2,h^3/\ell^2,h^4/\ell^2$, respectively. Thus $\widetilde m=\ell h^2m$, and $\gamma m/r$ is unchanged. Both sides of the lapse equation scale by $\ell^{-1}$ and both sides of the $\lambda_t$ equation by $h/\ell$. Each transport term scales by $\ell^{-3}$. The proper volume in phase space acquires the factor $\ell^3h^3$, and the canonical one-form $e^\lambda w\,\dd r$ acquires the factor $\ell h$. These observations give~\eqref{speed:units}.

The same substitution on perturbations intertwines the linearized equations, including the constraints. Dilation carries smooth interior tests to smooth interior tests. Since $\widetilde E=E$ and $\widetilde q=q/(\ell^2h)$ at corresponding points, the squared kinetic norm acquires the factor $\ell h^2$. Thus the substitution and its inverse extend to the graph closures. The time change gives the stated exponent, and the invertible map preserves the dimensions of generalized eigenspaces.
\end{proof}

\begin{center}\small
\begin{tabular}{@{}lcccc@{}}
\toprule
Quantity held fixed & $\ell$ & factor on $f$ & on $M,N$ & on $\mathcal I,\sqrt L$\\
\midrule
Phase density at matched points & $h^{-1/2}$ & $1$ & $h^{3/2}$ & $h^{1/2}$\\
Particle number & $h^{-2}$ & $h^3$ & $1$ & $h^{-1}$\\
$\mathcal I$ and $\sqrt L$ & $h^{-1}$ & $h$ & $h$ & $1$\\
\bottomrule
\end{tabular}
\end{center}

If we use the same pair~$(\ell,h)$ for every member of a family, each nondegenerate mass extremum occurs at the same value of the original parameter and retains its type. In particular the first row transports a fixed energy profile $A_0\Phi(1-E/E_0)$ at the same $\kappa$. Measured in the dimensional potential depth~$c^2\kappa$, a threshold for instability occurs at~$c^2\kappa_*$ and can therefore move beyond any fixed range of depths as~$c$ increases. To keep both the physical action profile and its scale fixed, we must satisfy the first and last rows simultaneously. This is possible only at~$h=1$. In Sect.~\ref{speed:action}, we study the problem of fixing the physical distribution in action space. We return to $c=1$ until explicitly stated otherwise.

\part[Variations and Radial Linear Stability]{Variations and\\Radial Linear Stability}
\chapter{Lagrangian Variations and the Energy Form}
\label{ch:variations}

The ADM mass is linear in the distribution when the momentum components in the local orthonormal frame are held fixed. How, then, can its second derivative along a rearrangement of the particles have either sign? Moving particles changes the enclosed mass and hence the proper volume used to count them. Even the constraint of fixed particle number is therefore nonlinear in these coordinates. Along a curve preserving particle number and all the angular Casimirs, the second derivative of the distribution need not vanish.

We compute the tangent to a curve of rearrangements in two coordinate systems. In canonical momentum coordinates the rearrangement preserves the phase volume, making the Casimir constraints explicit. In orthonormal momentum coordinates the mass constraint gives the variation of the radial metric directly. Combining the two descriptions at a static isotropic star yields the quadratic form used in the first-peak theorem. Its gravitational integral extends into the vacuum. We then determine what it means for a variation to be neutral when the form is tested only against perturbations preserving the specified quantities.

\section{Lagrangian perturbations and the variation of the metric}
\index{Lagrangian perturbation}\index{canonical radial momentum}

\label{var:lagrangian}

A displacement of a particle changes its radial position and momentum. It also changes the field with respect to which the momentum is measured. To separate the two effects, consider a family $f_s$ of spherical configurations on a single time slice. The parameter $s$ varies the initial data. The radial Einstein constraints determine $\lambda_s$ and $\mu_s$ with a regular centre and $\mu_s(\infty)=0$. Unsubscripted quantities denote values at $s=0$. We assume compact phase support, a uniform positive lower bound on $1-2m_s/r$, and sufficient differentiability for the first variations below. For a continuous piecewise smooth energy cutoff, derivatives of the distribution may be taken almost everywhere whenever the differentiated moments are integrable and differentiation under the integral is justified.

The radial momentum $w$ is measured by the normal observer. The corresponding canonical momentum is $P=e^{\lambda_s(r)}w$. At each $s$ the same distribution has the two coordinate descriptions
\begin{equation*}
 I_s(r,w,L)=(r,e^{\lambda_s(r)}w,L),\qquad
 \mathfrak f_s(r,P,L)=f_s(r,e^{-\lambda_s(r)}P,L)\,.
\end{equation*}
By~\eqref{geo:eq-spherical-volume}, the proper phase volume in these variables is $4\pi^2 e^{\lambda_s}\,dr\,dw\,dL=4\pi^2\,dr\,dP\,dL$. Both descriptions are Eulerian. To obtain the corresponding Lagrangian description we also specify the displacement of each particle.

Write $g=\partial_s f_s|_0$ at fixed $(r,w,L)$, $k=\partial_s\mathfrak f_s|_0$ at fixed $(r,P,L)$, and $\nu=\partial_s\lambda_s|_0$ at fixed $r$. Pull a canonical function $k$ back to the reference orthonormal variables by $k^\sharp=k\circ I_0$. Differentiating the expression for $\mathfrak f_s$ at fixed $P$ gives
\begin{equation}
 k^\sharp=g-w\,\partial_w f\,\nu\,.
 \label{var:pullback}
\end{equation}
The sign comes from $\partial_s(e^{-\lambda_s}P)|_0=-w\nu$. Thus at fixed~$w$ the canonical momentum varies at the rate~$P\nu$.

We can express the metric variations at any fixed radius directly in terms of~$g$. Let $p_g=\int w^2g/\epsv\,dv$. Differentiating~\eqref{geo:eq-constraints} with $\epsv=\sqrt{1+w^2+L/r^2}$ held fixed in the matter integrals gives
\begin{alignat}{2}
 m_g(r)&=4\pi\int_0^r u^2\int\epsv\,g\,dv\,du,&\qquad
 \nu(r)&=\frac{e^{2\lambda(r)}}{r}\,m_g(r)\,, \label{var:metric-at-radius}\\
 (\delta\mu)'&=2\mu'\nu+e^{2\lambda}\bigl(m_g/r^2+4\pi r p_g\bigr),
 &\qquad \delta\mu(\infty)&=0\,. \label{var:lapse-at-radius}
\end{alignat}
In the first integral the moments are evaluated at $u$. The second line follows by writing $\mu'=e^{2\lambda}(m/r^2+4\pi r p)$ before differentiation. Thus the radial metric responds to the enclosed change of mass, whereas the time normalization fixes the additive constant in the lapse variation.

To follow the matter, use its original orthonormal coordinates $(r,w,L)$ as labels and let $T_s=(R_s,W_s,L)$ give their new positions, with $T_0$ the identity. Put $\xi=\partial_s R_s|_0$, $\upsilon=\partial_s W_s|_0$. For a quantity evaluated on the moving label write $\Delta$ for the derivative at zero. The chain rule yields
\begin{equation}
 \Delta f=g+\xi f_r+\upsilon f_w,\qquad
 \Delta\lambda=\nu+\lambda'\xi\,.
 \label{var:fixed-label}
\end{equation}
The second expression can depend on the momentum of the label through $\xi$, even though $\nu$ is a radial field. A displacement preserves the value of the distribution on each label and the proper phase volume precisely when
\begin{equation}
 f_s\circ T_s=f,\qquad
 e^{\lambda_s(R_s)}\det D_{r,w}(R_s,W_s)=e^{\lambda(r)}\,,
 \label{var:label-measure}
\end{equation}
with the determinant taken at fixed $L$. At first order they give $g=-\xi f_r-\upsilon f_w$ and $\xi_r+\upsilon_w+\lambda'\xi+\nu=0$. To satisfy both conditions for every small $s$, we first move the particles in canonical momentum and then solve for the metric of the displaced matter.

Choose a smooth spherically symmetric generating function $G(r,P,L)$ with compact support away from the centre. At each $L$ let $S_s$ be the flow of $(G_P,-G_r)$ in the $(r,P)$ plane, and put $\mathfrak f_s=\mathfrak f_0\circ S_s^{-1}$. This vector field has zero divergence, hence $S_s$ preserves $dr\,dP$. To reconstruct the metric from these canonical data, write $\alpha_s=1-2m_s/r$. Changing variables in the first equation of~\eqref{geo:eq-constraints} gives the initial value problem
\begin{equation}
 m_s'(r)=4\pi^2\int_{\mathbb R}\int_0^\infty
   \sqrt{\alpha_s}\sqrt{1+\alpha_s P^2+L/r^2}\,
   \mathfrak f_s(r,P,L)\,dL\,dP,\qquad m_s(0)=0\,.
 \label{var:canonical-mass}
\end{equation}
Choose $r_0>0$ below the radial support of $G$ and $r_1$ beyond both the matter and the support of $G$. Set $m_s=m$ on $[0,r_0]$, where $S_s$ is the identity. Let $d=\inf_{r>0}(1-2m(r)/r)>0$. On $[r_0,r_1]$ and for $|m_s-m|\leqslant r_0d/4$ we have $\alpha_s\geqslant d/2$. The kernel in~\eqref{var:canonical-mass} and its mass derivative are then bounded on the common compact momentum support. Subtract the two mass equations and apply Gronwall's inequality~\cite[Lemma~2.7]{TeschlODE} up to the first exit from this strip. With a constant independent of small $s$ this gives
\[
 \sup_{r_0\leqslant u\leqslant r}|m_s(u)-m(u)|
 \leqslant C\int_{r_0}^{r}\!\int
       |\mathfrak f_s-\mathfrak f_0|\,dP\,dL\,du .
\]
The right side tends to zero uniformly by continuity of the rearrangement in $L^1$ (approximate the data by continuous functions and use $\det D S_s=1$). Thus there is no exit, and the unique solution extends to $r_1$. Beyond $r_1$ the mass is constant and $\alpha_s$ stays positive.

Set $\lambda_s=-\tfrac{1}{2}\log\alpha_s$ and $f_s=\mathfrak f_s\circ I_s$. The remaining radial constraint determines $\mu_s$ by integration from infinity. The map $T_s=I_s^{-1}\circ S_s\circ I_0$ satisfies~\eqref{var:label-measure}. Indeed $f_s\circ T_s=\mathfrak f_s\circ S_s\circ I_0=\mathfrak f_0\circ I_0=f$. At fixed $L$ the three Jacobians give
\[
 \det D T_s=e^{-\lambda_s(R_s)}\,\det D S_s\,e^{\lambda(r)}
           =e^{\lambda(r)-\lambda_s(R_s)} .
\] The family thus preserves every angular Casimir in~\eqref{co:angular} throughout the interval on which the rearrangement is defined.

\begin{proposition}[The tangent generated by a canonical displacement]
\label{var:generated-tangent}
Let $f=F(E)$ be a regular compact isotropic equilibrium, where $E=e^\mu\epsv$. We use the regularity assumptions above, in particular continuity across the cutoff. For the displacement generated by $G$ set $\zeta=G\circ I_0$ and use the bracket $\{u,v\}_{r,w}=u_rv_w-u_wv_r$ at fixed $L$. Its orthonormal tangent and radial metric response are
\begin{align}
 g&=F'(E)\left(e^{-\lambda}\{\zeta,E\}_{r,w}
                  +e^\mu\frac{w^2}{\epsv}\nu\right), \label{var:generated-g}\\
 \nu(r)&=4\pi r e^{\lambda+\mu}\int F'(E)\,\zeta w\,dv\,. \label{var:generated-nu}
\end{align}
The first formula holds almost everywhere on the occupied region, with $g=0$ almost everywhere in the vacuum.
\end{proposition}

\begin{proof}
Differentiate $T_s=I_s^{-1}\circ S_s\circ I_0$. The radial displacement is $\xi=e^{-\lambda}\zeta_w$. Differentiating $W_s=e^{-\lambda_s(R_s)}(P\circ S_s\circ I_0)$, where $P$ is the canonical momentum coordinate, gives $\upsilon=-e^{-\lambda}\zeta_r-w\nu$. The term $-\lambda' w\xi$ from the moving radius combines with $-e^{-\lambda}G_r\circ I_0$ to give $-e^{-\lambda}\zeta_r$. Substitution into~\eqref{var:fixed-label} with $\Delta f=0$ yields
\begin{equation*}
 g=e^{-\lambda}\{\zeta,f\}_{r,w}+w f_w\nu\,.
\end{equation*}
Using $f_w=F'(E)e^\mu w/\epsv$ proves~\eqref{var:generated-g}.

To solve for $\nu$, put $D(r)=4\pi^2 e^\mu\int F'(E)\zeta w\,dw\,dL$. All the following momentum integrals range over $w\in\mathbb R$ and $L\geqslant0$. The product rule gives
\begin{equation*}
 \epsv\{\zeta,f\}_{r,w}
  =\partial_r(\epsv\zeta f_w)-\partial_w(\epsv\zeta f_r)
       +\zeta\bigl((\partial_w\epsv) f_r-(\partial_r\epsv)f_w\bigr).
\end{equation*}
At fixed $L$ one has $f_r=F'(E)e^\mu(\mu'\epsv+\partial_r\epsv)$ and $f_w=F'(E)e^\mu w/\epsv$. Hence
\[
 (\partial_w\epsv)f_r-(\partial_r\epsv)f_w
 =F'(E)e^\mu\left[\frac{w}{\epsv}(\mu'\epsv+\partial_r\epsv)
                       -(\partial_r\epsv)\frac{w}{\epsv}\right]
 =F'(E)e^\mu\mu'w.
\]
The $r$ derivative integrates to $D'$ and the $w$ derivative has zero boundary trace, giving $4\pi^2\int\epsv\{\zeta,f\}_{r,w}\,dw\,dL=D'+\mu'D$. For the term multiplying $\nu$, integration by parts yields
\[
 4\pi^2\int\epsv w f_w\,dw\,dL
 =-4\pi^2\int\left(\epsv+\frac{w^2}{\epsv}\right) f\,dw\,dL
 =-4\pi r^2(\rho+p).
\] For piecewise smooth cutoffs the product rule is read in distributions, where the mixed derivatives of $f$ commute. Continuity and compact support of $f$ justify the second integration by parts. Inserting these identities in the radial equation for $m_g$ and using~\eqref{geo:eq-lapse} gives
\begin{equation*}
 m_g'+(\lambda'+\mu')m_g=e^{-\lambda}(D'+\mu'D)\,.
\end{equation*}
Both $m_g$ and $D$ vanish near the centre. Multiplication by $e^{\lambda+\mu}$ and integration give $m_g=e^{-\lambda}D$. Equation~\eqref{var:metric-at-radius} and the momentum measure~\eqref{geo:eq-spherical-volume} now give~\eqref{var:generated-nu}.
\end{proof}

Equations~\eqref{var:generated-g} and~\eqref{var:generated-nu} give the generator and metric formulas of~\cite[Sect.~4.1, Eqs.~(4.5)--(4.6)]{HLR2021}. They describe tangents of the exact spherical rearrangements constructed above. The linear evolution will use the Hilbert space $H=\overline{\operatorname{Ran}\mathcal B}^{\,X}$ specified by the closed transport operator~\eqref{fp:transport}. The range and its closure require the operator domain and the kinetic norm in addition to the geometric construction.

\section{First variations of mass, number and angular Casimirs}
\index{Casimir functional!first variation}

\label{var:first-variations}

Kandrup and Morrison~\cite[Eqs.~(2.24) and~(4.19)]{KandrupMorrison1993}
identified the particle energy as the ADM mass gradient in canonical coordinates and showed that this gradient pairs to zero with a canonical displacement at equilibrium. For the corresponding calculation in a
general ADM splitting see Kandrup and O'Neill~\cite[Eqs.~(3.10)--(3.12)]{KandrupONeill1994}.

In canonical radial momentum coordinates the phase volume is fixed. The metric variation therefore drops out of the Casimir integrals and enters the expression for the variation of the ADM mass. We compute both variations along the same differentiable path of spherical data. With $g,k$ as in~\eqref{var:pullback}, write the particle energy in canonical coordinates as
\[
 \mathfrak E(r,P,L)=e^{\mu(r)}\sqrt{1+e^{-2\lambda(r)}P^2+L/r^2}.
\]

\begin{proposition}[Mass and Casimir gradients in canonical momentum]
\label{var:canonical-gradients}
Consider regular, compactly supported data with $2m(r)<r$ for $r>0$ and $\mu(\infty)=0$. Let a differentiable path satisfy the radial field constraints. Assume its moments differentiate under the integral sign and all boundary terms vanish in the integrations by parts in momentum space below. Set $d\Gamma_{\rm c}=4\pi^2\,dr\,dP\,dL$. Then
\begin{align}
 DM[g]&=\iint \epsv g\,dx\,dv=\int \mathfrak E k\,d\Gamma_{\rm c},
          \label{var:mass-gradient-identity}\\
 D\mathcal C_\chi[g]&=\int\chi_u(\mathfrak f,L)k\,d\Gamma_{\rm c},
 \qquad DN[g]=\int k\,d\Gamma_{\rm c}.
          \label{var:canonical-casimir}
\end{align}
Here $\chi(0,L)=0$ and $\chi$ has bounded continuous first derivatives on the ranges in question.
\end{proposition}

\begin{proof}
At fixed $(r,P,L)$ write $\alpha=1-2m/r$ and $\mathfrak e=\sqrt{1+\alpha P^2+L/r^2}$. The mass derivative of the kernel in~\eqref{var:canonical-mass} is
\[
 \partial_m(\sqrt{\alpha}\,\mathfrak e)
 =-\frac{1}{r}\left(\frac{\mathfrak e}{\sqrt{\alpha}}
                       +\frac{\sqrt{\alpha}P^2}{\mathfrak e}\right).
\]
In the same variables the two source moments are
\[
 \rho=\frac{\pi\sqrt{\alpha}}{r^2}\int\mathfrak e\,\mathfrak f\,dP\,dL,
 \qquad
 p=\frac{\pi\alpha^{3/2}}{r^2}\int\frac{P^2}{\mathfrak e}\,\mathfrak f\,dP\,dL .
\]
Thus the kernel derivative contributes $-4\pi r e^{2\lambda}(\rho+p)m_g$ to $m_g'$. In the term containing $k$ change back to $w=\sqrt{\alpha}P$, so $k^\sharp(r,w,L)=k(r,e^{\lambda(r)}w,L)$. By~\eqref{geo:eq-lapse} the resulting equation is
\begin{equation}
 m_g'+(\lambda'+\mu')m_g=4\pi r^2\int\epsv k^\sharp\,dv,
 \qquad \lambda'+\mu'=4\pi r e^{2\lambda}(\rho+p).
 \label{var:canonical-mass-ode}
\end{equation}
Multiply by $e^{\lambda+\mu}$ and integrate from the centre to infinity. The boundary values are $m_g(0)=0$ and $e^{\lambda+\mu}(\infty)=1$. Using $dP=e^\lambda dw$ at fixed $r,L$ gives
\[
 DM[g]=4\pi\int_0^\infty r^2 e^{\lambda+\mu}\!\int\epsv k^\sharp\,dv\,dr
       =4\pi^2\int e^\mu\epsv\, k(r,P,L)\,dr\,dP\,dL
       =\int\mathfrak E k\,d\Gamma_{\rm c}.
\]
The factor $e^\mu$ in the canonical gradient comes from the integrating factor for the metric response. The argument uses only the radial constraints on the reference slice and the normalization at infinity.

The angular Casimir is $\int\chi(\mathfrak f,L)\,d\Gamma_{\rm c}$, so its derivative is~\eqref{var:canonical-casimir}, including the case $\chi(u,L)=u$. To see explicitly where the volume derivative of Chapter~\ref{ch:conservation} has gone, substitute $k^\sharp=g-\nu w f_w$ into this formula. The second term contains $-w\partial_w\chi(f,L)$, whose integral in momentum space is $\int\chi(f,L)\,dv$. Thus the same derivative in orthonormal momentum is
\[
 D\mathcal C_\chi[g]=\iint e^\lambda
       \bigl(\chi_u(f,L)g+\chi(f,L)\nu\bigr)\,dx\,dv .
\]
Eliminating $\nu$ gives precisely the potential $V_\chi$ of~\eqref{co:potential}.
\end{proof}

To apply these identities to a material comparison, let $F_s$ be the value of the distribution on a label $\alpha$ and let $\sigma_s\,d\alpha$ be the pullback of $d\Gamma_{\rm c}$ to a fixed label domain. Assume the material maps keep the angular momentum $L=\ell$ of each label fixed. Differentiating both the density and the volume element along the path gives
\[
 \frac{d}{ds}\mathcal C_\chi[f_s]\Big|_{s=0}
 =\int\!\left(\chi_u(F_0,\ell)\dot F_0\,\sigma_0
               +\chi(F_0,\ell)\dot\sigma_0\right)d\alpha .
\]
A rearrangement that preserves both $F_0$ and $\sigma_0\,d\alpha$ preserves every angular Casimir exactly, including $N$. Its ADM mass has the separate first variation~\eqref{var:mass-gradient-identity}.

For the regular path generated in Sect.~\ref{var:lagrangian} by a smooth $G$ supported in the interior of the reduced phase space, the tangent to this canonical rearrangement is $k=\{G,\mathfrak f\}_{r,P}$. Here $\{A,B\}_{r,P}=A_rB_P-A_PB_r$ at fixed $L$. Integration by parts yields
\begin{equation}
 DM[g]=\int \mathfrak E\{G,\mathfrak f\}_{r,P}\,d\Gamma_{\rm c}
       =\int G\{\mathfrak f,\mathfrak E\}_{r,P}\,d\Gamma_{\rm c}.
 \label{var:canonical-stationarity}
\end{equation}
The right-hand side vanishes at a static isotropic star $\mathfrak f=F(\mathfrak E)$. More generally, mass stationarity for every compactly supported generating function is equivalent to $\{\mathfrak f,\mathfrak E\}_{r,P}=0$ in the sense of distributions in the interior. For an arbitrary exact material rearrangement through a fixed-law equilibrium of Chapter~\ref{ch:conservation}, the first law~\eqref{co:first-law-eq} gives the same mass stationarity whenever the tangent lies in its stated domain. Both $DN$ and $D\mathcal C_{A_0}$ vanish along that path. In Sect.~\ref{var:sec-hessian}, we compute the second derivative along such paths under the differentiability assumptions stated there.

We shall also need first variations on the closed subspace~$H$ of dynamically accessible perturbations. At a regular compact isotropic star, take the weighted space $X$ and the maximal-domain skew-adjoint realization of $\Bop$ in~\eqref{fp:space} and~\eqref{fp:transport}. Under the hypotheses of the first-peak theorem, the gradients in~\eqref{co:gradient} are continuous on $X$. In this realization one has
\begin{equation}
 H=\overline{\Ran\Bop}^{\,X}
   =(\ker\Bop)^{\perp_X}
   \ \subset\ \ker DM\ \cap\Bigl(\bigcap_\chi\ker D\mathcal C_\chi\Bigr) ,
 \label{var:physical-constraints}
\end{equation}
where~$\chi(u,L)$ runs over the smooth test functions in Proposition~\ref{co:transport}. In particular $DN$ vanishes on $H$.

In Sect.~\ref{lin:transport-section} and Appendix~\ref{app:operators}, we justify the skew-adjoint realization used here. To prove the inclusion it suffices to put the gradients in $\ker\Bop$. The $X$-gradient of $\mathcal C_\chi$ is $qK_\chi$, where $q=-\partial_E f$ and
\[
 K_\chi=\chi_u(f,L)+\epsv e^{-\lambda}V_\chi,\qquad
 V_\chi'=-4\pi r e^{3\lambda}n_\chi,\qquad n_\chi=\int\chi(f,L)\,dv .
\]
Its first summand is constant along the background characteristics. Using $f_w=-q e^\mu w/\epsv$ and integrating in $w$ at fixed $r,L$ gives the two moments
\begin{align*}
 e^\mu\int q\chi_u\,w^2/\epsv\,dv
  &=-\int w\,\partial_w\chi(f,L)\,dv=\int\chi(f,L)\,dv=n_\chi,\\
 e^\mu\int qw^2\,dv
  &=-\int w\epsv f_w\,dv=\int(\epsv+w^2/\epsv)f\,dv=\rho+p .
\end{align*} The radial current of $qK_\chi$ vanishes by parity. Substitution of these identities into~\eqref{fp:transport} gives
\[
 \frac{\Bop(qK_\chi)}{q}
 =e^{\mu-2\lambda}w\left[
   \bigl(\mu'+\lambda'-4\pi r e^{2\lambda}(\rho+p)\bigr)V_\chi
    -V_\chi'-4\pi r e^{3\lambda}n_\chi\right]=0 .
\]
For the mass gradient $q\epsv e^{-\lambda}$ the same calculation uses $V=1$ and $n_\chi=0$ with the first summand of $K_\chi$ omitted. Both $q$ and $\chi_u(f,L)$ are invariant along characteristics. The remaining radial derivatives are bounded on the compact occupied region, including at the regular centre. Since $\int_\Omega q\,dx\,dv<\infty$ for these stars, multiplication by $q$ puts the resulting derivatives in $X$. Thus both gradients belong to the maximal weak domain. Skew-adjointness identifies the closure of the range with the orthogonal complement of the kernel in~\eqref{var:physical-constraints}. The vanishing differentials provide necessary conditions for accessibility. Membership in $H$ is determined by the full kernel of $\Bop$.

\section{The second variation and the exterior vacuum region}
\index{quadratic energy!contribution from the exterior vacuum}

\label{var:sec-hessian}

The radial mass constraint is linear in the distribution when the orthonormal momentum $v$ is held fixed. The proper volume $e^{\lambda[f]}dx$ depends nonlinearly on it. Differentiating this volume twice gives a field contribution to the energy even at a star whose matter has compact support.

Fix a regular compact isotropic star $f=F(E)$ of radius $R$ and mass $M$, with $2m(r)<r$ and $\mu(\infty)=0$. Use the microscopic law and amplitude of~\eqref{co:energy-family}. On $\Omega=\{E<E_0\}$ assume $F$ is continuously differentiable with $q=-F'(E)>0$, and assume $F$ is continuous with value zero at the cutoff. Write $C=C_{A_0}$ and freeze the two numbers $T=E_0/a$ and $E_0$ at this star. Put $\Psi(u)=T C(u)-E_0u$. For a nearby distribution $\tilde f$ define
\begin{equation}
 \mathcal F[\tilde f]
 = M[\tilde f]+T\mathcal C_{A_0}[\tilde f]-E_0N[\tilde f]
 = M[\tilde f]+\iint e^{\lambda[\tilde f]} \Psi(\tilde f)\,dx\,dv\,.
 \label{var:augmented-energy}
\end{equation}
The first law~\eqref{co:first-law-eq} gives $D\mathcal F[f][g]=0$ for perturbations supported in $\Omega$. We compute the mixed derivative along $f+s g+t h$, initially for smooth spherical $g,h$ compactly supported in $\Omega$. On their combined support $f$ has a strictly positive lower bound. For small $s,t$ the distribution therefore stays nonnegative and within the range of the microscopic law, assumed defined on a neighbourhood of its positive sampled values. The bound $2m/r<1$ persists because the background is regular, with compact matter, and the smooth variations of $m/r$ are uniformly bounded. These test directions allow ordinary two-sided differentiation without differentiating the moving boundary of the support.

\Needspace{9\baselineskip}
\begin{proposition}[Energy Hessian]\label{var:hessian}
On these test directions the mixed derivative of~\eqref{var:augmented-energy} is
\begin{align}
 Q[g,h]&=\iint_{\Omega}\frac{e^\lambda}{q}\,gh\,dx\,dv
       -\int_0^\infty c_{\rm grav}(r)\,m_g(r)m_h(r)\,dr,
       \label{var:energy-form}\\
 c_{\rm grav}(r)&=\frac{e^{\mu+3\lambda}(1+2r\mu')}{r^2},
 \qquad m_g(r)=\iint_{|x|<r}\epsv g\,dx\,dv .\nonumber
\end{align}
The contribution of $r\geqslant R$ to $Q[g,h]$ is
\begin{equation}
 -\frac{DM[g]\,DM[h]}{R-2M}.
 \label{var:exterior-pairing}
\end{equation}
\end{proposition}

\begin{proof}
Differentiate $T C'(F(E))=E_0-E$ once in $E$. With $q=-F'$ this gives the two pointwise identities
\[
 \Psi'(f)=-E,\qquad \Psi''(f)=1/q \qquad\text{on }\Omega .
\]
The corresponding undifferentiated moment, computed in the proof of Proposition~\ref{co:first-law}, is $\int \Psi(f)\,dv=-e^\mu(\rho+p)$. The pressure in this identity accounts for part of the gravitational coefficient.

The enclosed mass of $f+s g+t h$ is $m+s m_g+t m_h$. Differentiating $e^\lambda=(1-2m/r)^{-1/2}$ at $s=t=0$ gives
\begin{equation}
 \partial_s e^\lambda=e^\lambda\delta\lambda_g,\qquad
 \partial_t\partial_s e^\lambda=3e^\lambda\delta\lambda_g\delta\lambda_h,
 \qquad \delta\lambda_g=\frac{e^{2\lambda}m_g}{r}.
 \label{var:second-volume}
\end{equation}
The mixed derivative of $M$ vanishes. The product rule in~\eqref{var:augmented-energy} gives the complete integrand, evaluated at $s=t=0$,
\begin{align*}
 \partial_t\partial_s(e^{\lambda[f+sg+th]}\Psi(f+sg+th))
 &= e^\lambda\big[gh/q-E(g\,\delta\lambda_h+h\,\delta\lambda_g)\\
 &\qquad\quad{}+3\Psi(f)\delta\lambda_g\delta\lambda_h\big].
\end{align*}
The integral of $e^\lambda gh/q$ is the kinetic pairing. For the remaining two terms set
\[
 U=m_g m_h,\qquad W=\frac{e^{\mu+3\lambda}}{r}.
\]
Using $m_g'=4\pi r^2\int\epsv g\,dv$ and the moment of $\Psi(f)$ above, the sum of the last two terms is
\begin{equation}
 -\int_0^\infty W U'\,dr
 -12\pi\int_0^\infty e^{\mu+5\lambda}(\rho+p)U\,dr .
 \label{var:field-before-parts}
\end{equation}
In this expression $U'=0$ and $\rho+p=0$ in the exterior.

At the regular centre $U=O(r^6)$ and $W=O(r^{-1})$. At infinity $U$ is constant and $W=O(r^{-1})$. The product $WU$ is continuous across $R$. Integration by parts on the entire half-line thus replaces $-WU'$ by $W'U$ in the integral. From~\eqref{geo:eq-lapse}, $\mu'+\lambda'=4\pi r e^{2\lambda}(\rho+p)$. The resulting coefficient reduces to
\begin{align*}
 W'-12\pi e^{\mu+5\lambda}(\rho+p)
 &=\frac{e^{\mu+3\lambda}}{r}
       \left(\mu'+3\lambda'-\frac{1}{r}-3(\mu'+\lambda')\right)\\
 &=-\frac{e^{\mu+3\lambda}(1+2r\mu')}{r^2}.
\end{align*}
This proves~\eqref{var:energy-form}. For $r\geqslant R$ we have $W=(r-2M)^{-1}$ and $c_{\rm grav}=-W'=(r-2M)^{-2}$. Since $m_g=DM[g]$ and $m_h=DM[h]$ there, the exterior term is
\[
 -DM[g]\,DM[h]\int_R^\infty\frac{dr}{(r-2M)^2}
 =-\frac{DM[g]\,DM[h]}{R-2M}.\qedhere
\]
\end{proof}

Integrating~\eqref{var:field-before-parts} only as far as $R$ leaves the boundary term $-W(R)m_g(R)m_h(R)$, exactly the exterior pairing. It vanishes if either argument preserves total mass to first order. A spherical perturbation with nonzero mass variation changes the metric at every exterior radius. This accounts for the upper limit in~\eqref{fp:quadratic}. Our convention is $Q[g]=Q[g,g]$, the second derivative itself. The coefficient of $s^2$ in $\mathcal F[f+s g]$ is $Q[g]/2$. Substituting $\delta\lambda_g$ from~\eqref{var:second-volume} in the diagonal field term gives its familiar form $-\int_0^\infty e^{\mu-\lambda}(1+2r\mu')(\delta\lambda_g)^2\,dr$~\cite[Eq.~(4.7)]{HLR2021}.

\paragraph{Mass along an exact rearrangement.}
For a variation that adds particles in the vacuum, the occupied first law alone does not determine the first derivative. The calculation of~\eqref{co:volume-cancel} gives the full coefficient of a variation $k$ in $D\mathcal F[f]$. It is $e^{\mu+\lambda}\epsv+e^\lambda\Psi'(f)$, with $\Psi'(0+)=-E_0$. Thus the one-sided first variation for admissible additions satisfies
\begin{equation}
 D\mathcal F[f][k]
 =\iint_{\{E\geqslant E_0\}} e^\lambda(E-E_0) k\,dx\,dv.
 \label{var:vacuum-gradient}
\end{equation}
This coefficient is continuous across the cutoff and vanishes there. In particular it also annihilates a finite measure supported on the cutoff hypersurface.

Now let $f_s$ be an exact spherical rearrangement through $f$, as in Sect.~\ref{var:lagrangian}. Write $g=\dot f_0$, $z=\ddot f_0$ at fixed orthonormal momentum and $\nu=e^{2\lambda}m_g/r$. For smooth data the mass constraint gives $\ddot m_0=m_z$ and hence
\[
 \ddot\lambda_0=\frac{e^{2\lambda}m_z}{r}+2\nu^2,\qquad
 \left.\partial_s^2 e^{\lambda_s}\right|_0
    =e^\lambda\left(\frac{e^{2\lambda}m_z}{r}+3\nu^2\right).
\]
Here the subscript $0$ denotes evaluation at $s=0$. In particular the part of the volume acceleration linear in $z$ is exactly the first volume variation in direction $z$. The same distinction holds on a moving label. Indeed set $J_s=\det D_{r,w}(R_s,W_s)$ and $\Lambda_s=\lambda_s(R_s)$. Twice differentiating $J_s=e^{\lambda-\Lambda_s}$ gives
\[
 \ddot J_0=(\nu+\lambda'\xi)^2-\ddot\Lambda_0,\qquad
 \ddot\Lambda_0=\ddot\lambda_0+2\nu'\xi+\lambda''\xi^2+\lambda'\ddot R_0 .
\]
Thus the acceleration of the label enters the second constraint even when its distribution value is fixed.

Set $\mathcal C_\Psi=T\mathcal C_{A_0}-E_0N$. By the change of variables~\eqref{var:label-measure}, $\mathcal C_\Psi[f_s]$ is constant. In its second derivative the terms independent of $z$ are precisely the product-rule terms of Proposition~\ref{var:hessian}, since the mass is linear. The remaining terms are
\[
 D\mathcal C_\Psi[f][z]
   =\iint e^\lambda\left(\Psi'(f)z+\Psi(f)\frac{e^{2\lambda}m_z}{r}\right)dx\,dv .
\]
Consequently $0=Q[g]+D\mathcal C_\Psi[f][z]$. Adding $DM[z]$ to both sides gives
\begin{equation}
 \left.\frac{d^2}{ds^2}M[f_s]\right|_0
 =\left.\frac{d^2}{ds^2}\mathcal F[f_s]\right|_0
 =Q[g]+D\mathcal F[f]\bigl[\left.\partial_s^2 f_s\right|_0\bigr].
 \label{var:curve-hessian}
\end{equation}
For a smooth rearrangement of compactly supported smooth data, with the preceding moment differentiations justified, the acceleration vanishes on the open set $E>E_0$. Indeed each point of that set, traced back by the displacement for sufficiently small $s$, remains in the vacuum. The acceleration term in~\eqref{var:curve-hessian} therefore vanishes by~\eqref{var:vacuum-gradient}. If $F'$ tends to zero at the cutoff, one may differentiate the composite on the occupied side using $(\Psi\circ F)'(E)=-E F'(E)$. For a smooth zero extension of $F$ this identity extends across the edge and avoids evaluating $\Psi''(0)$.

The same conclusion holds for a smoothly moving boundary at which the profile has a simple zero. To see the boundary term, write the displaced distribution locally as $F_{\rm in}(b_s)\mathbf 1_{b_s<E_0}$, where $b_s$ is the background energy composed with the inverse displacement and $b_0=E$. Take $F_{\rm in}$ twice continuously differentiable up to the surface from below with $F_{\rm in}(E_0)=0$ and $F_{\rm in}'(E_0)<0$. Then $\Psi''(0+)=1/|F_{\rm in}'(E_0)|$ is finite, so $\Psi$ admits a local $C^2$ extension through zero. Write $\dot b,\ddot b$ for the two parameter derivatives at $s=0$. Differentiating the indicator gives $-\dot b\,\delta(E-E_0)$, whose coefficient in $\dot f_0$ is $F_{\rm in}(E_0)=0$. A second differentiation gives
\begin{align*}
 \dot f_0&=\mathbf 1_{E<E_0} F_{\rm in}'(E)\dot b,\\
 \ddot f_0&=\mathbf 1_{E<E_0}
       \big[F_{\rm in}''(E)\dot b^2+F_{\rm in}'(E)\ddot b\big]
       -F_{\rm in}'(E_0)\dot b^2\,\delta(E-E_0).
\end{align*}
Here $\delta(E-E_0)$ acts by surface measure divided by $|\nabla_{x,v}E|$. The level is regular because $\partial_v E\ne0$ for $v\ne0$, and at $v=0$ on the level one has $r=R$ and $\mu'(R)>0$. The chain rule on each side gives the bulk term $\Psi''(f)g^2$. The sole surface term in $\partial_s^2\Psi(f_s)|_0$ is $\Psi'(0+)$ times the surface measure in $\partial_s^2f_s|_0$. When the mass and volume derivatives are included as in~\eqref{var:curve-hessian}, the full coefficient of the latter measure is zero on the level. The regular part of the acceleration is supported in $\overline\Omega$ and has zero pairing as well. Consequently the second mass derivative along these curves, which preserve all the functionals in~\eqref{co:angular} exactly, is $Q[g]$. The exact constraint through second order was essential. Knowing only $DN[g]=0$ leaves $DM[z]$ undetermined.

For a power cutoff with exponent between zero and one, even the first derivative of the profile is unbounded at the edge. A direct second differentiation of the transported distribution would introduce a stronger singularity. The next argument avoids it by subtracting a transported energy from the mass gradient before taking the second derivative.

\begin{theorem}[A second variation with only one profile derivative]
\label{var:canonical-second}
For the canonical flow of Sect.~\ref{var:lagrangian}, suppose $F$ is
continuous with zero trace at $E_0$, strictly decreasing with $F'<0$
and $C^1$ on the occupied interval, including its lower endpoint.
For a regular star with compact matter support and every smooth generating function supported away
from the centre as above,
\[
                  \left.\frac{d^2}{ds^2}M[f_s]\right|_{s=0}=Q[g].
\]
In particular the formula holds for all positive cutoff powers.
\end{theorem}
\begin{proof}
At fixed canonical momentum put $B_s=\mathfrak E\circ S_s^{-1}$, so
$\mathfrak f_s=F(B_s)$ with zero extension. On the compact box of
Sect.~\ref{var:lagrangian} the derivative
$\partial_L B_0=e^\mu/(2r^2\mathfrak e)$ is bounded below by a positive
constant. Monotonicity and the zero trace give absolute continuity of
$F$ up to the cutoff. Integration first in $L$ gives
$F'(B_0)\in L^1$ on the box. Approximate $F$ in $W^{1,1}$ there in
the energy variable. The same bound gives convergence of the compositions
and their first derivatives in $L^1$ on the annulus. The fundamental
theorem of calculus along the volume-preserving flow therefore gives
\[
 \mathfrak f_s-\mathfrak f_0=\int_0^s k\circ S_t^{-1}\,dt,\qquad
 k=F'(B_0)\dot B_0 .
\]
The integrand is continuous in $L^1$ by density of continuous tests.
There is no variation off the annulus in these coordinates.

In the integral form of~\eqref{var:canonical-mass}, the source now
has continuous first derivatives in $s$ with values in $L^1(dr)$
at fixed mass function. The kernel and its first two mass derivatives
are uniformly bounded on the positive strip. Subtraction and Gronwall
first give $\|m_{s+h}-m_s\|_\infty=O(|h|)$ there. Subtracting the
linearized equation from the difference quotient gives a remainder
bounded by the $L^1$ error in the source quotient plus $O(|h|)$ and
a Volterra integral of the remainder. Gronwall again gives uniform
convergence. The integrated lapse equation, including the exterior
matching value, then gives the same differentiability for $\mu_s$.
The pressure kernel obeys the same bounds. This proves the canonical
gradient formula at each small $s$ directly from the constraints.

To see the cancellation, choose an absolutely continuous primitive $\mathscr P$ of $uF'(u)$ on the energy interval. Changing variables by $S_s$ and using $\dot B_0=-G_P\partial_r B_0+G_r\partial_P B_0$ gives
\[
 \int B_s\dot{\mathfrak f}_s\,d\Gamma_{\rm c}
 =-\int (G_P\partial_r-G_r\partial_P)\mathscr P(B_0)\,d\Gamma_{\rm c}=0.
\]
The last equality follows by integration by parts at fixed $L$, since the generating field is divergence free and compactly supported. The gradient formula therefore reads
\begin{equation*}
 M'(s)=\int(\mathfrak E_s-B_s)\dot{\mathfrak f}_s\,d\Gamma_{\rm c}\,.
\end{equation*}
At $s=0$ the two energies agree. In the difference quotient for $M'$, we can thus divide the first factor alone by~$s$. It converges uniformly on the support of the generating function, and the second factor converges in~$L^1$. This proves the existence of $M''(0)$ without differentiating $\dot{\mathfrak f}_s$ again.

Put $\phi=e^{\mu+\lambda}$ and $B=e^\mu w^2/\epsv$.
By~\eqref{var:pullback}, $k^\sharp=g+qB\nu$ and
$(\dot{\mathfrak E}_0-\dot B_0)^\sharp=E\delta\mu+g/q$ in matter.
Here $g/q$ is bounded and $g\in X$ by integrating~$q$ in momentum space.
Expanding the pairing and using~\eqref{var:canonical-mass-ode} yields
\begin{align*}
 M''(0)-\|g\|_X^2
 &=\int_0^\infty\{\delta\mu\,(\phi m_g)'
                 +4\pi r^2\phi p_g\nu\}\,dr\\
 &=-\int_0^\infty c_{\rm grav}\,m_g^2\,dr .
\end{align*}
Indeed, integrate the first term by parts and insert~\eqref{var:lapse-at-radius}.
The pressure terms cancel since $\nu=e^{2\lambda}m_g/r$; the boundary
terms vanish at the centre and at infinity. This is~\eqref{var:energy-form}.
\end{proof}

\begin{remark}[The surface term at a moving cutoff]\label{var:cutoff-regularity}
For a moving energy level, zero occupied-side trace removes the surface measure in the \emph{first} distributional derivative. It does not by itself make the second derivative an integrable function. The explicit acceleration calculation above assumes a twice differentiable occupied profile with finite nonzero first derivative at the edge. In particular it applies to the simple analytic cutoffs used for the first-peak theorem. For the pure power $F(E)=C(E_0-E)_+^k$ with $C>0$ and $0<k<1$, the first bulk derivative has the integrable weight $(E_0-E)^{k-1}$, whereas the formal second bulk derivative has a nonintegrable power $(E_0-E)^{k-2}$. One cannot insert that latter expression into the displayed simple-cutoff chain rule as an ordinary integral.

Theorem~\ref{var:canonical-second} differentiates $s\mapsto M[f_s]$ twice along the exact canonical curves. In orthonormal momentum coordinates $M$ is linear in $f$. The second variation comes from the dependence of $f_s$ on $s$. For the linear theory we extend the quadratic form by continuity. For a nonzero occupied-side trace even the first derivative has an interface term, so the zero-trace formulas themselves must be changed.
\end{remark}

\paragraph{The form on the kinetic space.}
Write $X=L^2_{\sph}(\Omega,e^\lambda q^{-1}dx\,dv)$, with functions extended by zero outside $\Omega$. The test functions used above are dense in $X$. Indeed, exhaust $\Omega$ by compact subsets on which the weight is bounded above and below, approximate there by smooth compactly supported functions and average over simultaneous rotations of $x,v$. We give an integrability condition under which the Hessian has a unique continuous extension to $X$. Set
\begin{equation}
 \beta(r)=\iint_{\Omega\cap\{|x|<r\}} e^{-\lambda}q\epsv^2\,dx\,dv,
 \qquad
 \int_0^\infty c_{\rm grav}(r)\beta(r)\,dr<\infty .
 \label{var:compact-condition}
\end{equation}
For example, it suffices that $\int_{\{v:(x,v)\in\Omega\}}q(x,v)\epsv^2\,dv$ be bounded uniformly on $0\leqslant |x|\leqslant R$. Then $\beta(r)=O(r^3)$ at the centre and is constant for $r\geqslant R$. Regularity gives $c_{\rm grav}=O(r^{-2})$ at the centre, and the explicit vacuum formula gives $c_{\rm grav}=O(r^{-2})$ at infinity. The uniform moment bound holds at each simple-cutoff star of Theorem~\ref{fp:main}, since $q$ and the occupied momenta are bounded there.

The mass functional $g\mapsto m_g(r)$ is represented in $X$ by $\mathbf 1_{|x|<r}\,q e^{-\lambda}\epsv$, of squared norm $\beta(r)$. The static field equations give $\mu'\geqslant0$, so $c_{\rm grav}>0$. For an orthonormal basis $(e_j)$ of $X$, Parseval's identity and Tonelli's theorem~\cite[Thms.~5.27 and~2.37]{FollandRA} yield
\[
 \sum_j\int_0^\infty c_{\rm grav}(r)|m_{e_j}(r)|^2\,dr
 =\int_0^\infty c_{\rm grav}(r)\beta(r)\,dr .
\]
Consequently the map $Sg=\sqrt{c_{\rm grav}}\,m_g$ into $L^2(0,\infty)$ is Hilbert--Schmidt under~\eqref{var:compact-condition}. Since \mbox{$Q[g,h]=(g,h)_X-(Sg,Sh)_{L^2}$}, the operator $I-S^*S$ represents the continuous extension of~\eqref{var:energy-form}. Let $P_n$ project orthogonally onto the first $n$ basis vectors. Cauchy--Schwarz gives $\|S-SP_n\|^2\leqslant\sum_{j>n}\|Se_j\|_{L^2}^2\to0$. Thus $S$ is compact by finite-rank approximation, as in~\cite[Sect.~6.3, Eqs.~(6.8)--(6.12)]{TeschlQM2009}. Hence $S^*S$ is compact and nonnegative, and $Q[g]\leqslant\|g\|_X^2$. The extension defines the energy of a rough kinetic perturbation without requiring a two-sided nonlinear variation tangent to it.

\section{Constraint spaces and the radical of a restricted form}
\index{radical of a restricted form}

\label{var:sec-radical}

A mass-preserving perturbation produces no exterior mass field. It can still change the mass enclosed at every interior radius. Thus, even after imposing $DM[g]=0$, the sign of $Q[g]$ depends on the competition between the kinetic norm and the interior field. A second issue arises when $Q[g]$ vanishes. To identify a neutral direction for a \emph{constrained} variational problem one has to specify the variations against which $g$ is tested.

Fix one of the regular compact stars for which the field operator of the previous section is compact on $X$. For the two scalar constraints put
\begin{equation}
 V=\ker DM\cap\ker DN,\qquad
 a_M=q e^{-\lambda}\epsv,\qquad
 a_N=q\bigl(1+e^{-\lambda}\epsv V_N\bigr).
 \label{var:constraint-gradients}
\end{equation}
Here $a_M$ and $a_N$ are the Riesz representatives in the real kinetic inner product~\cite[Thm.~5.5]{BrezisFA}. Indeed, multiplying by $e^\lambda/q$ recovers the mass integrand and the number integrand of Lemma~\ref{co:variation}. Under the moment bounds above both gradients lie in $X$. They are independent. In a nonempty occupied ball in momentum space at a fixed radius the ratio of the two integrands is $e^\lambda/\epsv+V_N(r)$, which varies with $|v|$. Since the occupied set contains such balls for a set of radii of positive measure, no scalar multiple of $DM$ can agree with $DN$ on $X$. Consequently $V$ is closed of codimension two. The first law~\eqref{co:first-law-eq} places the gradient of the Casimir functional~$\mathcal C_{A_0}$ in the span of $a_M,a_N$. Other angular Casimirs may supply further independent constraints.

The independence of the gradients explains why fixing the particle number alone allows a nonzero exterior energy term. Choose two nonnegative smooth spherical test functions $h_1,h_2$ supported near interior phase points where the ratios of the number and mass integrands differ. Small enough supports give $DN[h_1]/DM[h_1]\ne DN[h_2]/DM[h_2]$. The combination $g=DN[h_2]h_1-DN[h_1]h_2$ therefore has $DN[g]=0$ and $DM[g]\ne0$. Its exterior contribution is strictly negative by~\eqref{var:exterior-pairing}. Along a fixed-number graph the exterior term for the tangent vanishes precisely where the mass derivative vanishes.

Write $\mathcal L=I-\mathcal K$ for the bounded self-adjoint representative of $Q$ on $X$, with $\mathcal K=S^*S$ for the weighted enclosed-mass map~$S$ in Sect.~\ref{var:sec-hessian}. For a closed subspace $W\subset X$, let $P_W$ denote the orthogonal projection in the kinetic inner product. For~$g,h\in W$ the restricted form and its radical (kernel) are given by
\begin{equation}
 Q[g,h]=(P_W\mathcal Lg,h)_X,\qquad
 \rad(Q|_W)=\{g\in W:Q[g,h]=0\ \text{for all }h\in W\}.
 \label{var:compression}
\end{equation}
Thus the operator representing the restricted form on $W$ is $I_W-P_W\mathcal K|_W$. It is self-adjoint, and its difference from the identity is compact. For the double constraint,~\eqref{var:compression} becomes the multiplier equation
\begin{equation}
 g\in\rad(Q|_V)
 \quad\Longleftrightarrow\quad
 g\in V,\qquad \mathcal Lg=\alpha a_M+\beta a_N
 \quad\text{for some }\alpha,\beta\in\mathbb R .
 \label{var:multiplier}
\end{equation}
In fact $Q[g,\cdot]$ vanishes on $V$ precisely when $\mathcal Lg\in V^\perp$, which is the span of those two gradients. The independence of the two gradients makes the multipliers unique. Equation~\eqref{var:multiplier} is the starting point for the two static response equations in Proposition~\ref{resp:complete}.

A two-dimensional example illustrates the role of the multipliers. Set $\mathcal L(x,y)=(x,-y)$ in $\mathbb R^2$ and let $W$ be spanned by $u=(1,1)$. Then $Q[u]=0$ and $\mathcal Lu=(1,-1)$ is a nonzero normal to $W$. The restricted radical is the whole line $W$, although the ambient operator is invertible. If we allow all of $\mathbb R^2$ as test variations, pairing $u$ with $(1,0)$ gives $1$. Thus whether a vector of zero energy must lie in the radical depends on the sign of the form on the test space. When $Q|_V\geqslant0$, one obtains the implication on $V$ by applying $Q[g+s h]\geqslant0$ for every real $s$. If $Q[g]=0$ this reads $2sQ[g,h]+s^2Q[h]\geqslant0$. Dividing by $s>0$ and letting $s\downarrow0$ gives $Q[g,h]\geqslant0$; replacing $h$ by $-h$ gives $Q[g,h]\leqslant0$.

\Needspace{8\baselineskip}
\begin{lemma}[Removing the constrained zero directions]\label{var:gap}
Suppose that $Q|_V\geqslant0$ and write $Z=\rad(Q|_V)$. If $H_0$ is a closed subspace of $V$ with $H_0\cap Z=\{0\}$, then there is a constant $\gamma>0$ such that
\begin{equation}
 Q[g]\geqslant\gamma\|g\|_X^2\qquad(g\in H_0).
 \label{var:fixed-star-gap}
\end{equation}
The constant concerns this star and this subspace.
\end{lemma}

\begin{proof}
If the estimate fails, take $g_j\in H_0$ of norm one with $Q[g_j]\to0$. By weak sequential compactness in the Hilbert space~$X$~\cite[Thm.~3.18]{BrezisFA}, a subsequence converges weakly to some~$g$. The closed subspace $H_0$ is weakly closed, and $\|g\|_X\leqslant1$. Compactness gives $\mathcal K g_j\to\mathcal K g$ strongly. Hence
\begin{equation*}
 (\mathcal K g,g)_X=\lim_j(\mathcal K g_j,g_j)_X
                   =\lim_j(1-Q[g_j])=1 .
\end{equation*}
It follows that $Q[g]=\|g\|_X^2-1\leqslant0$. Nonnegativity on $V$ forces equality, so $\|g\|_X=1$ and $g\in Z$ by the preceding quadratic argument. This contradicts $H_0\cap Z=\{0\}$.
\end{proof}

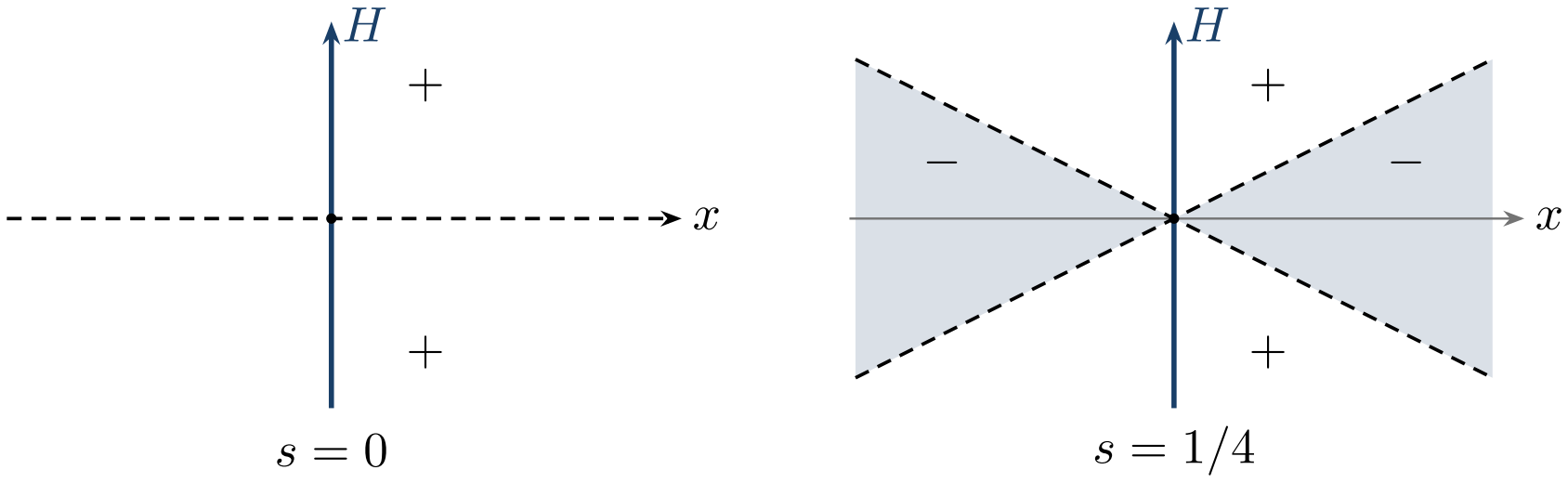
\begin{figure}[H]
\centering
\begin{tikzpicture}[
 x=1.08cm,y=1.08cm,font=\small,
 axis/.style={draw=black!55,line width=.45pt},
 accessible/.style={draw=linkblue,line width=1.05pt},
 null/.style={draw=black,line width=.7pt,dash pattern=on 3pt off 2pt},
 sign/.style={inner sep=1pt,font=\small}
]
\foreach \panel/\offset in {0/0,1/6.0}{
  \begin{scope}[xshift=\offset cm]
    \ifnum\panel=1
      \fill[linkblue!16] (0,0)--(2.10,1.05)--(2.10,-1.05)--cycle;
      \fill[linkblue!16] (0,0)--(-2.10,-1.05)--(-2.10,1.05)--cycle;
      \draw[axis,-{Stealth[length=1.5mm]}] (-2.14,0)--(2.31,0);
      \draw[null] (-2.10,-1.05)--(2.10,1.05);
      \draw[null] (-2.10,1.05)--(2.10,-1.05);
      \node[sign] at (1.53,.37) {$-$};
      \node[sign] at (-1.53,.37) {$-$};
      \node[sign] at (.62,.88) {$+$};
      \node[sign] at (.62,-.88) {$+$};
      \node at (0,-1.53) {$s=1/4$};
    \else
      \draw[null,-{Stealth[length=1.5mm]}] (-2.14,0)--(2.31,0);
      \node[sign] at (.62,.88) {$+$};
      \node[sign] at (.62,-.88) {$+$};
      \node at (0,-1.53) {$s=0$};
    \fi
    \draw[accessible,-{Stealth[length=1.65mm]}] (0,-1.25)--(0,1.30);
    \node[anchor=west,inner sep=2pt,text=linkblue] at (0,1.28) {$H$};
    \node[anchor=west,inner sep=2pt] at (2.31,0) {$x$};
    \fill (0,0) circle[radius=1.05pt];
  \end{scope}
}
\end{tikzpicture}
\caption{Sign of~$Q_s$ on the plane. Dashed lines mark $Q_s=0$. The shaded sectors have $Q_s<0$. The vertical axis $H=\{x=0\}$ meets each zero set only at the origin.}
\label{var:accessible-crossing}
\end{figure}

To see how an additional conserved quantity affects a crossing, take $V=\mathbb R^2$ with its Euclidean norm. Let $\ell(x,y)=x$ be the first variation of the conserved quantity, so that admissible variations lie on $H=\ker\ell$. Consider the family
\begin{equation*}
 Q_s(x,y)=y^2-sx^2\,,\qquad s\in\mathbb R\,.
\end{equation*}
For $s<0$ the form is positive definite on $V$. At $s=0$ its radical is the $x$-axis. For $s>0$ the two sectors $|y|<\sqrt{s}\,|x|$ have negative energy. The restriction to $H$ satisfies $Q_s(0,y)=y^2=\|(0,y)\|^2$ for every $s$ (Figure~\ref{var:accessible-crossing}).

For a regular fixed-number graph the tangent $g$ at a stationary point of $\widehat b$ lies in $V$ by Proposition~\ref{co:level-derivative}. The static response equations determine whether $g$ satisfies~\eqref{var:multiplier} and spans the radical. At the first peak Theorem~\ref{fp:main} identifies $Z=\mathbb Rg$ and establishes $Q|_V\geqslant0$ by continuation from the weak-field end. In Sect.~\ref{resp:detect-section}, we find an angular Casimir with $D\mathcal C_\chi[g]\ne0$, whereas the dynamically accessible subspace $H=\overline{\Ran\Bop}^{\,X}$ lies in $V\cap\ker D\mathcal C_\chi$. Since the field operator is compact, Lemma~\ref{var:gap} gives a positive lower bound on this closed subspace once the radical has been excluded. In Chapter~\ref{fp:chapter} we keep the test function~$\chi$ fixed and extend the bound to nearby stars.

\section{Ipser's constrained functional and the King law}
\label{ip:variational}
\index{Ipser's criterion!constrained functional}
\index{King law!variational characterization}

Ipser asked which spherical equilibria maximize a given functional of the phase density at prescribed mass-energy. His admissible variations preserved the distribution of stellar rest masses and the trace of the phase density from within its support. The boundary of the support could move. Write $m_0$ for particle rest mass and $d\Gamma$ for invariant phase volume, including the species measure when several masses are present. For a prescribed density $\mathcal W(u,m_0)$ one varies $W=\int\mathcal W(f,m_0)\,d\Gamma$. The constraint on the number of particles of each mass introduces a multiplier $\alpha(m_0)$, while the mass-energy has a scalar multiplier $\beta$. At an interior extremum Ipser obtained
\begin{equation*}
 \mathcal W_u(f,m_0)=\beta E-\alpha(m_0)
 \qquad\text{on the occupied phase space}\,.
\end{equation*}
When $\mathcal W_u$ is strictly monotone in the density at fixed $m_0$, this relation specifies an isotropic distribution as a function of the particle mass and Killing energy~\cite[eqs.~(13)--(16), (30)--(31)]{Ipser80}.

We can also ask how to construct a functional for which a prescribed distribution is stationary. Fix a species, assume a continuous zero trace at a finite cutoff, and suppose $E\mapsto F(E,m_0)$ is continuous and strictly decreasing on the occupied range. Let $E_{m_0}(u)$ be its inverse. For a chosen $\beta>0$, set
\begin{equation*}
 \mathcal W(u,m_0)=\int_0^u\bigl(\beta E_{m_0}(s)-\alpha(m_0)\bigr)\,ds .
\end{equation*}
This gives the required stationarity relation, and $\mathcal W_{uu}=\beta/F_E<0$ wherever $F_E<0$. A change of the linear term adds a functional fixed by the prescribed mass spectrum; a common positive rescaling changes neither the extrema nor their type. Pointwise concavity controls the particle contribution. The gravitational term in the second variation still depends on the collective displacement of the particles.

One can see the restriction on $F_E$ directly in the one-species case of Ipser's test~\cite[p.~1106, eq.~(43)]{Ipser80}. Suppose an isotropic positive background has $F_E>0$ on an occupied open energy interval and is stationary for a twice differentiable $\mathcal W$ with $\beta>0$. Choose a nonzero smooth bump $\varphi(r,|v|)$ supported inside that interval, away from $r=0$, $v=0$ and the edge. Put
\begin{equation*}
 g=\varphi(r,|v|)\,P_2\!\left(\frac{x\cdot v}{r|v|}\right),
 \qquad P_2(z)=(3z^2-1)/2 .
\end{equation*}
This perturbation is spherically symmetric under simultaneous rotations of $x,v$. At fixed $r$ and $u=|v|$ its angular integral contains
$2\pi\int_{-1}^1P_2(z)\,dz=\pi[z^3-z]_{-1}^1=0$.
Thus for $a(u)=1$ and $a(u)=\sqrt{1+u^2}$,
\[
 \int a(|v|)g\,dv
 =2\pi\int_0^\infty a(u)u^2\varphi(r,u)\,du
                   \int_{-1}^1P_2(z)\,dz=0 .
\] For small $s$, the data $f+s g$ are nonnegative, retain their cutoff trace, and have exactly the same mass profile, radial metric and proper number. Along this comparison $W''(0)=\iint e^\lambda(\beta/F_E)g^2\,dx\,dv>0$, excluding a local maximum. This test uses only the constraints of the variational problem. Whether the collisionless dynamics can generate the perturbation is a separate question.

\paragraph{The common functional.}
Pass to one species of unit rest mass before choosing the function $\mathcal W$. The fixed mass spectrum then amounts to $N=N_*$. In orthonormal momentum coordinates, $d\Gamma=e^{\lambda_f}\,dx\,dv$, so $W[f]=\iint e^{\lambda_f}\mathcal W(f)\,dx\,dv$. In canonical radial momentum the measure is fixed. For a spherical test perturbation $k$ of the canonical density $\mathfrak f$, supported strictly inside the occupied set, Proposition~\ref{var:canonical-gradients} gives
\begin{equation*}
 D(W-\beta M+\alpha N)[k]
 =\int \bigl(\mathcal W'(\mathfrak f)-\beta\mathfrak E+\alpha\bigr)k\,d\Gamma_{\rm c}\,.
\end{equation*}
Here the derivative is taken along a variation of the constrained metric as well as the density. In orthonormal momenta it includes the term $\iint e^\lambda\mathcal W(f)\,\delta\lambda_g\,dx\,dv$ for the corresponding perturbation $g$. Since we may choose the canonical perturbation freely in the interior, stationarity forces the coefficient of~$k$ to vanish pointwise there.

For the lowered exponential, take the concave density $\mathcal W=-C_{A_0}$, where
\begin{equation*}
 C_{A_0}(u)=(A_0+u)\log(1+u/A_0)-u\,,\qquad
 C_{A_0}'(u)=\log(1+u/A_0)\,.
\end{equation*}
Solving the stationarity equation gives $f=A_0(e^{\alpha-\beta E}-1)$ wherever the density is positive. Set $\alpha=a>0$, $\beta=a/E_0>0$. The zero of the exponent then sets the cutoff $E_0=\alpha/\beta$, and extension by zero gives precisely the King law. At $f=0$ the coefficient in the canonical first variation is $\alpha-\beta E$, which is nonpositive for $E\geqslant E_0$ and vanishes on the interface. In particular the occupied-side trace is zero at each star. The common $A_0$ fixes the function $\mathcal W$ along the sequence, while $\alpha$ and $\beta$ can both vary. Ipser's explicit isothermal example has a different cutoff trace~\cite[eqs.~(44)--(47)]{Ipser80}.

\begin{proposition}[King equilibria with a common variational integrand]
\label{ip:common-density}
On the occupied side of a unit-mass King equilibrium,
\begin{equation}
 \mathcal W'_{A_0}(f)=-\log(1+f/A_0)
       =\frac{a}{E_0}E-a,
 \qquad \mathcal W''_{A_0}(f)=-\frac{1}{A_0+f}.
 \label{ip:king-density-dictionary}
\end{equation}
Consequently a regular fixed-number graph with fixed $A_0$ and $N=N_*$ has
the same functional density, single-species mass spectrum and zero cutoff
trace at every star. These are the three prescribed data in Ipser's
comparison. The assertion does not say that $W[f]$ is constant along the
graph, or that the graph preserves every angular Casimir.
\end{proposition}
\begin{proof}
For $E<E_0$, $1+f/A_0=\exp(a(1-E/E_0))$, which gives the first equality and identifies the multipliers $(\alpha,\beta)=(a,a/E_0)$. The density
$\mathcal W_{A_0}$ contains neither multiplier. It vanishes at zero,
and the distribution approaches zero from inside its moving support.
The mass spectrum of a single species of unit mass is determined by
$N_*$. In vacuum, $f=0$ and
$\mathcal W'_{A_0}(0)-\beta E+\alpha=a(1-E/E_0)\leqslant0$;
the interior stationarity equality is replaced by the inequality imposed
by nonnegativity. Finally, the first variation along this graph gives
$\widehat W'=\beta\widehat M'$, which is generally nonzero.
\end{proof}

Here we have applied Ipser's general stationarity condition to the lowered distribution. Ipser allowed the phase-space boundary to move while fixing the trace of the distribution~\cite[p.~1103, after eq.~(16)]{Ipser80}. Thus the three prescribed data leave both the radius and the cutoff energy free to vary. To infer a change of stability, one would still have to establish an initial constrained maximum, continue the graph and verify the spectral hypotheses of the turning rule.

For a differentiable sequence of these equilibria, evaluate the stationary first variation at each star on the tangent to the sequence. A hat denotes restriction to $N=N_*$. The zero trace removes the moving-boundary term in the first variation, giving
\begin{equation}
 \widehat W'=\beta\widehat M'=-\beta N_*\widehat b'\,.
 \label{ip:king-first-law}
\end{equation}
This is Ipser's relation $dW/dM=\beta$ in a parametrization that also works at $\widehat M'=0$~\cite[eq.~(50)]{Ipser80}. We evaluate the multipliers at the equilibrium in question. Along the sequence~$M$ varies. In testing whether an individual equilibrium maximizes~$W$, we hold its mass fixed.

\paragraph{The second variation at a single star.}
Freeze $\alpha=a$ and $\beta=a/E_0$. Since $W=-\mathcal C_{A_0}$, the augmented functional in Ipser's sign convention satisfies the exact identity
\begin{equation*}
 \mathcal L_{I}=W-\beta M+\alpha N=-\beta\mathcal F\,,
\end{equation*}
where $\mathcal F$ is given by~\eqref{var:augmented-energy}. Proposition~\ref{var:hessian} gives $D^2\mathcal L_{I}[g,h]=-\beta Q[g,h]$ for smooth spherical physical-momentum tests supported in the occupied interior. To check both terms against Ipser's computation, first observe that $q=-f_E=\beta(A_0+f)$, so $C_{A_0}''(f)/\beta=1/q$. This gives the kinetic term of~\eqref{var:energy-form}. For the field term, write $\nu_I=2\mu$, $\lambda_I=2\lambda$ for Ipser's background metric exponents, and $\delta\lambda_I=2e^{2\lambda}m_g/r$. His spatial integration in the gravitational part includes a lapse, $d^3 V_x=e^{\mu+\lambda}r^2\,dr\,d\omega$. Consequently the positive field integral inside the difference in his formula equals
\[
 \frac{1}{16\pi}\int\frac{(\delta\lambda_I)^2}{r^2}
       (1+r\nu_I')e^{-\lambda_I}\,d^3 V_x
 =\int_0^\infty
        \frac{e^{\mu+3\lambda}(1+2r\mu')}{r^2}\,m_g(r)^2\,dr\,.
\]
Angular integration supplies $4\pi$. The factor of four from $(\delta\lambda_I)^2$ accounts for the remaining normalization. The integral extends into the Schwarzschild exterior, whose contribution vanishes for mass-preserving tests by~\eqref{var:exterior-pairing}. This recovers both terms of Ipser's constrained expression~\cite[eqs.~(39)--(42)]{Ipser80}.

Take a twice differentiable spherical comparison $f_s$ through this star that preserves $M,N$ exactly, with tangent $g$. For variations supported strictly in the occupied interior, stationarity annihilates the acceleration term $D\mathcal L_{I}[\ddot f_0]$. The same argument applies to the smooth moving simple cutoffs treated after~\eqref{var:curve-hessian} because the acceleration vanishes in the open vacuum, and the first-variation coefficient is zero on the interface supporting its possible surface measure. With these regularity conditions,
\begin{equation}
 W[f_s]-W[f_0]=-\tfrac{1}{2}\beta s^2 Q[g]+o(s^2)\,.
 \label{ip:king-second-variation}
\end{equation}
The factor $1/2$ belongs to Ipser's second-order Taylor term. A straight path satisfying only $DM[g]=DN[g]=0$ can change the constraints at second order. Along that path the Hessian of $\mathcal L_{I}$ gives the constrained quadratic form. Thus the sign test is posed on mass- and number-preserving directions. Physical displacements preserve every angular Casimir as well. Chapter~\ref{fp:chapter} uses that extra information to decide whether the zero direction of the constrained form at the first peak can occur in the linearized motion.

The linearized evolution in the next chapter uses the continuous extension of the energy form, the corrected transport operator on its maximal domain and the differentials of the conserved quantities. These suffice even for perturbations for which no twice differentiable curve of rearrangements has been constructed.

\addtocontents{toc}{\protect\newpage}
\chapter{The Spherical Linearized Evolution}\label{ch:evolution}

To use the Hessian as a stability criterion, we identify it with a conserved energy of the linearized evolution about a given star. The odd part of a perturbation determines the mass flux across each sphere, and the even part determines the variation of the enclosed mass. Coupling the two parts gives a closed first-order equation. For growing modes we reduce this system to a second-order equation with a self-adjoint spatial operator.

\subsection*{From phase-space rearrangements to the linearized evolution}
\index{dynamical accessibility!Hamiltonian origin}
Why must positivity be tested on a special space of perturbations? In
canonical phase-space coordinates, displacing particles by a Hamiltonian flow
rearranges the values of the distribution and preserves the phase volume.
Consequently every integral $\int\chi(f)\,d\Gamma$ for which the expression
is defined is unchanged. Choosing $\chi(s)=s$ recovers particle number.
Other choices impose independent restrictions on the allowed motion.
Kandrup and Morrison used the Hamiltonian structure of the Einstein--Vlasov
system to compute the change in ADM energy under such displacements.
At an equilibrium the first variation along the displacement vanishes.
Its second variation gives a conserved quadratic form for the linearized
motion. They also pointed out that an indefinite conserved energy is compatible with oscillatory motion. To infer a growing mode from a negative direction one must use further properties of the evolution~\cite[Secs.~2 and~4]{KandrupMorrison1993}.

The weak-field argument draws on a corresponding idea in Newtonian stellar
dynamics. For the Vlasov--Poisson King model, Guo and Rein proved nonlinear
stability in a class of spherically symmetric rearrangements. The
restriction to rearrangements enters the proof when the second variation
of the energy is evaluated on their infinitesimal generators~\cite[Thm.~2.1]{GuoRein2007King}. Lemou, M\'ehats, and Rapha\"el proved orbital stability up to translations for a class of decreasing isotropic Vlasov--Poisson equilibria, including the King model. Their result allows nonspherical perturbations~\cite[Thm.~1.2]{LMR2012}.
For spherical Einstein--Vlasov equilibria, Had\v{z}i\'c and Rein obtained a
quantitative lower bound on the quadratic energy of linearly accessible
perturbations when the relativistic parameter $\gamma=c^{-2}$ is
sufficiently small in a rescaled system~\cite[Thm.~4.2, p.~541]{HR2013}.
They subsequently proved an estimate for sufficiently small central depth~$\kappa$
along a family with a prescribed microscopic profile~\cite[Thm.~5.1]{HR2015}. At each such star, conservation of the quadratic energy extends the bound to all times. To reach the first binding maximum we must continue the coercivity estimate along the sequence.

At the other end of the redshift scale, Had\v{z}i\'c, Lin, and Rein localized
an accessible perturbation in the strongly relativistic core of a star.
For their class of fixed profiles and sufficiently large central parameter,
its conserved quadratic energy is negative. By passing to a self-adjoint
second-order equation for the odd part of the perturbation, they obtained an
exponentially growing spherical mode. The same analysis separates the
stable, unstable and centre subspaces of the first-order evolution~\cite[Thms.~4.3, 4.25 and 4.28]{HLR2021}.
The transition between the weak- and strong-field regimes therefore raises
two distinct questions. At a single equilibrium, how does the sign of the energy on accessible perturbations determine their evolution? Along a sequence of equilibria, how far does the bound on the kinetic norm persist?

To address the first question we must specify the domain of the transport operator.
For isotropic steady states, Rein and Straub proved skew-adjointness of the free transport operator in the appropriate weighted spaces~\cite[Thm.~2.2 and Remark~4(a)]{RS2020}. The metric perturbation adds a moment term to the free operator~$T$, giving the operator~$\mathcal B$ below.
G\"unther, Rein, and Straub subsequently used the corrected transport operator
in a Birman--Schwinger analysis. They proved strict positivity of the second-order operator, and hence linear stability, for sufficiently light collisionless shells surrounding a black hole of fixed mass~\cite[Thms.~1.1--1.2 and Def.~4.4]{GRS2025}.
Rein~\cite[Sects.~5--7]{ReinReview2023} surveyed the estimates for small and large redshifts and their spectral interpretation. We study stars with a regular centre and measure perturbations in the kinetic norm.

\paragraph{Range of the stability estimates.}
\label{hist:modern-inputs}
The small-redshift estimate of Had\v{z}i\'c and Rein applies initially to perturbations generated by rearrangements. For a spherically symmetric generator $h\in C^2(\mathbb R^6)$ odd in~$v$, their Theorem~5.1
controls the weighted integrals of
$(rw)^2|\{E,h/(rw)\}|^2$ and $\kappa^{k+3/2}|h|^2$. Their quadratic form is one half of the form $Q$ used
here. We extend the bound to the closure of the accessible perturbations and then obtain uniform estimates along the family under consideration.

For large redshifts we use the results of Had\v{z}i\'c, Lin, and Rein~\cite{HLR2021}, specifically Assumptions $(\Phi1)$--$(\Phi2)$,
Proposition~3.2 and Theorem~4.3. The assumptions cover power laws with~$1\leqslant k<3/2$. The derivative at the cutoff is one-sided and may be nonzero. Thus the polytropic law with $k=1$ and the King law at every fixed~$a>0$ meet these profile assumptions. For Lemma~4.4 and the subsequent bulk estimate in the proof of
Theorem~4.3 we use the authors' revision of 30 June 2021~\cite{HLRcorrected}.
Their version note identifies the error in the published lemma. Chapter~\ref{mod:polytropes} gives separate arguments for other polytropic indices, including those for which~$q=-F'$ is unbounded at the cutoff.

Rein and Straub proved skew-adjointness on the maximal weak transport domain. Their characterization of the kernel applies to the Newtonian problem~\cite[Theorems~2.2--2.3 and Remark~3]{RS2020}. In the relativistic problem we use local information about orbits near the centre, so the argument requires no global Jeans theorem. The Birman--Schwinger construction in~\cite[Theorems~1.1--1.2]{GRS2025} also requires a single potential well and regularity of the background. To locate an instability threshold for a star with a regular centre, we must check the relevant hypotheses for that star and establish positivity at the start of its own sequence.

\section{Maximal transport domain and metric correction}\label{lin:transport-section}
\index{transport operator!maximal domain}

Let $f=F(E)$ be a regular compact isotropic equilibrium, $E=e^\mu\epsv$, $\Omega=\{E<E_0\}$ and $q=-F'(E)>0$ on $\Omega$. Assume $F$ continuous up to the cutoff with $F(E_0)=0$, $C^1$ on $[e^{\mu(0)},E_0)$ with a one-sided derivative at the lower endpoint, and a regular $C^2$ metric with $C^1$ characteristic flow. The derivative may be unbounded near the cutoff. At each radius,
\[
 \int_{\Omega_r}q\epsv^j\,dv
 =4\pi e^{-2\mu}\int_{e^\mu}^{E_0} q(E) E |v| \epsv^j\,dE
 \leqslant C_j F(e^{\mu(0)}) \qquad (0\leqslant j\leqslant4),
\]
with zero on empty fibres. This estimate uses monotonicity, the zero trace at the cutoff and bounded momentum support. The compact King stars and the compact polytropes of positive exponent considered below satisfy these assumptions. For the latter, at fixed $y>0$ the possible cutoff singularity is a multiple of $\eta^{k-1}$ with $k>0$. Write $|v|=(e^{2y}-1)^{1/2}t$ for $0<t<1$. Rationalizing $1-e^{-y}\epsv$ gives $\eta=(1-e^{-2y})(1-t^2)/(1+e^{-y}\epsv)$. Thus on this ball $\eta$ lies between two positive constant multiples of $y(1-t^2)$ as $y\downarrow0$. For a power cutoff,
\[
 \int q\,dv\leqslant C y^{k-1}(e^{2y}-1)^{3/2}\int_0^1 t^2(1-t^2)^{k-1}\,dt
 \leqslant C_k y^{k+1/2},
\]
since $k>0$ makes the endpoint integral finite. The analytic profiles used below have a simple zero at the cutoff. For these profiles the energy derivative of~$F$ extends continuously to the cutoff from the occupied side. Hence $q$ itself is bounded. We use the weighted phase-space Hilbert space~$X$ of Chapter~\ref{ch:variations},
\begin{equation*}
 X=L^2_{\sph}(\Omega,e^\lambda q^{-1}dx\,dv),\qquad
 Y=L^2_{\sph}(\Omega,e^\lambda q\,dx\,dv).
\end{equation*}
The isometry $u\mapsto qu=g$ from $Y$ onto $X$ distinguishes a perturbation of the distribution from its quotient by the background derivative.

Our bracket is $\{u,v\}=\nabla_xu\cdot\nabla_vv-\nabla_vu\cdot\nabla_xv$. Set $Tu=-e^{-\lambda}\{u,E\}$ on interior tests. Since $q$ is invariant along the characteristics, the operator on $X$ is obtained from that on $Y$ by multiplication by $q$. The domain on $Y$ consists of the $u$ for which there exists $h\in Y$ satisfying
\begin{equation}
 (h,\phi)_Y=-(u,T\phi)_Y
 \quad\text{for every }\phi\in C^\infty_{c,\sph}(\Omega).
 \label{lin:domain}
\end{equation}
Then $Tu=h$. In $X$ use $D(T_X)=qD(T_Y)$, writing $T$ whenever the space is specified. The static characteristics preserve $E$, $L$ and $e^\lambda dx\,dv$. Their group therefore preserves each of the two weights. Appendix~\ref{app:operators} proves that the maximal realization~\eqref{lin:domain} is skew-adjoint and that compact interior tests are a core on $Y$. Since the characteristics conserve energy, an orbit with~$E<E_0$ never reaches the cutoff. The domain therefore requires no trace condition there~\cite{RS2020}.

For $g\in X$ set $j_g=\int wg\,dv$ and $p_g=\int w^2g/\epsv\,dv$. In physical time, the corrected operator on the distribution perturbation is
\begin{equation}
 \mathcal B=T+C,\qquad
 Cg=-4\pi r q e^{2\mu+\lambda}
        \left(wp_g-\frac{w^2}{\epsv}j_g\right),\qquad
 D(\mathcal B)=D(T_X).
 \label{lin:corrected}
\end{equation}
In the kinetic inner product the two moment terms have opposite signs,
\begin{equation*}
 (Cg,h)_X=-4\pi\int r e^{2\mu+2\lambda}(p_gj_h-j_gp_h)\,dx .
\end{equation*} For $u(v)=w$ or $u(v)=w^2/\epsv$, Cauchy--Schwarz on each occupied ball in momentum space gives
\[
 \left|\int ug\,dv\right|^2
 \leqslant \int qu^2\,dv\int |g|^2/q\,dv,\qquad
 \|j_g\|_{L^2(dx)}+\|p_g\|_{L^2(dx)}\leqslant C\|g\|_X .
\]
Indeed $u^2\leqslant\epsv^2$ in both cases and $e^{-\lambda}$ is bounded. Applying these bounds to $g$ and $h$ in the preceding pairing gives $|(Cg,h)_X|\leqslant C\|g\|_X\|h\|_X$. Hence $C$ extends boundedly, $C^*=-C$, and $\mathcal B^*=-\mathcal B$ on the same domain. Both moments in~\eqref{lin:corrected} enter the skew-adjointness argument, even though parity may force one of them to vanish for a particular test function.

\section{The accessible space and the Casimir gradients}\label{lin:accessible-section}
\index{dynamical accessibility!closure of the range of B@closure of the range of $\mathcal B$}

The closed space of dynamically accessible perturbations is $H=\overline{\operatorname{Ran}\mathcal B}^{\,X}=(\ker\mathcal B)^{\perp_X}$. This definition uses the domain of the operator as well as its differential expression~\cite[Definition~4.14]{HLR2021}. Appendix~\ref{app:operators} identifies $H$ with the closure in~$X$ of the tangents to canonical rearrangements in both parity sectors. On the core $g=q\phi$ one can compute the free flux without differentiating $q$. Approximate $q(E)$ uniformly on the compact energy range of $\phi$ by smooth functions of $E$. The free derivative acts only on $\phi$, so the following calculation passes to the limit in distributions. It gives the flux of a generated perturbation,
\begin{equation}
 m_{\mathcal B g}(r)=-4\pi r^2 e^{\mu-\lambda}j_g(r),\qquad
 m_h(r)=\iint_{|x|<r}\epsv h\,dx\,dv .
 \label{lin:flux}
\end{equation}
Indeed $\int v g\,dv=j_g x/r$ and $\partial_w\epsv^2=2w$ at fixed tangential momentum, whence
\[
 \int\epsv Tg\,dv
 =-e^{\mu-\lambda}\left[
   \nabla_x\cdot(j_g x/r)-\mu'\int\epsv^2\partial_w g\,dv\right]
 =-e^{\mu-\lambda}\bigl[r^{-2}(r^2j_g)'+2\mu'j_g\bigr].
\] The pressure term of $Cg$ is odd in $w$ and integrates to zero. Its energy flux term contributes $4\pi r e^{2\mu+\lambda}j_g\int qw^2\,dv$, with $\int qw^2\,dv=e^{-\mu}(\rho+p)$ by integration in $w$. The relation $\mu'+\lambda'=4\pi r e^{2\lambda}(\rho+p)$ now turns the sum into $-r^{-2}(r^2e^{\mu-\lambda}j_g)'$. Integrate from the centre. In the exterior the flux vanishes, so $DM[\mathcal B g]=0$. Closure extends the mass constraint to $H$.

The other constraints have an additional dependence on the spatial metric. For a smooth test function~$\chi$ as in Chapter~\ref{ch:conservation}, the Riesz representative in~$X$ of~$D\mathcal C_\chi$ exists by~\cite[Thm.~5.5]{BrezisFA} and is
\begin{equation*}
 q\left[\chi_u(f,L)+\epsv e^{-\lambda}V_\chi(r)\right],\qquad
 V_\chi'=-4\pi r e^{3\lambda}\int\chi(f,L)\,dv,\quad V_\chi(R)=0 .
\end{equation*}
Along the free characteristics the first summand inside the brackets is constant. Integrating $-\partial_w\chi(f,L)$ against $w$ gives
$\int q\chi_u(f,L) w^2/\epsv\,dv=e^{-\mu}\int\chi(f,L)\,dv$. Writing $n_\chi=\int\chi(f,L)\,dv$ and $k_\chi$ for the displayed gradient, we obtain
\[
 \frac{\mathcal B k_\chi}{q}
 =e^{\mu-2\lambda}w\left\{
 -V_\chi'-4\pi r e^{3\lambda}n_\chi
 +[\mu'+\lambda'-4\pi r e^{2\lambda}(\rho+p)]V_\chi\right\}=0 .
\]
The first two terms cancel by the differential equation for~$V_\chi$, and the square bracket vanishes by the static field equations. The proof of~\eqref{var:physical-constraints} verifies that the gradient belongs to the maximal domain. In particular $H\subset V=\ker DM\cap\ker DN$, and every angular Casimir differential vanishes on $H$. Any lower bound for the energy under the mass and number constraints therefore holds on the accessible space. A negative direction satisfying just these two constraints still has to be tested for accessibility.

\section{The Hamiltonian generator and conservation of quadratic energy}\label{lin:group-section}
\index{Hamiltonian generator}

Let $\mathcal Fg=\sqrt{c_{\rm grav}}\,m_g$ in $L^2(dr)$, with $c_{\rm grav}$ from~\eqref{var:energy-form}, and $K=\mathcal F^*\mathcal F$. Chapter~\ref{ch:variations} gives $Q[g,h]=(\mathcal Lg,h)_X$ with $\mathcal L=I-K$. The operator $\mathcal F$ is Hilbert--Schmidt on the present backgrounds. To justify the composition of~$\mathcal L$ with the unbounded operator~$\mathcal B$, we show that~$K$ maps the kinetic space into the transport domain.

\begin{proposition}\label{lin:closed-group}
The linearized equation in physical time is $\partial_tg=Gg$ with $G=\mathcal B\mathcal L$ on $D(G)=D(\mathcal B)$. It generates a strongly continuous group $U(t)$ on $X$ preserving $H$ and $Q$.
\end{proposition}
\begin{proof}
Equation~\eqref{lin:flux} gives
\begin{equation*}
 \|\mathcal F\mathcal B g\|_2^2
 =16\pi^2\int_0^R r^2 e^{3\mu+\lambda}(1+2r\mu')j_g^2\,dr
 \leqslant C\|g\|_X^2
\end{equation*}
on the core, since $j_g^2\leqslant(\int qw^2\,dv)(\int g^2/q\,dv)$. By graph approximation $\mathcal F\mathcal B$ extends to a bounded operator $J_f:X\to L^2(dr)$. Hence $K\mathcal B=\mathcal F^*J_f$ on $D(\mathcal B)$. For $g\in X$ and $h\in D(\mathcal B)$,
\[
 (Kg,\mathcal Bh)_X=(g,\mathcal F^*J_fh)_X
             =((\mathcal F^*J_f)^*g,h)_X .
\]
Hence $Kg\in D(\mathcal B^*)=D(\mathcal B)$ and $\mathcal BKg=-J_f^*\mathcal Fg$. The last product is compact since $\mathcal F$ is Hilbert--Schmidt. In particular $\mathcal Lg\in D(\mathcal B)$ if and only if $g\in D(\mathcal B)$. Applying the bounded perturbation theorem~\cite[Thm.~III.1.3]{EngelNagel2000} in both time directions gives the group for $G=\mathcal B-\mathcal B K$.

For identification with the field equations, put $W_g(r)=\int_r^\infty c_{\rm grav}(s)m_g(s)\,ds$. Fubini gives $Kg=q\epsv e^{-\lambda}W_g$. Since $Kg$ is even, $j_{Kg}=0$, while $p_{Kg}=e^{-\lambda-\mu}W_g(\rho+p)$. Applying the transport operator~$T$ of the fixed background to $qEe^{-\mu-\lambda}W_g$ and adding the pressure contribution gives
\[
 \frac{\mathcal B(Kg)}{q}
  =e^{\mu-2\lambda}w\bigl(-W_g'
      +[\mu'+\lambda'-4\pi r e^{2\lambda}(\rho+p)]W_g\bigr).
\]
The bracket vanishes, and $W_g'=-c_{\rm grav}m_g$ leaves
\begin{equation}
 \mathcal B(Kg)=q e^{2\mu+\lambda}\frac{1+2r\mu'}{r^2}\,w m_g .
 \label{lin:field-feedback}
\end{equation}
On the other hand linearizing the force at $F(E)$ gives
\begin{equation*}
 \partial_tg=Tg-q e^{2\mu-\lambda}w\,(\delta\mu_g)'
                     -q e^\mu\frac{w^2}{\epsv}\partial_t\delta\lambda_g .
\end{equation*}
Equations~\eqref{geo:eq-mflux} and~\eqref{var:lapse-at-radius} give
\[
 \partial_t\delta\lambda_g=-4\pi r e^{\mu+\lambda}j_g,\qquad
 (\delta\mu_g)'=e^{2\lambda}\!\left[\frac{1+2r\mu'}{r^2}m_g+4\pi rp_g\right].
\]
Thus the force variation is
\[
 -4\pi r q e^{2\mu+\lambda}
 \left(wp_g-\frac{w^2}{\epsv}j_g\right)
 -q e^{2\mu+\lambda}\frac{1+2r\mu'}{r^2}\,w m_g
 =Cg-\mathcal B(Kg).
\] Thus the generator agrees with the linearized equations on the core and the graph closure gives their weak energy realization.

For a domain solution, skew-adjointness gives
$\tfrac{1}{2}\partial_tQ[g]=(\mathcal Lg,\mathcal B\mathcal Lg)_X=0$.
For every $k\in\ker\mathcal B$, also $\partial_t(g,k)_X=0$.
Approximate arbitrary initial data in $X$ by domain data. Strong continuity of $U(t)$ and boundedness of $\mathcal L$ extend both equalities to all data at each time. This proves invariance of $H$ in both time directions.
\end{proof}

\section{Coercivity, bounded evolution and growing modes}\label{lin:index-section}
\index{growing mode!negative index}

By conservation of energy, a bound~$Q[g]\geqslant\gamma\|g\|_X^2$ on~$H$ yields
\begin{equation}
 \|U(t)g\|_X\leqslant\gamma^{-1/2}\|g\|_X,\qquad g\in H,\quad t\in\mathbb R ,
 \label{lin:bound}
\end{equation}
since $Q[g]\leqslant\|g\|_X^2$. This estimate controls the whole group, including its behaviour at the spectral parameter zero. On the backgrounds considered here, nonnegativity alone suffices to exclude growing modes.
A growing radial mode is a solution $e^{zt}g$ with $0\ne g\in D(G)$
and $\operatorname{Re}z>0$. We use the complexified space and the
Hermitian extension of the energy form.

Lin and Zeng's general Hamiltonian index formula accounts for the
contributions of the imaginary spectrum~\cite[Thm.~2.3(iii), Eq.~(2.13)]{LinZeng2017}.
For separable systems their count uses a negative index on a range
space~\cite[Thm.~2.3(ii), Eq.~(2.6)]{LinZeng2022Sep}.
Here the even and odd parts supply the splitting. We derive the count
directly on the transport domain.

\begin{theorem}[Radial growing-mode count]\label{lin:mode-count}
Under the fixed-star hypotheses of this chapter, the total multiplicity of growing radial energy modes is $n^-(Q|_H)$. The growing eigenvalues are real, positive and semisimple.
\end{theorem}
\begin{proof}
On $D(\mathcal B^2)$ define
\begin{equation*}
 A=-\mathcal B\mathcal L\mathcal B=-\mathcal B^2-J_f^*J_f.
\end{equation*}
Indeed $\mathcal B K\mathcal B=-J_f^*J_f$ in the pairing on $D(\mathcal B)$, and $KX\subset D(\mathcal B)$ gives the stated product domain. Thus $A$ is a bounded self-adjoint perturbation of $-\mathcal B^2$ with closed form $Q[\mathcal B u]$ on $D(\mathcal B)$~\cite[Thms.~2.13 and~6.4]{TeschlQM2009}. The index of this form equals $n^-(Q|_H)$. To see the nontrivial inequality, approximate a basis of any finite-dimensional strictly negative subspace of $H$ by range vectors. More explicitly, if $e_1,\ldots,e_d$ is an orthonormal basis of this subspace, take $\mathcal B u_{i,n}\to e_i$ in $X$. The matrices
\[
 \bigl(Q[\mathcal B u_{i,n},\mathcal B u_{j,n}]\bigr)_{i,j}
       \longrightarrow \bigl(Q[e_i,e_j]\bigr)_{i,j}
\]
converge in matrix norm. For large $n$ the largest eigenvalue on the left is still negative, so the $u_{i,n}$ span a $d$-dimensional space on which $Q[\mathcal B\,\cdot\,]$ is negative definite. The reverse inequality follows by applying $\mathcal B$ to a negative subspace of its form domain. Since $K$ is compact, the index is finite. The spectral theorem~\cite[Sect.~3.1]{TeschlQM2009} therefore gives an orthonormal basis of eigenvectors for the finite-dimensional negative spectral subspace of $A$.

Under momentum reversal $\mathcal B$ exchanges parity, $K$ annihilates odd functions, and $J_f$ annihilates even ones by~\eqref{lin:flux}. Thus $A$ preserves parity and is nonnegative on the even sector. If $A\psi=-\omega^2\psi$, $\omega>0$, then $\psi$ is odd and
\begin{equation*}
 g_\pm=\psi\pm\omega^{-1}\mathcal B\psi,\qquad
 Gg_\pm=\pm\omega g_\pm .
\end{equation*}
Both terms belong to $H$ since $\omega^2\psi=\mathcal B\mathcal L\mathcal B\psi$. Conversely, for $Gg=z g$ with $\operatorname{Re}z>0$, the odd part $\psi$ is nonzero and $\mathcal B\psi=z g_{\rm even}\in D(\mathcal B)$. The odd equation gives $A\psi=-z^2\psi$. By self-adjointness $z$ is positive real, and the displayed reconstruction recovers $g$. For a generalized eigenvector $(G-z)v=g$ the two parity equations read
\[
 \mathcal Bv_{\rm odd}=zv_{\rm even}+g_{\rm even},\qquad
 \mathcal B\mathcal Lv_{\rm even}=zv_{\rm odd}+\psi .
\]
The first puts $v_{\rm odd}$ in $D(\mathcal B^2)$. Applying $-\mathcal B\mathcal L$ to it and using $\mathcal B\mathcal Lg_{\rm even}=z\psi$ gives $(A+z^2)v_{\rm odd}=-2z\psi$. Pairing with $\psi\in\ker(A+z^2)$ gives $0=-2z\|\psi\|_X^2$, a contradiction. This proves the count and semisimplicity. For $\operatorname{Re}z\ne0$ we have $z\in\rho(\mathcal B)$ by skew-adjointness, so
\[
 z-G=\bigl[I+\mathcal B K(z-\mathcal B)^{-1}\bigr](z-\mathcal B).
\]
The operator in brackets is the identity plus a compact operator, hence Fredholm of index zero~\cite[Thm.~6.6]{BrezisFA}. The norm of the compact term is at most $\|\mathcal B K\|/|\Re z|$. Thus the bracket is invertible far enough into either half-plane. The analytic Fredholm theorem~\cite[Thm.~VI.14]{ReedSimonI} shows that these eigenvalues are isolated with finite algebraic multiplicity. The chain calculation therefore counts the dimensions of the Riesz subspaces.
\end{proof}

To pass from~$\operatorname{Ran}\mathcal B$ to its closure, it suffices to approximate a basis of a finite-dimensional negative subspace. Thus the formula remains valid when the range is not closed. The negative index on the larger space defined by the mass and number constraints can change while the number of growing modes remains zero.

We use $n_{\rm grow}$ for this count, including multiplicity.
The argument for~$z\ne0$ leaves open the possible lengths of Jordan chains at zero.
Chapter~\ref{ch:early} applies the theorem after smoothing a discontinuous
auxiliary law. For equilibria obtained by rescaling both actions, Proposition~\ref{actnew:modes}
checks the transport domain and the odd reduction in the relevant
weighted space. At the critical star $q$ vanishes at the edge like
the fourth root of the energy deficit.

\section{Bounded evolution and the eigenvalue zero}\label{lin:zero}
\index{stability!bounded group}\index{zero frequency!growth at}
How does a lower bound for $Q$ on $H$ control the motion of an arbitrary $g\in X$? The orthogonal projection of $U(t)g$ onto $\ker\mathcal B$ is independent of $t$. Thus the \emph{increment} $U(t)g-g$ lies in $H$, and we can apply the lower bound to this difference. For the converse we shall use time averages. For a bounded group the averages fix each stationary vector and tend to zero on the range of the generator.

\begin{theorem}[Bounded evolution]\label{lin:stability-levels}
The following conditions are equivalent at a fixed star:
\begin{enumerate}[label=\textup{(\roman*)},nosep]
 \item $Q[g]\geqslant\gamma\|g\|_X^2$ on $H$ for some $\gamma>0$;
 \item $U(t)|_H$ is bounded uniformly for $t\geqslant0$;
 \item $U(t)$ is bounded on $X$ uniformly for $t\in\mathbb R$.
\end{enumerate}
In \textup{(i)} the full group has norm at most $1+2\|\mathcal L\|/\gamma$.
If $Q|_H\geqslant0$ has a nonzero radical, there is no growing mode, but the
group is unbounded on $H$. In this case
\[
 \|U(t)|_H\|\leqslant C(1+|t|),\qquad \|U(t)\|_{X\to X}\leqslant C(1+t^2).
\]
\end{theorem}
\begin{proof}
For $g\in D(G)$ and $v\in\ker\mathcal B$ we have $(GU(t)g,v)_X=-(\mathcal L U(t)g,\mathcal Bv)_X=0$. Integrating in time and then using density gives $(U(t)g-g,v)_X=0$ for arbitrary~$g$. Thus the increment $w=U(t)g-g$ belongs to~$H$, even when the initial perturbation does not.
Under \textup{(i)}, energy conservation yields
\[
 \gamma\|w\|^2\leqslant Q[w]=-2\Re Q[g,w]
             \leqslant 2\|\mathcal L\|\|g\|\,\|w\|.
\]
The triangle inequality gives the asserted bound on $U(t)g=g+w$, proving \textup{(iii)} and hence \textup{(ii)}. A negative
direction contradicts \textup{(ii)} by Theorem~\ref{lin:mode-count}.

Suppose $Q|_H\geqslant0$. Its radical $Z$ is finite dimensional, and on
$H\ominus Z$ the form is coercive, since the compression is the
identity minus a compact operator. Each $y\in Z$ satisfies
$\mathcal Ly\in H^\perp=\ker\mathcal B$. Hence $y=\mathcal Ly+Ky\in
D(\mathcal B)$ and $Gy=0$. Also $y$ is even, since the odd block is the
identity. Approximate $y$ by $\mathcal B h_j$ with $h_j$ odd; subtracting
their projections onto $\ker\mathcal B$ leaves odd domain vectors in $H$
and does not change the images. Thus $y=\lim G h_j$. Under \textup{(ii)}
the means $T^{-1}\int_0^T U(t)\,dt$ are uniformly bounded on $H$.
For fixed~$j$ they send $Gh_j$ to $(U(T)h_j-h_j)/T\to0$ as $T\to\infty$. Their uniform bound extends this convergence to the closure of the range of $G$ on~$H$, hence to~$y$. But every mean fixes~$y$, so $y=0$. This proves \textup{(i)}.

For the remaining bounds put $S=U(1)$ or $U(-1)$. For $h\in H$ the
component of $S^j h$ perpendicular to $Z$ has norm at most $C\|h\|$ by
conservation. Since $S-I$ annihilates $Z$, consecutive iterates differ
by at most $C'\|h\|$. Summation gives the linear bound. For $g\in X$ use
$S^ng=g+\sum_{j=0}^{n-1}S^j(S-I)g$ and $(S-I)g\in H$. Local boundedness
covers the remaining fractions of a unit of time.
\end{proof}

At a star with a nonzero radical and $Q|_H\geqslant0$, the contradiction in the proof comes from a vector which is both stationary and in the closure of the range of $G|_H$. At the critical star of Chapter~\ref{ch:critical} we can solve $Gh=y$ for the stationary mode $y$ itself. The solution with initial value $h$ is then $h+ty$.

\begin{table}[htbp]
\caption{Radial stability at a given star. The first three rows use the fixed-star hypotheses of Theorems~\ref{lin:mode-count} and~\ref{lin:stability-levels}.}
\label{lin:tests}
\smallskip
\centering\small
\renewcommand{\arraystretch}{1.16}
\begin{tabularx}{\linewidth}{@{}>{\raggedright\arraybackslash}p{.335\linewidth}X@{}}
\toprule
Energy on $H$ & Linearized evolution \\ \midrule
$Q$ coercive & The group is uniformly bounded in time on $X$. Boundedness on $H$ for positive times alone implies coercivity.\\
$Q\geqslant0$ with nonzero radical & There is no growing mode. The group is unbounded on $H$, with at most linear growth on $H$ and at most quadratic growth on $X$.\\
$n^-(Q|_H)>0$ & The negative index counts exponentially growing modes with multiplicity.\\
\midrule
Nonlinear problem & What is tested \\ \midrule
Orbital stability & Do all sufficiently small admissible perturbations stay close to the orbit of the equilibrium for all future times in the specified topology?\\
A collapse or survival test & What happens to a given finite-amplitude perturbation over the time interval of the computation? See the individual tests in Table~\ref{hist:family-table}.\\
\bottomrule
\end{tabularx}
\end{table}

To use the bound on $X$ along a sequence, we also need to control $\|\mathcal L\|$ as the star varies. Near the Newtonian end the matter radius can become arbitrarily large.

\begin{lemma}[A bound independent of the radius]\label{lin:field-uniform}
For isotropic stars with $\kappa\leqslant K_0<\infty$, $\|\mathcal L\|$ is bounded
by a constant depending only on $K_0$.
\end{lemma}
\begin{proof}
Density decreases outwards. For $s\leqslant r\leqslant R$ we have
$m(s)\geqslant m(r)(s/r)^3$. Integrating $\mu'\geqslant m/[r(r-2m)]$ from the
centre gives $\mu(r)-\mu(0)\geqslant\lambda(r)/2$. Hence $\lambda\leqslant2K_0$,
$\mu\geqslant-3K_0$ by exterior matching, and $r\mu'\leqslant e^{4K_0}$ since
$4\pi r^3p\leqslant m$. These bounds extend to the exterior. In particular
$c_{\rm grav}\leqslant C(K_0)/r^2$.

The zero extension of $F$ is absolutely continuous on the sampled
energy interval. Apply the fundamental theorem of calculus along
$r\mapsto e^{\mu(r)}\epsv$ and Tonelli's theorem to the nonnegative
integrand. This gives $-\rho'=\mu'e^\mu\int q\epsv^2\,dv$ almost
everywhere, with no surface term. For $\beta$ in~\eqref{var:compact-condition}
use $\mu'\geqslant m/r^2$. Writing
$w(s)=4\pi s^3\rho(s)/m(s)$, integration by parts gives
\[
 \beta(r)\leqslant4\pi e^{3K_0}\int_0^r\frac{s^4}{m(s)}(-\rho'(s))\,ds
 \leqslant e^{3K_0}\int_0^r w(s)(4-w(s))\,ds\leqslant4e^{3K_0}r .
\]
The central boundary term vanishes; the upper term is nonpositive.
Extend $\rho$ by zero. Put $D(s)=4\pi s^2\int e^\lambda |g|^2/q\,dv$.
Cauchy--Schwarz with weights $\sqrt s$ and $1/\sqrt s$ yields
\[
 |m_g(r)|^2\leqslant \int_0^r\sqrt s D(s)\,ds\int_0^r s^{-1/2}\,d\beta(s)
 \leqslant8e^{3K_0}\sqrt r\int_0^r\sqrt s D(s)\,ds .
\]
Integration against $c_{\rm grav}$ and
$\int_s^\infty r^{-3/2}dr=2/\sqrt s$ give the uniform bound for
$\mathcal F$, hence for $I-\mathcal F^*\mathcal F$.
\end{proof}

In Chapter~\ref{ch:responses} we use bounded forms and finitely many conserved differentials to prove coercivity on the accessible space. Conservation of energy in Proposition~\ref{lin:closed-group} then gives a bound for the evolution at all times.

\chapter[Static Responses and Constrained Quadratic Forms]{Static Responses\\and Constrained Quadratic Forms}\label{ch:responses}

A tangent to a family of steady states solves the static linearized equations. A vector in the radical of the constrained Hessian pairs to zero with every perturbation that preserves mass and particle number to first order. Introducing two scalar multipliers reduces these two conditions to the same radial initial value problem. This identifies the radical of the restricted form even where the derivative of the cutoff energy vanishes.

\section{Static responses to changes in the two parameters}\label{resp:parameters}
\index{static response!parameter derivatives}

Use the fixed microscopic profile~$\Phi$ and amplitude~$A_0$ of Chapter~\ref{ch:conservation}. On $\Omega$ write $f=A_0\Phi(a(1-E/E_0))$ with $a>0$, $q=-\partial_E f>0$ and $\mu(\infty)=0$. We work locally on a differentiable family of regular isotropic stars with compact matter support, parametrized by~$(\kappa,a)$. We assume that the profile is $C^1$ on the occupied interval and vanishes at the cutoff. The moments and their first parameter derivatives must extend to the centre and the surface with the regularity required by the equations there. These hypotheses hold for analytic profiles with a simple zero at the cutoff and for the auxiliary kinetic polytrope with exponent one. For the proofs of norm continuity and separation by conserved quantities we specify the extra regularity at the points where it is used.

Set $t=\partial_\kappa f$, $t_a=\partial_a f$, $c=\partial_\kappa\log E_0$ and $d=\partial_a\log E_0$. We call~$t$ and~$t_a$ the static responses to changes in~$\kappa$ and~$a$, respectively. We take the derivatives at fixed~$x,v$ and include the variation of the metric. Direct differentiation gives
\begin{equation}
 t/q=E(c-\mu_\kappa),\qquad
 t_a/q=E_0/a+E(d-a^{-1}-\mu_a).
 \label{resp:micro}
\end{equation}
Here $q=A_0a\Phi'(a\eta)/E_0$ and, at fixed $(x,v)$, $\partial_i\eta=(E/E_0)(\partial_i\log E_0-\partial_i\mu)$ for $i=\kappa,a$. Thus $\partial_i f/q=E(\partial_i\log E_0-\partial_i\mu)+\mathbf1_{i=a}(E_0-E)/a$ on $\Omega$. The zero trace removes the boundary term from differentiation of the moving support. For each star with positive parameter values, both ratios are bounded. The estimate for the momentum integral in Sect.~\ref{resp:continuity-section} gives $\iint_\Omega q<\infty$, so $t,t_a\in X$. The constant $E_0/a$ in the second response comes from varying the dilation parameter~$a$ at fixed~$E$ and~$E_0$. In particular it cannot be obtained by varying the lapse alone.

To compute the action of $Q$ on these vectors, consider an arbitrary static response with normalized lapse variation $\xi$ and write its particle part as
\begin{equation}
 g/q=\beta+E(\alpha-\xi),\qquad
 U_g(r)=\int_r^\infty c_{\rm grav}(s)m_g(s)\,ds .
 \label{resp:affine}
\end{equation}
Here $\alpha,\beta$ are constants and the field variables obey the linearized radial constraints. Integration by parts in $w$ gives
$\int qw^2/\epsv\,dv=e^{-\mu}n$ and $\int qw^2\,dv=e^{-\mu}(\rho+p)$.
Hence $p_g=\beta e^{-\mu}n+(\alpha-\xi)(\rho+p)$. Substitution into~\eqref{var:lapse-at-radius} gives
\begin{equation}
 e^{\mu+\lambda}(\alpha-\xi)=\alpha+U_g+\beta V_N .
 \label{resp:Volterra}
\end{equation}
Indeed the derivative of the left side is $-c_{\rm grav}m_g-4\pi r e^{3\lambda}\beta n$, and the values at infinity agree. In particular the upper limit in $U_g$ includes the vacuum field. Multiplying~\eqref{resp:affine} by $e^\lambda h$ and using~\eqref{resp:Volterra} gives
\[
 (g,h)_X=\iint \bigl[\beta e^\lambda+
                \epsv(\alpha+\beta V_N+U_g)\bigr]h\,dx\,dv .
\]
By Fubini, $\iint\epsv h U_g\,dx\,dv=\int_0^\infty c_{\rm grav}(s)m_g(s)m_h(s)\,ds$. Subtracting this term leaves $\alpha DM[h]+\beta DN[h]$ by~\eqref{var:constraint-gradients}. Inserting~\eqref{resp:micro} therefore yields
\begin{equation}
 Q[t,\cdot]=cDM,\qquad
 Q[t_a,\cdot]=(d-a^{-1})DM+(E_0/a)DN .
 \label{resp:normal}
\end{equation}

\section{Completeness of the two static responses}\label{resp:completeness-section}
\index{static response!completeness}

\begin{proposition}\label{resp:complete}
The inverse image under the energy form of $\operatorname{span}(DM,DN)$ is $\operatorname{span}(t,t_a)$, and this response space has dimension two. If $c=0$, then $M_\kappa\ne0$.
\end{proposition}
\begin{proof}
Suppose $Q[g,\cdot]=\alpha DM+\beta DN$. Writing out the Riesz representatives from~\eqref{var:constraint-gradients} gives the almost-everywhere identity
\begin{equation*}
 g/q=\beta+\epsv e^{-\lambda}(U_g+\alpha+\beta V_N).
\end{equation*}
The energy norm controls the enclosed mass by
\[
 |m_g(r)|\leqslant \|g\|_X
 \left(\iint_{|x|<r}\epsv^2 q e^{-\lambda}\,dx\,dv\right)^{1/2}
 \leqslant C r^{3/2}\|g\|_X .
\]
Thus $|c_{\rm grav}(s)m_g(s)|\leqslant C s^{-1/2}\|g\|_X$ at the centre, and $U_g$ has a finite limit there. The identity now bounds $\|g/q\|_\infty$, so $|m_g(r)|\leqslant\|g/q\|_\infty\iint_{|x|<r}\epsv q\,dx\,dv=O(r^3)$. Define $\xi$ by~\eqref{resp:Volterra}. Differentiation gives the static lapse constraint and $g$ then has the form~\eqref{resp:affine}. In vacuum $V_N=0$, $U_g=DM[g]/(r-2M)$ and $\mu+\lambda=0$, whence $\xi=-DM[g]/(r-2M)$ and $\xi(\infty)=0$.

Let $\dot a=a\beta/E_0$ and $\theta=\alpha+\beta/E_0-\xi$. The particle response becomes $g=qE\theta+\dot a f_{a|y}$ with $f_{a|y}=q(E_0-E)/a$. The derivatives of the local matter functions below hold $y$ or $a$ fixed as indicated by their subscripts. Differentiating $m'=4\pi r^2\rho(y,a)$ and the equation for $y$ gives
\begin{align}
 m_g'&=4\pi r^2(\rho_y\theta+\rho_a\dot a),\nonumber\\
 \theta'&=-\frac{1+8\pi r^2p}{(r-2m)^2}m_g
       -\frac{4\pi r^2}{r-2m}(p_y\theta+p_a\dot a),\qquad m_g(0)=0 .
 \label{resp:ode}
\end{align}
Thus the two regular data are $\theta(0)$ and $\dot a$. For two solutions with the same data put $D(r)=\sup_{s\leqslant r}|\Delta\theta(s)|$. On a short central interval $s-2m(s)\geqslant s/2$ and the matter derivatives are bounded. Hence
\begin{align*}
 |\Delta m(s)|&\leqslant 4\pi\|\rho_y\|_\infty D(s)\int_0^s u^2\,du
                 \leqslant C s^3D(s),\\
 |\Delta\theta'(s)|&\leqslant C s^{-2}|\Delta m(s)|+Cs|\Delta\theta(s)|
                 \leqslant C s D(s).
\end{align*}
Since $\Delta\theta(0)=0$, integration yields $D(r)\leqslant C r^2D(r)/2$. Choosing $Cr^2/2<1$ forces both differences to vanish. Ordinary uniqueness extends it through the transverse surface and into the exterior. The actual responses have data $(1,0)$ and $(0,1)$, so they generate all solutions. Their particle parts are independent: if a combination is zero, its normalized metric variations vanish, and the constant and energy coefficients of~\eqref{resp:affine} vanish on each occupied ball in momentum space. This forces $\dot a=0$ and $\theta(0)=0$. Finally if $c=M_\kappa=0$, both $\theta$ and the enclosed mass variation of the $\kappa$ response vanish in the exterior. Backward uniqueness with $\dot a=0$ contradicts $\theta(0)=1$.
\end{proof}

Consequently the radical on~$V$ consists precisely of the linear combinations~$x t+z t_a$ whose coefficients solve
\begin{equation}
 \begin{pmatrix} M_\kappa&M_a\\N_\kappa&N_a\end{pmatrix}
     \binom{x}{z}=0,\qquad J=M_\kappa N_a-M_aN_\kappa .
 \label{resp:det}
\end{equation}
Indeed the annihilator of $V$ is the span of the two independent constraint differentials. Proposition~\ref{resp:complete} then applies. On a fixed-number graph with $N_a\ne0$ the radical is one-dimensional exactly when $J=0$. The two columns in~\eqref{resp:det} are the restrictions of $(DM,DN)$ to the two static responses. Since the second column has $N_a\ne0$, a vanishing determinant leaves exactly the line generated by $t-(N_\kappa/N_a)t_a$. This argument works even at $c=0$.

\section{Compact field operators and the constraint projections}\label{resp:continuity-section}
\index{field operator!compactness}

Consider a regular star with positive parameter values. Suppose that~$q$ is uniformly bounded on nearby occupied sets, that all these sets lie in a common bounded box in phase space and that the backgrounds and their first derivatives vary continuously away from the cutoff surface. These conditions hold locally for the simple cutoff, including the normalized limiting shape at positive $\kappa$. The isometry $g=\sqrt q e^{-\lambda/2}h$ puts the occupied part of the energy on ordinary $L^2_{\sph}$ of the box. Extend $q$ by zero and use the identity form on the complement. With $\mathcal Fg=\sqrt{c_{\rm grav}}\,m_g$ the new field kernel is
\begin{equation}
 \sqrt{c_{\rm grav}(s)}\,\mathbf1_{|x|<s}\epsv
         \sqrt{q(x,v)}\,e^{-\lambda(|x|)/2} .
 \label{resp:kernel}
\end{equation}
Denote this kernel on the fixed box by $k_\tau(s,x,v)$ at parameter $\tau$. With $\bar R$ a common support radius and $\bar v$ a common momentum bound, $|k_\tau|^2\leqslant Cs^{-2}\mathbf1_{\{|x|<\min(s,\bar R),\,|v|<\bar v\}}$. Its majorant is integrable since
\[
 \int_0^\infty \frac{\min(s,\bar R)^3}{s^2}\,ds
 =\int_0^{\bar R}s\,ds+\bar R^3\int_{\bar R}^\infty s^{-2}\,ds<\infty.
\]
Pointwise convergence off the cutoff now gives
\begin{equation*}
 \|\mathcal F_\tau-\mathcal F_{\tau_0}\|_{\rm HS}^2
 =\iiint |k_\tau-k_{\tau_0}|^2\,ds\,dx\,dv\longrightarrow0\,.
\end{equation*}
This estimate includes the exterior field. Appendix~\ref{app:operators} gives the corresponding argument for a moving mass kernel.

With~$A_0$ and~$\Phi$ fixed we can also allow $q$ to be unbounded at the cutoff.
Retain the common box and the continuity assumptions away from the cutoff.
With $z=a(1-e^{-y}\epsv)$ the change of variables at fixed $r$ gives
$q\,|d\epsv|=A_0 e^{-\mu}\Phi'(z)\,|dz|$. Since
$dv=4\pi\epsv |v|\,d\epsv$ after angular integration, we obtain, for
each fixed $j\geqslant0$ and all sufficiently small $d>0$,
\[
 \sup_r\int_{0<z<d} q\epsv^j\,dv \leqslant C_j\int_0^d\Phi'(z)\,dz=C_j\Phi(d).
\]
The constants are uniform near the given positive parameter.
In particular, the part of the squared Hilbert--Schmidt norm from this
layer is bounded by $C\Phi(d)\int_0^\infty s^{-2}\min(s,\bar R)^3\,ds$.
The transformed gradients of the mass, particle number and any fixed smooth angular Casimir are products of~$\sqrt q$ and bounded factors, by~\eqref{co:gradient} and
\eqref{co:potential}. Dominated convergence applies to the integral terms because they involve the profile itself. The squared $L^2$
norm of each gradient on the layer is thus $O(\Phi(d))$.
For fixed $d$ the truncated weights on $z\geqslant d$ are locally uniformly
bounded and converge off a level set of phase measure zero.
Dominated convergence followed by $d\downarrow0$ proves the asserted
norm convergence for the field map and the gradients.

For a finite set of independent constraint gradients, assemble the transformed gradients as columns of $D:\mathbb R^m\to L^2_{\sph}$. Their local and integrated terms converge in $L^2$ by the same bounded-support argument. Orthogonal projection onto their common kernel is
\begin{equation*}
 P=I-D(D^*D)^{-1}D^* .
\end{equation*}
Independence at the base point ensures norm-continuity of $P$ nearby. For $V$, independence follows from the momentum dependence of $e^\lambda/\epsv+V_N(r)$ at an occupied radius. The operator $I-P\mathcal F^*\mathcal F P$ carries the compressed form on the common kernel and the identity on its orthogonal complement. Thus the negative spectral subspace has locally constant dimension wherever the constrained radical is zero, by continuity of the separated spectral projection~\cite[Chap.~IV, Thm.~3.16]{KatoPT}. A nonnegative compression with a one-dimensional radical has a positive gap on the orthogonal complement of that line. Both conclusions hold on the fixed phase box, so we can compare nearby stars without identifying their orbit spaces.

\section{An exact index formula at fixed particle number}\label{resp:schur-section}
\index{negative index!fixed particle number}
It is easier to release the mass constraint for one calculation than to
differentiate the two-constraint projection. Use an oriented regular arc
$s\mapsto(\kappa(s),a(s))$ of the level $N=N_*$, with nonvanishing
velocity and $(N_\kappa,N_a)\ne(0,0)$. At a fold $N_a=0$ the arc remains regular, as in Figure~\ref{cont:fold}. Put $Y_N=\ker DN$, $V=Y_N\cap\ker DM$ and
\[
 u=\dot\kappa\,t+\dot a\,t_a,\quad D_0=DM[u]=-N_*\dot{\widehat b},\quad
 h=c\dot\kappa+(d-a^{-1})\dot a,\quad j=E_0\dot a/a .
\]
Thus $Q[u,\cdot]=hDM+jDN$. The dot always follows the oriented arc.

\begin{proposition}[Continuation along a level set of the particle number]\label{resp:continue}
Assume the two-response classification and the common-space continuity above
along a regular $C^1$ arc. Suppose $\dot{\widehat b}>0$ and $Q|_V$ is coercive
initially. On every initial subinterval on which $\dot{\widehat b}\geqslant0$, $Q|_V$ is nonnegative.
It is coercive at positive slope and has radical $\mathbb R u$ at zero slope.
In a neighbourhood of each stationary point of this subinterval,
\[
 n^-(Q|_V)=\mathbf1_{\{\dot{\widehat b}<0\}} .
\]
In particular the index is one just past a strict peak with a negative
right-hand slope on a punctured interval.
\end{proposition}
\begin{proof}
The responses tangent to the level~$N=N_*$ form exactly the line
$\mathbb R u$. By Proposition~\ref{resp:complete} the radical on $Y_N$
is this line if $h=0$, and zero otherwise. The radical on $V$ is the
line if $D_0=0$, and zero otherwise. The two scalars cannot vanish
together. Indeed, if $D_0=0$, pairing $u$ with a response $w$ for which
$DN[w]\ne0$ gives $hDM[w]+jDN[w]=Q[w,u]=0$. If also $h=0$, then
$j=\dot a=0$ and $c=M_\kappa=0$, contrary to Proposition~\ref{resp:complete}.

It is easier to follow the index on the particle-number hyperplane~$Y_N$ first. Imposing the additional mass constraint can remove at most one negative direction. Writing $i(W)=n^-(Q|_W)$, we claim that
\begin{equation}\label{resp:inertia}
 i(Y_N)-i(V)=
 \begin{cases}
   \mathbf1_{\{hD_0<0\}},&D_0\ne0,\\
   1,&D_0=0 .
 \end{cases}
\end{equation}
In the first case $Y_N=V\oplus_Q\mathbb R u$ and $Q[u]=hD_0$.
In the second, choose $v\in Y_N$ with $DM[v]=1$ by independence
of the two constraints. The plane spanned by $u,v$ has Gram determinant
$-h^2<0$. Its $Q$-orthogonal complement in $Y_N$ lies in $V$, and
adjoining $u$ to this complement gives $V$. This proves the formula.

Continue from the coercive interval, keeping $Q|_V\geqslant0$ and $h>0$
at each stationary point encountered. At a limiting parameter the
first property is closed by norm continuity of the compression extended
by the identity. If $D_0<0$, the radical vanishes and the gap persists.
If $D_0=0$, then $h\ne0$ and the compression on $Y_N$ is invertible.
Its index is one by~\eqref{resp:inertia}, hence remains one locally.
If stationary points approach from the left, continuity gives $h>0$
at the limit. Otherwise $D_0<0$ immediately to the left and the same
formula forces $hD_0<0$ there. Again $h>0$ at the limit. Substitution
now gives the asserted local index on both sides. This continues the
two properties to the end of the subinterval, even across intervals of
stationarity.
\end{proof}

\section{Separation by angular Casimirs and persistence of coercivity}\label{resp:detect-section}
\index{angular momentum!test functions}

The mass and particle number constraints allow variations that redistribute particles among angular momenta. To test the tangent to the fixed-number graph at a stationary point, we therefore use angular Casimirs. If all their first variations vanish, the orbit averages must satisfy a common identity at each angular momentum. Two averages on the same shrinking family of orbits determine first the lapse response and then the radial metric response. In the second average a factor $w^2$ vanishes at the circular orbit. We divide by its mean before taking the limit.

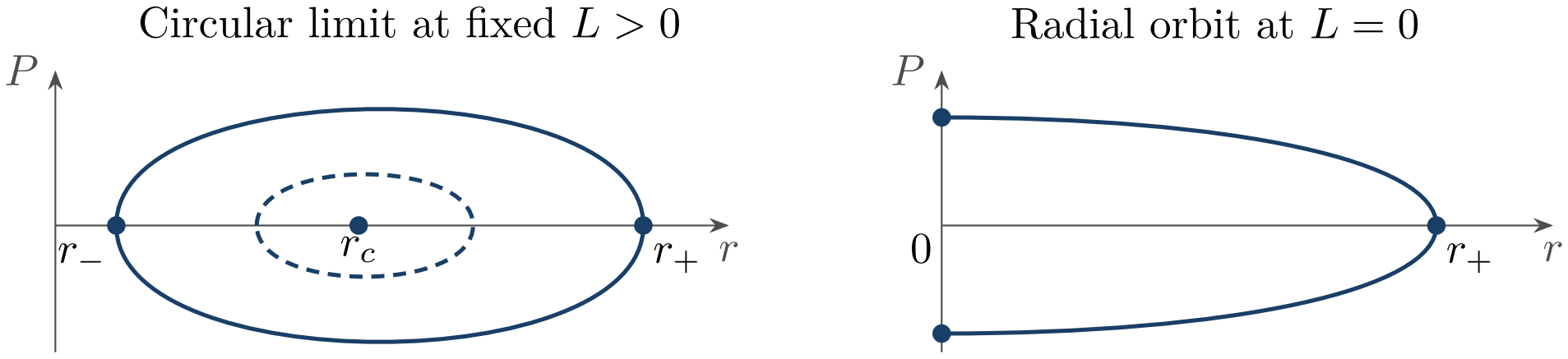
\begin{figure}[H]
\centering
\begin{tikzpicture}[x=1cm,y=1cm,font=\small,
  axis/.style={-{Stealth[length=1.6mm]},thin,black!70},
  orbit/.style={draw=linkblue,line width=.95pt},
  turn/.style={circle,fill=linkblue,inner sep=1.5pt}]
  \begin{scope}
    \node at (2.85,1.63) {Circular limit at fixed $L>0$};
    \draw[axis] (0,0)--(5.42,0) node[below] {$r$};
    \draw[axis] (0,-1.02)--(0,1.25) node[left] {$P$};
    \draw[orbit] (.49,0) .. controls (.49,1.25) and (4.73,1.25) .. (4.73,0)
                       .. controls (4.73,-1.25) and (.49,-1.25) .. (.49,0);
    \draw[orbit,densely dashed] (1.62,0) .. controls (1.62,.55) and (3.36,.55) .. (3.36,0)
                       .. controls (3.36,-.55) and (1.62,-.55) .. (1.62,0);
    \node[turn] at (.49,0) {}; \node[turn] at (4.73,0) {};
    \node[turn] at (2.44,0) {};
    \node[below left,inner sep=2pt] at (.49,-.07) {$r_-$};
    \node[below right,inner sep=2pt] at (4.73,-.07) {$r_+$};
    \node[below,inner sep=1pt] at (2.44,-.05) {$r_c$};
  \end{scope}
  \begin{scope}[xshift=7.13cm]
    \node at (2.20,1.63) {Radial orbit at $L=0$};
    \draw[axis] (0,0)--(4.92,0) node[below] {$r$};
    \draw[axis] (0,-1.02)--(0,1.25) node[left] {$P$};
    \draw[orbit] (0,.87) .. controls (2.35,.87) and (3.98,.52) .. (3.98,0)
                    .. controls (3.98,-.52) and (2.35,-.87) .. (0,-.87);
    \node[turn] at (0,.87) {}; \node[turn] at (0,-.87) {}; \node[turn] at (3.98,0) {};
    \node[below left,inner sep=2pt] at (0,0) {$0$};
    \node[below right,inner sep=2pt] at (3.98,-.07) {$r_+$};
  \end{scope}
\end{tikzpicture}
\caption{Two limits of orbits near the centre in the radial phase plane, drawn schematically. At fixed small $L>0$, lowering the energy towards the circular value shrinks the turning interval to the circular radius $r_c$ (left). The radial orbit on the right illustrates the geometry at $L=0$; the two tests use circular limits alone. The marks at $r=0$ indicate the one-sided limits of $P$ as the particle enters and leaves the centre.}\label{resp:orbit-limits-figure}
\end{figure}

Let $E_c=e^{\mu(0)}$. For $r>0$ the radial momenta are
$P=\pm e^\lambda\sqrt{E^2e^{-2\mu}-1-L/r^2}$.
Figure~\ref{resp:orbit-limits-figure} contrasts the circular and radial limits.
Only the circular limit is needed here.

We use a regular $C^2$ central metric with $\mu'(0)=\lambda'(0)=0$,
$\mu''(0)=2\mu_2$, $\lambda''(0)=2\lambda_2$, a continuous lapse
response $\xi$ and $\nu=\delta\lambda_g=\nu_2r^2+o(r^2)$.
The last assertion follows by integrating the central density response
when it is continuous. The variations are $C^1$ off the centre in this well.

\begin{lemma}[Localization on orbits near the centre]\label{resp:central-localization}
Let $g/q=\beta+E(\alpha-\xi)$ be a normalized static response with the central regularity just stated. There is a central single-well region of regular orbits on which the radial action $I(E,L)$ is differentiable and $I_E>0$. Invert the radial action at fixed~$L$ to obtain the energy~$e(I,L)$. If~$D\mathcal C_\chi[g]=0$ for every smooth admissible test function~$\chi(u,L)$, then the metric variation of this energy satisfies
\begin{equation}
 \dot e(I,L)=\beta+\alpha e(I,L).
 \label{resp:orbit-affine}
\end{equation}
Here the dot denotes differentiation at fixed radial action $I$ and fixed squared angular momentum $L$. The particle energy varies in this differentiation.
\end{lemma}
\begin{proof}
Let $\nu=\delta\lambda_g$, $E_c=e^{\mu(0)}$ and work at fixed canonical $(r,P,L)$, where $P=e^\lambda w$. By~\eqref{var:pullback} the canonical tangent divided by $q$ is $\beta+\alpha E-T_g$ with
\begin{equation*}
 T_g=E\xi-e^\mu(w^2/\epsv)\nu .
\end{equation*}
Write $\xi_c=\xi(0)$. At a positive central density, $\mu_2=2\pi(\rho_c+3p_c)/3>0$. Thus, for sufficiently small $L>0$, the circular-orbit equation $L=r^3\mu'/(1-r\mu')=2\mu_2r^4+o(r^4)$ has precisely one central solution. Indeed, the derivative of
$r^3\mu'/(1-r\mu')$ is $8\mu_2r^3+o(r^3)>0$ there. Taking $E$ sufficiently close to $E_c$ confines the particles to this central well, since $E\geqslant e^{\mu(r)}$ and $\mu$ increases outwards. We use only these orbits.

For the two turning radii $r_\pm$ define the radial action and its inverse by
\begin{equation*}
 I(E,L)=\frac{1}{\pi}\int_{r_-}^{r_+}e^\lambda
          \sqrt{E^2e^{-2\mu}-1-L/r^2}\,dr,\qquad e(I(E,L),L)=E .
\end{equation*}
Differentiate along the metric line $(\mu+s\xi,\lambda+s\nu)$ at fixed $I,L$. The endpoints contribute zero to the action derivative. Put $D=E^2e^{-2\mu}-1-L/r^2$ and $W=Ee^{\lambda-2\mu}/\sqrt D$ between the simple turning points. At fixed $E,L$ the metric derivative and the energy derivative are
\[
 \pi\dot I=\int_{r_-}^{r_+}\!\!e^\lambda
 \left(\nu\sqrt D-\frac{E^2e^{-2\mu}\xi}{\sqrt D}\right)dr
 =-\int_{r_-}^{r_+}\!\!W T_g\,dr,\qquad
 \pi I_E=\int_{r_-}^{r_+}W\,dr .
\]
Here $w^2=D$, and $W$ has an integrable inverse-square-root singularity at each endpoint. Holding $I,L$ fixed therefore gives $\dot e=-\dot I/I_E=\int WT_g\,dr/\int W\,dr$. If the first variations of all angular Casimirs vanished, the product tests $\chi(u,L)=h(L)\int_0^u k(z)\,dz$ would give
\begin{equation*}
 8\pi^3\iint h(L)k(F(E))\,q(E)I_E(E,L)
        [\beta+\alpha E-\dot e(I(E,L),L)]\,dE\,dL=0 .
\end{equation*}
The constant is the reduced volume $4\pi^2\,dr\,dP\,dL$ times $2\pi I_E$ after integration over both momentum signs and radius, with the factor $I_E$ retained inside the integral. Here $qI_E>0$ and $F$ is strictly decreasing. Smooth product tests localized in rectangles of regular orbits show that $\dot e=\beta+\alpha e$ there, pointwise by continuity.
To justify localization, take $h$ supported in a compact positive-$L$ interval and $k$ in a compact subinterval of occupied phase densities corresponding to regular central energies. Then $\chi(u,L)=h(L)\int_0^u k(z)\,dz$ obeys $\chi(0,L)=0$, has bounded derivatives on the occupied range, and defines a continuous differential on $X$. Since $F$ is strictly decreasing, these tests separate the energy coordinate as well as $L$. They are genuine Casimir tests, rather than a formal condition on a point orbit.
\end{proof}

\begin{lemma}[Two orbit averages in the circular limit]\label{resp:axis-limits}
Write $C(r)=1-r\mu'(r)$, $E_{\rm cir}(r)=e^\mu/\sqrt C$ and
\[
 B(r,E)=\frac{e^{-\mu(r)}}{\sqrt{C(r)}+e^{\mu(r)}/E}.
\]
If~\eqref{resp:orbit-affine} holds, then at every sufficiently small $r>0$
\[
 \xi(r)=\alpha+\beta/E_{\rm cir}(r),\qquad
 \nu(r)=-\beta r(B_r+\lambda' B)(r,E_{\rm cir}(r)),
\]
where $B_r$ is taken at fixed $E$.
\end{lemma}
\begin{proof}
Let $\langle\cdot\rangle$ be the average in coordinate time on a regular
orbit near the centre and put $U=w^2/\epsv^2$. The identity reads
$\langle\xi-\alpha-\beta/E-\nu U\rangle=0$.
At fixed small $L>0$ the turning points coalesce as $E$ decreases
to its circular value. Since $U$ tends uniformly to zero, this gives the
first formula. Such circles fill a punctured central interval.

On an orbit inside this interval the first formula yields
$\xi-\alpha-\beta/E=\beta B(C-e^{2\mu}/E^2)$.
Hamilton's equations for $E=e^\mu(1+e^{-2\lambda}P^2+L/r^2)^{1/2}$ give
\[
 \frac{d}{dt}\frac{rP}{E}=C-e^{2\mu}/E^2+r\lambda'U,\qquad
 \frac{rP}{E}\frac{dr}{dt}=rU .
\]
The mean derivative of $BrP/E$ vanishes. Subtracting $\beta$ times
this identity from the orbit equation gives
$\langle[\nu+\beta r(B_r+\lambda' B)]U\rangle=0$.
Divide by $\langle U\rangle>0$. The resulting probability averages
converge to the value at the circular radius by continuity and shrinking
support. This proves the second formula.
\end{proof}

\begin{lemma}[Coefficients in the expansion at the centre]\label{resp:central-coefficients}
With $\delta=\beta/E_c$, the two identities imply
\begin{equation}\label{resp:forced-coefficients}
 \xi_c=\alpha+\delta,\qquad \nu_2=\delta(\mu_2-\lambda_2).
\end{equation}
\end{lemma}
\begin{proof}
At a circle $B_r/B=-3\mu'/2-C'/(4C)$. Indeed the two terms in the
denominator of $B$ agree there, but must be differentiated separately.
Since $C'=-4\mu_2r+o(r)$ and $\mu'=2\mu_2r+o(r)$, we have
$B_r/B=-2\mu_2r+o(r)$. Now $B\to1/(2E_c)$ and
$\lambda'=2\lambda_2 r+o(r)$. Apply Lemma~\ref{resp:axis-limits}.
\end{proof}

\begin{lemma}[Detecting nonzero static responses]\label{resp:detect}
At a regular star satisfying the central regularity above, each nonzero solution of~\eqref{resp:affine} and the normalized linearized field equations has $D\mathcal C_\chi[g]\ne0$ for some smooth test function~$\chi(u,L)$ with $\chi(0,L)=0$.
\end{lemma}
\begin{proof}
Suppose every such differential vanished. Lemmas~\ref{resp:central-localization}--\ref{resp:central-coefficients} give~\eqref{resp:forced-coefficients}. Set $\delta=\beta/E_c$.
At the centre, $\xi_c=\alpha+\delta$ gives $g(0,v)=\beta q(E_c\epsv)(1-\epsv)$. With $K_c=E_0/E_c$ and $D(z)=4\pi z^2\sqrt{z^2-1}$, integration of $\epsv g$ and the identity $dF(E_c z)/dz=-E_c q(E_c z)$ give
\begin{equation*}
 \rho_g(0)=-\delta\int_1^{K_c}F(E_c z)
              [D(z)+(z-1)D'(z)]\,dz .
\end{equation*}
Indeed $\rho_g(0)=\delta\int_1^{K_c}(z-1)D(z)\,\partial_zF(E_c z)\,dz$. Its boundary term $[(z-1)D(z)F(E_c z)]_1^{K_c}$ vanishes since $F(E_0)=0$ and $D(1)=0$. Use $\nu_2=4\pi\rho_g(0)/3$, $\lambda_2=4\pi\rho_c/3$ and the formula for $\mu_2$ above. If $\delta\ne0$, the identity for $\nu_2$ would give
\begin{equation*}
 \rho_c+3p_c+2\int_1^{K_c}F(E_c z)(z-1)D'(z)\,dz=0.
\end{equation*}
The central density is positive and the other terms are nonnegative. Hence $\beta=0$ and $\theta(0)=\dot a=0$ in~\eqref{resp:ode}. Regular-centre uniqueness gives $g=0$. This proves separation by contradiction.
\end{proof}

\begin{corollary}\label{resp:persistence}
Assume the local norm continuity of the field map and the constraint gradients described in Sect.~\ref{resp:continuity-section}. Suppose $Q|_V\geqslant0$ and its radical consists of static responses separated as above. There are a parameter neighbourhood and $\gamma>0$ on which $Q[g]\geqslant\gamma\|g\|_X^2$ for all $g\in H$.
\end{corollary}
\begin{proof}
The radical is finite-dimensional by compactness. The restrictions of the differentials~$D\mathcal C_\chi$ span its dual, since otherwise a nonzero vector in the radical would annihilate all of them. Choose a basis of these restrictions. Intersect $V$ with the kernels of the chosen differentials to obtain $W$. If $w\in W$ satisfies $Q[w]=0$, every $z\in V$ and $\tau\in\mathbb R$ satisfy $0\leqslant Q[w+\tau z]=2\tau Q[w,z]+\tau^2Q[z]$. Thus $Q[w,z]=0$ for all $z\in V$, so $w$ belongs to the radical and hence vanishes. Compactness gives a gap on $W$. To prove independence of the combined constraints, restrict a linear relation among them to the radical. The mass and particle number differentials vanish there, so independence of the chosen restrictions forces all the coefficients of~$D\mathcal C_\chi$ to vanish. The remaining two coefficients vanish by independence of the mass and particle number differentials on the full space~$X$. Keep the same test functions at nearby stars. Their gradient projections and the energy operator are norm-continuous, so the compressed gap persists, with a smaller constant. Each nearby $H$ is contained in its respective $W$ by~\eqref{var:physical-constraints}. This proves the assertion.
\end{proof}

\paragraph{A coercivity bound with one additional constraint.}
At a stationary point where the radical is one-dimensional, choose a unit tangent~$u$ and a continuous linear functional~$\ell$ with~$d=\ell(u)\ne0$. If $Q[z]\geqslant c\|z\|_X^2$ for $z\in V\cap u^\perp$, then
\begin{equation}
 Q[g]\geqslant \frac{c}{1+\|\ell|_{V\cap u^\perp}\|^2/|d|^2}\,\|g\|_X^2,
 \qquad g\in V\cap\ker\ell .
 \label{resp:detector-gap}
\end{equation}
Indeed write $g=su+z$. Since $u$ lies in the radical on~$V$, $Q[g]=Q[z]$; the equation $sd+\ell(z)=0$ bounds $|s|$ by $\|\ell|_{V\cap u^\perp}\|\|z\|/|d|$. The lower bound depends on the energy gap transverse to the tangent and on how well the functional separates the tangent from its kernel. It requires no norm continuity of the projection onto the full accessible space.

Starting with a coercive form on the mass and number constraint space, we can thus continue nonnegativity as long as the binding fraction is nondecreasing. At a stationary point the tangent spans the radical, and a finite set of angular Casimir constraints excludes this direction. In Chapter~\ref{ch:weak-backgrounds} we prove the initial coercivity estimate and find a finite interval on which to apply the continuation argument.

\part{The First Binding-Energy Maximum}
\chapter[Weak-Field Backgrounds and the Number Constraint]{Weak-Field Backgrounds\\and the Number Constraint}\label{ch:weak-backgrounds}

How can the particle number stay fixed and positive as both the central depth~$\kappa$ and the dimensionless dilation parameter~$a$ tend to zero? Two effects compete. The particle number of a star with normalized amplitude tends to zero, while restoring the physical amplitude increases that number by a factor that tends to infinity. Newtonian rescaling gives the leading coefficient in the first limit. Balancing the two factors determines~$a$ on the fixed-number graph. A comparison at large central depth will give a finite endpoint for the construction.

\section{Normalization at a simple cutoff}\label{weak:normalize}
\index{simple cutoff!normalization}

Let $\Phi$ be analytic near zero, $\Phi(0)=0$ and $c_1=\Phi'(0)>0$. Choose $a_0>0$ so that $\Phi$ is analytic and $\Phi'>0$ on a neighbourhood of $[0,a_0]$. Put $\eta=1-E/E_0$ and use
\begin{equation}
 \Psi_a(\eta)=\frac{\Phi(a\eta)}{c_1a}
    =\eta\int_0^1\frac{\Phi'(ta\eta)}{c_1}\,dt,\qquad
 \Psi_0(\eta)=\eta,\qquad 0<\eta<1 .
 \label{weak:normalized}
\end{equation}
Set the profiles to zero for $\eta\leqslant0$. The integral formula makes sense also at $a=0$ and has $\Psi_a'(0+)=1$ for every $a$. Write $\mathcal M,\mathcal N,B$ for mass, number and fractional binding of the equilibrium constructed with $\Psi_a$, with central value $\kappa=y(0)$. The original profile is $A_0c_1a\Psi_a$. By the exact rescaling of Proposition~\ref{co:homology},
\begin{equation}
 N(\kappa,a)=\frac{\mathcal N(\kappa,a)}{\sqrt{A_0c_1a}},\quad
 b(\kappa,a)=B(\kappa,a),\quad
 a=\varepsilon\mathcal N(\kappa,a)^2,\quad
 \varepsilon=(A_0c_1N_*^2)^{-1}.
 \label{weak:level}
\end{equation}
For $a>0$, the equation $a=\varepsilon\mathcal N(\kappa,a)^2$ is equivalent to the particle number constraint $N=N_*$. The normalized profile at~$a=0$ gives a regular comparison family for positive~$\kappa$. The distinction between the two profiles matters here, since setting~$a=0$ in the physical profile gives zero density.

The same change of scale preserves energy inequalities. If $\zeta=A_0c_1a$ and $g^\zeta(x,v)=\zeta g(\sqrt{\zeta}\,x,v)$, then $q^\zeta=\zeta q(\sqrt{\zeta}\,x,v)$ and $m_{g^\zeta}(r)=\zeta^{-1/2}m_g(\sqrt{\zeta}\,r)$. Writing $\lambda^\zeta(r)=\lambda(\sqrt\zeta\,r)$ and $c_{\rm grav}^\zeta(r)=\zeta c_{\rm grav}(\sqrt\zeta\,r)$, the changes of variable $X_1=\sqrt\zeta\,x$ and $s=\sqrt\zeta\,r$ give
\begin{align*}
 \|g^\zeta\|_{X^\zeta}^2
 &=\zeta^{-1/2}\iint e^{\lambda(|X_1|)}
                 |g(X_1,v)|^2/q(X_1,v)\,dX_1\,dv,\\
 \int_0^\infty c_{\rm grav}^\zeta(r)m_{g^\zeta}(r)^2\,dr
 &=\zeta^{-1/2}\int_0^\infty c_{\rm grav}(s)m_g(s)^2\,ds .
\end{align*}
The second integral includes the exterior of the star. The first variations of mass and particle number scale by the same factor. A coercivity estimate on the kernel of either constraint therefore holds with the same constant at the normalized star and at the corresponding physical star.

\section{The Lane--Emden limit and the moving surface}\label{weak:lane-section}
\index{Lane--Emden limit!free boundary}

For a fixed cutoff law, Had\v{z}i\'c and Rein~\cite[Theorem~3.1 and Corollary~3.2]{HR2015} obtained a rescaled Newtonian limit. Here we also need parameter derivatives of the surface and particle number, uniformly in the normalized shape.

Two small quantities set the weak-field scaling. Typical squared momenta are of order $\kappa$, and the occupied distribution is of order $\kappa$ in the normalized variables. Thus the leading density is of order $\kappa^{5/2}$. More precisely put $n_0=5/2$ and $c_\rho=16\pi\sqrt2/15$. At positive relative potential $y$ set $h=e^y-1$. The substitution $\epsv=1+ht$, $0<t<1$, fixes the integration interval. In this integral the cutoff argument is $(1-e^{-y})(1-t)$ and the volume element in momentum space contains the factor $t^{1/2}\sqrt{2+ht}$. Substitution of~\eqref{weak:normalized} gives the four moment expansions~\eqref{app:eq:moments}, with coefficients analytic on the matter side and equal to one at $y=0$. In particular,
\begin{equation*}
 \rho,\ n\sim c_\rho y^{n_0},\qquad
 p\sim\frac{c_\rho}{n_0+1}y^{n_0+1},\qquad
 \rho-n\sim\frac{3c_\rho}{2(n_0+1)}y^{n_0+1}.
\end{equation*}
The last difference gives the kinetic energy density above rest energy. Its leading term is one order higher than that of the number density.

Let $\ell=(4\pi c_\rho)^{-1/2}$ and write
\begin{equation*}
 r=\ell\kappa^{-3/4}s,\qquad m=\ell\kappa^{1/4}P,\qquad y=\kappa\theta .
\end{equation*}
The equations~\eqref{app:eq:scaled} reduce at $\kappa=0$ to $P_0'=s^2\theta_0^{n_0}$ and $\theta_0'=-P_0/s^2$, with $P_0(0)=0,\theta_0(0)=1$. The first zero $s_1$ of $\theta_0$ is finite. While $\theta_0>0$, monotonicity gives $P_0(s)\geqslant s^3\theta_0(s)^{n_0}/3$. If $\theta_0$ stayed positive for all $s$, then
\[
 (\theta_0^{\,1-n_0})'=(n_0-1)\theta_0^{-n_0}P_0/s^2
 \geqslant (n_0-1)s/3,\qquad
 \theta_0(s)\leqslant \bigl(1+(n_0-1)s^2/6\bigr)^{-1/(n_0-1)}.
\]
In particular $\theta_0(\infty)=0$. For $s\geqslant1$, integrating from the other endpoint gives $\theta_0(s)=\int_s^\infty P_0(u)u^{-2}\,du\geqslant P_0(1)/s$, contradicting the upper bound since $2/(n_0-1)>1$. Write $P_1=P_0(s_1)>0$. The derivative $\theta_0'(s_1)=-P_1/s_1^2$ is strictly negative.

The transverse zero is essential for differentiating the number. For central profiles $\theta_i$ near $1$ on $[0,h]$, put $\widehat P_i(s)=\int_0^s u^2\theta_i(u)^{n_0}H_\rho(\kappa\theta_i(u),a)\,du$ and $D_h=\|\theta_1-\theta_2\|_\infty$. The local matter functions are Lipschitz there, hence $|\widehat P_1-\widehat P_2|\leqslant Cs^3D_h$ and $|\widehat P_i|\leqslant Cs^3$. In~\eqref{app:eq:scaled} write $J_i=-U_i/B_i$, where
\[
 U_i=\widehat P_i/s^2+\frac{\kappa s}{n_0+1}\theta_i^{n_0+1}H_p(\kappa\theta_i,a),
 \qquad B_i=1-2\kappa \widehat P_i/s .
\]
On the common short interval $|U_i|\leqslant Cs$ and $B_i\geqslant1/2$. The local Lipschitz bound for $\theta^{n_0+1}H_p(\kappa\theta,a)$ now gives
\begin{align*}
 |U_1-U_2|&\leqslant s^{-2}|\widehat P_1-\widehat P_2|+C\kappa sD_h\leqslant CsD_h,\\
 |B_1^{-1}-B_2^{-1}|&=\frac{2\kappa|\widehat P_1-\widehat P_2|}{s B_1B_2}\leqslant C\kappa s^2D_h,\\
 |J_1-J_2|&\leqslant \frac{|U_1-U_2|}{B_1}+|U_2|\,|B_1^{-1}-B_2^{-1}|\leqslant CsD_h .
\end{align*}
Consequently $\sup_{r\leqslant h}|\int_0^r(J_1-J_2)\,ds|\leqslant Ch^2D_h/2$. Choosing $Ch^2/2<1$ gives a unique central fixed point by the contraction principle~\cite[Theorem~2.1]{TeschlODE}. The same bound on the derivative of the integral map in $\theta$ makes the linear equation for each parameter derivative uniquely solvable. Since the moments extended by zero are~$C^1$, the solution depends differentiably on the parameters up to the moving first zero. Thus the zero $S(\kappa,a)$ is jointly $C^1$ at the weak-field endpoint, uniformly for small~$a$. At positive parameters one may stop at an interior level $y_*>0$ and use $y$ as independent variable on the rest of the star. Indeed $dr/dy=-r(r-2m)/(m+4\pi r^3p)$ on $0\leqslant y\leqslant y_*$, where $m\geqslant m(r(y_*))>0$ on the reference star. The denominator stays bounded below on nearby stars, and the powers $y^{n_0}$ in the matter moments depend only on the fixed integration variable. This proves positive-parameter analyticity of $R,\mathcal M,\mathcal N,E_0,B$ locally on the regular sheet. The precise moment factorizations, fixed-interval equations and uniform centre estimates are given in Sect.~\ref{app:sec:moments}.

\begin{proposition}\label{weak:observables}
Uniformly for $0\leqslant a\leqslant a_0$ and sufficiently small positive $\kappa$,
\begin{equation}
 \begin{aligned}
 \mathcal N&=\kappa^{1/4}V_0(\kappa,a),& V_0(0,a)&=V_{00}=\ell P_1,\\
 B&=\kappa W_0(\kappa,a),& W_0(0,a)&=W_{00}>0 ,
 \end{aligned}
 \label{weak:factors}
\end{equation}
with jointly $C^1$ factors up to the weak-field endpoint.
\end{proposition}
\begin{proof}
In the number integral the volume factor is $\ell^3\kappa^{-9/4}$ and the density contributes $\kappa^{5/2}$. Thus $V_0(0,a)=\ell\int_0^{s_1}s^2\theta_0^{n_0}\,ds=\ell P_1$. For $\mathcal N-\mathcal M$ use~\eqref{geo:eq-binding}. Both its terms acquire the factor $\ell\kappa^{5/4}$. After division by $\ell\kappa^{5/4}$, the contribution of $(e^\lambda-1)n$ tends to
\[
 \int_0^{s_1}sP_0\theta_0^{n_0}\,ds
 =-\frac{1}{n_0+1}\int_0^{s_1}s^3(\theta_0^{n_0+1})'\,ds
 =\frac{3}{n_0+1}\int_0^{s_1}s^2\theta_0^{n_0+1}\,ds ,
\]
where $P_0=-s^2\theta_0'$ and $s^3\theta_0^{n_0+1}$ vanishes at both ends. For the subtracted kinetic energy,~\eqref{app:eq:moments} gives
\begin{align*}
 \frac{4\pi}{\ell\kappa^{5/4}}\int_0^{R}r^2(\rho-n)\,dr
 &=\frac{3}{2(n_0+1)}\int_0^{S(\kappa,a)}
         s^2\theta^{n_0+1}H_d(\kappa\theta,a)\,ds\\
 &\longrightarrow\frac{3}{2(n_0+1)}\int_0^{s_1}s^2\theta_0^{n_0+1}\,ds .
\end{align*} Dividing the difference by $\mathcal N$ gives
\begin{equation*}
 W_{00}=\frac{3}{2(n_0+1)P_1}\int_0^{s_1}s^2\theta_0^{n_0+1}\,ds .
\end{equation*}
The divided integrands extend as $C^1$ functions of the weak parameters. Indeed with $x=P/s$ the divided curvature factor equals
\[
 \frac{(1-2\kappa x)^{-1/2}-1}{\kappa}
 =\frac{2x}{\sqrt{1-2\kappa x}\,(1+\sqrt{1-2\kappa x})}
 \longrightarrow x .
\]
The right side is smooth for bounded $x$ near $\kappa=0$. The moving zero is transverse and the endpoint integrands vanish there. This also gives the claimed differentiability of the factors.
\end{proof}

With~$s=\sqrt\kappa$ the number constraint becomes~$a=\varepsilon s V_0(s^2,a)^2$. The derivative of the difference between the two sides with respect to~$a$ equals one at~$s=0$. The local solution therefore satisfies $a_s(0)=\varepsilon V_{00}^2$, so $a\sim\varepsilon V_{00}^2\sqrt\kappa$. On that local graph $\widehat b'=W_{00}+o(1)>0$ because $a'=O(\varepsilon/\sqrt\kappa)$ and $B_a=\kappa\,\partial_aW_0$. This local statement requires only a fixed finite $\varepsilon>0$. Continuing this graph to an assigned positive endpoint will require small $\varepsilon$.

\section{A uniform mass-constrained weak-field estimate}\label{weak:seed-section}
\index{coercivity!mass constraint}

In the Newtonian limit the gravitational term depends only on the velocity integral of the perturbation. For a given value of this integral, which perturbation minimizes the kinetic term of $Q$? At each radius the answer comes from a single orthogonal projection. The mass constraint then enters as a boundary condition at the surface.

\begin{theorem}\label{weak:seed}
There are $\kappa_s,\gamma_s>0$ such that, for the normalized profiles on the chosen shape interval and $0<\kappa\leqslant\kappa_s$, one has $Q[g]\geqslant\gamma_s\|g\|_X^2$ on $\ker DM$. For each $a$ in that interval the same bound holds after multiplication
of the normalized law by any positive constant and the corresponding
rescaling of the radius.
\end{theorem}
\begin{proof}
At the Newtonian limit let $Y(r)=\theta_0(r/\ell)$, $R_0=\ell s_1$ and $\rho=c_\rho Y^{n_0}$ in $0<r<R_0$. The occupied velocity ball is $|u|^2<2Y(r)$ and its volume is $\rho_Y$. For a given density variation $\sigma=\int g\,du$, orthogonal projection onto constants in velocity gives $g=\sigma/\rho_Y+g_\perp$ with $\int g_\perp\,du=0$. The latter contributes its squared norm to the energy. If $m'=4\pi r^2\sigma$, the remaining form is
\begin{equation}\label{weak:newtonian-form}
 \int_0^{R_0}\left(p_0|m'|^2-\frac{m^2}{r^2}\right)dr,\qquad
 p_0=(4\pi r^2\rho_Y)^{-1},\qquad m(0)=m(R_0)=0 .
\end{equation}
The second endpoint condition is the mass constraint. With $z=4\pi r^3\rho>0$, the Lane--Emden equation gives $-(p_0z')'-z/r^2=(1-3/n_0)Y'>0$. Completing the square with $m=z(m/z)$ rewrites the energy as
\begin{equation*}
 \int_0^{R_0}p_0 z^2|(m/z)'|^2\,dr
  +\int_0^{R_0}\frac{(1-3/n_0)Y'}{z}m^2\,dr .
\end{equation*}
To pass from truncated intervals to the whole star, take $J=(0,r)$ near the centre or $J=(r,R_0)$ near the surface. Since $m$ vanishes at the respective endpoint,
\[
 |m(r)|^2\leqslant\left(\int_J p_0|m'|^2\,ds\right)
                 \left(\int_J p_0^{-1}\,ds\right).
\]
The first factor tends to zero. Since $p_0^{-1}=4\pi r^2\rho_Y$ and $Y$ has a transverse surface zero, the second factor is $O(r^3)$ or $O((R_0-r)^{n_0})$, respectively. Multiplying by $p_0z'/z$, which is $O(r^{-3})$ or $O((R_0-r)^{-n_0})$ by Sect.~\ref{app:sec:seed}, shows that $p_0z'm^2/z\to0$ at each end. Strict positivity therefore holds on the whole mass kernel. The field map~$g\mapsto m_g/r$ is Hilbert--Schmidt, so the field contribution is represented by a compact operator. Strict positivity therefore gives coercivity on this kernel.

To transfer the estimate to the relativistic stars, put $x=\kappa^{-3/4}z_1$, $v=\sqrt\kappa\,u$ and $g=\kappa G$. Both energy terms scale by $\kappa^{5/4}$. Divide by this common factor and identify the varying occupied sets with subspaces of ordinary $L^2_{\sph}$ on one bounded box. The rescaled $q$ converges off the limiting cutoff to the indicator of $|u|^2<2Y$. The metrics tend to zero and $r\mu'=O(\kappa)$ uniformly, including the exterior. The square of the transformed field kernel has the integrable majorant of~\eqref{resp:kernel}, in scaled radii. Hence the field maps converge in Hilbert--Schmidt norm. The mass gradients converge in norm to the nonzero occupied indicator, so the projections onto their kernels converge in norm as well. Sect.~\ref{app:sec:seed} verifies these dominations along every sequence of allowed shapes, which is precisely the uniformity needed here. More explicitly, let $P_{\kappa,a}$ project onto the rescaled mass kernel, and let $\mathcal F_{\kappa,a}$ denote the rescaled field map. Extend the form by the identity on unused directions. On the fixed box, writing $A_{\kappa,a}=I-(\mathcal F_{\kappa,a}P_{\kappa,a})^*\mathcal F_{\kappa,a}P_{\kappa,a}$, the two norm convergences give $\sup_a\|A_{\kappa,a}-A_0\|\to0$. If $0<\gamma_0\leqslant1$ is a gap for the Newtonian mass kernel, then $A_0\geqslant\gamma_0 I$ there and on its identity complement. For small $\kappa$, $(A_{\kappa,a}h,h)\geqslant(\gamma_0-\|A_{\kappa,a}-A_0\|)\|h\|^2\geqslant(\gamma_0/2)\|h\|^2$. The scaling calculation following~\eqref{weak:level} proves the assertion for the physical stars.
\end{proof}

\section{A decrease in the binding fraction of the reference polytrope}\label{weak:endpoint-section}
\index{polytrope!decrease in the binding fraction}

The weak-field expansion gives a positive initial slope for the binding fraction as a function of the central depth. To locate a maximum we seek a star further along the sequence where the slope is negative. We infer the existence of such a star from the energy of perturbations. If the binding fraction were nondecreasing throughout the sequence, the continuation argument would rule out a negative energy direction even at large central depth. For the kinetic polytrope with exponent one we can apply this argument on a fixed-number graph because scaling the amplitude changes the particle number while preserving the binding fraction.

For this polytrope with unit amplitude write $b_0(\kappa)=B(\kappa,0)$. Compact regular stars exist for every positive central value for this microscopic law~\cite[Proposition~3.2]{HLR2021}. At sufficiently large central depth the corrected instability argument gives an odd spherically symmetric generating function whose induced perturbation has negative energy~\cite[Theorem~4.3 and Lemma~4.4, corrected version]{HLRcorrected}. The exponent-one profile satisfies its cutoff hypotheses. To express the perturbation in our variables, note that~$p_{qh}=0$ for an odd generating function~$h$. Thus substitution of the induced radial metric in the generated perturbation gives $\mathcal B(qh)$ in~\eqref{lin:corrected}, up to the choice of sign for $h$. Its energy is~\eqref{var:energy-form}. In particular this is a negative direction in $H$ and hence in $V$. For a derivation within this book, apply Theorems~\ref{mod:poly:thm:existence-ms} and~\ref{pol:high-redshift} with $k=1$. Their proofs use the static equations and the fixed-star energy, independently of the fixed-number graph constructed in Chapter~\ref{fp:chapter}.

\begin{proposition}\label{weak:endpoint}
There exists a finite $K>0$ with $b_0'(K)<0$.
\end{proposition}
\begin{proof}
Consider the auxiliary family $f=a(1-E/E_0)_+$ with $A_0=1$. Its fixed-number graph is explicit for every $\kappa>0$:
\begin{equation*}
 N(\kappa,a)=a^{-1/2}N(\kappa,1),\qquad
 a(\kappa)=\bigl(N(\kappa,1)/N_*\bigr)^2,\qquad
 N_a=-N/(2a).
\end{equation*}
Its binding function is exactly $b_0$. Proposition~\ref{weak:observables} gives its initial positive slope, Theorem~\ref{weak:seed} its initial gap, and local regularity gives analyticity for positive $\kappa$. The responses and local projections of Chapter~\ref{ch:responses} apply on the entire graph. If $b_0'$ were everywhere nonnegative, Proposition~\ref{resp:continue} would give $Q|_V\geqslant0$ on every bounded initial interval. At a large finite $\kappa$ choose $g$ on the unit-amplitude star with $g\in H\subset V$ and $Q[g]<0$. Write $\zeta=a(\kappa)$. The scaling following~\eqref{weak:level} gives $g^\zeta\in V^\zeta$ and $Q^\zeta[g^\zeta]=\zeta^{-1/2}Q[g]<0$ on the fixed-number graph, contradicting nonnegativity at that parameter.
\end{proof}

We now have a finite central depth at which the binding curve of the reference polytrope has negative slope. This fixes the interval on which we need to solve~\eqref{weak:level}. In Chapter~\ref{fp:chapter} we construct the fixed-number graph on that interval and follow its tangent through the first maximum of the binding fraction.

\chapter[Stability Through the First Binding-Energy Maximum]{Stability Through the First\\Binding-Energy Maximum}
\label{fp:chapter}

A maximum of the fractional binding energy is a property of a curve of equilibria, whereas the linearized evolution depends only on the individual star. To relate the two, we ask which conserved quantities the tangent to the curve preserves to first order. The historical weak binding-energy hypothesis asks whether spherical stability persists from the weak-field end of a sequence through its first binding-energy maximum. Ipser's constrained sequences and the numerical investigations of G\"unther, Straub, and Rein motivate the choice of sequence studied here~\cite{GSRbinding2021,Ipser80}.

We propose a fixed-number version of this hypothesis for stars with a common microscopic profile~$\Phi$ and amplitude~$A_0$. We vary the dimensionless dilation parameter~$a$ with the central depth~$\kappa$ to keep the particle number fixed. Varying these two parameters independently gives two solutions of the static linearized equations. For the families constructed below, the tangent at the first maximum is a linear combination of these solutions and spans the radical of the energy form under the mass and number constraints. An angular Casimir has nonzero first variation along this tangent. Since every accessible perturbation preserves that Casimir to first order, the only neutral direction under the two scalar constraints is inaccessible. The resulting positive lower bound on the accessible space persists beyond the maximum. The increment argument of Theorem~\ref{lin:stability-levels} then controls the evolution on the full kinetic space.

\section{The fixed-number conjecture and the first-peak theorem}
\index{fixed-number conjecture}\index{first-peak theorem}

\label{fp:sec:statement}

In units with particle rest mass, Newton's constant, and the speed of light equal to one, write $r=|x|$, $w=x\cdot v/r$, and $\epsilon_v=\sqrt{1+|v|^2}$. In Schwarzschild coordinates the static metric is $-e^{2\mu}dt^2+e^{2\lambda}dr^2+r^2d\omega^2$, normalized by $\mu(\infty)=0$. The particle energy is $E=e^\mu\epsilon_v$. For a cutoff energy $E_0$ introduce $y=\log E_0-\mu$, $\kappa=y(0)$, and $\eta=1-E/E_0$. Fix a microscopic law $\Phi$ and an amplitude~$A_0>0$. Dilating the dimensionless energy deficit~$\eta$ gives the family
\begin{equation}
 f_{\kappa,a}(x,v)=
 \begin{cases}
 A_0\Phi(a\eta),&\eta>0,\\
 0,&\eta\leqslant0,
 \end{cases}
 \qquad a>0\,.
 \label{fp:family}
\end{equation}
Each star has its own metric and cutoff in~\eqref{fp:family}. Put $n=\int f\,dv$, $\rho=\int\epsilon_v f\,dv$, and $p=\int w^2f/\epsilon_v\,dv$. The regular central solution satisfies
\begin{equation}
 m'=4\pi r^2\rho,\qquad
 y'=-\frac{m+4\pi r^3p}{r(r-2m)},\qquad
 m(0)=0,\quad y(0)=\kappa\,.
 \label{fp:static}
\end{equation}
Here $e^{-2\lambda}=1-2m/r$. A regular compact star has $2m<r$ for $r>0$ and a finite first zero $R$ of $y$. At the surface $M=m(R)$ and $E_0=\sqrt{1-2M/R}$, and the vacuum exterior is Schwarzschild. The particle number and fractional binding energy are
\begin{equation}
 N=4\pi\int_0^R r^2 e^\lambda n\,dr,\qquad b=1-\frac{M}{N}\,.
 \label{fp:binding}
\end{equation}
Given $N_*>0$, we seek a graph $a=a(\kappa)>0$ on which $N=N_*$. Hats denote restriction to this graph. In particular $\widehat b=1-\widehat M/N_*$. Along the graph $A_0$ and $\Phi$ also fix the Casimir density $C(u)=A_0\int_0^{u/A_0}\Phi^{-1}(s)\,ds$ on the occupied range. The value of the associated functional can change from one star to the next.

We now fix one star and specify the space of perturbations. On $\Omega=\{E<E_0\}$ set $q=-\partial_E f>0$ and write
\begin{align}
 X&=L^2_{\mathrm{sph}}(\Omega,e^\lambda q^{-1}dx\,dv),\qquad
 m_g(r)=\iint_{|x|<r}\epsilon_v g\,dx\,dv,\label{fp:space}\\
 Q[g,h]&=(g,h)_X-\int_0^\infty c_{\rm grav}(r)m_g(r)m_h(r)\,dr,\qquad
 c_{\rm grav}(r)=\frac{e^{\mu+3\lambda}(1+2r\mu')}{r^2}\,.
 \label{fp:quadratic}
\end{align}
The space is real and consists of functions invariant under simultaneous rotations of $x$ and $v$. Perturbations are extended by zero. Proposition~\ref{var:hessian} derives~\eqref{fp:quadratic}, including its vacuum exterior term. We use $Q[g]=Q[g,g]$ and denote the representing operator on $X$ by $\mathcal L$.

Let $\{\cdot,\cdot\}$ be the phase-space Poisson bracket, and put $p_g=\int w^2g/\epsilon_v\,dv$ and $j_g=\int wg\,dv$. With the maximal weak domain of $-e^{-\lambda}\{\cdot,E\}$ in $X$, the full corrected transport is
\begin{equation}
 \mathcal B g=-e^{-\lambda}\{g,E\}
 -4\pi r q e^{2\mu+\lambda}
       \left(wp_g-\frac{w^2}{\epsilon_v}j_g\right)\,.
 \label{fp:transport}
\end{equation}
The dynamically accessible space $H=\overline{\operatorname{Ran}\mathcal B}^{\,X}$ is the orthogonal complement of $\ker\mathcal B$ in this skew-adjoint realization. We denote the linear evolution generated by $\mathcal B\mathcal L$ by $U(t)$. The auxiliary space $V=\ker DM\cap\ker DN$ contains $H$. The radical of $Q|_V$ consists of all $g\in V$ such that $Q[g,h]=0$ for every $h\in V$. Its negative index is the maximal dimension of a subspace of $V$ on which $Q$ is negative definite. Subscripts $\kappa$ refer to the particular star on the fixed-number graph.

\begin{conjecture}[Weak binding energy at fixed microscopic law, amplitude, and number]
\label{fp:conjecture}
Let $0<S\leqslant\infty$ and let $\Phi\colon[0,S)\to\mathbb R$ be continuous, $C^2$ on $(0,S)$, with $\Phi(0)=0$ and $\Phi'>0$ on the occupied positive arguments. For every $A_0,N_*>0$, consider any regular $C^1$ fixed-number graph of compact, isotropic, asymptotically flat stars~\eqref{fp:family}, defined for $0<\kappa<K$ with all occupied arguments $a\eta<S$. Suppose $\widehat b'>0$ for all sufficiently small positive $\kappa$, the graph extends across a finite first strict local maximum $\kappa_b\in(0,K)$ of $\widehat b$, and the closed spherical linearized evolution on $H_\kappa$ is defined. Then, for each $0<\kappa\leqslant\kappa_b$,
\begin{equation}
 \sup_{t\in\mathbb R}\|U_\kappa(t)|_{H_\kappa}\|_{H_\kappa\to H_\kappa}<\infty\,.
 \label{fp:weakclaim}
\end{equation}
\end{conjecture}

At a strict local maximum the binding fraction is strictly greater than at every other sufficiently close parameter value. There may be earlier stationary points at which~$\widehat b$ continues to increase. Conjecture~\ref{fp:conjecture} concerns graphs that reach a first peak. Establishing that a specified graph reaches one is a separate existence question. The next theorem constructs such a graph and gives a uniform bound on the evolution beyond its first maximum.

\begin{theorem}[First peak for analytic simple-cutoff laws]
\label{fp:main}
Suppose $\Phi$ is real analytic near zero, $\Phi(0)=0$, and $c_1=\Phi'(0)>0$. There exist finite $K,a_0,C_\Phi>0$ such that for every $A_0,N_*>0$ satisfying
\begin{equation}
 A_0 c_1 N_*^2>C_\Phi,\qquad \varepsilon=(A_0 c_1 N_*^2)^{-1},
 \label{fp:threshold}
\end{equation}
there is a graph of regular, compact, isotropic, asymptotically flat stars with $N=N_*$ on $0<\kappa\leqslant K$. Its dilation parameter~$a_\varepsilon(\kappa)$ is the unique solution of the normalized number equation~\eqref{fp:level} in $0\leqslant a\leqslant a_0$, is real analytic for $\kappa>0$, and satisfies
\begin{equation}
 a_\varepsilon(\kappa)\sim\varepsilon V_{00}^2\sqrt\kappa\quad(\kappa\downarrow0),
 \qquad N_a(\kappa,a_\varepsilon(\kappa))<0\,,
 \label{fp:shape-asymptotic}
\end{equation}
where $V_{00}>0$ is the normalized Newtonian particle-number constant defined in~\eqref{weak:factors}. The function $\widehat b$ has a finite first strict local maximum $\kappa_b\in(0,K)$.

On $0<\kappa\leqslant\kappa_b$ the form $Q_\kappa|_{V_\kappa}$ is nonnegative and is coercive wherever $\widehat b'>0$. At every stationary point on this interval its radical is spanned by the tangent $\partial_\kappa f+a_\varepsilon'\partial_a f$. Immediately to the right of $\kappa_b$ its negative index is one.

For each constructed graph there are $\delta,\gamma>0$, with $\kappa_b+\delta<K$, such that
\begin{equation}
 Q_\kappa[g]\geqslant\gamma\|g\|_{X_\kappa}^2
 \quad\text{for }0<\kappa\leqslant\kappa_b+\delta,\qquad g\in H_\kappa\,.
 \label{fp:gap}
\end{equation}
On this whole interval $\|U_\kappa(t)g\|_{X_\kappa}\leqslant\gamma^{-1/2}\|g\|_{X_\kappa}$ for every $g\in H_\kappa$ and every $t\in\mathbb R$.
On the full kinetic spaces there is a common bound
$\sup_{\kappa\leqslant\kappa_b+\delta,\,t\in\mathbb R}
  \|U_\kappa(t)\|_{X_\kappa\to X_\kappa}<\infty$ for this graph.
\end{theorem}

Condition~\eqref{fp:threshold} suffices for the construction.
Uniqueness holds in the strip $0\leqslant a\leqslant a_0$. Other components of
the level~$N=N_*$ may lie outside this strip, and the continuation of the level curve may fold and cease to be a graph over~$\kappa$. At $a=0$ we use the
normalized comparison profile. The physical amplitude $A_0c_1a$
is positive only for $a>0$.

\subsection{The scale set by the phase density and the particle number}
\label{ip:scale}
\index{first-peak theorem!physical scaling}\index{King law!redshifted temperature parameter}
The data in~\eqref{fp:threshold} concern a whole sequence of stars.
They prescribe the slope $A_0c_1$ of the phase density as a function
of its microscopic argument at the cutoff, and the total particle
number $N_*$. The slope as a function of the fractional energy deficit
$\eta$ at a particular star is $A_0c_1a$. The number constraint
determines this last factor $a$ as the central potential varies.

\paragraph{Two scales in physical units.}
To restore units, let $m_0$ be the rest mass of a single particle and
$\ell_0=Gm_0/c^2$ its gravitational length. Use the dimensionless momentum
$v=p_{\rm loc}/(m_0c)$ in a local orthonormal frame. Suppose that
$\mathcal A_v\Phi(a\eta)$ counts particles per physical proper volume
and per $d^3v$, with $\Phi$ in the dimensionless normalization of
\eqref{fp:family}. Then $\mathcal A_v$ has units of inverse volume.
Upon measuring lengths in units of $\ell_0$, the proper spatial volume
has a factor $\ell_0^3$. The number integral therefore gives
$A_0=\ell_0^3\mathcal A_v$, while $N_*$ is the same particle count in
both conventions. If the distribution is supplied per $d^3p_{\rm loc}$,
its amplitude must first be multiplied by $(m_0c)^3$ to obtain
$\mathcal A_v$.

In these units the dimensionless parameter in the theorem is the square of a ratio of lengths,
\[
 A_0c_1N_*^2
   =\ell_0^3\mathcal A_v c_1N_*^2
   =\left(\frac{\ell_0N_*}{(\ell_0\mathcal A_v c_1)^{-1/2}}\right)^2 .
\]
The numerator is the gravitational length of the total
rest mass $m_0N_*$. The denominator is the length set by the normalization
of the microscopic density at the cutoff. It has this power because the
mass equation in geometric units couples curvature, of dimension
length$^{-2}$, to $\ell_0\int\sqrt{1+|v|^2}\,f_{\rm num}\,d^3v$,
where $f_{\rm num}$ is the physical number distribution just defined.
The stellar radius, central mass density and binding fraction require a
solution of the field equations.

The scaling symmetry of the field equations explains why this ratio enters the theorem.
Multiplying the amplitude~$A_0$ by $\zeta>0$ at the same $\kappa$ and
$a$ sends $R,M,N$ to $\zeta^{-1/2}(R,M,N)$ by
\eqref{co:global-scaling}. Thus stars related by this similarity have the
same $A_0c_1N^2$, as well as the same $2M/R$ and binding fraction.
Consequently, if one sequence satisfies the sufficient condition in the theorem, so does every sequence related to it by this scaling. Along a fixed-$A_0$, fixed-$N_*$
sequence the product is constant, even as the binding fraction passes through a first maximum on a branch constructed by the theorem.

The unit of the microscopic argument is part of this comparison.
For example, replacing $\Phi(s)$ by $\Phi(ds)$ with $d>0$ and $a$ by
$a/d$ describes exactly the same distributions. The derivative at zero
then becomes $dc_1$, and the theorem uses the constant for the
reparametrized law. Numerical threshold comparisons therefore require
one common convention for the microscopic law. For King stars the
choice $\Phi(s)=e^s-1$ sets $c_1=1$.

\paragraph{What a large product controls.}
The normalized star with profile $\Psi_a=\Phi(a\,\cdot)/(c_1a)$ has
particle number $\mathcal N(\kappa,a)$. Restoring the amplitude
$A_0c_1a$ and imposing $N=N_*$ gives the exact relation
\[
 a=\varepsilon\mathcal N(\kappa,a)^2,\qquad
 \varepsilon=(A_0c_1N_*^2)^{-1}.
\]
On the finite interval of Theorem~\ref{fp:main}, the normalized number is
bounded on the small-$a$ strip used to construct the graph. Hence
$a=O(\varepsilon)$ uniformly there. Every occupied particle has
$\eta=1-e^{-y}\sqrt{1+|v|^2}>0$. The static field equations give
$y(r)\leqslant y(0)=\kappa$, so the largest microscopic argument in that
star occurs at the centre at zero momentum. Writing this value as
$s_{\max}$ gives
\[
 s_{\max}=a(1-e^{-\kappa}),\qquad
 \sup_{0<\eta\leqslant 1-e^{-\kappa}}
 \left|\frac{\Phi(a\eta)}{c_1a\eta}-1\right|
 \leqslant C s_{\max}.
\]
Indeed, for $0<z\leqslant s_{\max}$, Taylor's integral remainder gives
\[
 \left|\frac{\Phi(z)}{c_1z}-1\right|
 =\frac{1}{c_1z}\left|\int_0^z(z-t)\Phi''(t)\,dt\right|
 \leqslant\frac{\sup_{[0,s_{\max}]}|\Phi''|}{2c_1}s_{\max}.
\]
Thus the product controls how closely the stars sample the linear part
of the prescribed microscopic law throughout the comparison interval.
The interval reaches a finite $K$ chosen on the reference family
before $\varepsilon$ is made small. A small $a$ controls the energy
dependence of the distribution even where $\kappa$ is bounded away
from zero.

For the classical King law $c_1=1$ and $\Phi(s)=e^s-1$.
With temperature expressed in energy units, $T_\infty=E_0/a$ and
$s_{\max}=(E_0-e^{\mu(0)})/T_\infty$ in the units of this book.
In other words, $s_{\max}$ measures the entire occupied energy range at
infinity in units of the redshifted temperature parameter. This is the
central cutoff parameter $W_c$ of Chapter~\ref{mod:king}. Small
$W_c$ makes the lowered exponential nearly linear over the whole
occupied range. $T_\infty$ here is the scale in a collisionless distribution. The calculation uses no assumption of collisional thermalization. The inequality $E<E_0$ determines the momentum support at each radius through the metric and the cutoff.

We choose~$C_\Phi$ large enough to solve the number equation
throughout this interval with $N_a<0$ and to keep the derivative of the binding fraction negative at the reference endpoint. The resulting bound is sufficient. Any larger choice of~$C_\Phi$ would also work, so the proof singles out no critical physical value at equality. In particular, smaller values of
$A_0N_*^2$ still give a local King branch near the weak-field end,
where $a\sim\varepsilon V_{00}^2\sqrt\kappa$. Whether that branch
reaches a finite first maximum of the binding fraction for every positive pair is the
continuation question of Conjecture~\ref{fp:king-conjecture}.

\section{Proof of the first-peak theorem}\label{fp:sec:proof}
\index{fixed-number graph!construction}\index{first-peak theorem!proof}\index{angular momentum!test functions}

\begin{figure}[H]
\centering
\begin{tikzpicture}[
 argument/.style={draw=linkblue!65,rounded corners=2pt,align=center,text width=.408\linewidth,inner sep=4pt,font=\small},
 edge/.style={-{Stealth[length=1.8mm]},semithick,draw=linkblue!85},
 node distance=6mm and 6mm]
\node[argument] (seed) {Simple-cutoff scaling\\and weak-field positivity};
\node[argument,right=of seed] (strong) {Reference polytrope\\with \mbox{$b_0'(K)<0$}};
\node[argument,below=of seed] (number) {Fixed-number graph with a first strict maximum of~$\widehat b$};
\node[argument,below=of strong] (response) {Static responses and the\\sign of \(Q\) on \(V\)};
\node[argument,below=of number] (line) {At the peak \(\rad(Q|_V)\) is the graph tangent line};
\node[argument,below=of response] (test) {Angular Casimirs separate nonzero static responses};
\node[argument,below=of line] (gap) {Compactness and continuity\\give coercivity on~$H$\\through and just past the peak};
\node[argument,below=of test] (group) {Conserved energy bounds the radial evolution for all time};
\draw[edge] (seed)--(number);
\draw[edge] (strong.south west)--(number.north east);
\draw[edge] (number)--(line);
\draw[edge] (response.south west)--(line.north east);
\draw[edge] (line)--(gap);
\draw[edge] (test.south west)--(gap.north east);
\draw[edge] (gap)--(group);
\end{tikzpicture}
\caption{The two parts of the proof of Theorem~\ref{fp:main}. A perturbation of negative energy at large central depth and the continuation argument give a point on the reference sequence where the binding fraction decreases. For the uniform bound on the evolution, we combine the weak-field estimate on the initial interval with a finite cover of the remaining interval.}\label{guide:dependency}
\end{figure}
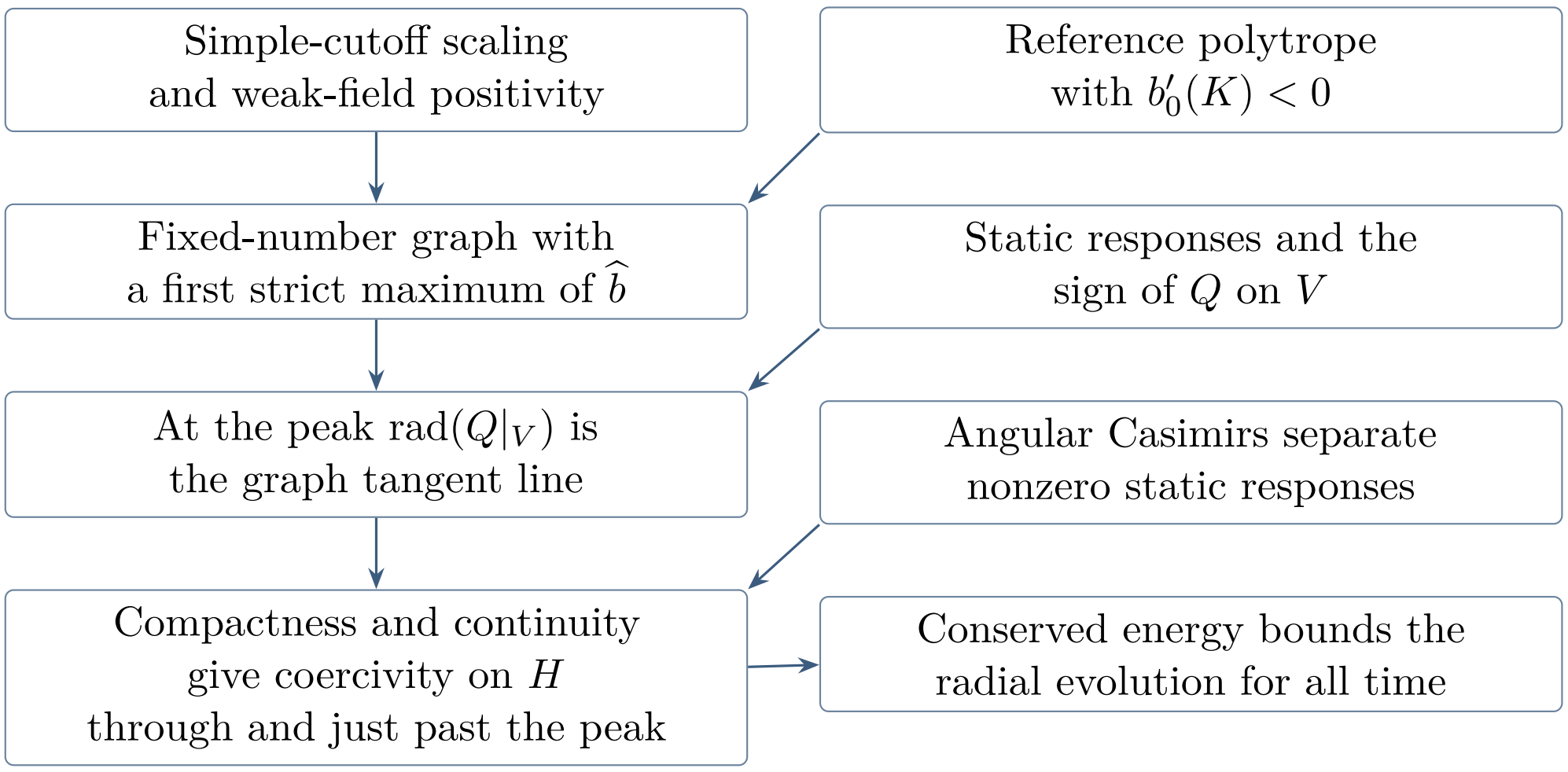

Figure~\ref{guide:dependency} outlines the proof. We first use the reference polytrope to fix a finite endpoint, then choose the small parameter and locate the peak on the resulting fixed-number graph. At this peak the static response equations of Sect.~\ref{resp:completeness-section} identify the tangent as the only constrained zero direction up to scalar multiples. The angular Casimir constructed in Sect.~\ref{resp:detect-section} excludes the tangent from the accessible space.

\begin{proof}[Proof of Theorem~\ref{fp:main}]
Write \(\mathcal N(\kappa,a)\) and \(B(\kappa,a)\) for the particle number and binding fraction of the star with the normalized law \(\Psi_a=\Phi(a\,\cdot)/(c_1a)\) on the occupied interval. The limiting law is \(\Psi_0(\eta)=\eta_+\). The physical number, unlike the binding fraction, changes under amplitude rescaling. Equation~\eqref{weak:level} therefore gives an exact equation for the unknown dilation,
\begin{equation}
 F(\kappa,a):=a-\varepsilon\mathcal N(\kappa,a)^2=0,
 \qquad \widehat b(\kappa)=B(\kappa,a(\kappa)).
 \label{fp:level}
\end{equation}
It is important to solve this equation far enough from the weak-field end. A local solution would give no reason for its binding fraction ever to decrease.

Choose the far endpoint on the reference family \emph{before} choosing the width of the strip in \(a\). For the linear law, changing \(a\) simply multiplies the phase density. Its fixed-number curve therefore has exactly the same binding fraction \(b_0(\kappa)=B(\kappa,0)\) as the unit-amplitude sequence. At the weak-field end \(b_0'>0\) and the energy is positive on the mass constraint. A sufficiently relativistic reference star, on the other hand, has an accessible perturbation of negative energy. If~$b_0'$ remained nonnegative all the way to that star, the continuation of the constrained form in Sect.~\ref{resp:schur-section} would make its energy nonnegative on \(V\), which contains that perturbation. This contradiction is the reason for using the reference curve. Proposition~\ref{weak:endpoint} gives a finite \(K\) with \(B_\kappa(K,0)<0\). Its proof uses the strong-field result on the reference polytrope alone.

The regular compact reference stars with central parameter in any closed subinterval of \((0,K]\) have open neighbourhoods of regular compact backgrounds in the normalized sheet. At zero, the transverse Newtonian surface gives such a strip uniformly in \(a\), together with the endpoint factorization~\eqref{weak:factors}. A finite cover now gives one \(a_0>0\) for all \(0<\kappa\leqslant K\), with all sampled arguments in the analytic region of \(\Phi\). Write $M_0=\sup\mathcal N^2$ and $M_1=\sup|\partial_a(\mathcal N^2)|$ on this strip. These suprema are finite since $\mathcal N^2=\sqrt{\kappa}\,V_0^2$ near the weak-field end. Choose $\varepsilon_0$ with $\varepsilon_0M_0<a_0/2$ and $\varepsilon_0M_1<1/2$. For fixed $\kappa>0$ and $0<\varepsilon<\varepsilon_0$, let $T_\kappa(a)=\varepsilon\mathcal N(\kappa,a)^2$. Positivity of the occupied density and the mean value estimate give
\[
 0<T_\kappa(a)\leqslant\varepsilon M_0<a_0/2,\qquad
 |T_\kappa(a_1)-T_\kappa(a_2)|
   \leqslant\varepsilon M_1|a_1-a_2| .
\]
The unique fixed point of $T_\kappa$ in $[0,a_0]$ is positive. Since $F_a=1-\varepsilon\partial_a(\mathcal N^2)>1/2$, the analytic implicit function theorem~\cite[Sect.~2.3]{KrantzParksRA} gives an analytic graph on the positive-parameter interval. On that graph the physical number satisfies
\[
 \frac{N_a}{N}=\frac{\mathcal N_a}{\mathcal N}-\frac{1}{2a}
             =-\frac{F_a}{2a}<0 .
\]
This also fixes the orientation of all the subsequent derivatives.

We can now differentiate the binding fraction on the \emph{same} fixed-number graph at its two ends. At the weak-field end put \(s=\sqrt\kappa\). Then
\[
 a=\varepsilon s V_0(s^2,a)^2,\qquad
 \widehat b=\kappa W_0(\kappa,a(\kappa)).
\]
With $V_0$ and its derivatives evaluated at $(s^2,a(s))$, differentiation of the first equation gives
\[
 a_s=\frac{\varepsilon\big[V_0^2+2s^2\partial_\kappa(V_0^2)\big]}{1-\varepsilon s\,\partial_a(V_0^2)} .
\]
The denominator is $F_a>1/2$ and the factors extend continuously to zero. Hence $a_s(0)=\varepsilon V_{00}^2$, $a(s)\sim\varepsilon V_{00}^2 s$, and $|a'(\kappa)|=|a_s|/(2s)\leqslant C\varepsilon/\sqrt\kappa$. In particular
\[
 \widehat b'=W_0+\kappa\,\partial_\kappa W_0+
                  \kappa\,\partial_a W_0\,a'\longrightarrow W_{00}>0 ,
\]
since $|\kappa\partial_aW_0\,a'|\leqslant C\varepsilon\sqrt\kappa$.

At the finite endpoint write $a_K=a(K)$. Implicit differentiation gives
\[
 a_K\leqslant\varepsilon M_0,\qquad
 |a'(K)|=\left|\frac{\varepsilon\partial_\kappa(\mathcal N^2)(K,a_K)}{F_a(K,a_K)}\right|
 \leqslant2\varepsilon\sup_a|\partial_\kappa(\mathcal N^2)(K,a)|.
\]
Hence
\begin{align*}
 |\widehat b'(K)-B_\kappa(K,0)|
 &\leqslant |B_\kappa(K,a_K)-B_\kappa(K,0)|+
                       |B_a(K,a_K)|\,|a'(K)|\longrightarrow0
\end{align*}
as $\varepsilon\downarrow0$, by continuity of the two partial derivatives. Since $B_\kappa(K,0)<0$, the slope on the fixed-number graph is negative there for sufficiently small $\varepsilon$.
Reduce \(\varepsilon_0\) once to retain this strict sign and set \(C_\Phi=\varepsilon_0^{-1}\). Define the boundary of the initial interval without a negative slope by
\begin{equation}
 \kappa_b=\inf\{\kappa\in(0,K):\widehat b'(\kappa)<0\}.
 \label{fp:peak}
\end{equation}
This parameter lies strictly inside \((0,K)\). Since \(\widehat b'\) is positive initially, its zeros on the positive-parameter interval are isolated by the identity principle for real analytic functions~\cite[Sect.~1.2]{KrantzParksRA}. Immediately to the left of \(\kappa_b\) the slope is positive and immediately to its right it is negative. Earlier horizontal tangencies preserve the sign. Thus \(\kappa_b\) is the first strict local maximum, even if it is degenerate.

To see what changes at this star, take the tangent to the fixed-number graph in the physical coordinates:
\[
 u=\partial_\kappa f+a'\partial_a f,\qquad
 DN[u]=0,\qquad D:=DM[u]=\widehat M'=-N_*\widehat b'.
\]
At a stationary parameter even the mass is preserved to first order. To identify all variations that could have zero constrained energy there, test \(Q[g,\cdot]\) on \(V\). Vanishing on \(V\) means that this functional is a linear combination of \(DM\) and \(DN\). Solving the normalized linearized static field equations in Sect.~\ref{resp:completeness-section} leaves exactly two pieces of central data, the variation of \(y(0)\) and the variation of \(a\). Hence every such \(g\) is a linear combination of the two parameter responses. On that plane \(DN=0\) cuts out exactly \(\mathbb R u\), because \(N_a\ne0\). Imposing \(DM=0\) leaves this line precisely when \(D=0\). Equivalently, with the orientation of~\eqref{resp:det},
\begin{equation}
 a'=-N_\kappa/N_a,\qquad
 D=(M_\kappa N_a-M_aN_\kappa)/N_a .
 \label{fp:determinant}
\end{equation}

Theorem~\ref{weak:seed} supplies the initial gap. Apply
Proposition~\ref{resp:continue} with $s=\kappa$. At a stationary point
the number constraint alone leaves one negative direction. The mass
constraint removes it on the increasing side by~\eqref{resp:inertia}.
The same formula preserves nonnegativity at earlier horizontal
tangencies and gives index one just past $\kappa_b$.

Does the radial motion of the star have access to this direction? Fix a stationary parameter \(\kappa_0\leqslant\kappa_b\). A genuine spherical motion preserves integrals of \(\chi(f,L)\) with respect to proper phase volume for every admissible test function~$\chi$. Were the nonzero static tangent \(u\) to annihilate all these first variations, localization in \(L\) and in the microscopic density would fix its orbit-averaged energy response on every orbit confined to a small neighbourhood of the centre. Sect.~\ref{resp:detect-section} takes the circular limit of two orbit averages with different weights. To recall the decisive incompatibility, set $g=u$ and write $\beta$ for the constant energy response in~\eqref{resp:affine}, $E_c=e^{\mu(0)}$ and $\delta_c=\beta/E_c$. The two circular identities in Sect.~\ref{resp:detect-section} give $\nu_2=\delta_c(\mu_2-\lambda_2)$, where $\nu_2$ is the $r^2$ coefficient of $\delta\lambda_g$. The central mass equation also gives $\nu_2=4\pi\rho_g(0)/3$. If $\delta_c\ne0$, integration of the central phase density gives $\rho_g(0)/\delta_c<-\rho_c$, whereas substitution of $\mu_2=2\pi(\rho_c+3p_c)/3$ and $\lambda_2=4\pi\rho_c/3$ gives
\[
 \rho_g(0)/\delta_c=\frac{3}{4\pi}(\mu_2-\lambda_2)
                      =\frac{3p_c-\rho_c}{2}>-\rho_c .
\]
Thus $\beta=0$. The first circular identity fixes $\xi_c=\alpha$ in the notation of~\eqref{resp:affine}. The central data for $\dot a$ and $\delta y(0)$ then both vanish, so regular central uniqueness gives $u=0$. The contradiction supplies one smooth test \(\chi\) with \(D\mathcal C_\chi[u]\ne0\). Thus the very direction in which the constrained energy goes through zero changes a conserved integral depending on angular momentum.

Fix this test while varying the star. On \(W=V\cap\ker D\mathcal C_\chi\) at \(\kappa_0\), a vector of zero energy would belong to the radical on \(V\) by nonnegativity and polarization. That radical is \(\mathbb R u\), and its intersection with \(W\) is zero. Compactness of the field operator gives coercivity on \(W\). The three constraint gradients are independent because~$D\mathcal C_\chi$ is nonzero on~$u\in V$. In the common Hilbert space of Sect.~\ref{resp:continuity-section}, let $P_\kappa$ project onto the common kernel and set $A_\kappa=I-P_\kappa\mathcal F_\kappa^*\mathcal F_\kappa P_\kappa$, where $\mathcal F_\kappa$ is the field map in that section. Independence of the three gradients makes $P_\kappa$ norm-continuous; consequently $\|A_\kappa-A_{\kappa_0}\|\to0$. A lower bound $A_{\kappa_0}\geqslant c I$, with $0<c\leqslant1$, holds on the whole box because the extension is the identity on the orthogonal complement of the physical common kernel. Hence
\[
 Q_\kappa[g]\geqslant(c-\|A_\kappa-A_{\kappa_0}\|)\,\|g\|_{X_\kappa}^2
       \geqslant\tfrac{c}{2}\|g\|_{X_\kappa}^2 \qquad(g\in W_\kappa)
\]
for all nearby stars, with $W_\kappa=V_\kappa\cap\ker D\mathcal C_\chi$. Each nearby accessible space \(H_\kappa\) lies in its own such kernel, since the conserved differentials annihilate the range of the corrected transport. This proves a physical gap on both sides of \(\kappa_0\), including just beyond the first peak. At points of positive slope the same continuity argument on \(V\) already suffices.

Choose \(\delta>0\) inside the neighbourhood obtained at the peak, with \(\kappa_b+\delta<K\). Let $\gamma_{\rm w}$ be the weak-field bound on $(0,\kappa_{\rm w}]$, taking $\kappa_{\rm w}<\kappa_b$. Cover $[\kappa_{\rm w},\kappa_b+\delta]$ by finitely many of the preceding neighbourhoods with lower bounds $c_1',\ldots,c_m'>0$. Then $\gamma=\min(\gamma_{\rm w},c_1',\ldots,c_m')>0$ works at every star of the asserted interval. Finally the closed group of Proposition~\ref{lin:closed-group} preserves \(H_\kappa\) and its quadratic energy. The field contribution is nonnegative before subtraction in~\eqref{fp:quadratic}, so for every real \(t\) and every \(g\in H_\kappa\),
\[
 \gamma\|U_\kappa(t)g\|_{X_\kappa}^2
 \leqslant Q_\kappa[U_\kappa(t)g]=Q_\kappa[g]\leqslant\|g\|_{X_\kappa}^2 .
\]
This proves the accessible estimate. On the full space~$X$, apply
Theorem~\ref{lin:stability-levels} with this same $\gamma$.
Lemma~\ref{lin:field-uniform} bounds the other factor
$\|\mathcal L_\kappa\|$ in terms of $K$ alone.
\end{proof}

\paragraph{Which historical sequences fix the number?}
For unit rest mass the derivative along any curve is $b'=(MN'-M'N)/N^2$. A maximum on the constructed fixed-number graph is a minimum of $M$ there. The same star on a sequence at fixed~$a$ generally has a different tangent. Ipser specified the rest-mass spectrum, phase density at the cutoff and common variational functional for his proposed test~\cite[Sects.~V--VI]{Ipser80}. The hard cutoff in the isothermal calculations has a positive occupied-side trace. Horwitz and Katz fixed~$N$ and studied the loss of microcanonical entropy stability along such a sequence~\cite[pp.~312--313]{HorwitzKatz1978}.

In their study of truncated fermion distributions, Arg\"uelles et al. fixed~$N$ and the shape parameter $W_0-\theta_0$. Their law is analytic near the cutoff and has a simple zero there (Chapter~\ref{mod:king}). The published parameters do not establish that their sequence lies on the small-$a$ graph constructed under the condition~$A_0\Phi'(0)N_*^2>C_\Phi$. They used a thermodynamic stability criterion~\cite[Sect.~3.2]{ADKY2021}. None of the studies listed in Table~\ref{hist:family-table} followed the radial evolution of stars along the graph constructed in Theorem~\ref{fp:main}. On that graph the first negative direction just past the peak belongs to the auxiliary space $V$. The accessible evolution stays bounded for all time through $\kappa_b+\delta$ for some $\delta>0$.

\section{The King specialization and the continuation problem}
\index{King law!continuation for arbitrary data}

\label{fp:sec:king}

For $\Phi(z)=e^z-1$ we have $c_1=1$, and Theorem~\ref{fp:main} applies when $A_0N_*^2>C_\Phi$. Both the parameter~$a$ and the cutoff energy~$E_0$ may vary along the level~$N=N_*$. The normalized fixed-$a$ King sequence has $a=1$. Its stability analysis uses a different curve in the same two-parameter family.

For every prescribed pair $A_0,N_*>0$ the weak-field factorization~\eqref{weak:factors} already constructs the local King graph with $a\to0$. Indeed $a=\varepsilon s V_0(s^2,a)^2$, with $s=\sqrt\kappa$ and $\varepsilon=(A_0N_*^2)^{-1}$, has derivative one with respect to $a$ when written as $a-\varepsilon sV_0(s^2,a)^2=0$ at $s=a=0$. Thus for each prescribed pair we obtain a unique local graph on a sufficiently small weak-field interval. It satisfies $N_a<0$, $\widehat b'>0$, and the weak-field auxiliary energy estimate there. Proposition~\ref{mod:gen:prop:king-arbitrary-local} gives the derivative at the weak-field endpoint in the variable $s$ and proves these estimates for arbitrary positive data.

\begin{conjecture}[Continuation of the fixed-number King graph]
\label{fp:king-conjecture}
For every $A_0,N_*>0$, the King germ with $a\to0$ extends as a regular graph of compact, asymptotically flat stars with $N=N_*$ and $N_a<0$ through a finite first strict binding-energy maximum and on some interval to its right.
\end{conjecture}

Assume Conjecture~\ref{fp:king-conjecture} for the prescribed pair, as in Corollary~\ref{mod:king-conditional}. Along the continued graph the King observables are locally analytic at positive parameters by Proposition~\ref{king:regular-sheet}. The condition $N_a<0$ therefore gives local analyticity of the graph. Its binding fraction has positive initial slope by Proposition~\ref{mod:gen:prop:king-arbitrary-local}. A negative slope before the first strict maximum would force an earlier interior maximum, necessarily strict by analyticity. Hence $\widehat b'\geqslant0$ up to the peak.

Proposition~\ref{resp:continue} now gives nonnegativity on $V$ throughout that interval. At every stationary parameter the radical is spanned by the tangent, which Lemma~\ref{resp:detect} separates from $H$. Corollary~\ref{resp:persistence} gives a local gap on $H$, including a neighbourhood on both sides of the peak. A finite subcover away from the weak-field endpoint and the local weak-field bound give a common gap $\gamma>0$ up to some point beyond the peak. The resulting group bound is $\gamma^{-1/2}$ by~\eqref{lin:bound}.

To remove the size condition in the King case we must control the geometry of the level set~$N=N_*$, in particular the sign of~$N_a$ and whether the binding fraction reaches a maximum at finite central depth. Conjecture~\ref{fp:conjecture}, which starts with a graph reaching its peak, poses the complementary stability question for general microscopic laws.

\paragraph{Scope of the number constraint.}
In \eqref{st:graph-slope} the contribution of $a'$ can change the
derivative of the binding fraction even when the microscopic law is fixed. For the
polynomial of Theorem~\ref{early:main}, a growing mode precedes the
first peak at fixed~$a$. Applying Theorem~\ref{fp:main} to that same polynomial
at a sufficiently large fixed particle number gives a stable interval beyond
the peak on the resulting graph. Corollary~\ref{early:twopaths} states both conclusions for the same microscopic law. For a power law the two slopes agree, as the next example illustrates.

\section{The linear polytrope at fixed~\texorpdfstring{$a$}{a}}
\label{fp:k1-example}
\index{polytrope!linear worked example}

For the kinetic polytrope $f=A(1-E/E_0)_+$ we can follow the first-peak argument without solving an implicit equation for the particle number. The amplitude $A=A_0a>0$ is constant along the fixed-$a$ sequence. We write $M_1(\kappa),N_1(\kappa),R_1(\kappa)$ for the unit-amplitude stars and $b_1=1-M_1/N_1$. Section~\ref{weak:endpoint-section} uses two facts about these stars. They are compact for every $\kappa>0$ and radially unstable for large $\kappa$. At each star on this sequence the occupied derivative is the constant $q=A/E_0$, so its kinetic norm is explicitly $\|g\|_X^2=(E_0/A)\iint_\Omega e^\lambda g^2\,dx\,dv$. The field energy includes the exterior vacuum.

\begin{corollary}[First peak and finite delayed onset for $k=1$ at fixed~$a$]
\label{fp:k1-worked}
For every fixed $A>0$, the fixed-$a$ sequence for the kinetic polytrope with~$k=1$ has a finite first strict binding maximum $\kappa_b$. There exist $\delta,\gamma>0$ such that
\[
 Q_\kappa[g]\geqslant\gamma\|g\|_{X_\kappa}^2
 \quad(0<\kappa\leqslant\kappa_b+\delta,\ g\in H_\kappa).
\]
Its radial evolution is bounded for all real times on that interval. Defining onset along this connected family of compact stars by
\[
 \kappa_*:=\inf\{\kappa>0:n^-(Q_\kappa|_{H_\kappa})>0\},
\]
we obtain $\kappa_b<\kappa_*<\infty$. These depths are independent of $A$. The ordering holds for a possibly degenerate peak, with $\kappa_*$ defined by the infimum above.
\end{corollary}
\begin{proof}
First put this fixed-$a$ curve in the two-parameter family with arbitrary fixed $A_0,N_*>0$. Since the law is exactly linear, $\Phi(a\eta)=a\eta$, amplitude scaling gives
\begin{equation}
 (M,N,R)(\kappa,a)=(A_0a)^{-1/2}(M_1,N_1,R_1)(\kappa),
 \qquad b(\kappa,a)=b_1(\kappa).
 \label{fp:k1-homogeneity}
\end{equation}
Thus the fixed-number graph is explicit on the entire branch:
\begin{equation}
 a(\kappa)=\frac{N_1(\kappa)^2}{A_0N_*^2},\qquad
 N_a=-\frac{N}{2a}<0,\qquad
 \widehat M=N_*\frac{M_1}{N_1}=N_*(1-b_1).
 \label{fp:k1-number}
\end{equation}
In Theorem~\ref{fp:main} the condition $A_0\Phi'(0)N_*^2>C_\Phi$ controls the error in the linear approximation. Here the error vanishes for every $a>0$.

Which tangent preserves the mass at the peak? Differentiating~\eqref{fp:k1-homogeneity} at fixed $a$ gives
\begin{equation}
 J=M_\kappa N_a-M_aN_\kappa
   =\frac{MN_\kappa-NM_\kappa}{2a}
   =\frac{N^2}{2a}b_1',\qquad
 DM[u]=\frac{J}{N_a}=-N_*b_1'.
 \label{fp:k1-determinant}
\end{equation}
Here $u=\partial_\kappa f+a'\partial_a f$ is the tangent to the fixed-number graph. Along the graph $DN[u]=0$ identically. At a stationary point of $b_1$, \eqref{fp:k1-determinant} also gives $DM[u]=0$. At fixed $a$ the tangent is $\partial_\kappa f$ and stationarity gives $M_1'/M_1=N_1'/N_1$. In particular, $\widehat M$ has a strict minimum at a strict maximum of $b_1$, even if $M_1$ is decreasing there.

Next, Proposition~\ref{weak:observables} yields
\[
 N_1=\kappa^{1/4}(V_{00}+o(1)),\qquad
 b_1=\kappa(W_{00}+o(1)),\qquad b_1'=W_{00}+o(1)>0,
\]
and Theorem~\ref{weak:seed} supplies a uniform auxiliary gap at the weak-field end. The normalized profile is independent of $a$, so the gap transfers along~\eqref{fp:k1-number} even if that graph leaves every prescribed small-$a$ strip. Proposition~\ref{weak:endpoint} supplies a finite $K$ with $b_1'(K)<0$. Positive-parameter analyticity and the initial strict slope imply that the first transition to negative slope is a finite first strict maximum, just as in~\eqref{fp:peak}.

What becomes of $u$ at the maximum? Proposition~\ref{resp:continue} gives $Q|_V\geqslant0$ up to the peak, with radical $\mathbb R u$ at each stationary point. At such a point Lemmas~\ref{resp:central-localization}--\ref{resp:detect} give an angular Casimir with $\ell(u)\ne0$, where $\ell=D\mathcal C_\chi$. For $g\in H$ write $g=su+z$ with $z\in V$ perpendicular to $u$. Then $Q[g]=Q[z]$ and $s\ell(u)=-\ell(z)$. Thus the energy controls $z$ by compactness, and the conserved integral controls the coefficient of $u$ by $\|z\|_X$.

This argument gives a lower bound on the larger space $V\cap\ker\ell$. Keeping $\chi$ fixed, we carry that bound to nearby stars by Corollary~\ref{resp:persistence}. At points of positive slope we already have a bound on $V$. A finite cover away from the weak-field end and the uniform estimate there give a single $\gamma>0$ up to and just beyond the maximum. Immediately beyond it every $g\in V$ with $Q[g]<0$ must have $\ell(g)\ne0$, with $\ell$ evaluated at the new star. This is why the negative direction on $V$ is dynamically inaccessible.

\Needspace{20\baselineskip}
We return to the fixed-$a$ sequence by rescaling each star separately. For an amplitude factor $\zeta>0$ put
\[
 (\mathscr S_\zeta g)(x,v)=\zeta g(\sqrt\zeta\,x,v).
\]
Direct substitution in the free transport and the two metric moments gives, on the transported graph domains,
\begin{equation}
 \mathcal B^\zeta\mathscr S_\zeta
   =\sqrt\zeta\,\mathscr S_\zeta\mathcal B,\qquad
 \mathcal L^\zeta\mathscr S_\zeta
   =\mathscr S_\zeta\mathcal L,\qquad
 U^\zeta(t)\mathscr S_\zeta
   =\mathscr S_\zeta U(\sqrt\zeta\,t).
 \label{fp:k1-dynamical-scaling}
\end{equation}
The kinetic norm squared and $Q$ both scale by $\zeta^{-1/2}$, and the first identity maps the transport range, its closure and its domain to their counterparts. Accessibility, the energy gap and growing-mode existence are therefore preserved; a growing rate is multiplied by $\sqrt\zeta$. Thus the varying amplitude on the fixed-number graph does not change the location in $\kappa$ of any of these properties. The corrected high-field result used in Proposition~\ref{weak:endpoint} gives an accessible perturbation of negative energy at a finite point of this same branch. Theorem~\ref{lin:mode-count} converts its negative index to a growing mode. Together with the physical gap beyond $\kappa_b$, this proves $\kappa_b<\kappa_*<\infty$.
\end{proof}

At the first binding maximum, Theorem~\ref{mod:poly:thm:component17} below gives $M_1'<0$ and $N_1'<0$. Thus~\eqref{fp:k1-number} gives $a'/a=2N_1'/N_1<0$ on the fixed-number graph. To compare the tangents at the same star, fix $a=a_0$ and take $N_*=N_1(\kappa_b)/\sqrt{A_0a_0}$. Then $a(\kappa_b)=a_0$, and the two tangents are distinct.

Appendix~\ref{app:guide} compares the peak with variational tests and finite-amplitude evolutions. For other powers the first question is how far the stars remain compactly supported.

\part[Binding Maxima at Fixed \texorpdfstring{$a$}{a} and at Fixed Particle Number]{Binding Maxima at Fixed~$a$\\and at Fixed Particle Number}
\chapter{Polytropic Sequences}\label{mod:polytropes}

For a power-law cutoff, the fixed-$a$ sequence and the sequence at fixed particle number have the same fractional binding energy at each central depth, even though their masses can differ. Does the common binding curve have a first maximum? If so, how does its location compare with the onset of radial instability on the same connected component? The homogeneity of the power law identifies the static response at a maximum. Whether a maximum exists depends on the exponent. For exponents just below $7/2$, the binding fraction increases throughout the component issuing from the Newtonian limit. The first component can therefore end without a binding maximum.

\section{Homogeneity, amplitude scaling and fixed particle number}
\index{polytrope!homogeneity}

Fix $k>0$ and $A_0>0$. Write $\eta=1-E/E_0$, $y=\log E_0-\mu$ and $\kappa=y(0)$. For a pure power, the dependence of $f$ on $A_0$ and $a$ is through the single amplitude $A_0a^k$. In the family $f=A_0(a\eta)_+^k$, let $(M_1,N_1,R_1)$ be the observables at the same $\kappa$ for the reference law $\eta_+^k$. The spatial scaling in Proposition~\ref{co:homology} takes the exact form
\[
 (M,N,R)(\kappa,a)=(A_0a^k)^{-1/2}(M_1,N_1,R_1)(\kappa),
 \qquad b(\kappa,a)=1-M_1(\kappa)/N_1(\kappa).
\]
Indeed the moment functions at fixed $y$ have the common factor $\zeta=A_0a^k$. Replacing $r$ by $\sqrt{\zeta}\,r$ in the reference radial solution, and multiplying the enclosed mass by $\zeta^{-1/2}$, solves both field equations and leaves $2m/r$ unchanged. This preserves $E_0$, $\kappa$ and the redshift to infinity. To see how the scaling preserves dynamical accessibility, we compare the energy norms. Write $q_\zeta(r,v)=\zeta q_1(\sqrt\zeta r,v)$ and define
\begin{equation}\label{pol:homology-unitary}
 (\mathscr U_\zeta g)(x,v)=\zeta^{5/4}g(\sqrt\zeta x,v).
\end{equation}
In the squared norm the factors from $g^2$, $q^{-1}$ and $dx$ are
$\zeta^{5/2}$, $\zeta^{-1}$ and $\zeta^{-3/2}$, respectively.
The metric weight changes only in its argument, so this map is unitary from $X_1$ to $X_\zeta$. Moreover
$m_{\mathscr U_\zeta g}(r)=\zeta^{-1/4}m_g(\sqrt\zeta r)$;
substitution in the field term gives
$Q_\zeta[\mathscr U_\zeta g]=Q_1[g]$.
Both transport along the background geodesics and its metric correction scale by
$\sqrt\zeta$, whence, first on the smooth interior core and then on its graph closure,
\[
 \mathcal B_\zeta\mathscr U_\zeta
 =\sqrt\zeta\,\mathscr U_\zeta\mathcal B_1,
 \qquad H_{X,\zeta}=\mathscr U_\zeta H_{X,1}.
\]
The complete linearized generators obey the same conjugacy. Thus a mode $e^{\lambda t}$ becomes $e^{\sqrt\zeta\lambda t}$, in agreement with~\eqref{co:dynamical-scaling}. The scaling preserves both the negative index and the existence of a growing mode. It identifies the perturbation spaces at two individual equilibria. Whether the tangent to the fixed-$a$ sequence is accessible requires a separate test. The level $N=N_*$ is obtained for exactly one positive $a$ at each compact reference star, namely
\begin{align*}
 a(\kappa)&=\left(\frac{N_1(\kappa)^2}{A_0N_*^2}\right)^{1/k},\qquad
 \widehat b'=b_\kappa\,,\\
 J&=M_\kappa N_a-M_aN_\kappa=\frac{kN^2}{2a}b_\kappa\,.
\end{align*}
Thus a vanishing derivative of the binding fraction at fixed~$a$ detects a degeneracy of the two-constraint form. To decide what this implies for dynamics we work on a connected component of compact equilibria.

We use $X$ and $Q$ as in~\eqref{fp:space}--\eqref{fp:quadratic}. For some arguments we pass to the unitarily equivalent space $Y=L^2_{\rm sph}(\Omega,qe^\lambda dx\,dv)$, whose vectors $u$ correspond to $g=qu$ in $X$. Write $H_X$ for the closed subspace of dynamically accessible perturbations in~$X$ and $H$ for its inverse image in $Y$. Put $\mathcal V=\ker DM\cap\ker DN$ in $X$. For a connected component $I$, define its radial onset by
\[
 \kappa_*^I=\inf\{\kappa\in I:n^-(Q_\kappa|_{H_{X,\kappa}})>0\},
 \qquad \inf\varnothing=+\infty.
\]
Here $n^-$ is the maximal dimension of a negative subspace. In the closed spherical index theorem an accessible perturbation of negative energy gives a growing mode. The positive estimates below control the group for all real times.

\section{Finite matter radii and the Newtonian limit}
\index{polytrope!intervals of compact support}

Let $\mathcal D_k$ consist of the positive $\kappa$ for which the regular central solution has a finite matter radius. We call the connected components of~$\mathcal D_k$ the compact-support components. Put $n=k+3/2$ and $c_\rho=4\pi\sqrt{2}A_0{\rm B}(3/2,k+1)$ for the $a=1$ family. The beta substitution in Lemma~\ref{st:cutoff-powers} gives $\rho=c_\rho y^n G(y)$ and $p=c_\rho y^{n+1}H(y)/(n+1)$ in matter, where $G,H$ are analytic at zero with $G(0)=H(0)=1$. The compact-support threshold comes from the surface behaviour of the corresponding Lane--Emden profile. The sharp converse at and above that threshold uses the relativistic moment functions.

For the Newtonian problem, the finite-radius assertion below is the constant-index case of Heinzle and Uggla~\cite[Theorem~6.2]{HeinzleUggla2003}. The radial proof below also gives the sign of the derivative at the first zero.
\begin{lemma}[A simple first zero of the Lane--Emden solution]\label{mod:poly:lem:lane-emden-ms}
For $1<n<5$, the regular Lane--Emden solution
\[
 \theta''+2\theta'/x+\theta_+^n=0,\qquad
 \theta(0)=1,\quad\theta'(0)=0
\]
has a finite first zero $X_n$, with
$U_n=-X_n^2\theta'(X_n)>0$.
\end{lemma}
\begin{proof}
Write $u=-x^2\theta'$. While $\theta>0$,
$u'=x^2\theta^n$ and $u>0$. If there were no finite zero, monotonicity
would first give $\theta\downarrow0$, since a positive limiting value
would force $-\theta'$ to grow linearly. Moreover
$u(x)\geqslant x^3\theta(x)^n/3$, hence
$-\theta'\geqslant x\theta^n/3$ and
$\theta(x)\leqslant Cx^{-\alpha}$, $\alpha=2/(n-1)$, for $x\geqslant1$.
For $1<n<3$ one has $\alpha>1$, whereas
$\theta(x)=\int_x^\infty u(s)s^{-2}ds\geqslant u(1)/x$. This is a
contradiction. For $n=3$, the latter lower bound makes
$u(x)\geqslant c\log x$, and then
$\theta(x)\geqslant u(x)/x\geqslant c\log x/x$, contradicting the upper bound
$C/x$. For $3<n<5$, integration of the upper density bound gives
$u(x)\leqslant Cx^{1-\alpha}$. The radial Pohozaev expression~\cite{Pohozaev1965}
\[
 \mathcal P=x^3\left(\frac{(\theta')^2}{2}
              +\frac{\theta^{n+1}}{n+1}\right)
                 +\frac{x^2}{2}\theta\theta'
\]
satisfies $\mathcal P(0)=0$ and
$\mathcal P'=(5-n)x^2\theta^{n+1}/[2(n+1)]>0$.
Since $|\theta'|=u/x^2\leqslant Cx^{-1-\alpha}$ and $\alpha(n-1)=2$,
\[
 x^3|\theta'|^2+x^3\theta^{n+1}+x^2|\theta\theta'|
 \leqslant Cx^{1-2\alpha}\longrightarrow0 .
\]
This contradicts the strict increase of $\mathcal P$ from zero. At the finite first zero,
$u(X_n)>0$, proving transversality.
\end{proof}

\begin{proposition}[Finite radius at small central depth]\label{mod:poly:prop:smallcompact-ms}
For every fixed $A_0>0$ and $0<k<7/2$, all sufficiently small
$\kappa>0$ give regular equilibria with compactly supported matter. Their rescaled backgrounds
converge through the surface to the regular Lane--Emden solution of
exponent $n=k+3/2$.
\end{proposition}
\begin{proof}
Rein and Rendall~\cite[Theorem~3.2]{RR1993Static} obtained compact relativistic polytropes by perturbing the Newtonian solution. Here we keep the amplitude fixed and use the central parameter to rescale the radius and mass. Let $\ell=(4\pi c_\rho)^{-1/2}$ and set
\[
 r=\ell\kappa^{(1-n)/2}x,\quad
 m=\ell\kappa^{(3-n)/2}U,\quad y=\kappa\Theta.
\]
With the analytic moment factors normalized by
$G(0)=H(0)=1$, the equations become
\begin{alignat*}{2}
 U'&=x^2\Theta_+^nG(\kappa\Theta_+),\qquad &U(0)&=0,\\
 \Theta'&=-\frac{U/x^2+\kappa x\Theta_+^{n+1}H(\kappa\Theta_+)/(n+1)}{1-2\kappa U/x},\qquad &\Theta(0)&=1.
\end{alignat*}
Fix $B>X_n$ and write $U_0=-x^2\theta'$ for the limiting mass on $[0,B]$, with the positive-part equation continued into vacuum. On a fixed bounded range of $\Theta$, integration of $U'$ gives $|U(x)|\leqslant C_B x^3$, so $1-2\kappa U/x\geqslant1/2$ for small $\kappa$. Put $D(x)=\sup_{s\leqslant x}|\Theta(s)-\theta(s)|$. The bounded derivative of $z\mapsto z_+^n$ and $|G(\kappa z)-1|\leqslant C_B\kappa$ on that range give
\[
 |U(x)-U_0(x)|\leqslant C_B\int_0^x t^2(D(t)+\kappa)\,dt
                 \leqslant C_Bx^3(D(x)+\kappa).
\]
The two relativistic contributions to $\Theta'+U/x^2$ satisfy
\begin{align*}
 \left|\frac{\kappa x\Theta_+^{n+1}H(\kappa\Theta_+)}{(n+1)(1-2\kappa U/x)}\right|&\leqslant C_B\kappa x,\\
 \left|\frac{U}{x^2(1-2\kappa U/x)}-\frac{U}{x^2}\right|
   &=\frac{|U|}{x^2}\frac{2\kappa|U|/x}{|1-2\kappa U/x|}
 \leqslant C_B\kappa x^3 .
\end{align*}
It follows that $D(x)\leqslant C_B\int_0^x t(D(t)+\kappa)\,dt\leqslant C'_B\kappa$ by Gronwall's inequality~\cite[Lemma~2.7]{TeschlODE}. Applying the estimates up to the first exit from $|\Theta-\theta|\leqslant1$ rules out such an exit before $B$. Substitution into the differential equations gives convergence of both first radial derivatives away from zero. Since $n>1$, the positive-part
right sides are continuously differentiable in the matter variables,
so the convergence extends slightly through the vacuum boundary.
Lemma~\ref{mod:poly:lem:lane-emden-ms} then gives a unique nearby transverse
first zero. Positivity before this zero and the central construction exclude earlier roots.
\end{proof}
\begin{theorem}[The sharp existence range for positive kinetic exponents]\label{mod:poly:thm:existence-ms}
For fixed $A_0>0$ and $k>0$, at least one regular star of finite radius exists
if and only if $0<k<7/2$. If $0<k\leqslant3/2$, every $\kappa>0$ gives a
compact star, so $\mathcal D_k=(0,\infty)$. For every
$0<k<7/2$, $\mathcal D_k$ contains an interval $(0,\kappa_0)$ with $\kappa_0>0$.
\end{theorem}
\begin{proof}
Proposition~\ref{mod:poly:prop:smallcompact-ms} gives the initial interval of finite-radius equilibria for~$0<k<7/2$. The conformal mass argument below excludes~$k\geqslant7/2$. For $0<k<3/2$ finite extent also follows from Rein and Rendall~\cite[Theorem~3.1(b)]{RR2000} with angular exponent zero. The following direct proof includes $k=3/2$, or $n=3$. Suppose the solution from Proposition~\ref{st:local} has no finite surface. Since~$\rho_y>0$ and~$y'<0$ in matter, the density is nonincreasing. Lemma~\ref{pol:local-buchdahl} below keeps~$1-2m/r>1/9$. Since the moments extend as~$C^1$ functions through zero, the solution continues with~$y>0$ at every finite radius. A positive limit of~$y$ would give~$m(r)\geqslant cr^3$ for large~$r$, contradicting the same bound. Thus~$y\downarrow0$ and
\begin{equation*}
 y(r)=\int_r^\infty(-y'(s))\,ds
       \geqslant\int_r^\infty\frac{m(s)}{s^2}\,ds\geqslant\frac{m(r)}{r}\,.
\end{equation*}
By Lemma~\ref{st:cutoff-powers}, $\rho(y)\geqslant c y^n$ on the tail. Hence
\begin{equation*}
 (m^{1-n})'=-4\pi(n-1)r^2m^{-n}\rho
       \leqslant -4\pi c(n-1)r^{2-n}\,.
\end{equation*}
The integral on the right diverges to~$-\infty$, logarithmically at~$n=3$, contradicting positivity of~$m^{1-n}$.

The endpoint~$n=3$ also illustrates the equality case of the finite-extent criterion of Fj\"allborg--Heinzle--Uggla~\cite[Theorem~4.2 and its first remark]{FHU07}.
In our case their angular exponent is~$l=0$. Their variable~$\eta$ in (11) is our~$y$, and their pressure ratio is~$\sigma=p/\rho$. The profile
$A_0(1-E/E_0)^k$ is continuous in the occupied energy interval and
is bounded at cutoff by a positive power, as required. The fixed-domain
beta formulas give
\[
 \sigma(y)=\frac{y}{n+1}\frac{H(y)}{G(y)},\qquad
 \sigma'(0)=\frac{1}{n+1}.
\]
The ratio factors are analytic at zero and smooth for every positive
finite enthalpy. Choose the bounded state coordinate
$\Omega=1-e^{-y}$, equivalently $\omega=e^y-1$ before compactification.
Then $\sigma'\circ y(\Omega)\in C^1[0,1)$. The auxiliary coefficient
$\sigma\,d\log\omega/dy=\sigma e^y/(e^y-1)$ is bounded because its limit at zero is $1/(n+1)$, while $0<\sigma<1/3$
controls the large-$y$ limit. Thus the
asymptotically polytropic equality refinement applies when $n\leqslant3$.
At the borderline $k=3/2$, direct expansion of the same beta integrals
gives
\begin{align*}
 p&=\frac{c_\rho}{4}y^4(1+7y/8+O(y^2))\,,\\
 \rho&=c_\rho y^3(1+27y/32+O(y^2))\,,\\
 \sigma&=y/4+y^2/128+O(y^3)\,.
\end{align*}
In particular~$\sigma'(0)=1/4$ and the required~$C^1$ extension is explicit.

\emph{Exclusion of compact stars for $k\geqslant7/2$.}
We use the sign criterion of W.~Simon~\cite{WSimon1993} in the form given in~\cite{WSimon2002}. His enthalpy integral $\Gamma$ equals $y$ since $p_y=\rho+p$ and $p(0)=0$, so his $I_0$ is $h\rho-6p$ with $h=e^y-1$. We determine its sign from the kinetic moments and use the enclosed mass of the conformal metric to rule out a finite surface. At fixed amplitude the pressure is proportional to $(1+h)^{-k}h^{k+5/2}J_k(h)$, where
\[
 J_k(h)=\int_0^1(1-u)^k[u(2+hu)]^{3/2}\,du .
\]
Differentiation under the integral gives
\[
 J_k'(h)=\tfrac{3}{2}\int_0^1(1-u)^k u^{5/2}(2+hu)^{1/2}\,du>0 .
\] Since $p_y=\rho+p$, a logarithmic derivative gives
\[
 \frac{h\rho-6p}{p}
 =k-\frac{7}{2}+\frac{3}{2}h+h(1+h)\frac{J_k'(h)}{J_k(h)}>0
 \qquad(k\geqslant7/2,\ h>0).
\]
To see why this rules out a finite surface, put $V=e^\mu$, $\psi=(1+V)/2$ and conformally rescale the spatial metric $g$ to $\widetilde g=\psi^4g$. The field equations give $R_g=16\pi\rho$ and $\Delta_gV=4\pi V(\rho+3p)$, so
\[
 R_{\widetilde g}=\frac{256\pi}{(1+V)^5}
                 [\rho(1-V)-6Vp].
\]
The bracket equals $V[h\rho-6p+\rho e^y(E_0^{-1}-1)]$. It is positive in matter when $E_0\leqslant1$. The conformal radius $\widetilde r=\psi^2r$ is strictly increasing because $V'\geqslant0$. Its enclosed mass is
\[
 \widetilde m=\frac{\widetilde r}{2}
 \left[1-(1-2m/r)\left(1+\frac{2rV'}{1+V}\right)^2\right],
 \qquad
 \frac{d\widetilde m}{d\widetilde r}=\frac{1}{4} R_{\widetilde g}\widetilde r^2.
\]
This mass starts at zero and increases strictly inside matter. But in the Schwarzschild exterior $1+2rV'/(1+V)=V^{-1}$ and $\widetilde m=0$, a contradiction. The same computation excludes a finite-mass equilibrium of infinite radius with a Keplerian tail and $E_0=1$. In that case $y=M/r+O(r^{-2})$, $V'=M/r^2+O(r^{-3})$, and $\widetilde m$ would tend back to zero. These expansions follow by first using $4\pi r^3p\leqslant m$ and the mass bound to get $y=O(1/r)$, then inserting $\rho=O(y^{k+3/2})$, $p=O(y^{k+5/2})$ into the field equations. At $k=7/2$ both $3h/2$ and $h(1+h)J_k'(h)/J_k(h)$ are strictly positive for $h>0$.
\end{proof}

\begin{lemma}[A local Buchdahl bound]\label{pol:local-buchdahl}
At every radius of a regular isotropic star with nonincreasing density and nonnegative pressure, $2m(r)/r<8/9$. No vacuum boundary at that radius is required.
\end{lemma}
\begin{proof}
We use Buchdahl's comparison~\cite{Buchdahl1959} at an interior radius. For a bound retaining the pressure there, see Martin and Visser~\cite[Theorem~4]{MartinVisser2003}. Put $x=r^2$, $w=m/r^3$, $Y=\sqrt{1-2wx}$ and $\zeta=e^\mu$. The field equations and equality of radial and tangential pressures give
\[
 (Y\zeta_x)_x=\frac{\zeta}{2Y}w_x\leqslant0,\qquad
 Y\zeta_x=\frac{\zeta(w+4\pi p)}{2Y}.
\]
The sign follows from decreasing density, which implies $w_x\leqslant0$. Fix a positive $x_0$ in the regular region and put $w_0=w(x_0)$, $Y_0=Y(x_0)$. Integrating the first identity, and using $w(x)\geqslant w_0$ for $x\leqslant x_0$, gives
\[
 \zeta(x_0)-\zeta(0)
 \geqslant Y_0\zeta_x(x_0)\int_0^{x_0}\frac{dx}{Y(x)}
 \geqslant\frac{\zeta(x_0)w_0}{2Y_0}
       \frac{1-Y_0}{w_0}.
\]
Here $Y(x)\leqslant\sqrt{1-2w_0x}$ and the last integral has been evaluated explicitly. Since $\zeta(0)>0$, one has $1>(1-Y_0)/(2Y_0)$, hence $Y_0>1/3$. The estimate prevents degeneration of the metric denominator when continuing the regular solution.
\end{proof}

\begin{proposition}[Finite component endpoints]\label{pol:finite-component-endpoint}
The set~$\mathcal D_k$ is open. At a finite positive endpoint of any of its components,
\[
 R\longrightarrow\infty,\qquad M/R\longrightarrow0,
 \qquad E_0\longrightarrow1
\]
as the parameter approaches from within that component. This assertion alone does not bound $M$ or $N$.
\end{proposition}
\begin{proof}
A finite surface is transverse since $y'(R)=-M/[R(R-2M)]<0$. Continuous dependence through the zero-extended matter equations therefore proves openness. Lemma~\ref{pol:local-buchdahl} supplies a common denominator bound on all finite radial intervals. A bounded sequence of surface radii would have a finite limiting surface and $m>0$ there by central regularity. At such a surface $y'=-M/[R(R-2M)]<0$, so the surface persists on an open parameter neighbourhood, contrary to the endpoint property. At each fixed radius the limiting solution is regular and positive. Its decreasing limit at infinity is zero, since otherwise the Buchdahl bound would fail. For $s<R$, decreasing density gives $m(s)\geqslant M(s/R)^3$. Integrating $-y'\geqslant m(s)/s^2$ from $r_0$ to $R$ yields $y(r_0)\geqslant (M/2R)(1-r_0^2/R^2)$. Passing first to the endpoint and then to $r_0\to\infty$ gives~$M/R\to0$. Matching at the surface now gives $E_0\to1$.
\end{proof}
\begin{proposition}\label{mod:poly:prop:komar17}\label{mod:poly:subsec:pressure18}
At every compact regular isotropic polytropic star with $k>0$, define
\[
 P=\mathcal P=\int_{\mathbb R^3}e^{\mu+\lambda}p\,dx>0.
\]
Then
\begin{equation}\label{mod:poly:eq:pressure18}
 E_0N=M+(k-2)\mathcal P,\qquad
 b=1-E_0-(2-k)\frac{\mathcal P}{N}.
\end{equation}
In particular, for $0<k\leqslant2$, $b\leqslant1-E_0$. At a finite endpoint of a compact-support component, $\limsup b\leqslant0$ in that range. For $k>2$,
\[
 b<1-\frac{6E_0}{k+4},\qquad
 \limsup b\leqslant\frac{k-2}{k+4}
\]
at such an endpoint, with the first bound valid throughout the component.
\end{proposition}
\begin{proof}
At fixed $x$ the function $\eta f=A\eta_+^{k+1}$ vanishes at the momentum cutoff and has an integrable derivative. For every $k>0$ we can therefore integrate $\operatorname{div}_v(v\eta f)$ to obtain
\[
 3\int\eta f\,dv
 =\frac{(k+1)e^\mu}{E_0}\int \frac{|v|^2}{\epsilon}f\,dv
 =\frac{3(k+1)e^\mu}{E_0}p.
\]
Writing $E_0=E+E_0\eta$ inside the particle-density integral yields
\[
 E_0\int f\,dv=e^\mu\{\rho+(k+1)p\}.
\]
The static Komar formula~\cite{Komar1959}, in the isotropic case of the Einstein--Vlasov virial identity~\cite{CCSS2010}, reads in the physical normalization
\[
 M=\int e^{\mu+\lambda}(\rho+3p)\,dx.
\]
For completeness, it follows by integrating
$(r^2e^{\mu-\lambda}\mu')'=4\pi r^2e^{\mu+\lambda}(\rho+3p)$. The central boundary term vanishes and the Schwarzschild exterior gives the boundary value $M$ at infinity. Integrating the preceding momentum identity against $e^\lambda dx$ proves \eqref{mod:poly:eq:pressure18}. For $k\leqslant2$ use $\mathcal P>0$. Since $\rho>3p$ in matter, the Komar integral gives $M>6\mathcal P$. For $k>2$ apply this to $1-b=E_0/[1+(k-2)\mathcal P/M]$. Finally $E_0\to1$ by Proposition~\ref{pol:finite-component-endpoint}.
\end{proof}

\section{First maxima and the onset of radial instability}\label{pol:component-section}
\index{polytrope!first maxima}

Write $I_k=(0,\kappa_c)$ for the component issuing from the Newtonian end. Along the curve of fixed particle number we have~$\widehat M'=-N_*b'$. Thus at a stationary point of~$b$ the tangent preserves both mass and particle number to first order. We shall see that it spans the radical of~$Q$ on~$\mathcal V=\ker DM\cap\ker DN$. Near each such point a single scalar factor determines whether the negative index changes. To decide whether the direction is accessible, we test it against conserved moments of angular momentum.

The scalar observables $M,N,R,E_0$ are analytic at each compact positive star. The fixed-interval beta integrals are analytic at positive $y$. A contraction at the regular centre propagates this dependence to a fixed small positive enthalpy section. From that section one can use real $y$ as the independent variable down to zero. There the right sides need only be continuous in $y$ and analytic, uniformly locally Lipschitz functions of the state $(r,m,N_r)$. Their denominators $r-2m$ and $m+4\pi r^3p$ stay away from zero on the reference outer section. Picard iteration then gives analytic dependence of the terminal data, even for nonintegral powers.

By homogeneity we may take $a=1$ and use $A_0$ for the full amplitude. A prime on an observable denotes differentiation in~$\kappa$ at fixed amplitude. Write $t=\partial_\kappa f$, $s=\partial_{\log A_0} f$, including the change in the metric in both, and $c=(\log E_0)'$. Since the full amplitude is proportional to $a^k$, the response to a change in $\log a$ is $ks$.

To compare the forms at nearby stars, we scale the spatial support and each occupied momentum ball to unit size. Put
\[
 x=R_\kappa\xi\omega,\qquad
 v=\sqrt{e^{2y_\kappa(R_\kappa\xi)}-1}\,\mathbf u,\qquad
 0\leqslant\xi\leqslant1,\quad \omega\in\mathbb S^2,\quad |\mathbf u|\leqslant1 .
\]
In these variables write $q_\kappa e^{\lambda_\kappa}\,dx\,dv=\mathfrak{w}_\kappa(\xi,\mathbf u)\,d\varpi$, where
\[
 d\varpi=\xi^2(1-\xi)^{k+1/2}(1-|\mathbf u|^2)^{k-1}\,d\xi\,d\omega\,d\mathbf u .
\]

The transverse zero of~$y_\kappa$ gives a factor~$(1-\xi)^{3/2}$ in the momentum volume. In \mbox{$q_\kappa=kA_0\eta_\kappa^{k-1}/E_0$}, rationalizing~$\eta_\kappa=1-e^{-y_\kappa}\epsv$ yields the factor \mbox{$[(1-\xi)(1-|\mathbf u|^2)]^{k-1}$}. The quotients extend continuously and stay positive up to the boundary, as in~\eqref{pol:eq:Cweight17}. Thus~$\mathfrak{w}_\kappa$ is locally bounded above and away from zero. In the variable~$\widetilde u=\sqrt{\mathfrak{w}_\kappa}\,u$, the map~$qu\mapsto\sqrt{c_{\rm grav}}\,m_{qu}$ of~\eqref{fp:quadratic} has kernel
\begin{equation*}
 \sqrt{c_{{\rm grav},\kappa}(\varrho)}\,
 \mathbf 1_{R_\kappa\xi<\varrho}\,
 \epsv e^{-\lambda_\kappa(R_\kappa\xi)}\sqrt{\mathfrak{w}_\kappa(\xi,\mathbf u)}
\end{equation*}
relative to~$d\varpi$, with target~$L^2(0,\infty;d\varrho)$. Take a local lower bound~$R_{\min}>0$ for~$R_\kappa$. The kernel varies continuously almost everywhere and its square is bounded by~$C\varrho^{-2}\mathbf 1_{R_{\min}\xi<\varrho}$, including in the exterior. Integration in~$\varrho$ gives~$C/(R_{\min}\xi)$, integrable against~$d\varpi$ since its radial weight contains~$\xi^2$ and~$k>0$. Dominated convergence gives Hilbert--Schmidt continuity even for~$0<k<1$.

The responses and the gradients in~\eqref{var:constraint-gradients} are continuous in the same representation. Indeed, after division by~$q$, the gradients are bounded continuous functions in the support coordinates, as are
\begin{equation*}
 t/q=E\,\partial_\kappa y,\qquad
 s/q=(E_0-E)/k+\tfrac{1}{2} Er\,\partial_r y\,,
\end{equation*}
where the derivatives are taken before changing coordinates. Multiplication by~$\sqrt{\mathfrak{w}_\kappa}$ preserves these bounds. Independence of the two gradients gives a norm-continuous projection onto~$\mathcal V$ by the Gram matrix formula of Sect.~\ref{resp:continuity-section}. After local unitary identification the restriction of~$Q$ to~$\mathcal V$ is therefore a norm-continuous path of self-adjoint Fredholm operators, each the identity minus a compact operator. The projections used here involve just the two constraint gradients.

\paragraph{The scalar factor at a critical point.}
Write $t=\partial_\kappa f$, $s=f+(r/2)f_r$, and $c=E_0'/E_0$.
The derivatives with respect to central depth and amplitude give
\begin{alignat*}{2}
 Q[t,h]&=cDM[h],\qquad &
 Q[s,h]&=-DM[h]/k+E_0DN[h]/k,\\
 DM[s]&=-M/2,\qquad & DN[s]&=-N/2.
\end{alignat*}
To see why these responses exhaust the multiplier space even when the energy derivative diverges at the cutoff, suppose that \(Q[g,\cdot]=u\,DM+\gamma\,DN\). Interchanging the order of integration in the mass term of~\eqref{fp:quadratic} gives
\begin{align*}
 g/q&=\gamma+\epsilon_v e^{-\lambda}(U_g+u+\gamma V_N)\,,\\
 U_g(r)&=\int_r^\infty\frac{e^{\mu+3\lambda}(1+2s\mu')}{s^2}\,m_g(s)\,ds\,.
\end{align*}
Here \(V_N(r)=4\pi\int_r^R s e^{3\lambda}\nu(s)\,ds\) inside matter and \(V_N=0\) in vacuum. The initial estimate \(m_g=O(r^{3/2})\|g\|_X\) makes \(U_g\) bounded at the centre. The displayed formula now gives bounded \(g/q\) and \(m_g=O(r^3)\). Set \(\xi=u-e^{-\mu-\lambda}(U_g+u+\gamma V_N)\). Integration by parts in momentum gives \(\int qw^2/\epsilon_v\,dv=e^{-\mu}\nu\) and \(\int qw^2\,dv=e^{-\mu}(\rho+p)\), since \(f\) has zero trace and its momentum derivative is integrable for \(k>0\). Differentiation of the radial primitive and use of the field equations give
\[
 \xi'=e^{2\lambda}(1+2r\mu')m_g/r^2+4\pi r e^{2\lambda}p_g,\qquad
 \xi(r)=-DM[g]/(r-2M)\quad(r\geqslant R).
\]
Conversely the same primitive identity, integrated from infinity, gives the multiplier functional for any regular physical response of the form \(g/q=\gamma+E(u-\xi)\). Taking \((u,\gamma)=(c,0)\) or \((-1/k,E_0/k)\) verifies the preceding identities for \(t,s\).

Since \(f/q=(E_0-E)/k\), write \(g=a_1 f+qE\theta\), where \(a_1=k\gamma/E_0\) and \(\theta=u+\gamma/E_0-\xi\). Its two radial equations are
\begin{align*}
 m_g'&=4\pi r^2(a_1\rho+\rho_y\theta),\\
 \theta'&=-\frac{1+8\pi r^2p}{(r-2m)^2}m_g
          -\frac{4\pi r^2}{r-2m}(a_1p+p_y\theta).
\end{align*}
At the centre \(m_g(0)=0\) and \((\theta(0),a_1)\) are the only free data. For a difference of solutions with equal data, integration gives \(|\delta m_g(r)|\leqslant Cr^3\sup_{s\leqslant r}|\delta\theta(s)|\); write \(D(r)=\sup_{s\leqslant r}|\delta\theta(s)|\). Since \(r-2m\asymp r\) at the centre, the second equation gives
\[
 |\delta\theta(r)|\leqslant C\int_0^r
 \left(s^{-2}|\delta m_g(s)|+s|\delta\theta(s)|\right)ds
 \leqslant Cr^2D(r).
\]
Taking the supremum on the left yields \(D(r)\leqslant Cr^2D(r)\). Thus the difference vanishes near the centre. Uniqueness extends to the surface since \(\rho_y=O(y^{k+1/2})\) and \(p_y=O(y^{k+3/2})\). The vectors \(t,s\) have independent data \((1,0)\) and \((0,1)\), respectively. This proves completeness even when \(f_E\) diverges at the cutoff.

Symmetry yields $M'-E_0N'=kMc/2$. By completeness, finding the radical of~$Q|_{\mathcal V}$ now amounts to imposing both constraints on the plane spanned by~$t,s$. The response matrix is
\[
 R_2=\begin{pmatrix}M'&-M/2\\N'&-N/2\end{pmatrix},
 \qquad\det R_2=\frac{N^2}{2}b'.
\]
Thus $Q|_{\mathcal V}$ is nondegenerate when $b'\ne0$ and has radical
$\mathbb Rz$ when $b'=0$, where $z=t+2(N'/N)s$.
Indeed, $DN[s]=-N/2$ makes~$z$ the tangent at fixed particle number, and its variation of the central depth is one. At a critical point $N'$ cannot vanish. If it did,
$M'=c=0$, so the response to a change of central depth at fixed~$a$ has zero exterior data
$m_t=M'$ and $\theta_t=c+M'/(r-2M)$. Backward uniqueness of the
regular linearized system gives $\theta_t(0)=0$, contradicting
$\theta_t(0)=1$. Define the continuous coefficient
\[
 a_c(\kappa):=c(\kappa)-\frac{2N'(\kappa)}{kN(\kappa)}.
\]
At every critical point the first law gives the exact value
\begin{equation}\label{mod:poly:eq:schur-coefficient}
 a_c=-\frac{2E_0N'}{kM}\ne0\qquad (b'=0).
\end{equation}

Away from the critical point the tangent~$z$ still preserves particle number, but its mass variation is~$-Nb'$. To cancel this variation locally, choose a continuous $v\in\ker DN$ with
$DM[v]=1$. Independence of the constraint gradients permits this.
For all nearby parameters put $w=z+Nb'v\in\mathcal V$. Then
\[
 DM[z]=-Nb',\quad DN[z]=0,\qquad
 Q[w,w]=a_cNb'+N^2(b')^2Q[v,v],
\]
and $Q[w,h]=Nb'Q[v,h]$ for $h\in\mathcal V$.
Let $W_\kappa=\mathcal V_\kappa\cap w_\kappa^\perp$.
It has a norm-continuous local trivialization, and its compressed form
operator $L_W$ is invertible near the critical point because at that point
$\mathbb Rw$ is exactly the radical of the Fredholm form. Let
$\zeta_W\in W_\kappa$ represent the functional $h\mapsto Q[v,h]$
on $W_\kappa$. In the decomposition
$\mathcal V_\kappa=\mathbb Rw_\kappa\oplus W_\kappa$, completing the
square gives the scalar Schur complement
\begin{align}
 d(\kappa)&=N(\kappa)b'(\kappa)
       \{a_c(\kappa)+N(\kappa)b'(\kappa)r(\kappa)\},
       \label{mod:poly:eq:schur17}\\
 r(\kappa)&=Q[v,v]-(L_W^{-1}\zeta_W,\zeta_W)_X.\nonumber
\end{align}
The normalization of $w$ leaves the sign of $d$ unchanged. Since~$Q[w,h]=Nb'Q[v,h]$ on~$W_\kappa$, completing the square changes~$Q[w,w]$ only by a term of order~$(b')^2$. The function $r$ is continuous and locally bounded.
Because $a_c$ is nonzero at the reference critical point, shrinking
the neighbourhood gives, at every nearby noncritical parameter,
\[
 \operatorname{sgn}d(\kappa)
 =\operatorname{sgn}\{a_c(\kappa)b'(\kappa)\}.
\]
The index of $Q|_{\mathcal V}$ is the index of $L_W$ plus the
negative index of this scalar factor. Thus the restricted indices on the two sides of a zero of $b'$ agree if $b'$ does not change sign. The test applies to zeros of any order.

\subsection*{The second constraint at the Newtonian end}
\addcontentsline{toc}{subsection}{The second constraint at the Newtonian end}
\index{polytrope!neutral dilation at the Newtonian end}
At~$n=k+3/2=3$ the Lane--Emden dilation preserves the limiting mass. How then can we exclude a neutral direction near the Newtonian end? We shall show that the negative index on the full kinetic space is one and that the plane of the two static responses already contains a negative direction. Indeed, the determinant of the form on this plane has the sign of~$(\log E_0)'b'$, which is negative near the Newtonian end for each~$0<k<7/2$.

Write \(c_\rho=4\pi A_0\sqrt2\,{\rm B}(3/2,k+1)\), \(\ell=(4\pi c_\rho)^{-1/2}\), \(L_\kappa=\ell\kappa^{(1-n)/2}\), \(r=L_\kappa s\), \(m=\kappa L_\kappa u_\kappa\), \(y=\kappa\theta_\kappa\). Denote the first scaled zero by \(S_\kappa\) and the mass there by \(U_\kappa=u_\kappa(S_\kappa)\). The moment substitution \(\epsilon_v=1+(e^y-1)t\) gives the occupied-side expansions
\begin{align*}
 \rho&=c_\rho y^n(1+O(y))\,,\\
 \rho_y&=c_\rho n y^{n-1}(1+O(y))\,,\\
 \rho-\nu&=\frac{3c_\rho}{2(n+1)}y^{n+1}(1+O(y))\,,
\end{align*}
where the three remainder factors have bounded first derivatives by differentiation under the fixed beta weight. In the scaled equations of Proposition~\ref{mod:poly:prop:smallcompact-ms}, the positive parts \(\theta_+^n,\theta_+^{n+1}\) are \(C^1\), and the regular-centre contraction may also be differentiated. Thus the scaled background through its first transverse zero depends \(C^1\) on \(\kappa\) up to zero. Write \(s_1=S_0\), \(u_1=U_0\). In the Schwarzschild exterior \(E_0^2=1-2\kappa U_\kappa/S_\kappa\), whence \(c=(\log E_0)'=-u_1/s_1+O(\kappa)<0\).

To differentiate the fractional binding energy, we retain the physical particle number in the exact identity
\[
 N-M=4\pi\int_0^R r^2
       \bigl[(e^\lambda-1)\nu-(\rho-\nu)\bigr]\,dr.
\]
Use $e^\lambda=(1-2\kappa u_\kappa/s)^{-1/2}$ and
the moment expansions above.  The quotient
$(e^\lambda-1)/\kappa$ has a $C^1$ extension at $\kappa=0$,
equal there to $u_0/s$.  Thus
\[
 N-M=\ell\kappa^{(5-n)/2}H_\kappa,
\quad
 H_0=\int_0^{s_1}s\theta_0^n u_0\,ds
       -\frac{3}{2(n+1)}\int_0^{s_1}s^2\theta_0^{n+1}\,ds,
\]
where $H_\kappa=H_0+O(\kappa)$ has bounded first derivative.
The moving endpoint contributes no term because its density vanishes.
With $J=\int_0^{s_1}s^2\theta_0^{n+1}\,ds$, integration by parts
using $u_0=-s^2\theta_0'$ gives
$\int s\theta_0^n u_0\,ds=3J/(n+1)$, hence
$H_0=3J/[2(n+1)]$.  Multiplying the Lane--Emden equation by
$s^2\theta_0$ gives $\int s^2(\theta_0')^2=J$; multiplying it by
$s^3\theta_0'$ then gives
\[
 \frac{1}{2}s_1^3\theta_0'(s_1)^2+
   \left(\frac{1}{2}-\frac{3}{n+1}\right)J=0,
 \qquad J=\frac{n+1}{5-n}\frac{u_1^2}{s_1}.
\]
Since $N=\ell\kappa^{(3-n)/2}(U_\kappa+\kappa H_\kappa)$,
\begin{equation}\label{pol:eq:a17-binding-seed}
 b=\frac{\kappa H_\kappa}{U_\kappa+\kappa H_\kappa},\qquad
 b'=\frac{3}{2(5-n)}\frac{u_1}{s_1}+O(\kappa)>0.
\end{equation}
Indeed the quotient rule gives
\[
 b'=\frac{U_\kappa H_\kappa+
     \kappa(U_\kappa H_\kappa'-H_\kappa U_\kappa')}{(U_\kappa+\kappa H_\kappa)^2}.
\]
Here $H_\kappa=H_0+O(\kappa)$, $U_\kappa=u_1+O(\kappa)$, $u_1>0$, and both derivatives are bounded. Thus $b'=H_0/u_1+O(\kappa)$.

\paragraph{The Fowler transformation and the exterior solution.}

The Fowler transformation~\cite{Fowler1931} gives a one-node argument throughout the range
$1<n<5$.  Put $a=2/(n-1)>1/2$, $t=\log s$, and
$v(t)=s^a\theta_0(s)$ before the surface.  Direct differentiation gives
\begin{align*}
 v''&=-(1-2a)v'-a(a-1)v-v^n\,,\\
 \mathcal E&=\tfrac{1}{2}(v')^2+\tfrac{1}{2}a(a-1)v^2+v^{n+1}/(n+1)\,,\\
 \mathcal E'&=(2a-1)(v')^2\,.
\end{align*}
At the centre $v\sim e^{at}$, $v'\sim ae^{at}$, and
$\mathcal E(-\infty)=0$.  Consequently $\mathcal E(t)>0$ at every
finite interior time.  At a critical point $v'=0$, if $a\geqslant1$ then
$v''=-a(a-1)v-v^n<0$.  If $1/2<a<1$, positive energy implies
\[
 v^{n-1}>\frac{n+1}{2}a(1-a)>a(1-a),
\]
and again $v''<0$.  Every critical point is a strict maximum.
The derivative is initially positive and at the surface equals
$s_1^{a+1}\theta_0'(s_1)<0$.  Hence there is exactly one critical
point, since two downward crossings of zero by $v'$ would require an
intervening zero at which $v'$ does not cross downwards.

The regular zero-energy solution of the linearized radial equation is
\[
 Z=\theta_0+\frac{n-1}{2}s\theta_0'
   =s^{-a}v'/a,
 \qquad Z''+2Z'/s+n\theta_0^{n-1}Z=0.
\]
It therefore has exactly one interior zero.  At $s=s_1$,
$Z(s_1)=-(n-1)u_1/(2s_1)<0$ and
$Z'(s_1)=(n-3)u_1/(2s_1^2)$.  Its harmonic extension to the exterior is
\begin{equation}\label{pol:eq:a17-Z-exterior}
 Z(s)=-u_1/s_1+(3-n)u_1/(2s),\qquad s\geqslant s_1.
\end{equation}
It is negative throughout that exterior, since it is monotone and both its value at the surface and its limit at infinity are negative.  Its nonzero constant
at infinity excludes membership in $\dot H^1(\mathbb R^3)\subset L^6$ by the Sobolev inequality~\cite[Theorem~9.9]{BrezisFA}, extended by completion.
Every radial weak zero mode is regular at the centre and is a multiple
of $Z$, by local elliptic regularity and uniqueness; the singular
$1/s$ solution is not in $\dot H^1$ near zero.  Thus there is no
radial $\dot H^1$ kernel. The radial substitution $W\mapsto sW$ gives a Dirichlet condition at zero and the bounded potential $-n(\theta_0)_+^{n-1}$, extended by zero outside the star. The Sturm oscillation theorem~\cite[Theorems~3.4--3.5]{BSimon2005} applied to $sZ(s)$ at energy zero yields exactly one negative direction for
\begin{equation}\label{pol:eq:a17-newton-form}
 \mathfrak q_0[W]=\int_0^\infty s^2|W'|^2\,ds
      -n\int_0^{s_1}s^2\theta_0^{n-1}W^2\,ds.
\end{equation}
One can first apply the Sturm oscillation theorem on finite intervals with a Dirichlet condition at the right endpoint and then exhaust the half-line.  The negative index is the
supremum of the finite-interval indices by density, while
\eqref{pol:eq:a17-Z-exterior} rules out an additional limiting zero mode.
In particular, at~$n=3$ the coefficient of~$1/s$ in~\eqref{pol:eq:a17-Z-exterior} vanishes, while the constant term~$-u_1/s_1$ persists.

\paragraph{Convergence of the operators associated with the energy forms.}

For the complete physical Hessian write
\begin{align*}
 Q[g]&=\|g\|_X^2-\int_0^\infty\mathfrak c(r)m_g(r)^2\,dr\,,\\
 \mathfrak c&=\frac{e^{\mu+3\lambda}(1+2r\mu')}{r^2}\,,\qquad
 \beta'=4\pi r^2e^{-\mu-\lambda}\rho_y\,.
\end{align*}
Its negative index and nullity equal those of the potential form
\begin{equation}\label{pol:eq:a17-exact-reduced}
 \mathfrak q_\kappa[w]=
 \int_0^\infty r^2\frac{e^{-\mu-3\lambda}}{1+2r\mu'}|w'|^2\,dr
 -4\pi\int_0^R r^2e^{-\mu-\lambda}\rho_y w^2\,dr,
 \qquad w(\infty)=0.
\end{equation}
To compare the two indices, take
$F_Xg=\sqrt{\mathfrak c}\,m_g$ with target $L^2(0,\infty;dr)$,
and let $\mathscr D$ be the completion of radial compactly supported
potentials in the norm $(\int_0^\infty |w'|^2/\mathfrak c\,dr)^{1/2}$.  This norm is
equivalent to radial $\dot H^1$ at each fixed regular compact star.
The map
\[
 Tz(r)=\int_r^\infty\sqrt{\mathfrak c(s)}z(s)\,ds
\]
is unitary from $L^2(dr)$ to $\mathscr D$. Indeed, the integral exists for every $r>0$, its derivative is $-\sqrt{\mathfrak c}\,z$, and the value at infinity fixes the integration constant. Fubini's theorem gives
\[
 F_X^*z=q\epsilon e^{-\lambda}Tz,\qquad
 \|F_X^*z\|_X^2=\int_0^R\beta'(r)|Tz(r)|^2\,dr.
\]
If $J:\mathscr D\longrightarrow L^2(\beta'dr)$ is the
potential embedding, this says
$T F_XF_X^* T^{-1}=J^*J$.  Thus the nonzero squared singular values
of $F_X$ and $J$ agree with multiplicity. Since the density is bounded and compactly supported, $J$ is compact by local Rellich compactness~\cite[Theorem~9.16]{BrezisFA}. The displayed identity then gives compactness of $F_X$.  The full form is $I-F_X^*F_X$ and the reduced form is
$I-J^*J$ in its gradient inner product.  For $F_X^*F_X$ and $J^*J$, eigenvalues
greater than one count the respective negative indices, and those equal
to one count the nullities. Both counts agree, including multiplicity.  The kinetic kernel of $F_X$ contributes
the identity and adds no zero mode.  Equivalently, minimizing the
kinetic norm with prescribed $m_g'$ gives exactly
$\int|m_g'|^2/\beta'$, with equality for a momentum profile
proportional to $q\epsilon e^{-\lambda}$.  Every formulation retains
the physical exterior; none imposes $w(R)=0$.

Divide \eqref{pol:eq:a17-exact-reduced} by
$L_\kappa=\ell\kappa^{(1-n)/2}$ and set $W(s)=w(L_\kappa s)$.
Denote the scaled form by $\widehat{\mathfrak q}_\kappa[W]=\mathfrak q_\kappa[w]/L_\kappa$. Its gradient coefficient is
$a_\kappa=e^{-\mu-3\lambda}/(1+2r\mu')$.
Inside the star, $\mu,\lambda,r\mu'=O(\kappa)$ uniformly.
Outside it $a_\kappa=(1-2M/r)^2$, so the same estimate holds on
the entire half-line.  Therefore
\[
 \|a_\kappa-1\|_{L^\infty(0,\infty)}=O(\kappa).
\]
The scaled potential is
\[
 V_\kappa(s)=4\pi L_\kappa^2e^{-\mu-\lambda}
             \rho_y(\kappa\theta_\kappa(s))
             \mathbf1_{s<S_\kappa}.
\]
It converges pointwise to
$V_0=n\theta_0^{n-1}\mathbf1_{s<s_1}$.
Because $n>1$, the potentials are uniformly bounded and supported in
one fixed ball.  Dominated convergence gives
$\|V_\kappa-V_0\|_{L^{3/2}(\mathbb R^3)}\to0$.
The Sobolev inequality gives the bound
\[
 |\widehat{\mathfrak q}_\kappa[W]-\mathfrak q_0[W]|
 \leqslant\bigl(\|a_\kappa-1\|_\infty+
       C\|V_\kappa-V_0\|_{3/2}\bigr)
       \|W\|_{\dot H^1}^2,
\]
where $C$ includes the common angular normalization.
The limiting potential operator is compact on radial $\dot H^1$ by local Rellich compactness on a ball containing the support of the potential. Thus the operator associated with the limiting form is the identity minus a compact operator.  The preceding one-node proof gives negative
index one and no kernel, hence a spectral gap about zero.  Norm
convergence preserves this index and invertibility for sufficiently
small positive $\kappa$.  Equivalently one can conjugate each
positive gradient coefficient to use its own energy inner product;
the uniform $a_\kappa=1+O(\kappa)$ estimate identifies these norms.
The exact reduction now gives
\begin{equation}\label{pol:eq:a17-ambient-seed}
 n^-(Q_\kappa)=1,\qquad\ker Q_\kappa=\{0\}.
\end{equation}
The argument uses only the finite momentum integrals of $q$. Thus for $0<k<1$ it applies even though $q$ is unbounded.

\paragraph{Decomposition along the two response directions.}

It remains to locate the negative direction relative to the constraints. Let $t=\partial_\kappa f$, $s=f+(r/2)f_r$, and
$\mathcal V=\ker DM\cap\ker DN$.  The static response identities of the preceding calculation are
\[
 Q[t,h]=cDM[h],\qquad
 Q[s,h]=-DM[h]/k+E_0DN[h]/k.
\]
\[
 DM[s]=-M/2,\qquad DN[s]=-N/2.
\]
Symmetry at $(t,s)$ gives $M'-E_0N'=kMc/2$.
The Gram matrix on $S=\operatorname{span}(t,s)$ is
\begin{align*}
 G&=\begin{pmatrix}
 cM' & -cM/2\\
 -cM/2 & (M-E_0N)/(2k)
 \end{pmatrix},\\[2pt]
 \det G&=\frac{cE_0}{2k}(MN'-NM')
        =\frac{cE_0N^2}{2k}b'<0\,.
\end{align*}
Thus $S$ is two-dimensional and nondegenerate, with one positive and
one negative direction.  Because $c\ne0$ and $E_0/k>0$, its
$Q$-orthogonal complement is exactly $\mathcal V$.  For every $g$, set $s_g=A_g t+B_g s$ where
\[
 \binom{A_g}{B_g}=G^{-1}\binom{Q[t,g]}{Q[s,g]} .
\]
Then $Q[t,g-s_g]=Q[s,g-s_g]=0$, so $g-s_g\in\mathcal V$. The two functionals are bounded and $G$ is invertible, giving uniqueness and boundedness of $g\mapsto s_g$ at this star.
Consequently
\[
 X=S\mathbin{\oplus_Q}\mathcal V.
\]
Index addition and \eqref{pol:eq:a17-ambient-seed} give
$n^-(Q|_\mathcal V)=0$.  If a vector lies in the radical of the
restricted form, it is orthogonal to $\mathcal V$ and also to $S$,
and hence lies in the radical of the full form; it must vanish.
The compression of an identity-minus-compact form to the closed
subspace $\mathcal V$ is again the identity minus a compact operator.  Nonnegativity
and absence of kernel therefore give a positive lower bound in the kinetic norm.

\begin{proposition}[Coercivity under both constraints near the Newtonian limit]\label{pol:two-constraint-seed}
For every fixed $A_0>0$ and $0<k<7/2$ there is a $\kappa_0>0$ such
that for every~$0<\kappa<\kappa_0$ on the component issuing from the Newtonian limit the star has finite radius. The energy form has negative index one and trivial kernel on the full kinetic space and is coercive on
$\mathcal V_\kappa$, hence on the dynamically accessible space $H_{X,\kappa}$.
This includes $k=3/2$ and $k>3/2$ without requiring $M'>0$.
\end{proposition}
\begin{proof}
The Sturm oscillation argument using the single zero of~$Z$ gives \eqref{pol:eq:a17-ambient-seed}, and the
nondegenerate two-response decomposition above removes its unique
negative direction. Compactness and zero constrained nullity then give
the positive constrained gap.
\end{proof}

\subsection*{The first relativistic correction at the mass-critical exponent}
\addcontentsline{toc}{subsection}{The first relativistic correction at the mass-critical exponent}
\index{polytrope!Newtonian mass-critical exponent}
\index{Lane--Emden limit!first relativistic correction}
At~$k=3/2$ the Newtonian scaling leaves the mass unchanged. The preceding argument gives coercivity near the Newtonian end independently of the sign of~$M'$. To determine that sign, we test the differentiated field equations against the dilation solution~$Z$ of~\eqref{pol:eq:a17-Z-exterior}. Since~$Z$ is constant in the exterior, the term containing the unknown surface value of the enthalpy variation drops out of Green's identity, leaving the variation of the mass and an explicit exterior term.

\begin{proposition}[Negative initial mass slope at $k=3/2$]
\label{pol:mass-critical-pn}
Fix the effective amplitude $A=A_0a^{3/2}>0$ of the fixed-$a$ family $f=A\eta_+^{3/2}$. Put
\[
 c_\rho=4\pi\sqrt2 A\,\mathrm B(3/2,5/2),\qquad
 \ell=(4\pi c_\rho)^{-1/2}.
\]
Let $\theta$ be the regular Lane--Emden solution of index three, $X$ its first zero, $u=-x^2\theta'$, and $U=u(X)>0$. Then
\begin{equation}\label{pol:pn-mass-expansion}
 M(\kappa)=\ell\{U+\kappa V+O(\kappa^2)\},\qquad
 M'(\kappa)=\ell V+O(\kappa),
\end{equation}
where the exact coefficient is
\begin{equation}\label{pol:pn-mass-coefficient}
 V=-\frac{X}{U}\left\{
 \frac{15}{16}\int_0^X x^2\theta^5\,dx
 +\frac{3}{4}\int_0^X x^4\theta^7\,dx\right\}<0.
\end{equation}
Consequently $M'(\kappa)<0$ for all sufficiently small $\kappa>0$.
\end{proposition}
\begin{proof}
We start from the microscopic cutoff. Set $h=e^y-1$, $d=1-e^{-y}$ and $\epsilon_v=1+ht$ in the density integral. For general $k>0$, $n=k+3/2$, this gives
\[
 \rho(y)=4\pi\sqrt2 A\,d^k h^{3/2}
 \int_0^1(1-t)^k t^{1/2}(1+ht)^2
                         (1+ht/2)^{1/2}\,dt.
\]
The normalized prefactor $d^kh^{3/2}/y^n$ has derivative $(3-n)/2$ at zero. The product of the last two factors has first derivative $9t/4$, and the beta-weighted average of $t$ is $3/[2(n+1)]$. Therefore
\begin{equation}\label{pol:pn-density-coefficient}
 \rho=c_\rho y^n G_n(y),\qquad
 G_n'(0)=\frac{3-n}{2}+\frac{27}{8(n+1)}.
\end{equation}
For $n=3$, put $g_1=27/32$. The pressure identity $p_y=\rho+p$ gives $p=c_\rho y^4/4+O(y^5)$; its next coefficient is not needed here.

Use the exact scaling
\[
 r=\ell\kappa^{-1}x,\qquad m=\ell U_\kappa(x),
 \qquad y=\kappa\Theta_\kappa(x).
\]
The regular equations, continued through the surface by positive parts, are
\begin{alignat*}{2}
 U_\kappa'&=x^2(\Theta_\kappa)_+^3G_3(\kappa(\Theta_\kappa)_+),&
 \qquad U_\kappa(0)&=0\,,\\
 \Theta_\kappa'&=-\frac{U_\kappa/x^2+
        \kappa x(\Theta_\kappa)_+^4H_3(\kappa(\Theta_\kappa)_+)/4}{1-2\kappa U_\kappa/x},&
 \Theta_\kappa(0)&=1\,.
\end{alignat*}
Here $H_3(0)=1$. The regular-centre integral equation and the transverse surface of Lemma~\ref{mod:poly:lem:lane-emden-ms} give $C^2$ parameter dependence on a fixed interval through $X$: the zero-extended powers of orders three and four are $C^2$, and the denominators remain bounded away from zero. The apparent $x^{-1}$ terms at the centre are harmless because $U_\kappa=O(x^3)$, with the same bound for its parameter derivatives. Thus differentiating is justified, including the moving first zero $S_\kappa$.

Write $h_1=\partial_\kappa\Theta_\kappa|_0$ and $v_1=\partial_\kappa U_\kappa|_0$. In the interior they solve
\begin{equation}\label{pol:pn-response-system}
 \begin{alignedat}{2}
 v_1'&=3x^2\theta^2h_1+g_1x^2\theta^4,&\qquad v_1(0)&=0\,,\\
 h_1'&=-v_1/x^2-x\theta^4/4-2u^2/x^3,& h_1(0)&=0\,.
 \end{alignedat}
\end{equation}
The surface displacement is $S'_0=-h_1(X)/\theta'(X)$. Its coefficient in the derivative of $U_\kappa(S_\kappa)$ vanishes since $u'(X)=X^2\theta(X)^3=0$. Thus differentiating the physical mass $\ell U_\kappa(S_\kappa)$ gives $V=v_1(X)$.

Differentiating the interior Lane--Emden solution under dilation gives
\[
 Z=\theta+x\theta'=\theta-u/x,\qquad
 (x^2Z')'+3x^2\theta^2 Z=0,\qquad Z'=-x\theta^3.
\]
In particular $Z(X)=-U/X$ and $Z'(X)=0$. Its harmonic continuation has the nonzero constant value~$-U/X$ in the exterior and so lies outside the physical space~$\dot H^1$. Eliminating $v_1$ from~\eqref{pol:pn-response-system}, and setting $A(x)=x^3\theta^4/4+2u^2/x$, gives
\[
 (x^2h_1')'+3x^2\theta^2h_1=-g_1x^2\theta^4-A'.
\]
The Schwarzschild exterior equation retains the term
\[
 h_1'(x)=-\frac{V}{x^2}-\frac{2U^2}{x^3}\qquad(x\geqslant X),
\]
which is the derivative of $-U_\kappa/[x^2(1-2\kappa U_\kappa/x)]$. The surface moves and the cutoff energy varies along the fixed-$a$ family, so neither~$h_1(X)$ nor~$h_1(\infty)$ is prescribed to vanish. Since~$Z'(X)=0$, only~$h_1'(X)$ enters the boundary term in Green's identity on~$[0,X]$. We obtain
\begin{align*}
 \frac{U}{X} V+\frac{2U^3}{X^2}
 &=[x^2(Zh_1'-Z'h_1)]_0^X\\
 &=-g_1\int_0^X x^2\theta^4Z\,dx
        -[ZA]_0^X+\int_0^X Z'A\,dx.
\end{align*}
The centre term vanishes by regularity. Since $-[ZA]_0^X=2U^3/X^2$, the exterior contribution cancels exactly, leaving
\begin{equation}\label{pol:pn-unsimplified}
 \frac{U}{X} V=-\frac{2g_1}{5}\int_0^X x^2\theta^5\,dx
       -\frac{1}{4}\int_0^X x^4\theta^7\,dx
       -2\int_0^X u^2\theta^3\,dx.
\end{equation}
We used $\int x^2\theta^4Z=(2/5)\int x^2\theta^5$, an integration by parts whose two boundary terms vanish. The displayed expression already proves strict negativity. Finally integration of $(x^4\theta^4\theta')'$ and the Lane--Emden equation gives
\[
 4\int_0^X u^2\theta^3\,dx
 =\int_0^X x^4\theta^7\,dx+\frac{6}{5}\int_0^X x^2\theta^5\,dx.
\]
Substituting $g_1=27/32$ proves~\eqref{pol:pn-mass-coefficient}. The $C^2$ dependence established above gives both remainder statements in~\eqref{pol:pn-mass-expansion}.
\end{proof}

\subsection*{Moments of angular momentum with an unbounded cutoff derivative}
\addcontentsline{toc}{subsection}{Moments of angular momentum with an unbounded cutoff derivative}
\index{polytrope!unbounded derivative at the cutoff}
For an analytic profile with a simple zero at the cutoff, we distinguished the static responses in Chapter~\ref{ch:responses} by taking two averages in the circular-orbit limit. For a polytrope we can use the fact that~$f$ takes its maximum at the centre and at zero momentum. High powers of~$f$ concentrate there. They also suppress the singularity of~$q=-\partial_E f$ at the cutoff when~$0<k<1$.

We test~$t+\alpha s$ against moments of these powers with weights~$1$ and~$L$. A change in amplitude can cancel the leading change in both moments. We shall see that the first correction to the Gaussian integral distinguishes the two weights and gives, for each~$\alpha$, a conserved integral with nonzero first variation.

Fix $k>0$, the effective amplitude $A=A_0a^k>0$, and a regular compact isotropic star at a positive
central parameter $\kappa_0$.  Its local fixed-$a$ family is
\begin{alignat*}{2}
 f_\kappa(x,v)&=A\eta_\kappa(x,v)_+^k,&\qquad
 \eta_\kappa&=1-e^{-y_\kappa(r)}\epsilon\,,\\
 \epsilon&=\sqrt{1+|v|^2},&
 y_\kappa(0)&=\kappa\,.
\end{alignat*}
Compact regularity and the transverse surface crossing imply that a
neighbourhood of $\kappa_0$ consists of compact regular stars.  The
neighbourhood can be chosen with a common bounded phase support and with
all metric and surface coefficients bounded.  Write
\[
 t=\partial_\kappa f_\kappa,\qquad
 s=f_\kappa+\tfrac{1}{2} r\partial_r f_\kappa,
 \qquad L=|x\times v|^2.
\]

\begin{lemma}[Invariant cutoff approximation]\label{pol:singular-cutoff-core}
For a fixed compact power-law star with $k>0$, let $D$ be the maximal weak free transport in $Y=L^2(qe^\lambda)$ and $B=D+C$ with the bounded metric correction. If $h\in D(B)$ and $0\leqslant\chi_\varepsilon(\eta)\leqslant1$ is a smooth cutoff vanishing for $\eta\leqslant\varepsilon$ and equal to one for $\eta\geqslant2\varepsilon$, then
\[
 \chi_\varepsilon h\longrightarrow h\quad\hbox{in }D(B)
 \quad\hbox{with its graph norm.}
\]
Consequently the singular weight $q\asymp\eta^{k-1}$ for $0<k<1$ requires no artificial zero trace on a generating function in the transport domain.
\end{lemma}
\begin{proof}
The background energy is a first integral of $D$, hence $D\chi_\varepsilon(\eta)=0$ and $D(\chi_\varepsilon h)=\chi_\varepsilon Dh$ in the maximal weak domain. Dominated convergence applies separately to $h$ and $Dh$ in $Y$. Because $C$ is bounded, $C(\chi_\varepsilon h)\to Ch$ as well; this proves convergence for $B$. The cutoff commutes with $D$, not in general with $C$. On each remaining interior region the weight is regular and positive; transport-core approximation there, with spherical averaging and parity projection if required, supplies smooth interior generators. This also explains why differentiating a spatial cutoff across the moving surface would be the wrong approximation: it introduces a transport commutator which the invariant energy cutoff avoids.
\end{proof}

\begin{lemma}[Angular Casimir gradients]
\label{pol:lem:casimir-kernel-continuity}
In \(Y\) write \mbox{\(B=q^{-1}\mathcal Bq=D+C\)}, with free part \(D=e^{-\lambda}\{E,\cdot\}\) and bounded metric term \(C\). Fix $l\in\{0,1\}$ and an integer $j\geqslant2$ with $kj>1$.
The first variation of
$\mathcal C_{j,l}=j^{-1}\iint e^{\lambda_f}L^lf^j\,dx\,dv$
has the following $Y$-Riesz vector:
\begin{align}
 k_{j,l}(r,v)&=L^lf^{j-1}+\epsilon e^{-\lambda(r)}V_{j,l}(r),
 \label{pol:eq:Cgrad17}\\
 V_{j,l}(r)&=4\pi\int_r^R s e^{3\lambda(s)}
       \int L(s,v)^l\frac{f(s,v)^j}{j}\,dv\,ds.\nonumber
\end{align}
It belongs to $D(B)\cap\ker B$. Its norm is finite and it is norm
continuous along every local regular compact branch after the
fixed-measure identification below. In particular,
$D\mathcal C_{j,l}[qu]=(k_{j,l},u)_Y=0$ for $u\in H$.
Here the derivative means its first variation on smooth physical
perturbations followed by bounded extension to $X$; no nonlinear
polynomial functional on an open $X$-ball is required.
\end{lemma}
\begin{proof}
For $g=qu$, retaining the variation of the metric volume gives
\begin{align}
 D\mathcal C_{j,l}[g]
 &=\iint e^\lambda L^lf^{j-1}g\,dx\,dv
   +\iint e^\lambda L^l\frac{f^j}{j}\delta\lambda_g\,dx\,dv,
 \label{pol:eq:Cvar17}\\
 \delta\lambda_g(r)&=e^{2\lambda(r)}m_g(r)/r.\nonumber
\end{align}
Inserting $\delta\lambda_g=e^{2\lambda}m_g/r$ in the second integral of \eqref{pol:eq:Cvar17} and reversing the radial integration gives $\iint \epsilon V_{j,l}(|x|)g\,dx\,dv$. This is the field part of \eqref{pol:eq:Cgrad17}. If $R,V$ bound the support radii in position and momentum, then
\begin{align*}
 |L^lf^{j-1}|&\leqslant (RV)^{2l}\|f\|_\infty^{j-1},\\
 |V_{j,l}(r)|&\leqslant 2\pi R^2\|e^{3\lambda}\|_\infty
          |B_V|(RV)^{2l}\|f\|_\infty^j/j .
\end{align*}
Here $|B_V|=4\pi V^3/3$. The second summand $\epsilon e^{-\lambda}V_{j,l}$ is bounded on the same support. Thus
$|D\mathcal C_{j,l}[qu]|\leqslant \|k_{j,l}\|_\infty(\iint q e^\lambda)^{1/2}\|u\|_Y$.

To verify kernel membership in the maximal weak domain, set
$\chi(f,L)=L^lf^j/j$ and $n_\chi(r)=\int\chi(f,L)\,dv$.
Integrate by parts in the radial momentum at fixed~$L$. The boundary
trace of $\chi$ vanishes and the derivative has the integrable factor
$\eta^{kj-1}$. With \(p_u=\int qu\,w^2/\epsilon_v\,dv\) and \(j_u=\int qu\,w\,dv\), this gives
\[
 p_{k_{j,l}}=e^{-\mu}
 \{n_\chi+e^{-\lambda}V_{j,l}(\rho+p)\},
 \qquad j_{k_{j,l}}=0.
\]
The local factor $\chi_f(f,L)$ is constant along the stationary
characteristics, hence its weak free-transport derivative vanishes.
Using $V_{j,l}'=-4\pi r e^{3\lambda}n_\chi$ and
$\mu'+\lambda'=4\pi r e^{2\lambda}(\rho+p)$, the remaining part
satisfies
\[
 Dk_{j,l}=e^{\mu-2\lambda}v_r
       \{(\mu'+\lambda')V_{j,l}-V_{j,l}'\}
       =-Ck_{j,l}.
\]
These equalities are first tested on smooth interior generators.
The right side belongs to $Y$ because $C$ is bounded. The characterization of the maximal domain by weak differentiation therefore places~$k_{j,l}$ in~$D(D)$. The equality~$D(B)=D(D)$ and the displayed identity give $Bk_{j,l}=0$.
Skew-adjointness and density then imply its annihilation of
$H=\overline{\operatorname{Ran}B}$. No trace condition on the possibly
singular weight $q$ has been imposed.

For continuity, return to the support coordinates used to compare the energy forms,
\[
 r=R_\kappa\xi,\qquad
 v=\sqrt{e^{2y_\kappa(R_\kappa\xi)}-1}\,\mathbf u,
 \qquad 0\leqslant\xi\leqslant1,\quad |\mathbf u|\leqslant1.
\]
The transverse surface gives
$y_\kappa(R_\kappa\xi)=(1-\xi)H_\kappa(\xi)$, where
$H_\kappa$ is positive and continuous, with a locally uniform positive
lower bound. The identity
\[
 \eta_\kappa=
 \frac{(1-e^{-2y_\kappa})(1-|\mathbf u|^2)}{1+e^{-y_\kappa}\sqrt{1+(e^{2y_\kappa}-1)|\mathbf u|^2}}
\]
then gives
\begin{equation}\label{pol:eq:Cweight17}
 q_\kappa e^{\lambda_\kappa}\,dx\,dv
 =\mathfrak{w}_\kappa(\xi,\mathbf u)\,
 \xi^2(1-\xi)^{k+1/2}(1-|\mathbf u|^2)^{k-1}
 d\xi\,d\omega\,d\mathbf u.
\end{equation}
The density~$\mathfrak{w}_\kappa$ is positive and jointly continuous and has locally
uniform positive upper and lower bounds. The reference measure~$d\varpi$ is finite for every $k>0$. For the field term put $V(\xi)=\sqrt{e^{2y_\kappa(R_\kappa\xi)}-1}$ and $n_\chi=\int L^lf^j/j\,dv$. Its two integrations now read
\begin{align*}
 n_\chi(R_\kappa\xi)&=V(\xi)^3\int_{|\mathbf u|\leqslant1}
     \frac{L(R_\kappa\xi,V(\xi)\mathbf u)^l}{j}\,f_\kappa(R_\kappa\xi,V(\xi)\mathbf u)^j\,d\mathbf u,\\
 V_{j,l}(R_\kappa\xi)&=4\pi R_\kappa^2\int_\xi^1 u\,e^{3\lambda(R_\kappa u)}
                              n_\chi(R_\kappa u)\,du .
\end{align*}
All factors are continuous in $\kappa$ on these fixed domains and locally uniformly bounded by the support and moment bounds above. The same holds for $L^lf_\kappa^{j-1}$.  Multiplication by
$\sqrt{\mathfrak{w}_\kappa}$ identifies the spaces unitarily. Dominated convergence
proves norm continuity of~$\sqrt{\mathfrak{w}_\kappa}k_{j,l}$ in~$L^2(d\varpi)$ for each chosen pair~$(j,l)$.
\end{proof}

\begin{theorem}[Separation of static responses by moments of angular momentum]
\label{pol:moment-detector}
At every such star, for every $\alpha\in\mathbb R$, there are
$l\in\{0,1\}$ and an integer $j\geqslant2$ with $kj>1$ for which
\[
 D\mathcal C_{j,l}[t+\alpha s]\ne0,
 \qquad
 \mathcal C_{j,l}(f)=\frac{1}{j}\iint e^{\lambda_f(r)}L^lf^j\,dx\,dv.
\]
The gradient belongs to the transport kernel and is
continuous in the kinetic norm along the local branch.  Consequently
$t+\alpha s\notin H_X$.  The choice of~$l$ may depend on the response.
\end{theorem}

\begin{proof}
Write~$C_{j,l}(\kappa)=\mathcal C_{j,l}(f_\kappa)$. In the logarithmic derivative of this moment, the term of order~$j^{-1}$ involves the fourth-order coefficient of~$y$ at the centre. Combining the two weights eliminates this coefficient. The remaining derivative can be estimated from the central pressure and density integrals.

\smallskip\noindent\emph{A lower bound for~$D'(\kappa)$.}

For the central matter integrals write $\mathcal E=e^\kappa>1$ and
\begin{align*}
 \rho_c&=4\pi A\int_1^{\mathcal E}
 \varepsilon^2\sqrt{\varepsilon^2-1}
 (1-\varepsilon/\mathcal E)^k\,d\varepsilon,\\
 3p_c&=4\pi A\int_1^{\mathcal E}
 (\varepsilon^2-1)^{3/2}
 (1-\varepsilon/\mathcal E)^k\,d\varepsilon.
\end{align*}
These scalar integrals make sense even for $k>-1$.  In the stellar
theorem only the strictly decreasing distribution class $k>0$ is used.
Define
\[
 \sigma_c=\frac{p_c}{\rho_c},\qquad
 D(\kappa)=(\mathcal E-1)
       \left(1+\frac{2}{1+3\sigma_c}\right).
\]
The combination that occurs in the Laplace expansion is~$1+D$.

For every fixed $k>-1$ and every $\kappa>0$,
\begin{equation}\label{pol:eq:central-slope}
 D'(\kappa)>\frac{3}{8}e^\kappa>0 .
\end{equation}
Set $a=\mathcal E-1>0$, $\varepsilon=1+az$, $0<z<1$, and
\[
 T(\varepsilon)=(2\varepsilon^2-1)\sqrt{\varepsilon^2-1}.
\]
Let $\nu_a$ be the probability measure
\[
 d\nu_a(z)=
 \frac{T(1+az)(1-z)^k\,dz}{\int_0^1T(1+a\zeta)(1-\zeta)^k\,d\zeta}.
\]
The common factor $4\pi A a(a/(1+a))^k$ in the matter integrals
cancels in the ratio.  Since $\rho_c+3p_c$ has energy density $T$ and
$3\rho_c+3p_c$ has energy density
$(4\varepsilon^2-1)\sqrt{\varepsilon^2-1}$, exactly
\begin{equation}
 D=a\langle g\rangle_{\nu_a},\qquad
 g(\varepsilon)=\frac{4\varepsilon^2-1}{2\varepsilon^2-1}
              =2+\frac{1}{2\varepsilon^2-1}.
 \label{pol:eq:Dcov17}
\end{equation}
The logarithmic derivative of the unnormalized density is
\[
 h(\varepsilon)
 =a\partial_a\log T(1+az)
 =\frac{4\varepsilon(\varepsilon-1)}{2\varepsilon^2-1}
       +\frac{\varepsilon}{\varepsilon+1}.
\]
For $\varepsilon>1$ one has
\[
 2<g<3,\qquad \tfrac{1}{2}<h<3.
\]
For the second bound, the first summand of $h$ lies strictly between
$0$ and $2$, because
$4\varepsilon(\varepsilon-1)<2(2\varepsilon^2-1)$, and its second
summand lies between $1/2$ and $1$.

Differentiating the normalized expectation in \eqref{pol:eq:Dcov17} gives
\begin{equation}
 \frac{dD}{da}
 =\left\langle g+(\varepsilon-1)g'\right\rangle_{\nu_a}
   +\operatorname{Cov}_{\nu_a}(g,h).
 \label{pol:eq:Ddercov17}
\end{equation}
Here $g'$ denotes differentiation in $\varepsilon$.  Put
$d=2\varepsilon^2-1$.  Since $d\geqslant2\varepsilon-1$,
\[
 0<-(\varepsilon-1)g'
 =\frac{4\varepsilon(\varepsilon-1)}{d^2}<1,
\]
where strictness follows from
$(2\varepsilon-1)^2=4\varepsilon(\varepsilon-1)+1$.
The first term in \eqref{pol:eq:Ddercov17} therefore exceeds $1$.
For random variables in intervals of lengths $b$ and $c$, the Gr\"uss inequality gives $|\operatorname{Cov}(X,Y)|\leqslant bc/4$~\cite[p.~1289, Eq.~(1)]{EgozcueEtAl2011}. Indeed, the mean square deviation from the midpoint of the first interval bounds $\operatorname{Var}(X)$ by $b^2/4$. Applying the same argument to $Y$ gives the claim by Cauchy--Schwarz.  Applied here this yields
\[
 |\operatorname{Cov}_{\nu_a}(g,h)|\leqslant\frac{1\cdot(5/2)}{4}=\frac{5}{8}.
\]
It follows that $dD/da>3/8$, and $da/d\kappa=e^\kappa$ proves the
claim.

The substitution~$\varepsilon=1+az$ fixes the interval~$0<z<1$. On every compact positive
$a$-interval, $T(1+az)$ is bounded above and below by positive constants
times $z^{1/2}$, and $a\partial_aT=hT$ with bounded $h$.
The integrable majorant is therefore
$Cz^{1/2}(1-z)^k$ for $k>-1$.  The same bounds apply to the quotient
and to the factor $g$, whose derivative is bounded.  Dominated
differentiation proves \eqref{pol:eq:Ddercov17}.

\smallskip\noindent\emph{Differentiated Laplace expansion.}

The local central expansions are
\begin{alignat*}{2}
 y(r)&=\kappa-\alpha_2r^2+\beta_4r^4+O_{C^1}(r^6),\qquad
 &\alpha_2&=\frac{2\pi}{3}(\rho_c+3p_c)>0,\\
 \lambda(r)&=\lambda_2r^2+O_{C^1}(r^4),\qquad
 &\lambda_2&=\frac{4\pi}{3}\rho_c.
\end{alignat*}
The subscript $C^1$ controls one $\kappa$ derivative uniformly in a
neighbourhood of $\kappa_0$.  Positive central depth makes all the
local matter functions smooth, even when the cutoff weight is singular.
Put
\[
 h=(e^\kappa-1)^{-1},\qquad f_m=A(1-e^{-\kappa})^k.
\]
At the unique maximum $(x,v)=(0,0)$,
\begin{align}
 \log(f/f_m)
 &=-a_xr^2-a_v|v|^2+b_xr^4+b_{xv}r^2|v|^2+b_v|v|^4
   +O_{C^1}((r^2+|v|^2)^3),\nonumber\\
 a_x&=kh\alpha_2,\nonumber\\
 a_v&=kh/2,\nonumber\\
 b_x&=kh\beta_4-\tfrac{1}{2}kh(1+h)\alpha_2^2,\nonumber\\
 b_{xv}&=-\tfrac{1}{2}kh(1+h)\alpha_2,\nonumber\\
 b_v&=\tfrac{1}{8}kh(1-h)\,.
 \label{pol:eq:Clocal17}
\end{align}
Introduce
\[
 U=\frac{b_x}{a_x^2},\quad V=\frac{b_{xv}}{a_xa_v},\quad
 W=\frac{b_v}{a_v^2},\quad
 J=U+V+W,\quad K=U+W+\frac{\lambda_2}{a_x}.
\]

For fixed $k>0$, $l\in\{0,1\}$, and $p_l=3/2+l$, as integers
$j\to\infty$ with $kj>1$,
\begin{equation}
 C_{j,l}(\kappa)
 =d_l f_m^j j^{-4-2l}(a_xa_v)^{-p_l}
 \left[1+\frac{p_l^2J+p_lK}{j}+O_{C^1}(j^{-2})\right],
 \label{pol:eq:Claplace17}
\end{equation}
uniformly near $\kappa_0$, where
$d_0=\pi^3$ and $d_1=3\pi^3/2$.
First handle the moving vacuum boundary.  Extend the physical lapse
outside the star and set $f^j=A^j\eta_+^{kj}$ on a common bounding
phase compactum.  Surface transversality and the static equations give
uniformly bounded first parameter derivatives of $y,\lambda$ there.
For $k>0$, the matter functions are $C^1$ through $y=0$, since their
leading cutoff powers are at least $y^{k+3/2}$.  Because $kj>1$,
$\eta_+^{kj}$ is $C^1$, so differentiation has no boundary measure.

Strict radial decrease of $y$ and strict increase of $\epsilon$ imply
that $\eta$ has a unique maximum
$\eta_m=1-e^{-\kappa}>0$ at the centre of phase space.  Outside a fixed
central neighbourhood, compactness yields
$0\leqslant\eta_+/\eta_m\leqslant\theta<1$, uniformly near $\kappa_0$.
The normalized power satisfies there
\[
 \left|\partial_\kappa
        \frac{\eta_+^{kj}}{\eta_m^{kj}}\right|
 \leqslant Cj\theta^{kj-1},\qquad
 \frac{\eta_+^{kj}}{\eta_m^{kj}}\leqslant\theta^{kj}.
\]
Both inequalities hold at the cutoff by continuity.  Bounded metric,
angular, and support factors give exponentially small tails, including
one parameter derivative.  The factor $j$ in the first bound does not
change this conclusion.

Near the centre use the parameter-dependent Gaussian scaling
\[
 x=j^{-1/2}a_x^{-1/2}X,\qquad
 v=j^{-1/2}a_v^{-1/2}V_*.
\]
On $|X|+|V_*|\leqslant j^{1/20}$, the exponent remainder from
\eqref{pol:eq:Clocal17} is bounded, together with its parameter derivative,
by $Cj^{-2}(|X|+|V_*|)^6$.  Expanding the quartic exponential through
first order adds a remainder bounded by
$Cj^{-2}P(X,V_*)e^{-c(|X|^2+|V_*|^2)}$ for a fixed polynomial $P$.
The metric expansion contributes
$1+j^{-1}(\lambda_2/a_x)|X|^2+O_{C^1}(j^{-2}|X|^4)$.
Differentiating the rescaled localization is harmless: its derivative
is supported away from the central maximum and satisfies the already
proved exponential estimate.  Outside the inner rescaled region, uniform negative definiteness of the central logarithmic Hessian bounds the remaining contribution by a Gaussian tail.  Integrating the polynomial majorants
proves a uniform $O_{C^1}(j^{-2})$ relative remainder.

The volume change contributes $j^{-3}(a_xa_v)^{-3/2}$, the angular
factor $L^l$ contributes $j^{-2l}(a_xa_v)^{-l}$, and the definition of
$C_{j,l}$ contributes $1/j$.  The normalized Gaussian integral is
$d_l$.  Indeed $d_0=\pi^3$ and
$d_1/\pi^3=\mathbb E|X\times V_*|^2=3/2$, for independent centred
Gaussians of covariance $I/2$.
After the angular integration the two squared radial variables are
independent Gamma variables of shape $p_l$.  The quartic terms give
\[
 p_l(p_l+1)(U+W)+p_l^2V,
\]
and the metric term gives $p_l\lambda_2/a_x$.  Their sum is
$p_l^2J+p_lK$, proving \eqref{pol:eq:Claplace17}.

\smallskip\noindent\emph{Testing both powers of~$L$.}

The amplitude-scaled star
$f_b(x,v)=b f(\sqrt b\,x,v)$ has
$\lambda_b(r)=\lambda(\sqrt b\,r)$.
Spatial volume contributes $b^{-3/2}$ and $L^l$ contributes $b^{-l}$.
Therefore
\[
 \mathcal C_{j,l}(f_b)=b^{j-3/2-l}\mathcal C_{j,l}(f),
 \qquad
 \frac{D\mathcal C_{j,l}[t+\alpha s]}{C_{j,l}}
 =\frac{C_{j,l}'}{C_{j,l}}+\alpha(j-p_l).
\]
The preceding differentiated integral formula justifies
$C_{j,l}'=D\mathcal C_{j,l}[t]$ even for $0<k<1$: the power $kj>1$
removes a moving-boundary measure and the metric term has already been
included. The pure amplitude direction is detected as well, since
$D\mathcal C_{j,l}[s]=(j-p_l)C_{j,l}\ne0$ for any admissible integer
$j$ larger than $p_l$. Thus the stated affine family, together with
this observation, covers every nonzero vector in the response plane.
The coefficient $\alpha$ is fixed at the reference star; it
is not differentiated in the following coefficient comparison.
Equation~\eqref{pol:eq:Claplace17} implies
\[
 \frac{C_{j,l}'}{C_{j,l}}
 =jkh-p_l(\log(a_xa_v))'
    +\frac{p_l^2J'+p_lK'}{j}+O(j^{-2}).
\]
If all sufficiently high integer moments annihilated $t+\alpha s$,
successively dividing by $j$, taking the limit, and then multiplying the
remaining relation by $j$ would give
\[
 \alpha=-kh,\qquad
 (\log(a_xa_v))'+\alpha=0,\qquad
 p_l^2J'+p_lK'=0\quad(l=0,1).
\]
The order $j$ equation fixes $\alpha$; the order-one equation is
common to both powers of~$L$. At order $j^{-1}$, $l=0$ alone gives
only $p_0J'+K'=0$ and does not separate the two unknown coefficients.
The independent $l=1$ equation gives $p_1J'+K'=0$. Since
$p_0\ne p_1$, together they imply $J'=K'=0$.
But the unknown fourth-order enthalpy coefficient cancels in the
difference:
\begin{align*}
 J-K
 &=V-\frac{\lambda_2}{a_x}\\
 &=-\frac{1}{k}\left[
       1+(e^\kappa-1)\left(1+\frac{2}{1+3\sigma_c}\right)\right]
   =-\frac{1+D}{k}.
\end{align*}
Equation~\eqref{pol:eq:central-slope} now gives
\[
 (J-K)'<-\frac{3e^\kappa}{8k}<0,
\]
a contradiction.
\end{proof}

\subsection*{Continuation on one component}
\addcontentsline{toc}{subsection}{Continuation on one component}
\begin{theorem}[Conditional component theorem]\label{mod:poly:thm:component17}
For each fixed $A_0>0$ and $0<k<7/2$, the component~$I_k$ of~$\mathcal D_k$ issuing from the Newtonian limit has an initial interval on which $b'>0$ and $Q|_{\mathcal V}$
is coercive. If a finite first strict local maximum $\kappa_b\in I_k$
of $b$ exists, then
\[
 Q_\kappa|_{\mathcal V_\kappa}\geqslant0,\qquad
 Q_\kappa|_{H_{X,\kappa}}\text{ is coercive}
 \quad(0<\kappa\leqslant\kappa_b).
\]
Dynamically accessible coercivity extends to an open neighbourhood of $\kappa_b$ in
$I_k$. Consequently $\kappa_b<\kappa_*^{I_k}$, where
\[
 \kappa_*^{I_k}:=\inf\{\kappa\in I_k:n^-(Q_\kappa|_{H_{X,\kappa}})>0\},
 \qquad\inf\varnothing=+\infty.
\]
If a later dynamically accessible negative point belongs to $I_k$, this onset is finite.
At the first peak $M'<0$ and $N'<0$, irrespective of the order
of vanishing of $b'$ there. In the range $0<k<3/2$ the first strict
mass maximum exists and precedes $\kappa_b$.
\end{theorem}
\begin{proof}
Proposition~\ref{pol:two-constraint-seed} and~\eqref{pol:eq:a17-binding-seed} prove the initial assertion for every fixed
$0<k<7/2$, including $k=3/2$. Scalar analyticity and the initial positive
derivative imply that $b'$ has finitely many zeros on every positive
compact interval. Before the first strict maximum, it cannot be
negative, since a first change from positive to negative would itself give
a strict local maximum, also when degenerate. Starting at any point of the initial interval, use invertibility off the zeros and \eqref{mod:poly:eq:schur17} at
each sign-preserving zero. Finite induction preserves zero negative
index. Continuity gives nonnegativity at the zeros and at the first peak.

At a noncritical point the auxiliary restriction is coercive by
Fredholm structure and zero nullity. At each critical point it is
nonnegative with one-dimensional radical~$\mathbb Rz$. Theorem~\ref{pol:moment-detector} supplies a bounded Casimir differential~$\ell$ with~$\ell(z)\ne0$. Normalize~$\|z\|_X=1$ and let~$\gamma>0$ be the gap on~$\mathcal V\cap z^\perp$. Put~$d=|\ell(z)|$ and~$L=\|\ell|_{\mathcal V\cap z^\perp}\|$. For~$g=az+h\in\mathcal V\cap\ker\ell$ with~$h\perp z$, we have~$|a|d=|\ell(h)|\leqslant L\|h\|_X$ and~$Q[g]=Q[h]\geqslant\gamma\|h\|_X^2$. Hence
\[
 Q[g]\geqslant\frac{\gamma d^2}{d^2+L^2}\|g\|_X^2
 \qquad(g\in\mathcal V\cap\ker\ell).
\]
The dynamically accessible space is contained in this finite-constraint space. The
three gradients are independent at the critical point, because the
third detects a vector annihilated by the first two. Their continuity
and finite-constraint norm continuity propagate coercivity to a whole
open parameter neighbourhood. This proves strict exclusion of peak onset.

Just to the left of the first peak, $b'>0$. Dividing the displayed
formula for $Q[w,w]$ by $Nb'>0$ and taking its left limit gives
$a_c(\kappa_b)\geqslant0$. Since $a_c$ is nonzero there, it is positive.
Hence $N'(\kappa_b)<0$, and $M'=MN'/N<0$. When $k<3/2$ the initial
asymptotic $M'>0$ gives a first positive-to-negative transition of $M'$,
strictly before $\kappa_b$. Analyticity and the positive initial slope select the first such transition.
\end{proof}

For~$k>3/2$ the leading mass slope is already negative near the Newtonian end. At~$k=3/2$ the Newtonian mass is constant and Proposition~\ref{pol:mass-critical-pn} gives the first nonzero term in its derivative. In Sect.~\ref{pol:mass-section} we use the nonnegativity just proved on~$\mathcal V$ to follow the mass up to the first binding maximum for both ranges.

\subsection*{An energy bound independent of the stellar radius}
\addcontentsline{toc}{subsection}{An energy bound independent of the stellar radius}
\index{coercivity!radius-independent estimate}
The weak-field estimate on the space defined by the two constraints applies near the Newtonian end of one component. Stars on other components may have arbitrarily large radii. On the smaller space of dynamically accessible perturbations we obtain an estimate independent of the radius. We use \(B=q^{-1}\mathcal B q=D+C\) on \(Y\), with \(D=e^{-\lambda}\{E,\cdot\}\), and \(C\) its metric correction. The bracket is taken in \((x,v)\) with the convention of Chapter~\ref{ch:evolution}, and \(\epsilon=\epsilon_v\).
\begin{theorem}[Radial coercivity independent of the stellar radius]\label{pol:uniform-sr-gap}
Let a regular isotropic decreasing-in-energy equilibrium have nonincreasing
spatial density, $p\leqslant\rho/3$, and occupied momenta satisfying
$|v|^2\leqslant e^{2y(r)}-1$, where $0\leqslant y(r)\leqslant y(0)=\kappa$ in matter.
Assume either the compact-star closed realization of Chapter~\ref{ch:evolution} or the
finite-mass endpoint realization established below for a star of infinite radius with a Keplerian tail.
For $0<\kappa<1/12$ put
\[
 \gamma(\kappa)=\frac{1-12\kappa}{1-12\kappa+3/(1-4\kappa)}.
\]
Then
\[
 Q[qu]\geqslant\gamma(\kappa)\|u\|_Y^2,\qquad u\in(\ker B)^\perp .
\]
In particular $\gamma(\kappa)\geqslant5/152>1/40$ for $\kappa\leqslant1/14$.
Thus its accessible negative index and nullity are zero, and its radial
linearized group satisfies
$\|e^{tG}\|_{H\to H}\leqslant\gamma(\kappa)^{-1/2}$ for all real $t$. This applies to every existing compact
fixed-$a$ polytrope with $k>0$ in that range of central depths, and to every
finite-mass endpoint with a Keplerian tail and finite particle number with $3/2<k<7/2$ in that range.

For a smooth odd spherically symmetric generating function of compact interior support $h$, put
$w=v_r$, $z=rw=x\cdot v$, and
\[
 \mathcal D[h]=\iint q e^{-\lambda}z^2
                  \left|\{E,h/z\}\right|^2dx\,dv,
 \qquad
 \mathcal V[h]=\iint q e^{2\mu-\lambda}\frac{\mu'}{r} h^2dx\,dv.
\]
For $\kappa\leqslant1/200$ one also has the graph estimate
\begin{equation}\label{pol:eq:a18-explicit-Antonov}
 Q[qBh]\geqslant\frac{47}{50}\mathcal D[h]
                +\frac{9}{10}\mathcal V[h].
\end{equation}
These are radial linear energy statements. No nonlinear or nonradial
stability assertion is included.
\end{theorem}
\begin{proof}
Write $\mathfrak h=\rho+p$, $\tau=r\mu'$, $\ell=r\lambda'$, and
$\alpha=\tau+\ell=4\pi r^2e^{2\lambda}\mathfrak h$. Monotone density gives
$m(s)\geqslant m(r)(s/r)^3$ for $0<s<r$. Therefore
\[
 \kappa-y(r)=\int_0^r\mu'(s)\,ds
 \geqslant\int_0^r\frac{m(s)}{s^2}\,ds\geqslant\frac{m(r)}{2r}.
\]
It follows that $m/r\leqslant2\kappa$, $e^{2\lambda}\leqslant(1-4\kappa)^{-1}$,
and, using $4\pi r^3p\leqslant m$,
\[
 0<\tau\leqslant T:=\frac{4\kappa}{1-4\kappa}.
\]
Set $t=e^{2\lambda}m/r$, $p_0=4\pi r^2e^{2\lambda}p$. Then
$\tau=t+p_0$ and $\alpha\leqslant3t+p_0\leqslant3\tau$ by monotone density.
We retain the projection in momentum space until we have combined the terms in the field energy.

It suffices first to consider odd smooth core functions supported away
from $r=0$. Spherical smoothness and oddness make $h/z$ smooth at $w=0$.
For a core function meeting the centre, multiply~$h$ by a radial cutoff vanishing for~$r\leqslant\varepsilon$ and equal to one for~$r\geqslant2\varepsilon$, with derivative~$O(\varepsilon^{-1})$. Since~$h=O(r)$, the transport commutator is bounded on a shrinking shell and tends to zero in~$Y$. The bounded metric term preserves graph convergence. Thus the left side of~\eqref{pol:eq:a18-explicit-Antonov} converges, and Fatou's lemma~\cite[Lemma~2.18]{FollandRA} applies to both nonnegative integrals on the right.
Set $\xi=h/z$ and let $\mathscr T=\{E,\cdot\}$. The full accessible
perturbation and metric variation are
\[
 qBh=q\left(e^{-\lambda}\mathscr T h
                  -e^\mu\frac{w^2}{\epsilon}\delta\lambda_h\right),
 \qquad
 \delta\lambda_h=-4\pi r e^{\mu+\lambda}j_h,
 \quad j_h=\int qhw\,dv.
\]
Consequently $Q[qBh]=A_1+A_2$, where
\begin{align*}
 A_1&=\iint q e^{-\lambda}|\mathscr T h|^2dx\,dv
      -\int e^{\mu-\lambda}(1+2\tau)(\delta\lambda_h)^2dr,\\
 A_2&=-2\iint q e^\mu(\mathscr T h)
                         \frac{w^2}{\epsilon}\delta\lambda_h\,dx\,dv
      +\iint q e^{2\mu+\lambda}\frac{w^4}{\epsilon^2}
                                  (\delta\lambda_h)^2dx\,dv.
\end{align*}
In particular the last term is nonnegative.

The factorization $h=rw\xi$ follows the coercivity argument of Had\v{z}i\'c and Rein~\cite[Lemma~4.4 and proof of Theorem~4.2]{HR2013}. We derive the identity here to track its constants independently of the radius. Since $q$ is a function of
$E$, integration by parts for $\mathscr T$ preserves $qdx\,dv$.
Expanding $h=z\xi$ and integrating the mixed derivative gives
\[
 \iint q e^{-\lambda}|\mathscr T h|^2
 =\mathcal D[h]-\iint q e^{-\lambda}\frac{h^2}{z}
             \{\mathscr T^2z-(\mathscr T\lambda)(\mathscr Tz)\}.
\]
All omitted differentials here and below are $dx\,dv$. Directly,
\[
 \mathscr Tz=e^\mu\left(\tau\epsilon-\frac{|v|^2}{\epsilon}\right),
 \qquad
 \mathscr T^2z=-e^{2\mu}w\left((r\mu')'+\frac{2\mu'}{\epsilon^2}\right).
\]
Also $\mathscr T\lambda=-e^\mu\lambda'w/\epsilon$. At fixed $r$
write $(\cdot,\cdot)_q$ for the inner product in momentum space with measure $q\,dv$,
$\Pi$ for orthogonal projection onto $w$ and $U=|v|^2/\epsilon^2$.
Put $h_1=\Pi h$, $h_2=h-h_1$ and $d\omega=e^{2\mu-\lambda}(\mu'/r)\,dx$.
Since $\int qw^2\,dv=e^{-\mu}\mathfrak h$, the subtracted field
energy is exactly
\[
 W=\int(1+2\tau)\frac{\alpha}{\tau}\|h_1\|_q^2\,d\omega .
\]
The free integral is $\mathcal D+\int(c h,h)_q\,d\omega$, where the
angular Einstein equation gives
\begin{align*}
 c&=\frac{r}{\mu'}\left[\mu''-\mu'\lambda'+\frac{\mu'+\lambda'}{r}
                       +\frac{2\mu'-\lambda'}{r\epsilon^2}\right]\\
  &=1-\tau+2p_0/\tau+\alpha/\tau-(3-\alpha/\tau)U .
\end{align*}
In $A_2$ split $\mathscr T h=z\mathscr T\xi+\xi\mathscr Tz$.
The first term completes the square with $\mathcal D$ and the last
term of $A_2$. The second contributes
$2\int(\alpha/\tau)[\tau\|h_1\|_q^2-(Uh_1,h)_q]\,d\omega$.
Consequently, with $D_1=z\mathscr T\xi$ and
$D_2=e^{\mu+\lambda}w^2\delta\lambda_h/\epsilon$,
\begin{align*}
 Q[qBh]={}&\iint qe^{-\lambda}|D_1-D_2|^2\,dx\,dv\\
 &+\int\big[(1-\tau+2p_0/\tau)\|h\|_q^2-3(Uh,h)_q\big]\,d\omega\\
 &+\int\frac{\alpha}{\tau}
    \big[\|h_2\|_q^2+(Uh_2,h_2)_q-(Uh_1,h_1)_q\big]\,d\omega .
\end{align*}
Indeed the mixed terms in $(Uh,h)_q-2(Uh_1,h)_q$ cancel.
All quotients are used at $r>0$ in matter. Since $\tau<1/2$,
$1-\tau+2p_0/\tau\geqslant1-t$. Also $U\leqslant1-e^{-2y}\leqslant2y$ and
$t\leqslant2(\kappa-y)/(1-4\kappa)$. Thus the two last lines together
are bounded below by
\[
 \int(1-t-12y)\|h\|_q^2\,d\omega\geqslant (1-12\kappa)\mathcal V ,
\]
since $t\leqslant3(\kappa-y)$ on the stated interval.
To recover the norm use
\[
 (1+2\tau)(3t+p_0)-3\tau(1+2t)=2p_0(\tau-1)\leqslant0.
\]
It follows that $W\leqslant3\mathcal V/(1-4\kappa)$. Since
$\|Bh\|_Y^2=Q[qBh]+W$, this proves the stated gap for images of odd generating functions.

For the graph estimate, the square is at least
$(47/50)\mathcal D-(47/3)\iint q e^{-\lambda}|D_2|^2\,dx\,dv$.
In the latter integral the coefficient relative to the local
$\mathcal V$ density is bounded by
\[
 \frac{\alpha^2}{\tau}\,
 \frac{e^\mu\int qw^4/\epsilon^2\,dv}{\mathfrak h}
 \leqslant 9\tau\,2y\leqslant9/4900
\]
for $\kappa\leqslant1/200$, by Cauchy--Schwarz on $j_h$ and $\tau\leqslant1/49$.
The coefficient of $\mathcal V$ is thus at least \mbox{$1-12/200-(47/3)9/4900>9/10$}.

For an even generating function, $Bh$ is odd and its field mass vanishes, so
$Q[qBh]=\|Bh\|_Y^2$. The mixed even/odd pairing vanishes in both the
energy and the norm. Approximation in the graph norm of~$B$ followed by density of
$\operatorname{Ran}B$ in $(\ker B)^\perp$ extend the same constant
$\gamma(\kappa)$ to the closed accessible space. Finally
$Q[qu]\leqslant\|u\|_Y^2$ because $F^*F\geqslant0$; conservation of the full energy
under the closed group therefore gives
$\|e^{tG}u\|_Y^2\leqslant\gamma(\kappa)^{-1}\|u\|_Y^2$ for every real $t$.
\end{proof}

At an infinite-radius star the preceding argument still needs a domain on which the conserved energy generates a group. Let \(E_0=1\), \(y=-\mu\sim M/r\), \(D_c=e^{-\lambda_c}\{E_c,\cdot\}\), \(B_c=D_c+C_c\), and \(F_cu=\sqrt{\mathfrak c_c}\,m_{q_cu}\), where \(\mathfrak c_c=e^{\mu_c+3\lambda_c}(1+2r\mu_c')/r^2\). The following estimates provide the required closed realization.

\begin{proposition}[Operators at a finite-mass endpoint of infinite radius]\label{pol:kepler-operators}
At a regular equilibrium of finite mass and infinite radius with a Keplerian tail and \(3<n=k+3/2<5\), write \(c\) as a subscript for the background. Then $B_c$ is skew-adjoint on $D(D_c)$, with spherical smooth
compact interior functions as a core. The map $F_c$ is
Hilbert--Schmidt. The map $F_cB_c$, initially defined on $D(B_c)$, extends to a bounded map from $Y_c$ into $L^2((0,\infty),dr)$, and
\[
 H_c=(\ker B_c)^\perp=\overline{\operatorname{Ran}B_c}
\]
is the endpoint accessible space. With $K_c=F_c^*F_c$,
\begin{alignat*}{2}
 G_c&=B_c(I-K_c),&\qquad D(G_c)&=D(B_c)\,,\\
 T_c&=-B_c^2-(F_cB_c)^*(F_cB_c),& D(T_c)&=D(B_c^2)
\end{alignat*}
are the closed first-order and self-adjoint second-order realizations.
The negative energy index on $q_cH_c$ is finite and equals the number of
positive real radial growing modes, counted with multiplicity.
\end{proposition}
\begin{proof}
Every trajectory in $\Omega_c$ lies in an invariant energy set
$E_c\leqslant1-\delta$ for some $\delta>0$. Such a set has bounded spatial and
momentum support since $\mu_c(r)\to0$ excludes large radii, and the finite
central lapse bounds the momenta. The flow is complete and preserves
$q_ce^{\lambda_c}dx\,dv$. Composition therefore gives a strongly
continuous unitary group on $Y_c$, although $Y_c$ need not have finite
underlying measure. Its generator is the maximal weak $D_c$. The
finite-time convolution of smooth compact interior tests proves density in the graph norm exactly as in the compact-star argument; all flow images
remain in a compact invariant energy set.

The cutoff moment calculation, now combined with $y_c\asymp r^{-1}$,
gives
\begin{align*}
 \int q_c\epsilon^a\,dv&=O(r^{1-n})\,,\\
 \int q_cv_r^2\,dv&=O(r^{-n})\,,\\
 \int q_c\frac{v_r^4}{\epsilon^2}\,dv&=O(r^{-n-1})
\end{align*}
as~$r\to\infty$ for every fixed~$a$. The local bounds at the centre remain unchanged.
The squared pointwise operator bound for $C_c$ is controlled by
$Cr^2(\int q_cv_r^2)(\int q_cv_r^4/\epsilon^2)$, which is
$O(r^{1-2n})$. Thus $C_c$ is bounded and skew-adjoint, and $B_c=D_c+C_c$
has the asserted domain and core.

Put
\[
 \beta_c'(r)=4\pi r^2e^{-\lambda_c}\int q_c\epsilon^2\,dv,
 \qquad \beta_c(0)=0.
\]
Then $\beta_c'=O(r^{3-n})$ and $\mathfrak c_c=O(r^{-2})$ at infinity.
At the centre $\beta_c=O(r^3)$ and $\mathfrak c_c=O(r^{-2})$.
Consequently
\[
 \|F_c\|_{\rm HS}^2=\int_0^\infty\mathfrak c_c\beta_c\,dr<\infty.
\]
For $3<n<4$ the integrand at infinity is $O(r^{2-n})$; for $n=4$ it is
$O(r^{-2}\log r)$; for $n>4$ it is $O(r^{-2})$. More precisely the
squared Hilbert--Schmidt norm contributed by phase points of spatial
radius at least $L$ is bounded by
\[
 \int_L^\infty\beta_c'(s)\int_s^\infty\mathfrak c_c(r)\,dr\,ds
 \leqslant C L^{3-n}.
\]
The complete metric cancellation on the core is
\[
 m_{q_cB_ch}(r)=-4\pi r^2e^{\mu_c-\lambda_c}
                     \int q_chv_r\,dv.
\]
Cauchy--Schwarz in momentum space gives
\[
 \|F_cB_ch\|_2^2\leqslant C\int_0^\infty
 \left[r^2\mathfrak c_c e^{2\mu_c-3\lambda_c}\int q_cv_r^2\,dv\right]
      r^2 e^{\lambda_c}\int q_c|h|^2\,dv\,dr
 \leqslant C'\|h\|_{Y_c}^2 .
\]
The bracket is bounded at the centre by $r^2\mathfrak c_c=O(1)$ and at infinity by $\int q_cv_r^2\,dv=O(r^{-n})$.
Adjoints then give $K_c(Y_c)\subset D(B_c)$ and bounded $B_cK_c$.
The bounded perturbation argument for $G_c$ and $T_c$, the dense-range
index identity, and the even/odd spectral correspondence use only these
operator properties. The complete proof of that argument in Chapter~\ref{ch:evolution}
therefore applies here with the same domains. In particular no
bounded total-mass functional or invariant-projector continuity enters
this extension.

The reconstruction of the physical fields also survives without a
bounded $DM$. For $g=q_cu$, local Cauchy--Schwarz gives
$|m_g(r)|\leqslant\beta_c(r)^{1/2}\|u\|_{Y_c}$. Consequently
$\delta\lambda_g=e^{2\lambda_c}m_g/r\to0$ as $r\to\infty$ and
$\int_1^\infty|\delta\lambda_g|r^{-1}dr<\infty$ for every $n>3$.
The pressure moment satisfies
\[
 |p_u(r)|^2\leqslant
 \left(\int q_cu^2dv\right)
 \left(\int q_c v_r^4/\epsilon^2dv\right),
 \qquad \int_1^\infty r|p_u(r)|dr\leqslant C\|u\|_{Y_c}.
\]
The second inequality follows from spatial Cauchy--Schwarz since the last momentum integral is \(O(r^{-n-1})\). The integral formula
for $\delta\mu_g$ in Chapter~\ref{ch:evolution} converges with
$\delta\mu_g(\infty)=0$. At the centre the bounds
$m_g=O(r^{3/2})\|u\|_{Y_c}$ and local pressure Cauchy--Schwarz give
the same convergence. The growing eigenvectors therefore reconstruct
weak physical growing modes even when the total first variation of
mass or number is not a bounded functional of the energy perturbation.
\end{proof}

\begin{remark}[Finite particle number and boundedness of the first variations of~$M$ and~$N$]
\label{pol:endpoint-constraints}
At a finite-mass endpoint with a Keplerian tail, $\nu\asymp r^{-n}$ gives finite background particle number for every $n>3$. In contrast, the squared norm of the mass gradient has tail comparable to $\int^\infty r^{3-n}\,dr$, since $\int q_c\epsilon_v^2\,dv\asymp r^{1-n}$. Thus $DM$ extends boundedly to the full energy space precisely when $n>4$. The same threshold holds for $DN$: its gradient tends to the same nonzero momentum-independent limit, while its metric-volume correction decays. At $n=4$ the divergence is logarithmic. The endpoint realization and support-independent accessible gap require only $n>3$; they must not be justified by importing the two bounded scalar constraints in the lower part of that interval.
\end{remark}

\subsection*{A negative energy direction at high redshift}
\addcontentsline{toc}{subsection}{A negative energy direction at high redshift}
To prove the existence of a binding peak on an unbounded component, we seek a star admitting a dynamically accessible perturbation of negative energy. Had\v{z}i\'c, Lin, and Rein constructed such a direction by localizing in an approximately scale-invariant relativistic core~\cite[Theorem~4.3, corrected Lemma~4.4]{HLRcorrected}. For power cutoffs their regularity and growth assumptions in the instability argument include \(1\leqslant k<3/2\). Chapter~\ref{ch:weak-backgrounds} uses the linear profile in precisely that range. Here we carry out the power-law estimates for each fixed \(k>0\), including the unbounded energy derivative at the cutoff for~$0<k<1$ and the endpoint \(k=3/2\). We assume that a compact star exists at the specified central parameter.

\begin{theorem}[An accessible perturbation of negative energy at large central depth]\label{pol:high-redshift}
Fix $A_0>0$ and $k>0$. There is $\kappa_H(k,A_0)<\infty$ such that every compact regular star of this profile with $\kappa>\kappa_H$ admits an accessible perturbation~$g$ with~$Q[g]<0$ generated by a function in the graph domain of the full Hamiltonian transport operator.
\end{theorem}
\begin{proof}
On a shrinking radial annulus, the matter approaches the scale-invariant radiation solution. A generating function supported there and linear in the radial momentum has a negative contribution proportional to the logarithmic width of the annulus. We estimate its two cutoff errors and verify domain membership.

\emph{Background estimates.}
Set
\[
 c_k=4\pi A_0\int_0^1\eta^k(1-\eta)^3\,d\eta
      =4\pi A_0\,\mathrm B(k+1,4)>0.
\]
The matter-integral formulas imply, for $y\geqslant0$,
\begin{equation}\label{pol:high:ultramoments17}
 |\rho(y)-c_ke^{4y}|+
 |p(y)-\tfrac{1}{3}c_ke^{4y}|\leqslant C_ke^{2y}.
\end{equation}
Set $s=1-\eta$ and $a=e^{-y}$. After division by $4\pi A_0e^{4y}$ the integrands for $\rho$ and $3p$ on $a<s<1$ are $(1-s)^k s^2\sqrt{s^2-a^2}$ and $(1-s)^k(s^2-a^2)^{3/2}$. Their common limit has the factor $s^3$. Rationalization and the mean value theorem give
\begin{align*}
 0\leqslant s^3-s^2\sqrt{s^2-a^2}
 &=\frac{a^2s^2}{s+\sqrt{s^2-a^2}}\leqslant a^2s,\\
 0\leqslant s^3-(s^2-a^2)^{3/2}&\leqslant\tfrac{3}{2}a^2s .
\end{align*}
The omitted integral satisfies $\int_0^a(1-s)^k s^3\,ds\leqslant a^4/4$. Thus either normalized moment differs from $\mathrm B(k+1,4)$ by at most $Ca^2$, giving the $O(e^{2y})$ error.
The exact relation
\[
 \rho(y)-3p(y)
 =4\pi A_0 e^{2y}\int_0^{1-e^{-y}}
 \eta^k\sqrt{(1-\eta)^2-e^{-2y}}\,d\eta
\]
gives $0\leqslant \rho-3p\leqslant Ce^{2y}$. Since $p(y)$ is strictly increasing, define the density as a function~$S$ of pressure for this ansatz by $S(p(y))=\rho(y)$. At large $p$, \eqref{pol:high:ultramoments17} yields
$0\leqslant S(p)-3p\leqslant C\sqrt p$. At small $p$, the exact matter formulas give $S(p)\asymp p^{n/(n+1)}$ with $n>1$, so the same estimate holds after enlarging $C$. Consequently
\begin{equation}\label{pol:high:eosbound17}
 0\leqslant S(p)-3p\leqslant C\sqrt p\qquad(p\geqslant0).
\end{equation}
No upper restriction on $k$ was used.

Use the auxiliary parameter $K=\tfrac{1}{4}\log(3p(0))$, so that $K=\kappa+O(1)$ as $\kappa\to\infty$. Let $p_*(r)$ be the radiation solution with $\rho_*=3p_*$ and the same central pressure. With $r=e^{-2K}\tau$, $p=e^{4K}\sigma$ and $p_*=e^{4K}\sigma_*$, both initial values equal $1/3$. By \eqref{pol:high:eosbound17},
\[
 |e^{-4K}S(e^{4K}\sigma)-3\sigma_*|
 \leqslant Ce^{-2K}+3|\sigma-\sigma_*|.
\]
Write $\widehat\rho=e^{-4K}S(e^{4K}\sigma)$, $U(\tau)=4\pi\int_0^\tau s^2\widehat\rho(s)\,ds$ and define $U_*$ with $\widehat\rho_*=3\sigma_*$. Set $X(\tau)=\sup_{s\leqslant\tau}|\sigma(s)-\sigma_*(s)|$. Then $|U-U_*|\leqslant C\tau^3(e^{-2K}+X(\tau))$. With $D=1-2U/\tau$ and $D_*=1-2U_*/\tau$, Lemma~\ref{pol:local-buchdahl} gives $D,D_*\geqslant1/9$, hence
\[
 |D^{-1}-D_*^{-1}|\leqslant C\tau^2(e^{-2K}+X(\tau)).
\]
Put $A=\widehat\rho+\sigma$, $B=U/\tau^2+4\pi\tau\sigma$ and define $A_*,B_*$ from the radiation background. With $e=e^{-2K}+X(\tau)$ the mass and density bounds give $|A-A_*|\leqslant Ce$, $|B-B_*|\leqslant C\tau e$, $|A_*|\leqslant C$, and $|B|+|B_*|\leqslant C\tau$. Subtracting the pressure equations yields
\begin{align*}
 |\sigma'-\sigma_*'|&\leqslant |A-A_*||B|/D+|A_*||B-B_*|/D\\
 &\qquad{}+|A_*B_*|\,|D^{-1}-D_*^{-1}|\\
 &\leqslant C(\tau+\tau^3)e .
\end{align*}
Integrating yields
\[
 X(\tau)\leqslant C(\tau^2+\tau^4)e^{-2K}
       +C\int_0^\tau(s+s^3)X(s)\,ds.
\]
Gronwall's inequality yields
\begin{equation}\label{pol:high:gronwall17}
 X(\tau)\leqslant C(\tau^2+\tau^4)e^{C(\tau^2+\tau^4)}e^{-2K}.
\end{equation}
So far~\eqref{pol:high:gronwall17} holds up to the first zero of the kinetic pressure. We next locate that zero relative to the annulus.

For reference, the radiation equations in $\zeta=\log r$, $u=r^2\rho_*$ and $v=m_*/r$ are
\[
 \dot u=\frac{2u}{1-2v}\left(1-4v-\frac{8\pi}{3}u\right),
 \qquad \dot v=4\pi u-v.
\]
Lemma~\ref{pol:local-buchdahl} gives~$v<4/9$ and decreasing density gives~$4\pi u\leqslant3v$. The radiation pressure satisfies~$(\log p_*)'=-4(m_*/r^2+4\pi rp_*)/(1-2v)$, which stays bounded on finite radial intervals. Thus the regular orbit exists and is positive at all positive radii.

To prove convergence, set~$x=4\pi u$ and~$x_0=v_0=3/14$. Along the orbit,
\begin{align*}
 \mathcal L&=x-x_0-x_0\log(x/x_0)
        +8\int_{v_0}^v\frac{s-v_0}{1-2s}\,ds\,,\\
 \dot{\mathcal L}&=-\frac{\tfrac{4}{3}(x-x_0)^2+8(v-v_0)^2}{1-2v}\,.
\end{align*}
Indeed, $\dot x/x=-[\tfrac{4}{3}(x-x_0)+8(v-v_0)]/(1-2v)$ and~$\dot v=x-v$, so the mixed terms cancel. Starting at any positive radius, the bound on~$\mathcal L$ keeps~$x$ away from zero. On the resulting compact set, $\mathcal L$ is comparable to~$(x-x_0)^2+(v-v_0)^2$, whence~$\dot{\mathcal L}\leqslant-c\mathcal L$. The orbit therefore tends to~$(u,v)=(3/(56\pi),3/14)$. The linearization in~$(u,v)$ is
\[
 J_* =\begin{pmatrix}-1/2&-3/(4\pi)\\4\pi&-1\end{pmatrix},
 \qquad \sigma(J_*)=\left\{\frac{-3+i\sqrt{47}}{4},\frac{-3-i\sqrt{47}}{4}\right\}.
\]
In the scaled radius~$\tau$ the radiation orbit is independent of~$K$, since~$\sigma_*(0)=1/3$. Choose real linear coordinates about the equilibrium in which~$J_*$ is the sum of~$-(3/4)I$ and a skew-symmetric matrix. The distance~$R_*$ from equilibrium in these coordinates satisfies~$d\log R_*/d\log\tau=-3/4+O(R_*)$. Hence~$R_*=O(\tau^{-\gamma})$ for every~$0<\gamma<3/4$.

Fix~$0<\alpha_1<\alpha_2<1/4$. Positivity and~$\tau^2\sigma_*(\tau)\to1/(56\pi)$ give~$\sigma_*(\tau)\geqslant c/(1+\tau^2)$ with~$c$ independent of~$K$. If the kinetic pressure first vanished at~$\tau_0\leqslant K^{\alpha_2}$, then~\eqref{pol:high:gronwall17} would give
\begin{equation*}
 \frac{c}{1+K^{2\alpha_2}}\leqslant X(\tau_0)
 \leqslant C(1+K^{4\alpha_2})e^{-2K+CK^{4\alpha_2}}\,,
\end{equation*}
which is impossible for large~$K$ since~$4\alpha_2<1$. Hence the entire annulus with radii
\begin{equation*}
 a_K=K^{\alpha_1}e^{-2K},\qquad d_K=K^{\alpha_2}e^{-2K}
\end{equation*}
lies in matter. With~$\delta=\alpha_1\gamma$, we obtain on~$[a_K,d_K]$
\begingroup\medmuskip=3mu
\begin{equation}\label{pol:high:bkz17}
 \left|r^2\rho-\frac{3}{56\pi}\right|+
 \left|r^2p-\frac{1}{56\pi}\right|+
 \left|\frac{m}{r}-\frac{3}{14}\right|+
 |2r\mu'-1|+\left|e^{2\lambda}-\frac{7}{4}\right|+|r\lambda'|
 \leqslant CK^{-\delta}.
\end{equation}
\endgroup
For instance, $r^2p=\tau^2\sigma(\tau)$. For $\tau\geqslant1$ the radiation limit and \eqref{pol:high:gronwall17} give
\begin{align*}
 \left|r^2p-\frac{1}{56\pi}\right|
 &\leqslant \left|\tau^2\sigma_*(\tau)-\frac{1}{56\pi}\right|
                           +\tau^2|\sigma(\tau)-\sigma_*(\tau)|\\
 &\leqslant C\tau^{-\gamma}+C(1+\tau^6)e^{-2K+C\tau^4}.
\end{align*}
On $K^{\alpha_1}\leqslant\tau\leqslant K^{\alpha_2}$ the first summand is $O(K^{-\alpha_1\gamma})$ and $C\tau^4=o(K)$ in the second. The mass estimate above gives the same two bounds for $|m/r-3/14|$; the radial field equations then give the metric estimates.
Integration of the estimate on $\mu'$ gives a number $D_K>0$ such that
\begin{equation}\label{pol:high:lapse17}
 D_Ke^{-CK^{-\delta}\log K}\leqslant\frac{e^{2\mu(r)}}{r}
 \leqslant D_Ke^{CK^{-\delta}\log K}.
\end{equation}
The unknown physical lapse normalization only enters through this positive factor, so it cannot change the sign of the witness.

\smallskip\noindent\emph{The energy on the annulus near the radiation profile.}
Put $q=-f_E$, $w=x\cdot v/r$, $\omega^2=|v|^2-w^2$, and $\epsilon=\sqrt{1+|v|^2}$. Integration by parts in momentum is legitimate because $f$ has zero cutoff trace and its weak first derivative behaves like $\eta^{k-1}\in L^1$:
\begin{align*}
 \int q w^2\,dv&=\tfrac{1}{2}\int q\omega^2\,dv=e^{-\mu}(\rho+p),\\
 \int q\frac{w^4}{\epsilon^2}\,dv
 &=3e^{-\mu}p-e^{-\mu}\int f\frac{w^4}{\epsilon^3}\,dv,\\
 \int q\frac{\omega^4}{\epsilon^2}\,dv
 &=8e^{-\mu}p-e^{-\mu}\int f\frac{\omega^4}{\epsilon^3}\,dv,\\
 \int q\frac{w^2\omega^2}{\epsilon^2}\,dv
 &=2e^{-\mu}p-e^{-\mu}\int f\frac{w^2\omega^2}{\epsilon^3}\,dv.
\end{align*}
Furthermore
\[
 \int q\,dv\leqslant4\pi A_0k e^{-\mu}e^{2y}
       \int_0^1\eta^{k-1}(1-\eta)^2\,d\eta
 =4\pi A_0k\,\mathrm B(k,3)e^{-\mu}e^{2y}.
\]
This beta integral is finite for every $k>0$. Since $y\leqslant\kappa=K+O(1)$ and $p\geqslant c d_K^{-2}$ on the annulus, the last bound implies
\begin{equation}\label{pol:high:qsmall17}
 \int q\,dv\leqslant\tfrac{1}{4} e^{-\mu}p
\end{equation}
for large $K$: the ratio of the left side to $e^{-\mu}p$ is at
most $CK^{2\alpha_2}e^{-2K}$.

Choose a smooth $0\leqslant\chi\leqslant1$ supported in $[a_K,d_K]$, equal to one on $[2a_K,d_K/2]$, with $|\chi'|\leqslant2/a_K$ on the inner transition and $|\chi'|\leqslant4/d_K$ on the outer one. Set
\[
 h=e^{\mu/2+\lambda}\chi(r)w.
\]
For a general odd generating function $h=g(r)w$, the exact accessible formula is
\begin{align*}
f_h&=f_E\left(e^{-\lambda}\{h,E\}+e^\mu\frac{w^2}{\epsilon}\lambda_h\right),\\
 \lambda_h&=4\pi r e^{\mu+\lambda}\int f_E h w\,dv
            =-e^{-\lambda}g(\mu'+\lambda')\,.
\end{align*}
Consequently our particular generating function gives
\[
 f_h=e^{3\mu/2}f_E\left\{
 -\mu'\chi\left(\frac{w^2}{2\epsilon}+\epsilon
                     -\frac{\omega^2}{r\mu'\epsilon}\right)
 +\chi'\frac{w^2}{\epsilon}\right\}.
\]
Use the full form, with its physical exterior and without an extra factor $1/2$,
\[
 Q[f_h]=\iint\frac{e^\lambda}{q}f_h^2\,dx\,dv
       -\int_0^\infty e^{\mu-\lambda}(2r\mu'+1)\lambda_h^2\,dr.
\]
Put $\mathcal W=w^2/2-2\omega^2$ and
$H=e^{-\mu}(\rho+p)$. Then
$\int q\epsilon^2=\int q+3H$ and
$2\int q\mathcal W=-7H$. The three quartic identities give
$\int q\mathcal W^2/\epsilon^2
=(115/4)e^{-\mu}p-e^{-\mu}\int f\mathcal W^2/\epsilon^3$.
Consequently the four momentum identities and \eqref{pol:high:qsmall17} imply
\begin{align*}
 \int q\left(\frac{w^2}{2\epsilon}+\epsilon-\frac{2\omega^2}{\epsilon}\right)^2\,dv
 &\leqslant e^{-\mu}(25p-4\rho)
       -e^{-\mu}\int\frac{f}{\epsilon^3}
                    \left(\frac{w^2}{2}-2\omega^2\right)^2\,dv\\
 &\leqslant4e^{-\mu}(\rho+p)-3e^{-\mu}p,
\end{align*}
where the last line uses $\rho\geqslant3p$. Substitution in $Q$ therefore gives the negative bulk term
\[
 -12\pi\int_{a_K}^{d_K}e^{2\mu+\lambda}\chi^2r^2(\mu')^2p\,dr
 \leqslant-cD_Ke^{-CK^{-\delta}\log K}\log K.
\]
The remaining bulk contribution from the leading $4(\rho+p)$ is
\[
 \chi^2e^{2\mu-\lambda}
 \left\{16\pi r^2e^{2\lambda}(\mu')^2(\rho+p)
          -(1+2r\mu')(\mu'+\lambda')^2\right\}.
\]
Write $B(r)$ for the expression in braces. At the scale-invariant radiation values $\lambda'=0$, $2r\mu'=1$, $e^{2\lambda}=7/4$, and $\rho+p=(14\pi r^2)^{-1}$, both terms equal $2(\mu')^2$ and cancel. By~\eqref{pol:high:bkz17} each dimensionless argument of $r^2 B$ differs from its radiation value by $O(K^{-\delta})$. Thus $|B(r)|\leqslant C K^{-\delta}r^{-2}$ and
\[
 \left|\int_{a_K}^{d_K}\chi^2 e^{2\mu-\lambda}B(r)\,dr\right|
 \leqslant C D_K e^{CK^{-\delta}\log K}K^{-\delta}
       \int_{a_K}^{d_K}\frac{dr}{r}.
\]
Replacing $1/(r\mu')$ by $2$ changes the squared expression in the momentum integral by at most $CK^{-\delta}|v|^2$. Since $\int q|v|^2\,dv=3e^{-\mu}(\rho+p)$, the resulting error satisfies the same integral bound.

It remains to estimate the terms involving $\chi'$. Write $A=w^2/(2\epsilon)+\epsilon-\omega^2/(r\mu'\epsilon)$ and $B_v=w^2/\epsilon$. These terms contribute
\[
 4\pi\iint r^2 e^{3\mu+\lambda}q
       \big[(\chi' B_v)^2-2\mu'\chi\chi' A B_v\big]\,dv\,dr
\]
to the kinetic energy. The moment bounds and Cauchy--Schwarz give
\[
 \int q B_v^2\,dv\leqslant3e^{-\mu}p,\qquad
 \int q|A B_v|\,dv\leqslant Ce^{-\mu}(\rho+p).
\]
Since $r^2(\rho+p)$ and $r\mu'$ are bounded, the absolute value of this contribution is at most
\[
 CD_Ke^{CK^{-\delta}\log K}
 \left\{\int_{\operatorname{supp}\chi'}r(\chi')^2\,dr
              +\int_{\operatorname{supp}\chi'}|\chi'|\,dr\right\}
 \leqslant CD_Ke^{CK^{-\delta}\log K}.
\]
All constants depend on the fixed profile but not on $K$. Hence
\[
 Q[f_h]\leqslant D_K\left\{
 -ce^{-CK^{-\delta}\log K}\log K
 +Ce^{CK^{-\delta}\log K}(K^{-\delta}\log K+1)\right\}<0
\]
for sufficiently large $K$.

\smallskip\noindent\emph{The transport domain for $k>0$.}
The flux identity defining $\lambda_h$ makes its exterior value zero,
so the displayed field integral already includes the physical exterior.
At any one of these compact stars, $h$ and its transport derivative are bounded on the occupied phase set, and $q\in L^1$. Hence $h\in D(D)$ in $Y=L^2(qe^\lambda)$; the complete metric perturbation is bounded on $Y$, so $h\in D(B)$. To approximate this generating function, take a smooth cutoff $0\leqslant\vartheta_\varepsilon(\eta)\leqslant1$ equal to zero for $\eta\leqslant\varepsilon$ and one for $\eta\geqslant2\varepsilon$. Since the background transport preserves $E$, it preserves $\eta$, and
\[
 D(\vartheta_\varepsilon h)=\vartheta_\varepsilon Dh.
\]
On the fixed annulus the coarea density at the boundary of the momentum ball is bounded, so
\[
 \|(1-\vartheta_\varepsilon)h\|_Y^2+
 \|D((1-\vartheta_\varepsilon)h)\|_Y^2\leqslant C\varepsilon^k.
\]
Since the metric term is bounded, the cutoffs converge in the graph norm of~$B$. Smoothing in the interior now gives a sequence of generating functions in a core for~$B$ whose accessible perturbations converge to $f_h$ in~$X$. By continuity of $Q$ these perturbations have negative energy for all sufficiently large indices. The radial index theorem of Chapter~\ref{ch:evolution} therefore gives a growing mode at this star.
\end{proof}

\subsection*{Which exponents give a first maximum?}
\addcontentsline{toc}{subsection}{Which exponents give a first maximum?}
\begin{corollary}[Exponent ranges and stability beyond the first peak]\label{mod:poly-ranges}
There are constants $\varepsilon_1,\varepsilon_2>0$ such that on the initial component:
\begin{enumerate}[label=\textup{(\roman*)},nosep]
\item a first strict binding maximum exists for $0<k\leqslant2+\varepsilon_2$;
\item the onset is finite for $0<k\leqslant3/2+\varepsilon_1$;
\item for $0<k<3/2$, the first strict mass maximum at fixed~$a$ precedes the first binding peak.
\end{enumerate}
For $2<k<7/2$, the inequality $b(\kappa_0)>(k-2)/(k+4)$ at one point of the initial component suffices for a first binding maximum.
For every $0<k<7/2$ with a first binding maximum on that component,
there are $\delta,\gamma>0$ such that
\[
 Q_\kappa[g]\geqslant\gamma\|g\|_{X_\kappa}^2
 \quad(g\in H_{X,\kappa},\quad 0<\kappa\leqslant\kappa_b+\delta).
\]
Thus $\kappa_b<\kappa_*^{I_k}$, with the empty-set convention.
\end{corollary}
\begin{proof}
On an unbounded component issuing from zero,
Theorem~\ref{pol:high-redshift} gives an accessible perturbation of negative energy.
If $b'$ had remained nonnegative, the finite-interval continuation
in Theorem~\ref{mod:poly:thm:component17} would contradict that direction.
This proves finiteness of both depths for $k\leqslant3/2$.
On a bounded initial component, any value of $b$ strictly above the
endpoint bound in Proposition~\ref{mod:poly:prop:komar17} forces a
subsequent decrease. The positive initial slope and analyticity then
give a first strict maximum. For $k\leqslant2$ any small positive depth works.

Two open conditions extend these ranges. First, a fixed closed segment
$[0,K]$ of the initial branch (with the scaled Newtonian endpoint)
persists for nearby exponents. At zero use the central contraction of
Proposition~\ref{mod:poly:prop:smallcompact-ms}: on a small compact
exponent interval the beta integrals have common integrable majorants,
the positive powers $\theta_+^n$ have bounded first derivatives on
bounded sets, and the first zero stays transverse. At positive depths
apply the same continuous dependence and surface transversality on
finitely many neighbourhoods. In particular $b_k(\kappa_0)$ is continuous
in $k$ for each fixed positive depth of this segment. Choose $\kappa_0$
small with $b_2(\kappa_0)>0$. Since $(k-2)/(k+4)\to0$, the strict
comparison persists on $[2,2+\varepsilon_2]$ for some $\varepsilon_2>0$.

Second, at $k=3/2$ fix one finite $K$ with an accessible perturbation
of negative energy. By graph approximation choose a smooth interior test $\phi$
with $Q[\mathcal B(q\phi)]<0$ there. Its support remains interior for
nearby exponents. In the isometry~\eqref{ops:isometry} the free terms
converge there, and the metric terms are bounded on the common box by
$C\sqrt q$ with $q$ uniformly bounded since $k$ stays above one.
In the common box, after zero extension, dominated convergence gives
$L^2$ convergence of the image vectors and Hilbert--Schmidt convergence
of the field operators as in
Sect.~\ref{resp:continuity-section}. Thus the same test works up to
$3/2+\varepsilon_1$ after shrinking $\varepsilon_1$. This argument
requires persistence only to $K$.

The mass ordering is the one proved in
Theorem~\ref{mod:poly:thm:component17}. Choose
$0<\kappa_0<\min(\kappa_b,1/14)$. Theorem~\ref{pol:uniform-sr-gap}
covers $(0,\kappa_0]$. The neighbourhoods constructed in the proof
of Theorem~\ref{mod:poly:thm:component17} have a finite subcover
of $[\kappa_0,\kappa_b]$ and a right neighbourhood of the peak.
The constants here may depend on $k$.
\end{proof}

\paragraph{Which polytrope was evolved?}
On the branch at~$a=1$, where $f=A_0(1-E/E_0)_+^k$, Theorem~\ref{mod:poly:thm:component17} and Corollary~\ref{mod:poly-ranges} give the full ordering $\kappa_M<\kappa_b<\kappa_*^{I_k}<\infty$ for $0<k<3/2$. At $k=3/2$ the first binding maximum exists and precedes the onset of radial instability at a finite central depth. Proposition~\ref{pol:mass-slope} gives~$M'<0$ up to and including that peak. The extensions beyond $3/2$ and $2$ are qualitative. Outside the respective ranges we need a negative direction on this component to prove finite onset and a decline in binding to prove a peak. Indeed, Theorem~\ref{mod:critical} gives a whole stable component with increasing $b$ near the upper exponent. Fackerell's $n=4$ instead labels a macroscopic polytropic equation of state. Inverting it gives the occupied distribution $K[(E_{\max}/E)^2-1]^{5/2}$~\cite{Fackerell1970,ST1985b}. With $u=E/E_{\max}$ this is $K(1-u)^{5/2}(1+u)^{5/2}/u^5$. Only the edge exponent matches $k=5/2$. The evolutions of this family are described on p.~\pageref{hist:evolution-tests}.

For the isotropic $k=1$ spheres at fixed~$a$, Corollary~\ref{fp:k1-worked} gives the analytical result. A floating-point calculation of the equilibria places the first maximum of the fractional binding energy at $\kappa_b\simeq0.330615$. On the energy grid in the published notebook, the classifier labels the star at $0.3246$ as stable and the star at $0.3248$ as unstable. Its training labels came from finite-time particle-in-cell evolutions with initial data $1.0001 f_0$, which change particle number and other Casimirs~\cite[Sects.~2.2--2.3 and 3.3]{StraubWolfschmidt2024}. Wolfschmidt's finite-dimensional Rayleigh--Ritz quotient crosses zero near $0.338$ (graphical uncertainty about $0.001$)~\cite[p.~241, Fig.~8.6]{Wolfschmidt2023}. With exact integration a negative trial value certifies a negative direction, while a positive trial minimum gives only an upper bound on the full spectral infimum. The quoted uncertainty concerns only the reading of the graph. Discretization and quadrature introduce separate errors.

Figure~1 of G\"unther, Straub, and Rein plots the same family against the centre-to-infinity redshift \mbox{$z_c=e^\kappa/E_0-1$}~\cite[Sects.~1.3 and~3, Fig.~1]{GSRbinding2021}. The authors applied a finite, Casimir-preserving inward force for about $10M$ and followed the evolutions for up to $1000M$. They placed the onset at the first maximum and wrote that the strong hypothesis ``seems to hold true here''. The last stable marker (green in the authors' original plot, blue in print) is at $z_c\simeq0.5020$. The first two red collapse markers, at $0.5055$ and $0.5089$ (horizontal unit in the original figure source about $0.00024$), map to $\kappa\simeq0.32799$ and $0.33003$. Both precede the static peak, $z_c\simeq0.50985$. The theorem bounds the linear evolution of dynamically accessible perturbations of these stars. Neither the finite-amplitude collapse experiments nor the classifier predictions locate the first growing linear mode or quantify the error in estimating its location. Table~\ref{hist:family-table} gives the sources and the electronic supplement gives the redshift conversion.

\section{Stable components near the upper cutoff exponent}
\index{polytrope!near the upper exponent}

\begin{figure}[tbp]
\centering
\begin{tikzpicture}[x=1cm,y=1cm,>=Stealth,font=\small]
 \draw[->] (0,0)--(12,0) node[right] {$\kappa$};
 \draw[very thick,blue!65!black] (.3,0)--(3.7,0);
 \draw[very thick,blue!65!black] (3.9,0)--(7.5,0);
 \draw[very thick,blue!65!black] (7.7,0)--(11.1,0);
 \foreach \x/\j in {3.8/1,7.6/2,11.2/3}{
  \draw[fill=white,thick] (\x,0) circle (.075);
  \node[above=5pt] at (\x,0) {$\kappa_{\j}$};
 }
 \node[below=5pt] at (.3,0) {$0$};
 \node[above] at (1.9,.47) {$I_0$: $b'>0$};
 \node[above] at (5.7,.47) {$I_1$};
 \node[above] at (9.4,.47) {$I_2$};
 \node[align=center,text width=11.5cm] at (5.8,-.95)
 {On solid intervals $Q[qu]\geqslant\|u\|_Y^2/40$ for accessible $qu$.\\
 Open circles mark finite-mass equilibria of infinite radius.\\
 $\kappa\uparrow\kappa_j$: $(M,N)\to(M_j,N_j)$;
 \quad $\kappa\downarrow\kappa_j$: $M,N\to\infty$.};
 \draw[->] (0,-2.15)--(12,-2.15) node[right] {$\log r$};
 \foreach \x in {2.55,5.65,8.8} {\draw[densely dashed] (\x,-2.48)--(\x,-1.83);}
 \node[align=center,text width=2.3cm] at (1.2,-3.0)
 {regular core\\$r\lesssim L$\\finite limit};
 \node[align=center,text width=2.7cm] at (4.1,-3.0)
 {Keplerian tail\\$y\sim M_j/r$\\$m\sim M_j$};
 \node[align=center,text width=2.7cm] at (7.2,-3.0)
 {small plateau\\$y\sim\varepsilon$\\$\varepsilon=\gamma g>0$};
 \node[align=center,text width=2.5cm] at (10.35,-3.0)
 {outer halo\\$r=L_\varepsilon x$\\$M,N\asymp\varepsilon L_\varepsilon$};
 \node[align=center,text width=11.8cm] at (5.8,-4.15)
 {$g=m_T(L)-m_C(L)$ at equal $y(L)$;
 $L_\varepsilon=(4\pi c_n\varepsilon^{n-1})^{-1/2}$.\\
 $g<0$: bounded-mass truncation; $g=0$: exact tail; $g>0$: extended halo.};
\end{tikzpicture}
\caption{Component and radial geometry near $k=7/2$. The upper panel is schematic. For any prescribed finite number of intervals, Theorem~\ref{pol:successive-components} gives this pattern for sufficiently small $\delta=7/2-k$. Theorem~\ref{mod:critical} gives~$b'>0$ on~$I_0$. The sign on subsequent components requires a separate argument. In both one-sided limits $R\to\infty$, but $M,N$ remain bounded only on approach from the left. The lower panel depicts the $g>0$ side of Theorem~\ref{pol:halo-edge}, with $c_n=\lim_{y\downarrow0}\rho(y)/y^n$. The halo radius tends to infinity as~$g\downarrow0$. The signed energy difference~$\Delta$ in Fowler variables has the opposite sign to $g$. This sign convention distinguishes the side with a halo from the side with bounded mass.}
\label{pol:component-geometry}
\end{figure}
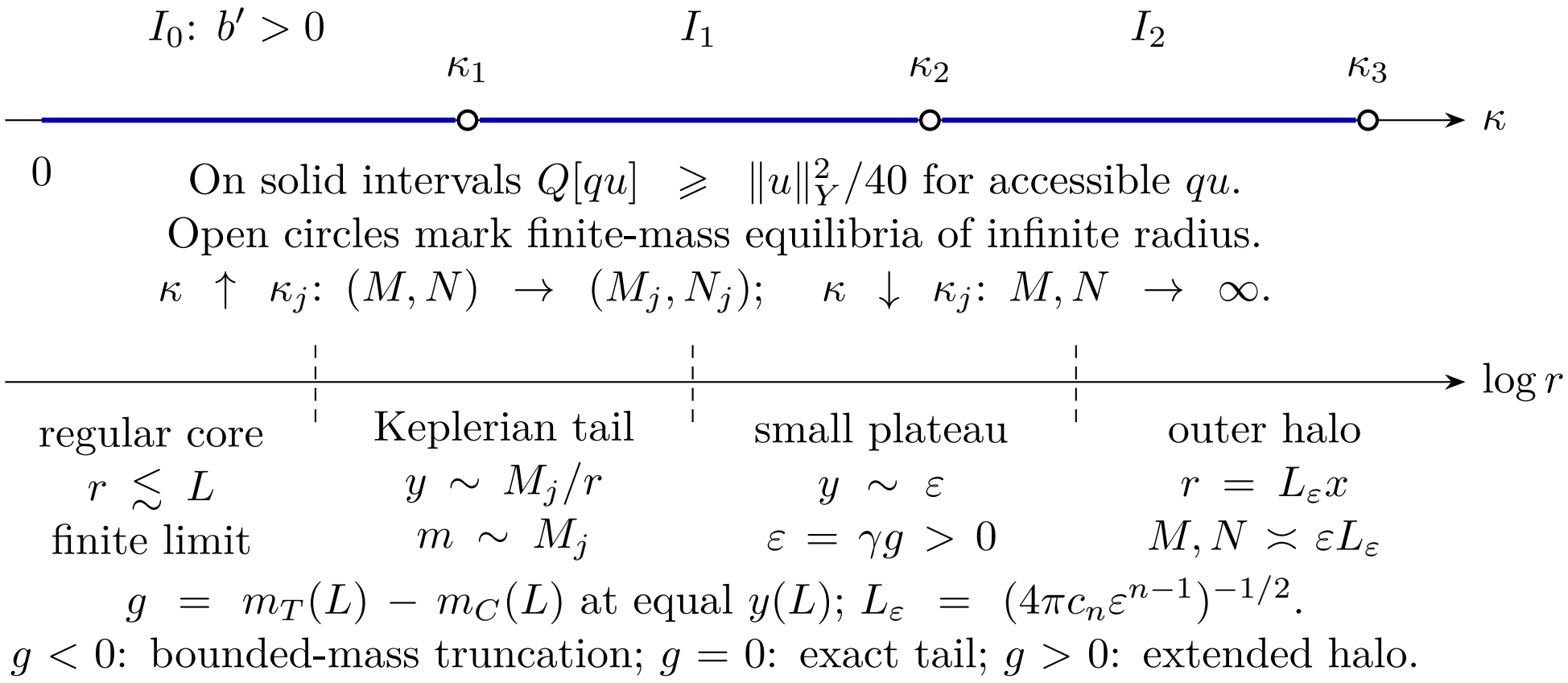

Set $\delta=7/2-k$ and $n=5-\delta$. At the limiting Newtonian exponent the regular solution has the Plummer profile~\cite{Plummer1911}. In our normalization it is
\[
 \theta_0(x)=(1+x^2/3)^{-1/2},\qquad
 u_0(x)=-x^2\theta_0'(x).
\]
Its radius is infinite and its mass finite. Thus the argument based on a transverse first zero at finite radius breaks down as~$n\uparrow5$. We compare a regular central solution with a finite-mass tail at a large fixed scaled radius. We can choose the mass at infinity to match the enthalpy there. The difference of the enclosed masses then tells us which solution has the steeper enthalpy gradient there. At the match the physical cutoff energy is~$E_0=1$. Figure~\ref{pol:component-geometry} records the different one-sided limits.

\begin{lemma}[Finite-mass tails near the Plummer profile]\label{mod:tail-chart}
Let $n$ be near $5$, let $|\kappa|$ be small and let the scaled mass parameter $\mathsf M$ be near $\sqrt3$. There exist $L$ and a unique positive tail near $\theta(x)=\mathsf M/x$ on $x\geqslant L$ with $u(\infty)=\mathsf M$ and $\theta(\infty)=0$. The tail, including its value at $x=L$, is $C^2$ in $(n,\kappa,\mathsf M)$. Uniformly on this parameter neighbourhood it satisfies
\[
 u(x)=\mathsf M+O(x^{3-n}),\qquad
 \theta(x)=\frac{\mathsf M}{x}+O(x^{2-n}+|\kappa|x^{-2}).
\]
\end{lemma}

\Needspace{6\baselineskip}
\begin{proof}
Write $\rho(y)=c_n y^n G_n(y)$ and $p(y)=c_n y^{n+1}H_n(y)/(n+1)$, defining $c_n$ from the leading density coefficient. The fixed-weight beta integrals give analytic moment factors near zero with $G_n(0)=H_n(0)=1$, smooth in $n$ near five. Set $P(\theta)=\theta^{n+1}H_n(\kappa\theta)/(n+1)$. In the variables $r=\ell_\kappa x$, $m=\kappa\ell_\kappa u$, $y=\kappa\theta$ used above, integration of the radial equations from infinity imposes the two boundary conditions exactly:
\begin{align*}
 u_\theta(x)&=\mathsf M-\int_x^\infty t^2\theta(t)^nG_n(\kappa\theta(t))\,dt,\\
 \mathcal T[\theta](x)&=\int_x^\infty
 \frac{u_\theta(t)/t^2+\kappa tP(\theta(t))}{1-2\kappa u_\theta(t)/t}\,dt .
\end{align*}
For $\kappa=0$ these are the Newtonian equations, and their coefficients make sense at small signed $\kappa$ in the positive tail. The physical length $\ell_\kappa=(4\pi c_n\kappa^{n-1})^{-1/2}$ is used only for $\kappa>0$.

Take a fixed $\epsilon<\inf\mathsf M/2$ and work on the closed ball $\sup_{x\geqslant L}|x\theta(x)-\mathsf M|\leqslant\epsilon$. Here $\theta$ is comparable to $x^{-1}$. The first equation gives $|u_\theta-\mathsf M|\leqslant Cx^{3-n}$, so the denominator in the second is bounded away from zero for large $L$. Write $D_\theta(t)=1-2\kappa u_\theta(t)/t$. Subtracting the limiting integrand gives the exact identity
\[
 \frac{u_\theta/t^2+\kappa tP(\theta)}{D_\theta}
 -\frac{\mathsf M}{t^2}
 =\frac{u_\theta-\mathsf M}{t^2D_\theta}
  +\frac{2\kappa\mathsf M u_\theta}{t^3D_\theta}
  +\frac{\kappa tP(\theta)}{D_\theta}.
\]
Using $D_\theta\geqslant1/2$, $u_\theta=O(1)$ and $|P(\theta)|\leqslant Ct^{-n-1}$ gives
\begin{align*}
 \left|\frac{u_\theta-\mathsf M}{t^2D_\theta}\right|
 &\leqslant 2t^{-2}|u_\theta-\mathsf M|\leqslant Ct^{1-n},\\
 \left|\frac{2\kappa\mathsf M u_\theta}{t^3D_\theta}\right|
 &\leqslant 4|\kappa|\mathsf M |u_\theta|t^{-3}\leqslant C|\kappa|t^{-3},\\
 \left|\frac{\kappa tP(\theta)}{D_\theta}\right|
 &\leqslant 2|\kappa|t\,|P(\theta)|\leqslant C|\kappa|t^{-n}.
\end{align*}
Integration gives
\[
 \sup_{x\geqslant L}|x\,\mathcal T[\theta](x)-\mathsf M|
 \leqslant C(L^{3-n}+|\kappa|/L).
\]
For large $L$ this is less than $\epsilon$. Given two elements of the ball, put $d=\sup x|\theta_1-\theta_2|$, $u_i=u_{\theta_i}$ and $D_i=1-2\kappa u_i/t$. The mean value theorem gives \mbox{$|u_1-u_2|\leqslant C d\,x^{3-n}$} and \mbox{$|P(\theta_1)-P(\theta_2)|\leqslant Cd\,t^{-n-1}$}. Hence
\begin{align*}
 |D_1^{-1}-D_2^{-1}|&=\frac{2|\kappa||u_1-u_2|}{tD_1D_2}
                         \leqslant C|\kappa|d\,t^{2-n},\\
 \left|\frac{u_1/t^2+\kappa tP(\theta_1)}{D_1}
       -\frac{u_2/t^2+\kappa tP(\theta_2)}{D_2}\right|
 &\leqslant C d(t^{1-n}+|\kappa|t^{-n}).
\end{align*}
Integrating from $x$ to infinity and multiplying by $x$, we obtain
\[
 \sup x|\mathcal T[\theta_1]-\mathcal T[\theta_2]|
 \leqslant C d(L^{3-n}+|\kappa|L^{2-n}).
\]
For large $L$ this is a contraction. Its fixed point is the unique tail in the ball, with the stated remainders by the pointwise bounds above.

Translate the ball by $\mathsf M/x$ to use a common function space. Derivatives in $n$ bring at most two powers of $\log x$ into the mass integral. They are uniformly integrable against $x^{2-n}$ for $n$ in a compact subinterval of $(3,\infty)$. The derivatives in the other parameters and in the unknown function obey the same weighted bounds using $\theta(x)\geqslant c/x$. Since $I-D\mathcal T$ has a bounded inverse by its convergent geometric series, differentiating the fixed-point equation twice gives the stated parameter dependence.
\end{proof}

\begin{theorem}[The first near-critical component]\label{mod:critical}
For every $A_0>0$ and all sufficiently small $\delta>0$, the initial component of~$\mathcal D_k$ is $(0,\kappa_1)$, where
\[
 \kappa_1=\frac{35\pi}{132}\delta+O(\delta^2),
 \qquad
 \sup_{0<\kappa<\kappa_1}\left|b'(\kappa)-\frac{3\pi}{64}\right|\longrightarrow0
 \quad(\delta\downarrow0).
\]
Throughout this entire component the radial linear evolution is bounded by $\sqrt{40}$ on its accessible space.
\end{theorem}

\begin{proof}
Write $r=\ell_\kappa x$, $m=\kappa\ell_\kappa u$, $y=\kappa\theta$ with $\ell_\kappa=(4\pi c_\rho\kappa^{n-1})^{-1/2}$. By Lemma~\ref{mod:tail-chart}, the data of the tail at $x=L$ are $C^2$ in $(n,\kappa,\mathsf M)$ near $(5,0,\sqrt3)$. The central solution is also $C^2$ in $(n,\kappa)$ up to this fixed section. Indeed, the Plummer profile stays strictly positive on $[0,L]$, so the central integral equation may be differentiated twice there on a short initial interval and the ordinary flow continued to $L$. At the base point the mass-scaled solutions are $\theta_s=s\theta_0(s^2x)$ and $u_s=s^{-1}u_0(s^2x)$ with $\mathsf M=\sqrt3/s$. For $L>\sqrt3$ one has $\partial_{\mathsf M}\theta_s(L)>0$ at $s=1$. One may therefore choose the tail mass so that enthalpy agrees at this section.

For the scaled conformal mass $F=\widetilde m/(\kappa^2\ell_\kappa)$, put $g_F(\delta,\kappa)=F_C(L)-F_T(L)$, where the subscripts refer to the central solution and the tail. Along the limiting Plummer profile~$F'$ vanishes identically, which simplifies the differentiation in both parameters. Set $V=e^{-\kappa\theta}$ for this matching calculation. This lapse has the physical normalization on a matched Kepler solution. It is an auxiliary normalization on a compact trajectory. We have
\[
 F=\frac{(1+V)^2 x}{8\kappa^2}
 \left[1-(1-2\kappa u/x)
       \left(1-\frac{2\kappa x V\theta'}{1+V}\right)^2\right].
\]
Put~$U=u/x$, $B=x^2P(\theta)$, $C=2V/(1+V)$ and~$D=1-2\kappa U$. By the field equation~$-x\theta'=(U+\kappa B)/D$, the bracket is
\begin{align*}
 1-D\left(1+\frac{\kappa C(U+\kappa B)}{D}\right)^2
 &=2\kappa U(1-C)-2\kappa^2 CB\\
 &\quad-\frac{\kappa^2 C^2(U+\kappa B)^2}{D}\,.
\end{align*}
Since~$1-C=\tanh(\kappa\theta/2)$, division by~$\kappa^2$ gives a joint~$C^2$ extension near the matching data, with~$F_0=u\theta/2-u^2/(2x)-x^3\theta^{n+1}/(n+1)$.
At the limiting Plummer solution $\partial_u F_0(L)=\theta_0(L)(3-L^2)/(2(3+L^2))<0$. Since the enthalpies already agree, $g_F=0$ is locally equivalent to matching both radial data. For~$\kappa>0$, $g_F$ has the same sign as the physical mass difference~$g=m_T-m_C$ in Figure~\ref{pol:component-geometry} at the corresponding section~$r=\ell_\kappa L$.

To evaluate~$g_F$, write $\Lambda_k(h)=(h\rho-6p)/p$ with $h=e^{\kappa\theta}-1$. For this choice of lapse the conformal curvature bracket is $Vp\Lambda_k(h)$. The conformal mass identity used in the proof of Theorem~\ref{mod:poly:thm:existence-ms} gives
\[
 F'=\frac{V(1+V)}{4}\left(1-\frac{2\kappa xV\theta'}{1+V}\right)
       x^2\frac{\theta^{n+1}H_n(\kappa\theta)}{n+1}\,\Lambda_k(h).
\]
At the centre $F(0)=0$, and the tail estimates give $F(\infty)=0$. Thus $g_F$ is the sum of the integrals of $F'$ on the central segment $[0,L]$ and the tail $[L,\infty)$. From the beta integral for $J_k$ we obtain
\begin{align*}
 \frac{J_{7/2}'(0)}{J_{7/2}(0)}
 &=\frac{3}{4}\frac{\mathrm B(7/2,9/2)}{\mathrm B(5/2,9/2)}
 =\frac{15}{56}\,,\\
 \Lambda_k(h)&=-\delta+\frac{99}{56}\kappa\theta
       +O(|\delta\kappa\theta|+\kappa^2\theta^2)\,.
\end{align*}
The tail bounds of Lemma~\ref{mod:tail-chart} allow differentiation under the integral. At $(\delta,\kappa)=(0,0)$ only the derivative of the vanishing factor $\Lambda_k$ contributes. For $I_j=\int_0^\infty x^2\theta_0^j dx$ we obtain
\begin{alignat*}{2}
 \partial_\delta g_F&=-\frac{I_6}{12}\,,&
 \qquad I_6&=\frac{3\sqrt3\pi}{16}\,,\\
 \partial_\kappa g_F&=\frac{99}{56}\frac{I_7}{12}\,,&
 \qquad I_7&=\frac{2\sqrt3}{5}\,.
\end{alignat*}
Thus~$g_F=0$ defines a curve~$\kappa=\kappa_1(\delta)$ of slope~$56I_6/(99I_7)$ at zero. The tail and central charts have two continuous derivatives, which gives the quadratic remainder.

To identify the compact side put $v=x\theta$, $t=1/x$ and denote differentiation in $\log x$ by a dot. In matter,
\begin{align*}
 \dot u&=t^{n-3}v^nG_n(\kappa tv)\,,\\
 \dot v&=v-\frac{u+\kappa t^{n-2}v^{n+1}H_n(\kappa tv)/(n+1)}{1-2\kappa ut}\,,\\
 \dot t&=-t\,.
\end{align*}
The derivatives of the tail integrals with respect to $\mathsf M$ satisfy
$\partial_{\mathsf M}u=1+O(x^{3-n})$ and
\mbox{$\partial_{\mathsf M}v=1+O(x^{3-n}+|\kappa|/x)$}.
Consequently the tails form an invariant graph $v=\mathcal V(u,t)=u+o(1)$ with $\mathcal V_u=1+o(1)$ as $t\to0$. At the section $x=L$, the compared values of $v$ agree. Since $F_u<0$ and $\mathcal V_u>0$, the inequality $g_F<0$ means that the central trajectory has larger $u$ and hence $z=v-\mathcal V(u,t)<0$. This is precisely the side $\kappa<\kappa_1$ since $\partial_\kappa g_F>0$ locally.

Subtract the equation on the graph at the same~$(u,t)$. The terms involving~$\mathcal V_t$ cancel, and~$\mathcal V_u$ is bounded. Since~$\partial_v\dot u=O(t^{n-3})$ and~$\partial_v\dot v=1+O(|\kappa|t^{n-2})$, the mean value theorem gives
\begin{equation*}
 \dot z=\bigl[1+O(t^{n-3}+|\kappa|t^{n-2})\bigr]z
\end{equation*}
uniformly for~$u,v$ near~$\sqrt3$. Choose $L$ large so that this coefficient is at least $1/2$. The total change of $u$ while $v$ stays bounded is at most $C\int_{\log L}^\infty e^{-(n-3)\tau}\,d\tau$, uniformly small. Thus for $z<0$ the orbit leaves the neighbourhood through a fixed negative value of $z$, where $v\leqslant u-\epsilon$ for some $\epsilon>0$. The inequalities $\dot v\leqslant v-u$ and $\dot u\geqslant0$ then force a zero of $v$ at finite $x$. Since $\kappa_1(\delta)=O(\delta)$, the whole interval $0<\kappa<\kappa_1(\delta)$ lies in the matching neighbourhood for small positive $\delta$. At $\kappa_1$ the matched solution remains positive at every finite radius.

As~$\kappa\uparrow\kappa_1$ the surface recedes to infinity. To estimate~$b'$ uniformly we continue each compact solution into vacuum and differentiate at fixed~$x$. The pressure identity~\eqref{mod:poly:eq:pressure18} then allows us to use the limiting enthalpy and the integrated pressure in place of the surface location. The bounds above give~$u=O(1)$, $\theta_+\leqslant C/(1+x)$ and a uniform positive lower bound for~$d=1-2\kappa u/x$. Put~$\rho_0(z,\kappa)=z_+^nG_n(\kappa z_+)$, $P(z,\kappa)=z_+^{n+1}H_n(\kappa z_+)/(n+1)$ and~$B=u/x^2+\kappa xP$. At fixed~$n$ the variations~$\tau=\partial_\kappa\theta$ and~$u_\kappa=\partial_\kappa u$ satisfy
\begin{align*}
 u_\kappa'&=x^2(\rho_{0,z}\tau+\rho_{0,\kappa}),\\
 \tau'&=-\frac{u_\kappa/x^2+xP+\kappa x(P_z\tau+P_\kappa)}{d}
         -\frac{2B(u+\kappa u_\kappa)}{x d^2}\,.
\end{align*}
For $x\geqslant L\geqslant1$, $\theta_+\leqslant C/x$ gives $|\rho_{0,z}|\leqslant Cx^{1-n}$, $|\rho_{0,\kappa}|\leqslant Cx^{-n-1}$, $|P_z|\leqslant Cx^{-n}$ and $|P_\kappa|\leqslant Cx^{-n-2}$. Since $|B|\leqslant Cx^{-2}$ and $d$ is bounded below, the response equations give
\begin{align*}
 |u_\kappa'(x)|&\leqslant C(x^{3-n}|\tau|+x^{1-n}),\\
 |\tau'(x)|&\leqslant C(x^{-2}|u_\kappa|+x^{1-n}|\tau|+x^{-3}+x^{-n})\,.
\end{align*}
These bounds include vacuum, where the positive-part moments vanish. All coefficients and sources are uniformly integrable for~$n\geqslant n_0>4$, so Gronwall gives \mbox{$\sup_{x\geqslant L}(|\tau|+|u_\kappa|)\leqslant C$}. In particular~$|\theta'|+|\tau'|\leqslant Cx^{-2}$ on the tail. By dominated convergence, the limiting enthalpy \mbox{$s=\theta(L)+\int_L^\infty\theta'(x)\,dx$} tends to $\theta_0(\infty)=0$. The same bound justifies differentiation and gives $|s_\kappa|\leqslant C$.

Write~$\nu(y)=c_n y^n G_{\nu,n}(y)$ in matter. The momentum identity in Proposition~\ref{mod:poly:prop:komar17} gives~$e^y\nu=\rho+(k+1)p$, so~$G_{\nu,n}$ is smooth near zero with~$G_{\nu,n}(0)=1$. Since~$\mu=\kappa(s-\theta)$, the ratio~$h=\mathcal P/(\kappa N)$ is
\begin{equation*}
 h=\frac{\displaystyle\int_0^\infty x^2 e^{\kappa(s-\theta)}
                  d^{-1/2}P(\theta,\kappa)\,dx}{\displaystyle\int_0^\infty x^2 d^{-1/2}
                  \theta_+^n G_{\nu,n}(\kappa\theta_+)\,dx}\,.
\end{equation*}
Both integrands vanish at the moving surface. Their~$\kappa$ derivatives on the tail are bounded by~$C(x^{3-n}+x^{-2})$, the slowest term coming from~$x^2\theta_+^{n-1}\tau$. The denominator tends to~$\int_0^\infty x^2\theta_0^5\,dx=u_0(\infty)=\sqrt3$ and the numerator to~$I_6/6$. Thus~$h\to\pi/32$ and~$|h_\kappa|\leqslant C$.

Since $\log E_0=\kappa s$, the pressure identity gives $b=1-e^{\kappa s}+(n-7/2)\kappa h$. Thus
\[
 b'=-e^{\kappa s}(s+\kappa s_\kappa)
       +(n-7/2)(h+\kappa h_\kappa)
       \longrightarrow (3/2)(\pi/32)=3\pi/64
\]
uniformly in the wedge. Finally, the support-independent weak-field estimate for decreasing isotropic profiles gives $Q[g]\geqslant\|g\|_X^2/40$ on the accessible space for $\kappa\leqslant1/200$ by Theorem~\ref{pol:uniform-sr-gap}. Since $\kappa_1=O(\delta)$, it covers the whole component.
\end{proof}

\subsection*{Successive intervals of compact support}
\addcontentsline{toc}{subsection}{Successive intervals of compact support}
What happens just above~$\kappa_1$? A solution which rises above the Keplerian tail can develop a dilute outer halo and reach a finite surface much farther out. In Fowler variables the orbit passes close to the saddle and makes another excursion. At each return we measure its displacement from the Keplerian tail by an energy difference. The change in that difference is of order~$\delta=7/2-k$, even though the time spent near the saddle can be arbitrarily long. We number the components from~$I_0$, the interval issuing from the Newtonian end.

\Needspace{8\baselineskip}
\begin{theorem}[Any fixed number of successive near-critical components]
\label{pol:successive-components}
Fix an integer $J\geqslant1$ and an amplitude $A_0>0$.  There is
$\delta_J>0$ such that, for $0<\delta<\delta_J$ and
$k=7/2-\delta$, there are distinct regular equilibria of finite mass and infinite radius with Keplerian tails at central depths
\begin{equation}\label{pol:eq:multipulse-locations20}
 0<\kappa_1(\delta)<\cdots<\kappa_{J+1}(\delta),\qquad
 \frac{\kappa_j(\delta)}{\delta}\longrightarrow
 j C_*,\qquad C_*:=\frac{35\pi}{132}.
\end{equation}
Each match is transverse. In the notation of Lemma~\ref{pol:lem:normalorientation19}, the limit~$A_c=\lim_{r\to\infty}\partial_\kappa y_C(r)$ is positive at every match.
The full compact-support components between them are exactly
\begin{equation}\label{pol:eq:whole-components20}
 I_0=(0,\kappa_1),\qquad
 I_j=(\kappa_j,\kappa_{j+1})\quad(1\leqslant j\leqslant J).
\end{equation}
At the right endpoint of each listed component its physical mass and
number converge to the finite positive values of the limiting equilibrium.  At the left endpoint
of each $I_j$, $j\geqslant1$, its radius, mass and number diverge as an extended halo forms.  The finite core itself remains regular there.

After decreasing $\delta_J$, every star on every component in
\eqref{pol:eq:whole-components20}, and each of their finite-number right
endpoints, has the dynamically accessible coercive estimate
\begin{equation}\label{pol:eq:whole-gap20}
 Q[qu]\geqslant\frac{1}{40}\|u\|_Y^2.
\end{equation}
Consequently $\kappa_*^{I_j}=+\infty$ for $0\leqslant j\leqslant J$.
The radial linear group on the accessible space has norm at most $\sqrt{40}$ in the energy
normalization of Theorem~\ref{pol:uniform-sr-gap}.

We fix~$J$ before letting~$\delta\downarrow0$. The threshold~$\delta_J$ depends on~$J$ and is nonexplicit.
\end{theorem}

Two questions concern the additional components. How many are there at a given~$k$? On which of them does~$b$ have a first maximum?

\paragraph{The exact Fowler system and its energy.}

Write $n=5-\delta$, $\alpha=2/(n-1)$ and $\beta_{\mathrm F}=1-\alpha$. We use the subscript $\mathrm F$ to distinguish the Fowler variable $q_{\mathrm F}$ from the kinetic weight $q=-f_E$. Factor the matter functions as
\[
 \rho(y)=c_n y^nG_n(y),\qquad
 p(y)=\frac{c_n}{n+1}y^{n+1}H_n(y),\qquad G_n(0)=H_n(0)=1.
\]
The estimates for these factors and the derivatives used below are uniform for $n$ in a sufficiently
small fixed neighbourhood of five.  Set
\[
 \ell=(4\pi c_n\kappa^{n-1})^{-1/2},\quad
 r=\ell x,\quad y=\kappa\theta,\quad m=\kappa\ell U,
 \quad t=\log x,
\]
and then
\[
 w=x^\alpha\theta,\qquad q_{\mathrm F}=U/x^{\beta_{\mathrm F}},\qquad z_{\mathrm F}=\kappa x^{-\alpha}.
\]
At a section $x=x_{\rm in}$ we measure elapsed time by $s=\log(x/x_{\rm in})$. In these coordinates
\begin{equation*}
 U=x_{\rm in}^{\beta_{\rm F}}e^{\beta_{\rm F}s}q_{\rm F},
 \qquad z_{\rm F}=\kappa x_{\rm in}^{-\alpha}e^{-\alpha s}\,.
\end{equation*}
Thus the incoming value of $z_{\rm F}$ carries the dependence on the position of the section, and a tail with $e^{\beta_{\rm F}s}q_{\rm F}\to Q$ has limiting scaled mass $x_{\rm in}^{\beta_{\rm F}}Q$.

Since $z_{\mathrm F} w=y$, $z_{\mathrm F} q_{\mathrm F}=m/r$ and $\alpha n=\alpha+2$, the mass and enthalpy equations become
\begin{align}
 \dot w&=\alpha w-
 \frac{q_{\mathrm F}+z_{\mathrm F} w^{n+1}H_n(z_{\mathrm F} w)/(n+1)}{1-2z_{\mathrm F} q_{\mathrm F}},\label{pol:eq:Fowler-w20}\\
 \dot q_{\mathrm F}&=-\beta_{\mathrm F} q_{\mathrm F}+w^nG_n(z_{\mathrm F} w),\qquad
 \dot z_{\mathrm F}=-\alpha z_{\mathrm F}.\label{pol:eq:Fowler-qz20}
\end{align}
We follow the orbits while $w>0$. The extension by $w_+^n$ is $C^3$ near zero for $n$ close to five, as required for the local invariant graph.

Put $v=\alpha w-q_{\mathrm F}$ and
\begin{equation}\label{pol:eq:Fowler-energy20}
 E_\delta(w,q_{\mathrm F})=\frac{v^2}{2}
       -\frac{\alpha\beta_{\mathrm F} w^2}{2}+\frac{w^{n+1}}{n+1}.
\end{equation}
The derivative of $w$ is $v-z_{\mathrm F}d$, where
\[
 d=\frac{2q_{\mathrm F}^2+w^{n+1}H_n(z_{\mathrm F} w)/(n+1)}{1-2z_{\mathrm F} q_{\mathrm F}}.
\]
Set $\widetilde G_n(a)=(G_n(a)-1)/a$, with its continuous value at zero. The equation for $q_{\mathrm F}$ gives
\begin{equation*}
 \dot v=(2\alpha-1)v+\alpha\beta_{\mathrm F}w-w^n
          -z_{\mathrm F}\bigl(\alpha d+w^{n+1}\widetilde G_n(z_{\mathrm F}w)\bigr)\,.
\end{equation*}
In $\dot E_\delta$ the terms $v(\alpha\beta_{\mathrm F}w-w^n)$ cancel, leaving
\begin{align}
 \dot E_\delta&=(2\alpha-1)v^2+z_{\mathrm F}\mathscr R_\delta(w,q_{\mathrm F},z_{\mathrm F}),
          \qquad 2\alpha-1=\frac{\delta}{4-\delta},\label{pol:eq:energy-drift20}\\
 \mathscr R_\delta
 &=-d\{\alpha v-\alpha\beta_{\mathrm F} w+w^n\}
          -v w^{n+1}\widetilde G_n(z_{\mathrm F} w).\label{pol:eq:energy-R20}
\end{align}
For bounded positive $w,q_{\mathrm F}$ with $2z_{\mathrm F} q_{\mathrm F}\leqslant1/2$ and $z_{\mathrm F} w$ small,
\[
 |\mathscr R_\delta|\leqslant C[(w+q_{\mathrm F})^3+(w+q_{\mathrm F})^{2n+1}].
\]
At the centre $E_\delta\to0$ as $t\to-\infty$. There $z_{\mathrm F}$ diverges for $\kappa>0$, but $z_{\mathrm F} w\leqslant\kappa$ and $z_{\mathrm F} q_{\mathrm F}=O(\kappa x^2)$, so the drift in~\eqref{pol:eq:energy-drift20} is integrable. For a bound throughout the star, decreasing density gives $m(s)\geqslant m(r)(s/r)^3$ for $s\leqslant r$, whence
\[
 \kappa-y(r)\geqslant\int_0^r\frac{m(s)}{s^2}\,ds
                  \geqslant\frac{m(r)}{2r}.
\]
Thus $z_{\mathrm F} q_{\mathrm F}=m/r\leqslant2\kappa$ throughout the occupied star.

At $(\delta,\kappa)=(0,0)$ the regular orbit is
\[
 \theta_0(x)=(1+x^2/3)^{-1/2},\qquad
 U_0(x)=x^3\theta_0(x)^3/3.
\]
Its Fowler image $(w_0,q_{\mathrm F,0})$ is a positive homoclinic orbit to the
origin, with energy zero.  Its action is
\begin{equation}\label{pol:eq:critical-action20}
 \mathscr I:=\int_{-\infty}^{\infty}v_0(t)^2dt
             =\frac{\pi\sqrt3}{16}.
\end{equation}
Indeed $v_0^2=w_0^2/4-w_0^6/3$ and
$\max w_0^2=\sqrt3/2$; integration on the two monotone halves gives
$\int_0^{(3/4)^{1/4}}w\sqrt{1-4w^4/3}\,dw$.

The coefficient of the first relativistic drift is
\begin{equation}\label{pol:eq:critical-GR20}
 \int_{-\infty}^{\infty}e^{-t/2}
              \mathscr R_0(w_0,q_{\mathrm F,0},0)dt
       =-D_*,\qquad D_*:=\frac{33\sqrt3}{560}.
\end{equation}
To compute this coefficient, we expand the beta integral for the density. This gives
$G_n'(0)=(3-n)/2+27/[8(n+1)]$, and hence $G_5'(0)=-7/16$.
Indeed the prefactor $(1-e^{-y})^k(e^y-1)^{3/2}$ contributes
$(3-n)/2$, while the weighted mean of the first integrand correction
is $(9/4)\mathrm B(5/2,k+1)/\mathrm B(3/2,k+1)$.
On the critical orbit,
$E_w=-q_{\mathrm F,0}/2+w_0^5$ and hence
\[
 \mathscr R_0=q_{\mathrm F,0}^3-\frac{17}{48}q_{\mathrm F,0}w_0^6
       -2q_{\mathrm F,0}^2w_0^5-\frac{1}{6}w_0^{11}+\frac{7}{32}w_0^7.
\]
After $x=e^t$, the integral in \eqref{pol:eq:critical-GR20} is
\[
 \int_0^\infty\left\{
 \frac{x^6\theta_0^9}{27}-\frac{17x^4\theta_0^9}{144}
 -\frac{2x^6\theta_0^{11}}{9}-\frac{x^4\theta_0^{11}}{6}
 +\frac{7x^2\theta_0^7}{32}\right\}dx.
\]
Dividing these five beta integrals by \(\sqrt3\) gives the sum
\[
 \frac{1}{7}-\frac{17}{280}-\frac{4}{21}-\frac{4}{105}+\frac{7}{80}
   =-\frac{33}{560}.
\]
Put $C_*^{E}:=\mathscr I/4=\pi\sqrt3/64$.
Then $C_*^E/D_*=35\pi/132=C_*$.

\paragraph{Displacement at a downward crossing.}
Choose a small section $w=a>0$ on the decreasing part of the critical orbit. The Keplerian tails that remain near the saddle form a $C^3$ graph $w=q_{\mathrm F}+\chi_\delta(q_{\mathrm F},z_{\mathrm F})$. At a downward crossing let $q_{\mathrm F,s}$ be the value on this graph at the same $a,z_{\mathrm F}$. Measure the displacement by the energy difference
\begin{equation*}
 \Delta=E_\delta(a,q_{\mathrm F})-E_\delta(a,q_{\mathrm F,s})\,.
\end{equation*}
On the graph at this section~$\partial_{q_{\mathrm F}}E_\delta=q_{\mathrm F,s}-\alpha a>0$. For~$\kappa>0$, a positive~$\Delta$ near the graph thus means that the central solution contains more mass than the tail at equal enthalpy, or~$g<0$ in Figure~\ref{pol:component-geometry}. In this case the orbit reaches a finite surface. For $\Delta=0$ it follows the Keplerian tail. If $\Delta=-h$ with $0<h<h_0(a)$, the orbit passes near the saddle, crosses $w=a$ upwards and makes a further excursion to the next downward crossing. The passage near the saddle takes time $\alpha^{-1}\log(1/h)+O_a(1)$.

\paragraph{Estimates for one return.}
Write $z$ for the incoming $z_{\mathrm F}$ and $(P,Z)$ for $(q_{\mathrm F},z_{\mathrm F})$ at the upward crossing. To compare the displacements at successive downward crossings, integrate $v^2$ and $z_{\mathrm F}\mathscr R_\delta$ over the intervening orbit. Add the integrals along the new Keplerian tail and subtract those along the old one. Denote the resulting quantities by $S$ and $R$, respectively. Subtracting the old tail removes a term of order $z$ that could affect the leading displacement.

Lemma~\ref{pol:lem:neck20} gives the following upper bounds up to constants depending on the section. With $a,\delta$ fixed, $D=h\partial_h$ holds $z$ fixed and $\partial_z$ holds $h$ fixed. Put $\omega=\omega(h)=h^\eta(1+|\log h|)$ with $\eta$ as in the lemma.
\begin{center}
\begin{tabular}{@{}lccc@{}}
\toprule
Quantity & Size & $D$ & $\partial_z$\\
\midrule
$q_{\mathrm F}$ at the upward crossing, $P$ & $1$ & $h^\eta$ & $1$\\
$z_{\mathrm F}$ at the upward crossing, $Z$ & $zh$ & $zh$ & $h$\\
Action error $S-\mathscr I$ & $\delta+z+\omega$ & $\omega$ & $1$\\
Relativistic remainder $R$ & $z\omega$ & $z\omega$ & $\omega$\\
\bottomrule
\end{tabular}
\end{center}
The distinction between $D$ and $\partial_h$ matters when locating a zero of the displacement. With $\kappa=\delta\sigma$, the preceding passages have $h\asymp\delta$ and $h_\sigma=O(\delta)$. Thus $h_\sigma/h$ stays bounded. Immediately beyond a zero, $h/\delta$ can be arbitrarily small. There we need only the value of the next displacement.

\paragraph{Accumulation of the displacement.}
At the $j$th downward crossing let $z_j$ be the value of $z_{\mathrm F}$ and let $\Delta_j$ be the displacement from the graph of decaying tails at $z_j$. For~$\kappa=\delta\sigma$ with~$\sigma$ in a compact subinterval of~$(0,\infty)$, the first excursion contributes two terms of order~$\delta$. In each subsequent increment the relativistic term is~$o(\delta)$ after subtraction of the old tail, while the term from~$v^2$ again contributes~$\delta C_*^E$ to leading order. This accounts for the factor~$j$ in the location of the successive matches.

\begin{lemma}[Parameter intervals for successive returns and arbitrarily small final displacement]
\label{pol:lem:return20}
Fix $j\geqslant1$ and a compact positive $\sigma$ interval on which the
first $j-1$ displacements are negative with
$c\delta\leqslant-\Delta_i\leqslant C\delta$.  Then the $j$th crossing exists and
\begin{equation}\label{pol:eq:Delta-asymptotic20}
 \Delta_j(\delta,\delta\sigma)
 =\delta\{jC_*^E-\sigma D_*+r_j(\delta,\sigma)\},
 \qquad \|r_j(\delta,\cdot)\|_{C^1}\longrightarrow0.
\end{equation}
If instead the last displacement satisfies only
$0<-\Delta_j\leqslant C\delta$, the next crossing exists and, uniformly,
\begin{equation}\label{pol:eq:tiny-return20}
 \Delta_{j+1}=\Delta_j+C_*^E\delta+o(\delta).
\end{equation}
This final value estimate includes displacements smaller than
$\exp(-1/\delta)$; no derivative assertion at that scale is used.
\end{lemma}

\begin{proof}
Let $C_j$ be the central path up to the $j$th crossing and $T_j$
its selected Keplerian tail.  The energy vanishes at the centre and at infinity, so the drift identity gives
\begin{equation}\label{pol:eq:completed-energy20}
 \Delta_j=(2\alpha-1)
   \left\{\int_{C_j}v^2dt+\int_{T_j}v^2dt\right\}
 +\int_{C_j}z_{\mathrm F}\mathscr R_\delta dt
 +\int_{T_j}z_{\mathrm F}\mathscr R_\delta dt.
\end{equation}
For $j=1$, separate the two small parameters in the drift. With
$t=\log x$ on both arcs, let $I_1$ and $J_1$ denote the sums over
$C_1$ and $T_1$ of the integrals of $v^2$ and
$e^{-\alpha t}\mathscr R_\delta$, respectively. Then
\[
 \Delta_1=\frac{\delta}{4-\delta}I_1(\delta,\kappa)
                      +\kappa J_1(\delta,\kappa).
\]
We show that both coefficients are $C^1$ up to $(0,0)$.
Transversality in $w(t_1,\delta,\kappa)=a$ gives a $C^1$ crossing
time $t_1$. Near the centre,
$w=x^\alpha\theta$ and $q_{\mathrm F}=x^{2+\alpha}(U/x^3)$.
The regular centre equations give bounded first parameter derivatives
of $\theta$ and $U/x^3$. Since $z_{\mathrm F}w=\kappa\theta$ and
$z_{\mathrm F}q_{\mathrm F}=\kappa U/x$, equation~\eqref{pol:eq:energy-R20}
bounds the two integrands and their first parameter derivatives, for
$x\leqslant1$, by
\[
 Cx^{2\alpha}(1+|\log x|),\qquad
 Cx^{2+2\alpha}(1+|\log x|),
\]
respectively. Both bounds are integrable in $dt=dx/x$.

On the tail put $s=t-t_1$, retaining $e^{-\alpha(t_1+s)}$ in $J_1$.
Use the integral equations of Lemma~\ref{pol:lem:neck20} with the
fixed weight $e^{bs}$, where $b=1/3<\inf\beta_{\mathrm F}$.
The weighted forward and backward kernels are bounded by
\[
 e^{-(\beta_{\mathrm F}-b)(s-u)}\quad(u\leqslant s),\qquad
 e^{-(\alpha+b)(u-s)}\quad(u\geqslant s).
\]
Their first parameter derivatives cost at most a factor $C|s-u|$.
The derivative of the free term is bounded in this norm as well.
For $j=0,1$ the $n$-derivative of $\partial_w^j w^n$ is bounded by
$Cw^{n-j}(1+|\log w|)$, with limit zero at $w=0$.
The two kernel bounds thus give a $C^1$ contraction on a fixed
small ball, with contraction constant at most
$C(a^{n-1}+az_0)$ for the section chosen in
Lemma~\ref{pol:lem:neck20}. Its fixed point agrees by uniqueness
with the decaying solution constructed there.
Since $1+\partial_q\chi_\delta\geqslant1/2$, the graph equation at $w=a$
gives $C^1$ entrance data. The tail integrands and their derivatives
now have an integrable exponential bound. These estimates include
the dependence of the entrance on $t_1$ and the moving upper endpoint
of the central integral.

At the corner the two arcs complete the critical orbit.
Equations~\eqref{pol:eq:critical-action20} and~\eqref{pol:eq:critical-GR20}
give $I_1(0,0)=\mathscr I$ and $J_1(0,0)=-D_*$. Hence
\[
 \Delta_1=\delta C_*^E-\kappa D_*+\mathcal E,\qquad
 |\mathcal E|+(\delta+\kappa)|\nabla_{\delta,\kappa}\mathcal E|
       \leqslant C(\delta+\kappa)^2 .
\]
With $\kappa=\delta\sigma$, both $\mathcal E/\delta$ and its
$\sigma$ derivative are $O(\delta)$ on bounded $\sigma$ intervals.

Subtract~\eqref{pol:eq:completed-energy20} at two successive crossings. The common central arc cancels. The two tails give precisely the endpoint corrections in~\eqref{pol:eq:completed-action-neck} and~\eqref{pol:eq:tail-subtracted-neck}. With $h_j=-\Delta_j>0$ and $(S_j,R_j)=(S,R)(h_j,z_j)$, we obtain
\begin{equation*}
 \Delta_{j+1}-\Delta_j=\frac{\delta}{4-\delta}S_j+R_j\,.
\end{equation*}

At the first crossing, $z_1=\delta\sigma e^{-\alpha t_1}$ and $z_1+|\partial_\sigma z_1|=O(\delta)$. Suppose $h_j\asymp\delta$ and
$|\partial_\sigma h_j|+z_j+|\partial_\sigma z_j|=O(\delta)$. For any return quantity $F$ the chain rule gives
\begin{equation*}
 \partial_\sigma F(h_j,z_j)
 =\frac{\partial_\sigma h_j}{h_j}\,DF(h_j,z_j)
   +(\partial_\sigma z_j)\,\partial_zF(h_j,z_j)\,.
\end{equation*}
The first coefficient is bounded. By~\eqref{pol:eq:neck-action-jets20}--\eqref{pol:eq:neck-cancel-estimate} and the estimates for $z_+$ in the proof of Lemma~\ref{pol:lem:neck20},
\begin{align*}
 |S_j-\mathscr I|+|\partial_\sigma S_j|
    &\leqslant C_j\bigl(\delta+\omega(h_j)\bigr),\\
 |R_j|+|\partial_\sigma R_j|
    &\leqslant C_j\delta\,\omega(h_j),\\
 z_{j+1}+|\partial_\sigma z_{j+1}|
    &\leqslant C_j\bigl(z_jh_j+z_j|\partial_\sigma h_j|
                         +h_j|\partial_\sigma z_j|\bigr)
     =O_j(\delta^2)\,.
\end{align*}
Thus $(\Delta_{j+1}-\Delta_j)/\delta$ tends to $\mathscr I/4=C_*^E$ in $C^1$ as a function of~$\sigma$. In particular $\partial_\sigma\Delta_{j+1}=O_j(\delta)$, which supplies the derivative bound for the next step. Induction gives~\eqref{pol:eq:Delta-asymptotic20} for each fixed $j$.

The final passage requires a different argument. Although $0<h_j\leqslant C\delta$, the ratio $(\partial_\sigma h_j)/h_j$ may now be large. We use only the value of the increment. The field $z_{\mathrm F}$ decreases along the orbit, so $z_j\leqslant z_1=O(\delta)$. Since $\sup_{0<h\leqslant C\delta}\omega(h)\to0$, the value estimates give $S_j=\mathscr I+o(1)$ and $R_j=o(\delta)$ uniformly. Substitution gives~\eqref{pol:eq:tiny-return20}.
\end{proof}

\paragraph{Construction of the full bounded components}

\begin{proof}[Proof of Theorem~\ref{pol:successive-components}]
Choose disjoint small windows
$W_j=(jC_*-\varepsilon,jC_*+\varepsilon)$,
$1\leqslant j\leqslant J+1$, with $D_*\varepsilon<C_*^E/8$.
For $\sigma\in\overline W_j$, all earlier leading displacements
in \eqref{pol:eq:Delta-asymptotic20} are negative and bounded away
from zero after division by $\delta$.  Lemma~\ref{pol:lem:return20}
therefore applies there.  From \eqref{pol:eq:Delta-asymptotic20}, with $C_*=C_*^E/D_*$, one has
\begin{align*}
 \partial_\kappa\Delta_j(\delta,\delta\sigma)
   &=-D_*+\partial_\sigma r_j(\delta,\sigma)<-D_*/2,\\
 \delta^{-1}\Delta_j(\delta,\delta(jC_*\pm\varepsilon))
   &=\mp D_*\varepsilon+r_j(\delta,jC_*\pm\varepsilon).
\end{align*}
For $\delta$ small enough that $\|r_j\|_\infty<D_*\varepsilon/2$, the endpoint signs are opposite.  Thus $\Delta_j$ has exactly one zero $\kappa_j(\delta)$ in the
window $\delta W_j$, and $\kappa_j(\delta)/\delta\to jC_*$.

At that zero the central orbit joins the graph of decaying tails.
The resulting star has a regular centre, positive finite mass and
infinite radius. Its particle number is finite since $n>3$ and
$y\sim M/r$.

To determine the orientation in physical coordinates, fix $n,A_0$.
At a fixed radius $r$ the relations
\[
 z_{\mathrm F}=(4\pi c_n)^{-\alpha/2}r^{-\alpha},\qquad
 y=z_{\mathrm F}w,\qquad m=rz_{\mathrm F}q_{\mathrm F}
\]
show that $z_{\mathrm F}$ is independent of $\kappa$.
Write $g(r,\kappa)$ for the enthalpy-matched mass difference
in~\eqref{pol:eq:matchingg19} with section $L=r$.
Start the local tail at this radius with $q_{\mathrm F}=q_0$.
In the notation of Lemma~\ref{pol:lem:neck20} its total mass is
$M=rz_{\mathrm F}Q$. At fixed $z_{\mathrm F}$ the derivative of the
tail with respect to $q_0$ is $O(e^{-\beta_{\mathrm F}s})$ in elapsed
time $s$, by the differentiated contraction. For $\Phi(w,z)=w^nG_n(zw)$ we have
$\Phi_w=O(q_0^{n-1}e^{-(n-1)\beta_{\mathrm F}s})$ along the tail.
Differentiating the integral for $Q$ gives
\[
 Q_{q_0}=1+O(q_0^{n-1}),\qquad
 Y(r)=\partial_M y_T(r)=\frac{1+\partial_q\chi_\delta}{rQ_{q_0}}>0 .
\]

On the moving section $r=r_{{\rm sec},j}(\kappa)$, factorization of the energy
difference gives
\[
 \Delta_j=-\frac{q_{\mathrm F}+q_{\mathrm F,s}-2\alpha a}{2rz_{\mathrm F}}\,g(r,\kappa).
\]
At the match the central solution and the tail agree at every nearby
radius. Thus $g(r,\kappa_j)=\partial_r g(r,\kappa_j)=0$.
The term $\partial_r g\,r_{{\rm sec},j}^\prime$ therefore vanishes. The derivative of the prefactor also drops out, and
\eqref{pol:eq:gAc19} gives
\[
 \partial_\kappa\Delta_j(\delta,\kappa_j)
 =-\frac{q_{\mathrm F,s}-\alpha a}{rz_{\mathrm F}}\,
   \frac{e^{-\mu_c(r)-\lambda_c(r)}}{Y(r)}\,A_c .
\]
Here $q_{\mathrm F,s}>\alpha a$ by the local graph estimate.
The negative derivative of $\Delta_j$ therefore gives $A_c>0$.
By~\eqref{pol:eq:gAc19} the physical mass difference increases through
zero at every sufficiently large fixed comparison radius.

It remains to exclude other noncompact stars between the zeros. On the closed interval between $W_j$ and $W_{j+1}$ the first $j$ leading displacements divided by $\delta$ are at most $-D_*\varepsilon$, and the next is at least $D_*\varepsilon$. Applying Lemma~\ref{pol:lem:return20} successively gives a finite surface after the $(j+1)$st excursion.

Within $W_j$, a positive $\Delta_j$ gives a finite surface at once. If $\Delta_j<0$, then $0<-\Delta_j<C_*^E\delta/4$ for sufficiently small $\delta$. By~\eqref{pol:eq:tiny-return20} the next displacement satisfies $\Delta_{j+1}>C_*^E\delta/2$, even for parameters arbitrarily close to $\kappa_j$. Finally, Theorem~\ref{mod:critical} places the endpoint of the initial component of~$\mathcal D_k$ in $\delta W_1$. The two sign cases just considered give a finite surface at every other parameter in $\delta W_1$. The endpoint must therefore be~$\kappa_1$. This proves~\eqref{pol:eq:whole-components20}.

For fixed $\delta>0$, the sign of $g$ at a sufficiently large fixed radius changes from negative to positive as $\kappa$ increases through each $\kappa_j$. On the left, Lemma~\ref{pol:finite-edge} gives convergence of mass and particle number to their Kepler values. On the right, Theorem~\ref{pol:halo-edge} gives a diverging halo and hence divergence of the radius, mass and particle number.

By~\eqref{pol:eq:multipulse-locations20} all the listed components and their finite-mass endpoints lie in $\kappa<1/200$ for sufficiently small $\delta$. Their spatial densities are nonincreasing. The radius-independent bound of Theorem~\ref{pol:uniform-sr-gap} therefore gives~\eqref{pol:eq:whole-gap20} on the accessible space, excludes a finite onset on these components and bounds the group there by $\sqrt{40}$.
\end{proof}

\section{The mass up to the first binding maximum}
\label{pol:mass-section}
\index{polytrope!mass along a fixed-a sequence@mass along a fixed-$a$ sequence}

We return to the component~$I_k$ issuing from the Newtonian limit. For~$0<k<3/2$ the mass increases initially and decreases at the first binding maximum. Can the mass have a stationary point before the first binding maximum for~$k\geqslant3/2$? At~$k=3/2$ the first relativistic correction in Proposition~\ref{pol:mass-critical-pn} gives a negative initial slope. To follow the mass all the way to the binding maximum we use the distinction between one constraint and two.

\Needspace{7\baselineskip}
\begin{proposition}[Mass along the fixed-$a$ sequence]\label{pol:mass-slope}
Let~$3/2\leqslant k<7/2$. Fix the amplitude~$A=A_0a^k>0$ in~$f=A(1-E/E_0)_+^k$. If the binding fraction has a first strict local maximum~$\kappa_b$ in~$I_k$, then
\begin{equation*}
 M'(\kappa)<0\qquad (0<\kappa\leqslant\kappa_b)\,.
\end{equation*}
\end{proposition}

\begin{proof}
\emph{Reduction to one constraint.}
Theorem~\ref{mod:poly:thm:component17} gives~$M'(\kappa_b)<0$ and~$Q|_{\mathcal V}\geqslant0$ throughout the stated interval, where~$\mathcal V=\ker DM\cap\ker DN$. Since~$M'$ is continuous, it suffices to exclude a zero. We first show that at any such zero the form would be nonnegative on the larger space~$\ker DM$.

Let~$t=\partial_\kappa f$ at fixed~$(x,v)$ and put~$c=(\log E_0)'$. The cutoff power has a $C^1$ extension by zero for the exponents under consideration. Thus~$DM[t]=M'$ and~$DN[t]=N'$ with no surface terms. The response identities of Sect.~\ref{pol:component-section} give
\begin{equation*}
 Q[t,u]=c\,DM[u]\quad(u\in X),\qquad M'-E_0N'=kMc/2\,.
\end{equation*}
If~$M'=N'=0$, then~$c=0$. The surface data for the fixed-amplitude response are~$m_t(R)=M'$ and~$(\partial_\kappa y)(R)=c+M'/(R-2M)$, the latter derivative taken at fixed radius. Both data would vanish. Uniqueness of the linearized radial equations on each~$[r_0,R]$ with~$r_0>0$ would then give~$\partial_\kappa y(0)=0$ by continuity, whereas~$y(0)=\kappa$.

Consequently, if~$M'=0$, then~$N'\ne0$ and~$t\in\ker DM$. For each~$g\in\ker DM$ we can therefore set
\begin{equation*}
 g_0=g-\frac{DN[g]}{N'}\,t\in\mathcal V,\qquad Q[g_0]=Q[g]\,,
\end{equation*}
since~$Q[t,\ker DM]=0$. We shall obtain a contradiction by constructing a perturbation of negative energy in~$\ker DM$ at each star.

\emph{A pressure estimate.}
Write~$n=k+3/2$, $\sigma=p/\rho$ and~$F(y)=\int_0^y p(z)\,dz$. We need the bound
\begin{equation}\label{pol:mass-pressure}
 (9\Gamma_1-12)p<12\sigma p\leqslant20F(y),\qquad
 \Gamma_1=\frac{(\rho+p)^2}{p\rho_y}\qquad(y>0)\,.
\end{equation}
It follows once we prove that~$p/\rho^{4/3}$ has negative derivative in~$y$. Indeed, since~$p_y=\rho+p$, this sign gives
\begin{equation*}
 \frac{p\rho_y}{\rho^2}>\frac34(1+\sigma),\qquad
 \Gamma_1<\frac43(1+\sigma),\qquad
 \sigma_y=1+\sigma-\frac{p\rho_y}{\rho^2}<\frac{1+\sigma}{4}\,.
\end{equation*}
Thus~$(\sigma p)_y=(\sigma_y+1+\sigma)p\leqslant5p/3$ by~$0<\sigma<1/3$. Integration from the cutoff proves the second inequality in~\eqref{pol:mass-pressure}.

Set~$h=e^y-1$ and use~$\epsv=1+hz$ in the momentum integrals. Then
\begin{align*}
 \rho&=\frac{4\pi A h^n}{(1+h)^k}
 \int_0^1 z^{1/2}(1-z)^k(1+hz)^2(2+hz)^{1/2}\,dz\,,\\
 p&=\frac{4\pi A h^{n+1}}{3(1+h)^k}
 \int_0^1 z^{3/2}(1-z)^k(2+hz)^{3/2}\,dz\,.
\end{align*}
Normalize the two integrands to probability densities and denote the corresponding expectations by~$\mathbb E$ and~$\mathbb E_p$, respectively. Put~$G=z/(2+hz)$ and~$B=z/(1+hz)$. We claim that
\begin{equation}\label{pol:mass-moments}
 \frac{\mathbb E_p G}{\mathbb E G}
 \leqslant\frac{\mathbb E[zG]}{\mathbb E[z]\mathbb E[G]}
 \leqslant\frac{\mathbb E[z^2]}{\mathbb E[z]^2}
 \leqslant\frac53\,.
\end{equation}

To see this, weight the first probability measure by~$z/\mathbb E[z]$ and write~$\mathbb E_1$ for the resulting expectation. Relative to this measure the pressure density is proportional to~$(2+hz)/(1+hz)^2$, which decreases with~$z$. Since~$G$ increases, $\mathbb E_p G\leqslant\mathbb E_1 G$. Since~$G/z$ decreases, $\mathbb E_1 G\leqslant\mathbb E_1[z]\mathbb E_1[G/z]$. These are the first two comparisons. In each case the covariance has the sign of the product of the increments of the two functions, as one sees by integrating that product against two independent copies of the measure.

For the last comparison write the first density as a constant times~$z^{1/2}e^{-V(z)}$, where
\begin{equation*}
 V(z)=-k\log(1-z)-2\log(1+hz)-\tfrac12\log(2+hz)\,.
\end{equation*}
The functions $z^{3/2}e^{-V}$ and $z^{5/2}e^{-V}$ vanish at both endpoints. Their derivatives are~$O((1-z)^{k-1})$ near one. Integrating these derivatives gives $\mathbb E[zV']=3/2$ and \mbox{$\mathbb E[z^2V']=(5/2)\mathbb E[z]$}. Now~$V'$ is increasing. The nonnegative covariance of~$z$ and~$V'$ under the weighted measure gives
\begin{equation*}
 \mathbb E[z^2V']\mathbb E[z]\geqslant\mathbb E[z^2]\mathbb E[zV']\,,
\end{equation*}
which proves~\eqref{pol:mass-moments}.

On bounded intervals of~$h\geqslant0$ both integrands and their first derivatives in~$h$ are bounded by~$Cz^{1/2}(1-z)^k$. Differentiating for~$h>0$ and using~\eqref{pol:mass-moments} and \mbox{$G/B\leqslant(1+h)/(2+h)$}, we obtain, with~$x=n-3\geqslant0$,
\begin{align*}
 \partial_h\log\frac{p}{\rho^{4/3}}
 &=\frac{3h-2x}{6h(1+h)}+\frac32\mathbb E_p G
       -\frac43\mathbb E[2B+G/2]\\
 &\leqslant\frac{3h-2x}{6h(1+h)}
       -\frac{21+5h}{6(2+h)}\mathbb E B\,.
\end{align*}
Both~$B$ and~$\sqrt{2+hz}$ increase with~$z$. Removing the latter factor from the first density and normalizing again gives a lower bound for~$\mathbb E B$. In terms of the first two moments of the beta distribution with parameters~$3/2,k+1$ this reads
\begin{equation*}
 \mathbb E B\geqslant\frac{m_1+hm_2}{1+2hm_1+h^2m_2},\qquad
 m_1=\frac{3}{2(n+1)},\qquad m_2=\frac{15}{4(n+1)(n+2)}\,.
\end{equation*}
Put~$D(h)=4(n+1)(n+2)(1+2hm_1+h^2m_2)$. The last lower bound is~$D'(h)/(2D(h))$. On clearing denominators we obtain
\begin{align*}
 &\tfrac12 h(1+h)(21+5h)D'(h)-(3h-2x)(2+h)D(h)\\
 &\quad=16x(x+4)(x+5)+(8x^3+96x^2+310x+150)h\\
 &\qquad\quad +(12x^2+156x+495)h^2+(24x+270)h^3+30h^4>0\,.
\end{align*}
At~$n=3$ the linear term alone is~$150h>0$. Thus~$\partial_h\log(p/\rho^{4/3})<0$. Since~$dh/dy=1+h$, this proves~\eqref{pol:mass-pressure}.

\emph{A perturbation preserving the mass to first order.}
Fix a star of radius~$R$. A prime on a function of~$r$ denotes its radial derivative. Put
\begin{alignat*}{3}
 \mathcal A&=\rho+p,&\qquad \tau&=r\mu',&\qquad p_0&=4\pi r^2e^{2\lambda}p\,,\\
 W&=r^2e^{3\mu+\lambda},& \alpha&=r(\mu'+\lambda'),& \beta'&=4\pi r^2e^{-\mu-\lambda}\rho_y\,.
\end{alignat*}
The field equations give~$\alpha=4\pi r^2e^{2\lambda}\mathcal A$.
We prescribe the variation of the enclosed mass to vanish at both ends of the matter interval. Set $g=0$ off the occupied set and take
\begin{equation*}
 \phi=4\pi r^3e^\mu\mathcal A,\qquad
 g=q\epsv e^{-\lambda}\frac{\phi'}{\beta'}\quad (0<r<R,\ E<E_0)
\,.
\end{equation*}
Since~$\int q\epsv^2\,dv=e^{-\mu}\rho_y$, we have~$m_g'=\phi'$. Thus~$m_g=\phi$ in matter and~$m_g=0$ in the exterior. In particular~$DM[g]=0$. Differentiating with~$ry'=-\tau$ gives
\begin{equation*}
 \phi'=4\pi r^2 e^\mu(3\mathcal A-\tau\rho_y),\qquad
 \|g\|_X^2=\int_0^R\frac{\phi'^2}{\beta'}\,dr\,.
\end{equation*}
The quotient~$g/q=\epsv e^{2\mu}(3\mathcal A/\rho_y-\tau)$ extends continuously to the centre. The integrand in the norm is~$O(r^2)$ at the centre and~$O(y^{n-1})$ at the surface since~$\mathcal A=O(y^n)$ and~$\rho_y\asymp y^{n-1}$. Thus~$g\in X$. Substitution in~\eqref{fp:quadratic} yields
\begin{align*}
 \frac{Q[g]}{4\pi}
 &=\frac1{4\pi}\int_0^R\left(\frac{\phi'^2}{\beta'}
     -\frac{e^{\mu+3\lambda}(1+2\tau)}{r^2}\phi^2\right)dr\\
 &=\int_0^R W\big[9\Gamma_1 p-6\tau\mathcal A+\tau^2\rho_y
       -(1+2\tau)\alpha\mathcal A\big]\,dr\,.
\end{align*}

The field equations give~$\tau=e^{2\lambda}m/r+p_0$ and
\begin{equation*}
 r\tau'=(\alpha-\tau)(1+2\tau)+2p_0-\alpha\tau,\qquad
 (rW)'=W(3+2\tau+\alpha)\,.
\end{equation*}
Since~$r\mathcal A'=-\tau(\rho_y+\mathcal A)$, integration by parts gives
\begin{equation*}
 \int_0^R W\tau^2\rho_y\,dr
 =\int_0^R W\mathcal A\big[(3+2\tau+\alpha)\tau+r\tau'-\tau^2\big]\,dr\,.
\end{equation*}
The coefficient of~$\mathcal A$ in the energy now reduces to~$-4\tau-\tau^2+2p_0$. Using~$rp'=-\tau\mathcal A$ and~$p_0\mathcal A=\alpha p$, we find
\begin{equation}\label{pol:mass-trial}
 \frac{Q[g]}{4\pi}=\int_0^R W\big[(9\Gamma_1-12-8\tau-2\alpha)p
                         -\tau^2\mathcal A\big]\,dr\,.
\end{equation}
Finally~$r\,dF(y(r))/dr=-\tau p$, so
\begin{equation*}
 \int_0^R W\tau p\,dr=\int_0^R W(3+2\tau+\alpha)F\,dr
 \geqslant3\int_0^R WF\,dr\,.
\end{equation*}
All three integrations by parts have zero boundary terms since~$\tau\mathcal A,p,F$ are bounded at the centre and vanish at the surface. Combining~\eqref{pol:mass-pressure} and~\eqref{pol:mass-trial} gives
\begin{equation*}
 \frac{Q[g]}{4\pi}\leqslant-4\int_0^R WF\,dr<0\,.
\end{equation*}
Thus~$Q$ has a negative direction in~$\ker DM$, which excludes~$dM/d\kappa=0$.
\end{proof}

At~$k=3/2$ Corollary~\ref{mod:poly-ranges} supplies the first binding maximum. Any stationary point of the mass on this component must therefore come later. On the graph with~$N_*=N(\kappa_b,a)$ the mass~$\widehat M=N_*(1-b)$ has a strict minimum at that same star. Throughout~$(0,\kappa_b]$ the perturbation in~\eqref{pol:mass-trial} changes the particle number to first order, since~$Q|_{\mathcal V}\geqslant0$. It is therefore dynamically inaccessible.

\begin{figure}[htbp]
\centering
\begin{tikzpicture}[>=Stealth,font=\small,x=1cm,y=1cm]
 \node[anchor=west] at (0,3.95) {Fixed $a$, \quad $0<k<3/2$};
 \draw[->] (.22,3.02)--(12.85,3.02) node[right] {$\kappa$};
 \draw (.22,2.93)--(.22,3.11) node[above] {$0$};
 \foreach \x/\p/\t in {3.10/{\kappa_M}/{mass maximum},6.72/{\kappa_b}/{binding maximum},10.60/{\kappa_*^{I_k}}/{onset}}{
   \filldraw[linkblue] (\x,3.02) circle(1.65pt);
   \node[above=2pt] at (\x,3.02) {$\p$};
   \node[below=2pt] at (\x,3.02) {\t};
 }
 \draw[->] (4.2,-.78)--(12.85,-.78) node[right] {$k$};
 \foreach \x/\p in {4.2/{0},7.0/{3/2},9.05/{3/2+\varepsilon_1},11.9/{2+\varepsilon_2}}{
   \draw[EVguide,densely dotted] (\x,-.78)--(\x,1.82);
   \draw (\x,-.85)--(\x,-.71);
   \node[below=2pt] at (\x,-.78) {$\p$};
 }
 \foreach \y/\rightend/\p in {1.58/7.0/{\kappa_M<\kappa_b},.83/9.05/{\kappa_*^{I_k}<\infty},.08/11.9/{\kappa_b<\kappa_*^{I_k}}}{
   \node[anchor=east] at (3.88,\y) {$\p$};
   \draw[linkblue,line width=1.3pt] (4.2,\y)--(\rightend,\y);
   \draw[linkblue,fill=white,line width=.8pt] (4.2,\y) circle(2.25pt);
   \fill[linkblue] (\rightend,\y) circle(2.55pt);
 }
 \draw[linkblue,fill=white,line width=.8pt] (7,1.58) circle(2.25pt);
\end{tikzpicture}
\caption{First extrema on the initial polytropic component at fixed~$a$. The upper axis gives the order for~$0<k<3/2$. The lower axis shows the sufficient ranges in Corollary~\ref{mod:poly-ranges}, with open endpoints excluded. The last row guarantees a first binding maximum and the second also gives finite onset. For~$3/2\leqslant k<7/2$ the mass decreases up to the first peak whenever it exists (Proposition~\ref{pol:mass-slope}). Both scales are schematic.}
\label{pol:orders}
\end{figure}
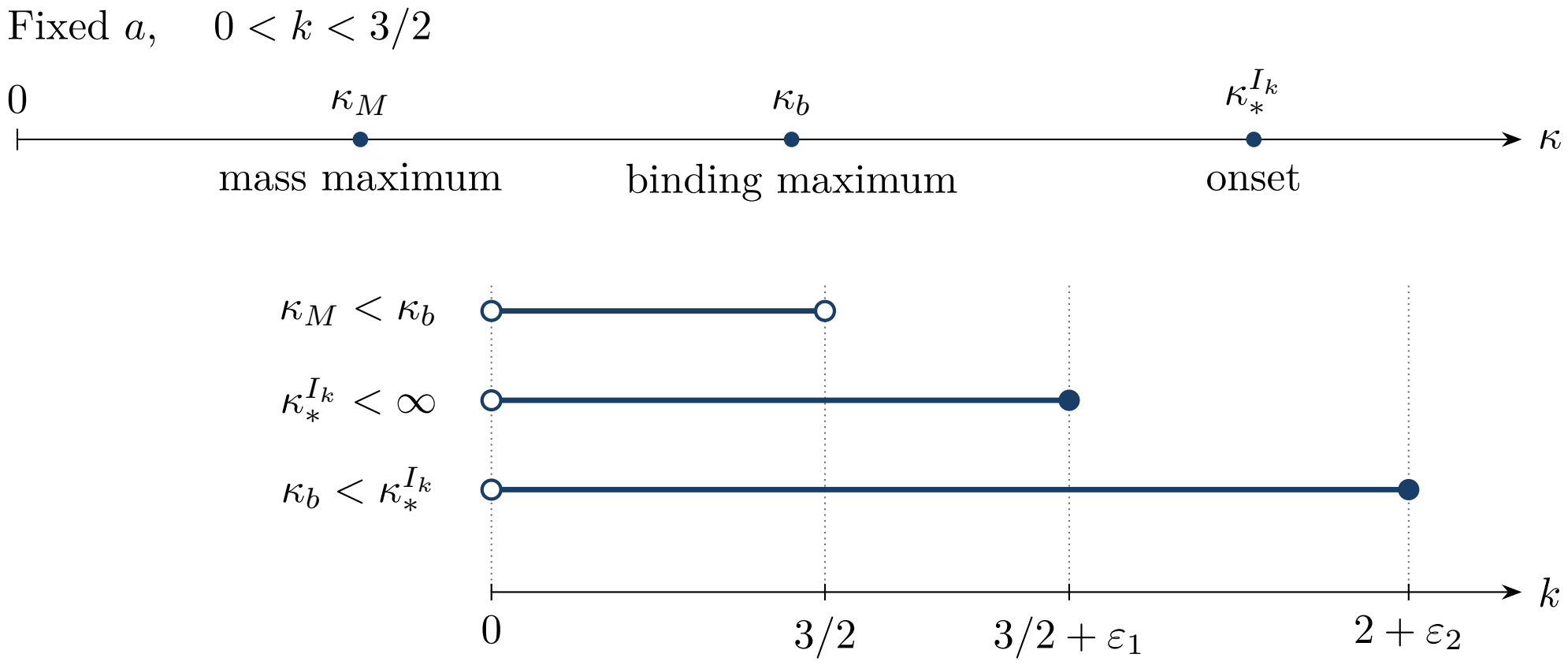

\begin{figure}[htbp]
\centering
\begin{tikzpicture}[x=1cm,y=1cm,font=\small]
 \draw[->,thick] (0,0)--(12.3,0) node[right] {$\kappa$};
 \foreach \x in {1.2,4.5,7.1,10.5}
   \draw (\x,-.08)--(\x,.08);
 \node[align=center,anchor=north] at (1.2,-.15)
 {$0.3325$\\PIC: stable};
 \fill (4.5,0) circle (2pt);
 \node[align=center,anchor=north] at (4.5,-.15)
 {$0.33403218\pm10^{-8}$\\certified peak bracket};
 \draw[fill=white,thick] (7.1,0) circle (3pt);
 \node[align=center,anchor=north] at (7.1,-1.05)
 {$K=0.33408$\\lower bound on onset};
 \draw (7.1,-.1)--(7.1,-1.0);
 \node[align=center,anchor=north] at (10.5,-.15)
 {$0.335$\\PIC: unstable};
 \draw[very thick,blue!65!black] (.2,.65)--(7.1,.65);
 \draw[very thick,blue!65!black,->] (7.1,.65)--(7.7,.65);
 \node[align=center,anchor=south,blue!65!black] at (3.9,.8)
 {proved accessible coercivity through $K$\\
 and a non-effective right neighbourhood};
 \node[align=center,anchor=south] at (10.3,1.7)
 {$\kappa_*>K$\\exact location unknown};
\end{tikzpicture}
\caption{Evidence along the fixed-$a$ King branch with~$a=1$. Horizontal
spacing is schematic. The arrow at $K$ indicates a right neighbourhood of unknown length. Its extent relative to the PIC sample at $0.335$ is undetermined.
The filled point represents the certified peak interval in
Table~\ref{kc:peak-brackets}. The open point is a strict lower bound
for onset. The PIC labels refer to individual nonlinear evolutions. For the sources and sampling procedures see p.~\pageref{king:sample-comparison}.}
\label{king:evidence-axis}
\end{figure}
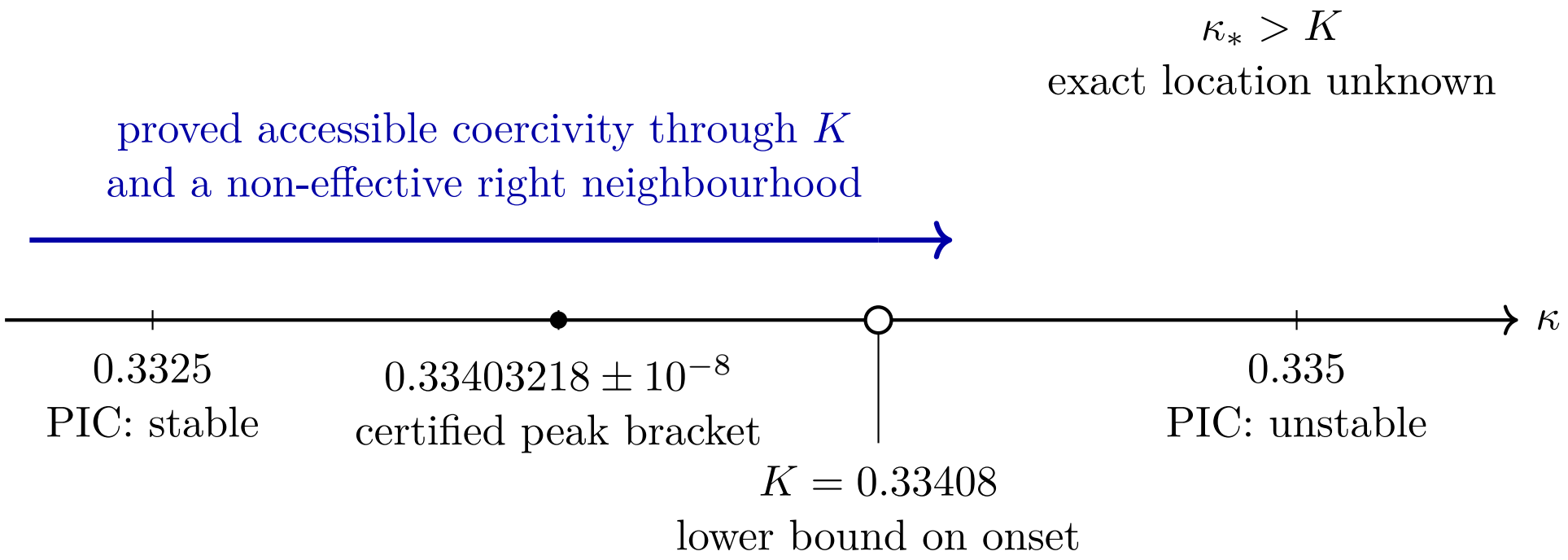

Figure~\ref{pol:orders} compares the conclusions on the initial component. We may decrease $\varepsilon_1$ and $\varepsilon_2$ in Corollary~\ref{mod:poly-ranges} so that $3/2+\varepsilon_1<2<2+\varepsilon_2<7/2$. The proof of a first binding maximum extends farther in $k$ than the proof of finite onset.

\paragraph{Beyond the first mass maximum.}
For $k=5/4$ the preceding ordering concerns the first extrema encountered
from the Newtonian end. Theorem~\ref{act:ordinary-counter} compares
the numbers of growing radial modes at the ends of a short interval
on which the mass decreases strictly. The comparison requires no
continuation of the mode count from the Newtonian end.

\paragraph{From polytropes to the King model.}
For a power law, homogeneity identifies the binding fractions at fixed~$a$ and at fixed particle number. The two-constraint argument therefore applies to the fixed-$a$ sequence. Finite onset still requires an accessible perturbation of negative energy on the same component. For the King model, Chapter~\ref{mod:king} determines the signs of the constrained determinant and the fixed-$a$ binding derivative separately. Near the upper cutoff exponent even the existence of a first binding maximum for polytropes requires proof.

\chapter{King Sequences}
\label{mod:king}

In the King law $f=A_0(e^{a(1-E/E_0)}-1)_+$, the dimensionless parameter~$a$ changes the shape of the energy profile. Along a fixed-$a$ sequence we hold~$A_0$ and~$a$ fixed and vary the central depth. Along a fixed-number graph we adjust~$a$ to keep the particle number fixed. The two derivatives of the binding fraction need not agree, even at a star common to both curves.

For $A_0,a>0$ we follow the fixed-$a$ sequence
\eqref{mod:histking:eq:profile}. Write $U(t)$ for the physical-time
radial group on the occupied energy space $X$ and set
\[
 \kappa_*=\inf\{\kappa>0:Q[g]<0\ \text{for some }g\in H_X\}.
\]
By Theorem~\ref{lin:mode-count} this is the infimum of depths with a
growing radial mode. Theorem~\ref{lift:onset-field} explains what happens at the threshold itself. The star has a static mode and no exponentially growing mode, yet its linearized evolution group is unbounded.

\begin{theorem}[Fixed-$a$ King sequences at every positive value of the King parameter]\label{king:all-shapes}
For every~$A_0,a>0$ the fixed-$a$ sequence~\eqref{mod:histking:eq:profile}
has a first strict local maximum~$\kappa_b$ of~$b$. The derivative~$b_\kappa$
is positive on $0<\kappa<\kappa_b$, and
\begin{equation*}
 b_{\kappa\kappa}(\kappa_b,a)<0,\qquad 0<\kappa_b<\kappa_*<\infty\,.
\end{equation*}
There exist~$\epsilon,\gamma,C>0$ for this sequence such that for~$0<\kappa\leqslant\kappa_b+\epsilon$,
\begin{equation*}
 Q[g]\geqslant\gamma\|g\|_X^2\quad(g\in{\mathcal V}),\qquad
 \sup_{t\in{\mathbb R}}\|U(t)\|_{X\to X}\leqslant C\,.
\end{equation*}
The central redshift relative to infinity~$z_c=e^\kappa/E_0-1$ has positive derivative on the same interval. A growing radial mode exists for every sufficiently large~$\kappa$.
\end{theorem}

The auxiliary gap on $\mathcal V$ may depend on the shape.
Corollary~\ref{kingall:uniform} below gives a uniform lower bound on~$\kappa_*-\kappa_b$ and a common
bound on $X$ by working with $H_X$. Theorem~\ref{mod:king:thm:king-strict-delay-final}
and Corollary~\ref{king:nearby-shape} give the additional information
that $1044/3125$ separates the two depths throughout $|a-1|\leqslant2^{-10}$. Fixing the particle number selects a different tangent on
the equilibrium sheet, as in Table~\ref{king:curve-comparison}.

\begin{table}[H]
\centering
\caption{First binding peaks and radial linear stability for the lowered King law.}
\label{king:curve-comparison}
\small
\begin{tabularx}{\linewidth}{@{}>{\raggedright\arraybackslash}p{.30\linewidth}@{\hspace{1.25em}}>{\raggedright\arraybackslash}X@{}}
\toprule
\textbf{Sequence and data} & \textbf{Conclusion on that sequence}\\
\midrule
Fixed-$a$ sequence,\newline any $a,A_0>0$
  & The first peak is nondegenerate and $\kappa_b(a)<\kappa_*(a)<\infty$.
    The radial group on~$X$ stays bounded up to the peak and
    for a uniform interval in central depth beyond it (Corollary~\ref{kingall:uniform}).\\
\addlinespace[.6em]
Fixed-$a$ sequence,\newline $a=1$, any $A_0>0$
  & The peak and radial onset satisfy
    $\kappa_b^K<1044/3125<\kappa_*^K<\infty$
    (Theorem~\ref{mod:king:thm:king-strict-delay-final}). For the particle-in-cell sample depths see p.~\pageref{king:sample-comparison}.\\
\addlinespace[.6em]
Fixed-$a$ sequence,\newline $|a-1|\leqslant2^{-10}$, any $A_0>0$
  & Corollary~\ref{king:nearby-shape} gives
    $\kappa_b(a)<1044/3125<\kappa_*(a)<\infty$ with~$\kappa_*(a)-\kappa_b(a)$ exceeding
    $4\cdot10^{-5}$ throughout the band.\\
\addlinespace[.6em]
Fixed~$N=N_*$,\newline $A_0N_*^2>C_\Phi$
  & Theorem~\ref{fp:main} gives a first peak and a uniform all-time bound on the accessible group for $0<\kappa\leqslant\kappa_b+\delta$ with some $\delta>0$.\\
\addlinespace[.6em]
Fixed~$N=N_*$,\newline arbitrary~$A_0,N_*>0$
  & The weak-field graph with~$a\to0$ exists and is locally unique (Proposition~\ref{mod:gen:prop:king-arbitrary-local}). It remains open in general whether this graph continues through a finite first peak and beyond it with regular compact stars and~$N_a<0$ (Conjecture~\ref{fp:king-conjecture}). Given that continuation, Corollary~\ref{mod:king-conditional} yields a uniform bound through~$\kappa_b+\delta$ for some~$\delta>0$ depending on the pair.\\
\bottomrule
\end{tabularx}
\end{table}

\section{The King law and its historical parameterizations}
\index{King law!historical parameters}

The classical relativistic King law can be written
\begin{equation}\label{mod:histking:eq:profile}
 f=A_0(e^{a\eta}-1)\mathbf1_{\{\eta>0\}},\qquad
 \eta=1-E/E_0,\qquad A_0,a>0\,.
\end{equation}
Here $E=e^\mu\epsilon_v$, $E_0$ is the cutoff energy, and
$\kappa=(\log E_0-\mu)(0)$. To specify a sequence we must choose a curve on the equilibrium sheet. Fixing $A_0$ in~\eqref{mod:histking:eq:profile} leaves the two parameters $(\kappa,a)$. Prescribing $N_*>0$ restricts the equilibria to the level set $N=N_*$. Conservation of particle number for perturbations of an individual equilibrium leaves the choice of sequence open.

\paragraph{Temperature and amplitude conventions.} We compare the conventions in units with $G=m_0=c=k_B=1$, with $m_0$ the particle rest mass and $k_B$ Boltzmann's constant. Let $\epsilon_{\rm kin}=\sqrt{1+|v|^2}-1$ be the local kinetic energy. The local cutoff and temperature parameter are
\begin{alignat}{2}\label{mod:histking:eq:local}
\epsilon_c(r)&=e^{y(r)}-1,\qquad&
T_{\mathrm{loc}}(r)&=\frac{e^{y(r)}}{a},\\
T_\infty&=\frac{E_0}{a},\qquad&
W(r)&=\frac{\epsilon_c(r)}{T_{\mathrm{loc}}(r)}=a(1-e^{-y(r)})\,,
\end{alignat}
where $y=\log E_0-\mu$. Thus $a\eta=(\epsilon_c-\epsilon_{\rm kin})/T_{\mathrm{loc}}$ and $T_{\mathrm{loc}}e^\mu=T_\infty$. Writing $\beta_R=T_{\mathrm{loc}}(R)$ and $W_c=W(0)$ gives
\begin{equation}\label{mod:histking:eq:dictionary}
\beta_R=\frac{1}{a},\qquad W_c=a(1-e^{-\kappa}),\qquad
a=\frac{1}{\beta_R},\qquad \kappa=-\log(1-\beta_RW_c).
\end{equation}
This is a one-to-one change of coordinates between $\kappa,a>0$ and $\beta_R>0$, $0<\beta_RW_c<1$. In particular $\beta_R$ is the surface temperature parameter, and $a/E_0$ is the inverse temperature parameter at infinity. The central redshift relative to infinity is $z_c=e^\kappa/E_0-1$; $e^\kappa-1$ measures the redshift relative to the surface.

Different conventions also attach the word amplitude to different coefficients. On the occupied set,
\begin{equation}\label{mod:histking:eq:amplitude}
f=C e^{-E/T_\infty}-D
\quad\Longleftrightarrow\quad
D=A_0,\quad C=A_0e^a.
\end{equation}
Consequently, fixing $C$ would give $A_0=Ce^{-a}$, a different restriction. Moreover, the rest mass is $M_0=N$ in our units, while the ADM mass is $M$. Thus fixing the particle number amounts to fixing the rest mass.

In Newtonian stellar dynamics King used a lowered isothermal distribution, with a subtraction at the escape energy that makes the distribution vanish there~\cite{King1966}. The energy entering the relativistic law above is measured with the static lapse normalized at infinity.

\paragraph{Classical relativistic sequences.} The smooth distribution of Merafina and Ruffini~\cite[eqs. (2), (34)--(40)]{MR1989} is exactly the classical relativistic King distribution used here. In their notation $\theta=\mu_{\rm chem}/(k_BT_{\mathrm{loc}})$ and $W=\theta-\theta_R$, where $\theta_R=\theta(R)$ and $\mu_{\rm chem}$ is the chemical potential with the rest energy subtracted. For unit particle mass, matching the momentum measure gives
\begin{equation}\label{mod:histking:eq:MR}
A_0=\frac{g}{h_{\rm P}^3}e^{\theta_R},\qquad
\beta_{\rm MR}=\beta_R=1/a,\qquad W_{0,\rm MR}=W_c,
\end{equation}
where $g$ is the statistical multiplicity and $h_{\rm P}$ is Planck's constant. Their local normalization $A$ in eq. (6) differs from $A_0$. The King coefficient in their Sect. 8, eqs. (113)--(119), satisfies $K_{\rm King}=A_0e^{W_c}$ in our units. Their principal relativistic sequences fix particle mass, $\theta_R$, and $\beta_{\rm MR}$, giving branches with $A_0$ and $a$ fixed. Their Newtonian fixed-mass plots in Figs. 8--9 instead allow $A_0$ to vary. The present curve lies on their fixed-$\theta_R$ sheet and follows
\begin{equation}\label{mod:histking:eq:level}
N\!\left(-\log(1-\beta_R W_c),\frac{1}{\beta_R}\right)=N_*,
\end{equation}
allowing both $\beta_R$ and $W_c$ to vary. One of their tabulated stars gives a direct comparison at fixed shape. At $\beta_R=1$, $W_{0,\rm MR}=0.1$ gives $a=1$ and $\kappa=-\log(0.9)\simeq0.10536$. Table~1 labels it U under their radial adiabatic criterion for a collisional system~\cite[Sect.~7, pp.~13--15 and Table~1]{MR1989}. For the same star, Theorem~\ref{mod:king:thm:king-strict-delay-final} gives an all-time bound on the linearized collisionless evolution of every dynamically accessible radial perturbation. The two criteria concern different classes of perturbations.
Katz fixed both the amplitude of the lowered exponential and the total mass along a Newtonian equilibrium sequence~\cite[Sect.~2.3]{Katz1980}. For identical particles of unit rest mass that constraint fixes their number. The relativistic ADM mass can vary at fixed particle number, and its variation there is exactly what the fractional binding energy measures. Ipser's constrained variational sequences also require specifying the functional common to the sequence~\cite[Sects.~V--VI]{Ipser80}.

The linear and quadratic Taylor coefficients distinguish a change of shape from a change of amplitude. If
$e^{a\eta}-1=C(e^{\widetilde a\eta}-1)$ on an occupied interval, the first
two derivatives at $\eta=0$ give $a=C\widetilde a$ and
$a^2=C\widetilde a^2$. Positivity then forces $a=\widetilde a$ and $C=1$.
Thus varying $a$ along $N=N_*$ changes the microscopic shape even though
the distribution still vanishes at the cutoff for every member of the sequence.

\paragraph{What a turning point measures.}
The earlier relativistic models differed in how they imposed the energy cutoff. In the isothermal clusters of Katz, Horwitz, and Klapisch the occupied distribution is proportional to \(e^{-E/T_\infty}\) up to the escape energy. A thermodynamic condition ties that energy to the chemical potential measured at infinity. The resulting tests are necessary conditions for an entropy maximum. For the lowered law~\eqref{mod:histking:eq:profile} the subtraction makes the occupied-side trace zero. This distinction matters to the first variation because moving a boundary with positive trace contributes a surface term~\cite[pp.~307--311, especially eq.~(28)]{KatzHorwitzKlapisch1975}. Along these fixed-number sequences with a nonzero trace at the cutoff, Horwitz and Katz's entropy calculation excluded the high-redshift region left open by the earlier necessary conditions~\cite[pp.~312--313]{HorwitzKatz1978}. Chapter~\ref{fp:chapter} compares their diagnostic with the fixed-number radial theorem. Merafina and Ruffini subsequently calculated equilibrium sequences for both cutoff prescriptions. They compared equilibrium structures for prescribed surface temperatures. Their note added in proof distinguishes these calculations from a stability analysis~\cite[eqs.~(6)--(7), Sect.~4 and p.~421]{MR1990}.

Even with the cutoff prescription fixed, different paths through the same equilibria can give different turning points. The three approximate adiabatic sequences of Bisnovatyi-Kogan et al. illustrate this dependence (Table~\ref{hist:family-table})~\cite[pp.~187--189]{BMRV1993}. Merafina and Ruffini later matched six numerical cluster models to truncated Boltzmann models by requiring equality of the central redshift and fractional binding energy. Their Table~1 gives close but distinct values of the central cutoff parameter, and Fig.~1 shows the difference between the underlying energy distributions~\cite[p.~L90]{MR1995}. Bisnovatyi-Kogan and Merafina later plotted binding against central density at fixed \(T_\infty\) for a thermodynamic test, and at fixed central cutoff parameter for their approximate dynamical test. The tangent to the equilibrium surface is different in the two plots~\cite[Sects.~4--5, Figs.~4--5]{BisnovatyiKoganMerafina2006}.

\paragraph{A fixed-number precedent.}
Arg\"uelles, D\'iaz, Krut, and Yunis held the global proper particle number \(N\) and the difference \(W_0-\theta_0\) fixed along sequences of tidally truncated fermion haloes. Here \(W_0\) is their central cutoff in thermal units and \(\theta_0\) their central degeneracy parameter. The tidal radius varies along the sequence~\cite[eqs.~(1), (12), (18) and Sect.~3.2, especially footnote~10]{ADKY2021}. To compare their prescription with~\eqref{mod:histking:eq:level}, put \(\chi=e^{W_0-\theta_0}\) and \(s=(\epsilon_c-\epsilon_{\rm kin})/T_{\rm loc}=a\eta\). With a fixed phase-density scale \(f_{\max}\), their distribution on \(s>0\) becomes
\[
 f=\frac{f_{\max}}{\chi}\,\frac{e^s-1}{1+\chi^{-1}e^s}.
\]
Thus both the amplitude and the particle number are fixed along this sequence for the fermionic law. The classical King factor \(e^s-1\) is recovered to leading order when \(\chi^{-1}e^s\) is small throughout the occupied region. The maximum of the correction in the denominator is \(e^{\theta_0}\), so the correction can remain appreciable at a degenerate centre even for large \(\chi\). The authors used the caloric curve to study thermodynamic stability. Theorem~\ref{fp:main} concerns the collisionless evolution of dynamically accessible radial perturbations. The proof bounds their quadratic energy from below along the fixed-number graph.

\Needspace{7\baselineskip}
\subsection{A moving cutoff energy in an isothermal cluster}\label{ip:edge}
\index{Ipser's criterion!moving cutoff energy}\index{isothermal cluster!boundary trace}
Ipser's isothermal example exhibits a boundary condition that becomes automatic for the lowered King law. Work with a single rest mass and measure phase density relative to a fixed reference value $f_{\rm ref}>0$. For a cutoff with nonzero trace from the occupied side, let
\begin{equation*}
 F(E)=f_{\rm ref}\,e^{\alpha-\beta E},\qquad
 u_c=F(E_c)>0 .
\end{equation*}
The distribution equals zero outside $E<E_c$. Its occupied-side value $u_c$ is prescribed on the sequence. The coefficients $\alpha$, $\beta$ and the cutoff energy $E_c$ can therefore vary only subject to $\alpha-\beta E_c=\log(u_c/f_{\rm ref})$. This is the one-species form of Ipser's example~\cite[pp.~1103, 1106, eqs.~(44)--(47)]{Ipser80}.

In the occupied region, Sect.~\ref{ip:variational} gives $w'(u)=\beta E(u)-\alpha=-\log(u/f_{\rm ref})$. What fixes the integration constant? In local coordinates on phase space write a displaced cutoff as $s_t=0$, with positive $s_t$ inside and nonvanishing phase gradient on the surface considered. For a smooth test displacement,
\begin{equation*}
 \left.\frac{d}{dt}\big(U_t\mathbf1_{\{s_t>0\}}\big)\right|_{t=0}
 =\dot U\mathbf1_{\{s_0>0\}}+U_0\,\dot s\,\delta(s_0)
\end{equation*}
in distributions. Thus an interface displacement carries $u_c$ in the particle term and $w(u_c)$ in the functional term. The effective mass and number multipliers in the stationary first variation are $\beta E$ and $\alpha$. In canonical variables the surface contribution to the variation of $W-\beta M+\alpha N$ is
\[
 \int\big[w(u_c)-(\beta E_c-\alpha)u_c\big]\,\dot s\,\delta(s_0)\,d\Gamma_{\rm c}.
\]
Stationarity for local displacements of this interface gives $w(u_c)=(\beta E_c-\alpha)u_c$. Integrating from $u_c$ now gives
\begin{equation*}
 w(u)=-u\log(u/f_{\rm ref})+u-u_c,\qquad u\geqslant u_c ,
\end{equation*}
with zero density for the functional in the vacuum. The constant $-u_c$ contributes over an occupied region whose phase volume can change. Dropping it would change that surface variation. For the lowered King law the occupied trace and $w(0)$ both vanish. The support can still move, while the jump contributions in this first variation are zero.

This distinction bears on the interpretation of the historical stability plots. In Section~VI(a) Ipser explained why a single rescaling of his earlier isothermal tables, computed at a fixed cutoff coefficient, cannot produce a sequence with both $u_c$ and the mass spectrum fixed. In Sections~VI(b,c) he discussed whether thermodynamic and collisionless instability might set in together in highly concentrated, nearly Newtonian clusters. The entropy comparison and the restriction to phase-preserving perturbations concern different classes of neighbouring states. The peak calculation for the lowered law in Theorem~\ref{fp:main} controls the latter class on a specified number curve. The hard cutoff and its moving interface pose a separate dynamical problem~\mbox{\cite[pp.~1108--1110]{Ipser80}}.

\section{Local existence at any prescribed particle number}
\index{King law!fixed number}

Theorem~\ref{fp:main} uses the smallness of~$(A_0N_*^2)^{-1}$ to reach a binding maximum. Near the diffuse endpoint this factor enters the number equation multiplied by~$\sqrt\kappa$. We can therefore start the curve for any prescribed positive amplitude and particle number by taking the central depth sufficiently small.

\begin{proposition}[A local fixed-number King curve for arbitrary data]
\label{mod:gen:prop:king-arbitrary-local}
Fix any $A_0,N_*>0$ and set $\varepsilon=(A_0N_*^2)^{-1}$.
For the two-parameter family of King equilibria
\begin{equation}
 f_{\kappa,a}=A_0(e^{a\eta_{\kappa,a}}-1)_+,
\end{equation}
there are $\kappa_{\rm loc},\gamma_{\rm loc}>0$, depending on the prescribed pair, and a unique
local branch at fixed particle number with $a(\kappa)\to0$ as $\kappa\downarrow0$.
Its backgrounds are regular compact stars, $N=N_*$ and $N_a<0$.
The function $a$ is real analytic for $0<\kappa\leqslant\kappa_{\rm loc}$
and $C^1$ in $s=\sqrt\kappa$ at zero, with
\begin{equation}
 a(\kappa)\sim\varepsilon V_{00}^2\sqrt\kappa,
 \qquad
 \sqrt\kappa\,a'(\kappa)\longrightarrow
       \tfrac{1}{2}\varepsilon V_{00}^2.
\end{equation}
After shrinking $\kappa_{\rm loc}$ if necessary,
\begin{equation}
 \widehat b'(\kappa)>0,\qquad
 Q_\kappa[g]\geqslant\gamma_{\rm loc}\|g\|_{X_\kappa}^2
 \quad
 (0<\kappa\leqslant\kappa_{\rm loc},\ g\in V_\kappa).
\end{equation}
The same bound holds on $H_\kappa$, where the spherical linearized group has norm at most $\gamma_{\rm loc}^{-1/2}$ for all real times, uniformly on this local interval.
\end{proposition}
\begin{proof}
Use $\Psi_a(\eta)=(e^{a\eta}-1)/a$, with $\Psi_0(\eta)=\eta$.
The actual background is the amplitude scaling of the normalized
background by $\zeta=A_0a$, so
\begin{equation}
 N=(A_0a)^{-1/2}\mathcal N(\kappa,a),
 \qquad
 \mathcal N(\kappa,a)=\kappa^{1/4}V_0(\kappa,a).
\end{equation}
Thus $N=N_*$ is exactly
\begin{equation}
 a=\varepsilon sV_0(s^2,a)^2,\qquad s=\sqrt\kappa.
\end{equation}
Fix $\varepsilon$, without assuming it small. Choose a sufficiently
small fixed shape interval $[0,a_0]$ on which
Proposition~\ref{weak:observables} applies. Take $B=\sup V_0^2$ and $D=\sup|\partial_a(V_0^2)|$ on the resulting compact weak-field rectangle. Write $T_s(a)=\varepsilon s V_0(s^2,a)^2$ and choose $s_{\rm loc}>0$ within this rectangle with $\varepsilon s_{\rm loc} B\leqslant a_0/2$ and $\varepsilon s_{\rm loc}D\leqslant1/2$. For $0\leqslant s\leqslant s_{\rm loc}$ and $a,a_1,a_2\in[0,a_0]$,
\[
 0\leqslant T_s(a)\leqslant a_0/2,\qquad
 |T_s(a_1)-T_s(a_2)|
 \leqslant\varepsilon s\int_{\min(a_1,a_2)}^{\max(a_1,a_2)}
          |\partial_a(V_0^2)(s^2,u)|\,du
 \leqslant\tfrac{1}{2} |a_1-a_2|.
\]
It has a unique fixed point, positive for $s>0$.
Every local branch at fixed particle number with $a\to0$ eventually lies in this rectangle,
which proves germ uniqueness.

To differentiate the fixed point at the weak-field end, set
\begin{equation}
 F(s,a)=a-\varepsilon sV_0(s^2,a)^2.
\end{equation}
Then $F_a(0,0)=1$. Extend $V_0(s^2,a)$ across $a=0$ by $2V_0(s^2,0)-V_0(s^2,-a)$ for $a<0$. This extension is $C^1$, so the implicit function theorem~\cite[Theorem~9.28]{RudinPMA} gives $a_s(0)=\varepsilon V_{00}^2$.
Positive-parameter analyticity follows from the analytic
implicit-function theorem applied to
$a-\varepsilon\mathcal N(\kappa,a)^2$.
On the fixed-number curve,
\begin{equation}
 \frac{N_a}{N}
 =-\frac{1}{2a}+\frac{\partial_a V_0}{V_0}
 =-\frac{F_a(s,a)}{2a}<0.
\end{equation}
The derivative asymptotic follows from
$a'(\kappa)=a_s(\sqrt\kappa)/(2\sqrt\kappa)$.

Amplitude scaling leaves the fractional binding energy unchanged, so
$\widehat b=\kappa W_0(\kappa,a(\kappa))$. Write $W_{00}=W_0(0,0)>0$. Hence
\begin{equation}
 \widehat b'
 =W_0+\kappa\partial_\kappa W_0
       +\kappa\partial_aW_0\,a'
 \longrightarrow W_{00}>0.
\end{equation}
Finally, shrink $\kappa_{\rm loc}=s_{\rm loc}^2$ below the uniform
weak-field threshold of Theorem~\ref{weak:seed}.
The amplitude scaling in Sect.~\ref{weak:normalize} multiplies both
$Q$ and the squared kinetic norm by $\zeta^{-1/2}$ and takes $V$ onto the actual constraint space. Thus for each nonzero $g$ in the normalized constraint space,
\[
 \frac{Q^\zeta[T_\zeta g]}{\|T_\zeta g\|_{X^\zeta}^2}
  =\frac{\zeta^{-1/2}Q[g]}{\zeta^{-1/2}\|g\|_X^2}\geqslant\gamma_{\rm loc}.
\]
The common lower bound survives as $\zeta=A_0a(\kappa)\downarrow0$.
The inclusion $H_\kappa\subset V_\kappa$ and energy conservation in Proposition~\ref{lin:closed-group} give the claimed group bound.
\end{proof}

\section{Regularity of the King family and instability at high redshift}
\label{king:regular-sheet-section}

We first show that the equilibria covered by the interval estimates and the unstable stars at high redshift belong to the same branch. We also establish joint regularity as the
shape varies, so that the comparison extends to nearby shapes.

\begin{proposition}[The two-parameter family of regular King equilibria]\label{king:regular-sheet}
For every fixed $A_0>0$, every $(\kappa,a)\in(0,\infty)^2$ gives a unique
regular King star of finite radius with $\mu(\infty)=0$. Its surface is transverse.
The observables $R,M,N,E_0,b$ are jointly real analytic on this open quadrant.
In particular each positive half-axis at fixed~$a$ gives a connected branch of finite-radius equilibria, and every compact parameter rectangle has locally common bounded
phase support.
\end{proposition}
\begin{proof}
Write $h=e^y-1$ and $\mathcal E(z)=(e^z-1)/z$, with its entire extension
at zero. Substitution $\epsilon=1+ht$ in the momentum integrals gives
\begin{align*}
 \rho&=\frac{4\pi A_0a h^{5/2}}{1+h}
 \int_0^1(1-t)t^{1/2}(1+ht)^2(2+ht)^{1/2}
 \mathcal E\!\left(\frac{ah(1-t)}{1+h}\right)dt,\\
 \nu&=\frac{4\pi A_0a h^{5/2}}{1+h}
 \int_0^1(1-t)t^{1/2}(1+ht)(2+ht)^{1/2}
 \mathcal E\!\left(\frac{ah(1-t)}{1+h}\right)dt,\\
 p&=\frac{4\pi A_0a h^{7/2}}{3(1+h)}
 \int_0^1(1-t)t^{3/2}(2+ht)^{3/2}
 \mathcal E\!\left(\frac{ah(1-t)}{1+h}\right)dt.
\end{align*}
Thus, with $c_\rho(a)=16\pi A_0a\sqrt2/15$,
\[
 \rho=c_\rho y^{5/2}(1+O(y)),\quad
 \nu=c_\rho y^{5/2}(1+O(y)),\quad
 p=\tfrac{2}{7} c_\rho y^{7/2}(1+O(y)).
\]
The factors after the powers are analytic in $(y,a)$ near the edge, with
locally uniform derivatives. The physical positive-part extensions are
$C^2$, not analytic through vacuum.

For central existence eliminate $m$ by
$m[Y](r)=4\pi\int_0^r s^2\rho(Y(s),a)ds$ and solve
\[
 Y(r)=\kappa-\int_0^r
 \frac{m[Y](s)+4\pi s^3p(Y(s),a)}{s^2(1-2m[Y](s)/s)}\,ds.
\]
On a small ball about $Y=\kappa$, the mass and its Lipschitz difference
are $O(r^3)$, and this map has Lipschitz constant $Cr_0^2<1$.
It gives the unique regular central solution and its parameter derivatives.
In matter, $\rho_y>0$, $p_y=\rho+p$ and $y'<0$, hence
$4\pi r^3\rho\leqslant3m$. The Einstein equations imply
\[
 \lambda'\leqslant2\mu'=-2y',\qquad
 0\leqslant\lambda\leqslant2(\kappa-y),\qquad 1-2m/r\geqslant e^{-4\kappa}.
\]
No horizon or finite-radius breakdown can therefore occur while $y>0$.

For completeness the edge power already forces a finite surface. If $y$
stayed positive for all $r$, its decreasing limit would be zero: a positive
limit makes $m\geqslant c r^3$ and $-y'\geqslant c r$ for large $r$.
Once $y$ is small, $\rho(y)\geqslant c y^{5/2}$ and radial monotonicity give
$m(r)\geqslant c r^3y(r)^{5/2}$. Thus
$-y'\geqslant c r y^{5/2}$, and integration yields $y(r)\leqslant C r^{-4/3}$.
On the other hand $m(r)\geqslant m(r_0)>0$ for $r\geqslant r_0$, and
$y(r)=\int_r^\infty(-y'(s))ds\geqslant m(r_0)/r$, a contradiction.
See also~\mbox{\cite[Theorem 4.1]{RammingRein2013}} for simple cutoffs. At the first zero,
\[
 y'(R)=-\frac{M}{R(R-2M)}<0,
 \qquad E_0=\sqrt{1-2M/R}.
\]
The $C^2$ physical extension and this transversality first give joint
$C^2$ dependence, including the surface and the integral for the total particle number.

To obtain analyticity, use the central integral map on a small complex
neighbourhood of each strictly positive $(\kappa,a)$; its moment integrands
are holomorphic with integrable beta majorants, and its Picard iterates
converge uniformly. Continue analytically to a fixed transverse section
$y=y_*>0$. On the remaining shell take the real variable $y\in[0,y_*]$
as independent variable and solve
\begin{align*}
 \frac{dr}{dy}&=-\frac{r(r-2m)}{m+4\pi r^3p(y,a)},\\
 \frac{dm}{dy}&=4\pi r^2\rho(y,a)\frac{dr}{dy},\\
 \frac{dN_r}{dy}&=4\pi r^2(1-2m/r)^{-1/2}\nu(y,a)\frac{dr}{dy}.
\end{align*}
Here $r,m,r-2m$ stay uniformly positive. The right side is continuous in
real $y$ through zero and holomorphic in its dependent variables and $a$
on a common complex tube. Uniform Picard iteration gives analytic endpoint values by the argument in Sect.~\ref{app:sec:moments}. No fractional physical power has been analytically continued across
vacuum. Covering any compact parameter rectangle by these neighbourhoods
proves the assertions about the sheet and its observables.
\end{proof}

\begin{lemma}[Instability at large central depth on each branch at fixed King parameter]
\label{king:same-branch-negative}
For each fixed $a,A_0>0$, there is a finite $\kappa_{\rm h}(a,A_0)$ such
that for every $\kappa>\kappa_{\rm h}(a,A_0)$ the form $Q_{\kappa,a}$ is negative on some dynamically accessible radial perturbation. These stars belong to the branch
of Proposition~\ref{king:regular-sheet}.
\end{lemma}
\begin{proof}
For fixed $a$, $\Phi_a(\eta)=A_0(e^{a\eta}-1)$ has a simple zero,
$\Phi_a(\eta)=A_0a\eta+O(\eta^2)$, is $C^1$ from the right at zero,
$C^2$ inside, and has positive derivative. It meets $(\Phi1)$--$(\Phi2)$
of the corrected text~\cite{HLRcorrected} with exponent $1$.
Theorem~4.3 there supplies an odd spherically symmetric generating function~$h$ whose perturbation has negative energy for all sufficiently large $\kappa$.
Write~$B=q^{-1}\mathcal B q$ on~$Y$. On each fixed compact star the~$C^2$ generating function~$h$ and~$T_Yh$ are bounded and~$\iint_\Omega qe^\lambda\,dx\,dv<\infty$. Hence~$h\in D(T_Y)=D(B)$ by~\eqref{lin:domain}. Oddness gives~$p_{qh}=0$, with~$j_{qh}=\int qhw\,dv$. In the notation of~\eqref{lin:corrected}, their equations~(4.5) and~(4.6) give
\begin{align*}
 \delta\lambda_h&=-4\pi r e^{\mu+\lambda}j_{qh}\,,\\
 f_h&=-q e^{-\lambda}\{h,E\}
     +4\pi r q e^{2\mu+\lambda}\frac{w^2}{\epsv}j_{qh}
     =\mathcal B(qh)=qBh\,.
\end{align*}
By~\eqref{lin:flux}, $\delta\lambda_h=e^{2\lambda}m_{f_h}/r$ and this variation vanishes in the exterior. Thus the form in their~(4.7) equals~$Q[f_h]$ by~\eqref{var:energy-form}, and~$f_h\in H_X$ has negative energy. The mode count of
Theorem~\ref{lin:mode-count} applies. Proposition~\ref{king:regular-sheet}
prevents a component change before reaching these stars.

One can also apply the annulus argument in the proof of
Theorem~\ref{pol:high-redshift} directly. Replace $A_0\eta^k$ by
$\Phi_a(\eta)$ in the moment integrals. Boundedness on $[0,1]$ gives
\eqref{pol:high:ultramoments17} with leading coefficient
$4\pi\int_0^1\Phi_a(\eta)(1-\eta)^3\,d\eta>0$. The simple zero at the
cutoff gives the low-pressure exponent $n=5/2$ and hence
\eqref{pol:high:eosbound17}. On the annulus we use
\[
 \int q\,dv\leqslant 4\pi e^{-\mu+2y}
       \int_0^1\Phi_a'(\eta)(1-\eta)^2\,d\eta .
\]
The integral on the right is finite for each fixed $a$. The radiation comparison and cutoff estimates give the same negative direction for large $\kappa$.
\end{proof}

The high-redshift threshold may depend on $a$. At fixed shape, a change of amplitude gives an exact similarity. For $\zeta>0$ we have
\[
 f^\zeta(r,v)=\zeta f(\sqrt\zeta r,v),\qquad
 (M^\zeta,N^\zeta,R^\zeta)=\zeta^{-1/2}(M,N,R).
\]
For $T_\zeta g=\zeta g(\sqrt\zeta r,v)$ one has
$Q^\zeta[T_\zeta g]=\zeta^{-1/2}Q[g]$ and
$\|T_\zeta g\|_{X^\zeta}^2=\zeta^{-1/2}\|g\|_X^2$.
The corrected generators satisfy
$\mathcal B^\zeta T_\zeta=\sqrt\zeta T_\zeta\mathcal B$,
including their transported domains. Thus $T_\zeta H_X=H_X^\zeta$;
physical growth rates are multiplied by $\sqrt\zeta$, and signs and onset
parameters in $\kappa$ are preserved. In particular
$\mathcal J^\zeta=\zeta^{-1}\mathcal J$ and $b_\kappa^\zeta=b_\kappa$.

\section{The King family and the Jacobian of mass and particle number}
\index{King law!fixed shape}

Fix $A_0$ and now hold $a$ constant as $\kappa$ varies. Use $X$ and $Q$ of~\eqref{fp:space}--\eqref{fp:quadratic}, $\mathcal V=\ker DM\cap\ker DN$ and the corresponding accessible space $H_X$ in $X$. In the representation $g=qu$ write $H$ for its inverse image in $Y=L^2_{\rm sph}(\Omega,qe^\lambda dx\,dv)$, as in Chapter~\ref{mod:polytropes}. Write~$D=N-M$ for the total binding energy in our units and put
\begin{equation}\label{kingall:det}
 \mathcal J=M_\kappa N_a-M_aN_\kappa
            =M_\kappa D_a-M_aD_\kappa
            =N(N_\kappa b_a-N_a b_\kappa).
\end{equation}
All four partial derivatives are taken in the two-parameter family at fixed amplitude~$A_0$. In particular, when evaluating $\mathcal J$ at $a=1$ one still needs the $a$ response. Since $q=(A_0 a/E_0)e^{a\eta}$, one has $f/q=(E_0/a)(1-e^{-a\eta})$. For a pure power the response to a logarithmic change in amplitude was affine in the energy. The King law lacks this property.

Write $t=\partial_\kappa f$, $t_a=\partial_a f$, $c=(\log E_0)_\kappa$ and $d=(\log E_0)_a$. They satisfy
\[
 Q[t,h]=c\,DM[h],\qquad
 Q[t_a,h]=(d-1/a)DM[h]+(E_0/a)DN[h].
\]
Proposition~\ref{resp:complete} identifies their span with the solutions of $Q[g,\cdot]\in\operatorname{span}(DM,DN)$. It applies at each regular compact King star with finite $a>0$ because the exponential moments and the regular central responses have the required derivatives. A nonzero element in the radical on $\mathcal V$ consequently exists precisely when the mass and number differentials of $t,t_a$ are linearly dependent, equivalently when $\mathcal J=0$.

At a stationary point of~$b$ along the fixed-$a$ sequence we have~$M_\kappa=(M/N)N_\kappa$. Thus the mass and particle number have the same fractional variation. By~\eqref{kingall:det}, $\mathcal J=N N_\kappa b_a$ there. We shall prove that this product is strictly positive at the first peak, so the tangent changes both mass and particle number.

In the next section $K=1044/3125$ and $\kappa_*^K$ denotes the infimum of positive $\kappa$ for which the King star with~$a=1$ admits an accessible perturbation of negative energy. The superscript distinguishes this particular King onset from an onset along a level set of the particle number.

\paragraph{An initial bound under the mass constraint.}
On a regular compact King star, $f_E<0$, $\rho_y>0$ and $y'<0$ in matter away from the centre, $p\leqslant\rho/3$, and $|v|^2\leqslant e^{2y}-1$. Theorem~\ref{pol:uniform-sr-gap} thus already controls the accessible space $H_X$ for $\kappa<1/12$. The interval calculation begins at $1/100$ and propagates a coercivity bound on the larger space $\mathcal V$. To obtain an initial bound on that space, we prove the following estimate under the mass constraint alone.
\begin{theorem}[An explicit coercivity bound under the mass constraint]\label{mod:king:thm:king-explicit-mass-gap}
For every $A_0>0$, $1/2\leqslant a\leqslant3/2$ and $0<\kappa\leqslant1/100$, the regular King star satisfies
\begin{equation}\label{mod:king:eq:king-explicit-mass-gap}
 Q_{\kappa,a}[g]\geqslant\frac{124}{10549}\|g\|_{X_{\kappa,a}}^2
 \qquad\text{for every }g\in\ker DM\,.
\end{equation}
Consequently the same gap holds on $\mathcal V_{\kappa,a}$ and $H_{X,\kappa,a}$, and
\begin{equation}\label{mod:king:eq:king-explicit-J-prefix}
 \mathcal J(\kappa,a)>0
 \qquad(0<\kappa\leqslant1/100,\quad1/2\leqslant a\leqslant3/2)\,.
\end{equation}
For the normalized family $a=1$, the radial linearized group on the accessible space is bounded by $\sqrt{10549/124}$ throughout this interval, and its onset satisfies $1/100<\kappa_*^K<\infty$.
\end{theorem}

We first bound the logarithmic slope of the density. Subscripts $y$ in the next lemma mean differentiation at fixed shape parameter.

\begin{lemma}[Density-slope bounds]\label{mod:king:lem:king-density-slope}
For $0<y\leqslant1/100$ and $1/2\leqslant a\leqslant3/2$, put
\begin{equation*}
 s(y,a)=\frac{\rho(y,a)}{\rho_y(y,a)},\qquad
 \sigma(y,a)=\frac{p(y,a)}{\rho(y,a)}\,.
\end{equation*}
Then
\begin{equation}\label{mod:king:eq:king-slope-bounds}
 0<s\leqslant\frac{y}{2},\qquad s_y\geqslant\frac{3}{8},
 \qquad 0\leqslant\sigma\leqslant\frac{2y}{3}\,.
\end{equation}
\end{lemma}
\begin{proof}
Write $h=e^y-1$ and $n=5/2$. The fixed beta-integral representation of the King density is
\begin{equation}\label{mod:king:eq:king-density-slope-factor}
 \rho=4\pi A_0a\sqrt2\,\frac{h^n}{1+h}T(h,a),\qquad
 T=\int_0^1(1-t)t^{1/2}W(t,h,a)\,dt,
\end{equation}
where
\begin{equation*}
 W=(1+ht)^2(1+ht/2)^{1/2}\mathcal E(z),\qquad
 z=\frac{ah(1-t)}{1+h},\qquad
 \mathcal E(z)=\int_0^1e^{zv}\,dv\,.
\end{equation*}
All factors are positive for the real parameters under consideration. If $L(z)=\log\mathcal E(z)$, differentiation under the last integral gives
\begin{equation*}
 0\leqslant L'(z)\leqslant1,\qquad
 0\leqslant L''(z)\leqslant\frac{1}{4}\,.
\end{equation*}
Indeed these are the mean and variance of $v\in[0,1]$ with probability density proportional to $e^{zv}$. The variance bound follows from $\mathbb E(v-1/2)^2\leqslant1/4$.

Let $A=\partial_h\log W$. Since $z_h=a(1-t)/(1+h)^2$,
\begin{equation*}
 A=\frac{2t}{1+ht}+\frac{t}{4(1+ht/2)}+z_hL'(z),
 \qquad 0\leqslant A\leqslant\frac{9}{4}t+\frac{3}{2}(1-t)\leqslant\frac{9}{4}\,.
\end{equation*}
Differentiating once more and using $z_{hh}=-2a(1-t)/(1+h)^3$ gives
\begin{equation*}
 -\frac{41}{8}\leqslant A_h
 =-\frac{2t^2}{(1+ht)^2}
  -\frac{t^2}{8(1+ht/2)^2}
  +z_{hh}L'(z)+z_h^2L''(z)
 \leqslant\frac{9}{16}\,.
\end{equation*}
Averages with respect to the normalized integrand defining $T$ satisfy
\begin{equation*}
 (\log T)_h=\mathbb E A,\qquad
 (\log T)_{hh}=\mathbb E A_h+\operatorname{Var}(A)\,.
\end{equation*}
The range of $A$ bounds its variance by $81/64$. Thus, with
\begin{equation*}
 v=(\log T)_h-\frac{1}{1+h},
\end{equation*}
we have the uniform bounds $|v|\leqslant9/4$ and $|v_h|\leqslant49/8$.

From~\eqref{mod:king:eq:king-density-slope-factor},
\begin{equation}\label{mod:king:eq:king-slope-exact}
 \frac{\rho_y}{\rho}=(1+h)(n/h+v),\qquad
 s_y=\frac{n-h^2\{v+(1+h)v_h\}}{(1+h)(n+hv)^2}\,.
\end{equation}
The lower bound $(\log T)_h\geqslant0$ gives $\rho_y/\rho\geqslant n/h+n-1\geqslant n/h$. Since $e^y\leqslant(1-y)^{-1}$ for $0\leqslant y<1$,
\begin{equation*}
 s\leqslant\frac{2}{5}h\leqslant\frac{40}{99}y<\frac{y}{2},
 \qquad 0<h\leqslant\frac{1}{99}<\frac{1}{50}\,.
\end{equation*}
By the bounds for $v,v_h$, the second fraction in~\eqref{mod:king:eq:king-slope-exact} has positive numerator and
\begin{equation*}
 s_y\geqslant
 \frac{\frac{5}{2}-(\frac{1}{50})^2
        \{\frac{9}{4}+(1+\frac{1}{50})\frac{49}{8}\}}{(1+\frac{1}{50})(\frac{5}{2}+\frac{1}{50}\frac{9}{4})^2}
 =\frac{4993202}{13213131}>\frac{3}{8}\,.
\end{equation*}
Finally the isotropic momentum integral gives $p/\rho\leqslant(1-e^{-2y})/3\leqslant2y/3$, because every occupied momentum satisfies $|v|^2/(1+|v|^2)\leqslant1-e^{-2y}$. This proves~\eqref{mod:king:eq:king-slope-bounds}.
\end{proof}

\begin{proof}[Proof of Theorem~\ref{mod:king:thm:king-explicit-mass-gap}]
We reduce the form to the radial mass perturbation and construct a positive comparison function for its scalar operator. Fix one of the stars in the theorem and suppress its parameters. Differentiation of the density at fixed local spatial momentum gives
\begin{equation*}
 \rho_y=e^\mu\int q\epsilon^2\,dv,
 \qquad \epsilon=\sqrt{1+|v|^2}\,.
\end{equation*}
Since $f$ vanishes on the moving boundary, there is no surface term. For $z=m_g$, Cauchy--Schwarz applied to $z'=4\pi r^2\int\epsilon g\,dv$ on each occupied fibre gives
\[
 \frac{|z'|^2}{(4\pi r^2)^2}
 \leqslant\left(\int q\epsilon^2\,dv\right)\left(\int |g|^2/q\,dv\right)
 =e^{-\mu}\rho_y\int |g|^2/q\,dv .
\]
Multiply by $4\pi r^2e^{\mu+\lambda}/\rho_y$ and integrate to obtain
\begin{equation}\label{mod:king:eq:king-mass-kinetic-bound}
 \|g\|_X^2\geqslant\int_0^R\mathfrak a(r)|z'(r)|^2\,dr,
 \qquad
 \mathfrak a=\frac{e^{\mu+\lambda}}{4\pi r^2\rho_y}\,.
\end{equation}
For $DM[g]=0$ the physical exterior mass perturbation vanishes identically. Thus, with
\begin{equation*}
 \mathfrak b=\frac{e^{\mu+3\lambda}(1+2r\mu')}{r^2},
 \qquad \mathcal S z=-(\mathfrak a z')'-\mathfrak b z,
\end{equation*}
the field term in $Q[g]$ is exactly $\int_0^R\mathfrak b z^2\,dr$.

Choose the comparison function $\phi(r)=r^3\rho(r)>0$ on $(0,R)$. It vanishes only at the two endpoints. Since $\rho'=-\rho_y\mu'$,
\begin{equation*}
 \mathfrak a\phi'=\frac{e^{\mu+\lambda}}{4\pi}(3s-r\mu')\,.
\end{equation*}
Using the Einstein equations and $p'=-(\rho+p)\mu'$, differentiation gives the exact identity
\begin{align}\label{mod:king:eq:king-comparison-exact}
 \mathcal S\phi&=-\frac{e^{\mu+\lambda}}{4\pi}\mathfrak d,\nonumber\\
 \mathfrak d&=3s(\mu'+\lambda')+(1-3s_y)\mu'
       -12\pi r e^{2\lambda}p
       +2r(\mu')^2-8\pi r^2e^{2\lambda}p\mu'\,.
\end{align}
Indeed, differentiating the displayed expression for $\mathfrak a\phi'$ and adding $4\pi e^{-\mu-\lambda}\mathfrak b\phi$ gives
\[
 \mathfrak d=(\mu'+\lambda')(3s-r\mu')
       -(3s_y+1)\mu'-r\mu''+4\pi r e^{2\lambda}\rho(1+2r\mu').
\]
Insert
\begin{equation*}
 r\mu''=r(\lambda'-\mu')\mu'-2\mu'
              +4\pi r e^{2\lambda}(\rho+3p)
\end{equation*}
and use $\mu'+\lambda'=4\pi r e^{2\lambda}(\rho+p)$. In particular the terms proportional to $r\mu'\lambda'$ reduce using
$-2r\lambda'\mu'+8\pi r^2e^{2\lambda}\rho\mu'
=2r(\mu')^2-8\pi r^2e^{2\lambda}p\mu'$. All terms in~\eqref{mod:king:eq:king-comparison-exact} are classical on the occupied interior.

The density decreases radially, so $4\pi r^3\rho\leqslant3m$. Consequently
\begin{equation*}
 \frac{\mu'+\lambda'}{\mu'}
 =\frac{4\pi r^3(\rho+p)}{m+4\pi r^3p}
 \leqslant3(1+\sigma)\,.
\end{equation*}
Indeed $\lambda'-2\mu'=e^{2\lambda}(4\pi r\rho-3m/r^2-8\pi rp)\leqslant0$, so integration from the centre gives $0\leqslant\lambda\leqslant2(\kappa-y)\leqslant2\kappa$. Also $4\pi r^3p\leqslant3\sigma m$. These bounds and $\sigma\leqslant2\kappa/3$ imply
\begin{equation}\label{mod:king:eq:king-comparison-geometry}
 2r\mu'\leqslant(e^{4\kappa}-1)(1+2\kappa)
 \leqslant\frac{4\kappa(1+2\kappa)}{1-4\kappa}
 \leqslant\frac{17}{400}\,.
\end{equation}
Drop the nonpositive pressure terms in $\mathfrak d$ and apply Lemma~\ref{mod:king:lem:king-density-slope}. For $0<\kappa\leqslant1/100$ this gives
\begin{align*}
 \frac{\mathfrak d}{\mu'}
 &\leqslant1-3s_y+9s(1+\sigma)+2r\mu'\\
 &\leqslant-\frac{1}{8}+
     \frac{9\kappa}{2}\left(1+\frac{2\kappa}{3}\right)
     +\frac{4\kappa(1+2\kappa)}{1-4\kappa}
 \leqslant-\frac{93}{2500}\,.
\end{align*}
In the final inequality the two positive terms increase with $\kappa$ and sum to $439/5000$ at $\kappa=1/100$.

Moreover, $e^{-2\lambda}\mu'=m/r^2+4\pi rp\geqslant4\pi r\rho/3$. Combining this with~\eqref{mod:king:eq:king-comparison-exact}--\eqref{mod:king:eq:king-comparison-geometry},
\begin{equation}\label{mod:king:eq:king-comparison-positive}
 \frac{\mathcal S\phi}{\mathfrak b\phi}
 \geqslant\frac{93}{2500}
       \frac{e^{-2\lambda}\mu'}{4\pi r\rho(1+2r\mu')}
 \geqslant\frac{93}{2500}\frac{400}{1251}
 =:\varepsilon_* =\frac{124}{10425}\,.
\end{equation}
For a smooth $z$ compactly supported in $(0,R)$, expand the square in $\mathfrak a\phi^2|(z/\phi)'|^2$. The cross term is $-\mathfrak a(\phi'/\phi)(z^2)'$. Integrating this derivative gives the coefficient
$(\mathfrak a\phi'/\phi)'+\mathfrak a(\phi'/\phi)^2=(\mathfrak a\phi')'/\phi$ of $z^2$. Thus Picone's identity~\cite{Picone1910} gives
\begin{equation*}
 \int_0^R(\mathfrak a|z'|^2-\mathfrak b z^2)\,dr
 =\int_0^R\mathfrak a\phi^2\left|(z/\phi)'\right|^2\,dr
  +\int_0^R\frac{\mathcal S\phi}{\phi}z^2\,dr\,.
\end{equation*}
There are no endpoint terms for these test functions. Hence
\begin{equation*}
 \int_0^R\mathfrak a|z'|^2\,dr
 \geqslant(1+\varepsilon_*)\int_0^R\mathfrak b z^2\,dr\,.
\end{equation*}
Together with~\eqref{mod:king:eq:king-mass-kinetic-bound}, this implies
\begin{equation*}
 Q[g]\geqslant\frac{\varepsilon_*}{1+\varepsilon_*}\|g\|_X^2
       =\frac{124}{10549}\|g\|_X^2
\end{equation*}
whenever $g$ is smooth, supported in a compact subset of the occupied phase space away from the centre, and has zero total mass.

To pass to the closed constraint, take a sequence of smooth spherical interior functions $g_n\to g$ in $X$, each supported away from $r=0$ and $r=R$. Their density follows by truncation to interior compact sets, mollification and rotation averaging. Fix one such function $\psi$ with $DM[\psi]=1$ and replace $g_n$ by $g_n-DM[g_n]\psi$. Boundedness of $DM$ gives convergence to every $g\in\ker DM$. The mass perturbations of the corrected approximants vanish near both radial endpoints, so the preceding identity applies. Continuity of $Q$ gives~\eqref{mod:king:eq:king-explicit-mass-gap}. This argument neither imposes a trace on $q$ nor applies integration by parts to a singular quotient at the surface.

Since $H_X\subset\mathcal V\subset\ker DM$, the same bound holds on both subspaces. The response classification above excludes every zero of $\mathcal J$ on the stated rectangle.

To determine the sign, take $\Psi_a(\eta)=(e^{a\eta}-1)/a$ on the occupied side. On every compact interval of positive $a$ the moment factors in~\eqref{app:eq:moments} have uniformly bounded derivatives through order two near $y=0$. Indeed, $\Psi_a(\eta)=\eta\int_0^1 e^{ta\eta}\,dt$, so all the differentiated integrals have the same integrable beta weights. In the central contraction of Sect.~\ref{app:sec:moments} each second derivative of the integral map is bounded, since the mass primitive and its derivatives are $O(s^3)$. A second differentiation of the fixed-point equation uses the same bounded inverse as the first. Away from the centre the powers $\theta_+^{5/2},\theta_+^{7/2}$ in~\eqref{app:eq:scaled} are $C^2$ through the surface. Transversality and the divided binding integral of Sect.~\ref{app:sec:moments} thus give $C^2$ factors in~\eqref{weak:factors} uniformly on this shape interval.

Consequently $N=(A_0a)^{-1/2}\kappa^{1/4}V_0$ and $b=\kappa W_0$, with $V_0(0,a)=V_{00}>0$ and $W_0(0,a)=W_{00}>0$ independent of $a$. The bounded mixed derivatives give $\partial_a V_0,\partial_a W_0=O(\kappa)$. Hence
\[
 \frac{N_\kappa}{N}=\frac{1}{4\kappa}+O(1),\qquad
 \frac{N_a}{N}=-\frac{1}{2a}+O(\kappa),\qquad
 b_\kappa=W_{00}+O(\kappa),\qquad b_a=O(\kappa^2).
\]
Substitution in~\eqref{kingall:det} yields
\[
 \mathcal J
 =N^2\left(\frac{N_\kappa}{N}b_a-\frac{N_a}{N}b_\kappa\right)
 =\frac{V_{00}^2W_{00}}{2A_0a^2}\sqrt\kappa\,\bigl(1+O(\kappa)\bigr).
\]
Continuity propagates this positive sign throughout the rectangle. Energy conservation gives the group bound on the accessible subspace. Continuity of the gap at $1/100$ includes a right neighbourhood, and Lemma~\ref{king:same-branch-negative} supplies a sufficiently relativistic fixed-shape star with an accessible negative direction. This proves the onset statements.
\end{proof}

\section{An interval bound for the King family at unit parameter}
\index{interval certificate!King separator}

\begin{theorem}[Stability beyond the first binding maximum at unit King parameter]\label{mod:king:thm:king-strict-delay-final}
For every fixed $A_0>0$, the King family with~$a=1$ has a first strict local maximum $\kappa_b^K$ of its binding fraction, and
\begin{equation}\label{mod:king:eq:king-final-ordering}
 0<\kappa_b^K<\frac{1044}{3125}<\kappa_*^K<\infty\,.
\end{equation}
There are $\delta,\gamma>0$ such that
\begin{equation}\label{mod:king:eq:king-final-uniform-gap}
 Q_{\kappa,1}[g]\geqslant\gamma\|g\|_{X_{\kappa,1}}^2
 \qquad(0<\kappa\leqslant K+\delta,\quad g\in\mathcal V_{\kappa,1})\,.
\end{equation}
Consequently the same estimate holds on $H_{X,\kappa,1}$. Throughout this interval the radial linearized group on $H=(\ker B)^\perp$ is bounded by $\gamma^{-1/2}$ for every real physical time. For all sufficiently large $\kappa$, a growing radial mode exists.
\end{theorem}

Since the initial slope is positive and~$b$ is analytic at positive depths, the single inequality~$b_\kappa(K,1)<0$ places the first peak to the left of~$K$. To put the onset to its right, we continue the gap on~$\mathcal V$ from~$\kappa=1/100$. A first loss of the gap would force~$\mathcal J=0$ at that depth. We therefore need a sign for the determinant on the whole intervening interval.

\begin{proposition}[A uniform lower bound for the Jacobian determinant]\label{mod:king:prop:king-complete-J-certificate}
Put $K=1044/3125$. For $A_0>0$ and $|a-1|\leqslant2^{-10}$,
\begin{equation}\label{mod:king:eq:king-complete-J-bound}
 \mathcal J(\kappa,a)>10^{-7}/A_0\quad(1/100\leqslant\kappa\leqslant K),
 \qquad b_\kappa(K,a)<0 .
\end{equation}
At $A_0=a=1$ one has
\[
 10^7\mathcal J(K,1)\in[1.13535,1.13605],\qquad
 10^5 b_\kappa(K,1)\in[-2.34953,-2.34898].
\]
\end{proposition}
The determinant scales by $A_0^{-1}$ and the slope is independent of
$A_0$. Sect.~\ref{kc:edition-audit} proves these bounds with the
two-parameter equations of Sect.~\ref{kingall:section}.

\begin{proof}[Proof of Theorem~\ref{mod:king:thm:king-strict-delay-final}]
Consider the branch $a=1$. Proposition~\ref{king:regular-sheet} gives a regular compact star at each positive $\kappa$ on the same branch, with analytic observables. The weak-field expansion used in Theorem~\ref{mod:king:thm:king-explicit-mass-gap} gives $b_\kappa>0$ initially. By~\eqref{kc:validated-endpoint}, $b_\kappa(K,1)<0$. The infimum of $\{\kappa\in(0,K):b_\kappa(\kappa,1)<0\}$ is therefore in $(0,K)$. As the zeros of this nonzero analytic derivative are isolated, at its infimum it changes sign from positive to negative. An earlier strict maximum would already have given a negative derivative on its right. This proves the first inequality involving $K$ in~\eqref{mod:king:eq:king-final-ordering}.

To locate the onset relative to that same $K$, let $\gamma_{\mathcal V}(\kappa)$ be the infimum of $Q$ on unit vectors in $\mathcal V_{\kappa,1}$. The norm-continuous forms and constraint projections of Sect.~\ref{resp:continuity-section} give continuity of this infimum at every positive parameter. At a first zero the compressed form, an identity minus a compact operator, would have a nontrivial kernel. Proposition~\ref{resp:complete} would then force $\mathcal J=0$. Theorem~\ref{mod:king:thm:king-explicit-mass-gap} bounds $\gamma_{\mathcal V}$ below by $124/10549$ through $1/100$, and Proposition~\ref{mod:king:prop:king-complete-J-certificate} keeps $\mathcal J$ positive on the entire remaining interval through $K$. Thus the gap stays positive at $K$ and by continuity through $K+\delta$ for some $\delta>0$. Its minimum on $[1/100,K+\delta]$, combined with the explicit weak-field bound, gives~\eqref{mod:king:eq:king-final-uniform-gap}. In particular $H_X\subset\mathcal V$ gives $\kappa_*^K\geqslant K+\delta$. The physical energy is integrated through the Schwarzschild exterior as in~\eqref{var:exterior-pairing}, whose contribution vanishes here since $DM[g]=0$. Conservation under the closed group and $Q[g]\leqslant\|g\|_X^2$ give the group bound. At every sufficiently large $\kappa$ Lemma~\ref{king:same-branch-negative} provides an accessible perturbation of negative energy on this same branch. Theorem~\ref{lin:mode-count} gives a growing radial mode there and hence $\kappa_*^K<\infty$.

The two certified signs used here concern the same fixed-$a$ branch. At a binding maximum on that branch $b_\kappa=0$, whereas the degeneracy condition is $\mathcal J=0$. Along a level set of the particle number the slope is instead $-\mathcal J/(N_*N_a)$ by~\eqref{co:jacobian}. The strict separation just proved for $a=1$ makes no assumption about the global continuation of a King sequence at fixed particle number.
\end{proof}

\section{Fixed shapes near the normalized King model}
\label{king:nearby-shape-section}

\begin{corollary}[Stability beyond the first peak for nearby King parameters]
\label{king:nearby-shape}
For every fixed $a$ with
$|a-1|\leqslant2^{-10}$ and every $A_0>0$, the fixed-$a$ King branch has a first
strict binding maximum and
\begin{equation}\label{king:nearby-order}
 0<\kappa_b(a)<K<\kappa_*(a)<\infty,
 \qquad K=1044/3125.
\end{equation}
More precisely,
\begin{alignat*}{2}
 0.334025&<\kappa_b(a)<0.334040
     \qquad &&(|a-1|\leqslant 2^{-10}),\\
 0.33403217&<\kappa_b(1)<0.33403219 .
\end{alignat*}
Thus~$\kappa_*(a)-\kappa_b(a)$ exceeds $4\cdot10^{-5}$ throughout the band and
$4.781\cdot10^{-5}$ at~$a=1$.
Here $\kappa_*(a)$ is the infimum of parameters admitting a negative
direction in $H_{X,\kappa,a}$ on that fixed-shape branch.
There are $\delta,\gamma>0$ such that
\begin{equation}\label{king:nearby-gap}
 Q_{\kappa,a}[g]\geqslant\gamma\|g\|_{X_{\kappa,a}}^2
 \quad(0<\kappa\leqslant K+\delta,\quad |a-1|\leqslant2^{-10},
 \quad g\in\mathcal V_{\kappa,a}).
\end{equation}
The constants can be chosen independently of $A_0$.
Consequently the accessible radial groups on this entire strip have norm
at most $\gamma^{-1/2}$ for every real physical time.
\end{corollary}
\begin{proof}
Normalize $A_0=1$. The estimate~\eqref{mod:king:eq:king-complete-J-bound}
and the initial positive slope place the first peak strictly before $K$
on each ray, by analyticity at positive depths. The endpoint signs in
Table~\ref{kc:peak-brackets} bracket a zero of~$b_\kappa$. By Proposition~\ref{kingall:sign} and~\eqref{kingall:slope}, every zero on this part of the ray is a strict downward crossing. Hence the bracket contains the first peak. On the whole band
Theorem~\ref{mod:king:thm:king-explicit-mass-gap} supplies the same
weak-field coercivity bound through $1/100$. The positive determinant excludes a
zero of the two-constraint compression up to $K$. Its lowest Rayleigh
quotient varies continuously on the closed rectangle
$[1/100,K]\times[1-2^{-10},1+2^{-10}]$ by
Sect.~\ref{resp:continuity-section}. Compactness gives a positive
minimum and a common right extension. The proof of
Theorem~\ref{mod:king:thm:king-strict-delay-final} now applies on every
ray. Amplitude similarity preserves the constants.
\end{proof}

\paragraph{The two sampled King models.}\label{king:sample-comparison}
On the $a=1$ sequence G\"unther et al. reported the first binding peak at $\kappa\simeq0.334$ and displayed stable and collapsing evolutions at $0.324$ and $0.344$~\cite[Table~1 and Fig.~5]{Gnumerical}. The interval calculation in Table~\ref{kc:peak-brackets} now locates the peak within $10^{-8}$ of $0.33403218$. Wolfschmidt's more closely spaced particle-in-cell samples are stable at $0.3325$ and unstable at $0.335$~\cite[pp.~234--235, Fig.~8.2]{Wolfschmidt2023}. Between them lies $K=1044/3125=0.33408$. The certificate in Appendix~\ref{mod:certificate} and the preceding proof place $K$ strictly after the peak and strictly before $\kappa_*^K$, the infimum of depths admitting an accessible radial perturbation of negative energy. Thus~$K-\kappa_b^K$ gives a lower bound on the delay in the linear problem. The nonlinear evolutions at the two sample depths leave the location of~$\kappa_*^K$ open.

\section{Small and large values of the King parameter}
\index{King law!small and large parameter values}

For small and large values of the shape parameter we can prove stability beyond the first maximum analytically. In both regimes we vary the central depth at fixed~$a$ and allow the particle number to vary. We use the normalized backgrounds of Chapter~\ref{ch:weak-backgrounds}, finite-constraint coercivity from Corollary~\ref{resp:persistence}, and the first-peak conclusion of Theorem~\ref{fp:main}.

\begin{theorem}[Small positive King parameters]\label{mod:thm:king-small-shape}
There are $a_*,K,\delta,\gamma>0$ such that, for every fixed $0<a<a_*$ and $A_0>0$, the fixed-$a$ King branch exists on $0<\kappa\leqslant K+\delta$, has a finite first strict binding maximum $\kappa_b(a)<K$, and satisfies $Q_\kappa[g]\geqslant\gamma\|g\|_{X_\kappa}^2$ on its full accessible space throughout this interval. Its first radial onset on the fixed-$a$ branch is finite, with $\kappa_b(a)<K<\kappa_*(a)<\infty$.
\end{theorem}
\Needspace{7\baselineskip}
\begin{proof}
For the kinetic polytrope with~$k=1$, the first-peak and gap results above give a finite first maximum and a physical gap across it. Choose $K$ strictly to its right, inside that gap interval, with $b_0'(K)<0$, and then choose $\delta>0$ so that $K+\delta$ remains inside the interval. Consider the normalized King profiles $\Psi_a=(e^{a\eta}-1)/a$, with $\Psi_0=\eta$. For $0\leqslant\eta\leqslant D$ the occupied-side differences satisfy
\[
 |\Psi_a(\eta)-\eta|\leqslant\tfrac{1}{2} aD^2e^{aD},\qquad
 |\Psi_a'(\eta)-1|=e^{a\eta}-1\leqslant aD e^{aD},\qquad
 |\Psi_a''(\eta)|=a e^{a\eta}\leqslant a e^{aD}.
\] Proposition~\ref{weak:observables} controls the weak-field end uniformly. On the remaining positive compact interval, continuous dependence in the interior and transverse matching at the surface give convergence of the regular backgrounds and their first observable derivatives.

At each positive depth on this initial segment of the linear polytropic sequence, the proof of Corollary~\ref{resp:persistence} supplies the mass and number constraints together with finitely many smooth angular Casimirs on whose common kernel the energy has a positive gap. This uses the nonnegative auxiliary form through the peak and the open neighbourhood of the peak beyond it. Choose $K+\delta$ inside that neighbourhood. Freeze these same Casimir functions in a small neighbourhood of each star. The common-space argument of Sect.~\ref{resp:continuity-section} applies to the normalized profiles $\Psi_a$, whose occupied-side derivatives~$\partial_\eta\Psi_a=e^{a\eta}$ converge uniformly to one and whose beta-weight moments extend smoothly at $a=0$. In these normalized spaces the forms and the finite gradients are norm-continuous, so the finite normal Gram matrices remain invertible and a smaller gap persists. A finite cover gives common constants on a compact interval bounded away from zero. Theorem~\ref{weak:seed} supplies the remaining weak-field endpoint uniformly in small $a$. The actual amplitude $A_0a$ is restored by the exact scaling, which preserves the Rayleigh quotient.

At $K$, continuity gives $b_\kappa(K,a)<0$. At the weak-field end the derivative is positive. Positive-parameter analyticity makes earlier stationary points isolated, so a finite first strict maximum lies before $K$. The common gap already covers the entire interval and therefore extends beyond that maximum. Proposition~\ref{king:regular-sheet} continues the same fixed-$a$ branch to all positive central values, and Lemma~\ref{king:same-branch-negative} supplies an accessible perturbation of negative energy at larger depths. Thus $K<\kappa_*(a)<\infty$.
\end{proof}

For large~$a$ we use the rescaled central depth~$\chi=a\kappa$. The first peak occurs at bounded $\chi$, so a uniform small-redshift energy estimate will suffice once we find a finite value of~$\chi$ at which the binding fraction decreases. The latter requires the relation between the binding fraction and the Newtonian mass--radius spiral derived below.

Put $\varepsilon=1/a$ and introduce
\begin{equation}\label{mod:eq:king-large-scaling}
 \begin{alignedat}{2}
  v&=\sqrt\varepsilon\,u,\quad r=L_\varepsilon s,\qquad
  &m&=\varepsilon L_\varepsilon U,\quad y=\varepsilon Y,\\
  L_\varepsilon&=(4\pi A_0)^{-1/2}\varepsilon^{-1/4},\qquad &Y(0)&=\chi\,.
 \end{alignedat}
\end{equation}
Define
\begin{gather}
 F_\varepsilon(Y,u)=\left[\exp\left(\frac{1-e^{-\varepsilon Y}\sqrt{1+\varepsilon|u|^2}}{\varepsilon}\right)-1\right]_+,\\
 \begin{alignat}{2}
  \mathcal N_\varepsilon&=\int F_\varepsilon\,du,\qquad&
  \mathcal R_\varepsilon&=\int\sqrt{1+\varepsilon|u|^2}F_\varepsilon\,du,\\
  \mathcal P_\varepsilon&=\frac{1}{3}\int\frac{|u|^2F_\varepsilon}{\sqrt{1+\varepsilon|u|^2}}\,du,\qquad&
  \mathcal K_\varepsilon&=\int\frac{|u|^2F_\varepsilon}{\sqrt{1+\varepsilon|u|^2}+1}\,du\,.
 \end{alignat}
\end{gather}
Then $\mathcal R_\varepsilon-\mathcal N_\varepsilon=\varepsilon\mathcal K_\varepsilon$, and the exact background equations are
\begin{equation}\label{mod:eq:king-large-ode}
 U'=s^2\mathcal R_\varepsilon(Y),\qquad
 Y'=-\frac{U+\varepsilon s^3\mathcal P_\varepsilon(Y)}{s(s-2\varepsilon U)}\,.
\end{equation}
At $\varepsilon=0$, the limiting distribution is $(e^{Y-|u|^2/2}-1)_+$, and $\mathcal R_0=\mathcal N_0=:\mathcal R$, $\mathcal P_0=:\mathcal P$, $\mathcal K_0=3\mathcal P/2$.

\begin{lemma}[Background and binding limit]\label{mod:lem:king-large-limit}
On every compact interval~$J$ of positive values of~$\chi$, the normalized backgrounds, their first surfaces and their first $\chi$ responses converge to the Newtonian King backgrounds with error $O_J(\varepsilon)$. If $\mathcal M(\chi)=U(S(\chi))$ and
\begin{equation}
 \beta(\chi)=\frac{3}{2\mathcal M(\chi)}\int_0^{S(\chi)}s^2\mathcal P(Y(s))\,ds\,,
\end{equation}
then
\begin{equation}\label{mod:eq:king-binding-limit}
 b(\chi/a,a)=a^{-1}\beta(\chi)+O_J(a^{-2}),\qquad
 b_\kappa(\chi/a,a)=\beta'(\chi)+O_J(a^{-1})\,.
\end{equation}
For each $C>0$ and all sufficiently large $a$, a regular branch of finite-radius equilibria exists on $0<\kappa\leqslant C/a$.
\end{lemma}
\begin{proof}
Set $h=e^{\varepsilon Y}-1$ and $\sqrt{1+\varepsilon|u|^2}=1+ht$, $0\leqslant t\leqslant1$. The exponent and volume element become
\begin{equation}
 \begin{aligned}
  &J_\varepsilon(Y)(1-t),\qquad J_\varepsilon=(1-e^{-\varepsilon Y})/\varepsilon,\\
  &du=4\pi(h/\varepsilon)^{3/2}t^{1/2}(1+ht)\sqrt{2+ht}\,dt\,.
 \end{aligned}
\end{equation}
Both quotients extend smoothly to $\varepsilon=0$. The identity
\[
 e^{J_\varepsilon(1-t)}-1=J_\varepsilon(1-t)\int_0^1 e^{\theta J_\varepsilon(1-t)}\,d\theta
\]
shows that the number and energy moments are $Y^{5/2}$ times smooth bounded factors. The corresponding power for the pressure and $\mathcal K_\varepsilon$ is $Y^{7/2}$. Fixed integrable beta weights give uniform convergence of the required derivatives. Regular centre integral equations, followed by ordinary parameter dependence, yield background and first-response convergence on $J$. Newtonian King stars have finite transverse surfaces~\cite{RammingRein2013,RR17}. The implicit-function theorem transfers those surfaces and the derivatives.

Let $\mathcal M_\varepsilon=U(S_\varepsilon)$ and put
\begin{equation}
 \mathcal H_\varepsilon=\int_0^{S_\varepsilon}s^2\left[
 \frac{(1-2\varepsilon U/s)^{-1/2}-1}{\varepsilon}\mathcal N_\varepsilon-
 \mathcal K_\varepsilon\right]ds\,.
\end{equation}
Put $x=U(s)/s$ and $d=\sqrt{1-2\varepsilon x}$. Rationalizing shows that
\[
 \frac{(1-2\varepsilon x)^{-1/2}-1}{\varepsilon}
 =\frac{2x}{d(1+d)},\qquad
 \partial_x\frac{(1-2\varepsilon x)^{-1/2}-1}{\varepsilon}
 =(1-2\varepsilon x)^{-3/2}.
\]
The limits are $x$ and $1$. Subtracting $M=\varepsilon L_\varepsilon\mathcal M_\varepsilon$ from \mbox{$N=\varepsilon L_\varepsilon\int_0^{S_\varepsilon}s^2 d^{-1}\mathcal N_\varepsilon\,ds$} gives
\begin{equation}
 N-M=\varepsilon^2L_\varepsilon\mathcal H_\varepsilon,
 \qquad b=\frac{\varepsilon\mathcal H_\varepsilon}{\mathcal M_\varepsilon+\varepsilon\mathcal H_\varepsilon}\,.
\end{equation}
In the limit $\mathcal P_Y=\mathcal R$ and $Y'=-U/s^2$. Integrating $(s^3\mathcal P)'$ gives \mbox{$\int sU\mathcal R\,ds=3\int s^2\mathcal P\,ds$}, hence $\mathcal H_0=(3/2)\int s^2\mathcal P\,ds$. At fixed $\varepsilon$, write $A_\varepsilon(x)=2x/[d(1+d)]$. Since $\mathcal R_\varepsilon$, $\mathcal N_\varepsilon$ and $\mathcal K_\varepsilon$ vanish at $Y(S_\varepsilon)=0$, Leibniz's rule gives
\begin{align*}
 \partial_\chi\mathcal M_\varepsilon
 &=\int_0^{S_\varepsilon}s^2\,\partial_Y\mathcal R_\varepsilon\,\partial_\chi Y\,ds,\\
 \partial_\chi\mathcal H_\varepsilon
 &=\int_0^{S_\varepsilon}s^2\big[d^{-3}\mathcal N_\varepsilon\,\partial_\chi x
      +\big(A_\varepsilon\partial_Y\mathcal N_\varepsilon
                 -\partial_Y\mathcal K_\varepsilon\big)\partial_\chi Y\big]\,ds .
\end{align*}
The moment and first-response bounds give
$\|\mathcal H_\varepsilon-\mathcal H_0\|_{C^1(J)}
+\|\mathcal M_\varepsilon-\mathcal M\|_{C^1(J)}=O_J(\varepsilon)$.
Since $\inf_J\mathcal M>0$, we have $b/\varepsilon=\beta+O_J(\varepsilon)$ in $C^1(J)$. At fixed $a$, $\partial_\kappa=\varepsilon^{-1}\partial_\chi$.

To include $\chi\downarrow0$, write $Y=\chi\Theta$, $u=\sqrt\chi z$, $s=c_K^{-1/2}\chi^{-3/4}\tau$, and $U=c_K^{-1/2}\chi^{1/4}V$, where $c_K=16\sqrt2\pi/15$. The same moment integrals give $\mathcal R_\varepsilon=c_K\chi^{5/2}\Theta^{5/2}(1+O(\chi))$ and $\mathcal P_\varepsilon=(2c_K/7)\chi^{7/2}\Theta^{7/2}(1+O(\chi))$, uniformly for bounded small $\varepsilon$. The relativistic denominator depends on $\varepsilon\chi$. The limiting equation is the $n=5/2$ Lane--Emden equation with a finite transverse surface. Perturbation at the centre and the surface gives a common interval of small positive $\chi$ on which the branch exists. Together with the result on compact subintervals of $(0,\infty)$, this proves the last assertion.
\end{proof}

\begin{lemma}[A point where the Newtonian binding fraction decreases]\label{mod:lem:king-newtonian-negative}
There is a finite $K>0$ such that $\beta'(K)<0$.
\end{lemma}
\begin{proof}
Use the radial normalization in which $\mathcal M=\int s^2\mathcal R\,ds$. Let $V(\infty)=0$ be the Newtonian potential, $E_c=-\mathcal M/S$ its cutoff value, and
\begin{equation}
 \mathcal T=\frac{3}{2}\int s^2\mathcal P\,ds,\qquad
 \mathcal W=\frac{1}{2}\int s^2V\mathcal R\,ds,\qquad \mathcal E=\mathcal T+\mathcal W\,.
\end{equation}
Write $U'=s^2\mathcal R$, $V'=U/s^2$ and extend $U$ constantly beyond $S$. Since $V(\infty)=0$ and $U(0)=0$, integration by parts yields
\[
 \mathcal W=-\tfrac{1}{2}\int_0^\infty U^2/s^2\,ds
  =-\int_0^S (U/s)U'\,ds
  =-\int_0^S sU\mathcal R\,ds=-3\int_0^S s^2\mathcal P\,ds=-2\mathcal T .
\]
The second equality follows by integrating $(U^2/s)'$, the fourth by integrating $(s^3\mathcal P)'$. Hence $\mathcal E=-\mathcal T$. For $C(f)=(1+f)\log(1+f)-f$, the variation of $\mathcal W$ is $\int_0^S s^2 V\,\partial_\chi\mathcal R\,ds$ by the symmetry of the Newtonian potential kernel. In the occupied region $C'(f)=Y-|u|^2/2$ and $Y+V=E_c$. Therefore
\[
 \mathcal E'+\mathcal C'
 =\int_0^S\!\!\int s^2\big(|u|^2/2+V+C'(f)\big)\partial_\chi f\,du\,ds
 =E_c\mathcal M' .
\]
Both $f$ and $C(f)$ have zero cutoff trace. For $v=|u|<v_*=\sqrt{2Y}$, $f_v=-v(f+1)$. Thus
$\mathcal R=-(4\pi/3)\int_0^{v_*}v^3 f_v\,dv
=\mathcal P+(4\pi/3)\int_0^{v_*}v^4\,dv$.
Also $\int_{|u|<v_*}(Y-|u|^2/2)\,du=4\pi v_*^5/15$.
Substituting these identities into $C(f)=(1+f)(Y-|u|^2/2)-f$ gives
\begin{equation}
 \mathcal R-\mathcal P=\frac{4\pi}{15}(2Y)^{5/2}>0,
 \qquad \int C(f)\,du=Y\mathcal R-\frac{5}{2}\mathcal P\,.
\end{equation}
Consequently $\mathcal C=E_c\mathcal M+(7/3)\mathcal T$, so
\begin{equation}\label{mod:eq:king-newtonian-firstlaw}
 \mathcal T'=-\frac{3}{4}\mathcal M E_c',\qquad
 \beta'=-\frac{3}{4}E_c'-\beta\frac{\mathcal M'}{\mathcal M},\qquad 0<\beta<\frac{3}{2}\,.
\end{equation}

The mass--radius theorem for Newtonian King~\cite[Theorem 2.1]{RR17} states that $(S,\mathcal M)$ approaches a positive limit $(S_c,\mathcal M_c)$ along a full-rank two-dimensional spiral. A constant positive change of spatial scale transfers its Poisson convention to ours. More explicitly, its displacement is a positive amplitude tending to zero times $\Theta\operatorname{Rot}(\vartheta)(z_0+e)$, where $\Theta$ is invertible, $z_0\ne0$, the error can be made smaller than $|z_0|/10$, and the continuous phase traverses arbitrarily many turns. Therefore every smooth scalar with nonzero gradient at the limit takes values on both sides of its limiting value. This conclusion uses values, not derivatives of the spiral remainder.

Suppose $\beta'\geqslant0$ everywhere. The bound in~\eqref{mod:eq:king-newtonian-firstlaw} gives a finite positive limit $\beta_\infty$. Put $t=\beta_\infty-\beta\geqslant0$, $l=\log(\mathcal M/\mathcal M_c)$ and $J=E_c+(4/3)\beta_\infty l$. Then $J'=(4/3)(t'+tl')$. Integrating by parts first over a finite interval and then taking its upper endpoint to infinity yields
\begin{equation}
 J(\chi)-E_{c,\infty}=\frac{4}{3}\left[t(\chi)+t(\chi)l(\chi)+\int_\chi^\infty t'(s)l(s)\,ds\right]\,.
\end{equation}
This converges because $\int_\chi^\infty|t'|=t(\chi)$ and $l\to0$. The right-hand side is at least $(4/3)t(\chi)(1-2\sup_{s\geqslant\chi}|l(s)|)$, hence nonnegative eventually. At the limit, however, the function \mbox{$J(S,\mathcal M)=-\mathcal M/S+(4/3)\beta_\infty\log(\mathcal M/\mathcal M_c)$} has $\partial_SJ=\mathcal M_c/S_c^2>0$. The full-rank spiral forces negative deviations along a sequence, a contradiction.
\end{proof}

\begin{theorem}[Sufficiently large King parameters]\label{mod:thm:king-large-shape}
There are finite $a_\infty,K>0$ such that, for every fixed $a\geqslant a_\infty$ and $A_0>0$, the fixed-$a$ King branch exists at least on $0<\kappa\leqslant(K+1)/a$, has a finite first strict binding maximum $\kappa_b(a)<K/a$, and satisfies
\begin{equation}
 Q_\kappa[g]\geqslant\frac{1}{40}\|g\|_{X_\kappa}^2
 \qquad\left(0<\kappa\leqslant\frac{K+1}{a},\quad g\in H_{X,\kappa,a}\right)\,.
\end{equation}
Moreover $\kappa_b(a)<K/a<\kappa_*(a)<\infty$ on this fixed-$a$ branch. The proof below obtains $a_\infty$ by passage to the Newtonian limit. For $a=1$ the separate estimate in Corollary~\ref{king:nearby-shape} applies.
\end{theorem}
\begin{proof}
Choose the finite $K$ from Lemma~\ref{mod:lem:king-newtonian-negative}. Lemma~\ref{mod:lem:king-large-limit} gives regular compact backgrounds through $(K+1)/a$ and $b_\kappa(K/a,a)<0$ for sufficiently large $a$. The weak-field slope is positive. Positive-parameter analyticity then gives a finite first strict maximum before $K/a$, allowing earlier flat stationary points.

Increase $a_\infty$ so that $a_\infty\geqslant200(K+1)$. Every star in the stated interval now has $\kappa\leqslant1/200$. King is isotropic and decreasing in energy. Its density decreases with radius because $\rho_y>0$ and $y'<0$. The kinetic definition gives $p\leqslant\rho/3$, and the occupied energies satisfy $\sqrt{1+|v|^2}<e^y$. With the compact-star realization of Chapter~\ref{ch:evolution}, all the hypotheses of Theorem~\ref{pol:uniform-sr-gap} hold. Its lower bound gives the gap $1/40$ on $H_X$ throughout this interval. Exact amplitude scaling makes the constants independent of $A_0$. Proposition~\ref{king:regular-sheet} and Lemma~\ref{king:same-branch-negative} locate a negative direction farther along this same branch. The onset is therefore finite, and the gap just proved places it strictly beyond~$K/a$.
\end{proof}

The proof fixes a finite value of~$\chi$ before taking~$a\to\infty$. Together with Theorem~\ref{mod:thm:king-small-shape} this proves stability beyond the first maximum analytically for both small and large values of the shape parameter. We now treat all positive values of this parameter and determine the sign of the second derivative at the peak.

\section{The first peak for every positive King parameter}
\label{kingall:section}
\index{King law!all positive parameter values}
\index{binding energy!nondegenerate first peak}

For~$a=1$ we chose a depth beyond the peak and proved that the determinant stayed positive up to that depth. For Theorem~\ref{king:all-shapes} we must allow the peak itself to approach zero as~$a\to\infty$. We shall prove~$\mathcal J>0$ wherever the binding slope is nonnegative on a suitable initial interval, in particular at the first peak. Continuity then gives the required extension.

\subsection{From the determinant to a bound on the full group}

\begin{lemma}\label{kingall:transmit}
If $\mathcal J$ in~\eqref{kingall:det} has no zero on $0<\kappa\leqslant K$
at a fixed shape, the coercivity bound on $\mathcal V$ and the group bound on $X$ in Theorem~\ref{king:all-shapes} hold on that interval.
\end{lemma}
\begin{proof}
Proposition~\ref{king:regular-sheet} gives regular compact stars with
transverse surfaces. The response calculation in
Proposition~\ref{resp:complete} applies since the occupied-side law has
a simple zero at the cutoff, is analytic and has $q>0$ in the interior. By
\eqref{kingall:det} the compression to $\mathcal V$ has zero radical
throughout the interval.

To start with a positive gap on $\ker DM$, apply Theorem~\ref{weak:seed}
after absorbing $a$ into the amplitude. Indeed, for any fixed finite
$a>0$ the occupied energies have $0\leqslant\eta\leqslant1-e^{-\kappa}$, whence
$(e^{a\eta}-1)/a=\eta+O_a(\eta^2)$ and $e^{a\eta}=1+O_a(\kappa)$.
The weak-field proof uses these estimates on a bounded shape interval,
which we can take to include the given $a$.
On each compact subinterval at positive depth the compressed operator
extends to the common space of Sect.~\ref{resp:continuity-section}
as $I-P\mathcal F^*\mathcal F P$, with $P$ the constraint projection.
It is norm continuous and the field map $\mathcal F$ is
Hilbert--Schmidt. At the first loss of the gap the spectral bottom
would be zero and compactness would give a nontrivial radical.
This proves the uniform lower bound by compactness away from the
weak-field end.

Since $H_X\subset\mathcal V$, Theorem~\ref{lin:stability-levels} gives
\begin{equation}\label{kingall:group}
 \|U(t)\|_{X\to X}\leqslant1+2\|\mathcal L\|/\gamma,\qquad
 \|U(t)|_{H_X}\|\leqslant\gamma^{-1/2}.
\end{equation}
Lemma~\ref{lin:field-uniform} bounds the first constant throughout the interval.
\end{proof}

\subsection{A positive remainder at the binding peak}

Put
\begin{equation}
 d=1-e^{-\kappa},\qquad u=ad,\qquad T=\frac{d}{1-d},\qquad
 {\mathscr D}=d\partial_d+u\partial_u=T\partial_\kappa\big|_a\,.
 \label{kingall:ray}
\end{equation}
Here~$u$ is the central value~$W_c$ in~\eqref{mod:histking:eq:dictionary}. Each fixed value of~$a$ traces a ray from the origin, and~$\mathscr D$ differentiates along it in the direction of increasing depth. We prove a single set of inequalities on
\begin{equation}
 \mathcal A=[0,171/512]\times[0,7]\,.
 \label{kingall:box}
\end{equation}
The coordinate axes describe normalized limits only. In Sect.~\ref{kingall:static}, we construct surface functions~$W,v,Z$ with
\begin{equation}\label{kingall:scale}
 \begin{alignedat}{2}
  M&=c_0d^{1/4}a^{-1/2}\sqrt W\,v,\qquad
  &N-M&=c_0d^{5/4}a^{-1/2}\sqrt W\,Z,\\
  c_0&=(16\pi^2\sqrt2 A_0)^{-1/2}\,,\qquad
  &E_0^2&=1-2dv,\quad b=dZ/L,\quad L=v+dZ\,.
 \end{alignedat}
\end{equation}
Here $v$ denotes a scalar value at the surface. The program stores $L$ as \texttt{Q}. In the following calculation $H$ denotes a scalar numerator.
The regular surface has $1-2dv>0$. Define
\begin{align*}
 S_0&=vZ+d(vZ_d-Zv_d),\qquad P_1=vZ_u-Zv_u,\qquad S=S_0+uP_1\,,\\
 C_z&=1-2dv+(1-d)(v+{\mathscr D} v)\,.
\end{align*}
Direct differentiation gives
\begin{equation}
 b_\kappa=(1-d)S/L^2,\qquad
 \partial_\kappa\log(1+z_c)=C_z/(1-2dv)\,.
 \label{kingall:slope}
\end{equation}

As~$a\downarrow0$ the leading part of the scaled determinant is proportional to~$b_\kappa$. At a peak this term vanishes. We separate off a multiple of the slope and factor~$u$ out of the remainder. The sign at the peak for~$u>0$ then depends on a numerator~$H$ which we can bound away from zero even on the edge~$u=0$.
\begin{equation}
 \boxed{\displaystyle
 \frac{a{\mathcal J}}{N^2}=\left(\frac{1}{2}+\frac{3Tu}{8}\right)b_\kappa
             +\frac{u\,H}{8WL^2}}\,.\label{kingall:split}
\end{equation}
The numerator~$H$ involves no division by~$u$ and is given by
\begin{equation}
 \begin{split}
 H=(1-d)\big\{&2WP_1+8W[d(v_dZ_u-Z_dv_u)-Zv_u]\\
              &{}+4dW_dP_1-4W_u S_0\big\}-3dWS\,.
 \end{split}\label{kingall:H}
\end{equation}
To check~\eqref{kingall:split}, write~$F=\sqrt W\,v$, $G=\sqrt W\,Z$ and replace the second row of the Jacobian in~\eqref{kingall:det} by the derivatives of~$N-M$. After extracting the prefactors in~\eqref{kingall:scale}, the columns for~$T\partial_\kappa$ and~$a\partial_a$ are
\begin{equation*}
 \binom{F/4+{\mathscr D} F}{5G/4+{\mathscr D} G},\qquad
 \binom{-F/2+uF_u}{-G/2+uG_u}\,.
\end{equation*}
Let~$\Delta_0$ be the determinant of these columns, so~$a\mathcal J/N^2=(1-d)\Delta_0/(WL^2)$. The constant part of the second column contributes~$WS/2$ to~$\Delta_0$. The two terms proportional to~$(F_u,G_u)$ give zero when paired with each other. Thus
\begin{align*}
 \Delta_0&=\tfrac{1}{2} WS+uB_0\,,\\
 B_0&=\tfrac{1}{4}(FG_u-5GF_u)+d(F_dG_u-G_dF_u)\,.
\end{align*}
Expanding the derivatives of~$\sqrt W$ gives
\begin{align*}
 8B_0={}&2WP_1+8W\bigl[d(v_dZ_u-Z_dv_u)-Zv_u\bigr]\\
        &{}+4dW_dP_1-4W_uS_0\,.
\end{align*}
Thus~$H=8(1-d)B_0-3dWS$ by~\eqref{kingall:H}. Substitution of~\eqref{kingall:slope} gives~\eqref{kingall:split}. The coefficient~$3/8$ is a convenient choice for the sign test.

\begin{proposition}[Interval inequalities]\label{kingall:sign}
Throughout~$\mathcal A$ one has~$W,L,C_z,H>0$. On the two outer edges~$d=171/512$ or~$u=7$, one has~$S<0$. Everywhere in~$\mathcal A$ where~$S=0$, one has~${\mathscr D} S<0$.
\end{proposition}

Sections~\ref{kingall:static} and~\ref{kingall:validation} prove these inequalities by interval arithmetic, including the normalized axes. On each closed cell whose enclosure of~$S$ contains zero, we bound~$\mathscr D S$ from above by a strictly negative number. This tests every possible stationary point without first locating the curve~$S=0$.

\begin{proof}[Proof of Theorem~\ref{king:all-shapes}]
Fix~$a>0$. Since the King profile is analytic with positive derivative on $[0,a]$, we may take $a_0=a$ in Proposition~\ref{weak:observables}. The weak-field factorization gives $b=\kappa W_0(\kappa,a)$ with $W_0$ continuously differentiable and $W_0(0,a)>0$. Thus~$b_\kappa>0$ initially. The ray reaches an outer edge at~$d_e=\min(171/512,7/a)$, where the derivative is negative. Each zero before exit satisfies
\begin{equation*}
 b_{\kappa\kappa}=\frac{(1-d)^2}{dL^2}{\mathscr D} S<0\,.
\end{equation*}
Every zero is a downward crossing, so there is exactly one. It is the first strict maximum, with~$\kappa_b<-\log(1-d_e)$. By~\eqref{kingall:slope} the redshift from the centre to infinity is strictly increasing up to the exit, preserving the order and nondegeneracy of the peak.

On the entire interval up to and including this peak, both terms in~\eqref{kingall:split} are nonnegative and the second is strictly positive since~$u>0$. Continuity supplies a short interval beyond the peak on which~${\mathcal J}>0$ still holds. Apply Lemma~\ref{kingall:transmit} up to a point in that interval. The high-field negative direction on this same branch follows from~Lemma~\ref{king:same-branch-negative}, and~Theorem~\ref{lin:mode-count} turns the negative index into growing radial modes. This proves the strict separation and finiteness of the onset.
\end{proof}

\paragraph{An explicit choice for large King parameters.}
The signs in Proposition~\ref{kingall:sign} also give admissible constants in Theorem~\ref{mod:thm:king-large-shape}. For~$a\geqslant126$ the ray exits at~$d_e=7/a$. Thus
\begin{equation*}
 \kappa_b(a)<-\log(1-7/a)<\frac{7}{a-7}<\frac8a,\qquad
 \frac9a\leqslant\frac1{14}\,.
\end{equation*}
On~$0<\kappa\leqslant9/a$, Theorem~\ref{pol:uniform-sr-gap} gives a lower bound of~$5/152>1/40$ for~$Q$ on the unit sphere of~$H_X$. Hence~$\kappa_*(a)\geqslant9/a$, and Theorem~\ref{king:all-shapes} gives finite onset. We may therefore take~$K=8$ and~$a_\infty=126$.

\section{Changing the microscopic law}
\label{kingall:neighbourhood}
\index{King law!nearby microscopic laws}
\index{response determinant!zero before a binding peak}

Fix a microscopic profile $\Phi$ on $[0,1]$ and extend it by zero to
$s\leqslant0$. We work in the class
\[
 \mathcal P=\{\Phi\in C^\infty([0,1]):\Phi(0)=0,\ \Phi'>0\}
\]
with the relative $C^3$ topology. Derivatives at the cutoff are from the
occupied side. For each profile we take $a=1$, so $f=A_0\Phi(\eta)$ with
$A_0>0$ fixed. For the response determinant we embed this sequence in
$f=A_0\Phi(a\eta)$ and evaluate at $a=1$. This local dilation only
requires arguments strictly below one on each finite depth interval.
We use the comparison profiles
\begin{equation}\label{kingall:signed}
 \Phi_\sigma(s)=
 \begin{cases}
  (e^{\sigma s}-1)/\sigma,&\sigma\ne0,\\
  s,&\sigma=0
 \end{cases}
 \qquad (0\leqslant s\leqslant1).
\end{equation}
For $\sigma>0$ the factor $1/\sigma$ is absorbed into the King
amplitude. At $\sigma=0$ the comparison star is the kinetic polytrope with~$k=1$.
Negative $\sigma$ still gives $\Phi_\sigma'=e^{\sigma s}>0$.

\Needspace{6\baselineskip}
\begin{proposition}[Neighbourhoods of King laws and the linear profile]
\label{kingall:near-law}
For each fixed $\sigma\geqslant0$ there is a neighbourhood of $\Phi_\sigma$
in $\mathcal P$ such that for each profile in this neighbourhood the sequence at~$a=1$
has a nondegenerate first binding maximum $\kappa_b$. For some
$\delta,\gamma>0$ common to this neighbourhood,
\[
 Q[g]\geqslant\gamma\|g\|_X^2\quad
 (g\in H_X,\quad 0<\kappa\leqslant\kappa_b+\delta).
\]
Thus the radial group is uniformly bounded on the accessible space
for all time on this interval. For $\sigma>0$ the gap holds on
$\mathcal V$ and the group bound holds on $X$.
\end{proposition}

\begin{proof}
We first identify the reference peak. For $\sigma>0$,
Theorem~\ref{king:all-shapes} and its proof give a strictly positive
slope at every depth before the peak and strictly negative curvature
at the peak. For $\sigma=0$, the normalized equations of
Sect.~\ref{kingall:static} with $u=0$ replace the exponential
factor $\Psi$ there by one. They give exactly the linear profile
with positive amplitude. Hence the same slope formula applies with
$\mathscr D=d\partial_d$. The weak slope is positive, and
Proposition~\ref{kingall:sign} on the closed edge $u=0$ gives a
negative exit slope and strictly negative curvature at every zero.
This also gives a unique first peak with no earlier horizontal
tangent for the linear profile.

\paragraph{Continuity on a positive compact interval.}
Fix a reference interval $[\kappa_0,K]$ with $\kappa_0>0$ small and
$K$ a little beyond the reference peak. Its right end will be chosen
inside the interval of the energy estimate. In each matter integral
use
\[
 \epsilon_v=1+(e^y-1)t,\qquad
 \eta=(1-e^{-y})(1-t),\qquad
 \Phi(\eta)=\eta\int_0^1\Phi'(\theta\eta)\,\dd\theta .
\]
The density $\rho$ and local number density $\nu$ are $y^{5/2}$
times occupied-side $C^2$ factors. For the pressure and $\rho-\nu$
the power is $7/2$. The factors vary continuously in $C^2$ with
$\Phi$ in $C^3$, since after extraction the integrands and their first
two derivatives in $y$ are bounded by a constant times
$t^{1/2}(1-t)$ on bounded $y$ intervals. The moments extended by zero
are therefore $C^2$ at the surface. The central integral equation of
Proposition~\ref{king:regular-sheet} is a uniform contraction on a
short interval. Indeed $m/r^3$ is a bounded average of $\rho$ and
the integration of $y'$ gains a factor $O(r^2)$ in the Lipschitz
estimate. Differentiating the fixed point twice, then using ordinary
differential equation dependence and transverse surface matching,
gives a common support bound and continuous dependence of $b$ in
$C^2([\kappa_0,K])$. The slope stays positive on every compact
interval strictly to the left of the reference peak. Strictly negative
curvature near the peak, together with opposite slopes on either side,
gives a unique nearby stationary point.

For the form comparison use $q=A_0\Phi'(\eta)/E_0$ in the occupied
region. Here $\Phi'$ has a common positive lower bound for nearby
profiles. In the fixed $L^2$ box of Sect.~\ref{resp:continuity-section}
the field maps converge in Hilbert--Schmidt norm and the gradients of
the two constraints converge in norm. The same bounds apply to any
fixed finite list of smooth angular Casimirs. Indeed the supports
converge almost everywhere, the weights on the occupied side are
bounded, and the integrated square of the field kernel near $r=0$
has the integrable majorant $Cr^3/r^2$. The exterior tail is bounded
by $C/r^2$. Thus the finite Gram matrix and, when it is invertible,
the corresponding constraint projection vary continuously in norm.

\paragraph{A common interval of small central depths.}
Normalize $\Phi'(0)=1$ by Sect.~\ref{weak:normalize}. Uniformly in
the neighbourhood, $\Phi(s)=s+O(s^2)$ and $\Phi'(s)=1+O(s)$ for
$0\leqslant s\leqslant1-e^{-\kappa}$. Use the scaling of
Sect.~\ref{weak:lane-section} with $y=\kappa Y$, a radial factor
$\kappa^{-3/4}$ and a momentum factor $\sqrt\kappa$.
The scaled density is $Y_+^{5/2}$ times a factor evaluated at
$\kappa Y_+$ with common value $c_\rho$ at zero. The pressure has
an extra factor $\kappa Y_+$. The factor bounds above therefore give
uniform convergence of the scaled equations to the same Lane--Emden
equation and uniform bounds on their first parameter derivatives.
The central contraction and the transverse Lane--Emden zero give a
common scaled support and a uniform bound for $\partial_\kappa Y$
in scaled coordinates. In $N-M$ use
$(e^\lambda-1)\nu-(\rho-\nu)$ before dividing out the additional
power of $\kappa$. Indeed, with $j=m/(\kappa r)$ the scaled mass
equation gives bounds for $j$ and $\partial_\kappa j$ at fixed
scaled radius, including the centre. The identity
\[
 \frac{e^\lambda-1}{\kappa}
 =\frac{2j}{\sqrt{1-2\kappa j}\,(1+\sqrt{1-2\kappa j})}
\]
therefore bounds the remaining metric factor and its derivative.
The surface terms vanish since the densities vanish there.
Proposition~\ref{weak:observables} now gives, by the same integral
calculation,
\[
 b/\kappa=W_{00}+O(\kappa),\qquad
 \partial_\kappa(b/\kappa)=O(1),\qquad W_{00}>0 .
\]
In particular the initial slope is uniformly positive.

Along any sequence of such profiles with $\kappa\to0$, the normalized
rescaled weights converge almost everywhere to the indicator of the
same limiting occupied set. The domination in
Sect.~\ref{app:sec:seed} applies on the common scaled box. The
field maps converge in Hilbert--Schmidt norm and the mass normals
converge in norm. The limiting mass-constrained gap in
Theorem~\ref{weak:seed} thus gives a common positive gap on
$\ker DM$ for $0<\kappa\leqslant\kappa_0$, after decreasing $\kappa_0$.
This argument uses the uniform moment bounds above and requires
only the stated occupied-side regularity.

\paragraph{Continuation through the peak.}
For $\sigma>0$ choose $K$ inside the two-constraint gap of
Theorem~\ref{king:all-shapes}. Compactness and the projection
continuity just proved preserve this gap for nearby profiles.
Equation~\eqref{kingall:group} then gives the group bound on $X$.

For $\sigma=0$, dilation of the linear profile changes only the
amplitude, so $a\mathcal J/N^2=b_\kappa/2$.
Before the peak the two-constraint gap follows by continuation from
the weak-field end as in Lemma~\ref{kingall:transmit}. At the peak the
form on $\mathcal V$ is nonnegative by continuity. Its radical has
dimension one by Proposition~\ref{resp:complete} since
$N_a=-N/(2a)\ne0$. As in the proof of
Theorem~\ref{mod:poly:thm:component17}, Lemma~\ref{resp:detect}
gives a smooth angular Casimir whose differential $\ell$ is
nonzero on a generator of that radical. The form has a positive gap
on $\mathcal V\cap\ker\ell$ by Corollary~\ref{resp:persistence}.
Freeze the Casimir function and take its differential at each nearby
star. The three gradients remain independent, so the gap persists
on their common kernel in a neighbourhood of the peak in depth and
profile. This kernel contains the corresponding $H_X$ by
Sect.~\ref{lin:accessible-section}. Choose $K$ inside that
neighbourhood and cover the remaining positive compact interval
by the two-constraint estimate. No continuity of the projection onto
$H_X$ is needed.

Combining the compact and weak-field intervals and shrinking the profile
neighbourhood leaves a common $\delta>0$ between the varying peak
and $K$. Energy conservation gives the asserted bound on $H_X$.
\end{proof}

Theorem~\ref{king:all-shapes} gives an interval of stability for each fixed shape. Could its length shrink to zero as the shape varies? On a bounded parameter interval, a finite cover preserves a common lower bound. For large~$a$ the peak moves into the weak field, where Theorem~\ref{pol:uniform-sr-gap} supplies a bound independent of the stellar radius.

\begin{corollary}[A uniform interval of stability beyond the first King maximum]\label{kingall:uniform}
There exist $\delta,\gamma,C>0$, independent of both $a>0$ and $A_0>0$,
such that on every fixed-$a$ King sequence
\[
 \kappa_*(a)\geqslant\kappa_b(a)+\delta,\qquad
 0<\kappa\leqslant\kappa_b(a)+\delta
 \ \Longrightarrow\
 Q|_{H_X}\geqslant\gamma I,\quad \sup_t\|U(t)\|_{X\to X}\leqslant C .
\]
\end{corollary}
\begin{proof}
For $a\geqslant 280$ the exit bound in Theorem~\ref{king:all-shapes} gives
$\kappa_b<-\log(1-7/a)\leqslant1/39$. Thus the whole interval up to
$\kappa_b+1/28$ lies below $1/14$, where
Theorem~\ref{pol:uniform-sr-gap} applies. For $0\leqslant a\leqslant280$ the
normalized profiles~\eqref{kingall:signed} form a compact arc in $C^3$.
Take a finite subcover of the neighbourhoods in
Proposition~\ref{kingall:near-law}, including the neighbourhood of the
linear profile. Use the smallest gaps and extensions, also taking the
minimum with $1/40$ and $1/28$, respectively. Amplitude similarity
preserves the bounds. The exit estimate
$\kappa_b<-\log(1-171/512)$ bounds all these depths by one.
Apply Lemma~\ref{lin:field-uniform} and Theorem~\ref{lin:stability-levels}.
At the linear limit the auxiliary form can be singular at the peak;
the common lower bound is on the accessible space.
\end{proof}

\begin{corollary}[Small fixed dilation of a profile with a simple zero at the cutoff]
\label{kingall:small-dilation}
For each $\Phi\in\mathcal P$ there exists $\alpha_*(\Phi)>0$ such
that every sequence $f=A_0\Phi(\alpha\eta)$ with $a=\alpha$ fixed and
$0<\alpha<\alpha_*(\Phi)$ has a nondegenerate first binding maximum
and a uniform accessible gap from the weak-field end through an interval
beyond that maximum.
\end{corollary}
\begin{proof}
The mean value theorem and differentiation give
\[
 \left\|\frac{\Phi(\alpha s)}{\alpha\Phi'(0)}-s
 \right\|_{C^3([0,1])}=O_\Phi(\alpha).
\]
The second and third derivatives carry factors $\alpha$ and
$\alpha^2$, respectively. Apply Proposition~\ref{kingall:near-law}
at the linear profile and restore the amplitude using
Sect.~\ref{weak:normalize}.
\end{proof}

\Needspace{12\baselineskip}
\begin{proposition}[A zero of the determinant before the peak]
\label{kingall:early-zero}
For negative $\sigma$ sufficiently close to zero in~\eqref{kingall:signed}
the determinant for the positive dilation $a$ at $a=1$ changes
sign simply at a depth $\kappa_J(\sigma)$ satisfying
\[
 0<\kappa_J(\sigma)<\kappa_b(\sigma).
\]
The derivative of the binding fraction with respect to depth is positive there. The energy form on the accessible subspace remains
coercive from the weak-field end through an interval beyond the peak.
\end{proposition}
\Needspace{26\baselineskip}
\begin{proof}
For the scaled law $\Phi_\sigma(a\eta)=a\eta\Psi(\sigma a\eta)$
use $\Psi(s)=(e^s-1)/s$ with the removable value $\Psi(0)=1$.
The scale of $M$ in~\eqref{kingall:scale} is still
$c_0d^{1/4}a^{-1/2}$, and the normalized arguments now use
$u=\sigma a d$. Thus $a\partial_a$ on the normalized functions
is $u\partial_u$, with the separate contribution $-1/2$ from
the prefactor. Repeating the determinant identity
\eqref{kingall:split} gives
\[
 \frac{a\mathcal J}{N^2}
 =\left(\frac{1}{2}+\frac{3Tu}{8}\right)b_\kappa+uR(d,u),
 \qquad R(d,u)=\frac{H}{8WL^2}.
\]
The differentiation is in $a$ at fixed $\sigma$. Near the linear
peak the holomorphic construction of
Sect.~\ref{kingall:validation} extends through $u=0$.
Proposition~\ref{kingall:sign} gives $R(d,0)>0$ on the closed
edge. We need no numerical enclosure on a negative interval of $u$.

Write $\kappa_0^b$ for the peak at $\sigma=0$,
$d_0=1-e^{-\kappa_0^b}$ and $b_0''=b_{\kappa\kappa}(\kappa_0^b,0)<0$,
using $(\kappa,\sigma)$ as coordinates at $a=1$. At this point the
two functions $b_\kappa$ and $a\mathcal J/N^2$ have respective
depth derivatives $b_0''$ and $b_0''/2$. Applying the implicit
function theorem to their zeros and subtracting the derivatives
with respect to $\sigma$ gives
\[
 \kappa_J(\sigma)-\kappa_b(\sigma)
 =-\frac{2d_0R(d_0,0)}{b_0''}\,\sigma+O(\sigma^2).
\]
The coefficient is positive. The simple zero therefore comes before
the peak for small negative $\sigma$. At the peak the determinant
has the sign of $uR<0$. Proposition~\ref{kingall:near-law} at the
linear profile identifies the continued peak as the first one and
gives the intervening slope and accessible gap.
\end{proof}

The zero in Proposition~\ref{kingall:early-zero} concerns the
compression to $\mathcal V$. A growing mode requires a negative
direction satisfying the full dynamical constraints.
Chapter~\ref{ch:early} constructs such a direction before the first
binding peak for a different fixed microscopic law
(Theorem~\ref{early:main}). Both conclusions concern fixed-$a$ sequences. Chapter~\ref{mod:continuation} returns to the separate
question of continuing the fixed-number graph.

\addtocontents{toc}{\protect\newpage}
\chapter[Radial Instability Before the First Binding Maximum]{Radial Instability Before\\the First Binding Maximum}\label{ch:early}
\begingroup
\newcommand{\earlyavg}[1]{\left\langle#1\right\rangle}
\allowdisplaybreaks[1]

\index{binding energy!instability before the first maximum}
\index{weak binding energy hypothesis!fixed-$a$ sequences}
On the fixed-$a$ King sequence of Chapter~\ref{mod:king}, radial stability persists beyond the first binding maximum. How much of this conclusion survives a change of microscopic law? We shall construct a fixed-$a$ sequence on which the binding fraction increases strictly from the weak-field end to its first maximum, yet one of the stars on this rising part has an exponentially growing radial mode.

The weak binding energy hypothesis of G\"unther, Straub, and Rein~\cite[Sect.~1.1]{GSRbinding2021} predicts stability up to the first maximum on a redshift sequence. Their examples of stability beyond the maximum bear on the strong hypothesis. Later tests on 2000 energy profiles gave numerical support to the weak hypothesis~\cite[Sect.~4]{StraubWolfschmidt2024}. The convention $(N-M)/M=b/(1-b)$ used in those tests preserves the sign of the slope and the location of every maximum. We address the weak hypothesis for the radial linearized evolution.

\section{A growing mode before the first maximum at fixed~\texorpdfstring{$a$}{a}}\label{early:statement}

Use the normalization $\mu(\infty)=0$ and put $a=1$ and $A_0=3/(16\pi^2)$. The equilibrium prescription is
\begin{equation}
 f=A_0\Phi(\eta),\quad\; \eta=1-E/E_0,\quad\;
 E=e^\mu\epsv,\quad\; y=\log E_0-\mu,\quad\; \kappa=y(0).
 \label{early:law}
\end{equation}
We set $\Phi=0$ for nonpositive arguments. Regularity of $\Phi$ on $[0,1]$ always refers to its occupied-side formula. The amplitude and that formula are fixed as $\kappa$ varies. Matching to vacuum determines $E_0$. Particle number $N$ is conserved in the motion of a star and can vary along this sequence. Write
\[
 b=1-M/N,\qquad z_c=e^{-\mu(0)}-1,\qquad
 K=\frac{753}{2000},\qquad K_{\rm end}=\frac{39}{100}.
\]
Here~$z_c$ is the redshift from the centre to infinity. The test star has depth~$K=0.3765$. To locate the first maximum we use the interval~$I$ and two rational depths~$a_-,a_+$ in its interior. The shape parameter~$a$ remains equal to one.
\begin{equation}
 I=[0.377779,0.377780],\quad
 a_-=0.377779750,\quad a_+=0.377779770.
 \label{early:bracket}
\end{equation}

\Needspace{6\baselineskip}
\begin{theorem}[Instability before the first binding maximum]\label{early:main}
There is a polynomial $\Phi\in\mathbb Q[s]$ with $\Phi(0)=0$ and $\Phi'>0$ on $[0,1]$ with the following properties along~\eqref{early:law}. Each $\kappa>0$ gives a regular compact isotropic star. The central redshift satisfies $z_c'>0$ on $(0,K_{\rm end}]$. The first binding maximum occurs at a depth $\kappa_b$ with
\begin{gather*}
 0.3765=K<0.377779750<\kappa_b<0.377779770,\\
 \begin{alignedat}{2}
 b''(\kappa)&<-0.69\qquad &&(\kappa\in I),\\
 b'(\kappa)&>0\qquad &&(0<\kappa<\kappa_b),\\
 b'(\kappa)&<0\qquad &&(\kappa_b<\kappa\leqslant K_{\rm end}).
 \end{alignedat}
\end{gather*}
At $K<\kappa_b$ the linearized equation has a nonzero dynamically accessible radial mode $e^{\sigma t}g$ in the kinetic energy space with $\sigma>0$. For every sufficiently large fixed integer~$j$, the analytic law~\eqref{early:smooth} gives regular compact isotropic stars at every positive depth, with the same bounds on the first derivatives of~$z_c$ and~$b$, the second derivative of~$b$ and the location of the first maximum. At~$K$ it admits a dynamically accessible growing radial mode as above.
\end{theorem}

Since~$z_c'>0$, the unstable star also precedes the first maximum when we order the stars by redshift from the centre to infinity. The maximum remains strict and nondegenerate. The depth~$K$ gives an upper bound on the onset of linear instability. The precise onset and the subsequent nonlinear evolution are undetermined by this test. The proof gives existence without an explicit polynomial degree or threshold for~$j$. Corollary~\ref{early:exact} will give a smooth microscopic law exactly linear near the cutoff, as allowed in~\cite[Eq.~(2.10)]{StraubWolfschmidt2024}.

We concentrate the derivative of $\Phi$ near two energies. The slope of the binding curve depends on a single combination of the changes in the two particle counts. A perturbation can displace the two populations by different amounts. This freedom allows us to make the perturbation energy negative while the binding fraction is still increasing. We first compute both signs for a measure with two atoms, then smooth the measure before applying the radial evolution theorem.

\section{Static stars and superposed energy layers}\label{early:static}

Let $\rho=\int\epsv f\,\dd v$ and $p=\int |v|^2 f/(3\epsv)\,\dd v$. Write~$\varrho=4\pi\rho$, $P=4\pi p$ and~$\nu=4\pi\int f\,\dd v$. The enclosed mass~$m$ and number~$\mathcal N$ satisfy
\begin{equation}
 m'=r^2\varrho,\qquad
 y'=-\frac{m/r+r^2P}{rD},\qquad
 \mathcal N'=\frac{r^2\nu}{\sqrt D},\qquad D=1-2m/r=e^{-2\lambda}\,.
 \label{early:staticode}
\end{equation}
In~\eqref{early:staticode} primes are radial, $m(0)=\mathcal N(0)=0$, and the surface~$R$ is the first zero of~$y$. Then~$M=m(R)$, $N=\mathcal N(R)$ and~$E_0=\sqrt{D(R)}$.

For a finite positive measure~$\beta$ on~$[0,1]$, set~$\Phi(\eta)=\beta([0,\eta))$ on the positive side. Each layer contributes a constant distribution up to its own energy cutoff. The layer labelled by~$\xi$ fills the ball in momentum space with
\begin{equation*}
 e_\xi=e^y(1-\xi),\qquad u=\sqrt{(e_\xi^2-1)_+}\,.
\end{equation*}
All layer kernels are zero for~$e_\xi\leqslant1$. The moments are obtained by integrating the following kernels against~$\dd\beta(\xi)$.
\begin{equation}
 \nu_\xi=u^3,\qquad
 \varrho_\xi=3\int_0^u t^2\sqrt{1+t^2}\,\dd t,\qquad
 P_\xi=\int_0^u \frac{t^4}{\sqrt{1+t^2}}\,\dd t\,.
 \label{early:layer}
\end{equation}
Indeed, each ball contributes a constant phase density of~$3/(16\pi^2)$ per unit weight. Integration of~$(t^3\sqrt{1+t^2})'$ and differentiation in~$y$ give
\begin{equation}
 \varrho_\xi+P_\xi=e_\xi u^3,\qquad
 (\nu_\xi)_y=3e_\xi^2u,\qquad
 (\varrho_\xi)_y=3e_\xi^3u,\qquad
 (P_\xi)_y=e_\xi u^3\,.
 \label{early:momder}
\end{equation}
These derivatives are jointly continuous in~$(y,\xi)$, even as a new layer appears at the centre.

\index{energy layers!two-layer distribution}
Take $\xi_0=0$ and set
\begin{equation}
 h=\frac{3}{25},\qquad \xi_1=1-e^{-h},\qquad
 \beta_*=\delta_0+14\delta_{\xi_1}.
 \label{early:reference}
\end{equation}
In this two-layer model the two atoms of $\beta_*=\dd\Phi_*$ give the profile
\[
 \Phi_*(\eta)=\mathbf 1_{\{\eta>0\}}+14\,\mathbf 1_{\{\eta>\xi_1\}}.
\]
The second momentum ball lies inside the first and opens precisely where $y>h$. These are two contributions to the same distribution of particles. The occupied density in the smaller ball is $15A_0$.

Figure~\ref{fig:layer-balls} shows the two balls in momentum space at the centre of the test star, where $y=K$. At sufficiently small momentum both layers contribute to the phase density.
\begin{figure}[htbp]
\centering
\begin{tikzpicture}[font=\small,>=Latex]
  \node at (3,4.36) {\textbf{Distribution in energy}};
  \node at (9.95,4.36) {\textbf{Momentum section}};
  \begin{scope}[shift={(0.45,0.35)}]
    \draw[EVguide,->] (-.55,0)--(5.9,0) node[right] {$\eta$};
    \draw[EVguide,->] (0,-.14)--(0,3.42) node[above] {$\Phi$};
    \draw[EVguide,dotted] (2,0)--(2,3) (0,3)--(2,3);
    \draw[linkblue,very thick] (-.55,0)--(0,0) (0,.2)--(2,.2) (2,3)--(5.53,3);
    \foreach \x/\y in {0/0,2/.2} \fill[linkblue] (\x,\y) circle(1.65pt);
    \foreach \x/\y in {0/.2,2/3} \draw[linkblue,fill=white] (\x,\y) circle(1.65pt);
    \node[below] at (0,-.05) {$0$};
    \node[below] at (2,-.05) {$\xi_1$};
    \node[left] at (0,.23) {$1$};
    \node[left] at (0,3) {$15$};
    \draw[EVaccent,densely dashed,thick]
       (0,0) .. controls (.1,.03) and (.12,.17) .. (.44,.18)
       -- (1.42,.23) .. controls (2.14,.27) and (1.86,2.83) .. (2.63,2.87)
       -- (5.53,3.14);
    \node[linkblue,above] at (4.2,3.17) {$\Phi_*$};
    \node[EVaccent] at (4.25,1.7) {smoothing};
    \draw[EVaccent,->] (3.2,1.76)--(2.13,1.96);
  \end{scope}
  \begin{scope}[shift={(9.95,2.13)}]
    \filldraw[fill=EVpale,draw=linkblue,thick] (0,0) circle(1.84);
    \filldraw[fill=EVwarm,draw=EVaccent,thick] (0,0) circle(1.42131745);
    \node at (0,0) {$1+14$};
    \node at (0,1.625) {$1$};
    \node[below] at (0,-1.84) {$y=K$};
  \end{scope}
\end{tikzpicture}
\caption{A second jump at $\xi_1=1-e^{-3/25}$ adds a smaller ball
of weight $14$ inside the ball of weight $1$. At $y=K>3/25$ the radii are
$\sqrt{e^{2(K-3/25)}-1}$ and $\sqrt{e^{2K}-1}$, respectively.
The dashed line only illustrates smoothing.}
\label{fig:layer-balls}
\end{figure}
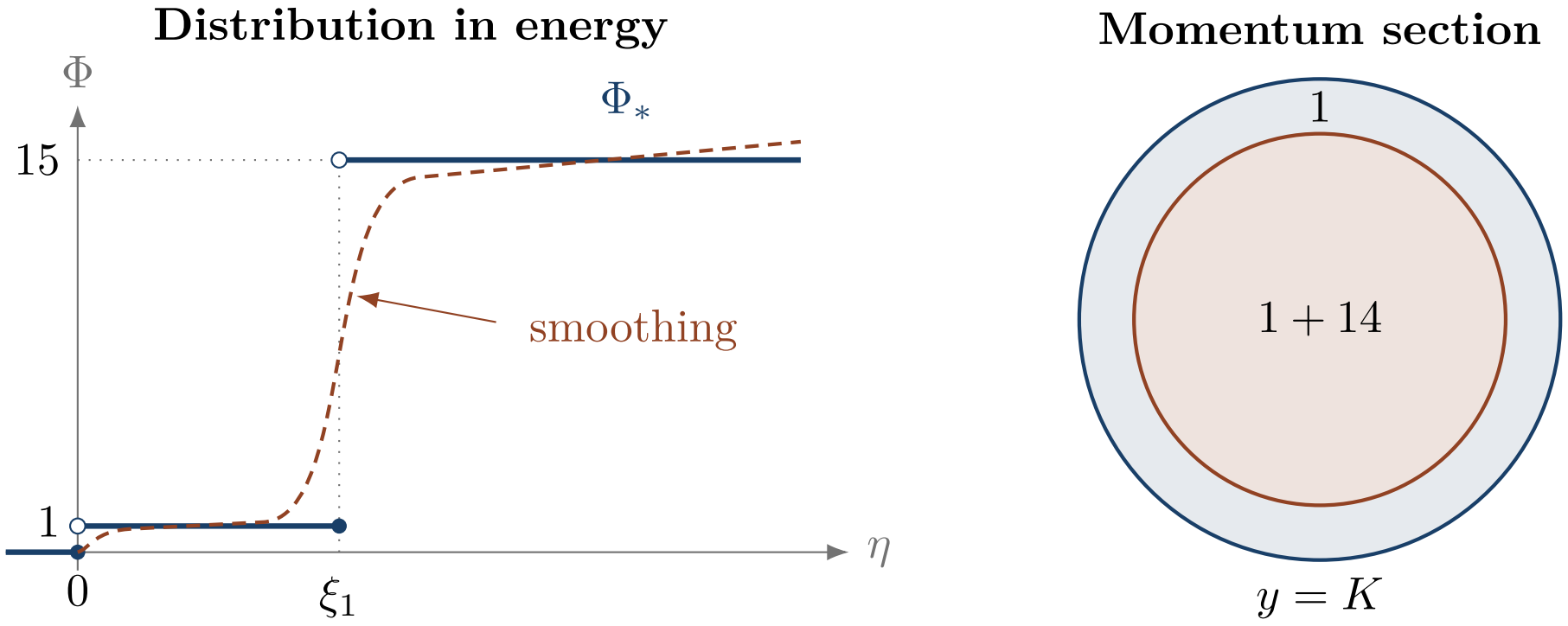

Let $N_i$ be the proper particle number of layer $i$, including its weight, and put $E_i=E_0(1-\xi_i)$. Write $\nu_i,\varrho_i$ for the weighted contributions. Then
\begin{equation}
 M_\kappa=\sum_i E_i (N_i)_\kappa,\qquad
 Nb_\kappa=\sum_i(M/N-E_i)(N_i)_\kappa.
 \label{early:layer-law}
\end{equation}
Indeed, at fixed radius~\eqref{early:momder} gives $(\varrho_i)_\kappa=e^{-\mu}E_i(\nu_i)_\kappa$ and $\sum_i E_i\nu_i=e^\mu(\varrho+P)$. The proper volume contributes $\lambda_\kappa=e^{2\lambda}m_\kappa/r$. Using $\mu'+\lambda'=re^{2\lambda}(\varrho+P)$ we find
\begin{align*}
 \sum_i E_i\partial_\kappa(r^2 e^\lambda\nu_i)
 &=e^{\mu+\lambda}\big[m_\kappa'+r^2(\varrho+P)\lambda_\kappa\big]\\
 &=\partial_r(e^{\mu+\lambda}m_\kappa).
\end{align*}
All density traces at their respective edges vanish. Integration gives the first identity in~\eqref{early:layer-law}, since $\mu+\lambda=0$ at $R$. The second follows from $N=N_0+N_1$. Here the energies multiply the number derivatives at the current star.

To illustrate the cancellation at $K$, we integrate the two-layer model numerically and obtain
\begin{alignat*}{2}
 M/N&\simeq0.96516,\qquad &E_0&\simeq0.94342,\qquad N\simeq0.08712,\\
 (N_0)_\kappa&\simeq-0.21572,\qquad &(N_1)_\kappa&\simeq0.03712 .
\end{alignat*}
Both coefficients $M/N-E_i$ are positive. The outer population decreases and the inner one increases. With rounding after evaluation, their contributions to $b_*'(K)$ are
\[
 \underbrace{-0.0538270}_{i=0}
 \;+\;\underbrace{0.0547109}_{i=1}
 \simeq 0.0008839 .
\]
The near cancellation suggests testing a perturbation that acts differently at the two cutoff energies. For the proof of the sign we use the interval bounds in Appendix~\ref{app:layers-check}, obtained both by varying~\eqref{early:staticode} directly and by using~\eqref{early:layer-law}.

\begin{lemma}[Continuity under concentration of layers]\label{early:compact}
For $\beta_*$ and for every occupied-side $C^\infty$ law with $\Phi(0)=0$, $\Phi'>0$ on $[0,1]$, system~\eqref{early:staticode} gives a unique regular compact background at each positive depth. If $\dd\Phi_j\rightharpoonup\beta_*$ weakly on $[0,1]$, then the observables $R,M,N,b,z_c$ of such smooth laws converge in $C^1$ on every compact interval of positive depths to those of $\beta_*$. The same continuity holds when the limiting measure is the derivative of any of the indicated smooth laws.
\end{lemma}
\begin{proof}
The mass equation gives the centre formula
\begin{equation}
 \frac{m(r)}{r^3}=\int_0^1 t^2\varrho(y(rt))\,\dd t .
 \label{early:average}
\end{equation}
On bounded~$y$ intervals the kernels in~\eqref{early:layer} and~\eqref{early:momder} range over compact subsets of~$C([0,1])$. Finite uniform nets and bounded total masses give uniform convergence of the moments and their first derivatives. This includes the zero extension to vacuum. Eliminating~$m$ by integration, the right side of the integral equation for~$y$ has Lipschitz constant~$O(r_0^2)$ on a short interval~$[0,r_0]$ around the central value. Indeed a difference of enclosed masses is bounded by~$Cr^3\|\Delta y\|_\infty$. The same estimates on the differentiated equation give continuous dependence of the central response, uniformly for the laws under consideration.

Inside matter~$y$ decreases and~$r^3\varrho\leqslant3m$. Hence~$\lambda'\leqslant2\mu'$ and~$D\geqslant e^{-4\kappa}$. There can be no finite-radius breakdown while~$y>0$. If the profile stayed positive, its limit would have to vanish by the mass equation. Near zero we have~$\varrho\geqslant c y^n$, with~$n=3/2$ for~\eqref{early:reference} and~$n=5/2$ for a simple cutoff, by~\eqref{early:layer} or direct integration in momentum space. Thus~$-y'\geqslant m/r^2\geqslant c' r y^n$ implies~$y=O(r^{-2/(n-1)})$. This contradicts~$y(r)\geqslant m(r_0)/r$. At the finite surface~$y'=-M/(R^2D(R))<0$.

Away from the centre continuous dependence of the first-order system and its variational equation now gives~$C^1$ convergence of the surface observables by transversality. Use a common interval extending slightly into vacuum near each reference star and take a finite cover of the compact depth interval. The positive minimum of~$N$ there permits division.
\end{proof}

\section{A dynamically accessible perturbation of negative energy}\label{early:dynamics}

On each smooth star let $w=x\cdot v/r$, $\Omega=\{E<E_0\}$ and
\[
 q=-\partial_E f=A_0\Phi'(\eta)/E_0,\quad
 X=L^2_{\sph}(\Omega,e^\lambda q^{-1}\dd x\,\dd v),\quad
 H=\overline{\Ran\Bop}^{\,X}.
\]
The assumptions of Sect.~\ref{lin:transport-section} hold for each such star. The distribution has zero trace, $q$ is positive and bounded on the occupied side, and the momentum support is bounded. In the interior the momentum integrals are smooth in $y>0$ by rescaling each ball to the unit ball. Formula~\eqref{early:average} and the equation for $\dd y/\dd(r^2)$ bootstrap smoothness in $r^2$ at zero. At the surface the moments and their first derivatives vanish by~\eqref{early:momder}, giving the regular $C^2$ metric across the matching radius. These bounds may depend on the law.

By Theorem~\ref{lin:mode-count} a single $g\in H$ with $Q[g]<0$ implies that the generator has a positive real eigenvalue. Indeed $n^-(Q|_H)\geqslant1$, and for the resulting mode vector $g_\sigma$ the evolution of Proposition~\ref{lin:closed-group} gives
\[
 g_\sigma=\sigma^{-1}\Bop\mathcal Lg_\sigma\in\Ran\Bop.
\]
Conservation gives $Q[g_\sigma]=e^{2\sigma t}Q[g_\sigma]$ for all $t$, so the mode itself has zero energy. The negative energy of the test vector establishes the existence of the mode. We will use the corrected transport~\eqref{lin:corrected}, the flux~\eqref{lin:flux} and the quadratic form~\eqref{var:energy-form}. All three applications are to smooth stars. The limiting step distribution has a nonzero cutoff trace and falls outside this argument.

\subsection{An energy integral continuous at atomic measures}

Let~$L=|x\times v|^2$ and take the odd generating function
\begin{equation*}
 \psi=q\,rw F(r,\eta,L),\qquad g=\Bop\psi,\qquad
 \dot F=r\partial_r F\big|_{\eta,L}\,,
\end{equation*}
where $F$ is smooth in $(r^2,\eta,L)$ on the compact range in question. The factor $rw=x\cdot v$ is regular at the centre. Since $q,\eta,L$ are invariant under transport along the fixed background geodesics, both $\psi$ and $T\psi$ are bounded by a constant times $q$ on $\Omega$. Both are therefore in $X$. To see the domain assertion directly, multiply $\psi$ by smooth functions of $\eta$ taking values in $[0,1]$, vanishing near zero and converging pointwise to one for $\eta>0$. These cutoffs commute with $T$, so the approximants converge in its graph norm. The correction in~\eqref{lin:corrected} is bounded, whence $\psi\in D(\Bop)$ and $g\in\Ran\Bop$. Set
\begin{equation*}
 \tau=r\mu',\qquad \ell=r^2/D,\qquad
 A=4\pi e^\mu\int q w^2 F\,\dd v\,.
\end{equation*}
Using~$p_\psi=0$, $j_\psi=r e^{-\mu}A/(4\pi)$ and~$\{rw,E\}=e^\mu(|v|^2/\epsv-\tau\epsv)$ gives
\begin{equation}
 \frac{g}{q}=-e^{\mu-\lambda}\epsv
 \left[\left(\frac{|v|^2}{\epsv^2}-\tau\right)F+
 \frac{w^2}{\epsv^2}(\dot F-\ell A)\right],\qquad
 m_g=-r^3e^{-\lambda}A\,.
 \label{early:pert}
\end{equation}
In particular the exterior contribution to the field energy vanishes for this perturbation.

Write $c=w/|v|$ and $\earlyavg{B}=\tfrac{1}{2}\int_{-1}^1 B(c)\,\dd c$. In a layer evaluate $F$ and $\dot F$ at $\eta=\xi$ and $L=r^2u^2(1-c^2)$. Put $V_\xi=u^2/e_\xi^2$ on its occupied part. Changing from the momentum magnitude to $\xi$ gives
\[
 4\pi e^\mu\int q B\,\dd v
 =3\int e_\xi u\earlyavg{B}\,\dd\beta(\xi),\qquad \dd\beta=\Phi'(\xi)\,\dd\xi.
\]
Indeed $|\dd\xi|=e^{-y}|v|\dd|v|/\epsv$ along a ray. Thus
\begin{equation}
 A=3\int e_\xi u^3\earlyavg{c^2 F}\,\dd\beta(\xi),\qquad
 B_\xi=(V_\xi-\tau)F+V_\xi c^2(\dot F-\ell A).
 \label{early:avg}
\end{equation}
Inserting~\eqref{early:pert} into the two terms of $Q[g]$ gives $Q[g]/E_0=\mathcal Q(\beta)$, where
\begin{equation}
 \mathcal Q(\beta)=\int_0^R r^2 e^{-y}\sqrt D
 \left\{3\int e_\xi^3u\earlyavg{B_\xi^2}\,\dd\beta(\xi)
              -\ell(1+2\tau)A^2\right\}\dd r .
 \label{early:energy}
\end{equation}
The field term comes from $m_g^2=r^6D A^2$, multiplied by $e^{\mu+3\lambda}(1+2\tau)/(r^2E_0)$ and divided by the common radial weight. All inactive kernels in~\eqref{early:avg}--\eqref{early:energy} are zero.

The factor~$q$ in the generator~$\psi$ leaves a single power of~$q$ in the kinetic integrand, since~$g^2/q=q(g/q)^2$. The change of variables absorbs this factor into~$\dd\beta$. The flux~$A$ is itself an integral against this measure. Thus~\eqref{early:energy} defines a scalar integral even for~$\beta_*$, where the two values of~$F$ at the atoms enter the same gravitational field.

For a fixed positive depth, $\mathcal Q(\dd\Phi_j)\to\mathcal Q(\beta_*)$ under the hypotheses of Lemma~\ref{early:compact}. Indeed, on a common bounded radial interval the backgrounds, $D,\tau$ and~$\ell$ converge uniformly and~$D$ is bounded below. The factors~$u^3$ and~$u$ make the respective kernels continuous at an opening layer. First apply the finite-net argument to~\eqref{early:avg}, then to the square in~\eqref{early:energy} with the convergent flux. This argument uses the full mass of the limiting atom at zero. The same proof gives continuity at a smooth limiting law.

\subsection{Choice of generating function}

We may prescribe the values of $F$ independently at the two atoms of $\beta_*$. We use two radial functions with linear dependence on $L$ and interpolate between them in energy. For~$i=0,1$ put~$z_0=9/50$, $z_1=3/10$, $s_i=(r^2-z_i)/(r^2+z_i)$, and set
\begin{equation}
 F_i(r,L)=\frac{a_i+b_i s_i+c_i s_i^2+L(d_i+e_i s_i+f_i s_i^2)}{128}\,,
 \label{early:trial}
\end{equation}
where the matrix with rows $(a_i,b_i,c_i,d_i,e_i,f_i)$ is
\begin{equation*}
 \begin{pmatrix}
 150&-11&-43&-842&-367&282\\
 130&-52&-68&-469&-659&-378
 \end{pmatrix} .
\end{equation*}
Use~$F=(1-\eta/\xi_1)F_0+(\eta/\xi_1)F_1$ on every smooth star. We found these coefficients by searching a finite trial space. The proof uses only the displayed choice. We compute the radial derivative using~$r\partial_r s_i=1-s_i^2$, holding~$L$ fixed until after differentiation. We then substitute the angular variable.

\begin{proposition}[Two-layer inequalities]\label{early:finite}
For the auxiliary measure~\eqref{early:reference}, differentiation in central depth gives
\begin{alignat*}{2}
 b_*'&>0.00088\qquad && (0<\kappa\leqslant K),\\
 b_*'&>5\cdot10^{-7}\qquad && (K\leqslant\kappa\leqslant\min I),\\
 b_*'&<-1.6\cdot10^{-7}\qquad && (\max I\leqslant\kappa\leqslant0.39),\\
 (\log(1+z_{c,*}))'&>0.748\qquad && (0<\kappa\leqslant0.39).
\end{alignat*}
In addition $b_*'(K_{\rm end})<-0.0036$ and
\begin{gather*}
 b_*'(a_-)>5.9\cdot10^{-9},\qquad b_*'(a_+)<-7.6\cdot10^{-9},\\
 -0.6912<b_*''(\kappa)<-0.6907\qquad(\kappa\in I).
\end{gather*}
At~$\kappa=K$ the integral~\eqref{early:energy} with~\eqref{early:trial} satisfies
\begin{equation*}
 -2.376018\cdot10^{-5}<\mathcal Q(\beta_*)<-2.376017\cdot10^{-5}\,.
\end{equation*}
\end{proposition}

Appendix~\ref{app:layers-check} proves these bounds for the two-layer distribution. The positive lower bounds on~$b_*'$ through~$\min I$ exclude any earlier peak. Inside~$I$ the strict decrease of~$b_*'$ turns the two signs at~$a_-,a_+$ into a bracket for its unique zero. To obtain instability we need the sign of~$\mathcal Q$ at just one depth, namely~$K$. We now transfer these signs to a single smooth law.

\section{Smoothing without an earlier maximum}\label{early:smoothing}

On compact depth intervals bounded away from zero, Lemma~\ref{early:compact} already transfers strict first-derivative inequalities. An earlier maximum could still approach zero as the outer layer narrows. Indeed, a star of depth~$\kappa$ samples the law only up to~$\eta=1-e^{-\kappa}$. This entire interval can lie within the transition from zero to the first plateau. We choose a smoothing whose logarithmic slope changes little when we multiply a small energy deficit by a fixed factor. Every joint limit of small depth and narrow layers then has a Lane--Emden subsequence with strictly positive limiting binding slope.

\subsection{Rescaled profiles near the cutoff}

For integers~$j\geqslant2$ define, on~$0<s\leqslant1$,
\begin{equation}
 \begin{alignedat}{2}
 k_j(s)&=\left(1+\frac{\log(1+s e^{j^2})}{j}\right)^{-1},\qquad
 &B_j(s)&=\exp\left(-\int_s^1 k_j(t)\frac{\dd t}{t}\right),\\
 \Phi_j(s)&=B_j(s)+14
 \frac{\int_0^s\exp(-j^2(t-\xi_1)^2)\,\dd t}{\int_0^1\exp(-j^2(t-\xi_1)^2)\,\dd t},\qquad &\Phi_j(0)&=0.
 \end{alignedat}
 \label{early:smooth}
\end{equation}
The function~$B_j(s)=s\exp(\int_s^1(1-k_j(t))\,\dd t/t)$ extends real analytically to zero with positive derivative, since the integrand has a removable singularity there. Also~$0<k_j\leqslant1$, $|s k_j'(s)|\leqslant1/j$ and~$s\leqslant B_j(s)\leqslant1$. For fixed~$s>0$, $B_j(s)\to1$. Thus~$\Phi_j'>0$ on~$[0,1]$ and~$\dd\Phi_j\rightharpoonup\beta_*$.

Put~$\chi_j(s)=s\Phi_j'(s)/\Phi_j(s)$. On~$0<s\leqslant\xi_1/2$ the Gaussian contribution and its derivative multiplied by~$s$ are bounded by~$Csj\exp(-c_1 j^2)$ for a constant~$c_1>0$. Set $G_j=\Phi_j-B_j$. Since $B_j(s)\geqslant s$, we have uniformly on this interval
\[
 |\chi_j-k_j|=|sG_j'-k_jG_j|/\Phi_j\leqslant Cj\exp(-c_1j^2).
\] For any sequence~$j\to\infty$, $\kappa_j\to0^+$, pass to a subsequence with~$k_j(\kappa_j)\to k\in[0,1]$. On every compact positive interval in~$t$ we then have
\begin{equation}
 \chi_j(\kappa_j t)\longrightarrow k,\qquad
 \frac{\Phi_j(\kappa_j t)}{\Phi_j(\kappa_j)}\longrightarrow t^k\,.
 \label{early:slow}
\end{equation}
The first limit follows from~$|k_j(\kappa_j t)-k_j(\kappa_j)|\leqslant|\log t|/j$ and the second by integration against~$\dd t/t$. For any fixed~$C>0$ the ratios and their derivatives with respect to $\log t$ are bounded on~$0<t\leqslant C$ by monotonicity and the bound on~$\chi_j$. This allows the limit~$k=0$ without demanding uniform convergence of the profiles at zero.

\subsection{The joint limit of small depth and concentrating energy layers}

\index{weak-field limit!concentrating layers}
Differentiate with respect to $\kappa$ at fixed $j$ and then evaluate at $\kappa=\kappa_j$. Let
\begin{equation*}
 S_\kappa=\kappa^{3/2}\Phi_j(\kappa),\qquad
 l^2=\kappa/S_\kappa,\qquad r=l x,\quad y=\kappa Y,\quad m=l\kappa U\,.
\end{equation*}
The four normalized moments are
\begin{equation*}
 (\mathcal R,\mathcal N_0,\mathcal P,\mathcal D)
 =\frac{1}{S_\kappa}
 \left(\varrho,\nu,\frac{P}{\kappa},\frac{\varrho-\nu}{\kappa}\right)(\kappa Y)\,.
\end{equation*}
With~$n=k+3/2$ and~$C_k=3\sqrt2\int_0^1 t^{1/2}(1-t)^k\,\dd t$, they converge in~$C^1$ on bounded~$Y$ intervals to
\begin{equation}
 C_k\left(Y_+^n,Y_+^n,\frac{Y_+^{n+1}}{n+1},
               \frac{3Y_+^{n+1}}{2(n+1)}\right).
 \label{early:limitmom}
\end{equation}
Their explicit derivatives~$\kappa\partial_\kappa$ at fixed~$Y$ converge uniformly to zero.

To verify both assertions, for~$Y>0$ put~$a=e^{\kappa Y}-1$, $d=1-e^{-\kappa Y}$ and substitute~$\epsv=1+at$. The vector of moments equals
\begin{equation*}
 3(a/\kappa)^{3/2}\int_0^1 t^{1/2}(2+at)^{1/2}
 \frac{\Phi_j(d(1-t))}{\Phi_j(\kappa)}
 \begin{pmatrix}
 (1+at)^2\\ 1+at\\ at(2+at)/(3\kappa)\\ at(1+at)/\kappa
 \end{pmatrix}\dd t\,.
\end{equation*}
Writing~$s=d(1-t)$ and~$\alpha=\kappa Y/(e^{\kappa Y}-1)$, the operators~$Y\partial_Y$ and~$\kappa\partial_\kappa$ multiply the profile quotient by~$\alpha\chi_j(s)$ and~$\alpha\chi_j(s)-\chi_j(\kappa)$, respectively. For~$\epsilon\leqslant Y\leqslant Y_{\max}$ and~$0\leqslant t\leqslant1-\delta$, the argument~$s/\kappa$ stays in a compact subinterval of~$(0,\infty)$. Thus~\eqref{early:slow} applies uniformly, and the second multiplier tends to zero. The images of~$a/\kappa$ and~$at$ under~$\kappa\partial_\kappa$ also tend uniformly to zero.

To control the two endpoints, factor out~$Y^{3/2}$ using~$a/\kappa=Y(e^{\kappa Y}-1)/(\kappa Y)$. The remaining integrands and their images under~$Y\partial_Y$ and~$\kappa\partial_\kappa$ are uniformly bounded for~$0<Y\leqslant Y_{\max}$ and~$0\leqslant t<1$ by the quotient bounds after~\eqref{early:slow}. Thus the omitted interval~$1-\delta<t<1$ contributes at most~$C\delta Y^{3/2}$ to each moment~$H$ and to each differentiated moment. Over the full interval we obtain
\begin{equation*}
 |H|+|Y\partial_Y H|+|\kappa\partial_\kappa H|\leqslant C Y^{3/2},
 \qquad |\partial_Y H|\leqslant C\sqrt Y\,.
\end{equation*}
The last bound gives uniform control up to the vacuum even for~$k=0$. Finally the mean of~$t$ for the limiting beta weight is~$3/[2(n+1)]$, giving~\eqref{early:limitmom}.

In scaled variables~\eqref{early:staticode} becomes
\begin{equation}
 U'=x^2\mathcal R,\qquad
 Y'=-\frac{U/x^2+\kappa x\mathcal P}{1-2\kappa U/x},
 \qquad U(0)=0,\quad Y(0)=1\,.
 \label{early:weak}
\end{equation}
The limiting Lane--Emden equation has~$U_0'=C_k x^2(Y_0)_+^n$, $Y_0'=-U_0/x^2$. Since \mbox{$3/2\leqslant n\leqslant5/2$}, the finite-radius argument of Lemma~\ref{early:compact} gives a finite transverse first zero~$X_0$. The solutions of~\eqref{early:weak} and~$U/x$ converge uniformly past that surface on a common bounded interval, and their~$\kappa\partial_\kappa$ derivatives tend uniformly to zero. In detail, after eliminating~$U$ on a small central interval, the uniform~$C^1_Y$ bounds give a contraction constant of at most~$1/2$. The explicit~$\kappa\partial_\kappa$ derivative of the map tends to zero since the corresponding variation of~$U$ at fixed~$Y$ is~$o(1)x^3$. Differentiating the fixed point gives the same convergence for the solution. Off the central interval the variational equation has bounded coefficients and a forcing converging to zero. Transversality gives~$X\to X_0$ and~$\kappa\partial_\kappa X\to0$ for the first zero~$X$.

For~$T=(1-2\kappa U/x)^{-1/2}$ the normalized binding is
\begin{equation*}
 W=\frac{b}{\kappa}=
 \frac{\int_0^X x^2[(T-1)\mathcal N_0/\kappa-\mathcal D]\,\dd x}{\int_0^X x^2 T\mathcal N_0\,\dd x}\,.
\end{equation*}
The quotient~$(T-1)/\kappa$ extends smoothly as a function of~$(\kappa,U/x)$ with value~$U/x$ at zero. Both integrands vanish at~$X$, and the denominator tends to~$C_k\int_0^{X_0}x^2Y_0^n\,\dd x>0$. The preceding derivative estimates therefore give~$\kappa\partial_\kappa W\to0$. In the numerator the limiting gravitational term uses
\[
 \int_0^{X_0}xU_0Y_0^n\,\dd x
 =-\int_0^{X_0}x^3Y_0^nY_0'\,\dd x
 =\frac{3}{n+1}\int_0^{X_0}x^2Y_0^{n+1}\,\dd x .
\]
Since $b_{j,\kappa}=W+\kappa\partial_\kappa W$, we obtain
\begin{equation}
 b_{j,\kappa}(\kappa_j)\longrightarrow
 \frac{3\int_0^{X_0}x^2Y_0^{n+1}\,\dd x}{2(n+1)\int_0^{X_0} x^2Y_0^n\,\dd x}>0\,.
 \label{early:joint}
\end{equation}
Likewise~$E_0^2=1-2\kappa U(X)/X$ gives~$\partial_\kappa\log(1+z_c)\to1+U_0(X_0)/X_0>0$. Thus there are $\delta>0$ and $j_0$ for which both slopes are positive whenever $j\geqslant j_0$ and $0<\kappa\leqslant\delta$. Otherwise for each $m$ we could take $j_m\geqslant m$ and $\kappa_m\leqslant1/m$ with a nonpositive slope. Passing to a subsequence as in~\eqref{early:slow} would contradict the two positive limits.

\section{Curvature and passage to a fixed law}\label{early:second}

The moments of the two-layer model are only~$C^1$ across the radius at which a layer appears. Near the peak both layers are present at the centre. We differentiate there at fixed radius, then use~$y$ as the independent variable on the rest of the star. The two edges now occur at the fixed values~$h$ and~$0$, so a depth derivative on the outer interval acts on the solution variables alone.

\begin{lemma}[Convergence of the binding curves through two derivatives]\label{early:curvature}
For~\eqref{early:smooth} we have $b_j\to b_*$ in $C^2(I)$. The same $C^2(I)$ continuity holds at a smooth law of Lemma~\ref{early:compact} for approximation by such laws with uniformly converging profile derivatives on $[0,1]$.
\end{lemma}
\begin{proof}
Choose $y_*=1/5$ and $\xi_*=3/20$, so that $\xi_1<\xi_*<1-e^{-y_*}$. For $y_*\leqslant y\leqslant0.39$ the kernels in~\eqref{early:layer} for $\xi\leqslant\xi_*$ and their first two $y$ derivatives are uniformly continuous. Since $\beta_*$ has no mass at $\xi_*$, weak convergence gives uniform convergence of the three moment integrals and these derivatives on this part.

For $\xi>\xi_*$ the density $\Phi_j'(\xi)$ is uniformly bounded by $C/j+Cj\exp(-c_0j^2)$ for some $c_0>0$, by~\eqref{early:smooth}. The first kernel derivatives vanish when the corresponding momentum ball shrinks to a point. Differentiating~\eqref{early:momder} once more thus gives no boundary mass, and the second derivatives on an active layer are bounded by
\begin{equation*}
 C\big(1-e^{-y}-\xi\big)^{-1/2}.
\end{equation*}
Writing~$d=1-e^{-y}$, the integral of this bound over~$(d-\epsilon,d)$ is~$2C\sqrt\epsilon$. Its integral over the whole active interval is uniformly bounded, so multiplication by the bound on~$\Phi_j'$ gives uniform convergence to zero for the remaining terms. Equivalently one can first integrate the second kernel derivative in $y$ and use Fubini. Continuity follows by cutting off a small interval at the moving endpoint and applying the same bound there.

In the central contraction of Lemma~\ref{early:compact}, differentiating twice gives the same contraction operator on the highest derivative, with a convergent right side involving the moments through order two and the already convergent first variation. The regular segment then gives $C^2$ convergence up to the transverse level $y=y_*$. On the rest of the star use $y$ as independent variable. Explicitly,
\begin{equation*}
 r_y=-\frac{r(r-2m)}{m+r^3P(y)},\qquad
 m_y=r^2\varrho(y)r_y,\qquad
 \mathcal N_y=\frac{r^2\nu(y)}{\sqrt D}r_y .
\end{equation*}
The denominators are separated from zero on this part of the limiting stars. The right sides and their first two derivatives in the state variables converge uniformly, since the moments now occur only as continuous functions of $y$. The variational equations on this fixed interval give $C^2$ convergence at the surface and hence for $b$.

For a smooth limiting law and uniformly convergent densities, the same integrable bound on the second kernel derivatives proves convergence on the inner region directly. The outer argument is unchanged.
\end{proof}

\begin{proof}[Proof of Theorem~\ref{early:main}]
Fix the common weak-field interval given by~\eqref{early:joint} and the redshift estimate following it. On the rest of $(0,K_{\rm end}]$, Proposition~\ref{early:finite} and Lemma~\ref{early:compact} give $z_c'>0$ for every sufficiently large $j$. They give $b_j'>0$ up to $\min I$, $b_j'<0$ from $\max I$ through $K_{\rm end}$ and opposite strict signs at $a_-,a_+$. Lemma~\ref{early:curvature} gives $b_j''<-0.69$ throughout $I$. Thus $b_j'$ has exactly one zero there, between $a_-$ and $a_+$, and this is the first maximum. At that depth the second derivative in redshift is $b_j''/(z_c')^2<0$.

At $K$ the negative sign in Proposition~\ref{early:finite} persists by continuity of~\eqref{early:energy}. The generated perturbation~\eqref{early:pert} then lies in $H$ and has $Q[g]=E_0\mathcal Q(\dd\Phi_j)<0$. Sect.~\ref{early:dynamics} gives the asserted growing mode.

Finally fix one such~$j$. By the Weierstrass approximation theorem~\cite[Theorem~7.26]{RudinPMA}, approximate $\Phi_j'$ uniformly on $[0,1]$ by real polynomials. Each polynomial can be replaced by one with rational coefficients at arbitrarily small further cost in the uniform norm, since $|s^m|\leqslant1$ on this interval. Integrate these rational polynomials from zero. Since~$\min\Phi_j'>0$, the resulting polynomials eventually have positive derivative. On positive compact depth intervals Lemmas~\ref{early:compact} and~\ref{early:curvature} and the continuity of~\eqref{early:energy} apply on their respective domains. If $P$ denotes an approximating polynomial, then
\[
 \frac{sP'(s)}{P(s)}=\frac{P'(s)}{\int_0^1P'(st)\,\dd t} .
\]
Along any sequence of improving approximations and depths tending to zero, numerator and denominator tend uniformly to $\Phi_j'(0)>0$ for $0<s\leqslant C\kappa$. Hence~\eqref{early:slow} holds with $k=1$. The same weak-field proof excludes any earlier maximum in this approximation. Thus a sufficiently accurate rational polynomial satisfies all the strict inequalities.
\end{proof}

\Needspace{6\baselineskip}
\begin{corollary}[Robust early growth]\label{early:robust}
There are a relative $C^1([0,1])$ neighbourhood of the polynomial in
Theorem~\ref{early:main} among smooth occupied-side laws with zero
trace and positive derivative, and $\delta>0$, such that every law
in the neighbourhood has the same strict redshift, peak and curvature
bounds and a growing radial mode at every depth in
$[K-\delta,K+\delta]\subset(0,a_-)$.
\end{corollary}
\begin{proof}
On compact depth intervals away from zero, uniform convergence of the profile derivatives gives the required conclusions by Lemmas~\ref{early:compact} and~\ref{early:curvature}. The energy in~\eqref{early:energy} for the fixed trial generating function depends continuously on both the law and the depth. Indeed, the moment integrals have a common bounded support and the denominators stay away from zero. Strict negativity at~$K$ therefore persists on a common interval about~$K$.

It remains to rule out an earlier maximum drifting towards the Newtonian end. Suppose $\Psi_i\to\Phi$ in $C^1$ and $\kappa_i\to0$. For $0<s\leqslant C\kappa_i$, the zero trace gives
\begin{equation*}
 \frac{s\Psi_i'(s)}{\Psi_i(s)}
 =\frac{\Psi_i'(s)}{\int_0^1\Psi_i'(st)\,dt}\,.
\end{equation*}
Both numerator and denominator converge uniformly to $\Phi'(0)>0$, since all their arguments lie in the same shrinking interval. The quotient tends to one, so the proof of~\eqref{early:joint} applies with exponent one. A sequence violating either initial sign would contradict that limit. Finally, shrinking the neighbourhood preserves strict concavity on~$I$ and the opposite signs of the slope at the two test points.
\end{proof}

\begin{corollary}[Exact linear behaviour at the cutoff]\label{early:exact}
All conclusions about the stars and the binding curve in Theorem~\ref{early:main} hold for a full microscopic law $f=\Psi(\eta)$ with $\Psi\in C^\infty([0,1])$, $\Psi'>0$ on $[0,1]$ and $\Psi(s)=s$ for all sufficiently small positive $s$.
\end{corollary}
\begin{proof}
Choose the polynomial~$\Phi$ constructed in the last step of the proof of Theorem~\ref{early:main}. At~$\kappa=K$ the trial function built from~\eqref{early:trial} still gives~$\mathcal Q(\dd\Phi)<0$ in~\eqref{early:energy}. Let~$\chi$ be a smooth function with values in~$[0,1]$ which vanishes on~$[0,1]$ and equals one on~$[2,\infty)$. Set~$P_\delta(0)=0$ and
\begin{equation*}
 P_\delta'(s)=\Phi'(0)+\chi(s/\delta)(\Phi'(s)-\Phi'(0))\,.
\end{equation*}
This derivative is positive and converges uniformly to $\Phi'$. Corollary~\ref{early:robust} applies to $P_\delta$. Thus all strict signs persist for $f=A_0P_\delta(\eta)$ at sufficiently small fixed $\delta$.

By Proposition~\ref{co:homology}, multiplying a distribution by $\alpha>0$ and replacing $r$ by $\sqrt\alpha\,r$ in its argument changes both $M$ and $N$ by the factor $\alpha^{-1/2}$. The curves of $b$ and $z_c$ are unchanged. For $S_\alpha g(x,v)=\alpha g(\sqrt\alpha\,x,v)$, substitution in~\eqref{lin:corrected} and~\eqref{var:energy-form} gives
\[
 \Bop_\alpha S_\alpha=\sqrt\alpha\,S_\alpha\Bop,\qquad
 \mathcal L_\alpha S_\alpha=S_\alpha\mathcal L .
\]
Indeed both kinetic and energy pairings acquire the same factor $\alpha^{-1/2}$, and the generator identity extends from the core by graph closure. The growing eigenvalue scales by $\sqrt\alpha$. Taking $\alpha=1/(A_0\Phi'(0))$ gives $\Psi=\alpha A_0P_\delta$ with the required normalization.
\end{proof}

\Needspace{17\baselineskip}
\section{Two sequences for the same microscopic law}\label{early:paths}
\index{fixed-number graph!comparison with a fixed-$a$ sequence}

Figure~\ref{fig:binding-order} compares the fixed-$a$ King sequence of Chapter~\ref{mod:king} with the fixed-$a$ sequence of Theorem~\ref{early:main}. Even for the latter law the choice of sequence matters.

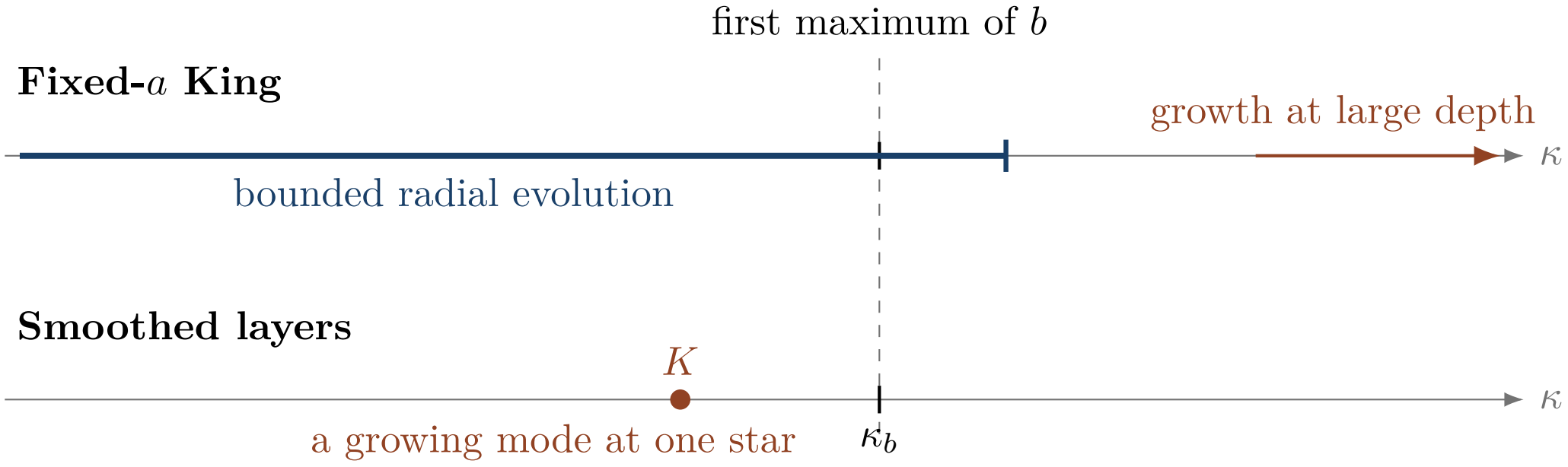
\begin{figure}[htbp]
\centering
\begin{tikzpicture}[font=\small,>=Latex]
 \draw[EVguide,dashed] (7.85,-.3)--(7.85,3.04)
  node[above,black] {first maximum of $b$};
 \foreach \y in {0,2.12}{
   \draw[EVguide,->] (.25,\y)--(13.45,\y) node[right] {$\kappa$};
   \draw[thick] (7.85,\y) ++(0,-.12)--++(0,.24);
 }
 \node[above right] at (.22,2.45) {\textbf{Fixed-$a$ King}};
 \draw[line width=1.5pt,linkblue] (.38,2.12)--(8.95,2.12);
 \draw[linkblue,very thick] (8.95,1.98)--(8.95,2.26);
 \node[below,linkblue] at (4.15,2.06) {bounded radial evolution};
 \draw[EVaccent,thick,->] (11.12,2.12)--(13.25,2.12);
 \node[above,EVaccent] at (11.88,2.2) {growth at large depth};
 \node[above right] at (.22,.32) {\textbf{Smoothed layers}};
 \fill[EVaccent] (6.12,0) circle (2.5pt);
 \node[above,EVaccent] at (6.12,.08) {$K$};
 \node[below,EVaccent] at (5.02,-.08) {a growing mode at one star};
 \node[below] at (7.85,-.12) {$\kappa_b$};
\end{tikzpicture}
\caption{Each row shows the first maximum of the binding fraction on its own axis of central depth. The King sequence has fixed~$a$ and~$A_0$. The dot marks a star with a growing radial mode. The precise threshold for such modes is unknown on both sequences.}
\label{fig:binding-order}
\end{figure}

\Needspace{22\baselineskip}
\begin{corollary}[Fixed-$a$ sequences and fixed-number graphs]\label{early:twopaths}
Fix the same polynomial $\Phi$ as in Theorem~\ref{early:main} and $A_0=3/(16\pi^2)$. In the family
\[
 f=A_0\Phi(a\eta)
\]
the sequence $a=1$ has a growing radial mode before its first binding maximum. For every $N_*>0$ satisfying $A_0\Phi'(0)N_*^2>C_\Phi$ there is also a graph $a=a(\kappa)$ with $N=N_*$ on which the radial linear evolution on $H_\kappa$ is uniformly bounded for all time from the weak-field end through and a positive distance beyond the graph's own first strict binding maximum.
\end{corollary}
\begin{proof}
Theorem~\ref{early:main} treats $a=1$. The polynomial has a simple zero at the cutoff and $N_*$ satisfies~\eqref{fp:threshold}. Hence Theorem~\ref{fp:main} gives the graph with $a(\kappa)\to0$ at the weak-field end and the gap~\eqref{fp:gap}. Apply~\eqref{lin:bound}.
\end{proof}

The curves need not intersect. Since $N_a<0$ on the graph by~\eqref{fp:shape-asymptotic}, the slopes are
\begin{alignat*}{2}
 b'&=\frac{M N_\kappa-N M_\kappa}{N^2}\qquad && (a=1),\\
 \widehat b'&=-\frac{M_\kappa+a'M_a}{N_*},
 \qquad a'=-\frac{N_\kappa}{N_a}\qquad && (N=N_*).
\end{alignat*}
At fixed~$N$ a binding maximum is a mass minimum. On the sequence~$a=1$, stationarity of~$b$ requires only equality of the fractional changes in~$M$ and~$N$. The early growth in Theorem~\ref{early:main} thus concerns a different sequence from that of Conjecture~\ref{fp:conjecture}, which remains open. Chapter~\ref{mod:continuation} addresses the continuation of the King sequence at fixed particle number in Conjecture~\ref{fp:king-conjecture}.
\endgroup

\chapter[Continuation Beyond the Analytic Simple-Cutoff Theorem]{Continuation Beyond\\the Analytic Simple-Cutoff Theorem}
\label{mod:continuation}

On a curve of fixed particle number, how far can we continue the energy estimate, and how far can we continue the curve itself? In Theorem~\ref{fp:main} the normalized weak-field limit of the simple analytic cutoff yields the initial coercivity estimate. The regularity of the law and the size condition on the data allow us to follow the curve to a finite depth where the binding fraction has negative derivative. On a given regular arc the static response and angular Casimir arguments require less. In particular, the central depth may cease to be a parameter along the arc.

We first give the continuation theorem for such arcs and construct the initial graph for other cutoff orders. For King data this leaves a global question about the graph. In Sects.~\ref{br:inverse}--\ref{mix:mass-law} we compare the resulting theorems with Ipser's fixed-functional problem, first for one species and then for prescribed distributions of particle masses.

Corollary~\ref{early:twopaths} gives an example where the choice of
level is decisive. Fixing both layer populations separately would impose
one further independent constraint once their sum is fixed. In Chapter~\ref{ch:early}
the two populations contribute to the phase density of a single species.
The mass mixtures below specify distinct conserved counts.

At a compact background we use the weighted phase-space Hilbert space~$X$, the form $Q$, the two-constraint subspace $V=\ker DM\cap\ker DN$ and the closed accessible subspace $H\subset V$, all in the $X$ representation of Chapter~\ref{fp:chapter}. Hats denote restriction to the specified level $N=N_*$.

\section{Continuation at fixed particle number}
\index{fixed-number graph!conditional continuation}

\begin{theorem}[Continuation along a regular level arc]\label{mod:thm:conditional-general}
Let \mbox{$f_{\kappa,a}=A_0\Phi(a\eta)$} be a regular two-parameter family of isotropic equilibria, understood to be zero for $\eta\leqslant0$, with $f_E<0$ in the occupied interior and zero cutoff trace. Assume the following analytic conditions.
\begin{enumerate}[label=(\roman*)]
\item The metric, moments and scalar observables are $C^1$ in~$\kappa$ and~$a$. At each star the profile derivatives are taken almost everywhere at fixed~$(x,v)$, and the resulting responses belong to that star's space~$X$. Differentiation under their integrals and integration by parts at the cutoff are valid. The central response system has unique regular solutions with the vacuum matching and infinity normalization used in Proposition~\ref{resp:complete}.
\item The central metric is $C^2$ with regular centre. The varied lapse is continuous and the varied radial coefficient satisfies $\nu(r)=\nu_2r^2+o(r^2)$, with $\nu_2=4\pi\rho_g(0)/3$; both variations are $C^1$ in the punctured central well.
\item The full characteristic flow defines the skew-adjoint realization and accessible space constructed in Sections~\ref{lin:transport-section}--\ref{lin:accessible-section} and Appendix~\ref{app:operators}. Its mass, number, and smooth angular-Casimir gradients belong to the stated domains and annihilate that space.
\end{enumerate} Suppose the closed energy forms are identity minus a compact nonnegative operator in common norm-continuous realizations, and their mass, number and fixed smooth angular-Casimir gradients are norm-continuous. Let $s\mapsto(\kappa,a)$, $0<s<S$, be an oriented regular $C^1$ arc of $N=N_*$ with $(N_\kappa,N_a)\ne0$. Assume $\dot{\widehat b}>0$ and $Q|_V$ coercive initially. If the slope becomes negative, set
\[
 s_\downarrow=\inf\{s:\dot{\widehat b}(s)<0\}.
\]
Then $Q|_V\geqslant0$ through $s_\downarrow$, with radical the tangent line at stationary points and zero elsewhere. For some $\delta>0$, $Q|_H$ is uniformly coercive on each compact subinterval of $(0,s_\downarrow+\delta]$. A uniform initial gap on $H$ gives one bound on this whole interval. Near $s_\downarrow$ the auxiliary index is $\mathbf1_{\{\dot{\widehat b}<0\}}$. For locally isolated stationary points $s_\downarrow$ is the first strict maximum.
\end{theorem}
\begin{proof}
By the moment and matching hypotheses the initial value argument in
Proposition~\ref{resp:complete} applies. In particular, the responses in
$\ker DN$ form a line even at a fold with $N_a=0$. The slope is
nonnegative up to $s_\downarrow$ by continuity, and is zero there.
Proposition~\ref{resp:continue} gives both index assertions. At a stationary
point Lemma~\ref{resp:detect} separates the radical by a single test function~$\chi(f,L)$. At every other point the gap on $V$ suffices. In either case
Corollary~\ref{resp:persistence} provides a neighbourhood with a
positive lower bound on $H$, including a right neighbourhood at the
endpoint. A finite subcover gives the compact-interval assertion.
Isolated stationary points force strict opposite signs on the two sides
of $s_\downarrow$ and exclude any earlier maximum.
\end{proof}

For a graph oriented by increasing $\kappa$ we may take $s=\kappa$, giving $\widehat b'=-J/(N_*N_a)$. On a regular level arc, $(\dot\kappa,\dot a)=\omega(s)(N_a,-N_\kappa)$ for a continuous nonzero multiplier $\omega$. Thus $\dot{\widehat b}=-\omega J/N_*$ even at a point where $N_a=0$.

\begin{figure}[H]
\centering
\begin{tikzpicture}[>=Stealth,x=1cm,y=1cm,font=\small]
 \foreach \x in {0,7.0}{
  \begin{scope}[xshift=\x cm]
   \draw[->] (0,0)--(5.75,0) node[right] {$\kappa$};
   \draw[->] (0,0)--(0,3.42) node[left] {$a$};
  \end{scope}
 }
 \draw[linkblue,line width=1pt] (.45,.55) .. controls (2.0,.62) and (2.8,2.68) .. (5.3,2.86);
 \draw[EVguide,densely dashed] (2.48,0)--(2.48,3.1);
 \node at (1.28,2.86) {$N=N_*$};
 \node at (2.78,-.52) {$N_a\ne0$};
 \begin{scope}[xshift=7cm]
  \draw[EVguide,densely dashed] (3.45,0)--(3.45,3.28);
  \draw[EVaccent,line width=.82pt,->] (1.53,.5)--(1.53,3.1) node[left] {$s$};
  \draw[linkblue,line width=1pt] plot[domain=-1.48:1.48,samples=90] ({1.53+1.5*\x*\x},{1.75+\x});
  \foreach \x in {-1,1}{
    \fill[linkblue] (3.45,{1.75+\x*sqrt(1.92/1.5)}) circle(1.6pt);
  }
  \fill[EVaccent] (1.53,1.75) circle(2pt);
  \node at (4.48,1.75) {$N=N_*$};
  \node at (2.78,-.52) {$N_a=0,\quad N_\kappa\ne0$ at the turn};
 \end{scope}
\end{tikzpicture}
\caption{A graph and a fold of a particle-number level, schematically. The dashed lines fix the central depth. On the right the tangent at the turn points in the direction of increasing $a$. Two nearby stars on the same level have the same central depth.}
\label{cont:fold}
\end{figure}
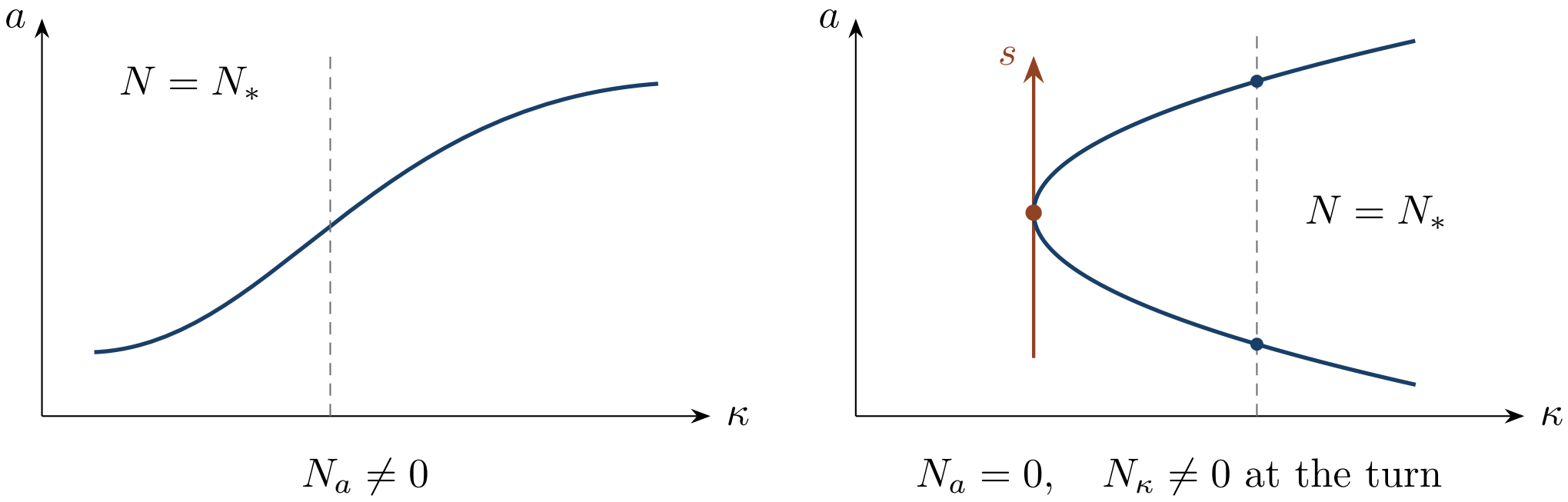

At such a point $N_\kappa\ne0$. We can use $a$ as a local parameter, and $d\kappa/da=-N_a/N_\kappa$ vanishes there. If in addition $N$ is $C^2$ and $N_{aa}\ne0$, a second differentiation gives $d^2\kappa/da^2=-N_{aa}/N_\kappa$ at that point. Figure~\ref{cont:fold} shows the case of a local minimum of $\kappa$. The sign in the index formula is that of $d\widehat b/ds$ along the oriented arc.

\section{Other cutoff orders and their weak-field scalings}
\index{cutoff order!weak scaling}

Suppose the microscopic law has the local form $\Phi(z)=z^k\psi(z)$ for $z>0$, with $k>0$ and $\psi$ continuous at zero with $c=\psi(0)>0$. Factoring out the coefficient of the leading power gives
\[
 \Psi_a(\eta)=\eta_+^k\frac{\psi(a\eta)}{c}\quad(\eta>0),\qquad
 \Psi_a=0\quad(\eta\leqslant0).
\]
Assume that this factorization holds throughout the occupied range. Write $\mathcal N$ for the number at central depth $\kappa$ for the normalized profile $\Psi_a$. Proposition~\ref{co:homology} gives the exact level equation
\begin{equation}
 a^k=\frac{\mathcal N(\kappa,a)^2}{A_0cN_*^2}.
 \label{mod:order-level}
\end{equation}
The order of vanishing at the cutoff affects both the occupied volume in momentum space and the radial scale. It also determines the limiting behaviour of~$a(\kappa)$ under the assumptions below.

\begin{proposition}[Number asymptotics along an existing graph]\label{mod:order-asymptotics}
Assume a regular fixed-number graph exists for $\kappa$ sufficiently small. Assume that along this graph the rescaled backgrounds and their complete number integrals converge to the regular Lane--Emden limit of index $n=k+3/2$, with finite positive normalized number $V_{00}$. In particular this convergence includes the matter tails uniformly along the changing values of $a$. Then
\[
 \mathcal N(\kappa,a(\kappa))\sim V_{00}\kappa^{(3-2k)/4},\qquad
 a(\kappa)\sim
 \left(\frac{V_{00}^2}{A_0cN_*^2}\right)^{1/k}\kappa^{(3-2k)/(2k)} .
\]
\end{proposition}
\begin{proof}
Use $y=\kappa\theta$, $v=\sqrt\kappa\,u$ and $r=\ell\kappa^{(1-n)/2}s$ with fixed $\ell$ chosen from the density coefficient of the normalized power. Write $r_\kappa(s)=\ell\kappa^{(1-n)/2}s$ and $\eta_\kappa=1-e^{-\kappa\theta(s)}\sqrt{1+\kappa|u|^2}$. The number integral for the normalized distribution is
\[
 \frac{\mathcal N}{\kappa^{3(1-n)/2+k+3/2}}
 =4\pi\ell^3\int_0^\infty s^2 e^{\lambda(r_\kappa(s))}
       \int_{\eta_\kappa>0}
       \left(\frac{\eta_\kappa}{\kappa}\right)^k
       \frac{\psi(a\eta_\kappa)}{c}\,du\,ds .
\]
Here $r^2dr=\ell^3\kappa^{3(1-n)/2}s^2ds$ and $dv=\kappa^{3/2}du$. The assumed convergence of the full rescaled integral makes the right side tend to $V_{00}>0$. The exponent is $3(1-n)/2+n=(3-n)/2=(3-2k)/4$. Substitution in~\eqref{mod:order-level} proves the second formula.
\end{proof}

The parameter~$a(\kappa)$ tends to zero for $k<3/2$, to a positive finite value for $k=3/2$, and to infinity for $k>3/2$ under the stated assumptions. For the last type of curve, convergence at each fixed $a$ is insufficient. In particular the argument of $\psi$ involves the product $a\eta$, and the spatial tails may move. At $n=5$ the Newtonian star has infinite radius and finite mass. For $n>5$ its regular Lane--Emden solution has infinite mass, so the finite-number hypothesis fails for that limit. Coercivity presents a separate difficulty. The mass-constrained ground-state identity used for the simple cutoff gives a strictly positive Newtonian lower bound for~$n<3$. At~$n=3$ the dilation solution of the interior linearized Lane--Emden equation gives a zero direction for this mass-constrained form. Chapter~\ref{mod:polytropes} used the additional number constraint and exact power homogeneity to treat other exponents. We next use a local assumption on~$\psi$ to construct the graph and obtain the initial kinetic estimate.

\section{The fixed-number graph near the Newtonian limit}\label{mod:general-germ-section}
The asymptotics in Proposition~\ref{mod:order-asymptotics} suggest using~$t=a\kappa$ as the shape coordinate. The exponent of~$\kappa$ in~$t$ is then~$1+(3-2k)/(2k)=3/(2k)>0$, even when~$a$ diverges. Since~$a\eta\leqslant a(1-e^{-\kappa})\leqslant t$, a graph with~$t\to0$ samples only the law near its cutoff. We now solve~$N(\kappa,a)=N_*$ in these coordinates.

\begin{proposition}[Local fixed-number graph for a regular power cutoff]\label{mod:power-germ}
Let $0<k<7/2$, and suppose $\Phi(z)=z^k\psi(z)$ for
$0<z<z_0$, where $\psi\in C^1([0,z_0])$ and $c=\psi(0)>0$.
For any $A_0,N_*>0$ there is a regular compact fixed-number graph for all
sufficiently small $\kappa>0$, with $a\kappa\to0$ and $N_a<0$.
It is locally unique among graphs with $a\kappa\to0$. With a positive constant
$\mathsf V_{00}$ depending only on the normalized power profile,
\[
 a(\kappa)=\kappa^{(3-2k)/(2k)}(w_0+o(1)),\qquad
 w_0=\left(\frac{\mathsf V_{00}^2}{A_0cN_*^2}\right)^{1/k}.
\]
Along this graph $\widehat b'>0$ and $Q|_V$ is uniformly coercive for sufficiently small $\kappa$.
\end{proposition}
\begin{proof}
Continuity gives $k\psi(z)+z\psi'(z)>0$ for sufficiently small positive $z$. Thus the occupied distribution decreases in $E$. Also $a\eta\leqslant a\kappa=t<z_0$, so the construction samples only the specified local law.
Put $n=k+3/2<5$. Remove the amplitude~$A_0ca^k$ by the scaling of Proposition~\ref{co:homology} and
rescale $y=\kappa\theta$, $r=\ell\kappa^{(1-n)/2}s$ in the
normalized star. The positive constant $\ell$ absorbs the leading density
coefficient. To check regular parameter dependence without moving limits in the momentum integrals, set
\[
 \eta=(1-e^{-y})z,\qquad
 v^2=e^{2y}(1-(1-e^{-y})z)^2-1,\qquad 0\leqslant z\leqslant1.
\]
Then~$v^2=(e^y-1)(1-z)[2+(e^y-1)(1-z)]$. After extracting~$y^n$, the density and number moments are integrals against~$z^k(1-z)^{1/2}$. The pressure has an additional power of~$y$ and weight~$z^k(1-z)^{3/2}$. For the parameter argument, extend $\psi$ to small negative arguments by its linear Taylor polynomial at zero. The remaining factors are~$C^1$ in~$(\kappa,t,\theta)$ for bounded nonnegative~$\theta$ and small~$\kappa,t$. In particular, the argument of~$\psi$ is~$t\theta z(1-e^{-y})/y$, where~$y=\kappa\theta$ and the quotient extends smoothly to zero. The fixed beta weights are integrable and dominate
one parameter derivative. The factor $\theta_+^n$ is $C^1$ across zero
because $n>1$. These observations justify differentiation of the moments
before a graph has been selected.

Write $u$ for the rescaled mass. The regular central system consequently
has the form
\[
 u'=s^2\theta_+^n G(\kappa,\theta,t),\qquad
 \theta'=-\frac{u+\kappa s^3\theta_+^{n+1}P(\kappa,\theta,t)}{s^2(1-2\kappa u/s)},\qquad \theta(0)=1,\quad u(0)=0,
\]
with $G(0,\theta,0)=1$ and bounded $C^1$ factors on a fixed
neighbourhood of the limiting solution. The singularity at the centre is
removed by the integral equation~$u(s)=\int_0^s v^2\theta_+(v)^nG\,dv$. For two profiles near~$\theta=1$ this gives~$|\Delta u(s)|\leqslant Cs^3\|\Delta\theta\|_\infty$. Substitution into the second equation and integration on~$[0,s_0]$ give a Lipschitz constant at most~$Cs_0^2$ for the map on~$\theta$. Contraction on a small fixed interval, followed by ordinary parameter dependence away from zero, proves~$C^1$ dependence on~$(\kappa,t)$. At~$(0,0)$, Lemma~\ref{mod:poly:lem:lane-emden-ms} gives a finite first zero~$S_0$ of the limiting Lane--Emden solution with~$\theta_0'(S_0)=-u_0(S_0)/S_0^2<0$.
The implicit function theorem~\cite[Sect.~15.1]{DeimlingNFA} gives a nearby first zero $S(\kappa,t)$,
with bounded support in $s$ and $1-2\kappa u/s$ bounded away from zero.
Positivity on interior compact intervals and transversality at the last
interval exclude an earlier zero.

The \emph{whole} normalized number integral is now
\[
 \mathcal N(\kappa,a)=\kappa^{(3-2k)/4}\mathsf V(\kappa,t),\qquad
 \mathsf V(\kappa,t)=C_k\int_0^{S(\kappa,t)}
 \frac{s^2\theta^n H(\kappa,\theta,t)}{\sqrt{1-2\kappa u/s}}\,ds .
\]
Here $C_k>0$, $H$ is the corresponding~$C^1$ number factor, and
$\mathsf V(0,0)=\mathsf V_{00}>0$. The surface integrand vanishes; its differentiated
integrand is bounded by a constant times
$1+(S-s)_+^{n-1}$ on a common compact interval. Thus $\mathsf V$ is $C^1$,
including its moving upper endpoint. This supplies the tail control
required in Proposition~\ref{mod:order-asymptotics} independently of
any chosen graph.

The amplitude scaling and~$N=N_*$ now give the exact equation
\begin{equation}
 t^k=\frac{\kappa^{3/2}}{A_0cN_*^2}\mathsf V(\kappa,t)^2.
 \label{mod:t-number}
\end{equation}
Let $p=3/(2k)$ and write $t=\kappa^p w$. Treat $\kappa$ and
$z=\kappa^p$ temporarily as independent nonnegative parameters. The
function
\[
 F(w,\kappa,z)=w^k-\frac{\mathsf V(\kappa,zw)^2}{A_0cN_*^2}
\]
has $F(w_0,0,0)=0$ and $F_w(w_0,0,0)=kw_0^{k-1}>0$.
A $C^1$ extension from the parameter quadrant permits the ordinary
implicit function theorem, producing $w=W(\kappa,z)>0$.
Composing with $z=\kappa^p$ gives a continuous local branch, $C^1$ at every
positive $\kappa$.
Every other local branch with $t\to0$ must satisfy $w\to w_0$ by
\eqref{mod:t-number}, so local uniqueness applies. Finally, at fixed
$\kappa$,
\[
 a\,\partial_a\log N=-\frac{k}{2}+t\frac{\mathsf V_t}{\mathsf V}<0
\]
for sufficiently small parameters.

To compute the derivative of the binding fraction, note that $\rho$ minus the local particle density
has the additional factor $\epsv-1=|v|^2/(\epsv+1)$. Thus the beta
substitution extracts one power of $\kappa$ without differentiating
$\psi$ a second time. The metric correction to the number integral also
has this factor, since $e^\lambda=(1-2\kappa u/s)^{-1/2}$. It follows
that $b=\kappa B(\kappa,t)$ with $B$ of class $C^1$. At $(0,0)$ the
calculation in~\eqref{pol:eq:a17-binding-seed} applies verbatim:
$B(0,0)=3u_0(S_0)/[2(5-n)S_0]>0$. Along the fixed-number graph
\[
 \frac{\kappa t'}{t}=p+\frac{\kappa W_\kappa+p\kappa^p W_z}{W}=O(1).
\]
Consequently
$\widehat b'=B(0,0)+O(\kappa+t)$. At fixed $a$ the surface relation
$E_0^2=1-2\kappa u(S)/S$ gives
$c_\kappa:=\partial_\kappa\log E_0=-u_0(S_0)/S_0+O(\kappa+t)$,
using $\kappa\partial_\kappa t=t$.

The one-node argument of Chapter~\ref{mod:polytropes} is stable under
this perturbation. Indeed the normalized density has the form
$C y^n G_1(y,ay)$ with $G_1(0,0)=1$ and bounded first derivatives
of $G_1$ by the same beta integral. At fixed $a$ its $y$ derivative
is $Cy^{n-1}[n+O(\kappa+t)]$ throughout matter. Thus after the same
rescaling in~\eqref{pol:eq:a17-exact-reduced} the potential converges
uniformly to $n(\theta_0)_+^{n-1}$ on a common bounded interval and
the gradient coefficient to one, also in the vacuum exterior. The
norm estimate leading to~\eqref{pol:eq:a17-ambient-seed} gives
$n^-(Q)=1$ and zero nullity. The amplitude scaling preserves both.
By~\eqref{resp:normal} the determinant of $Q$ on the two responses is
\[
 c_\kappa(E_0/a)J<0,\qquad J=-N_*N_a\widehat b'>0 .
\]
The $Q$-orthogonal complement of this plane is $V$. It has neither
negative index nor nullity.

To see uniformity, let $\mathcal L$ represent $Q$ on $X$. The
potential convergence just used, together with equality of the nonzero
squared singular values in Chapter~\ref{mod:polytropes}, gives a uniform
bound on $\|\mathcal L^{-1}\|$. The gradients of mass and number become
nearly parallel. Use instead the two rows
\[
 D=\left(\sqrt{\kappa/N}\,DM,\,
                    (DN-DM)/\sqrt{\kappa N}\right).
\]
They are uniformly bounded. Indeed the momentum substitution above,
with one fewer power of the energy deficit, gives
$\iint e^{-\lambda}q\epsv^2\,dx\,dv=O(N/\kappa)$.
Also $V_N=O(\kappa)$ by the same radial scaling of the number density,
and $e^\lambda-\epsv+\epsv V_N=O(\kappa)$ on the support.
Apply~\eqref{var:constraint-gradients}. By~\eqref{resp:normal},
\[
 K=D\mathcal L^{-1}D^*,\qquad
 \det K=\frac{aJ}{c_\kappa E_0N^2}
       \longrightarrow-\frac{3k}{4(5-n)} .
\]
Indeed the row change has determinant $1/N$ and
$aN_a/N\to-k/2$. Thus $K^{-1}$ is uniformly bounded. Solving
$\mathcal L g=h+D^*u$ subject to $Dg=0$ gives the inverse of the
compression on $V$:
\[
 \left.(\mathcal L^{-1}-
 \mathcal L^{-1}D^*K^{-1}D\mathcal L^{-1})\right|_V .
\]
Its uniform bound and positivity give the asserted gap.
\end{proof}

\begin{theorem}[Fixed particle number for a perturbed power law]\label{mod:power-level}
Under the hypotheses of Proposition~\ref{mod:power-germ}, suppose
the fixed-$a$ sequence for the pure power of exponent $k$ has a first strict binding
maximum on its initial component. For $A_0cN_*^2$ sufficiently large,
the fixed-number graph extends through the first loss of monotonicity and
$Q|_H$ has a uniform positive lower bound through a right neighbourhood
of that point. If $\psi$ is real analytic near zero, the point is the
first strict binding maximum and $Q|_V$ has index one immediately
after it. The hypothesis on the pure power holds in particular throughout
the unconditional peak range of Corollary~\ref{mod:poly-ranges}.
\end{theorem}
\begin{proof}
For the reference power choose~$K$ in the same interval of central depths giving compact support, with~$b_0'(K)<0$. Use $t=a\kappa$ as the independent shape coordinate.
There is a rectangle $[0,K]\times[0,t_0]$ on which $\mathsf V$ and $B$ above
are $C^1$ and $\mathsf V>0$. Near zero this was just proved. Away from zero
use the normalized law $\eta_+^k\psi(t\eta/\kappa)/c$, the same fixed
beta integral and the central contraction. The positive-part moment
factors extend $C^1$ through the transverse surface since $n>1$.
Continuous dependence and a finite cover of the reference segment
give a common $t_0$, which we shrink so $k\psi+z\psi'>0$ throughout
the occupied argument range.

Put $\varepsilon=(A_0cN_*^2)^{-1/k}$. The map
$T(t)=\varepsilon\kappa^{3/(2k)}\mathsf V(\kappa,t)^{2/k}$ maps $[0,t_0]$
into itself with derivative bounded in modulus by $1/2$ for small
$\varepsilon$. Its unique fixed point solves~\eqref{mod:t-number}
and $aN_a/N=-k(1-T^\prime(t))/2<0$ there. On each positive compact interval $t,t'=O(\varepsilon)$,
so $\widehat b'(K)\to b_0'(K)<0$. Along this arc the weights are
continuous off the edge and bounded locally by $C(E_0-E)^{k-1}$
near it. The shell estimate in Appendix~\ref{app:operators} gives the
required common-space continuity for the field and constraint gradients.
The regular centre and response assumptions follow from the same moment
equations; in the occupied interior $C^1$ suffices for the flux and
the static identities. Apply Theorem~\ref{mod:thm:conditional-general}
with the seed just proved. For analytic $\psi$, the fixed beta integrals
are analytic at positive enthalpy. Integrating in $y$ on the final shell,
as in Chapter~\ref{mod:polytropes}, keeps the endpoint fixed and
makes the positive-parameter observables analytic. Hence stationary
points are isolated.
\end{proof}

\section{Monotonicity before a strict maximum}
\label{mod:smooth-prefix}
Theorem~\ref{mod:thm:conditional-general} uses the infimum of the parameters where the slope is negative. How does this relate to the first strict maximum? For a smooth scalar function the stationary points may accumulate, as for~$e^{-1/x^2}\sin(1/x)$ extended by zero at the origin. Even an isolated strict maximum can be infinitely flat, as for~$-e^{-1/x^2}$ with the same extension. More importantly, a smooth function can rise to a constant plateau, fall from it and then rise to its first \emph{strict} maximum. The slope has already been negative before that maximum. For a smooth equilibrium family we must therefore assume monotonicity on the initial arc or prove it separately.

\begin{proposition}[Continuation along a monotone initial arc]\label{mod:closed-prefix}
Under the regularity and seed assumptions of
Theorem~\ref{mod:thm:conditional-general}, any connected initial arc with
$\dot{\widehat b}\geqslant0$ has the same gap conclusion up to and locally
across each regular endpoint, whether or not a negative slope occurs later.
\end{proposition}
\begin{proof}
Apply Proposition~\ref{resp:continue} on the given arc and
Corollary~\ref{resp:persistence} at its endpoint. For a compact arc
take a finite subcover as above.
\end{proof}

\section{The conjecture on continuation of the King branch}
\index{King law!continuation for arbitrary data}

For $\Phi(z)=e^z-1$ the unique germ of Chapter~\ref{mod:king} exists for every pair $A_0,N_*>0$. Conjecture~\ref{fp:king-conjecture} asks whether that same germ extends through a finite first strict binding maximum and past it, with compact regular stars, $N=N_*$ and $N_a<0$ throughout. A large prescribed value of $A_0N_*^2$ is sufficient by Theorem~\ref{fp:main}. For general positive data this continuation remains open.

\begin{corollary}[Effect of a King continuation for one pair]\label{mod:king-conditional}
Suppose the continuation in Conjecture~\ref{fp:king-conjecture} exists for the specified pair. There are $\delta,\gamma>0$ for this pair such that
\[
 Q_\kappa[g]\geqslant\gamma\|g\|_{X_\kappa}^2,\qquad
 g\in H_\kappa,\quad 0<\kappa\leqslant\kappa_b+\delta .
\]
On this interval the spherical linearized evolution on $H_\kappa$ is bounded by $\gamma^{-1/2}$ for every real time. The auxiliary form $Q|_V$ is nonnegative through the first peak. At each stationary point of $\widehat b$ up to and including the peak, its radical is the tangent line to the fixed-number graph. Immediately after the peak $Q|_V$ has one negative direction.
\end{corollary}
\begin{proof}
At each finite~$a>0$ the King density, pressure and number moments are analytic for positive enthalpy by their fixed-interval beta representations. In the shell one can integrate in $y$ down to zero and differentiate in the parameters at a fixed endpoint. The nonvanishing $N_a$ gives a locally analytic fixed-number graph. Its binding derivative is analytic and positive at sufficiently small $\kappa$, so it cannot vanish identically on the connected graph. The zeros of $\widehat b'$ are therefore locally finite. The metric and its regular central responses have the centre expansions of Lemma~\ref{resp:detect}. The cutoff is simple and the closed corrected transport has the required kernel properties. All these checks are local at a star of finite radius with~$\kappa>0$ and permit a different neighbourhood at each parameter. The analytic weak-field result of Chapter~\ref{mod:king} provides the uniform initial two-constraint estimate. Applying Theorem~\ref{mod:thm:conditional-general} and a finite cover of the remaining closed interval gives the accessible gap. The inertia formula~\eqref{resp:inertia} gives the auxiliary negative index to the right. Energy conservation and $Q[g]\leqslant\|g\|_X^2$ give the group bound.
\end{proof}

\section{Stability on a given branch and existence of a first peak}
\index{first maximum!existence}

On a regular fixed-number graph the identity
\[
 \widehat b'=-\frac{M_\kappa N_a-M_aN_\kappa}{N_*N_a}
\]
gives a sufficient test for the existence of a first maximum of the binding fraction. Suppose the graph has positive binding derivative near zero, extends to a star with compact matter support at some finite $K$ with $\widehat b'(K)<0$, and its stationary points are locally finite. Choose $\kappa_0>0$ inside the initial positive interval. The continuous derivative has only finitely many zeros on $[\kappa_0,K]$, so there is a first change from positive to negative, which gives a strict local maximum. We can pass over any stationary point at which the derivative retains its sign. Given a uniform weak-field coercivity estimate and the hypotheses of the continuation theorem, the sign test yields an energy gap beyond the peak. Both signs must be established on the same curve of fixed particle number.

In Theorem~\ref{fp:main} the finite negative slope is obtained first for the kinetic polytrope with~$k=1$. After the amplitude scaling of Proposition~\ref{co:homology}, the equation for the level becomes $a=\varepsilon\mathcal N(\kappa,a)^2$. Small $\varepsilon=(A_0c_1N_*^2)^{-1}$ makes this equation a contraction on an entire finite interval and controls the derivative of the resulting graph. On that interval the normalized binding derivative along the graph with varying~$a$ approaches the slope of the limiting profile and hence inherits its negative sign at the chosen depth. For arbitrary fixed $\varepsilon$, the factor $\sqrt\kappa$ in the number equation still gives the local King germ, but gives no corresponding bound at a prescribed positive $K$.

For the fixed-$a$ King sequence with~$a=1$, the interval calculation proves $\mathcal J>0$ on a segment where $b_\kappa$ becomes negative. Both the stars and the derivative along this sequence differ in general from those on $N=N_*$. For a power law the two binding curves coincide, yet Theorem~\ref{mod:critical} gives an entire component of the set of central depths yielding compactly supported equilibria on which~$b'>0$. Thus even exact knowledge of stability on every star of a component leaves a separate question of whether the component ever reaches a binding maximum.

\section{Ipser's turning-point criterion}\label{ip:comparison}
\index{turning point!Ipser's criterion}\index{binding energy!total and fractional}\index{dynamical accessibility!at a turning point}

What changes sign at a turning point? In Ipser's argument it is an eigenvalue of the second variation in a constrained extremum problem. The quadratic form for the collisionless evolution is tested on a smaller space. Keeping track of these two spaces explains both the reach of his criterion and the significance of the King result.

\paragraph{From one star to a sequence.}
Fix a phase-space functional $W$, the stellar mass spectrum $dN/dm$, and the interior trace $F_{\rm cut}$ of the distribution at its cutoff. At a spherical equilibrium Ipser tested whether $W$ has a local maximum at fixed ADM mass $M$, spectrum and trace. His test requires the constrained second variation to be negative definite. In the normalization with positive mass multiplier the equivalent test is a local minimum of $M$ at fixed $W$, spectrum and trace. A phase-preserving spherical displacement preserves $W$, the stellar mass spectrum and the cutoff trace. Stationarity gives zero first-order ADM mass variation for its tangent. The ADM mass can change at second order along such a displacement, which is exactly what the energy-minimum test measures. Positivity of the mass variation on the larger class therefore suffices for positivity on the perturbations generated by collisionless motion. Ipser defined dynamical stability by boundedness in time of all admissible perturbations~\cite[pp.~1107--1108, Sect.~V(a)]{Ipser80}.

Now take a smooth sequence of equilibria with the same functional, spectrum and trace, starting at a known constrained maximum of $W$. The values of $M$ and $W$ may vary along it. The total rest energy $M_0=\int m\,dN$ is constant in units $c=1$. Hence a maximum of $M_0-M$ is a minimum of $M$, and a minimum of binding is a maximum of $M$. Ipser followed the constrained extremum from the end of the sequence where the maximum property was known. In the absence of spherical bifurcations and under the spectral hypotheses of his turning-point rule, the sufficient stability criterion extends up to the first binding extremum encountered in that direction~\cite[eqs.~(48)--(50) and Sect.~V(b)]{Ipser80}. The rule presupposes such a sequence. For a single species of unit rest mass with $N=N_*$, total binding is $N_*\widehat b$, so the total and fractional binding extrema occur at the same stars.

The functional~$W$ is fixed along the sequence. Its value at the equilibrium varies with~$M$ according to~\eqref{ip:king-first-law} for the King law. The condition~$N_a\ne0$ gives a local graph in the selected two-parameter sheet. Spherical bifurcations in a larger class of equilibria are a separate question. Our classification of the static responses and our continuation theorem use local hypotheses in place of Ipser's global assumption on bifurcations.

\paragraph{The orientation of a simple turn.}
Ipser plotted the mass $M$ on the vertical axis and the conjugate multiplier $\beta$ on the horizontal axis. A short calculation gives his orientation rule at a simple turn. Use a smooth local chart $(M,\xi)$ of the comparison class with spectrum and trace held fixed, where $\xi$ collects the remaining degrees of freedom. Let $W$ be $C^3$ in the chart and let $s\mapsto(M(s),\xi(s))$ be a $C^2$ branch of equilibria. Write $W_{\xi}=0$, $\beta=W_M$ and let $A=W_{\xi\xi}$ represent the constrained Hessian in a fixed inner product. In Hilbert coordinates assume this is a differentiable family of bounded self-adjoint operators and the crossing eigenvalue is simple and isolated. A dot denotes differentiation in the direction of traversal of the sequence. Differentiation of stationarity gives
\begin{equation*}
 A\dot\xi=-W_{\xi M}\dot M,\qquad
 \dot\beta=W_{MM}\dot M+\langle W_{\xi M},\dot\xi\rangle\,.
\end{equation*}
At a turn $s=s_0$ with $\dot M=0$ and $\dot\beta\,\ddot M\ne0$, the vector $\dot\xi$ spans the simple kernel. Differentiate $A\dot\xi=-W_{\xi M}\dot M$ at $s_0$. Since $\dot M(s_0)=0$, pairing with $\dot\xi$ gives
\[
 \langle\dot A\dot\xi,\dot\xi\rangle
 =-\ddot M\langle W_{\xi M},\dot\xi\rangle
     -\langle\ddot\xi,A\dot\xi\rangle=-\ddot M\dot\beta.
\]
For a differentiable normalized eigenvector $e$ with $e(s_0)=\dot\xi/\|\dot\xi\|$, take the inner product of
$\dot A e+A\dot e=\dot\lambda e+\lambda\dot e$ with $e$ at the turn, where $Ae=\lambda e=0$. This gives
\begin{equation}
 \dot\lambda(s_0)\|\dot\xi(s_0)\|^2
 =\langle\dot A\dot\xi,\dot\xi\rangle\big|_{s_0}
 =-\dot\beta(s_0)\ddot M(s_0)\,.
 \label{ip:orientation}
\end{equation}
For the plane curve $(\beta,M)$, the signed curvature at the turn has the sign of $\dot\beta\,\ddot M$. A clockwise turn thus takes one eigenvalue of the $W$ Hessian from negative to positive. A counterclockwise turn takes one from positive to negative. This local calculation supplies the sign at a simple isolated crossing. Applying the diagram along a whole sequence also requires control of bifurcations and of possible losses of definiteness away from the displayed turn. Ipser stated the relativistic rule in Section~IV, referring to the earlier Newtonian derivation~\cite[pp.~1106--1107]{Ipser80}.

\paragraph{The King peak.}
For the lowered King law, the first-variation identity~\eqref{ip:king-first-law} gives $\widehat W'=\beta\widehat M'=-\beta N_*\widehat b'$ with $\beta=a/E_0>0$. Thus the first strict binding maximum is a local minimum of $\widehat W$ \emph{along the analytic fixed-number graph}. The constrained maximum test at a single star compares states at its given mass. Neighbours along the graph generally have different masses.

For a graph covered by Corollary~\ref{mod:king-conditional}, write $u=\partial_\kappa f+a'\partial_a f$ for its tangent. At a stationary parameter $DM[u]=DN[u]=0$. Completeness of the two static responses identifies $\mathbb R u$ as the entire radical of $Q|_V$ there. Near a stationary point reached along the initial nondecreasing arc, the proof of Proposition~\ref{resp:continue} gives $n^-(Q|_{Y_N})=1$ and $h>0$. Since $D_0=\widehat M'=-N_*\widehat b'$, the exact index formula~\eqref{resp:inertia} yields
\begin{equation*}
 n^-(Q|_V)=\mathbf1_{\{\widehat b'<0\}}\,.
\end{equation*}
The sign of the first derivative suffices even when $\widehat b''=0$. A stationary point with increasing binding on both sides leaves the auxiliary negative index unchanged. A first strict maximum gives one negative direction immediately to its right.

The tangent at the maximum changes an angular Casimir to first order. The differential of this Casimir vanishes on $H$, so the null line of $Q|_V$ intersects $H$ only at zero. The compactness argument in Corollary~\ref{resp:persistence} then gives a strictly positive bound on $H$ at the peak and carries it across the peak. With the weak-field bound this yields constants $\gamma,\delta>0$ for the chosen graph and the kinetic norm estimate
\begin{equation*}
 \|U_\kappa(t)g\|_{X_\kappa}\leqslant\gamma^{-1/2}\|g\|_{X_\kappa}
 \quad(g\in H_\kappa,\ t\in\mathbb R,\ 0<\kappa\leqslant\kappa_b+\delta)\,.
\end{equation*}

\paragraph{The direction of the implications.}
Write $Q|_V\geqslant c\|\cdot\|_X^2$ for coercivity on the larger subspace~$V$ and
$Q|_H\geqslant c\|\cdot\|_X^2$ for coercivity on the accessible subspace at the same star. Then
\[
 Q|_V\geqslant c\|\cdot\|_X^2
 \quad\Longrightarrow\quad
 Q|_H\geqslant c\|\cdot\|_X^2
 \quad\Longrightarrow\quad
 \text{bounded radial linear evolution on }H.
\]
The second implication uses the closed generator and conservation of
the quadratic energy proved in Chapter~\ref{ch:evolution}. At one star the compressed operator is the identity minus a compact operator, so strict positivity on every nonzero vector gives a gap. To obtain a common bound by this argument we must control the gap as the star varies.

For the fixed-number King graph of Theorem~\ref{fp:main}, $Q|_V$ has a null line at the first binding maximum and $Q|_H$ is coercive there. Thus the first implication cannot be reversed. Theorem~\ref{lin:stability-levels} gives the converse to the second implication under the fixed-star hypotheses of Chapter~\ref{ch:evolution}. A single accessible perturbation of negative energy gives~$n^-(Q|_H)\geqslant1$ and hence a growing mode by Theorem~\ref{lin:mode-count}. Positivity on a finite list of trial perturbations leaves the infimum on the unit sphere of~$H$ undetermined.

\paragraph{The proposed converse.}
Ipser compared the first maximum with stability calculations for the relativistic polytropic clusters tabulated in his earlier paper. For the sequences in Tables~4 and~6 he identified a mass minimum near the weak-field end and scaled the density to keep the prescribed total rest mass fixed. The observed agreement of the two thresholds, within the accuracy of those calculations, led him to suggest that the sufficient condition might also be necessary~\cite[p.~1109, Sect.~VI(a)]{Ipser80}. For the fixed-number King graphs constructed by Theorem~\ref{fp:main}, the interval of bounded radial evolution to the right of $\kappa_b$ rules out the universal claim of immediate instability at the first binding maximum. Here the size condition on~$A_0N_*^2$ ensures existence of the graph. For general positive data, Corollary~\ref{mod:king-conditional} assumes the continuation in Conjecture~\ref{fp:king-conjecture}. In Sects.~\ref{br:inverse}--\ref{mix:mass-law}, we determine how far these conclusions extend when the integrand of the variational functional or the stellar mass spectrum changes. The moving hard cutoff requires the surface variation of Sect.~\ref{ip:edge}.

\section{A common variational integrand for one species}\label{br:inverse}
\index{Ipser's criterion!inverse microscopic law}\index{first-peak theorem!variational formulation}
Which of Ipser's sequences have the microscopic form used in this book? Consider isotropic equilibria of one species of unit rest mass, with the full energy band below a finite cutoff occupied on each star. Prescribe a common integrand $w(u)$ for $W[f]=\iint e^{\lambda_f}w(f)\,dx\,dv$, with $w(0)=0$. Suppose $w'$ extends continuously to zero and is strictly decreasing on the occupied density interval $[0,u_{\max})$. Write
\begin{equation}
 G(u)=w'(0)-w'(u),\qquad S=\sup_{0\leqslant u<u_{\max}}G(u)\,.
 \label{br:inverse-map}
\end{equation}
Then $G$ increases from zero and has a continuous inverse on $[0,S)$. For a positive multiplier $\beta$, the Euler--Lagrange equation of Sect.~\ref{ip:variational} is $w'(f)=\beta E-\alpha$ in matter~\cite[eqs.~(30)--(31)]{Ipser80}. If $f\to0$ at a finite cutoff $E_0>0$, taking the occupied-side limit determines $\alpha=\beta E_0-w'(0)$. Subtraction gives
\begin{equation}
 G(f)=\beta(E_0-E)=a\eta,\qquad
 a=\beta E_0,\quad \eta=1-E/E_0\,.
 \label{br:inverse-energy}
\end{equation}
Fix a positive normalization $A_0$ and define $\Phi(s)=G^{-1}(s)/A_0$ for $0\leqslant s<S$. Equation~\eqref{br:inverse-energy} gives the common microscopic law $f=A_0\Phi(a\eta)$ wherever $E<E_0$, for each equilibrium whose occupied arguments lie in that interval. The vacuum value for $E\geqslant E_0$ is zero. The choice of $w$ fixes the scale of the microscopic argument. The two multipliers, and hence $a$, can vary from star to star.

Conversely, let $\Phi$ be continuous and strictly increasing from $\Phi(0)=0$. For a fixed $A_0>0$ choose a constant $B$ and set, throughout the range of occupied densities,
\begin{equation}
 w(u)=Bu-\int_0^u\Phi^{-1}(t/A_0)\,dt\,.
 \label{br:inverse-primitive}
\end{equation}
On every star of the sheet~\eqref{fp:family}, $w'(f)=B-a\eta=(a/E_0)E-(a-B)$. This verifies the original stationarity relation with $\beta=a/E_0$ and $\alpha=a-B$. Changing $B$ adds a multiple of the fixed particle number to $W$. These two constructions identify the distributions and the stationary equation. To decide stability or to construct a curve one must also use the field equations and the perturbation spaces.

\Needspace{10\baselineskip}
\begin{corollary}[First peak for an analytic variational integrand]\label{br:analytic-w}
Assume in addition that $w$ extends real analytically across zero and $w''(0)<0$. For the normalization just chosen let $C_\Phi$ be the constant of Theorem~\ref{fp:main}. For every prescribed $N_*>0$ such that
\begin{equation*}
 \frac{N_*^2}{-w''(0)}>C_\Phi
\end{equation*}
there is a regular fixed-number branch issuing from the weak-field end, locally selected by the small-$a$ solution of the number equation. Its binding fraction reaches a finite first strict maximum $\kappa_b$. For that branch there are $\delta,\gamma>0$ such that $Q_\kappa[g]\geqslant\gamma\|g\|_{X_\kappa}^2$ for $g\in H_\kappa$ and $0<\kappa\leqslant\kappa_b+\delta$. The radial linear group on $H_\kappa$ is bounded by $\gamma^{-1/2}$ for all real times throughout this interval.
\end{corollary}
\begin{proof}
We have $G'(0)=-w''(0)>0$. Thus $G$ has an analytic inverse near zero~\cite[Thm.~15.3(b)]{DeimlingNFA} and $A_0c_1=(G^{-1})'(0)=1/[-w''(0)]$, where $c_1=\Phi'(0)$. The threshold is exactly $A_0c_1N_*^2>C_\Phi$. Theorem~\ref{fp:main} constructs the required branch in the small-$a$ strip where the occupied arguments remain in the inverse chart. Its uniqueness there, $N_a<0$, first-peak conclusion and coercivity estimate all carry over via~\eqref{br:inverse-energy}.
\end{proof}

For a prescribed $w$, the choice of $A_0$ in this construction splits the fixed function $G^{-1}$ into an outer factor and a normalized profile. In the original prescription with $\Phi$ held fixed, changing $A_0$ changes $w$ through~\eqref{br:inverse-primitive}. We can also rescale the variational functional. Replacing $w$ by $dw$, $d>0$, multiplies $G$, $\alpha$ and $\beta$ by $d$. The new microscopic law is $\Phi(s/d)$ and the new dilation parameter is~$da$, so the distributions are unchanged. The rescaled profile has edge slope $c_1/d$. Applying the same change of scale to the theorem gives the admissible threshold constant $C_\Phi/d$. The size restriction compares data in one fixed normalization.

For a less regular $w$, the correspondence~\eqref{br:inverse-energy} can still hold while the inverse has a singular or flat edge. On a given fixed-number graph, Theorem~\ref{mod:thm:conditional-general} gives sufficient conditions for the gap to persist. The static responses must be regular near the centre and separable by the differentials~$D\mathcal C_\chi$, the physical evolution and compact energy forms must have the stated continuity, and the graph must start with the required positive estimate and extend across the first loss of monotonicity as a regular level arc.
If~$\dot{\widehat b}$ becomes negative, the gap persists on a right neighbourhood of~$s_\downarrow$, even when the arc turns or stationary points accumulate. If the stationary points are locally isolated, $s_\downarrow$ is the first strict binding maximum. A uniform estimate near the weak-field limit gives a single bound throughout the initial interval.

\paragraph{Power-law examples and the existence of a peak.}
Take $w(u)=Bu-Du^{1+1/k}$ with $D>0$ and $k>0$. Then $G(u)=D(1+1/k)u^{1/k}$. For $\Phi(s)=s^k$ the variational normalization is $A_0=[D(1+1/k)]^{-k}$, so every $A_0>0$ occurs with a suitable common integrand. Let $N_1(\kappa)$ be the particle number of the reference star with profile $\eta_+^k$. On each interval of central depths yielding compactly supported reference stars, the amplitude scaling of Chapter~\ref{mod:polytropes} gives, for every $N_*>0$,
\begin{equation*}
 a(\kappa)=\left(\frac{N_1(\kappa)^2}{A_0N_*^2}\right)^{1/k},
 \qquad \widehat b(\kappa)=1-\frac{M_1(\kappa)}{N_1(\kappa)}\,.
\end{equation*}
Here $M_1$ denotes the reference ADM mass. The same scaling transfers the accessible gap. Indeed, for $\zeta=A_0a^k$ and $S_\zeta g(x,v)=\zeta g(\sqrt\zeta\,x,v)$, both $Q$ and the squared kinetic norm acquire the factor $\zeta^{-1/2}$ as in Sect.~\ref{weak:normalize}. Moreover~\eqref{lin:corrected} gives $\mathcal B_\zeta S_\zeta=\sqrt\zeta\,S_\zeta\mathcal B_1$ on the core obtained by multiplying smooth interior tests by the reference weight~$q$, and hence by closure on the full domain. Thus $S_\zeta H_1=H_\zeta$ at each corresponding star, even when $\zeta$ varies with $\kappa$. Corollary~\ref{mod:poly-ranges} now supplies a finite first peak and a uniform accessible gap across it on the component issuing from the weak-field end for every $0<k\leqslant2+\varepsilon_2$, at every prescribed $A_0,N_*>0$. For $2+\varepsilon_2<k<7/2$ the same gap follows if this initial interval of finite-radius equilibria contains a first peak.

A common variational integrand alone does not guarantee a binding peak. Take $k=7/2-\delta$ for sufficiently small $\delta>0$. By Theorem~\ref{mod:critical}, $b'(\kappa)>0$ throughout the first interval of central depths giving compactly supported reference stars. Amplitude scaling preserves this interval and the binding curve, so the fixed-number branch just constructed has no first binding maximum on that component for any $N_*>0$. Throughout that component the same norm scaling transfers the bound $\sqrt{40}$ of Theorem~\ref{mod:critical} to the fixed-number stars. Thus even among continuous one-species polytropes, some choices of the common variational integrand give no peak on the initial component. The stability of branches that do reach a peak is a separate question.

\section{Radial perturbations of a discrete mass spectrum}
\label{mix:section}
\index{mass spectrum!proportional equilibrium profiles}
A single distribution can determine the equilibrium of several massive species even when they have different particle counts and admit independent perturbations. We assume that their equilibrium distributions are proportional as functions of momentum \emph{per unit rest mass}. In the units of Chapter~\ref{ch:spherical}, fix masses $m_i>0$ and constants $c_i>0$, $1\leqslant i\leqslant d$, with $\sum_i m_i c_i=1$. In the normal observer's frame put $v=p_{\rm loc}/m_i$. Write $f_i$ for the number distribution per unit proper volume and per $d^3v$, absorbing the constant Jacobian from $d^3p_{\rm loc}$. Set
\begin{equation}
 F=\sum_i m_i f_i,\qquad f_i^0=c_i F^0,\qquad
 E=e^\mu\epsv,\quad E_i=m_i E .
 \label{mix:distribution}
\end{equation}
Proportionality is required only of the backgrounds. On the occupied region take \mbox{$F^0=A_0\Phi(a(1-E/E_0))$}, with zero trace at the cutoff as before. Species~$i$ has amplitude $c_i A_0$ and cutoff energy $m_i E_0$.

The energy density, radial pressure and radial energy flux are obtained by integrating $F$ against $\epsv$, $w^2/\epsv$ and $w$, respectively. Indeed each particle contributes $m_i\epsv$ to the energy in the observer's frame, while its radial velocity is $w/\epsv$. For a common metric the coordinate-time geodesic transport of $(x,v)$ is independent of the mass, since in~\eqref{geo:eq-vlasov} both $p^\mu$ and the change of momentum scale with $m_i$. Summing the species equations with weights $m_i$ thus gives exactly the one-species Einstein--Vlasov system for $F$, even when the distributions are not proportional. Its number functional now measures the total rest mass $M_0=\sum_i m_i N_i$, where $N_i=\iint e^\lambda f_i\,dx\,dv$. Along the chosen equilibrium family $N_i=c_iM_0$, so fixing $M_0$ fixes the full discrete mass spectrum, that is, the count at each mass. Conversely, for any prescribed counts $n_i>0$, take $M_0=\sum_i m_i n_i$ and $c_i=n_i/M_0$. The binding fraction $1-M/M_0$ is the one used for $F^0$.

\paragraph{Gravitational and composition variables for two species.}
Before passing to $d$ species, take two and set $p_i=m_ic_i$, so
$p_1+p_2=1$. In variables $h_i=g_i/c_i$, put
$\bar h=p_1h_1+p_2h_2$ and $\Delta=h_1-h_2$. Then
\[
 h_1=\bar h+p_2\Delta,\qquad h_2=\bar h-p_1\Delta,\qquad
 p_1\|h_1\|_X^2+p_2\|h_2\|_X^2
 =\|\bar h\|_X^2+p_1p_2\|\Delta\|_X^2.
\]
The Einstein field variation depends only on $\bar h=\sum m_ig_i$.
In the linearized species equations its forcing is identical for $h_1$
and $h_2$. Subtraction gives $\partial_t\Delta=T\Delta$, while
$\partial_t\bar h=G\bar h$ is the full effective equation. The difference~$\Delta$ is transported along geodesics of the fixed background metric and has constant norm.
The two species admit independent generating functions, so their displacements need not be proportional. The projection of their physical tangents onto
$\bar h$ is accessible by the calculation in the proof below. This
explicit two-species decomposition is the finite-dimensional form of
the projection defined by averaging over masses in the next section.

\begin{corollary}[Transfer to a fixed discrete mass spectrum]\label{mix:cor}
Take a fixed-number graph of $F^0$ with a finite first peak and a uniform accessible gap through a right neighbourhood of that peak, as in Theorem~\ref{fp:main}, Corollary~\ref{mod:king-conditional}, or the power-law examples of Sect.~\ref{br:inverse}, writing $M_0$ for its prescribed number in the effective unit-mass problem. The species equilibria~\eqref{mix:distribution} have the same finite first binding maximum. On the interval of coercivity through and beyond that maximum the full radial species evolution is uniformly bounded in the kinetic norm below for all dynamically accessible perturbations. The bound also holds for arbitrary relative perturbations whose total perturbation belongs to the effective accessible space. For the analytic simple-cutoff construction of Theorem~\ref{fp:main} the data condition is $A_0\Phi'(0) M_0^2>C_\Phi$.
\end{corollary}

\begin{proof}
At a fixed star let $q=-\partial_E F^0$ on the common support and use the corresponding space $X$ of Chapter~\ref{ch:evolution}. For an arbitrary species perturbation $\boldsymbol g=(g_i)$ define $g=\sum_i m_i g_i$ and $r_i=g_i-c_i g$. The inverse kinetic weight for species $i$ is determined by $-\partial_{E_i} f_i^0=c_i q/m_i$. Thus
\begin{equation}
 \|\boldsymbol g\|_{\rm mix}^2
 =\sum_i(m_i/c_i)\|g_i\|_X^2
 =\|g\|_X^2+\sum_i(m_i/c_i)\|r_i\|_X^2 .
 \label{mix:norm}
\end{equation}
Indeed $\sum_i m_i c_i=1$ and the mixed term after inserting $g_i=c_i g+r_i$ is
\[
 2\sum_i (m_i/c_i)\langle c_i g,r_i\rangle_X
 =2\left\langle g,\sum_i m_i(g_i-c_i g)\right\rangle_X=0 .
\] The map $\boldsymbol g\mapsto(c_i g)_i$ is an orthogonal projection.

Here the space of dynamically accessible multispecies perturbations is the closure in the kinetic norm of the tangents to independent smooth spherical canonical rearrangements on the occupied interiors, with the induced common metric variation. As in Proposition~\ref{var:generated-tangent}, we take the derivatives almost everywhere at fixed~$(x,v)$ and take the closure in the kinetic norm. To check its projection, use the specific canonical radial momentum $P=e^\lambda w$ and specific squared angular momentum $L=|x\times v|^2$. For species $i$ the physical canonical radial momentum is $m_iP$. A spherically symmetric canonical generating function may be written $m_i h_i(r,P,L)$, with each $h_i$ chosen independently. In the radial bracket the factor $m_i$ cancels the change of momentum variable; $L$ is passive. In the specific canonical coordinates the density variation is therefore $k_i=c_i\{h_i,\mathfrak F^0\}_{r,P}$, choosing the sign of the generating function accordingly. The total canonical tangent has the single-species generating function $\bar h=\sum_i m_i c_i h_i$. Pulling back to orthonormal momenta gives
\begin{equation*}
 k_i^\sharp=g_i-c_i w\partial_wF^0\,\delta\lambda_g,\qquad
 \delta\lambda_g=e^{2\lambda}m_g/r ,
\end{equation*}
by~\eqref{var:pullback}. Summing recovers the same metric response and physical tangent as the one-species rearrangement. Indeed, for $k^\sharp=\sum_i m_i k_i^\sharp$ substitute $g=k^\sharp+w\partial_wF^0 e^{2\lambda}m_g/r$ in the mass equation. Since $\int\epsv w\partial_wF^0\,dv=-(\rho+p)$, the unique regular solution is
\[
 m_g(r)=e^{-(\lambda+\mu)(r)}
 \int_0^r 4\pi s^2 e^{(\lambda+\mu)(s)}\int\epsv k^\sharp(s,v)\,dv\,ds,
\]
by~\eqref{var:canonical-mass-ode}.

A smooth interior canonical generating function $h$ gives $k^\sharp=T(q h^\sharp)$ for $T$ of Sect.~\ref{lin:transport-section}. For odd $h$, $g=\mathcal B(q h^\sharp)$ satisfies the pullback identity by the flux formula~\eqref{lin:flux}, $p_{q h^\sharp}=0$ and $\partial_wF^0=-q e^\mu w/\epsv$. For even $h$ the tangent $T(q h^\sharp)$ is odd and its radial mass variation is zero. There is an explicit preimage under $\mathcal B$. With $p_{q h^\sharp}=\int (w^2/\epsv)q h^\sharp\,dv$, solve
\begin{equation*}
 z'+(\mu'+\lambda')z=-4\pi r e^{2\lambda}p_{q h^\sharp},\qquad z(R)=0 .
\end{equation*}
The even-sector identity in Sect.~\ref{ops:flow} gives $\mathcal J(h^\sharp+Ez)=h^\sharp$ and $\mathcal B(q(h^\sharp+Ez))=T(qh^\sharp)$. Indeed $p_{qEz}=(\rho+p_r)z$ and $\mu'+\lambda'=4\pi r e^{2\lambda}(\rho+p_r)$. For an interior test the right hand side is continuous and vanishes near the surface. The solution and its first derivative are bounded on the finite star, as is $T(Ez)=-e^{2\mu-\lambda}w z'$. The finite weighted measure $q e^\lambda\,dx\,dv$ and the maximal transport realization put $qEz$ in $D(T_X)$. Splitting $\bar h$ into these two parities proves $g\in H$ for the smooth independently generated species tangents. The contraction $\|g\|_X\leqslant\|\boldsymbol g\|_{\rm mix}$ extends this inclusion to their closure in the norm~$\|\cdot\|_{\rm mix}$.

Write the Vlasov equation at a given metric as $\partial_t f_i+\mathcal D f_i=0$. Subtract $c_i$ times the aggregated equation and linearize about~\eqref{mix:distribution}. The background difference is identically zero, so the variation of $\mathcal D$ acting on this difference vanishes. Each $r_i$ satisfies $\partial_t r_i=T r_i$ on the static metric, whereas $g$ evolves by the full single-species group $U(t)$. Since $T$ is skew-adjoint on $X$, the relative norms are constant. This also constructs the closed species group: under the isometry~\eqref{mix:norm} it is the direct sum of $U(t)$ and copies of $e^{tT}$ restricted to $\sum_i m_i r_i=0$. On smooth data it solves the linearized equations just derived, and it extends by continuity to the product kinetic space. If $Q[g]\geqslant\gamma\|g\|_X^2$ for $g\in H$ on the stated branch interval, then throughout that interval
\begin{equation*}
 \|\boldsymbol g(t)\|_{\rm mix}
 \leqslant \max(1,\gamma^{-1/2})\,\|\boldsymbol g(0)\|_{\rm mix},
 \qquad t\in\mathbb R .\qedhere
\end{equation*}
\end{proof}

This construction also identifies the common functional in Ipser's mass-spectrum convention~\cite[eqs.~(13)--(16), (30)]{Ipser80}. If the effective density $w_0(u)=-C_{A_0}(u)$ obeys $w_0'(F^0)=\beta E-\alpha$, assign species $i$ the fixed density $w_i(u)=m_i c_i w_0(u/c_i)$ in the $d^3v$ convention. At equilibrium $w_i'(f_i^0)=\beta E_i-m_i\alpha$. Thus the mass-energy multiplier $\beta=a/E_0$ is common and the number multipliers are $m_i\alpha$. This proves the correspondence for these discrete spectra and shared profiles. At a single star different energy profiles can also be treated by allowing the projection coefficients to depend on the conserved energy.

For a finite mixture write $P\boldsymbol g=\sum_i m_i g_i$ and
$(Jh)_i=b_i h$, where the fractions $b_i$ are defined below.
The kinetic weights give $J^*=P$ and $PJ=I$. Consequently the
orthogonal decomposition
\[
 \boldsymbol g=JP\boldsymbol g+(I-JP)\boldsymbol g
\]
separates aggregate motion from transport in the fixed background on $\ker P$.
The dynamical bound needs only $P\boldsymbol g\in H$. The proof gives
this inclusion for independently generated data and their closure.
It requires no characterization of all species data with that aggregate.

\begin{proposition}[Different energy profiles at a fixed star]\label{mix:energy-fractions}
Let a regular compact spherical isotropic mixture have number densities $F_i^0(E)$ per $d^3v$, with common occupied region $\Omega$ in specific energy, zero cutoff traces and $q_i(E)=-(F_i^0)'(E)>0$ there. Put $F^0(E)=\sum_i m_i F_i^0(E)$, $q=\sum_i m_i q_i$ and $b_i=q_i/q$. Assume the effective single-species equilibrium~$F^0$ satisfies the hypotheses for the transport and linearized realization used above, including the bounds on its momentum integrals. Assume the $b_i$ are smooth on the occupied interior. They satisfy
$0<b_i\leqslant1/m_i$; no positive lower bound on the fractions is required
in the weighted norm below. If the effective evolution has bound $C$ on $H$ for all times, the species evolution has bound $\max(1,C)$ on the space of independently accessible multispecies perturbations in the norm
\begin{equation*}
 \|\boldsymbol g\|_{\rm mix}^2
  =\sum_i\iint_\Omega \frac{m_i e^\lambda}{q_i}\,|g_i|^2\,dx\,dv .
\end{equation*}
\end{proposition}
\begin{proof}
The fields again depend on $g=\sum_i m_i g_i$ alone. On the smooth core the linearized Vlasov equation of Sect.~\ref{lin:group-section} for each species is
\begin{align*}
 \partial_t g_i&=Tg_i-q_i D_g,\\
 D_g&=e^{2\mu-\lambda}w\,(\delta\mu_g)'
         +e^\mu\frac{w^2}{\epsv}\,\partial_t\delta\lambda_g .
\end{align*}
With the convention $\partial_t f_i+\mathcal D f_i=0$, we have $D_g=-(\delta\mathcal D_g)E$ at fixed background energy $E$. Indeed, in~\eqref{geo:eq-vector} the variations of the common factor $e^{\mu-\lambda}$ cancel when the streaming operator acts on $E$. The remaining terms come from $\mu_r$ and $\lambda_t$. Only the factor $q_i$ in the forcing term depends on the species. Since $T b_i(E)=0$ and $\sum_i m_i b_i=1$, subtraction now gives $\partial_t(g_i-b_i g)=T(g_i-b_i g)$. Writing $r_i=g_i-b_i g$ gives the pointwise identity
\[
 \sum_i\frac{m_i}{q_i}|g_i|^2
 =\frac{|g|^2}{q}\sum_i m_i b_i
   +\frac{2g}{q}\sum_i m_i r_i+\sum_i\frac{m_i}{q_i}|r_i|^2
 =\frac{|g|^2}{q}+\sum_i\frac{m_i}{q_i}|r_i|^2.
\]
Integration against $e^\lambda dx\,dv$ gives the norm splitting. The weights $q_i^{-1}$ are invariant under the static flow. Consequently each relative evolution is isometric in its own kinetic norm, and the multiplication maps by $b_i(E)$ intertwine the static transport groups. The same direct-sum construction gives the closed group and the claimed bound once the total tangent belongs to $H$.

Finally, $\{b_i(\mathfrak E),\mathfrak E\}_{r,P}=0$, where $\mathfrak E$ denotes the equilibrium specific energy in canonical variables. Thus the weighted sum of the canonical tangents $\{h_i,F_i^0(\mathfrak E)\}_{r,P}$ is exactly $\{\sum_i m_i b_i(\mathfrak E)h_i,\mathfrak F^0\}_{r,P}$, where $\mathfrak F^0=F^0(\mathfrak E)$. The generating function on the right is $C^1$ in the regular chart. We approximate it in $C^1$ by smooth spherical tests with a common compact support in the interior. Also $\partial_w F_i^0=b_i\partial_w F^0$ in the pullback formula. The membership and closure argument of Corollary~\ref{mix:cor} therefore applies to independent species displacements.
\end{proof}

For example, start from any effective star in the proposition. Fix two masses and a smooth nonconstant function $\theta(E)$ with $\epsilon<\theta<1-\epsilon$ for some $\epsilon>0$. Split its energy slope by setting
\begin{equation*}
 F_1^0(E)=\frac{1}{m_1}\int_E^{E_0}\theta(s)q(s)\,ds,\qquad
 F_2^0(E)=\frac{1}{m_2}\int_E^{E_0}(1-\theta(s))q(s)\,ds
\end{equation*}
on the occupied band, with both densities zero above the cutoff. Then $m_1F_1^0+m_2F_2^0=F^0$ by the zero trace. The two profiles have distinct shapes and generate the original metric. Their independently perturbed evolution inherits the effective bound.

Proposition~\ref{mix:energy-fractions} applies star by star on any given sequence satisfying its hypotheses. A uniform bound for the effective stars gives the same uniform estimate for the mixtures in their respective kinetic norms. To apply it as a theorem about a fixed mass spectrum and a binding peak, one must verify that the selected sequence fixes each $N_i$, and establish the effective stability bound through that peak. Prescribing the aggregate rest mass alone does not imply constancy of the individual counts. The proportional profiles in Corollary~\ref{mix:cor} give a family for which both verifications follow directly.

\section{A prescribed distribution of stellar masses}\label{mix:mass-law}
\index{mass spectrum!continuous mass distribution}
A stellar mass spectrum specifies a measure of particle numbers, which can include both discrete populations and a continuum of masses. We give a construction for any prescribed nonzero finite positive Borel measure $\Lambda$ on a bounded interval $[m_-,m_+]\subset(0,\infty)$. Use one reference mass as the mass unit. Write
\begin{equation}
 S_*=\int m\,d\Lambda(m),\qquad
 d\nu(m)=S_*^{-1}d\Lambda(m),\qquad d\pi(m)=m\,d\nu(m).
 \label{mix:mass-measures}
\end{equation}
Here $S_*$ is the total rest mass in these units and~$\pi$ is the mass-weighted probability measure. The number density $f_m(x,v)$ is measured per $d\nu(m)$, per proper spatial volume and per $d^3v$, with $v=p_{\rm loc}/m$. Thus the total number of particles in any Borel set of masses $B$ at equilibrium is $\int_B N[f_m]\,d\nu(m)$. This convention also specifies the normalization of the variational integrand at an atom of the mass spectrum.

\Needspace{7\baselineskip}
\begin{corollary}[Transfer to a prescribed number measure on stellar masses]\label{mix:continuous}
Let $F^0_\kappa$ be an effective unit-mass branch with $N[F^0_\kappa]=S_*$. Suppose it has a finite first strict binding maximum $\kappa_b$ and the bound $\|U_\kappa(t)|_{H_\kappa}\|\leqslant C$ for $0<\kappa\leqslant\kappa_b+\delta$, for all real $t$, in the regular zero-trace setting of Chapter~\ref{ch:evolution}. Set $f^0_{m,\kappa}=F^0_\kappa$ for $\nu$-almost all $m$ in specific momentum. These equilibria have the prescribed number spectrum $\Lambda$, the same metric and binding curve, and a radial linear evolution bounded by $\max(1,C)$ throughout the same interval in the norm below for all dynamically accessible perturbations. Theorem~\ref{fp:main} supplies such a branch for analytic simple cutoffs with $A_0c_1 S_*^2>C_\Phi$. The power-law cases in Sect.~\ref{br:inverse} with $0<k\leqslant 2$ supply examples for every positive $S_*$.
\end{corollary}
\begin{proof}
The density entering the Einstein equations is $F=\int f_m\,d\pi$. At equilibrium this is $F^0_\kappa$, while the number in $B$ is $S_*\nu(B)=\Lambda(B)$. The ADM mass is thus that of the effective star, and the binding fraction is $1-M/S_*$.

Fix the star temporarily and write $X=X_\kappa$. The energy space of the mass-labelled perturbation $h$ is the Hilbert space $\boldsymbol X=L^2(\pi;X)$ with squared norm $\int\|h_m\|_X^2\,d\pi(m)$. The factor $m$ comes from differentiating the equilibrium profile with respect to the particle energy $mE$, as in~\eqref{mix:norm}. Define $P h=\int h_m\,d\pi(m)$ and let $\iota g$ denote the constant field $m\mapsto g$. Since $\pi$ is a probability measure, $P=\iota^*$ and $P\iota=I$. This gives the orthogonal decomposition
\begin{equation*}
 \|h\|_{\boldsymbol X}^2=\|P h\|_X^2+\int\|h_m-P h\|_X^2\,d\pi(m).
\end{equation*}
On fields constant on the cells of a finite Borel partition in $m$, the moments are finite weighted sums. The mass-averaged perturbation $P h$ therefore obeys the effective linearized equation. On such fields the equations are $\partial_t h_m=T h_m+(G-T)Ph$, where $G$ is the effective linearized generator and $T$ is static transport. Since $\pi$ has mass one, integration gives $\partial_t Ph=GPh$ and hence $\partial_t(h_m-Ph)=T(h_m-Ph)$. For independent smooth canonical generating functions constant on the cells, their average is a smooth generating function for~$P h$ in specific canonical momentum. The common metric variation in their pullback is the variation produced by $P h$, exactly as in Sect.~\ref{mix:section}. Hence $P h\in H$ for these displacements. This property extends to the closure in~$\boldsymbol X$ of the independently generated displacements. We take this closure as the accessible subspace. The estimate below also applies on the larger space of all fields with accessible mean.

Write $V(t)=e^{tT}$ for background transport. On the full space $\boldsymbol X$ the group is given explicitly by
\begin{equation}
  (\boldsymbol U(t)h)_m=U(t)P h+V(t)(h_m-P h).
 \label{mix:mass-group}
\end{equation}
This agrees with the smooth finite-partition equations. Such fields with values in $D(T)$ are a core for the transport generator acting separately at each mass. Indeed, simple functions are dense in $L^2(\pi;D(T))$ for the graph norm, by separability. The field term is the bounded operator $\iota(G-T)P$ from Proposition~\ref{lin:closed-group}, where $G$ is the effective linearized generator. It preserves this core property. Thus~\eqref{mix:mass-group} gives the closed linearized realization. It is strongly continuous by the effective group property and unitarity of $V(t)$, first on simple fields and then by density. For $Ph\in H$, orthogonality in~\eqref{mix:mass-group} and unitarity of $V(t)$ give
\[
 \|\boldsymbol U(t)h\|_{\boldsymbol X}^2
 \leqslant C^2\|Ph\|_X^2+\int\|h_m-Ph\|_X^2\,d\pi
 \leqslant \max(1,C^2)\|h\|_{\boldsymbol X}^2 .
\] This space contains the accessible displacements and also permits arbitrary square-integrable mass-dependent deviations with zero aggregate.
\end{proof}

In particular the mass spectrum can have a density with respect to $dm$ of any prescribed shape on the chosen interval. The restriction in this construction is the common equilibrium distribution in specific momentum. It gives a common cutoff per unit rest mass and fixes how each mass bin populates every orbit. The common functional also has a mass-resolved form. If $w_0'(F^0)=\beta E-\alpha$, take $w_m(u)=m w_0(u)$ per $d\nu\,d^3v$. Then $w_m'(f_m^0)=\beta mE-m\alpha$ as required by the Euler--Lagrange equation at each mass. In physical momentum the density and variational integrand are transformed with $d^3p_{\rm loc}=m^3d^3v$. If the equilibrium momentum profiles vary independently, one must also construct equilibria with the prescribed spectrum $\Lambda$.

At a given equilibrium, different masses may populate the same orbits in different proportions. The fraction of a perturbation that follows the gravitational field is then determined by the slope of each equilibrium density in energy.

\begin{proposition}[Mass-dependent energy profiles at a fixed star]\label{mix:continuous-profiles}
Use the measures $\nu,\pi$ in~\eqref{mix:mass-measures}. At a regular spherical isotropic equilibrium let $F_m^0(E)$ be jointly measurable number densities per $d\nu$ in specific momentum, with common occupied region $\Omega=\{E<E_0\}$ and zero cutoff traces. Suppose the effective profile $F^0=\int F_m^0\,d\pi$ satisfies the hypotheses of Sect.~\ref{lin:transport-section}, and set $q=-(F^0)'$. For almost every mass assume $q_m=-(F_m^0)'>0$ and $b_m=q_m/q$ is $C^1$ on the occupied energies. Assume $0<b_-\leqslant b_m\leqslant b_+<\infty$ with constants independent of $m$, and assume $|b_m'|$ is bounded uniformly in $m$ on compact subsets of the occupied energy interval. If $\|U(t)|_H\|\leqslant C$ for all $t\in\mathbb R$ at the effective star, the radial evolution of the mixture has bound $\max(1,C)$ for all independently accessible perturbations in the norm
\begin{equation*}
 \|h\|_{\boldsymbol X}^2
   =\int\!\iint_\Omega \frac{e^\lambda |h_m|^2}{q_m}\,dx\,dv\,d\pi(m).
\end{equation*}
The bound holds for every $h$ whose aggregate $P h=\int h_m\,d\pi$ belongs to $H$.
\end{proposition}
\begin{proof}
On any compact interval of occupied energies the bound $q_m\leqslant b_+q$ permits differentiation under the mass integral~\cite[Thm.~2.27]{FollandRA}. Thus $\int q_m\,d\pi=q$ and $\int b_m\,d\pi=1$. The bounds on $b_m$ identify $\boldsymbol X$ with $L^2(\pi;X)$ with equivalent norms. In the displayed kinetic norm the map $(Jg)_m=b_m(E)g$ is an isometry from $X$ to $\boldsymbol X$. Indeed $b_m/q_m=1/q$, so Fubini and $\int b_m\,d\pi=1$ give
\[
 \langle Jg,h\rangle_{\boldsymbol X}
 =\iint_\Omega \frac{e^\lambda}{q}\,g\!\int h_m\,d\pi\,dx\,dv
 =\langle g,Ph\rangle_X,\qquad PJg=g .
\]
Thus $J^*=P$. Hence $h=JPh+(I-JP)h$ is the orthogonal decomposition into the range of $J$ and $\ker P$.

The static flow preserves $E$, so the group $\boldsymbol V(t)$ is unitary on $\boldsymbol X$ and intertwines $J,P$ with the one-species transport group $V(t)$. Strong continuity follows on simple fields by equivalence of norms and then on the whole space by density. In the linearized Vlasov equation the field variation acts on $F_m^0(E)$ through $q_m$ times the same force for every $m$, as in Proposition~\ref{mix:energy-fractions}. The Einstein constraints use only $P h$. Writing $\boldsymbol T$ for static transport acting separately at each mass, the generator on its domain is $\boldsymbol T+J(G-T)P$. In fact $(J(G-T)Ph)_m=-b_mqD_{Ph}=-q_mD_{Ph}$ with $D_g$ as in Sect.~\ref{mix:section}, and
\[
 \|J(G-T)Ph\|_{\boldsymbol X}=\|(G-T)Ph\|_X
 \leqslant\|G-T\|_{X\to X}\,\|h\|_{\boldsymbol X}
\]
by Proposition~\ref{lin:closed-group} and the contraction property of $P$. Simple fields with values in $D(T)$ are a core for~$\boldsymbol T$ by equivalence of graph norms with those on $L^2(\pi;D(T))$. The bounded field term therefore gives the closed realization of the linearized equations there. Its group is
\begin{equation*}
 \boldsymbol U(t)h=J U(t)P h+\boldsymbol V(t)(I-JP)h .
\end{equation*}
Since $P\boldsymbol V(t)(I-JP)=V(t)P(I-JP)=0$, for $Ph\in H$ orthogonality gives
\[
 \|\boldsymbol U(t)h\|_{\boldsymbol X}^2
 =\|U(t)Ph\|_X^2+\|(I-JP)h\|_{\boldsymbol X}^2
 \leqslant\max(C^2,1)\|h\|_{\boldsymbol X}^2 .
\]

For accessibility take independent generating functions in specific canonical coordinates $s_m$ that are smooth interior tests and simple in the mass variable, and close their physical tangents in $\boldsymbol X$. In the specific canonical coordinates of Sect.~\ref{mix:section} put $\bar s=\int b_m(\mathfrak E)s_m\,d\pi$. Its support is contained in the union of the finitely many test supports. The local bound on $b_m'$ permits differentiation, so $\bar s$ is a compactly supported $C^1$ generating function. The bracket of $b_m(\mathfrak E)$ with $\mathfrak E$ vanishes, which gives
\begin{equation*}
 \int\{s_m,F_m^0(\mathfrak E)\}_{r,P}\,d\pi
     =\{\bar s,F^0(\mathfrak E)\}_{r,P}.
\end{equation*}
The metric term in the pullback~\eqref{var:pullback} also sums to the effective one since $\partial_wF_m^0=b_m\partial_wF^0$. Approximate $\bar s$ in $C^1$ on a common compact interior support by smooth spherical tests. Their physical tangents converge in $X$ by~\eqref{var:generated-g} and~\eqref{var:generated-nu}, using the bounds on the momentum integrals of $q$. Each such tangent lies in $H$ by Corollary~\ref{mix:cor}. Thus the aggregate of every tangent generated by a simple function of mass lies in $H$, and the contraction $P$ extends this property to the closure of these tangents in~$\boldsymbol X$.

This closure contains the tangents arising from generating functions whose pullbacks $u_m$ belong to $L^2(\pi;D(T_Y))$, with $Y=L^2_{\sph}(\Omega,e^\lambda q\,dx\,dv)$ as in Sect.~\ref{lin:transport-section}. Indeed the common metric response is $-4\pi r e^{\lambda+\mu}\int qw(\int b_m u_m\,d\pi)\,dv$ by~\eqref{var:generated-nu}. For each $x$ the measure $b_m(E)d\pi(m)$ has mass one at each occupied momentum. Jensen in $m$ and Cauchy--Schwarz in $v$ give
\[
 \left|\int qw\int b_m u_m\,d\pi\,dv\right|^2
 \leqslant\left(\int qw^2\,dv\right)\int q\int b_m |u_m|^2\,d\pi\,dv .
\]
The occupied radius, the metric factors and the first factor on the right are bounded at this star. Thus $\|\delta\lambda\|_{L^2(dx)}\leqslant C\|u\|_{L^2(\pi;Y)}$. For the tangent \mbox{$g_m=q_m(Tu_m-e^\mu w^2\delta\lambda/\epsv)$} we obtain
\[
 \|g\|_{\boldsymbol X}^2
 \leqslant 2b_+\int\|Tu_m\|_Y^2\,d\pi+
  2\int e^{\lambda+2\mu}|\delta\lambda|^2
          \left(\int q w^4/\epsv^2\,dv\right)dx .
\]
Since $w^4/\epsv^2\leqslant w^2$, the right side is bounded by $C\|u\|_{L^2(\pi;D(T_Y))}^2$. To approximate a generating function whose pullback lies in this domain, start with the smooth core of Proposition~\ref{ops:core}. Multiply each test by~$\chi(L/\epsilon)$, where~$\chi$ is smooth, zero near zero and one on~$[1,\infty)$. Since~$TL=0$ and~$\{L=0\}$ has measure zero, the products converge in graph norm by dominated convergence. Their supports stay away from the centre for each fixed~$\epsilon$, so in the regular canonical chart the corresponding generators are $C^1$. Smooth spherical tests with a common compact interior support approximate them in $C^1$ and hence in the transport graph norm after pullback. Approximation by simple functions in~$m$ with values in this core proves the inclusion.
\end{proof}

\paragraph{The space of dynamically accessible multispecies perturbations.}
The splitting of the evolution also identifies the closure of the independently generated tangents. Let~$B_0u=q(Tu-e^\mu w^2\delta\lambda_u/\epsv)$ be the one-species tangent for~$u\in D(T_Y)$, with~$\delta\lambda_u$ given by~\eqref{var:generated-nu}. The range of $B_0$ equals the range of $\Bop$.
Indeed, for odd $u$ the current term gives $B_0u=\Bop(qu)$.
For even $v\in D(T_Y)$ the current vanishes and
\[
 B_0v=qT_Yv,\qquad \Bop(qv)=qT_Y\mathcal Jv .
\]
Here $\mathcal J$ is the invertible integral transformation of
Sect.~\ref{ops:flow}. To check the bounds at the present star, the moment estimate of Sect.~\ref{lin:transport-section} and Cauchy--Schwarz give
\begin{equation*}
 \int_0^R r|p_{qu}|\,dr
 \leqslant\sqrt R\,\|p_{qu}\|_{L^2(r^2dr)}
 \leqslant C\|u\|_Y\,.
\end{equation*}
Thus the radial integrals defining~$\mathcal J$ and its inverse are bounded by~$C\|u\|_Y$. On the even core, differentiation of the first integral and the identity~$T_Y(Eh)=-e^{2\mu-\lambda}w h'$ for radial~$h$ give \mbox{$\|T_Y(\mathcal J-I)u\|_Y\leqslant C\|u\|_Y$}. By closedness~$(\mathcal J-I)Y_+\subset D(T_Y)$, where~$Y_+$ is the even subspace. The identity~$\mathcal J^{-1}-I=-(\mathcal J-I)\mathcal J^{-1}$ gives the same inclusion for the inverse. Both~$\mathcal J$ and its inverse preserve the
even graph domain, so the two even inputs give the same range.
Taking closures over both parities gives $\overline{\Ran B_0}=H$.

For~$u\in L^2(\pi;D(T_Y))$ set~$\bar u=\int b_m u_m\,d\pi$ and~$r_m=q_m(u_m-\bar u)$. Since~$b_m$ is invariant under transport,~$\bar u\in D(T_Y)$ and~$r\in D(\boldsymbol T)\cap\ker P$. The common metric variation is~$\delta\lambda_{\bar u}$, so the species tangent is~$JB_0\bar u+\boldsymbol T r$. The two inputs can be chosen independently. Given~$v\in D(T_Y)$ and~$r\in D(\boldsymbol T)\cap\ker P$, take~$u_m=v+r_m/q_m$. In fact~$T_Y(r_m/q_m)=(\boldsymbol T r)_m/q_m$ by invariance of~$q_m$ along the flow. The bounds on~$b_m$ give graph integrability, and~$Pr=0$ gives~$\bar u=v$. Thus the space of dynamically accessible multispecies perturbations is
\begin{equation*}
 JH\oplus\overline{\boldsymbol T\bigl(D(\boldsymbol T)\cap\ker P\bigr)}^{\,\boldsymbol X}\,.
\end{equation*}
The effective group preserves~$H$, and static transport preserves~$\ker P$ and commutes with its generator. Hence both summands are invariant under~$\boldsymbol U(t)$.

For finitely many species replace~$\int(\cdot)\,d\pi$ by~$\sum_i m_i(\cdot)_i$ and set~$(Jg)_i=b_i g$. In Proposition~\ref{mix:energy-fractions} the fractions may tend to zero at the cutoff. Before dividing by $q_i$, replace $r_i$ by $\chi_n(E)r_i$ for all $i$, with $0\leqslant\chi_n\leqslant1$ supported on compact interior energy intervals and tending pointwise to one there. The common cutoff preserves $\ker P$ and commutes with transport, so the truncated vectors converge in the graph norm of $\boldsymbol T$. On each truncated interval all the $b_i$ have a common positive lower bound. Thus we may take
\begin{equation*}
 u_i^{(n)}=v+\chi_n(E)\frac{r_i}{q_i},\qquad
 \sum_i m_i b_i u_i^{(n)}=v\,,
\end{equation*}
where the last equality uses~$\sum_i m_i b_i=1$ and~$Pr=0$. Passing to the limit proves the closure formula.

On a sequence of such stars a uniform effective bound gives the same bound for the mixture in its respective kinetic norms. To infer stability through a first binding peak at prescribed number spectrum $\Lambda$, one must also verify $\int_B N[F^0_{m,\kappa}]\,d\nu=\Lambda(B)$ for every Borel set $B$ along the sequence, and establish the effective bound through that peak. The full fixed-distribution formulation further requires the species microscopic laws and their outer normalizations to stay fixed along the chosen sequence. Corollary~\ref{mix:continuous} constructs a sequence with these properties for a common profile whenever its effective branch is supplied by Theorem~\ref{fp:main}.

In the next chapter we minimize the kinetic energy at fixed density for a given star. This requires identifying the space of dynamically accessible perturbations. Under the hypotheses above the species projection preserves this space, whereas the two scalar constraints alone do not characterize it.

\part[Optimal Lifting and Local Turning Points]{Optimal Lifting\\and Local Turning Points}
\chapter{Optimal Density Lifting}
\label{ch:optimal-lift}

Which perturbations of the energy density can a collisionless star realize by a dynamically accessible change of its distribution function? Among the accessible perturbations in phase space that produce a prescribed density perturbation, we call the one of least kinetic norm the \emph{optimal lift}. The gravitational term in the quadratic energy depends only on the density perturbation. The kinetic term, the squared norm, also depends on the distribution over momenta at each radius. Minimizing this term gives a radial operator with the same negative index as the energy on the dynamically accessible subspace. We first assume that the prescribed density perturbation is attainable. To decide which densities are attainable, we need estimates at both the centre and the surface. After constructing the optimal lift by orbit integration, we use a trace estimate to bound the contribution of unresolved modes. The final two sections treat anisotropic backgrounds and a scalar test near a null direction.

The main difficulty in constructing an accessible perturbation arises at the two endpoints of the radial interval. For a density perturbation~$\sigma$ of zero integral set
\begin{equation}
 F_\sigma(r)=\int_0^r s^2\sigma(s)\,ds
             =-\int_r^R s^2\sigma(s)\,ds,
 \qquad
 \xi_\sigma=-\frac{e^\lambda F_\sigma}{r^2(\rho+p)}.
 \label{lift:opening-primitive}
\end{equation}
We use the first primitive at the centre and the second at the surface, where $\rho+p$ vanishes. Their equality uses $\int\sigma\,dx=4\pi F_\sigma(R)=0$. The generated perturbation $\Bop(qw\xi_\sigma)$ has density $\sigma$. The weighted Hardy estimates below, special cases of~\cite[Thm.~330]{HLP1952}, prove that both the generating function and its image have finite kinetic norm. Thus every density perturbation of zero integral in the space defined below has an accessible lift. The collisionless constraints can increase the minimum squared norm of the lift.

\section{The range of the energy-density map}
\index{density map!actual range}

\label{lift:sec:density}
Fix a nontrivial regular compact isotropic equilibrium $f=\varphi(E)$ with radius $R=R_*$, $2m<r$ for $r>0$, zero trace at the energy cutoff and bounded momentum support. Suppose $\varphi'(E)<0$ in the occupied region. Use the weighted phase-space Hilbert space~$X$, the transport operator~$\Bop$ including the metric perturbation, the accessible subspace~$H$ and the energy $Q$ of~\eqref{fp:space}--\eqref{fp:transport}. We use the skew-adjoint realization generated by the complete static flow with the bounded moment correction. The moment identities below require local moment regularity, approximation in the weighted graph norm and integration by parts in momentum space at the cutoff. In particular they apply in the closed realizations of the compact regular backgrounds treated below. Write $\mathfrak M=m(\infty)$ for the background's ADM mass and put
\begin{equation}
 q=|\varphi'(E)|,\quad \epsv=\langle v\rangle,\quad
 a(r)=\rho(r)+p(r),\quad
 d(r)=\int q(r,v)\epsv^2\,\dd v,
 \label{lift:eq:dr-weights}
\end{equation}
with $a,d>0$ on $0\leqslant r<R_*$. In this chapter $a(r)=\rho+p$ denotes a matter coefficient. We write $a_{\rm sh}$ for the dilation parameter~$a$ of~\eqref{st:family}. We use $\mathsf J$ for the operator representing the minimum squared kinetic norm and $J$ for the equilibrium determinant. The natural radial density space is
\begin{equation}
 Z=L^2_{\rm rad}\!\left(B_{R_*},\frac{e^\lambda}{d}\dd x\right),\qquad
 {Z_0}=\left\{\sigma\in Z:\int_{B_{R_*}}\sigma\,\dd x=0\right\}.
 \label{lift:eq:dr-density-space}
\end{equation}
Since $\int e^{-\lambda}d\,\dd x<\infty$, the total mass is a continuous nonzero functional on $Z$ with Riesz representative $\ell=e^{-\lambda}d$, so ${Z_0}=\ell^{\perp_Z}$ is a closed codimension-one
subspace. The density constraint is the linearized ADM mass $\delta\mathfrak M=\int\sigma\,dx$. Particle number has its own proper-volume variation~\eqref{co:gradient}. Write $P$ for the kinetic orthogonal projection onto $H=\overline{\Ran\Bop}^{\,X}$. Define the energy-density map and its restriction by
\begin{equation}
 C:X\to Z,\quad Cg=\int\epsv g\,\dd v,
 \qquad D=C|_H.
 \label{lift:eq:dr-maps}
\end{equation}
At each occupied radius Cauchy--Schwarz in~$v$ gives
\[
 |Cg(r)|^2
 =\left|\int (\epsv\sqrt q)(g/\sqrt q)\,\dd v\right|^2
 \leqslant d(r)\int |g|^2/q\,\dd v.
\]
Multiplying by $e^\lambda/d$ and integrating in $x$ gives $\|Cg\|_Z\leqslant\|g\|_X$. From the identity \mbox{$(Cg,\sigma)_Z=(g,q\epsv\sigma/d)_X$} we obtain
\begin{equation}
 C^*\sigma=q\epsv\frac{\sigma}{d},\qquad
 CC^*=I_Z,\qquad \|C^*\sigma\|_X=\|\sigma\|_Z.
 \label{lift:eq:dr-adjoint}
\end{equation}
Every perturbation of density~$\sigma$ is the sum of~$C^*\sigma$ and a vector in~$\ker C$. The summands are orthogonal, so~$C^*\sigma$ is the unrestricted minimizer. Projecting it onto~$H$ gives an accessible perturbation, but its density~$CPC^*\sigma$ may differ from~$\sigma$. This suggests looking for a multiplier~$u$ such that~$PC^*u$ has density~$\sigma$.

For a density $\sigma$ define the metric perturbation and the gravitational form by
\begin{align}
 F_\sigma(r)&=\int_0^r s^2\sigma(s)\,\dd s,\qquad
 \lambda_\sigma(r)=\frac{4\pi e^{2\lambda(r)}}{r} F_\sigma(r),\\
 \mathcal G[\sigma]&=\int_0^\infty
 e^{\mu-\lambda}(2r\mu'+1)\lambda_\sigma^2\,\dd r.
 \label{lift:eq:dr-gravity}
\end{align}
The density vanishes for $r>R_*$, but the formula for the enclosed mass still determines the metric perturbation there. When $\sigma\in {Z_0}$ one has $F_\sigma(R_*)=0$ and the exterior metric perturbation vanishes. By the
energy identity \eqref{var:energy-form},
\begin{equation}
 Q[g]:=(\mathcal L g,g)_X
      =\|g\|_X^2-\mathcal G[Cg].
 \label{lift:eq:dr-energy}
\end{equation}

\section{Minimization on a density fibre}
\index{density map!minimum-norm lift}

\label{lift:sec:dr-fiber}

\begin{proposition}[Optimal lift over the actual range]
\label{lift:prop:dr-fiber}
Set $H_0=H\cap\ker C$. For every $\sigma\in D(H)$ there exists a unique $g_\sigma\in H\cap H_0^\perp$
with $Cg_\sigma=\sigma$. It is the minimal-norm element of the fibre $\{g\in H:Cg=\sigma\}$ and
depends linearly on $\sigma$. Writing $\mathfrak k[\sigma]=\|g_\sigma\|_X^2-\mathcal G[\sigma]$,
one has, for every $g\in H$,
\begin{equation}
 Q[g]=\mathfrak k[Cg]+\|g-g_{Cg}\|_X^2,\qquad
 n_-(Q|_H)=n_-(\mathfrak k|_{D(H)}).
 \label{lift:eq:dr-fiber-split}
\end{equation}
\end{proposition}
\begin{proof}
The fibre is a nonempty closed affine subspace, so the projection theorem~\cite[Thm.~5.2]{BrezisFA} gives a unique
minimal-norm element. Uniqueness in $H\cap H_0^\perp$ gives linearity. The difference of any two accessible perturbations with density $\sigma$ lies
in $H_0$, hence $g=g_\sigma+z$ with $z\in H_0$, and the two are orthogonal. The gravitational term
depends only on $\sigma$, so the Pythagoras identity gives the form splitting. A negative subspace
of $Q|_H$ projects injectively to density space because $Q[z]=\|z\|_X^2$ for $z\in H_0$. For every nonzero $g$ in this subspace the image satisfies $\mathfrak k[Cg]=Q[g]-\|g-g_{Cg}\|_X^2<0$. Conversely,
lifting a negative subspace of $\mathfrak k$ via the linear lift $\sigma\mapsto g_\sigma$ gives
equality of the indices.
\end{proof}

To bound~$\|g_\sigma\|_X$ it suffices to bound the norm of any one accessible lift of~$\sigma$. A radial displacement gives such a lift. Its density is a divergence, so prescribing the density determines the displacement by one integration.

\section{Surjectivity under the background hypothesis}
\index{density map!surjectivity}

\label{lift:sec:dr-hypE}

\begin{definition}[Background hypothesis (E)]
\label{lift:hyp:E}
In addition to the standing isotropy, monotonicity and regularity assumptions on the steady state
of Sect.~\ref{lift:sec:density}, assume the metric belongs to $C^2([0,R_*])$. The coefficients $e^{\pm\mu},e^{\pm\lambda}$ and their first derivatives are bounded, $\mu',\lambda',a'=O(r)$ at the
centre, and $a(0),d(0)>0$. Near the vacuum boundary, with $t=R_*-r$, there exist $n>1$ and positive comparison constants giving the following estimates. The momentum bound holds on the occupied support.
\begin{equation}
 a\asymp t^n,\qquad d\asymp t^{n-1},\qquad |a'|\lesssim t^{n-1},\qquad |v|^2\lesssim t.
 \label{lift:eq:dr-edge}
\end{equation}
On interior compact intervals the relevant coefficients are regular and $a,d$ have positive lower
bounds. The constants may depend on the fixed steady state; no uniformity along parameter families
is claimed here.
\end{definition}

\begin{proposition}[Checking the compact isotropic backgrounds]
\label{lift:prop:background-check}
Every regular nontrivial finite-radius isotropic star with a pure power cutoff
$f=A\eta_+^k$, $A>0$, $k>0$, satisfies the coefficient estimates in \textup{(E)},
with $n=k+3/2$. Every regular finite-radius King star with fixed positive amplitude
and shape satisfies them with $n=5/2$. In the maximal transport realization of
Chapter~\ref{ch:evolution}, the cutoff approximation needed for the lift is valid
also when $0<k<1$ and $q$ is unbounded at the cutoff. These are statements at an
existing star of finite radius. Existence at every central parameter and uniformity at a noncompact endpoint are separate questions.
\end{proposition}
\begin{proof}
At the surface, $y=\log E_0-\mu$ obeys
$y'(R)=-\mathfrak M/[R(R-2\mathfrak M)]<0$. Hence $y\asymp t=R-r$.
Put $v=v_{\max}u$, $v_{\max}=(e^{2y}-1)^{1/2}$, $|u|<1$. Rationalization gives
\[
 \eta=1-e^{-y}\sqrt{1+v_{\max}^2|u|^2}
 =\frac{(1-e^{-2y})(1-|u|^2)}{1+e^{-y}\sqrt{1+v_{\max}^2|u|^2}}.
\]
Thus $\eta\asymp y(1-|u|^2)$ and $v_{\max}\asymp\sqrt y$ near the edge.
For a power cutoff, $q=(Ak/E_0)\eta^{k-1}$ in matter. The beta integrals
$\int_0^1 u^2(1-u^2)^kdu$ and
$\int_0^1 u^2(1-u^2)^{k-1}du$ are finite and positive for $k>0$.
It follows, with two-sided bounds, that
\[
 \rho\asymp y^{k+3/2},\qquad p\asymp y^{k+5/2},\qquad
 d\asymp y^{k+1/2},\qquad |v|^2\lesssim y.
\]
The same calculation for King uses
$e^{a_{\rm sh}\eta}-1=a_{\rm sh}\eta+O(\eta^2)$ and
$q=(A_0a_{\rm sh}/E_0)e^{a_{\rm sh}\eta}$, where $a_{\rm sh}>0$ is fixed.
It gives the power $k=1$. The moment identity
$a'=-\mu'(a+e^\mu d)$, proved below by integration over~$E<E_0$ using the zero interior trace of~$f$ at the cutoff, gives $|a'|\lesssim t^{n-1}$.

The interior moments are regular, positive where required, and finite by the
same integrable cutoff weights. Regular central data give
$m=O(r^3)$, $\mu',\lambda'=O(r)$, and then $a'=O(r)$.
At the surface,~$\rho'=-e^\mu\mu'd$ and~$p'=-a\mu'$ both tend to zero. The field equations therefore give the stated~$C^2$ matching of the metric to vacuum. This argument requires no derivative of~$d$. Indeed, for the power law the substitution above gives~$d=y^{k+1/2}D_0(y)$, where~$D_0$ is smooth at zero and~$D_0(0)>0$. After extraction of the beta weight~$u^2(1-u^2)^{k-1}$ the remaining factors are smooth in~$y$ uniformly for~$0\leqslant u\leqslant1$. Since~$y'(R)<0$, the interior derivative~$d'$ has a nonzero limit for~$k=1/2$ and tends to~$-\infty$ for~$0<k<1/2$.
Finally write $\Bop=T_X+\mathcal C$, where $\mathcal C$ is the bounded moment
correction in~\eqref{lin:corrected}. For an interior radial cutoff $\xi$, the
candidate $h=qw\xi$ and its formal derivative along the background geodesics belong to $X$ by the moment
estimates. Choose invariant energy cutoffs $0\leqslant\chi_j(E)\leqslant1$, vanishing near
$E_0$, tending to one in matter. Then
\[
 T_X(\chi_jh)=\chi_jT_Xh,\qquad
 \chi_jh\longrightarrow h,\quad T_X(\chi_jh)\longrightarrow T_Xh
 \quad\hbox{in }X.
\]
Interior smoothing supplies the graph approximation of
Appendix~\ref{app:operators}. Boundedness of $\mathcal C$ gives convergence
also in the graph norm of $\Bop$. The energy cutoff commutes with transport along the background geodesics. The argument requires no commutation with the moment correction.
The subsequent approximation in the density norm is precisely the one in
Theorem~\ref{lift:thm:dr-surjectivity}.
\end{proof}

\begin{table}[htbp]
\centering\small
\begin{tabularx}{\textwidth}{@{}>{\raggedright\arraybackslash}p{.20\textwidth}>{\raggedright\arraybackslash}p{.16\textwidth}X@{}}
\toprule
Equilibrium & Surface orders of~$(a,d)$ & Cutoff and dynamical qualifications\\
\midrule
Polytrope, $k=1$ & $(t^{5/2},t^{3/2})$ & The function~$q$ is bounded for~$E<E_0$. The closed transport and moment estimates of Chapter~\ref{ch:evolution} apply.\\
King, fixed $a_{\rm sh}>0$ & $(t^{5/2},t^{3/2})$ & The interior limit of~$q$ is positive and finite. The exponents are independent of the shape.\\
Pure power $k>0$ & $(t^{k+3/2},t^{k+1/2})$ & For $0<k<1$, $q\asymp\eta^{k-1}$ is integrable and unbounded. Use invariant energy cutoffs and weighted graph convergence.\\
Jointly rescaled actions & Must check \textup{(A)} & Chapter~\ref{ch:actions} proves the support and period estimates separately for its local family.\\
\bottomrule
\end{tabularx}
\caption{Verification of the lifting hypotheses for equilibria of finite radius. To interpret the negative index as the number of growing modes one also needs the dynamical hypotheses of Chapters~\ref{ch:evolution} and~\ref{ch:actions}. Uniformity as $R\to\infty$ remains a separate question.}
\label{lift:table:backgrounds}
\end{table}

For a compact parameter interval, uniform lifting requires common bounds for
the metric, horizon margin, centre and interior positivity, transverse surface,
edge comparisons and moment correction. Pointwise validity of \textup{(E)}
does not supply these bounds. The noncompact endpoint arguments of Chapter~\ref{mod:polytropes}
are separate from the present compact-star construction.

Integration of $\partial_w(w\epsv f)$ gives the first moment identity below. The two radial Einstein equations give the second. Differentiating $\rho$ in $r$ at fixed Cartesian momentum~$v$ gives $\rho^\prime=-e^\mu\mu^\prime d$, and hydrostatic balance gives $p^\prime=-a\mu^\prime$. Thus
\begin{equation}
 b:=\int qw^2\,\dd v=e^{-\mu}a,\qquad
 \lambda'+\mu'=4\pi r e^{2\lambda}a,\qquad
 a'=-\mu'(a+e^\mu d).
 \label{lift:eq:dr-moment-identities}
\end{equation}
Here~$b$ denotes the second moment of~$q$ in~$w$. Given~$\sigma\in Z_0$, consider
\begin{equation}
 \xi_\sigma(r)=-\frac{e^{\lambda(r)}F_\sigma(r)}{r^2a(r)},\qquad
 h_\sigma(x,v)=q(E)w\xi_\sigma(r),\qquad
 \mathsf L\sigma=\Bop h_\sigma.
 \label{lift:eq:dr-explicit-lift}
\end{equation}
This even perturbation, generated by $h_\sigma\in X_{\rm odd}$, provides a bounded competitor for the minimization. Here $X_{\rm odd}$ denotes the functions odd under momentum reversal.

\begin{lemma}[Density identity for radial-displacement generators]
\label{lift:lem:dr-density-identity}
Compute first for smooth, suitably cut-off $\xi$. If $h=qw\xi$, then
\begin{align}
 \Bop h
 &=qe^{\mu-\lambda}\left[
    \big(-\xi'+(\lambda'+\mu')\xi\big)\frac{w^2}{\epsv}
    -\frac{\xi}{r}\frac{|v|^2-w^2}{\epsv}
    +\mu'\xi\epsv\right],
 \label{lift:eq:dr-Bh}\\
 C\Bop h&=-\frac{1}{r^2}\frac{\dd}{\dd r}
                 \big(r^2e^{-\lambda}a\xi\big).
 \label{lift:eq:dr-divergence}
\end{align}
Thus \eqref{lift:eq:dr-explicit-lift} gives $C\mathsf L\sigma=\sigma$ whenever $h_\sigma\in D(\Bop)$.
\end{lemma}
\begin{proof}
Since $q(E)$ is constant along the static flow, transport acts only on $w\xi$ in $qw\xi$. We have
\mbox{$\{w,E\}=e^\mu\bigl((|v|^2-w^2)/(r\epsv)-\mu'\epsv\bigr)$}. In the definition~\eqref{fp:transport} of $\Bop$ we substitute $qw\xi$. Its pressure moment vanishes and its radial momentum moment is
$b\xi$; using \eqref{lift:eq:dr-moment-identities} gives \eqref{lift:eq:dr-Bh}. Multiplying by $\epsv$ and
integrating in~$v$, the isotropy identity $\int q(|v|^2-w^2)\dd v=2b$ gives
\[
 C\Bop h=e^{-\lambda}a[-\xi'+(\lambda'+\mu'-2/r)\xi]
             +e^{\mu-\lambda}\mu'd\xi.
\]
Using $a'=-\mu'(a+e^\mu d)$ this combines into \eqref{lift:eq:dr-divergence}. On an energy cut-off the
transport is tangent to the level sets of $E$, so one may first insert a smooth cut-off depending
only on $E$ and then pass to the limit in the weighted spaces; no transport derivative of the
cut-off function appears.
\end{proof}

\begin{theorem}[Accessible densities and the mass constraint]
\label{lift:thm:dr-surjectivity}
Under condition~\textup{(E)}, \eqref{lift:eq:dr-explicit-lift} extends, for every $\sigma\in {Z_0}$, to
$h_\sigma\in D(\Bop)\cap X_{\rm odd}$ with
\begin{equation}
 \|h_\sigma\|_X+\|\Bop h_\sigma\|_X\leqslant C_*\|\sigma\|_Z,
 \qquad C\Bop h_\sigma=\sigma.
 \label{lift:eq:dr-lift-bound}
\end{equation}
In particular,
\begin{equation}
 \boxed{\quad C(\Ran\Bop)=C(H)={Z_0}.\quad}
 \label{lift:eq:dr-surjectivity}
\end{equation}
The closedness assertion concerns the image after applying $C$.
\end{theorem}
\begin{proof}
We first prove the necessity of zero mass. The function $k_0=q\epsv e^{-\lambda}$ represents the
total-mass functional in $X$. Write $k_0=qE e^{-\mu-\lambda}$. Its current vanishes by parity and its radial pressure is $p_{k_0}=e^{-\lambda}\int qw^2\,\dd v=e^{-\mu-\lambda}a$. Since $\{r,E\}=e^\mu w/\epsv$, \eqref{fp:transport} gives
\[
 \Bop k_0=qw e^{\mu-2\lambda}
      [\,\mu'+\lambda'-4\pi r e^{2\lambda}a\,]=0 .
\] By skew-adjointness
and continuity, for all $g\in H$, $\int Cg\,\dd x=(g,k_0)_X=0$, hence $C(H)\subset {Z_0}$.

For the converse, first take a smooth radial density perturbation of zero integral cut off near $r=0$ and $r=R_*$. Its
$F_\sigma$ vanishes near both endpoints, and Lemma~\ref{lift:lem:dr-density-identity} gives $C\Bop
h_\sigma=\sigma$. The constants in the estimates below are independent of the cut-off.

\emph{Centre estimate.} In a fixed central neighbourhood, by the background regularity,
\[
 |\xi_\sigma'|+|\xi_\sigma|/r
 \lesssim |\sigma|+|F_\sigma|/r^3.
\]
Write $\|g\|_{X(J)}=\|\mathbf1_{\{|x|\in J\}}g\|_X$ for a radial interval $J$. On $J_c=(0,r_0)$, \eqref{lift:eq:dr-Bh} and the bounded moments in~$v$ give
\begin{align}
 \|h_\sigma\|_{X(J_c)}^2+\|\Bop h_\sigma\|_{X(J_c)}^2
 &\lesssim\int_0^{r_0}\left(r^2|\sigma|^2+\frac{|F_\sigma|^2}{r^4}\right)\dd r\nonumber\\
 &\lesssim\int_0^{r_0}r^2|\sigma|^2\dd r
 \lesssim\|\sigma\|_Z^2 .
 \label{lift:eq:dr-center-estimate}
\end{align}
Indeed, $F_\sigma'=r^2\sigma$. For $I=\int_0^{r_0}F_\sigma^2/r^4\,\dd r$, integration by parts gives
\[
 I=-\frac{F_\sigma(r_0)^2}{3r_0^3}
      +\frac{2}{3}\int_0^{r_0}\frac{F_\sigma}{r^2}\,r\sigma\,\dd r
 \leqslant\frac{2}{3} I^{1/2}\left(\int_0^{r_0}r^2|\sigma|^2\,\dd r\right)^{1/2}.
\]
Thus $I\leqslant(4/9)\int_0^{r_0}r^2|\sigma|^2\,\dd r$.

\emph{Boundary estimate.} With $t=R_*-r$, condition~\textup{(E)} of Definition~\ref{lift:hyp:E} gives
\[
 |\xi_\sigma|\lesssim t^{-n}|F_\sigma|,\qquad
 |\xi_\sigma'|\lesssim t^{-n}|\sigma|+t^{-n-1}|F_\sigma|,
 \qquad
 \int q\frac{|v|^4}{\epsv^2}\dd v\lesssim t^2d\lesssim t^{n+1}.
\]
At each such radius the two norms in~$v$ in the graph estimate obey
\begin{align*}
 \int |h_\sigma|^2/q\,\dd v
   &=b|\xi_\sigma|^2\lesssim t^n|\xi_\sigma|^2,\\
 \int |\Bop h_\sigma|^2/q\,\dd v
   &\lesssim t^{n+1}(|\xi_\sigma'|^2+|\xi_\sigma|^2)
          +d|\mu'\xi_\sigma|^2\\
   &\lesssim t^{1-n}|\sigma|^2+t^{-n-1}|F_\sigma|^2 .
\end{align*}
The term $d|\mu'\xi_\sigma|^2$ comes from $\mu'\xi_\sigma\epsv$ in \eqref{lift:eq:dr-Bh}. Write $J_b=(R_*-\delta,R_*)$. Since $r^2 e^\lambda$ is bounded there, integration gives
\begin{align}
 \|h_\sigma\|_{X(J_b)}^2+\|\Bop h_\sigma\|_{X(J_b)}^2
 &\lesssim\int_{J_b}
   \left(t^{1-n}|\sigma|^2+t^{-n-1}|F_\sigma|^2\right)\dd r\nonumber\\
 &\lesssim\|\sigma\|_Z^2 .
 \label{lift:eq:dr-edge-estimate}
\end{align}
The point is that vanishing total mass gives $F_\sigma(r)=-\int_r^{R_*}s^2\sigma(s)\dd s$.
Substituting $v(t)=(R_*-t)^2\sigma(R_*-t)$ into
\begin{equation}
 \int_0^\delta t^{-n-1}\left|\int_0^t v(s)\dd s\right|^2\dd t
 \leqslant\frac{4}{n^2}\int_0^\delta t^{1-n}|v(t)|^2\dd t,
 \label{lift:eq:dr-Hardy}
\end{equation}
yields the second inequality. In fact, write $V(t)=\int_0^t v(s)\dd s$ and $I_n=\int_0^\delta t^{-n-1}|V|^2\dd t$. Integrating by parts gives
\[
 I_n=-\frac{|V(\delta)|^2}{n\delta^n}
       +\frac{2}{n}\int_0^\delta t^{-n}V(t)v(t)\,\dd t
 \leqslant \frac{2}{n} I_n^{1/2}
       \left(\int_0^\delta t^{1-n}|v(t)|^2\,\dd t\right)^{1/2}.
\]
The lower boundary term is zero for the cut-off densities under consideration. On the interior compact interval $J=[r_0,R_*-\delta]$, $r^{-1},a^{-1}$ and $a'$ are bounded. Cauchy--Schwarz gives $|F_\sigma(r)|\leqslant (4\pi)^{-1/2}(\int_0^r s^2d(s)e^{-\lambda(s)}\dd s)^{1/2}\|\sigma\|_Z$. Thus $|\xi_\sigma|+|\xi_\sigma'|\leqslant C_J(\|\sigma\|_Z+|\sigma|)$ there, and \eqref{lift:eq:dr-Bh} bounds the graph norm on $J$ by $C_J\|\sigma\|_Z$.

Finally, smooth radial cut-off functions are dense in $Z$; correcting the integral with a fixed
interior bump produces a smooth dense subclass of zero-mass densities in ${Z_0}$. Indeed if $\tilde\sigma_j\to\sigma$ in $Z$, take $\sigma_j=\tilde\sigma_j-\theta\int\tilde\sigma_j\,\dd x$ with $\int\theta\,\dd x=1$. Since $\int\sigma\,\dd x=0$,
\[
 \|\sigma_j-\sigma\|_Z
 \leqslant(1+\|\theta\|_Z\|\ell\|_Z)\|\tilde\sigma_j-\sigma\|_Z .
\]
Applying the graph estimate to $\sigma_j-\sigma_i$ shows that $h_{\sigma_j}$ and $\Bop h_{\sigma_j}$ are both Cauchy in $X$. Their first limit agrees with \eqref{lift:eq:dr-explicit-lift}, since $F_{\sigma_j}(r)\to F_\sigma(r)$ at each interior radius. Since $\Bop$ is closed,
the limit belongs to $D(\Bop)$, and continuity of $C$ gives $C\Bop h_\sigma=\sigma$. Hence ${Z_0}\subset
C(\Ran\Bop)\subset C(H)\subset {Z_0}$.
\end{proof}

\section{The effective density operator, its kernel and its negative index}
\index{negative index!density reduction}

\label{lift:sec:dr-effective}

Under condition~\textup{(E)} of Definition~\ref{lift:hyp:E}, we can now regard~$D$ as a surjection from~$H$ onto~$Z_0$. Its adjoint is~$D^*=PC^*|_{Z_0}$. For~$Dg=\sigma$ and any~$u\in Z_0$, expanding~$\|g-D^*u\|_X^2$ gives the lower bound~$\|g\|_X^2\geqslant 2(\sigma,u)_Z-\|D^*u\|_X^2$. Equality holds precisely when~$g=D^*u$. Thus to attain the bound we need to solve~$DD^*u=\sigma$. Put
\begin{equation}
 \mathsf A=DD^*=P_{Z_0}CPC^*|_{Z_0}:{Z_0}\to {Z_0}.
 \label{lift:eq:dr-A}
\end{equation}
Here~$P=P_H$ acts in~$X$ and~$P_{Z_0}$ acts in~$Z$. Since~$C(H)=Z_0$, the outer projection acts as the identity on the range. On all of~$Z$ the operator~$CPC^*$ annihilates the mass representative~$\ell$, since~$C^*\ell\perp H$. On~$Z_0$ the bounded lift in~\eqref{lift:eq:dr-lift-bound} gives
\begin{equation}
 c_*I_{Z_0}\leqslant\mathsf A\leqslant I_{Z_0},
 \qquad c_*>0.
 \label{lift:eq:dr-A-coercivity}
\end{equation}
Indeed, $\|\sigma\|_Z^2=(C\mathsf L\sigma,\sigma)_Z =(\mathsf L\sigma,PC^*\sigma)_X$, hence
$\|PC^*\sigma\|_X\geqslant C_*^{-1}\|\sigma\|_Z$. The upper bound follows since $P$ is an
orthogonal projection and $C^*$ an isometric embedding.

\begin{lemma}[Trace-class gravitational response]
\label{lift:lem:gravity-trace-class}
Under condition~\textup{(E)}, the operator representing~$\mathcal G$ on~$Z$
is non-negative and trace class. Its exterior contribution is
\begin{equation}
 \mathcal G_{\rm ext}[\sigma]
 =\frac{\bigl(\int\sigma\,\dd x\bigr)^2}{R-2\mathfrak M}\,.
\end{equation}
In particular, its compression to~${Z_0}$ is non-negative and trace class.
\end{lemma}
\begin{proof}
Define $\mathfrak H_R:Z\to L^2((0,R),dr)$ by $(\mathfrak H_R\sigma)(r)=F_\sigma(r)/r$. With respect to the measure
\mbox{$\dd\zeta(s)=4\pi s^2e^{\lambda(s)}d(s)^{-1}\dd s$}, the kernel is
\begin{equation}
 h_R(r,s)=\frac{\mathbf1_{s<r}d(s)e^{-\lambda(s)}}{4\pi r}\,.
\end{equation}
Hence
\begin{equation}
 \|\mathfrak H_R\|_{\rm HS}^2
 =\frac{1}{4\pi}\int_0^R s^2d(s)e^{-\lambda(s)}
                  \left(\frac{1}{s}-\frac{1}{R}\right)\dd s<\infty\,.
\end{equation}
The centre and boundary bounds in~(E) imply the finiteness of this integral.
The interior gravitational operator is
$16\pi^2\mathfrak H_R^*M_\gamma\mathfrak H_R$, where
$\gamma=e^{\mu+3\lambda}(1+2r\mu')$ is bounded and positive and $M_\gamma$ denotes multiplication by $\gamma$ on $L^2((0,R),dr)$;
it is therefore non-negative and trace class by the Hilbert--Schmidt ideal and product rules~\cite[Cor.~6.11 and Lemma~6.13]{TeschlQM2009}.
In the Schwarzschild exterior,
$e^{\mu+3\lambda}(1+2r\mu')/r^2=(r-2\mathfrak M)^{-2}$.
Since~$4\pi F_\sigma(R)=\int\sigma\,\dd x$, direct integration yields the
displayed exterior term. It is a non-negative rank-one form and vanishes on~${Z_0}$.
\end{proof}

\begin{proposition}[Optimal lift and the reduced form on densities of zero integral]
\label{lift:prop:dr-effective}
Define
\begin{equation}
 \mathsf R=D^*\mathsf A^{-1}=PC^*\mathsf A^{-1}:{Z_0}\to H.
 \label{lift:eq:dr-optimal-lift}
\end{equation}
Then $g_\sigma=\mathsf R\sigma$ is the optimal lift of Proposition~\ref{lift:prop:dr-fiber}, with
$C\mathsf R=I_{Z_0}$ and $\mathsf R^*\mathsf R=\mathsf A^{-1}$. Let $\mathsf G_Z$ be the operator on $Z$
representing the gravitational form, $\mathcal G[\sigma]=(\mathsf G_Z\sigma,\sigma)_Z$, and let
$\mathsf G=P_{Z_0}\mathsf G_Z|_{Z_0}$ be its compression. Then
\begin{equation}
 \mathsf K=\mathsf A^{-1}-\mathsf G:{Z_0}\to {Z_0}
 \label{lift:eq:dr-K}
\end{equation}
is bounded and self-adjoint, and
\begin{equation}
 \boxed{\quad Q[g]=(\mathsf K Cg,Cg)_Z+
                  \|g-\mathsf R Cg\|_X^2\qquad(g\in H).\quad}
 \label{lift:eq:dr-main-split}
\end{equation}
\end{proposition}
\begin{proof}
$C\mathsf R=DD^*\mathsf A^{-1}=I_{Z_0}$, and since $\Ran D^*\perp\ker D$, $\mathsf R\sigma$ is exactly the
minimal-norm preimage. Moreover $\mathsf R^*\mathsf R=\mathsf A^{-1}DD^*\mathsf A^{-1}=\mathsf
A^{-1}$. Substituting these relations into \eqref{lift:eq:dr-fiber-split} gives the conclusion.
Lemma~\ref{lift:lem:gravity-trace-class} gives the nonnegative trace-class gravitational operator on $Z$ and its compression to ${Z_0}$.
\end{proof}
\begin{corollary}[Exact energy index under the single mass constraint]
\label{lift:cor:dr-index}
Under the conditions above,
\begin{equation}
 n_-(Q|_H)=n_-(\mathsf K|_{Z_0}),\qquad
 Q|_H\geqslant0\ \Longleftrightarrow\ \mathsf K|_{Z_0}\geqslant0\,.
 \label{lift:eq:dr-index}
\end{equation}
Moreover, for the compressed operator~$Q_H=P\mathcal L|_H$,
\begin{equation}
 \ker Q_H=\mathsf R(\ker\mathsf K)\,.
 \label{lift:eq:dr-kernel}
\end{equation}
\end{corollary}
\begin{proof}
Set~$H_0=\ker D$. The map
$(\sigma,z)\mapsto\mathsf R\sigma+z$ is boundedly invertible from
${Z_0}\oplus H_0$ onto~$H$, and in these coordinates the form is exactly
$\mathsf K\oplus I_{H_0}$. Hence the negative indices correspond, as do
the radicals of the two forms.
\end{proof}

Congruence preserves the index and the dimension of the compressed energy
kernel. It does not identify the eigenvalues of $\mathsf K$ with physical
growth rates, or its kernel with all generalized zero modes of
$\Bop\mathcal L$. The dynamical hypotheses for counting spherical growing modes
are given in Theorem~\ref{lin:mode-count} for isotropic backgrounds and
Proposition~\ref{act:anisotropic-count} for the action families.
In particular the operator realization generated by the complete characteristic flow, the parity reduction, the relevant
odd transport conditions, and compactness of the field response must be
checked. If the published isotropic index theorem is used, its microscopic
profile assumptions are retained~\cite[Theorem~4.28]{HLR2021}.
Hypothesis \textup{(E)} concerns the lifting of densities alone.
By the fibre decomposition, dynamical accessibility increases the squared kinetic norm above the unrestricted minimum~$\|C^*\sigma\|_X^2$ by
\begin{equation}
 \big((\mathsf A^{-1}-I)\sigma,\sigma\big)_Z
   =\|\mathsf R\sigma-C^*\sigma\|_X^2 .
 \label{lift:eq:dr-constraint-cost}
\end{equation}
Indeed, the difference belongs to $\ker C=(\operatorname{Ran}C^*)^\perp$. Computing this excess, or even evaluating $\mathsf R\sigma$, still requires the full projection $P$ in~\eqref{lift:eq:dr-optimal-lift}. We now eliminate it.

\subsection*{Solving for the optimal lift}
\addcontentsline{toc}{subsection}{Solving for the optimal lift}

To find the minimum at a prescribed density $\sigma\in Z_0$, it suffices to vary the even part of the distribution. Momentum reversal anticommutes with $\Bop$, so both parity projections preserve $H$. The odd part has zero density and adds its squared norm to the cost. Write $g=q\psi$ with $\psi$ even, and let $Y_+$ be the even subspace of $Y=L^2_{\rm sph}(\Omega,q e^\lambda\,dx\,dv)$. The map $U\psi=q\psi$ is unitary from $Y$ to $X$. In the variables of $Y$ write
\[
 \mathsf c\psi=C(q\psi),\qquad
 \mathsf e u=\epsv\,u/d,\qquad
 \mathcal W\sigma=e^\mu(w^2/\epsv)\lambda_\sigma .
\]
Then $\mathsf c=\mathsf e^*$ and $\mathsf c\mathsf e=I_Z$. The operator $\mathcal W$ is known once $\sigma$ is given. The field correction in the orbit constraint will therefore prescribe one component of the minimizer.

For fixed $E<E_0$ and $L>0$, label by $\gamma=(E,L,j)$ a connected interval $I_j$ on which $V_L(r)=e^\mu\sqrt{1+L/r^2}<E$. Set
\begin{equation}
 W=\sqrt{E^2e^{-2\mu}-1-L/r^2},\qquad
 \omega_\gamma=\frac{Ee^{\lambda-2\mu}}{W},\qquad
 J_\gamma=\int_{I_j}\omega_\gamma(r)\,dr .
 \label{lift:orbit-weights}
\end{equation}
Here $\omega_\gamma\,dr$ is the time for an outward particle to traverse $dr$
and $2J_\gamma$ is its full radial period. A particle whose motion in $(r,w,L)$ is periodic need not follow a closed orbit in space. At fixed $L>0$ the admissible
intervals lie strictly inside $(0,R)$. By the one-dimensional case of
Sard's theorem~\cite[p.~883]{Sard1942}, almost every $E$ is a regular
value of $V_L$. The roots of $V_L=E$ are then isolated and belong to a compact set, hence are finite in
number. At each such root $W$ vanishes as the square root of the distance and
$\omega_\gamma$ is integrable. Fubini's theorem~\cite[Thm.~2.37]{FollandRA} and the local change
$w\leftrightarrow E$ off $w=0$ allow the exceptional fibres to be omitted.
Thus the periods are finite almost everywhere. When we need the odd transport inverse, we assume in addition a uniform upper bound on the periods, including near exceptional fibres. For an even function define
\[
 (\mathcal O\psi)(\gamma)=J_\gamma^{-1}
       \int_{I_j}\omega_\gamma(r)\psi(r,W,L)\,dr,\qquad
 \Pi=I-\mathcal O .
\]
The factor $4\pi^2$ in $dx\,dv=4\pi^2\,dr\,dw\,dL$, both signs of $w$, and $|\partial_E w|=Ee^{-2\mu}/W$ give
\begin{equation}
 \|\psi\|_Y^2=8\pi^2\sum_j\iint q(E)
          \int_{I_j}\omega_\gamma|\psi(r,W,L)|^2\,dr\,dE\,dL .
 \label{lift:orbit-measure}
\end{equation}
It follows that $\mathcal O$ is the orthogonal projection onto functions constant along each orbit, the even kernel of the background transport operator~$T$ in its weak domain. For the corresponding single-well coordinates see
G\"unther, Rein, and Straub~\cite[Sect.~3.3]{GRS2025}. Here multiple wells at the same $(E,L)$ give separate averages.

For the full transport the even kernel contains a field response. To see it, set $p_{q\psi}=\int q(w^2/\epsv)\psi\,dv$ and
\[
 \mathcal U\psi=\psi-E\int_r^R4\pi s e^{2\lambda}p_{q\psi}(s)\,ds .
\]
Write $A_\psi(r)=\int_r^R4\pi s e^{2\lambda}p_{q\psi}(s)\,ds$. With $TE=0$ and $Tr=-e^{\mu-\lambda}w/\epsv$,
\[
 T(E A_\psi)=E(Tr)A_\psi'=4\pi r e^{2\mu+\lambda}w p_{q\psi}.
\]
For even $\psi$, $j_{q\psi}=0$. Subtracting the displayed term from $T\psi$ yields $U^{-1}\Bop U\psi=T\mathcal U\psi$ on even core elements. To solve $\mathcal U\psi=\chi$, put $\psi=\chi+E h(r)$. Since $p_{qEh}=ah$, the primitive satisfies $h'+(\mu'+\lambda')h=-4\pi r e^{2\lambda}p_{q\chi}$ with $h(R)=0$. The inverse is
\[
 \mathcal V\chi=\chi+\epsv e^{-\lambda(r)}
                   \int_r^R4\pi s e^{\mu+3\lambda}p_{q\chi}(s)\,ds .
\]
Interchanging the two radial integrals in $(\psi,(\mathcal V-I)\chi)_Y$ gives $16\pi^2\int_0^R s e^{\mu+3\lambda}F_{\mathsf c\psi}\,p_{q\chi}\,ds$. Consequently $\mathcal V^*=I+\mathcal W\mathsf c$. These operators extend boundedly. At the centre we have \mbox{$|F_\sigma(r)|\leqslant C r^{3/2}\|\sigma\|_Z$} and at the edge $\int qw^4/\epsv^2\,dv\leqslant C(R-r)^2d$. In particular,
\[
 \|\mathcal W\sigma\|_Y^2
 =4\pi\int_0^R r^2 e^{\lambda+2\mu}\lambda_\sigma^2
             \left(\int q\,w^4/\epsv^2\,dv\right)dr
 \leqslant C\|\sigma\|_Z^2 .
\]
After substitution of $\lambda_\sigma=4\pi e^{2\lambda}F_\sigma/r$, the radial integrand is $O(r^3\|\sigma\|_Z^2)$ at the centre and $O((R-r)^{n+1}\|\sigma\|_Z^2)$ at the edge. The other adjoint is
\[
 (\mathcal U-I)^*\psi
 =-\frac{4\pi e^\lambda w^2}{r\epsv}
            \int_0^r s^2e^{\mu(s)+\lambda(s)}(\mathsf c\psi)(s)\,ds .
\]
The factor $e^{\mu+\lambda}$ is bounded, so the weighted Cauchy--Schwarz bound on the primitive applies with input $\mathsf c\psi$. Since $\|\mathsf c\psi\|_Z\leqslant\|\psi\|_Y$, both adjoints are bounded. On even core tests the formula for~$T(EA_\psi)$ and the moment bounds give~$\|T(\mathcal U-I)\psi\|_Y\leqslant C\|\psi\|_Y$. By density and closedness,~$(\mathcal U-I)Y_+\subset D(T)$. Since~$\mathcal V-I=-(\mathcal U-I)\mathcal V$, both transformations preserve the transport domain, as in Sect.~\ref{ops:flow} with~$\mathcal J=\mathcal U$. Graph approximation extends~$U^{-1}\Bop U=T\mathcal U$ to the even domain. Thus~$U^{-1}(\ker\Bop\cap X_+)=\mathcal V\operatorname{Ran}\mathcal O$. Orthogonality to this kernel gives, for even $g=q\psi$,
\begin{equation}
 g\in H\quad\Longleftrightarrow\quad
 \mathcal O(\psi+\mathcal W Cg)=0 .
 \label{lift:orbit-test}
\end{equation}

At density $\sigma$ this identity fixes $\mathcal O\psi=-\beta_\sigma$, where
\begin{equation}
 \beta_\sigma(\gamma)=(\mathcal O\mathcal W\sigma)(\gamma)
   =\frac{1}{J_\gamma}\int_{I_j}e^\lambda W\lambda_\sigma\,dr,\qquad
 b_\sigma=\sigma+\mathsf c\beta_\sigma .
 \label{lift:radial-rhs}
\end{equation}
Writing~$\psi=z-\beta_\sigma$ with~$z=\Pi\psi$, we have~$\|\psi\|_Y^2=\|z\|_Y^2+\|\beta_\sigma\|_Y^2$. Only the first term varies, subject to~$\mathsf c z=b_\sigma$. We can use the same minimization as in~\eqref{lift:eq:dr-A}, now with~$\mathsf c$ restricted to~$\Pi Y_+$. Its adjoint is~$\Pi\mathsf e$, so any solution of the form~$z=\Pi\mathsf e v_\sigma$ is the minimizer. The equation for the radial multiplier is
\[
 (I-\mathsf N)v_\sigma=b_\sigma,\qquad
 \mathsf N=\mathsf c\mathcal O\mathsf e,\qquad
 I-\mathsf N=\mathsf c\Pi\mathsf e .
\]
Both operators are positive contractions on $Z$. For $t_0=e^\mu d$, one has $\mathsf e t_0=E$ and $\Pi E=0$. Let $Z_{\rm g}=t_0^{\perp_Z}$. Adding a multiple of~$t_0$ to the multiplier leaves~$z$ unchanged. We choose the multiplier in~$Z_{\rm g}$. The prescribed density belongs to the different hyperplane~$Z_0=(e^{-\lambda}d)^{\perp_Z}$. The field correction relates the two hyperplanes and will let us use the bounded lift on~$Z_0$ to prove a lower bound on~$Z_{\rm g}$.

\begin{theorem}[Radial construction of the optimal lift]
\label{lift:explicit-theorem}
\index{density map!explicit radial reconstruction}
On a background satisfying \textup{(E)} there is a fixed-star constant $\delta>0$ such that
\begin{equation}
 \ker(I-\mathsf N)=\mathbb R t_0,\qquad
 \delta I\leqslant(I-\mathsf N)|_{Z_{\rm g}}\leqslant I .
 \label{lift:gauge-gap}
\end{equation}
For every $\sigma\in Z_0$ the following equation has a unique solution in the indicated hyperplane, and the formula gives the unique optimal lift:
\begin{align}
 (I-\mathsf N)v_\sigma&=b_\sigma,\qquad v_\sigma\in Z_{\rm g},\label{lift:radial-equation}\\
 g_\sigma(r,\pm W,L)&=q(E)\left[\frac{Ee^{-\mu(r)}v_\sigma(r)}{d(r)}
                  -\alpha_{v_\sigma}(\gamma)-\beta_\sigma(\gamma)\right],
 \qquad \alpha_u=\mathcal O\mathsf e u .
 \label{lift:explicit-phase}
\end{align}
The formula holds on almost every occupied orbit.
\end{theorem}

\begin{proof}
First identify the densities of functions with zero orbit average. The field shifts these densities by $\mathcal M\sigma=\sigma+a\lambda_\sigma$, since $\mathsf c\mathcal W\sigma=a\lambda_\sigma$ and thus $\mathsf c\mathcal V^*=\mathcal M\mathsf c$. Solving $\mathcal M\sigma=\tau$ amounts to solving $F'+(\mu'+\lambda')F=r^2\tau$, $F(0)=0$. In particular
\begin{equation}
 F(r)=e^{-\mu(r)-\lambda(r)}
       \int_0^r e^{\mu(s)+\lambda(s)}s^2\tau(s)\,ds,\qquad
 \mathcal M^{-1}\tau=\tau-4\pi ae^{2\lambda}F/r .
 \label{lift:volterra-inverse}
\end{equation}
For either radial primitive $F$ in $\mathcal M$ or its inverse, weighted Cauchy--Schwarz and boundedness of the metric give $|F(r)|\leqslant C\min(r^{3/2},1)\|u\|_Z$ for its input $u$. Hence
\[
 \|4\pi a e^{2\lambda} F/r\|_Z^2
 \leqslant C\|u\|_Z^2\int_0^R (a^2/d)\min(r^3,1)\,\dd r .
\]
Here $a^2/d$ is bounded at $0$ and is $O((R-r)^{n+1})$ at $R$. This bounds both $\mathcal M-I$ and $\mathcal M^{-1}-I$. Vacuum matching gives $e^{\mu(R)+\lambda(R)}=1$, so
\begin{equation}
 (\mathcal M\sigma,t_0)_Z
    =4\pi\int_0^R(e^{\mu+\lambda}F_\sigma)'\,dr=4\pi F_\sigma(R).
 \label{lift:mass-gauge}
\end{equation}
Hence $\mathcal M$ carries $Z_0$ onto $Z_{\rm g}$.

For $\tau\in Z_{\rm g}$ use the even accessible lift $\mathsf L$ from~\eqref{lift:eq:dr-lift-bound} to set
\[
 L_0\tau=\mathcal V^*U^{-1}\mathsf L\mathcal M^{-1}\tau .
\]
Equation~\eqref{lift:orbit-test} gives $\mathcal O L_0\tau=0$, and the preceding identities give $\mathsf cL_0\tau=\tau$. If $\|L_0\|\leqslant C_0$ with $C_0\geqslant1$, then
\[
 \|\tau\|_Z^2=(L_0\tau,\Pi\mathsf e\tau)_Y
       \leqslant C_0\|\tau\|_Z\|\Pi\mathsf e\tau\|_Y,\qquad
 ((I-\mathsf N)\tau,\tau)_Z=\|\Pi\mathsf e\tau\|_Y^2 .
\]
This proves~\eqref{lift:gauge-gap} with $\delta=C_0^{-2}$. Self-adjointness gives invariance of $Z_{\rm g}$. Compatibility of the right-hand side follows from $\mathcal OE=E$:
\[
 (b_\sigma,t_0)_Z=(\sigma,t_0)_Z+(\mathcal W\sigma,E)_Y
                  =(\mathcal M\sigma,t_0)_Z=0 .
\]
The inverse on $Z_{\rm g}$ therefore supplies the desired multiplier. An arbitrary multiple of $t_0$ would disappear from $\Pi\mathsf e v_\sigma$.

It remains to check the density, accessibility and minimizing property of the reconstructed distribution. Write $\psi_\sigma=\Pi\mathsf e v_\sigma-\beta_\sigma$. Its density is $(I-\mathsf N)v_\sigma-\mathsf c\beta_\sigma=\sigma$, and its corrected orbit average is $-\beta_\sigma+\mathcal O\mathcal W\sigma=0$. For any other even accessible lift, the difference divided by $q$ is a vector $h$ with $\mathsf c h=0$ and $\mathcal O h=0$. Therefore
\[
 (\psi_\sigma,h)_Y=(\mathsf e v_\sigma,h)_Y
                         =(v_\sigma,\mathsf c h)_Z=0 .
\]
An odd part is orthogonal to the even solution. The Pythagorean identity now proves that $q\psi_\sigma$ minimizes the norm over the whole fibre. The inverse estimate gives bounded dependence on $\sigma$.
\end{proof}

For direct evaluation one can write $\mathsf N$ as an integral against the radial measure $d\zeta(s)=4\pi s^2e^{\lambda(s)}d(s)^{-1}\,ds$. Put $H_\gamma(r)=\mathbf1_{I_j}(r)E^2e^{\lambda(r)-3\mu(r)}/W(r;E,L)$ on $I_j$ and zero off it. The change of momentum coordinates in~\eqref{lift:orbit-measure} gives, for any orbit function $y(\gamma)$,
\[
 (\mathsf c y)(r)=\frac{2\pi e^{-\lambda(r)}}{r^2}
           \sum_j\iint q(E)H_\gamma(r)y(\gamma)\,dE\,dL .
\]
This computes $\mathsf c\beta_\sigma$. Inserting $\alpha_u=J_\gamma^{-1}\int_{I_j}H_\gamma u/d\,dr$ into the same formula gives $(\mathsf Nu)(r)=\int_0^R k(r,s)u(s)\,d\zeta(s)$, with
\begin{equation}
 k(r,s)=\frac{e^{-\lambda(r)-\lambda(s)}}{2r^2s^2}
       \sum_j\iint \frac{q(E)}{J_\gamma}
                     H_\gamma(r)H_\gamma(s)\,dE\,dL .
 \label{lift:explicit-kernel}
\end{equation}
The two factors in a product refer to the same interval $I_j$. For nonnegative input the formula follows from Tonelli's theorem. For general inputs its meaning is fixed by the bounded Gram form $(\mathsf Nu,z)_Z=(\mathcal O\mathsf e u,\mathcal O\mathsf e z)_Y$. This accommodates the integrable turning-point singularities without any pointwise diagonal estimate. On $Z_{\rm g}$ one has $\|\mathsf N\|\leqslant1-\delta$. In particular the partial sums $v^{(m)}=\sum_{i=0}^m\mathsf N^i b_\sigma$ obey
\[
 \|v_\sigma-v^{(m)}\|_Z\leqslant\delta^{-1}(1-\delta)^{m+1}\|b_\sigma\|_Z .
\]
This controls the truncation at the specified star when a quantitative $\delta$ is available. Any approximation of the orbit integrals needs its own error estimate.

Finally the two summands of $\psi_\sigma$ are orthogonal. The squared norm of the first is $(b_\sigma,v_\sigma)_Z$ by~\eqref{lift:radial-equation}, and the second is integrated against the orbit measure in~\eqref{lift:orbit-measure}. Subtracting the field term gives the explicit radial energy
\begin{align}
 (\mathsf K\sigma,\sigma)_Z
   ={}&(b_\sigma,v_\sigma)_Z+
       8\pi^2\sum_j\iint q(E)J_\gamma\,\beta_\sigma(\gamma)^2\,dE\,dL
       \notag\\
    &{}-16\pi^2\int_0^R e^{\mu+3\lambda}(1+2r\mu')
                          \frac{F_\sigma(r)^2}{r^2}\,dr .
 \label{lift:explicit-energy}
\end{align}
This evaluates~\eqref{lift:eq:dr-K} on each zero-mass input using only the equilibrium and its orbit integrals via Theorem~\ref{lift:explicit-theorem}. For instance, with $S\sigma=b_\sigma$ and $B_\beta\sigma=\beta_\sigma$, polarization yields the kinetic factor
\begin{equation}
 \mathsf J=\mathsf A^{-1}
   =S^*((I-\mathsf N)|_{Z_{\rm g}})^{-1}S+B_\beta^*B_\beta,
 \qquad I\leqslant\mathsf J\leqslant\|\mathsf L\|^2 I\quad\hbox{on }Z_0 .
 \label{lift:explicit-kinetic}
\end{equation}
The lower bound follows from $\|Cg\|_Z\leqslant\|g\|_X$, the upper bound by testing the competing lift $\mathsf L\sigma$.

One can also apply the original projected density map to prescribed data. For an orbit function $y(\gamma)$, Fubini in $(\mathcal W\sigma,y)_Y$ gives
\[
 (\mathcal W^*y)(r)=4\pi d(r)e^{-\lambda(r)}
             \int_r^R s e^{\mu(s)+3\lambda(s)}p_{qy}(s)\,ds .
\]
For $\tau\in Z_0$, polarizing the two terms of~\eqref{lift:explicit-kinetic} gives $(\mathsf J\sigma,\tau)_Z=(v_\sigma,\tau)_Z+(\mathcal W\tau,\alpha_{v_\sigma}+\beta_\sigma)_Y$. Hence, writing $P_{Z_0}$ for the radial orthogonal projection along $\ell=e^{-\lambda}d$,
\begin{equation}
 \mathsf J\sigma=P_{Z_0}\left[v_\sigma+
            \mathcal W^*(\alpha_{v_\sigma}+\beta_\sigma)\right].
 \label{lift:radial-kinetic-action}
\end{equation}
Given $u\in Z$, solve $\mathsf J\sigma=P_{Z_0}u$ on $Z_0$. Testing against any $h=\mathsf R\tau+h_0\in H$, $h_0\in\ker C$, gives
\[
 (g_\sigma,h)_X=(\mathsf J\sigma,\tau)_Z=(u,Ch)_Z=(C^*u,h)_X .
\]
Thus $PC^*u=g_\sigma$ and $CPC^*u=\sigma$. Equations~\eqref{lift:radial-equation} and~\eqref{lift:radial-kinetic-action} therefore evaluate both projected maps by radial equations with known orbit averages.

\begin{corollary}[A Birman--Schwinger count]
\label{lift:cor:reduced-Birman-Schwinger}
Set $\mathsf J=\mathsf A^{-1}=\mathsf R^*\mathsf R$ on ${Z_0}$, so $\mathsf J$ is positive with bounded inverse and $\mathsf K=\mathsf J-\mathsf G$. Define
$\mathsf B_{\rm BS}=\mathsf J^{-1/2}\mathsf G\mathsf J^{-1/2}$.
Then~$\mathsf B_{\rm BS}$ is non-negative and trace class, and
\begin{equation}
 n_-(\mathsf K)=\dim\mathbf1_{(1,\infty)}(\mathsf B_{\rm BS}){Z_0},
 \qquad
 \dim\ker\mathsf K=\dim\ker(I-\mathsf B_{\rm BS})\,.
\end{equation}
Moreover,
\begin{equation}
 n_-(\mathsf K)\leqslant\operatorname{Tr}\mathsf B_{\rm BS}
 \leqslant\|\mathsf J^{-1}\|\operatorname{Tr}\mathsf G\,.
\end{equation}
\end{corollary}
\begin{proof}
The bounded congruence by~$\mathsf J^{-1/2}$ transforms~$\mathsf K$ into
$I-\mathsf B_{\rm BS}$ and preserves the negative index and nullity.
Apply the spectral theorem to the non-negative compact operator
$\mathsf B_{\rm BS}$. If $\lambda_j$ are the eigenvalues of $\mathsf B_{\rm BS}$ with multiplicities, then $\sum_{\lambda_j>1}1\leqslant\sum_j\lambda_j$. Moreover
\[
 \operatorname{Tr}\mathsf B_{\rm BS}
 =\|\mathsf J^{-1/2}\mathsf G^{1/2}\|_{\rm HS}^2
 \leqslant \|\mathsf J^{-1}\|\,\|\mathsf G^{1/2}\|_{\rm HS}^2
 =\|\mathsf J^{-1}\|\operatorname{Tr}\mathsf G .\qedhere
\]
\end{proof}

\section{Bounds on the threshold for growing radial modes}
\label{lift:sec:onset}
\index{negative index!certified onset bracket}

The reduced energy gives a spectral test for detecting growing radial modes beyond the interval covered by the first-peak theorem. Write
\begin{equation}
 \mathsf T=\mathsf A^{1/2}\mathsf G\mathsf A^{1/2}
           =\mathsf J^{-1/2}\mathsf G\mathsf J^{-1/2}
           =\mathsf B_{\rm BS}.
 \label{lift:eq:onset-T}
\end{equation}
It is positive and trace class on $Z_0$. The criterion
$\|\mathsf T\|<1$ gives a physical energy gap, whereas one Rayleigh quotient
above one gives an accessible negative direction. In fact, for
$\sigma=\mathsf A^{1/2}z$,
\begin{equation}
 (\mathsf K\sigma,\sigma)_Z
       =\|z\|_Z^2-(\mathsf Tz,z)_Z,
 \qquad g=\mathsf R\mathsf A^{1/2}z\in H.
 \label{lift:eq:onset-witness}
\end{equation}
The right-hand side measures normalized energy. The growth rate of a mode requires a separate calculation. At a fixed star, $\|\mathsf T\|\leqslant1-\varepsilon$ gives
$Q[g]\geqslant\varepsilon\|g\|_X^2$ for $g\in H$ because the optimal lift has squared
norm $\|z\|_Z^2$ and its orthogonal zero-density complement contributes its
full squared norm. For the energy-preserving group of Chapter~\ref{ch:evolution}, this gives an all-time bound on the linearized evolution at that star.

\begin{proposition}[Bounding the operator norm by a compression and the omitted trace]
\label{lift:prop:trace-tail}
\index{trace!orthogonal compression}
Let $T$ be a positive trace-class operator on a Hilbert space and $P_m$ a
finite-rank orthogonal projection. Set $Q_m=I-P_m$ and
\begin{equation}
 a_m=\|P_mTP_m\|,\qquad
 \tau_m=\operatorname{Tr}(Q_mTQ_m).
 \label{lift:eq:trace-tail-data}
\end{equation}
Here~$\tau_m$ is the trace of the compression to the orthogonal complement of the range of~$P_m$. Then, with $\lambda_{\max}(T)=\|T\|$ (and value zero when $T=0$),
\begin{equation}
 \boxed{\quad a_m\leqslant\lambda_{\max}(T)\leqslant a_m+\tau_m.\quad}
 \label{lift:eq:trace-tail-bound}
\end{equation}
In particular, certified upper bounds $\overline a_m+\overline\tau_m<1$
exclude a negative direction of the associated normalized energy. A
certified Rayleigh quotient greater than one supplies such a direction.
\end{proposition}
\begin{proof}
Positivity and Cauchy--Schwarz for the square root of $T$ give, for
$x\in\operatorname{Ran}P_m$ and $y\in\operatorname{Ran}Q_m$,
\[
 |(Tx,y)|^2\leqslant (Tx,x)(Ty,y).
\]
Let $b_m=\|Q_mTQ_m\|\leqslant\tau_m$. For a unit vector $u=x+y$ this gives
\begin{align*}
 (Tu,u)
 &\leqslant a_m\|x\|^2+2\sqrt{a_mb_m}\|x\|\|y\|+b_m\|y\|^2\\
 &=\bigl(\sqrt{a_m}\|x\|+\sqrt{b_m}\|y\|\bigr)^2
 \leqslant a_m+b_m\leqslant a_m+\tau_m.
\end{align*}
Taking the supremum proves the upper bound. Taking the supremum over unit
vectors in $\operatorname{Ran}P_m$ proves the lower bound. The argument also
covers a vanishing diagonal block: its mixed block is then zero by the first
inequality.
\end{proof}

Positivity controls the contribution of the off-diagonal block. Estimating its norm separately would weaken the sufficient condition. Conversely, a positive value of the minimum energy in a
finite trial space cannot establish positivity on all of $H$.

\subsection*{Enclosing the finite matrix and the trace of the tail}
\addcontentsline{toc}{subsection}{Enclosing the finite matrix and the trace of the tail}

For an orthonormal basis $e_1,\ldots,e_m$ of $\operatorname{Ran}P_m$, the
finite matrix has entries $(Te_j,e_i)$. A validated matrix enclosure bounds
$a_m$. We can evaluate the tail without subtracting operators by writing
\begin{equation}
 \tau_m=\operatorname{Tr}T-\sum_{j=1}^m(Te_j,e_j).
 \label{lift:eq:trace-difference}
\end{equation}
An upper bound for the total trace and lower bounds for the displayed diagonal
sum therefore bound the tail, with every numerical error included in the
indicated direction. For the gravitational operator of this chapter, set
\[
 \mathcal S=4\pi M_{\sqrt\gamma}\mathfrak H_R\mathsf A^{1/2}:Z_0\longrightarrow
 L^2((0,R),dr),\qquad
 \gamma=e^{\mu+3\lambda}(1+2r\mu').
\]
There is no exterior term on $Z_0$, so
\begin{equation}
 \mathsf T=\mathcal S^*\mathcal S,\qquad
 \tau_m=\|\mathcal S(I-P_m)\|_{\rm HS}^2.
 \label{lift:eq:HS-tail}
\end{equation}
This identity supplies a second route to a tail estimate, including the
centre and surface contributions. The elementary bound
$\operatorname{Tr}\mathsf T\leqslant\operatorname{Tr}\mathsf G$ is valid because
$\mathsf A\leqslant I$. This upper bound may be too large to prove stability.
Computing $\mathsf A$ or $\mathsf A^{1/2}$ still requires control of the radial
inverse and orbit integrals in~\eqref{lift:radial-equation}; truncating them
without error bounds does not enclose $\mathsf T$. A square root approximation
can instead be certified by polynomial or rational approximation on the
known spectral interval $[c_*,1]$ in~\eqref{lift:eq:dr-A-coercivity}.

\begin{lemma}[Continuity needed for an interval certificate]
\label{lift:lem:sandwich-continuity}
On one fixed Hilbert space let $J_s$ be a strongly continuous self-adjoint
family with locally common bounds $cI\leqslant J_s\leqslant CI$, $c>0$. Let $G_s$ be
positive and compact and norm continuous. Then
$T_s=J_s^{-1/2}G_sJ_s^{-1/2}$ is norm continuous. If $G_s$ is trace class
and trace-norm continuous, then $T_s$ is trace-norm continuous as well.
For a compact parameter interval and increasing finite-rank projections
$P_m\to I$ strongly, the latter conclusion implies
\begin{equation}
 \sup_s\operatorname{Tr}((I-P_m)T_s(I-P_m))\longrightarrow0.
 \label{lift:eq:uniform-tail}
\end{equation}
\end{lemma}
\begin{proof}
Uniform polynomial approximation to $x^{-1/2}$ on $[c,C]$ and the spectral calculus~\cite[Sects.~1.7 and~3.1]{TeschlQM2009} show that
$J_s^{-1/2}$ is strongly continuous and locally uniformly bounded.
A uniformly bounded strongly convergent family converges uniformly on the
image of the unit ball under any fixed compact operator: approximate that
image by a finite net. Applying this to each side of the compact factor,
using self-adjointness of $J_s^{-1/2}$ for the right multiplication, proves
norm continuity. For the trace-norm assertion approximate $G_{s_0}$ in trace
norm by a finite-rank operator. On that finite-rank operator the corresponding
products converge in trace norm by strong convergence on its range and on the range of its adjoint, both finite dimensional. The uniform operator bounds control the residual.
The trace-norm continuity of $G_s$ handles $G_s-G_{s_0}$.

For fixed $s$, positivity and trace-classness give decreasing tails tending
to zero. Trace-norm continuity makes each tail a continuous function of $s$.
These nonnegative continuous functions decrease to the continuous zero
function on a compact interval, so Dini's theorem~\cite[Thm.~7.13]{RudinPMA} gives the uniform limit.
This proves existence of a sufficiently large finite projection, not a
computable rate or an explicit dimension.
\end{proof}

To see why~\eqref{lift:eq:uniform-tail} needs more than norm continuity,
let $J_s=I$ on $\ell^2$ and $G_0=0$. At $s=1/n$ take $G_s$ to be $1/n$
times the projection onto the coordinates $n+1,\ldots,2n$ and interpolate
linearly between successive values. Then $\|G_s\|\to0$ as $s\downarrow0$,
yet for each $m$ the trace beyond the first $m$ coordinates equals one at
every $s=1/n$ with $n\geqslant m$.
A sufficient condition for the stronger conclusion is a
representation $G_s=H_s^*H_s$ with $H_s$ continuous
in Hilbert--Schmidt norm, since
\[
 \|H_s^*H_s-H_t^*H_t\|_1
 \leqslant(\|H_s\|_{\rm HS}+\|H_t\|_{\rm HS})\|H_s-H_t\|_{\rm HS}.
\]
Uniform edge estimates and dominated convergence for the primitive kernel
can establish this, but have to be checked on the proposed interval.

Density spaces and their zero-mass hyperplanes move with the star. Before
applying the lemma one must identify them with a fixed space. For example,
put $x=r/R_s$ and
\[
 w_s(x)=\frac{4\pi R_s^3x^2e^{\lambda_s(R_sx)}}{d_s(R_sx)},
 \qquad (U_s\sigma)(x)=\sqrt{w_s(x)}\,\sigma(R_sx).
\]
This is an isometry from $Z_s$ to $L^2((0,1),dx)$. The zero-mass hyperplane
is orthogonal to $U_s(e^{-\lambda_s}d_s)$. A continuous rotation of its
normalized vector to a fixed unit vector identifies the hyperplanes locally;
on a compact parameter interval these identifications can be continued in
successive charts. We must check the continuity of these identifications, uniform bounds on the coefficients and strong continuity of the orbit operators. Norm continuity of the full orbit projection cannot be taken for granted. The lemma then applies to the kinetic and compressed gravitational operators on the fixed space. Chapter~\ref{ch:actions} illustrates the moving-boundary estimates for one local family. 

\subsection{Continuity at the threshold for growing modes}\label{lift:field-route}
\index{instability!behaviour at onset}
There is a simpler way to compare isotropic stars with the same microscopic profile, amplitude and dilation parameter. Their density spaces move with the surface of the star, but their mass fields all belong to~$L^2((0,\infty),dr)$. We follow the spectrum in this fixed space. Let $P_+$ be the kinetic orthogonal projection onto the even accessible space~$H_+=H\cap X_+$. Using the mass field map~$\mathcal F$ of Chapter~\ref{ch:evolution}, put
\begin{equation*}
 T_f=\mathcal F P_+\mathcal F^*,\qquad
 \Lambda=\|T_f\|=\|\mathcal F|_{H_+}\|^2\,.
\end{equation*}
To compare this operator with~$\mathsf T$ in~\eqref{lift:eq:onset-T}, write $D_+=C|_{H_+}:H_+\to Z_0$ and let $V_0$ send $\sigma\in Z_0$ to $4\pi\sqrt{c_{\rm grav}}F_\sigma$, extended by zero outside the star. Then $\mathcal F|_{H_+}=V_0D_+$ and $D_+D_+^*=DD^*=\mathsf A$ because odd perturbations have zero density. With $S=V_0\mathsf A^{1/2}$ we obtain $T_f=SS^*$ and $\mathsf T=S^*S$. For each positive eigenvalue, $S$ and $S^*$ map the corresponding eigenspaces onto one another. Thus both operators count the same positive eigenvalues with the same multiplicities. The definition of~$T_f$ requires no inverse of the density map.

Consider a segment of a branch of regular equilibria with compact matter support. We require a finite transverse surface, positive~$q$ in the occupied interior, continuity of the cutoff energy, and continuous dependence of the fields in~$C^1$ on compact radial intervals away from the centre.

\begin{theorem}[Boundary of the set of parameters admitting a growing mode]\label{lift:onset-field}
On such a segment of a King sequence with fixed $a_{\rm sh}$ and $A_0$ or of a polytropic sequence with kinetic exponent~$k>0$, $T_f$ varies continuously in trace norm. This also holds locally as the positive exponent varies and on such segments for a fixed smooth law with a simple zero at the cutoff.
The number of growing modes is the number of eigenvalues of $T_f$
above one. At every interior boundary point of $\{\Lambda>1\}$,
in particular at a finite interior first onset reached from an initial interval of stability, the following hold:
\begin{enumerate}[label=\textup{(\roman*)},nosep]
\item there is a nonzero accessible static mode and no exponentially growing mode;
\item the radial evolution is unbounded on $H$ with at most linear
growth there and at most quadratic growth on $X$;
\item all exponential growth rates on the unstable side tend to zero.
\end{enumerate}
No bound on the longest orbital period is required.
\end{theorem}
\begin{proof}
Fix a star with parameter~$s_0$. We shall prove strong convergence of the accessible projections and Hilbert--Schmidt convergence of the field maps as $s\to s_0$. These two types of convergence suffice because the projection occurs between a field map and its adjoint.

The central integral equation of Proposition~\ref{st:local} and the transverse first zero in~\eqref{st:surface-data} give common bounds on the radii and occupied momenta near~$s_0$. The metric coefficients stay bounded and $1-2m_s/r$ stays bounded away from zero. For powers these assertions hold as the exponent varies locally in a compact subinterval of~$(0,\infty)$. Indeed, the integrals in Lemma~\ref{st:cutoff-powers} give continuous moments with locally bounded first derivatives in~$y$ up to the surface.

Use~\eqref{ops:isometry} to represent $g=q_s\psi$ by $h=\sqrt{q_s e^{\lambda_s}}\psi$ in ordinary spherical~$L^2$ on a common phase box. Extend the projections by zero off the occupied set~$\Omega_s$, and let $\chi_s$ denote multiplication by its indicator. The limiting cutoff surface has phase volume zero, so the projections~$\chi_s$ converge strongly.

\paragraph{Averaging in a single potential well.}
Let $O_s$ denote the orthogonal projection onto the even kernel of transport along the background geodesics in these coordinates. For a bounded continuous even test function~$h$ we have
\begin{equation*}
 O_sh=\chi_s e^{\lambda_s/2}\mathcal O_s(e^{-\lambda_s/2}h)\,.
\end{equation*}
The two factors involving $\sqrt{q_s}$ cancel in the orbit average because $q_s$ is constant along each orbit. This identity on a dense class determines the projection even when $q_s$ is unbounded near the cutoff.

Fix a point in~$\Omega_{s_0}$ with $L>0$, $w\ne0$, and regular energy for its effective potential. The excluded points form a null set by the argument preceding~\eqref{lift:orbit-measure}. Let $E_s$ be the energy of this same point in the metric at~$s$. The two turning radii $a_s,b_s$ of its well are simple zeros of $W_s^2=E_s^2e^{-2\mu_s(r)}-1-L/r^2$. They persist and converge to the limiting radii. Indeed, $C^1$ convergence keeps the derivatives of $W_s^2$ bounded away from zero near the endpoints, while $W_s^2$ stays strictly positive on the intervening compact interval. With $r=a_s+(b_s-a_s)x$ we obtain
\begin{equation*}
 W_s^2\geqslant c x(1-x),\qquad
 \frac{E_s e^{\lambda_s(r)-2\mu_s(r)}}{W_s}\,dr
 \leqslant\frac{C\,dx}{\sqrt{x(1-x)}}\qquad(0<x<1)\,.
\end{equation*}
These constants may depend on the limiting orbit. Dominated convergence applies to both integrals in the average, and its denominator has a positive limit. Outside the limiting support the projection eventually vanishes at each point. To pass from pointwise convergence almost everywhere to convergence in~$L^2$ on the phase box, we use the bound on the \emph{average}, $|O_sh|\leqslant C\|h\|_\infty$, whose constant is independent of the orbit. Contractivity and density give strong convergence on the even space.

\paragraph{The field map and the correction to background transport.}
Let~$V_s$ represent the transformation~$\mathcal V$ preceding~\eqref{lift:orbit-test} in the same coordinates, extended by the identity off~$\Omega_s$. Extend~$q_s$ by zero. For an input point~$(x',v')$ with~$r'=|x'|$, the kernels of~$V_s-I$ and~$\mathcal F_s$ with respect to~$dx'\,dv'$ satisfy
\begin{align*}
 |K_{V_s-I}(x,v,x',v')|
 &\leqslant C\sqrt{q_s(x,v)q_s(x',v')}\,\frac{\mathbf1_{r<r'}}{r'}\,,\\
 |K_{\mathcal F_s}(r,x',v')|
 &\leqslant C\sqrt{q_s(x',v')}\,\frac{\mathbf1_{r'<r}}{r}\,.
\end{align*}
The factor~$1/r'$ comes from writing~$4\pi r'\,dr'$ against the spherical volume element. The field bound follows from~\eqref{resp:kernel} and~$c_{{\rm grav},s}(r)\leqslant C/r^2$, including the Schwarzschild exterior.

The velocity integrals of~$q_s$ are uniformly bounded. For $0<\delta<1$ and $E=E_s(r,v)$ we have
\begin{equation*}
 \sup_{s,r}\int_{\{0<E_{0,s}-E<\delta\}}q_s(r,v)\,dv
 \leqslant C\delta^\beta\,,
\end{equation*}
where~$\beta$ is the lower endpoint of the exponent interval for power laws and~$\beta=1$ for King and smooth laws with a simple zero at the cutoff. Indeed,~$dv=4\pi e^{-2\mu_s}E|v|\,dE$ after angular integration, and on the shell~$q_s\leqslant C(E_{0,s}-E)^{\beta-1}$.

After squaring the kernels and integrating in velocity and angle, the respective majorants with respect to~$dr\,dr'$ are
\begin{equation*}
 C r^2\mathbf1_{r<r'},\qquad C(r'/r)^2\mathbf1_{r'<r}\,.
\end{equation*}
Both are integrable since~$r'$ is bounded and~$\int_{r'}^\infty(r'/r)^2\,dr=r'$. Restricting any phase variable to its shell gains a factor~$\delta^\beta$ in these bounds. Removing all such shells therefore costs at most~$C\delta^{\beta/2}$ in Hilbert--Schmidt norm. At fixed~$\delta$ the truncated weights are bounded and converge almost everywhere, so dominated convergence applies to the truncated kernels. Letting~$\delta$ decrease to zero proves Hilbert--Schmidt continuity of~$V_s-I$ and~$\mathcal F_s$.

\paragraph{Projection onto the accessible space.}
The orbit-average criterion~\eqref{lift:orbit-test} identifies $V_s\Ran O_s$ as the even kernel of the corrected transport on the occupied space. To project onto this kernel, put $A_s=I-O_s+O_sV_s^*V_sO_s$ on the common even space. The inverse of $V_{s_0}$ is bounded, so norm continuity of~$V_s$ gives a common local bound on $\|V_s^{-1}\|$. Hence
\begin{equation*}
 (A_sh,h)=\|(I-O_s)h\|^2+\|V_sO_sh\|^2\geqslant c\|h\|^2\,.
\end{equation*}
The operators $A_s$ converge strongly, and the identity $A_s^{-1}-A_{s_0}^{-1}=A_s^{-1}(A_{s_0}-A_s)A_{s_0}^{-1}$ proves strong convergence of their inverses. Thus the accessible projection
\begin{equation*}
 P_{+,s}=\chi_s-V_sO_s A_s^{-1}O_sV_s^*
\end{equation*}
also converges strongly. The subtracted operator is the orthogonal projection onto $V_s\Ran O_s$ since it fixes each $V_sO_sh$ and vanishes on the orthogonal complement.

Set $B_s=\mathcal F_sP_{+,s}$. The term $(\mathcal F_s-\mathcal F_{s_0})P_{+,s}$ tends to zero in Hilbert--Schmidt norm. For the other term in $B_s-B_{s_0}$ take its adjoint, $(P_{+,s}-P_{+,s_0})\mathcal F_{s_0}^*$. Approximating $\mathcal F_{s_0}^*$ in Hilbert--Schmidt norm by a finite-rank map reduces the assertion to strong convergence on finitely many vectors, since the projection difference has norm at most two. Finally, $T_{f_s}=B_sB_s^*$ gives
\begin{equation*}
 \|T_{f_s}-T_{f_{s_0}}\|_1
 \leqslant(\|B_s\|_{\rm HS}+\|B_{s_0}\|_{\rm HS})\|B_s-B_{s_0}\|_{\rm HS}\,.
\end{equation*}

\paragraph{The spectral threshold.}
The compression of the energy to $H_+$ is $I-(\mathcal F|_{H_+})^*
(\mathcal F|_{H_+})$. The odd block is the identity. Theorem~\ref{lin:mode-count}
gives the count, which is lower semicontinuous. At an interior boundary point, continuity gives~$\Lambda=1$. Compactness of~$T_f$ makes~$1$ an eigenvalue of~$T_f$, so the accessible form is nonnegative and has a nonzero radical. Each vector in that radical is stationary by the proof of Theorem~\ref{lin:stability-levels}. The same theorem gives the two polynomial bounds and shows that the group is unbounded on~$H$.

For a growing mode of rate~$\sigma$, its odd component~$u$ is nonzero and $\mathcal B u\in H_+$. In particular $\|\mathcal F\mathcal B u\|^2\leqslant\Lambda\|\mathcal B u\|^2$. The odd equation in the proof of Theorem~\ref{lin:mode-count} therefore gives
\begin{align*}
 \sigma^2\|u\|^2
 &=\|\mathcal F\mathcal B u\|^2-\|\mathcal B u\|^2\\
 &\leqslant(1-\Lambda^{-1})\|J_f\|^2\|u\|^2\,,
 \qquad J_f=\overline{\mathcal F\mathcal B}\,.
\end{align*}
Applying Cauchy--Schwarz in velocity to the flux in~\eqref{lin:flux} gives
\begin{equation*}
 \|J_f\|^2\leqslant 4\pi\sup_{0<r<R}
 \left[e^{3\mu}(1+2r\mu')\int qw^2\,dv\right]\,.
\end{equation*}
The moment and metric bounds are locally uniform. Thus every growth rate tends to zero as $\Lambda$ tends to one from above.
\end{proof}

If $\mathcal B_-$ maps its odd domain onto~$H_+$ with bounded inverse, a unit
maximizer $y$ of $\|\mathcal F y\|^2$ on $H_+$ gives, by testing the
pulsation form on $\mathcal B_-^{-1}y$,
\[
 \frac{\Lambda-1}{\|\mathcal B_-^{-1}\|^2}
 \leqslant \sigma_{\max}^2
 \leqslant (1-\Lambda^{-1})\|J_f\|^2\qquad(\Lambda>1).
\]
The inverse norm here is from $H_+$ to $X_-$ in the kinetic norm.
Thus a uniform inverse controls the rate in terms of the spectral
excess. A rate in terms of depth would also require information on
the order of contact of $\Lambda$ with one. In particular continuity
alone allows neutral points before the first growing interval.

\Needspace{8\baselineskip}
\begin{theorem}[Conditional bounds on the threshold for loss of nonnegativity]
\label{lift:thm:first-onset-bracket}
Let $I$ be an oriented connected interval of parameters for regular stars with compact matter support and let
\[
 \kappa_*^I=\inf\{\kappa\in I:n_-(Q_\kappa|_{H_\kappa})>0\},
 \qquad\inf\varnothing=+\infty.
\]
Assume the density reduction of this chapter holds at every star used below.
Assume the normalized operators $\mathsf T_\kappa$ are realized on common
spaces and are norm continuous near the indicated endpoints. Let
$\kappa_0<\kappa_-<\kappa_+$ belong to $I$. Suppose:
\begin{enumerate}[label=(\roman*),leftmargin=*]
\item The index is zero at every $\kappa\in I$ with $\kappa\leqslant\kappa_0$.
\item A finite collection of closed parameter cells covers
$[\kappa_0,\kappa_-]$. On each cell a finite-rank orthogonal projection and
certified bounds from Proposition~\ref{lift:prop:trace-tail} satisfy
$\overline a_m+\overline\tau_m\leqslant1-\varepsilon$ with $\varepsilon>0$.
The projection, dimension and margin may differ between cells.
\item At $\kappa_+$ there is a unit vector $z$ for which
$(\mathsf T_{\kappa_+}z,z)>1$, established exactly or with a strict certified
lower bound. Alternatively an independently certified vector
$g\in H_{\kappa_+}$ with $Q_{\kappa_+}[g]<0$ suffices.
\end{enumerate}
Then
\begin{equation}
 \kappa_-<\kappa_*^I<\kappa_+.
 \label{lift:eq:first-onset-bracket}
\end{equation}
If the number of growing modes counted with algebraic multiplicity equals the negative index on~$I\cap(-\infty,\kappa_+]$, the same inequalities bracket the infimum of parameters in~$I$ admitting a growing radial mode. It also suffices to verify the correspondence on~$[\kappa_0,\kappa_+]$ and exclude growing radial modes separately on~$I\cap(-\infty,\kappa_0)$. The infimum need not itself possess a growing mode.
\end{theorem}
\begin{proof}
The bound using the omitted trace and the exact index reduction give zero index on every
covered cell. Combined with (i), this excludes every earlier parameter in
the oriented component. At $\kappa_-$ the strict gap and norm continuity give
a further open interval of zero index to its right. Thus any nonempty
negative-index set has infimum strictly greater than $\kappa_-$.
Condition (iii), together with~\eqref{lift:eq:onset-witness}, gives a negative
direction at $\kappa_+$. If a physical vector is provided instead, the fibre
splitting first gives a negative reduced direction. Norm continuity preserves
a strict Rayleigh inequality on a left neighbourhood of $\kappa_+$ contained
in $I$, proving that the infimum is strictly less than $\kappa_+$. These two
arguments prove the assertion. Interpreting the index dynamically is a
separate application of the stated equality of the mode count and the negative index.
\end{proof}

To locate the threshold for exponentially growing radial modes, one must test the entire path from an initial interval of known stability. A stable sample and an unstable sample alone do not exclude an
earlier unstable interval. Earlier contacts of an eigenvalue with one may
leave the negative index unchanged; they may be handled by a nonnegative
form argument, but cannot lie inside a cell certified with a strict gap.
A simple crossing further requires isolation of the relevant eigenvalue
and a nonzero derivative in a specified parameter. Neither a binding maximum
nor the estimate using the omitted trace supplies that transversality.

For the sequence of kinetic polytropes with $k=1$ and fixed amplitude and the normalized King sequence,
the results of Chapters~\ref{fp:chapter} and~\ref{mod:king} separate
the first maximum of the binding fraction from the threshold for growing radial modes. The criterion
above is conditional and assigns no numerical value to that threshold.

\section{Density lifting for anisotropic equilibria}
\label{lift:sec:anisotropic-input}

For the action-based distribution functions in Chapter~\ref{ch:actions}, the background is generally anisotropic. We record the version of the reduction required there. For $f=\varphi(E,L)$ use $q=-\partial_E\varphi>0$, $a=\rho+p_r$, and $d=\int q\epsv^2\,dv$. Condition \textup{(A)} requires a regular matter-filled centre, the metric, moment and edge estimates of \textup{(E)} with $p_r$ in place of $p$, bounded momentum support, and validity of moment integrations and approximation in the graph norm for transport by the complete characteristic flow. Orbit integrals run over the occupied branches. Let $d_T=\int qL/r^2\,dv$. The radial momentum equation for anisotropic matter and differentiation of $\rho$ at fixed $(w,L)$ give
\[
 a'=-\mu'(a+e^\mu d)-2a/r+e^\mu d_T/r .
\]
We compute the two terms arising from anisotropy.
At fixed $(w,L)$ the momentum measure is $\pi r^{-2}dw\,dL$, so
\[
 \rho'=-2\rho/r-e^\mu\mu'd+e^\mu d_T/r-2p_T/r,
 \qquad p_r'=-(\rho+p_r)\mu'-2(p_r-p_T)/r.
\]
Their sum is the displayed identity for $a'$. Since both $E$ and $L$ are
constant along the background geodesics, $Tq=0$. The moment integration
$\int qw^2dv=e^{-\mu}a$ remains valid. Therefore the density of the radial
generator is
\begin{align*}
 C\Bop(qw\xi)
 &=e^{-\lambda}a[-\xi'+(\mu'+\lambda')\xi]
       +e^{\mu-\lambda}(\mu'd-d_T/r)\xi\\
 &=-r^{-2}(r^2e^{-\lambda}a\xi)'.
\end{align*}
This exhibits the cancellation needed for the same right inverse. The Hardy
estimates in the proof of Theorem~\ref{lift:thm:dr-surjectivity} use only
the radial weights in \textup{(A)}. The same generator therefore realizes
every density in $Z_0$ with the bound~\eqref{lift:eq:dr-lift-bound}.
Proposition~\ref{lift:prop:dr-effective} then gives the form splitting.
The Volterra factorization uses the unchanged identities
$\int qw^2dv=e^{-\mu}a$ and $\mu'+\lambda'=4\pi re^{2\lambda}a$.
Orbit measures now use $q(E,L)$ on each occupied branch, giving the same
lift~\eqref{lift:explicit-phase} and energy~\eqref{lift:explicit-energy}.
In the next chapter the single-well condition allows us to define the energy as a function of the radial action and squared angular momentum. A vacuum cavity or nonvanishing tangential momentum at the surface can violate \textup{(A)}.

Chapter~\ref{ch:actions} uses the bounded optimal lift, the correspondence between kernels under compression and the index identity at a star satisfying \textup{(A)}. To use these results along a family, we also verify the hypotheses on the moving support, the orbits and the linearized evolution.
The first-onset criterion of Theorem~\ref{lift:thm:first-onset-bracket} remains
conditional until an entire connected parameter interval and its error
bounds have been supplied.

\Needspace{7\baselineskip}
\section{A scalar test for degeneracy of the constrained form}
\label{actnew:augmented-test}
\index{quadratic form!restriction to a hyperplane}

Near a critical star the inverse of the compressed energy operator can become unbounded. We shall adjoin a single negative direction to the constraint space so that the operator on the enlarged space remains invertible even when the restriction has a kernel. The sign of the restriction is then determined by one scalar, which we can estimate using an approximate kernel vector.

Let $Q$ be a continuous symmetric form on a real Hilbert space, positive
with a uniform lower bound $\gamma>0$ on a closed subspace of codimension
one. Let $H$ be the closed constraint space and take $K\notin H$ with
$Q[K]<0$. On $\mathcal E=H\oplus\mathbb R K$, define $c(z+tK)=t$ for
$z\in H$ and let $\mathcal J$ represent $Q|_{\mathcal E}$. The sum is
topological since $H$ is closed and the complement is finite dimensional.
The spectral subspace of $\mathcal J$ below $\gamma$ is at most
one-dimensional by the codimension assumption. It contains a negative
eigenvector by the test with $K$, with eigenvalue at most
$Q[K]/\|K\|^2$. Consequently
\[
 \|\mathcal J^{-1}\|\leqslant
 \max\{\gamma^{-1},\|K\|^2/|Q[K]|\}.
\]
For $y_*=\mathcal J^{-1}c^\sharp$, with $c^\sharp$ the Riesz vector,
we have $Q[y_*,x]=c(x)$ and $a_*=c(y_*)=Q[y_*]$.
If $a_*<0$, the restriction to $H$ is positive since $H$ is
$Q$-orthogonal to $y_*$. If $a_*=0$, then $y_*\in H$ spans the
radical and $Q|_H$ is nonnegative. Indeed, in either case a nonpositive vector in~$H$ independent of~$y_*$ would span with it a nonpositive plane, which must meet the positive subspace of codimension one in a nonzero vector. If $a_*>0$,
then $y_*-a_*K\in H$ has energy $-a_*+a_*^2 Q[K]<0$, so the negative
index on $H$ is one.

For a trial vector $z\in H$ and a scalar $\mathfrak b$ set
$\varepsilon=\|\mathcal Jz-\mathfrak b c^\sharp\|$.
The inverse bound controls the error in the vector to first order,
and the error in the energy to second order. Indeed
\begin{align*}
 \|z-\mathfrak b y_*\|&\leqslant \|\mathcal J^{-1}\|\varepsilon,\\
 |Q[z]+\mathfrak b^2a_*|
 &=|Q[z-\mathfrak b y_*]|\leqslant\|\mathcal J^{-1}\|\varepsilon^2,
\end{align*}
where the identity uses $c(z)=0$. In Chapter~\ref{ch:critical} a
transport derivative will enforce this last equality exactly. There
$H$ incorporates all the orbit constraints, and the extra direction
$K$ allows just the change of orbit averages induced by a common
dilation of the actions. The test applies to one star at a time. To draw a conclusion on a whole interval of stars, the bounds must hold throughout it.

\chapter[Distribution Functions in Action Variables]{Action-Based Distribution Functions\\and Local Turning Points}
\label{ch:actions}

When is the tangent at a mass extremum dynamically accessible? How does accessibility affect the number of growing radial modes? At the first binding maximum in Chapter~\ref{fp:chapter}, the tangent to the curve of fixed particle number lies in the kernel of the auxiliary form but changes an angular Casimir. Here we construct families on which stationarity of the mass is equivalent to accessibility of the tangent. The particle number varies, and the parameter conjugate to the scale of the actions determines the direction of a transverse index change in Theorem~\ref{act:turning}.

There are two ways to choose the reference distribution. Starting with a
weakly relativistic star gives the stable local graph of
Theorem~\ref{act:seed}. Continuing that same graph to a fold is an open
problem. In Chapter~\ref{ch:critical} we select a star on the fixed-$a$ sequence with a nonzero dynamically accessible stationary perturbation. Keeping its distribution function fixed in the rescaled action variables gives a family on which the scale is stationary at the reference star itself.

\section{Joint scaling of the radial action and angular momentum}
\index{radial action}\index{angular momentum!joint scaling}

\label{act:scaling}

Let $f_*=\varphi_*(E)$ be a regular compact isotropic seed, normalized at infinity, with a continuous zero trace at the cutoff and $\varphi_*'<0$ in the occupied interior. For this construction assume that almost every occupied $(E,L)$ labels a unique periodic orbit of the reduced radial motion. In statements about parameter derivatives assume that the well topology persists, that turning-point limits justify differentiating the integrals, and that no uncontrolled separatrix enters the occupied domain. In a metric $u=(\mu,\lambda)$ write
\begin{equation}\label{act:I}
 \begin{aligned}
  W(r;E,L)&=\sqrt{E^2e^{-2\mu(r)}-1-L/r^2},\\
  \mathcal I_u(E,L)&=\frac{1}{\pi}\int_{r_-}^{r_+} e^\lambda W\,dr,
  \qquad \mathcal I_{u,E}=\frac{1}{\pi}\int_{r_-}^{r_+}
       \frac{Ee^{\lambda-2\mu}}{W}\,dr>0 .
 \end{aligned}
\end{equation}
The integral defining $\mathcal I$ is $(2\pi)^{-1}\oint P\,dr$ for $P=e^\lambda w$. Its energy derivative is the full reduced radial period divided by $2\pi$. This is the action convention of classical mechanics~\cite[Sect.~50]{ArnoldCM}, applied here to the canonical radial momentum. The motion in $(r,w)$ at fixed $(E,L)$ is periodic, although the spatial trajectory need not close after one radial period. If $h$ is even in $w$, its orbit average $\mathcal O h$ is the average of $h(r,W,L)$ with respect to $Ee^{\lambda-2\mu}dr/W$ over the same interval. We use $E_u(\mathcal I,L)$ for the energy obtained by inverting the radial action at fixed~$L$, and $E=e^\mu\epsv$ for the energy at a phase point.

In Newtonian stellar dynamics, Binney constructed flattened models
by rescaling the arguments of an action-based distribution function~\cite{Binney2014Isochrone}.
Posti et al.~\cite{Posti2015Actions} used distribution functions of the actions
to construct self-consistent spherical models. Here both the actions
and the matter moments depend on the trial metric.

Fix the reference distribution function
$\mathscr F(J,K)=\varphi_*(E_*(J,K))$ and extend it by zero outside its occupied action support. With a scale $\alpha>0$, put
\begin{equation}
 f_{u,\alpha}(r,w,L)=
     \mathscr F\!\left(\frac{\mathcal I_u(E,L)}{\alpha},
                             \frac{L}{\alpha^2}\right).
 \label{act:family}
\end{equation}
The radial action and the angular-momentum magnitude~$j=\sqrt L$ have the same scaling factor. We call the resulting family of equilibria the \emph{action family}. The physical labels are~$(\mathcal I,L)$ and the rescaled labels are~$(J,K)=(\mathcal I/\alpha,L/\alpha^2)$. Inserting~\eqref{act:family} into $m'=4\pi r^2\rho$ and $\mu'=e^{2\lambda}(m/r^2+4\pi rp_r)$ gives two self-consistent field equations with $m(0)=0$ and $\mu(\infty)=0$. At $\alpha=1$, $u_*$ solves them.

The choice to scale $j$ matters even at first order.
In a Newtonian spherical model Binney found the limiting derivative
$-r/2$ of the radial action with respect to tangential speed at fixed
radius and radial velocity~\cite[Sect.~3.1 and Appendix~A]{Binney2026Spheroids}.
His angular momentum is our $j$. We compute the relativistic derivative
with respect to $j$ at fixed energy. At a regular centre, fix $E>e^{\mu(0)}$ with a simple outer turning point. Then
\[
 \partial_j\mathcal I_u(E,j^2)\big|_{0+}=-\tfrac{1}{2} .
\]
Indeed, differentiation at $j>0$ gives the integral of $-e^\lambda j/(\pi r^2W)$. Put $v_0^2=E^2e^{-2\mu(0)}-1$ and use $r=jx/v_0$ near the inner turning point $r_-=j/v_0+o(j)$. The limiting integral is $-\pi^{-1}\int_1^\infty (x\sqrt{x^2-1})^{-1}dx=-1/2$. The integral away from the centre tends to zero by simplicity of the outer turning point. To control the error, choose a fixed small central radius $b$, use $E^2e^{-2\mu(r)}-1=v_0^2+O(r^2)$ and $e^{\lambda(r)}=1+O(r^2)$ there, and split the rescaled integral at a fixed large value~$X$. The integral up to this point converges because the inner root is simple. The remaining integral in the central region is bounded by $C\int_X^\infty x^{-2}dx$, uniformly for small $j$. The outer segment tends to zero with $j$, including its integrable simple-root endpoint. Let $j\downarrow0$, then $X\uparrow\infty$, and finally $b\downarrow0$. In the occupied interior, $\widehat F(J,j)=\mathscr F(J,j^2)$ therefore satisfies $\widehat F_j(J,0)=\mathscr F_J(J,0)/2$ by differentiation of the inverse reference action. At fixed $(E,j)$, scaling the radial action alone leaves a term $(1-\alpha^{-1})\mathscr F_J/2$ in the right derivative at $j=0$. It would give a term proportional to $|x\times v|$ at the centre. In~\eqref{act:family}, the derivatives of the two arguments of $\widehat F$ are $-1/(2\alpha)$ and $1/\alpha$, respectively, so the linear terms cancel.

For functions constant along complete orbits, the canonical measure becomes
\[
 4\pi^2\,dr\,dP\,dL\ \longmapsto\ 8\pi^3\,d\mathcal I\,dL .
\]
To check the factor, integrate first over both signs of $P$ at a fixed $(E,L)$. Their combined Jacobian integrated in $r$ equals $2\pi\mathcal I_{u,E}$. Assuming the metric realizes all occupied action labels, the change $(\mathcal I,L)=(\alpha J,\alpha^2K)$ therefore gives
\begin{align}
 \mathcal C_\chi[f_{u,\alpha}]
 &=8\pi^3\alpha^3\iint\chi(\mathscr F(J,K),\alpha^2K)\,dJ\,dK,
   \nonumber\\
 N(u,\alpha)&=\alpha^3N_{\rm ref},\qquad
 N_{\rm ref}=8\pi^3\iint\mathscr F(J,K)\,dJ\,dK .
 \label{act:number}
\end{align}
The actions label orbits of each individual static metric. The collisionless invariants used for perturbations of a star are the Casimirs and angular Casimirs of Chapter~\ref{ch:conservation}.

\section{The first law and dynamical accessibility of the tangent}
\index{first law!joint scaling of the actions}

\label{act:firstlaw}

Consider a $C^1$ curve $s\mapsto(u_s,\alpha_s)$ of self-consistent equilibria of the form~\eqref{act:family}. We assume that the occupied orbits satisfy the differentiation hypotheses above, that the moments can be differentiated under the integral sign, and that the tangents and their metric responses belong to the stated weighted spaces. For the assertion about accessibility we also assume condition \textup{(A)} at the given star and the orbit representation in~\eqref{lift:orbit-test}. Set $J=\mathcal I/\alpha$, $K=L/\alpha^2$ and put
\[
 \mathscr D=J\partial_J+2K\partial_K,\qquad
 q=-\partial_E f=-\alpha^{-1}\mathscr F_J\mathcal I_E,\qquad
 \tau=\frac{\mathscr D\mathscr F}{\mathscr F_J\mathcal I_E}.
\]
We can express the last quotient in terms of orbital periods without dividing by the derivative of the distribution. Put
$\Theta_*=\mathcal O_*(e^{\mu_*}|v|^2/\epsv)$ and let
$P_u=2\pi\mathcal I_{u,E}$, $P_*=2\pi\mathcal I_{*,E}$ be the full radial
periods on the matched orbits. Inverse differentiation and the action integral give
\begin{equation}
 \tau=\frac{\mathcal I_*-2K\mathcal I_{*,K}}{\mathcal I_{u,E}}
      =\frac{P_*}{P_u}\Theta_* .
 \label{act:period-ratio}
\end{equation}
A uniform bound for $\tau$ follows if the reference momenta and periods
are bounded and the current periods are bounded away from zero.
The estimate persists in the degenerate orbit limits without division by
the cutoff value of $\varphi_*'$.

The reference action decreases with its second argument at a nonradial orbit, since $\mathcal I_{*,K}=-(2\pi)^{-1}\int e^{\lambda_*}/(r^2W_*)\,dr<0$. The reference energy~$E_*(J,K)$ consequently increases in both arguments in the occupied interior. Hence $\mathscr F_J<0$, $\mathscr F_K<0$, and $\tau>0$ on almost every occupied orbit. All integrands below are assumed integrable with the indicated weights.

Write $g=\dot f_s|_{r,w,L}$, $\sigma=Cg$, $\xi=\dot\mu_s$ and $\dot\lambda_s=\lambda_\sigma$. At fixed $(E,L)$ differentiating~\eqref{act:I} gives
\[
 \dot{\mathcal I}\big|_{E,L}
 =\frac{1}{\pi}\int_{r_-}^{r_+}e^\lambda
       (W\lambda_\sigma-E^2 e^{-2\mu}\xi/W)\,dr
 =\mathcal I_E\,\mathcal O(\mathcal W\sigma-E\xi),
\]
where $\mathcal W\sigma=e^\mu(w^2/\epsv)\lambda_\sigma$. At fixed $(r,w,L)$ there is the additional term $\mathcal I_E E\xi$. The derivative of~\eqref{act:family} with respect to $\alpha$ at fixed $(\mathcal I,L)$ is $-\mathscr D\mathscr F/\alpha=q\tau$. Combining the derivatives yields
\begin{align}
 g/q&=-(I-\mathcal O)(E\xi)-\mathcal O\mathcal W\sigma
                      +\tau\dot\alpha,\nonumber\\
 \mathcal O(g/q+\mathcal W\sigma)&=\tau\dot\alpha .
 \label{act:mean}
\end{align}
The second line averages the derivative of the distribution at fixed canonical coordinates divided by~$q$, as follows from~\eqref{var:pullback}. At a point where $\dot\alpha=0$, equation~\eqref{lift:orbit-test} now gives $g\in H$, including for anisotropic members satisfying \textup{(A)}.

\begin{theorem}[First law of the action family]
\label{act:first-law-thm}
Under these assumptions the mass and number satisfy
\begin{align}
 \dot{\mathfrak M} &=\Xi\dot\alpha,\qquad
 \Xi=\iint qe^\lambda E\tau\,dx\,dv>0,\nonumber\\
 \dot N &=3\alpha^2N_{\rm ref}\dot\alpha .
 \label{act:first}
\end{align}
Along this curve, $\dot{\mathfrak M}=0$, $\dot N=0$, $\dot\alpha=0$ and $g\in H$ are equivalent.
\end{theorem}
\begin{proof}
Formula~\eqref{var:mass-gradient-identity} evaluates $\dot{\mathfrak M}$ by integrating the particle energy times the derivative at fixed canonical coordinates. Written in the reference orthonormal variables it is $\int qe^\lambda E(g/q+\mathcal W\sigma)\,dx\,dv$. The energy is constant along the orbits, and $\mathcal O$ is self-adjoint for the measure $qe^\lambda dx\,dv$. Put $v_g=g/q+\mathcal W\sigma$. Since $\mathcal O E=E$, averaging~$v_g$ yields
\[
 \dot{\mathfrak M}=(E,v_g)_Y=(E,\mathcal O v_g)_Y
        =(E,\tau)_Y\,\dot\alpha=\Xi\dot\alpha .
\] The number identity follows by differentiation of~\eqref{act:number}. Strict positivity of $E,q,\tau$ on an occupied set of positive measure proves $\Xi>0$. The equivalence involving $H$ follows in both directions from~\eqref{act:mean} and~\eqref{lift:orbit-test}.
\end{proof}

We can also determine the sign of the derivative of the binding fraction. Suppose the distribution function~$\mathscr F$ is bounded, continuous and piecewise $C^1$, with bounded support and zero trace on its outer boundary. Assume that $\mathscr D\mathscr F$ is integrable. Assume the energy~$E_u(\mathcal I,L)$ and the time average of $e^\mu |v|^2/\epsv$ are bounded there, with continuous limiting values at the degenerate orbits. Define
\[
 {\cal E}_{\rm mat}=4\pi\int r^2 e^{\lambda+\mu}\rho\,dr,\qquad
 {\cal P}_{\rm tr}=4\pi\int r^2 e^{\lambda+\mu}(p_r+2p_T)\,dr .
\]
Here~$\mathcal P_{\rm tr}$ is the weighted integral of the trace of the spatial stress tensor. Integrating the stationary Vlasov equation against the radial momentum gives the radial momentum balance for anisotropic matter, $rp_r'=-r\mu'(\rho+p_r)+2(p_T-p_r)$. Together with the radial field equations this gives $(r^2e^{\mu-\lambda}\mu')'=4\pi r^2 e^{\mu+\lambda}(\rho+p_r+2p_T)$. The primitive has value zero at the regular centre and $\mathfrak M$ in the Schwarzschild exterior. This gives the virial identity~\cite{CCSS2010}, $\mathfrak M={\cal E}_{\rm mat}+{\cal P}_{\rm tr}$, with their tangential pressure equal to $2p_T$. In action variables,
\[
 \Xi=-8\pi^3\alpha^2\iint
 E_u(\alpha J,\alpha^2 K)\,\mathscr D\mathscr F(J,K)\,dJ\,dK .
\]
Integration by parts uses $\operatorname{div}(J,2K)=3$, the zero outer trace and vanishing normal flux on the axes. Implicit differentiation of the inverse action shows
\[
 (\mathcal I\partial_{\mathcal I}+2L\partial_L)E_u
 =(\mathcal I-2L\mathcal I_L)/\mathcal I_E
 =\mathcal O(e^\mu |v|^2/\epsv).
\]
Indeed $-\mathcal I_L=(2\pi)^{-1}\int e^\lambda/(r^2W)\,dr$ at fixed $E$, whence
\[
 \mathcal I-2L\mathcal I_L
  =\frac{1}{\pi}\int_{r_-}^{r_+}\frac{e^\lambda}{W}
          (W^2+L/r^2)\,dr
  =\frac{1}{\pi}\int_{r_-}^{r_+}\frac{Ee^{\lambda-2\mu}}{W}
             \frac{e^\mu |v|^2}{\epsv}\,dr .
\]
Dividing by $\mathcal I_E$ gives the normalized orbit average. Orbit integration therefore gives $\alpha\Xi=3{\cal E}_{\rm mat}+{\cal P}_{\rm tr}=3\mathfrak M-2{\cal P}_{\rm tr}$. It follows that
\begin{equation}
 \dot b=\frac{2{\cal P}_{\rm tr}}{\alpha N}\dot\alpha .
 \label{act:binding}
\end{equation}
For a nonzero distribution function, the momentum integrals give~$\mathcal P_{\rm tr}>0$. All four observables $b,\mathfrak M,N,\alpha$ thus have the same critical parameters by~\eqref{act:first} and~\eqref{act:binding}. The massive-particle identity
$\rho-(p_r+2p_T)=\int f/\epsv\,dv>0$ also gives
$0<{\cal P}_{\rm tr}<\mathfrak M/2$. Hence
\[
 2\mathfrak M<\alpha\Xi<3\mathfrak M.
\]
These bounds hold along the equilibrium curve whether or not it has a fold.
On the curve of Chapter~\ref{fp:chapter}, the amplitude and microscopic profile are fixed and the dilation parameter varies to keep~$N$ constant. The tangent at a binding maximum on that curve is different.

\subsection*{The first law for a star and for a black hole with a Vlasov shell}
\addcontentsline{toc}{subsection}{The first law for a star and for a black hole with a Vlasov shell}
\index{first law!black hole and regular centre}
\index{action-based distribution function!normalization under dilation}
\index{Pradhan et al.!occupation variations|(}
How does the inner boundary enter the first law?
Pradhan et al.~\cite[Sects.~2.1--2.3]{PradhanEtAl2026} studied a black hole surrounded by a self-gravitating Vlasov shell. They asked how redistributing particles among orbits affects the redshift factor
$Z_h$ in the inner vacuum region when the stationary Killing field
is normalized at infinity. Their equation~(19) and
\eqref{act:first} have the same matter term once the variation of
the rest-mass density in action space is specified. We give the change of variables
explicitly, since even a common dilation of the actions gives different
variations under two natural choices of normalization.

\paragraph{Which density is varied?}
Write $I=\mathcal I$ and $j=\sqrt L$. The variables called $J_r,L$
in~\cite[Eqs.~(10)--(11)]{PradhanEtAl2026} are $I,j$ here. The two
angular actions are $j-|L_z|$ and $L_z$. Integrating over the angles
and over $-j<L_z<j$ gives, for a spherical distribution $F(I,j)$ on
the occupied component,
\[
 n(I,j)=2j(2\pi)^3 F(I,j),\qquad
 n\,dI\,dj=8\pi^3 F(I,\sqrt L)\,dI\,dL .
\]
Here~$n$ is the occupation density, the rest mass per unit~$dI\,dj$ in action space. We reserve this use of~$n$ for the present comparison. With unit particle rest mass its integral is $N$.
The derivative is taken at fixed dimensional actions. Holding their ratios to a varying central mass fixed would give a different derivative.

\paragraph{The inner boundary.}
In our notation their lapse is $e^\mu$, their $B$ is $e^{-2\lambda}$
and their integrating factor is $Z=e^{\mu+\lambda}$.
Integrating the linearized constraint from a fixed sphere in the
common vacuum gap gives~\cite[Eqs.~(15)--(19)]{PradhanEtAl2026}
\[
 \delta M_\infty
 = Z_h\,\delta M_\bullet+\iint E\,\delta n\,dI\,dj,\qquad
 Z_h\,\delta M_\bullet=\frac{\kappa_h}{8\pi}\,\delta A_h .
\]
Here $M_\bullet$ is the horizon mass, $Z_h$ is the constant value of
$Z$ in the gap, and $\kappa_h,A_h$ are the surface gravity and the
horizon area. Equation~\eqref{var:canonical-mass-ode} uses the same
integrating factor. For a star the lower endpoint gives
$Z(0)\delta m(0)=0$ because every regular member has $m(0)=0$.
Holding $M_\bullet$ fixed also removes the boundary variation, but
leaves the black hole and its orbit structure in place.

To see why only $\delta n$ enters the matter term, recall the canonical mass gradient
and the cancellation at a stationary distribution
in~\cite[Eqs.~(2.24) and~(4.19)]{KandrupMorrison1993}.
Pradhan et al.~\cite[Eq.~(18)]{PradhanEtAl2026} separated a change of
occupation from a canonical displacement generated by a periodic
function $G$. For the canonical phase volume $d\Gamma$, the displacement contributes
$\int E\{G,f\}\,d\Gamma=\int G\{f,E\}\,d\Gamma=0$.
For the family considered here the same cancellation follows directly
from~\eqref{act:mean}. Indeed, with $k^\sharp$ as in Chapter~\ref{ch:variations},
\[
 k^\sharp=g+q\mathcal W\sigma,\qquad
 q\mathcal O(k^\sharp/q)=q\tau\dot\alpha
 =\left.\frac{d}{ds}\mathscr F(I/\alpha,j^2/\alpha^2)\right|_{I,j}.
\]
Since $\mathcal O E=E$, we have
$(E,k^\sharp/q-\mathcal O(k^\sharp/q))_Y=0$. The linearized constraint and the change of momentum already account for the variation of the field. Differentiating the sum of particle energies would introduce an extra term. The distinction between that sum and the ADM mass is also apparent in the Komar and particle energy formulas
in~\cite[Eqs.~(40)--(43)]{PradhanEtAl2026}.

A related cancellation occurs in Newtonian stellar dynamics. In his energy balance for star clusters, Cohn~\cite[Appendix~A, Eqs.~(A10)--(A19)]{Cohn1979} first varied the distribution at fixed potential. He then updated the potential while keeping the distribution in radial action and squared angular momentum fixed. Only the first step contributed to the first variation of the total energy.
A related functional derivative in action variables appears in the
kinetic theory of long-range interactions~\cite{FeliachiFouvry2024}.
For the relativistic mass, the essential additional step is to
integrate the constraint with its inner boundary term.

\paragraph{Two ways of dilating the actions.}
In~\eqref{act:family} the amplitude of the microscopic distribution
is fixed. At a fixed pair $(I,j)$ the corresponding density satisfies
\[
 n_\alpha(I,j)=2j(2\pi)^3\mathscr F(I/\alpha,j^2/\alpha^2)
  =\alpha n_1(I/\alpha,j/\alpha),\qquad
 \iint n_\alpha\,dI\,dj=\alpha^3 N_{\rm ref}.
\]
With $J=I/\alpha$ and $K=j^2/\alpha^2$, the matter term per unit
change of scale is therefore
\[
 \iint E_u(I,j^2)\,\partial_\alpha n_\alpha\,dI\,dj
 =-8\pi^3\alpha^2\iint E_u(\alpha J,\alpha^2 K)
                  \,\mathscr D\mathscr F(J,K)\,dJ\,dK=\Xi .
\]
The partial derivative here acts only on the occupation. The energy
is evaluated in the current self-consistent field.

For their dilute shell model, Pradhan et al.~\cite[Eqs.~(32)--(34), Sect.~4.5 and Fig.~5(b)]{PradhanEtAl2026} also rescaled the centres and widths in action space by a common factor. They normalized the shape function to have unit integral. At fixed total
rest mass, applying that normalization to the same reference density
would give
\[
 \widetilde n_\alpha(I,j)=\alpha^{-2}n_1(I/\alpha,j/\alpha)
   =\alpha^{-3}n_\alpha(I,j),\qquad
 \left.\partial_\alpha(n_\alpha-\widetilde n_\alpha)\right|_{\alpha=1}
   =3n_1 .
\]
One can measure the difference at a single regular star. Evaluate
all quantities at $\alpha=1$, under the integration hypotheses used
for~\eqref{act:binding}. Passing back to the phase integral gives
$\iint E n_1\,dI\,dj=\iint e^\lambda E f\,dx\,dv={\cal E}_{\rm mat}$.
Since $\Xi=3{\cal E}_{\rm mat}+{\cal P}_{\rm tr}$ there, we obtain
\[
 \iint E\,\left.\partial_\alpha\widetilde n_\alpha\right|_{\alpha=1}
             \,dI\,dj=\Xi-3{\cal E}_{\rm mat}={\cal P}_{\rm tr}.
\]
We have compared two variations of the occupation density at one star, without assuming that a second equilibrium curve passes through it. The normalized dilation preserves particle number at every scale. In~\eqref{act:family} the particle number is stationary precisely when $\dot\alpha=0$.

\paragraph{From the first variation to a change of stability.}
Pradhan et al.~\cite[Sects.~2.2--2.3 and~4.1--4.3]{PradhanEtAl2026}
assumed a locally unique $C^2$ branch on which the occupied tori stay away from capture boundaries and separatrices. They varied the occupations at fixed horizon mass, total rest mass and ADM mass to study changes in $Z_h$.
The symmetry in their equation~(56) concerns mixed derivatives of
the equilibrium mass. Their example has $j$ bounded away from zero.
An isotropic star contains particles on orbits with arbitrarily small $j$. In Sect.~\ref{act:regularization}, we analyse the radial action near the centre of the star.

Theorem~\ref{act:first-law-thm} assumes a $C^1$ curve of equilibria.
On a differentiable graph $u=U(\alpha)$, such as the one constructed in
Theorem~\ref{act:seed}, $\dot\alpha=0$ forces $\dot u=0$. At the turn
of interest $\dot\alpha=0$ with a \emph{nonzero} field tangent. Thus
the occupations are stationary to first order while the orbital
energies may still vary. The orbit-average criterion~\eqref{lift:orbit-test} then identifies an accessible
perturbation. Under the simple-kernel and transversality hypotheses
of Theorem~\ref{act:turning}, the sign of $\ddot\alpha_0\dot\Xi_0$
determines the jump of the negative index. Chapter~\ref{ch:critical}
establishes the crossing directly for a particular star. As $\zeta$
increases through the local mass maximum of Theorem~\ref{act:realized},
the number of growing radial modes is zero just before and at the
maximum, and one just beyond it. The proof uses the spectrum of the linearized evolution in addition to the mass variation.
\index{Pradhan et al.!occupation variations|)}

\section{Regularity of the corrected action}
\label{act:regularization}

The implicit function theorem requires two distinct regularity estimates. For the fixed reference distribution we need regular action coordinates at the corner~$(E,L)=(e^{\mu(0)},0)$ of the admissible domain. We obtain them from higher smoothness near the centre alone. For nearby trial metrics only first parameter derivatives in the mixed field norm are needed, as shown in Lemmas~\ref{act:detail-composition}--\ref{act:detail-field}.

For this purpose we use the \emph{corrected action}~$\mathcal A_u(E,L)=\mathcal I_u(E,L)+\sqrt L/2$. If
$\mathscr E_*(A,L)$ is its reference inverse in $E$, the exact matching law is
\begin{equation}
 f_{u,\alpha}=\varphi_*\!\left(
 \mathscr E_*\!\left(\mathcal A_u(E_u,L)/\alpha,L/\alpha^2\right)\right).
 \label{act:corrected-composition}
\end{equation}
Indeed, $\mathcal I_u/\alpha+\sqrt{L/\alpha^2}/2=\mathcal A_u/\alpha$.
The two square-root terms cancel before differentiation at~$L=0$. To see why the corrected action itself is regular, we must take account of two limits. On a radial orbit the inner turning point reaches the centre. On a circular orbit the two turning points coalesce. Both occur at the corner. In the variable~$x=r^2$ the turning points are roots of a single equation~$F(x,E)=L$, and the action has the factor~$dx/x$. We put~$F$ in quadratic form near its maximum and integrate the singular part of this factor exactly.

\Needspace{6\baselineskip}
\begin{proposition}[Regularity of the corrected radial action near the centre]
\label{act:central-chart}
Suppose locally that $M(x)=\mu(\sqrt x)$ and $\Lambda(x)=\lambda(\sqrt x)$
have $C^{10}$ extensions, $\Lambda(0)=0$, and $M'(0)=\mu_2>0$.
For a parameter-dependent assertion suppose the coefficient maps are $C^2$
with values in these spaces and have common bounds and a positive lower
bound for $\mu_2$. Then $\mathcal A_u$ has a local $C^2$ extension from the
physical small-orbit domain. At its central corner,
\begin{equation}
 \mathcal A_{u,E}(e^{\mu(0)},0)
   =\frac{1}{2e^{\mu(0)}\sqrt{2\mu_2}}>0.
 \label{act:central-period}
\end{equation}
An extension outside the physical domain is only a coordinate extension;
it does not assign an action to a nonexistent orbit.
\end{proposition}
\begin{proof}
Set $F(x,E)=x(E^2e^{-2M(x)}-1)$. At $(0,E_c)$, where $E_c=e^{\mu(0)}$,
we have $F=F_x=0$ and $F_{xx}=-4\mu_2<0$. Its nearby maximum $x_m$ is
therefore determined by the implicit function theorem. The coordinate
\[
 z=(x-x_m)\left[-\int_0^1(1-t)F_{xx}(x_m+t(x-x_m),E)\,dt\right]^{1/2}
\]
is regular and has a regular inverse $x=X(z)$. It gives
$F(x,E)=F(x_m,E)-z^2$. Write $z_c=z|_{x=0}$; then $F(x_m,E)=z_c^2$.
For physical small orbits put $\delta=z_c^2-L\geqslant0$; their endpoints are
$z=\pm\sqrt\delta$ and $z_c\leqslant-\sqrt\delta$.

The two endpoints now coalesce at~$\delta=0$, and the pole at~$z_c$ reaches the left endpoint when~$L=0$. The coefficient of the pole in the transformed weight is one since~$\Lambda(0)=0$. Indeed, factoring~$X(z)=(z-z_c)c(z)$ with~$c>0$ gives
\[
 \frac{e^{\Lambda(X(z))}X'(z)}{X(z)}
 =\frac{1}{z-z_c}+B_c(z),\qquad
 B_c(z)=\frac{e^{\Lambda(X(z))}-1}{z-z_c}
                      +e^{\Lambda(X(z))}\frac{c'(z)}{c(z)}.
\]
The first quotient is regular by $\Lambda(0)=0$ and the integral formula
for a divided difference~\cite[Eq.~(52)]{deBoor2005}. In the $x$ variable the action is
$(2\pi)^{-1}\int e^\Lambda\sqrt{F-L}\,dx/x$. To integrate the pole put $a=-z_c$, $b=\sqrt\delta$ and
$z=b\cos\theta$. For $a>b$ the resulting integrand is
\[
 \frac{b^2\sin^2\theta}{a+b\cos\theta}
 =a-b\cos\theta-\frac{a^2-b^2}{a+b\cos\theta}.
\]
The substitution $t=\tan(\theta/2)$ gives
$\int_0^\pi (a+b\cos\theta)^{-1}d\theta=\pi/\sqrt{a^2-b^2}$.
Since $a^2-b^2=L$, it follows that
\[
 \int_{-\sqrt\delta}^{\sqrt\delta}
       \frac{\sqrt{\delta-z^2}}{z-z_c}\,dz
       =\pi(-z_c-\sqrt L).
\]
For $a=b>0$ the integrand in $\theta$ reduces to $a(1-\cos\theta)$,
giving the same formula. The integral vanishes when $a=b=0$.
Consequently
\begin{equation}
 \mathcal A_u(E,L)=-\frac{z_c}{2}
       +\frac{\delta}{2\pi}\int_{-1}^1
                 B_c(\sqrt\delta\,t;u,E)\sqrt{1-t^2}\,dt .
 \label{act:central-representation}
\end{equation}
Only the even part of $B_c$ contributes. Its Taylor formula with integral
remainder, including the mixed parameter derivatives, gives
\[
 \mathcal A_u=-z_c/2+\delta B_c(0)/4
                      +\delta^2 B_c''(0)/32+o(\delta^2).
\]
The corresponding derivatives extend continuously to $\delta=0$; a matching
Taylor extension across that face gives $C^2$. The stated $C^{10}$ hypothesis
supplies more than the four $z$ derivatives and mixed derivatives required
after inversion and removal of the zeros. Finally, put $\eta_c=E^2e^{-2\mu(0)}-1$. Expansion at the centre gives
\[
 F=\eta_c x-2\mu_2(1+\eta_c)x^2+O(x^3),\qquad
 -z_c/2=\frac{\eta_c}{4\sqrt{2\mu_2}}+O(\eta_c^2).
\]
At $L=0$, $\delta=O((E-E_c)^2)$, which proves~\eqref{act:central-period}.
\end{proof}

At a separated pair of simple roots write
$W^2=(r-r_-)(r_+-r)D(r)$ with $D>0$. The substitution
$r=r_-+(r_+-r_-)\sin^2\theta$ gives
\[
 \mathcal I_E=\frac{2}{\pi}\int_0^{\pi/2}
                  \frac{Ee^{\lambda-2\mu}}{\sqrt D}\,d\theta .
\]
At a noncentral circular orbit use the squared effective potential, denoted here by~$V_L$, and put
$z=\operatorname{sgn}(r-r_c)\sqrt{V_L(r)-V_L(r_c)}$,
$V_L=e^{2\mu}(1+L/r^2)$. Here~$E_c=\sqrt{V_L(r_c)}$ is the energy of this circular orbit. The even-part argument gives
\[
 \mathcal I_E\longrightarrow
 E_c e^{\lambda(r_c)-\mu(r_c)}\sqrt{2/V_L''(r_c)}>0.
\]
Differentiating an unregularized $W^{-1}$
integral a second time would produce nonintegrable terms and discard the
moving-root cancellation. A separatrix or a zero circular curvature is
excluded from these charts. In the following lemma~$E_c$ again denotes the central value~$e^{\mu(0)}$.

\begin{lemma}[First derivatives with respect to the orbit labels]
\label{act:label-bounds}
Let a compact family of self-consistent mixed fields have a regular centre
of uniformly positive curvature, a common horizon margin, continuous
bounded moments, and a common neighbourhood of the occupied orbits with a single well at each positive~$L$ and the period bounds described above. Near a compact interval of radial energies separated
from $E_c$, $\mathcal A$ is one-sided $C^1$ in $(E,L)$, and these derivatives
are continuous with the family. For all sufficiently small physical orbits,
with common constants,
\begin{equation}
 c(E-E_c)\leqslant\mathcal A(E,L)\leqslant C(E-E_c),\qquad
 |\mathcal A_L(E,L)|\leqslant \frac{C}{E-E_c}.
 \label{act:label-estimate}
\end{equation}
The first assertion applies at the outer cutoff, which is separated from
the central minimum for each fixed seed.
\end{lemma}
\begin{proof}
Self-consistency supplies regularity that is absent for arbitrary trial
fields in $C^2_\mu\times C^1_\lambda$. With
$z(r)=4\pi\int_0^1t^2\rho(rt)\,dt$,
\[
 \frac{\lambda(r)}{r^2}=z(r)\vartheta(2r^2z(r)),\qquad
 \vartheta(t)=-\frac{\log(1-t)}{t},\quad\vartheta(0)=1.
\]
Thus $\lambda/r^2$ is continuous, uniformly in the family; so is
$\mu'/r$, by the mixed norm and $\mu'(0)=0$.

For energies separated from $E_c$, use $x=r^2$,
$V=E^2e^{-2M(x)}-1$, $F=xV$, and $z=F$ on the increasing central segment.
Here $F_x\geqslant c>0$, and direct subtraction gives
\[
 \frac{e^\Lambda}{2xF_x}=\frac{1}{2z}+B_0(z,E),\qquad
 B_0=\frac{((e^\Lambda-1)/x)V-V_x}{2F_xV}.
\]
Its remainder is continuous and uniformly bounded. At a fixed small $z_0>0$
the central action plus $\sqrt L/2$ equals
\begin{equation}
 \frac{\sqrt{z_0-L}+\sqrt L\arcsin\sqrt{L/z_0}}{\pi}
       +\frac{1}{\pi}\int_L^{z_0}B_0(z,E)\sqrt{z-L}\,dz .
 \label{act:radial-regularization}
\end{equation}
The first term is differentiable at $L=0$; the derivative of the second is
\[
 -\frac{1}{2\pi}\int_L^{z_0}\frac{B_0(z,E)}{\sqrt{z-L}}\,dz.
\]
Setting~$z=L+s$ gives the common integrable majorant~$Cs^{-1/2}$ on~$(0,z_0)$ after extending by zero for~$s>z_0-L$. This proves continuity at~$L=0$. The outer simple
root is treated by the fixed-interval substitution. The energy derivative
is the continuous period integral, so no derivative of $B_0$ in $E$ is needed.

As~$E\downarrow E_c$, the slope~$F_x(0,E)$ tends to zero and the preceding change of variable ceases to be uniform. Since~$-F_{xx}$ stays bounded above and below by positive constants near the corner, the maximizing radius squared is comparable to this slope, and the maximum value to its square. Accordingly put~$\eta=E^2e^{-2\mu(0)}-1$,
$x=\eta y$, $L=\eta^2\ell$, and $H_\eta(y)=F(\eta y,E)/\eta^2$.
The exact identity
\[
 F_{xx}=E^2e^{-2\mu}
       \left[(\mu')^2-\frac{3\mu'/r+\mu''}{2}\right]
\]
gives $-C\leqslant H_\eta''\leqslant-c<0$, $H_\eta(0)=0$, $H_\eta'(0)=1$.
Consequently its positive zero, maximum point and maximum value remain in
fixed positive bounded intervals, and
\[
 \mathcal A(E,L)=\eta\widetilde A_\eta(\ell),\qquad
 \widetilde A_\eta(\ell)=\frac{1}{2\pi}
     \int_{y_-}^{y_+}\frac{e^{\Lambda(\eta y)}}{y}
                         \sqrt{H_\eta(y)-\ell}\,dy+\frac{\sqrt\ell}{2}.
\]
For small $\ell$ the subtraction in~\eqref{act:radial-regularization}
applies uniformly: writing $W_\eta=H_\eta/y$ gives
$W_\eta'=y^{-2}\int_0^y tH_\eta''(t)\,dt$, and
$(e^{\Lambda(\eta y)}-1)/y=O(\eta)$. Thus its remainder is uniformly
bounded. For $\ell\geqslant\ell_0>0$, $y_-\geqslant\ell_0$, and concavity gives
\[
 \tfrac{c}{2}(y-y_-)(y_+-y)\leqslant H_\eta(y)-\ell
                      \leqslant\tfrac{C}{2}(y-y_-)(y_+-y).
\]
Differentiation once and the beta integral of the inverse square root give
$|\partial_\ell\widetilde A_\eta|\leqslant C$, also in the circular limit.
Therefore $|\mathcal A_L|\leqslant C/\eta$.
At the circular minimum, minimizing a quantity comparable to
$r^2+L/r^2$ gives $E_{\min}(L)-E_c\asymp\sqrt L$ and
$\mathcal A(E_{\min}(L),L)=\sqrt L/2$. Integrating the positive upper and
lower period bounds in $E$ proves the two-sided bound for $\mathcal A$.
Since $\eta\asymp E-E_c$, this proves~\eqref{act:label-estimate}.
\end{proof}

The small-redshift isotropic seeds used below meet the stronger centre
hypothesis of Proposition~\ref{act:central-chart} because their moment laws are
smooth at positive enthalpy, and the regular equations in $x=r^2$ bootstrap
all finite orders near the centre. The nearby mixed-space trial fields
need not meet that stronger hypothesis. Lemma~\ref{act:detail-composition}
uses the fixed seed chart and first derivatives of trial actions; after
self-consistency, Lemma~\ref{act:label-bounds} supplies the extra label
control needed at the moving edge.

\section{Local existence of stable families}
\index{action-based distribution function!local existence}

\label{act:local}

We can compute the actions in any admissible trial metric before solving the Einstein equations. To construct equilibria, choose a fixed radius $R_b$ outside the seed and let $\mathscr S(u,\alpha)$ be the field reconstructed from the density and radial pressure of~\eqref{act:family}, with Schwarzschild matching at $R_b$. The equation is $\mathfrak F(u,\alpha)=u-\mathscr S(u,\alpha)=0$. Its two field components belong to the product space $C^2_\mu([0,R_b])\times C^1_\lambda([0,R_b])$, with $\mu'(0)=\lambda(0)=\lambda'(0)=0$ and $\mu(R_b)+\lambda(R_b)=0$. To apply the implicit function theorem with~$\alpha$ as parameter, we need to rule out a nonzero homogeneous field variation at fixed scale. We shall identify its density with a null vector of the reduced form of Chapter~\ref{ch:optimal-lift}.

For a fixed scale, put $h=(\xi,\nu)$ and
\[
 \psi_h=-(I-\mathcal O)(E\xi)-\mathcal O(e^\mu w^2\nu/\epsv),
 \qquad \sigma_h=C(q\psi_h),\quad \pi_h=p_{q\psi_h}.
\]
Then $D_u\mathscr S$ maps $h$ to $(\xi^F,\nu^F)$ determined by
\[
 \nu^F=\lambda_{\sigma_h},\qquad
 (\xi^F)'=(2\mu'+1/r)\nu^F+4\pi r e^{2\lambda}\pi_h,\qquad
 \xi^F(R_b)=-\nu^F(R_b).
\]
Orbit averaging bounds $\|\psi_h\|_\infty$ by $C\|h\|_\infty$. The radial integrations gain a derivative; for example $|\nu^F(r)|\leqslant Cr^2\|h\|_\infty$ at the centre. The weak radial momentum equation $rp_r'= -r\mu'(\rho+p_r)+2(p_T-p_r)$ controls the second derivative of the lapse update. Proposition~\ref{act:mixed-fredholm} below supplies the required estimate between two distinct field norms. Together with the compact embedding, this estimate shows that the derivative on the mixed space of physical fields is Fredholm.

We first allow the scale to vary. By~\eqref{act:mean}, the sum~$g/q+E\xi$ is constant along each orbit even when the tangent~$g$ is not accessible. Accordingly, let $g=q(\upsilon-E\xi)$ solve the linearized field equations, where $\mathcal O\upsilon=\upsilon$. Write $\sigma=Cg$ and let $\widehat Q$ denote the full polarized energy~\eqref{var:energy-form}, including its exterior term even for auxiliary perturbations of nonzero mass. Integration of the lapse equation with factor $e^{\lambda+\mu}$ and interchange of the gravitational integrals give
\begin{equation}
 \widehat Q[g,h]=
  (\upsilon,\,h/q+\mathcal W Ch)_Y .
 \label{act:static-pair}
\end{equation}
Indeed, put $H_\sigma(r)=\int_r^\infty e^{\mu+\lambda}(1+2t\mu')\lambda_\sigma(t)\,dt/t$. The kinetic representative divided by $q$ of $\widehat Q[g,\cdot]$ is $g/q-\epsv e^{-\lambda}H_\sigma$. With $p_g=p_{q\upsilon}-(\rho+p_r)\xi$ and $\mu'+\lambda'=4\pi r e^{2\lambda}(\rho+p_r)$, the lapse equation reads
\[
 (e^{\mu+\lambda}\xi)' =
 e^{\mu+\lambda}(1+2r\mu')\lambda_\sigma/r
     +4\pi r e^{\mu+3\lambda}p_{q\upsilon}.
\]
Integrating to infinity using $\xi(\infty)=0$ gives
\[
 -e^{\mu+\lambda}\xi-H_\sigma
       =\int_r^\infty 4\pi t e^{\mu+3\lambda}p_{q\upsilon}\,dt .
\]
It follows that $g/q-\epsv e^{-\lambda}H_\sigma=\mathcal V\upsilon$, where $\mathcal V$ is the transformation preceding~\eqref{lift:orbit-test}. Applying its adjoint proves~\eqref{act:static-pair}. It vanishes on $h\in H$ by the orbit-average criterion and parity. The tangent to every such curve of equilibria has this form by~\eqref{act:mean}, even when $g\notin H$.

For a homogeneous solution at fixed scale,~$\nu=\lambda_\sigma$ and~$\upsilon=\mathcal O(E\xi-\mathcal W\sigma)$. Thus the orbit-average criterion also places~$g$ in~$H$, so $g=\mathsf R\sigma$ and $\sigma\in\ker\mathsf K$ by~\eqref{lift:eq:dr-kernel}. Conversely, let $\sigma\in\ker\mathsf K$ and $g=\mathsf R\sigma$.
By~\eqref{lift:eq:dr-kernel}, $\widehat Q[g,\cdot]$ vanishes on $H$.
Its representative in $X$ is even, since $g$ is even and the field term
depends only on density. It belongs to $H^\perp=\ker\Bop$. The even
kernel formula preceding~\eqref{lift:orbit-test} thus puts the representative
divided by $q$ in $\mathcal V\operatorname{Ran}\mathcal O$. Writing it as $\mathcal V\upsilon$ and subtracting its two representations gives $g/q=\upsilon-E\xi$, with
\[
 \xi(r)=-e^{-\mu(r)-\lambda(r)}
   \left[H_\sigma(r)+\int_r^\infty4\pi t e^{\mu(t)+3\lambda(t)}p_{q\upsilon}(t)\,dt\right] .
\]
This radial field satisfies $\xi(\infty)=0$. Its derivative gives the linearized lapse equation. Accessibility gives $\upsilon=\mathcal O(E\xi-\mathcal W\sigma)$, which closes the homogeneous fixed-scale equations. This proves the kernel correspondence on the weighted weak domain.

\begin{proposition}[The Fredholm property in the mixed norm]
\label{act:mixed-fredholm}
Assume \textup{(A)} and the preceding regularity and moment conditions,
with $q$ extending continuously by zero at the cutoff. Assume that the
orbit averages of continuous even tests depend continuously on the orbit
labels. We use the orbit conditions specified immediately after the proof,
including a single nondegenerate well for $L>0$ on an enlarged orbit domain
and a positive distance from the outer turning points to $R_b$. Let $T=D_u\mathscr S$ denote the fixed-scale linear field response. Then
\begin{equation}
 \|Th\|_{C^2_\mu\times C^1_\lambda}
       \leqslant C\|h\|_{C^1_\mu\times C^0_\lambda}.
 \label{act:mixed-estimate}
\end{equation}
On the closed mixed field space with the centre and exterior conditions,
$T$ is compact, $I-T$ is Fredholm of index zero, and its kernel is in
bijection with $\ker\mathsf K$. In particular a trivial reduced kernel
gives a bounded inverse in the same mixed space used for the nonlinear map.
\end{proposition}
\begin{proof}
The contraction property of orbit averaging gives
$\|\psi_h\|_\infty\leqslant C\|h\|_{C^0\times C^0}$ and bounds all three
moment responses by this norm. With $\pi_{T,h}$ the tangential pressure
response, the weak form of the linearized radial momentum equation is
\[
 r\pi_h'=-r\mu'(\sigma_h+\pi_h)-r(\rho+p_r)\xi'
                                      +2(\pi_{T,h}-\pi_h).
\]
To justify it, write $\psi_h=\upsilon(E,L)-E\xi$, first use smooth orbit
functions and smooth $\xi$, and take the moment with weight~$w$ of the
linearized stationary Vlasov equation. Uniform approximation on compact
orbit charts and bounded momentum support pass the identity to distributions.
Its right side is continuous for $r>0$. This is a linear moment calculation;
it does not assume differentiability of the nonlinear action map.

The radial equations first give $\|Th\|_{C^1\times C^1}\leqslant C\|h\|_{C^0\times C^0}$.
Differentiate the lapse response once and substitute the displayed momentum equation. The apparent central singularities are removed by
\[
 \frac{\nu^F(r)}{r^2}=4\pi e^{2\lambda(r)}
                         \int_0^1t^2\sigma_h(rt)\,dt.
\]
The central response is isotropic, so $\pi_{T,h}(0)=\pi_h(0)$, and
$(\xi^F)''(0)=4\pi[\sigma_h(0)/3+\pi_h(0)]$. All terms are continuous
and bounded by $\|\xi\|_{C^1}+\|\nu\|_{C^0}$, proving~\eqref{act:mixed-estimate}.
The embedding $C^2\times C^1\hookrightarrow C^1\times C^0$ on the fixed
radial interval is compact by the Arzel\`a--Ascoli theorem~\cite[Thm.~7.25]{RudinPMA}. This proves compactness of $T$ on the mixed
space, without compactness of the orbit projection itself.

It remains to show that the field obtained from a weak density kernel vector belongs to the mixed space. We use the equation twice.
For $g=\mathsf R\sigma$, $\sigma\in\ker\mathsf K$, set
$A_g(r)^2=\int |g|^2/q\,dv$. Cauchy--Schwarz in~$v$, bounded moments,
and the accumulated-mass formula give
\[
 |\lambda_{Cg}(r)|\leqslant Cr^{1/2}\|g\|_X,\quad
 \int_0^{R_b}\frac{|\lambda_{Cg}|}{r}\,dr\leqslant C\|g\|_X,
 \quad \int_0^{R_b}r|p_g|\,dr\leqslant C\|g\|_X.
\]
The lapse equation with its Schwarzschild boundary value therefore defines
a continuous field $h$, with $\nu(0)=0$. The static identity proved above
implies $h=Th$. The first field estimate upgrades it to $C^1\times C^1$,
and~\eqref{act:mixed-estimate} upgrades it to the mixed space. Conversely,
a homogeneous mixed field produces an accessible static response and hence
a density in $\ker\mathsf K$; zero density gives zero field. This proves
the kernel correspondence without assuming smoothness of a weak kernel
vector. The Fredholm alternative and bounded inverse theorem~\cite[Thm.~6.6 and Cor.~2.7]{BrezisFA} finish the proof.
\end{proof}

For the nonlinear local construction take a seed energy law $\Phi(z)=z_+^k a(z)$ with $k>1$, $a$ smooth and positive, and $ka(z)+za'(z)>0$ on the occupied arguments. Impose \textup{(A)}, a continuous zero extension of $q$, and the following orbit conditions. The regular centre has $\mu(r)=\mu(0)+\mu_2r^2+o(r^2)$ with $\mu_2>0$, and the corrected radial action $\mathcal I+\sqrt L/2$ has the regular central-corner representation of Proposition~\ref{act:central-chart}. On a compact neighbourhood extending beyond the occupied orbit domain, each $L>0$ has a single nondegenerate well. Circular orbits have positive potential curvature and other turning points are simple, with uniform nondegeneracy on compact sets away from the central corner. Choose $E_{\rm cap}>E_{0,*}$ and $R_b>R_*$ with $E_{\rm cap}< e^{\mu_*(R_b)}<1$, so all relevant outer turning points lie a positive distance inside $R_b$.

\subsection*{The action map at the moving matter boundary}
\addcontentsline{toc}{subsection}{The action map at the moving matter boundary}

Let $X_{\rm mix}$ denote the mixed space of fields with the centre and matching conditions above. Fix a compact phase-space set slightly larger than the positive reference support and strictly inside the prescribed neighbourhood of the occupied orbits, uniformly for nearby fields. All possibly occupied phase points remain in its interior relative to this neighbourhood. We first differentiate the action on this fixed set, then extend the resulting distribution by zero through its moving energy cutoff.

\begin{lemma}[Differentiating the action at a fixed phase point]
\label{act:detail-composition}
Under the stated hypotheses on the centre, turning points and neighbourhood of the occupied orbits, the map
$u\mapsto \mathcal I_u(E_u(r,v),L)$ is Fr\'echet $C^1$ from a neighbourhood in $X_{\rm mix}$ to continuous functions on the common phase set. Its derivative on $h=(\xi,\nu)$ is
\begin{equation}
 \mathcal I_{u,E}
 \left[(I-\mathcal O_u)(E_u\xi)
       +\mathcal O_u(e^{\mu_u}w^2\nu/\epsv)\right].
 \label{act:detail-derivative}
\end{equation}
For the seed class $k>1$ in this section the zero-extended $f_{u,\alpha}$ is jointly $C^1$ in $(u,\alpha)$ with values in $C^0$.
\end{lemma}

\begin{proof}
On a regular orbit $W>0$ between two simple roots. The endpoint terms in the action derivative vanish. Differentiating the integrand at fixed $(E,L)$ gives $e^\lambda(W\nu-E^2e^{-2\mu}\xi/W)/\pi$. Adding $\mathcal I_E E\xi(r)$ at the fixed phase point proves~\eqref{act:detail-derivative}. The substitution $r=r_-+(r_+-r_-)\sin^2\theta$ cancels the inverse-square-root factors and gives continuous dependence of the periods and of the averages at simple endpoints.

At a noncentral circular orbit set $V(r)=e^{2\mu(r)}(1+L/r^2)$, $E_c^2=V(r_c)$ with $V''(r_c)>0$. For $E\downarrow E_c$ the second divided difference gives
\[
 E^2-V(r)=(r-r_-)(r_+-r)\big[V''(r_c)/2+o(1)\big]
\]
uniformly for $r_-\leqslant r\leqslant r_+$. Changing to $t=(r-r_-)/(r_+-r_-)$ in \eqref{act:I} and using $\int_0^1[t(1-t)]^{-1/2}\,dt=\pi$ gives
$\mathcal I_{u,E}\to E_c e^{\lambda(r_c)-\mu(r_c)}\sqrt{2/V''(r_c)}$. The normalized orbit average of a continuous even function tends to its value at the circular phase point. At radial labels $L\downarrow0$ with energy bounded away from the central minimum, the only additional endpoint is the centre. On $[r_-,b]$, writing $r^2W^2=r^2(E^2e^{-2\mu}-1)-L$ gives a lower bound proportional to $r^2-r_-^2$ for small $b$. Thus the time spent on this segment is bounded by $C\int_{r_-}^b r(r^2-r_-^2)^{-1/2}\,dr\leqslant Cb$. First passing to the limit on the remaining interval and then sending $b$ to zero gives continuity at these radial orbits.

For the joint limit at the central resting orbit put $x=r^2$, $m_c(x)=\mu(\sqrt x)$, $\lambda_c(x)=\lambda(\sqrt x)$ and $H_E(x)=x(E^2e^{-2m_c(x)}-1)$. With $x_\pm=r_\pm^2$, the change of variables gives
\[
 \mathcal I_{u,E}
 =\frac{E}{2\pi}\int_{x_-}^{x_+}
       \frac{e^{\lambda_c(x)-2m_c(x)}}{\sqrt{H_E(x)-L}}\,dx .
\]
Here $m_c'=\mu'(r)/(2r)$ extends continuously to zero and
$x m_c''=(\mu''(r)-\mu'(r)/r)/4\to0$. Hence $H_E''\to-4\mu_2$ as $(x,E)$ tends to $(0,e^{\mu(0)})$. The assertions hold also along a sequence of neighbouring metrics converging in $X_{\rm mix}$ to the given field. Twice applying the mean value theorem, or comparing with the quadratic interpolant at the two roots, bounds
\[
 \frac{H_E(x)-L}{(x-x_-)(x_+-x)}
 \quad\hbox{between the minimum and maximum of }-H_E''/2
       \quad\hbox{on }[x_-,x_+] .
\]
After rescaling to $[0,1]$ the integrand is consequently bounded by $C[t(1-t)]^{-1/2}$. Dominated convergence gives
$\mathcal I_{u,E}\to(2 e^{\mu(0)}\sqrt{2\mu_2})^{-1}$. On these small orbits both the physical positions and momenta tend to zero, so their averages converge to evaluation at the resting point.

These arguments give weakly continuous averaging measures and continuous positive periods on the compact orbit domain. For the operator norm in~\eqref{act:detail-derivative}, take $h$ in the unit ball of $X_{\rm mix}$. The two classes $E_u\xi$ and $e^{\mu_u}w^2\nu/\epsv$ are uniformly bounded and equicontinuous there. At the centre the factor $\nu(0)=0$ removes the directional dependence of $w^2$. Indeed, let $\omega_n,\omega$ be the averaging probability measures on a convergent sequence of orbits and its limit, and let $\{f_i\}_{i=1}^m$ be a uniform $\varepsilon$-net for these test functions. Then
\[
 \sup_f\left|\int f\,d(\omega_n-\omega)\right|
 \leqslant 2\varepsilon+\max_{1\leqslant i\leqslant m}\left|\int f_i\,d(\omega_n-\omega)\right|.
\]
The maximum tends to zero by weak continuity, and $\varepsilon$ is arbitrary. Compactness of the phase set then gives operator-norm continuity of the proposed derivative along each converging field sequence.

At a fixed noncentral circular phase point, set $V_h(r)=e^{2(\mu+\xi)(r)}(1+L/r^2)$ for the displaced field $u+h$, and denote the old and new minimum radii by $r_c,r_h$. In a neighbourhood of $r_c$, $0<c\leqslant V_h''\leqslant C$ for $h$ small in the mixed norm. Since $V_0'(r_c)=V_h'(r_h)=0$,
\begin{align*}
 |r_h-r_c|&\leqslant c^{-1}|V_h'(r_c)-V_0'(r_c)|\leqslant C\|h\|_{C^1},\\
 0\leqslant V_h(r_c)-V_h(r_h)&\leqslant (C/2)|r_c-r_h|^2 .
\end{align*}
At the old phase point $w=0$ the new energy is $\sqrt{V_h(r_c)}$. The action at $\sqrt{V_h(r_h)}$ is zero and $\mathcal I_{u+h,E}$ is locally bounded. Integrating this derivative between the two positive energies gives
\[
 0\leqslant\mathcal I_{u+h}(\sqrt{V_h(r_c)},L)
 \leqslant C\frac{V_h(r_c)-V_h(r_h)}{\sqrt{V_h(r_c)}+\sqrt{V_h(r_h)}}\leqslant C'\|h\|_{C^1}^2 .
\]
Thus the derivative at the circular point is zero, as in~\eqref{act:detail-derivative}. The action of the central resting point is identically zero. For a regular radial orbit, differentiation at $L=0$ is justified by the central segment bound above. The action itself is continuous by the positive-part integral $(1/\pi)\int_0^{R_b}e^\lambda\sqrt{(E^2e^{-2\mu}-1-L/r^2)_+}\,dr$ and the single-well property. Write $A(u)(r,v)=\mathcal I_u(E_u(r,v),L)$ and let $D A(u)$ denote the derivative above. Integrating on the field segment gives
\[
 \|A(u+h)-A(u)-D A(u)h\|_\infty
 \leqslant\|h\|_{X_{\rm mix}}\sup_{0\leqslant t\leqslant1}
              \|D A(u+th)-D A(u)\|_{X_{\rm mix}\to C^0}.
\]
The supremum tends to zero by operator-norm continuity.

It remains to compose with the fixed reference distribution function. On the positive interior, inverse differentiation gives $E_{*,J}=1/\mathcal I_{*,E}$ and $\partial_j E_*(J,j^2)=-\partial_j\mathcal I_*(E,j^2)/\mathcal I_{*,E}$. The first label derivative in $j$ of the reference action has a continuous circular limit by the same time-average formula, and tends to $-1/2$ on radial orbits away from the corner as in Sect.~\ref{act:scaling}. In the corner solve the regular corrected-action equation $\mathcal I_*(E,j^2)+j/2=J+j/2$, whose energy derivative is bounded away from zero. Thus $\widehat F(J,j)$ has continuous one-sided first derivatives at the axes. At the outer energy cutoff both $\varphi_*$ and $\varphi_*'$ vanish since $k>1$. The zero extension of $\widehat F$ there is $C^1$, and ordinary composition with $(\mathcal I_u/\alpha,j/\alpha)$ proves the claim. The gap between the outer turning points and~$R_b$ leaves a common vacuum layer at $R_b$.
\end{proof}

\begin{lemma}[Reconstructing the metric from the moments in the mixed norm]
\label{act:detail-field}
For these trial distributions the update $(u,\alpha)\mapsto\mathscr S(u,\alpha)$ is $C^1$ with values in $X_{\rm mix}$ on a neighbourhood with a common horizon margin.
\end{lemma}

\begin{proof}
The three moments $\rho,p_r,p_T$ are continuous linear momentum integrals of the distribution on a common bounded box. Abbreviate $p=p_r$,
\[
 z(r)=4\pi\int_0^1 t^2\rho(rt)\,dt,\qquad D(r)=1-2r^2z(r).
\]
The reconstructed metric coefficients are
\[
 \lambda_F=-\tfrac{1}{2}\log D,\qquad
 \mu_F(r)=\tfrac{1}{2}\log D(R_b)-\int_r^{R_b}\frac{s(z+4\pi p)}{D}\,ds ,
\]
where the integrand is evaluated at $s$. Using $rz'=4\pi\rho-3z$ for $r>0$ gives
\[
 \lambda_F'=r(4\pi\rho-z)/D,\qquad \mu_F'=r(z+4\pi p)/D .
\]
To differentiate once more, use the weak radial momentum equation in the trial metric, $rp'=-r\mu'(\rho+p)+2(p_T-p)$. It holds because each trial distribution is constant along the characteristics of that metric. On a compact radial interval away from zero it follows by integrating the stationary Vlasov equation against the radial momentum, or first approximating continuous orbit functions by smooth ones and passing to the limit in their moments. The resulting formula is
\begin{align*}
 \mu_F''={}&D^{-1}\bigl[4\pi\rho-2z+4\pi p
                -4\pi r\mu'(\rho+p)+8\pi(p_T-p)\bigr]\\
 &{}+2r^2 D^{-2}(z+4\pi p)(4\pi\rho-z).
\end{align*}
The $\mu'$ in the first line belongs to the input metric. At zero, $z(0)=4\pi\rho(0)/3$ and the central distribution depends only on $|v|$, giving $p_T(0)=p(0)$. All expressions extend continuously there. Since $D$ is bounded away from zero, the displayed formulas are continuously differentiable compositions of the $C^0$ moments, the bounded radial integration for $z$, and the input field. This proves $C^1$ dependence of $\lambda_F$ through one radial derivative and of $\mu_F$ through two, with the required centre and exterior boundary conditions.
\end{proof}

Thus $\mathfrak F$ is $C^1$ in the same space where its linearization is Fredholm. If $\ker\mathsf K_*=\{0\}$, Proposition~\ref{act:mixed-fredholm} gives a bounded inverse for $D_u\mathfrak F(u_*,1)$. The implicit function theorem~\cite[Thm.~15.1 and Cor.~15.1]{DeimlingNFA} then produces a unique nearby $C^1$ equilibrium graph $\alpha\mapsto u_\alpha$ through $u_1=u_*$. Its vacuum layer matches a Schwarzschild exterior.

\begin{lemma}[From odd generators to the closed accessible space]
\label{act:odd-realization}
Suppose the full reduced radial periods of the fixed isotropic seed satisfy
$P(E,L)\leqslant P_{\max}<\infty$. For each even $g=q\psi\in H$ there is an odd
$\chi$ in the weak domain of the background transport operator such that
\begin{equation}
 T\chi=\mathcal V^*\psi,\qquad
 g=q(\mathcal V^*)^{-1}T\chi,\qquad
 \|\chi\|_Y\leqslant\frac{P_{\max}}{2\pi}\|\mathcal V^*\psi\|_Y.
 \label{act:odd-generator}
\end{equation}
Here~$T$ denotes transport along the geodesics of the background metric as in Chapter~\ref{ch:optimal-lift}. Proposition~\ref{act:mixed-fredholm} used the same letter for the field response. Smooth spherically symmetric odd
generators approximate $\chi$ in its transport graph norm. Consequently,
if the small-redshift generator estimate gives
$Q[g_\chi]\geqslant c_\kappa\|\chi\|_Y^2$ with $c_\kappa>0$, it excludes a
nonzero reduced kernel on the closed accessible space.
\end{lemma}
\begin{proof}
The orbit-average criterion gives $\mathcal O\mathcal V^*\psi=0$. On almost every
periodic reduced orbit let $\chi$ be the zero-mean time primitive of
$-\mathcal V^*\psi$. In forward physical time $\tau$ we have
$T=-\partial_\tau$, so $T\chi=\mathcal V^*\psi$. Reflection in $w$
makes $\chi$ odd. Rescaling Wirtinger's inequality~\cite[Thm.~258]{HLP1952}
to the orbit period gives the norm bound with constant $P(E,L)/(2\pi)$. Integrating in the invariant
measure $qe^\lambda dx\,dv$ proves~\eqref{act:odd-generator} and its weak
domain assertion.

Multiply the primitive by smooth invariant cutoffs supported in regular
occupied label sets away from $L=0$, the cutoff energy and the circular
boundary, and exhaust those labels. The exceptional limiting labels have
zero phase measure. The cutoffs commute with transport, so convergence
holds for both the primitive and its transport derivative. On each such
compact set, $q$ and $1/q$ are bounded and $r$ stays away from zero.
Local convolution and the first-order transport commutator estimate give
a smooth graph approximation; spherical averaging and the odd projection
preserve it. The generated phase perturbations converge in $X$ because
multiplication by $q:Y\to X$ is unitary and $(\mathcal V^*)^{-1}$ is bounded.

In physical variables the generator formula is
\[
 g_\chi=e^{-\lambda}\{\chi,f_*\}
                   -q e^\mu\frac{w^2}{\epsv}\lambda_{Cg_\chi}.
\]
The metric term is needed to identify this formula with the generator in
the coercivity theorem~\cite[Theorem~5.1]{HR2015}.
In that source the quadratic functional is $Q/2$, and its
nonnegative terms include $C_*\kappa^{k+3/2}\int q|\chi|^2dx\,dv$.
Since $\|\chi\|_Y^2=\int e^\lambda q|\chi|^2dx\,dv$, one may take
$c_\kappa=2C_*\kappa^{k+3/2}e^{-\|\lambda\|_\infty}>0$ for a fixed reference equilibrium with a pure power-law cutoff in the range of exponents and small redshifts covered by that theorem. The construction below instead uses the
support-independent estimate. No lower bound on $rw$ is used. Continuity of $Q$ passes
that theorem to the graph limit. If
$\sigma\in\ker\mathsf K$ and $g=\mathsf R\sigma$, then $Q[g]=0$;
the estimate forces $\chi=0$, hence $g=0$ and $\sigma=0$. It is not an
estimate replacing the generator norm by the density norm. The latter gap
is obtained separately from the positive identity-minus-compact structure.
\end{proof}

\begin{theorem}[A stable local action family]
\label{act:seed}
Let the reference star be a regular compact isotropic equilibrium with
$0<\kappa<1/12$ and cutoff law $\Phi(z)=z_+^k\psi(z)$, $k>1$, where
$\psi$ is smooth and positive and $k\psi+z\psi'>0$ on the sampled
interval. Reference equilibria with a pure power-law cutoff exist at every sufficiently small depth
for each $1<k<7/2$ by Proposition~\ref{mod:poly:prop:smallcompact-ms}.
Fix the distribution function of this star in the rescaled action variables. On an open interval about
$\alpha=1$ the equilibrium graph exists and is nonconstant. With
$c_\kappa=\gamma(\kappa)/2$ from Theorem~\ref{pol:uniform-sr-gap}, we have
\begin{alignat*}{2}
 Q_\alpha[g]&\geqslant c_\kappa\|g\|_{X_\alpha}^2
       &\qquad&\text{on the accessible space},\\
 (\mathsf K_\alpha\sigma,\sigma)_{Z_\alpha}
       &\geqslant c_\kappa\|\sigma\|_{Z_\alpha}^2
       &&\text{for }\sigma\in Z_{0,\alpha}.
\end{alignat*}
If $\kappa\leqslant1/14$, then $c_\kappa\geqslant 5/304$. Each member has zero reduced negative index and zero spherically symmetric exponentially growing modes. Along the graph, $N=\alpha^3N_{\rm ref}$ and $d\mathfrak M/d\alpha=\Xi>0$.
\end{theorem}
\begin{proof}
Put $n=k+3/2$. At the chosen seed the matter surface is transverse. Rescaling the momentum by $\sqrt y$ gives $a\asymp(R_*-r)^{n}$ and $d\asymp(R_*-r)^{n-1}$. The weak-field estimates give $2m/r\leqslant4\kappa<1/3$ and
$r\mu'\leqslant4\kappa/(1-4\kappa)<1/2$; the same bounds hold in vacuum
since $m/r$ decreases there. In particular, with $z=m/r$, $b_p=4\pi r^2p$, $c=4\pi r^2\rho$, $a_0=r\mu'$ and $D=1-2z$, the radial equations give
\[
 D\{2a_0(1-a_0)+ra_0'\}
       =(1+a_0)c+(1-4a_0)z+(4-3a_0)b_p>0 .
\]
To check the sign even when $4a_0>1$, use $c\geqslant3b_p$ and
$a_0=(z+b_p)/D$. The right side is at least
\[
 7b_p+(1-4a_0)z
 =\frac{z(1-6z)+(7-18z)b_p}{1-2z}>0 ,
\]
since $0<z\leqslant2\kappa<1/6$ at positive radius.
Consequently $r^2a_0/(1-a_0)$ increases strictly, so the potential $e^{2\mu}(1+L/r^2)$ has a unique nondegenerate well for each $L>0$. To verify that the bounds cover a buffer beyond the cutoff, choose
$R_*<R_{\rm cap}<R_b$ and $E_{\rm cap}=e^{\mu_*(R_{\rm cap})}$.
Every orbit with $E\leqslant E_{\rm cap}$ lies in $r\leqslant R_{\rm cap}$ and
$L\leqslant R_{\rm cap}^2(E_{\rm cap}^2e^{-2\mu_*(0)}-1)$. This is a compact
label domain. The simple-root chart, positive circular curvature and
central limit~\eqref{act:central-period} make $\mathcal I_E$ continuous
and strictly positive there, including its radial and circular limits.
Compactness gives positive lower and finite upper period bounds on the enlarged label domain up to~$E_{\rm cap}$. The strict margins persist in a small mixed-field neighbourhood of this fixed seed.

The isotropic seed has nonincreasing
density, $3p\leqslant\rho$ and $|v|^2\leqslant e^{2y}-1$ in matter. Thus
Theorem~\ref{pol:uniform-sr-gap} applies at the seed. Since the optimal
lift $\mathsf R_*\sigma$ is accessible and $C$ is a contraction with
$C\mathsf R_*\sigma=\sigma$, we obtain
\[
 (\mathsf K_*\sigma,\sigma)_{Z_*}=Q[\mathsf R_*\sigma]
 \geqslant \gamma(\kappa)\|\mathsf R_*\sigma\|_{X_*}^2
 \geqslant \gamma(\kappa)\|\sigma\|_{Z_*}^2\qquad(\sigma\in Z_{0,*}).
\]
This proves the gap needed for the implicit-function construction.

\emph{Location of the moving surface.}
Use the corrected action $\mathcal A_u(E,L)=\mathcal I_u(E,L)+\sqrt L/2$. At the boundary of the fixed reference distribution the matched reference energy equals $E_{0,*}$. Thus near $L=0$ the effective cutoff energy $e_\alpha(L)$ is determined by
\begin{equation}
 \mathcal A_\alpha(e_\alpha(L),L)
       =\alpha\mathcal A_*(E_{0,*},L/\alpha^2).
 \label{act:edge-label}
\end{equation}
Here the two terms proportional to~$\sqrt L$ cancel exactly. On this chart the first $L$ derivatives of the corrected actions are continuous, and $\mathcal A_{\alpha,E}$ has a common positive lower bound by Lemmas~\ref{act:detail-composition} and~\ref{act:label-bounds}. The implicit function theorem gives $e_\alpha\to E_{0,*}$ in $C^1$ on a small common interval of labels. In particular $e_\alpha'\to0$. Define $R_\alpha$ by $e^{\mu_\alpha(R_\alpha)}=e_\alpha(0)$. The seed has $\mu_*'(R_*)>0$, so this is a transverse surface with $R_\alpha\to R_*$.

Write $z=|v_T|^2$, $L=r^2z$, and put $H_\alpha=e_\alpha(r^2z)-e^{\mu_\alpha(r)}\sqrt{1+w^2+z}$. In a common neighbourhood of $(R_*,0,0)$ its derivatives in $w^2$ and $z$ are
\[
 -\frac{e^{\mu_\alpha(r)}}{2\epsv},\qquad
 r^2e_\alpha'(r^2z)-\frac{e^{\mu_\alpha(r)}}{2\epsv}.
\]
Both are bounded above by a negative constant. The same holds for $\partial_r H_\alpha(r,0,0)$. For $t=R_\alpha-r\geqslant0$ this gives
\begin{equation}
 ct-C|v|^2\leqslant H_\alpha(r,v)\leqslant Ct-c|v|^2 .
 \label{act:edge-ellipsoid}
\end{equation}
For $t\leqslant0$ the same derivative bounds give $H_\alpha(r,v)\leqslant c(t-|v|^2)$ locally. Outside this small neighbourhood in momentum space in the surface annulus, and throughout the common exterior away from that annulus, the signed seed cutoff is strictly negative on the chosen compact phase-space set. Its uniform convergence preserves these margins. Positive density at the centre persists, and the field equation with nonnegative pressure then gives $\mu_\alpha'(r)>0$ for $r>0$. For $r<R_\alpha$ the state $v=0$ lies below the radial cutoff $e_\alpha(0)$, hence an open ball of momenta is occupied. The matter therefore fills $[0,R_\alpha)$ and retains the exterior vacuum layer needed for matching.

\emph{The powers entering the density norm.}
Let $s_\alpha(E,L)=1-E_{\rm ref}/E_{0,*}$ with $E_{\rm ref}=E_*(\mathcal I_\alpha(E,L)/\alpha,L/\alpha^2)$, and write $S_\alpha(r,v)=s_\alpha(E_\alpha(r,v),L)$. The phase density is $\Phi(S_\alpha)$. Differentiating the energy matching at fixed $L$ yields
\begin{equation}
 -\partial_Es_\alpha=
 \frac{\mathcal I_{\alpha,E}(E,L)}{\alpha E_{0,*}\mathcal I_{*,E}(E_{\rm ref},L/\alpha^2)},
 \qquad
 q_\alpha=\Phi^\prime(S_\alpha)(-\partial_Es_\alpha).
 \label{act:edge-period}
\end{equation}
On the sampled interval $\Phi(s)\asymp s^k$ and
$\Phi'(s)\asymp s^{k-1}$ for $s>0$, with constants uniform for
nearby metrics. The period bounds place $-\partial_Es_\alpha$ between positive constants. Since $s_\alpha(e_\alpha(L),L)=0$, integrating in $E$ makes $S_\alpha$ comparable to $H_\alpha$ on the occupied side of the surface. By~\eqref{act:edge-ellipsoid}, all momenta in the support have $|v|\leqslant C\sqrt t$ and $S_\alpha\geqslant ct$ on a smaller ball of radius $c'\sqrt t$. In particular for $j=k-1,k$, the substitution $v=\sqrt t\,u$ and the two ball bounds give
\[
 (ct)^j\,|B_{c'\sqrt t}|
 \leqslant \int_{\{S_\alpha>0\}}S_\alpha^j\,dv
 \leqslant (Ct)^j\,|B_{C\sqrt t}|.
\]
Since $|B_{b\sqrt t}|=(4\pi/3)b^3t^{3/2}$ and $\epsv$ is comparable to one on these balls, the density and kinetic weight have respective powers $k+3/2$ and $k-1+3/2$. Radial pressure carries the additional factor $w^2/\epsv$, yielding
\begin{equation}
 a_\alpha=\rho_\alpha+p_{r,\alpha}\asymp t^{n},\qquad
 d_\alpha=\int q_\alpha\epsv^2\,dv\asymp t^{n-1},\qquad
 p_{r,\alpha}\asymp t^{n+1}.
 \label{act:edge-powers}
\end{equation}
For the last lower bound restrict the smaller ball to a fixed proportion where $w^2\geqslant c''t$. At fixed local momentum the derivative of the signed cutoff is $s_{\alpha,E}E_\alpha\mu_\alpha'+2r|v_T|^2s_{\alpha,L}$. The label derivatives are bounded in the surface chart. The derivative of $\Phi(S_\alpha)$ has zero trace on the cutoff, so differentiation on a common ball in momentum space gives $|a_\alpha'|\leqslant Ct^{k-1+3/2}=Ct^{n-1}$.

At the central corner the corrected-action estimate in Lemma~\ref{act:label-bounds}, applied to both matched actions in~\eqref{act:corrected-composition}, gives $|s_{\alpha,L}|\leqslant C/(E-e^{\mu_\alpha(0)})$. The denominator is bounded below by $c(r^2+|v|^2)$ there. Thus the term $2r|v_T|^2s_{\alpha,L}$ is $O(r)$, as is the term containing $\mu_\alpha'$. The moment derivatives extend through the centre and satisfy $|\mu_\alpha'|+|\lambda_\alpha'|+|a_\alpha'|\leqslant Cr$. The regular interior charts give continuous first derivatives of the moments, the field equations give $\lambda_\alpha\in C^2$, and~\eqref{act:edge-period} gives a continuous bounded zero extension of $q_\alpha$. All bounds above hold on a common interval about this fixed seed.

\emph{Transfer of the seed gap.}
Equations~\eqref{act:edge-powers} give the same endpoint weights as~\eqref{lift:eq:dr-center-estimate} and~\eqref{lift:eq:dr-edge-estimate}, with $n=k+3/2$. The constants in those Hardy estimates, in the bounded lift $\mathsf L_\alpha$, and in the Volterra inverse~\eqref{lift:volterra-inverse} can be chosen in common. In particular the multiplier estimate~\eqref{lift:gauge-gap} has a common positive lower bound on the respective gauge complements.

The kinetic and gravitational terms play different roles in the continuity argument. For the kinetic term we shall prove strong continuity of the optimal lifts and their adjoints after identifying the varying spaces. The gravitational term contains a compact radial integration. By Lemma~\ref{lift:lem:sandwich-continuity} this gives norm continuity of the normalized operator, which suffices to preserve the gap.

To compare the forms, use $x=r/R_\alpha$ and transport $\sigma$ to $R_\alpha^3\sigma(R_\alpha x)$. The mass hyperplane is then fixed in $L^2((0,1),4\pi x^2(1-x)^{1-n}dx)$. Its norms are uniformly equivalent by~\eqref{act:edge-powers}. Write $J_\alpha^\circ,G_\alpha^\circ$ for the representatives of the pulled-back kinetic and gravitational forms in this fixed inner product. In the phase box the support indicators converge almost everywhere. Indeed, the strict decrease of $s_\alpha$ in $E$ gives at most two cutoff points on each $w$ line at fixed $r>0,v_T$, and the exterior has the vacuum margin established above. On regular orbits the turning points and the time averages of continuous functions vary continuously after the change to a common integration interval used in Lemma~\ref{act:detail-composition}. 
Write $d\nu=4\pi x^2(1-x)^{1-n}dx$ and use a hat on a coefficient to
indicate evaluation at $r=R_\alpha x$. In the rescaled density coordinates
the physical inner product has weight $w_\alpha$ relative to $d\nu$.
The phase space $Y_\alpha$ is mapped isometrically to the occupied
subspace of $L^2(d\nu\,dv)$ by multiplication of the rescaled function by
$\sqrt{m_\alpha}$, where
\[
 w_\alpha=\frac{e^{\widehat\lambda_\alpha}(1-x)^{n-1}}{R_\alpha^3\widehat d_\alpha},\qquad
 m_\alpha=R_\alpha^3 e^{\widehat\lambda_\alpha}
                          (1-x)^{n-1}\widehat q_\alpha .
\]
The momentum support remains in a fixed ball. Extend phase operators by zero on
the unoccupied subspace and denote the transported orbit projection by
$P_\alpha$. At a fixed parameter $\alpha_0$ take a continuous test $h$
compactly supported in the occupied interior. There $m_\alpha$ is
bounded below on the support and $h/\sqrt{m_\alpha}$ converges uniformly.
The convergence of the orbit averages gives pointwise convergence of
$P_\alpha h$ almost everywhere, with
$|P_\alpha h|^2\leqslant C_h m_\alpha\leqslant C'_h(1-x)^{n-1}$.
Thus convergence holds in norm. On the complement of the occupied region
at $\alpha_0$, an input is bounded in projected norm by its norm restricted
to the new support, which tends to zero. Density and contractivity prove
strong continuity on the whole phase space.

In these coordinates write $E_\alpha^\circ,C_\alpha^\circ,V_\alpha^\circ$
for the maps $\mathsf e,\mathsf c,\mathcal W$ of
Chapter~\ref{ch:optimal-lift}. The first two have the formulas
\[
 E_\alpha^\circ z=b_\alpha z,\qquad
 b_\alpha=\frac{\sqrt{m_\alpha}\epsv}{R_\alpha^3\widehat d_\alpha},
 \qquad
 C_\alpha^\circ=w_\alpha^{-1}(E_\alpha^\circ)^* .
\]
Here adjoints use the fixed inner products. For almost every $x$,
$b_\alpha(x,\cdot)$ varies continuously in~$L^2(dv)$ by dominated
convergence. Its squared norm is $w_\alpha(x)$, bounded above and below
uniformly by~\eqref{act:edge-powers}. A second dominated convergence
argument, using Cauchy--Schwarz in~$v$ for the adjoint, gives strong
continuity of both maps and their adjoints. For the field map,
\[
 V_\alpha^\circ z
 =\frac{4\pi}{R_\alpha}\sqrt{m_\alpha}\,
    e^{\widehat\mu_\alpha+2\widehat\lambda_\alpha}
    \frac{w^2}{\epsv}\,\frac{F_z(x)}{x},\qquad
 F_z(x)=\int_0^x y^2z(y)\,dy .
\]
The multiplier following the primitive is strongly continuous and uniformly
bounded from $L^2(dx)$ to $L^2(d\nu\,dv)$ by the bound on $m_\alpha$.
The primitive is Hilbert--Schmidt by the kernel calculation in
Lemma~\ref{lift:lem:gravity-trace-class}. Finite-rank approximation therefore
gives norm continuity of $V_\alpha^\circ$ and its adjoint.

Let $\Pi_\alpha^{\rm g}$ project onto the gauge line
$t_\alpha=R_\alpha^3e^{\widehat\mu_\alpha}\widehat d_\alpha$ in the
$w_\alpha\,d\nu$ inner product. Both $t_\alpha$ and $w_\alpha t_\alpha$
vary continuously in $L^2(d\nu)$ by the same edge bounds, so this rank-one
projection is norm continuous. Put
\[
 B_\alpha=I-C_\alpha^\circ P_\alpha E_\alpha^\circ+\Pi_\alpha^{\rm g}.
\]
Equation~\eqref{lift:gauge-gap} and equivalence of the norms bound
$\|B_\alpha^{-1}\|$ uniformly. The identity
$B_\alpha^{-1}-B_{\alpha_0}^{-1}
=B_\alpha^{-1}(B_{\alpha_0}-B_\alpha)B_{\alpha_0}^{-1}$
gives strong continuity of the inverses. Applying the same identity with
$B_\alpha^*$ in place of $B_\alpha$ proves strong continuity of their adjoints. For a zero-mass input,~\eqref{lift:radial-rhs}
lies in the gauge complement. Thus~\eqref{lift:explicit-phase} gives the
isometric phase representative of the optimal lift as
\[
 L_\alpha^\circ
 =(I-P_\alpha)E_\alpha^\circ B_\alpha^{-1}
    (I+C_\alpha^\circ P_\alpha V_\alpha^\circ)-P_\alpha V_\alpha^\circ .
\]
Every factor and its adjoint is strongly continuous and locally uniformly
bounded. Hence $J_\alpha^\circ=(L_\alpha^\circ)^*L_\alpha^\circ$ is
strongly continuous on the fixed mass hyperplane, with
$cI\leqslant J_\alpha^\circ\leqslant CI$ by~\eqref{lift:explicit-kinetic}.
The gravitational form in~\eqref{lift:explicit-energy} uses the same
compact primitive and a uniformly continuous family of radial multipliers.
It follows that $G_\alpha^\circ$ is compact and norm continuous.
Lemma~\ref{lift:lem:sandwich-continuity} now shows that the normalized form
\begin{equation}
 \widetilde K_\alpha^\circ
     =I-(J_\alpha^\circ)^{-1/2}G_\alpha^\circ(J_\alpha^\circ)^{-1/2}
 \label{act:seed-gap-transfer}
\end{equation}
is norm continuous. The first inequality for the optimal lift at the
seed reads $K_1^\circ\geqslant\gamma(\kappa) J_1^\circ$. Thus $\widetilde K_1^\circ\geqslant\gamma(\kappa) I$.
Restrict the interval so that the change in the normalized operator has
norm less than $c_\kappa$. Undoing the congruence shows that the energy of each
optimal lift is at least $c_\kappa$ times its squared kinetic norm. The remainder
of an accessible even perturbation has zero density, is orthogonal to
the lift and contributes its entire squared norm. So does the odd part.
Contraction of $C$ gives the stated density estimate. The width of the interval may depend on the particular seed.

Finally, the complete flow preserves $q_\alpha$ and the proper phase measure. Cutoffs supported on compact sets of regular occupied $(E,L)$ commute with the transport and exhaust its domain in graph norm. Interior smoothing gives a core for the transport operator there as in Appendix~\ref{app:operators}. Write $T$ for the transport generator and $C_{\rm m}$ for the moment correction. Since $C_{\rm m}$ is bounded on the kinetic space, $D(T+C_{\rm m})=D(T)$ and the two graph norms are equivalent. The same core therefore works for the corrected generator. Almost every occupied reduced radial orbit is periodic, its invariant functions are even, and the common period bound controls the odd transport inverse. Together with the bounded lift and compact field term these verify the dynamical hypotheses of Proposition~\ref{act:anisotropic-count} below. Equation~\eqref{act:period-ratio} bounds $\tau_\alpha$, and the first action derivative bounds $(\partial_\alpha f_\alpha)/q_\alpha$ on the occupied region. Thus~\eqref{act:first} applies on the actual $C^1$ graph and gives the asserted mass derivative. The exact number law proves nonconstancy.
\end{proof}

\section{A transverse crossing and the Morse index jump}
\index{negative index!transverse crossing}

\label{act:cross}

At a turn, the scale~$\alpha$ ceases to distinguish the two sides of the curve. We therefore use a parameter~$s$ along the curve and regard $\alpha_s$ as an observable. Write $n_-(\mathsf K_s)$ for the maximal dimension of a subspace on which the reduced form is negative definite. To compare these forms as $s$ varies, use a fixed Hilbert space. For example, when $r=R_s x$ and $d_s(R_sx)=(1-x)^{n-1}\bar d_s(x)$ with common positive bounds for $\bar d_s$, the pullback $\mathfrak P_s\sigma=R_s^3\sigma(R_sx)$ fixes the mass integral. It identifies the zero-mass hyperplanes with the same subspace of $L^2((0,1),4\pi x^2(1-x)^{1-n}dx)$. In this space we represent each pulled-back form using the fixed inner product. The existence of an appropriate chart and its stated topology are hypotheses on the curve.

The physical hypotheses for interpreting the index can be stated at one background. In addition to condition \textup{(A)}, use the skew-adjoint realization of the complete characteristic flow with invariant positive $q$, a core for the transport operator, bounded moments and bounded radial integral factors for the response. Almost every occupied reduced radial orbit is periodic and there is no odd orbitwise transport zero mode. For the bounded odd inverse and positive spectral lower bounds assume a uniform period upper bound. Finally require the density surjectivity, bounded optimal lift and compact gravitational form of Chapter~\ref{ch:optimal-lift}. The proof below gives the anisotropic identification.

\Needspace{6\baselineskip}
\begin{proposition}[The anisotropic reduced index and growing modes]
\label{act:anisotropic-count}
Under these fixed-background hypotheses, let
$D_-=D(\Bop)\cap X_-$ and $H_+=H\cap X_+$. The closed pulsation form for perturbations odd in~$w$ has negative index $n_-(\mathsf K)$, which is exactly the total
algebraic multiplicity of growing radial modes. This index equality requires only
$\overline{\Bop D_-}=H_+$. With the period upper bound, the map
$\Bop:D_-\to H_+$ is onto with a bounded inverse, and the pulsation
kernel is isomorphic to $\ker\mathsf K$.
\end{proposition}
\begin{proof}
Let $j_h=\int wh\,dv$. For smooth odd $h$, integration by parts in momentum space
and $\int qw^2dv=e^{-\mu}(\rho+p_r)$ give the local flux and field identities
\begin{equation}
 C\Bop h=-r^{-2}(r^2e^{\mu-\lambda}j_h)',\qquad
 \lambda_{C\Bop h}=-4\pi re^{\mu+\lambda}j_h.
 \label{act:odd-flux}
\end{equation}
They extend to $D_-$ by approximation in the graph norm and boundedness of the moment maps. The mass
of $C\Bop h$ is zero, so its exterior metric perturbation is zero; no
exterior term has been discarded. Define the bounded nonnegative
self-adjoint odd response
\[
 R_{\rm dyn}h=4\pi q e^{3\mu}(1+2r\mu')w j_h.
\]
Substitution of~\eqref{act:odd-flux} in the gravitational energy gives
\[
 Q[\Bop h,\Bop k]=(\Bop h,\Bop k)_X-(R_{\rm dyn}h,k)_X.
\]
For example both gravitational expressions equal
$16\pi^2\int r^2e^{3\mu+\lambda}(1+2r\mu')j_hj_k\,dr$.
The square-norm form of the closed operator $\Bop$ plus this bounded
perturbation is closed and lower semibounded on $D_-$~\cite[Sect.~2.3]{TeschlQM2009}. Its associated
self-adjoint operator is
\[
 L_A=-\Bop^2-R_{\rm dyn},\qquad D(L_A)=D(\Bop^2)\cap X_-.
\]
For the corrected transport operator $\Bop$ we use $D(\Bop^2)=\{h\in D(\Bop):\Bop h\in D(\Bop)\}$.

Parity gives $\overline{\Bop D_-}=H_+$. The finite-basis approximation
in Theorem~\ref{lin:mode-count} applies verbatim to this closure. The optimal lift gives
\mbox{$n_-(L_A)=n_-(Q|_{H_+})=n_-(\mathsf K)<\infty$}.
The negative spectral subspace is finite dimensional.
 
With a period upper bound the odd orbitwise primitive used in
Lemma~\ref{act:odd-realization} also applies when $q=q(E,L)$; only
invariance of $q$ along the radial flow was used. The odd factor identity
is $U^{-1}\Bop U=(\mathcal V^*)^{-1}T$, with $U\chi=q\chi$.
Thus $\Bop:D_-\to H_+$ is surjective, and its inverse satisfies
$\|h\|_X\leqslant P_{\max}\|\mathcal V^*\|\|\Bop h\|_X/(2\pi)$.
The polarized optimal-lift splitting now gives the kernel bijection
$h\mapsto C\Bop h$: a vector in the kernel of the odd pulsation form satisfies
$\Bop h=\mathsf R\sigma$, $\mathsf K\sigma=0$, and conversely the bounded
odd inverse realizes every such density.

Finally the linearized parity equations are
\[
 \partial_t f_+=\Bop f_-,\qquad
 \partial_t f_-=(\Bop-D_{\rm grav})f_+,\qquad
 D_{\rm grav}g=qe^{2\mu-\lambda}w(2\mu'+1/r)\lambda_{Cg}.
\]
The feedback $D_{\rm grav}$ is compact. Under the kinetic
isometry its kernel is bounded by $C\mathbf1_{s<r}/r^2$ times
the two square roots of $q$ on a bounded phase box. Integrate their
squares in~$v$ using the moment bounds. The radial integral
is controlled by $\int_0^R r^{-2}\int_0^r s^2\,ds\,dr<\infty$.
The resolvent factorization of Theorem~\ref{lin:mode-count} therefore
gives isolated eigenvalues of finite algebraic multiplicity off the
imaginary axis. Equation~\eqref{act:odd-flux}
gives $D_{\rm grav}\Bop h=-R_{\rm dyn}h$.
Angular momentum remains invariant in a time-dependent spherical metric,
so no extra $\partial_L\varphi$ source appears in this linearization.
If $L_Ah=-\omega^2h$, $\omega>0$, then
$f_-=e^{\omega t}h$ and $f_+=e^{\omega t}\Bop h/\omega$ solve both
first-order equations, with their domains justified by $h\in D(\Bop^2)$.
Conversely a mode $e^{zt}$ with $\Re z>0$ has nonzero odd part satisfying
$L_Ah=-z^2h$. Self-adjointness makes $z$ real and positive. To
check algebraic multiplicity, suppose a generalized eigenvector $(a,k)$
maps to $(\Bop h/z,h)$ under the generator minus $z$. The first row
gives $\Bop k=za+\Bop h/z\in D(\Bop)$, so $k\in D(L_A)$.
Substituting $a$ in the second row gives
\[
 (-L_A-z^2)k=2zh.
\]
Testing against $h$ contradicts $z>0$. This proves the mode count.
The negative index is shared by the reduced and pulsation forms.
Growth rates are determined by the eigenvalues of $L_A$.
\end{proof}

By~\eqref{act:mean}, the orbit average of the normalized canonical variation $g_s/q_s+\mathcal W_s C_sg_s$ is $\dot\alpha_s\tau_s$. To remove this average, we seek $k_s$ such that \mbox{$k_s/q_s+\mathcal W_s C_sk_s=\tau_s$}. Suppressing the subscript~$s$, set $c_\tau(r)=\int q\epsv\tau\,dv$ and solve
\[
 F_k(r)=e^{-\mu(r)-\lambda(r)}
       \int_0^r e^{\mu(t)+\lambda(t)}t^2c_\tau(t)\,dt,\quad
 \sigma_k=c_\tau-(\rho+p_r)\lambda_{\sigma_k},
 \quad
 \lambda_{\sigma_k}=4\pi e^{2\lambda}F_k/r .
\]
These expressions give $F_k' =r^2\sigma_k$. Then $k=q(\tau-\mathcal W\sigma_k)$ has $Ck=\sigma_k$ by $\int qw^2dv=e^{-\mu}(\rho+p_r)$. Subtracting the transverse component of the tangent gives
\[
 z_s=g_s-\dot\alpha_s k_s\in H_s,\qquad
 \widehat\sigma_s=C_s z_s .
\]
Indeed $\mathcal O(z_s/q_s+\mathcal W_s C_s z_s)=0$ by~\eqref{act:mean}. Define $\beta(s)=\widehat Q_s[k_s,z_s]$. At $\dot\alpha_0=0$ we have $z_0=g_0$. In~\eqref{act:static-pair} its orbit function is $\upsilon=\mathcal O(E\xi-\mathcal W\sigma)$, equal to $\partial_s E_{u_s}(\mathcal I,L)|_{\mathcal I,L}$ there. Differentiating the action-integral expression for $\Xi$ at that point gives
\begin{equation}
 \dot\Xi_0=(\tau,\upsilon)_Y=\widehat Q_0[k_0,g_0]=\beta(0).
 \label{act:beta}
\end{equation}
At this point the derivatives of the labels $\alpha J,\alpha^2K$ and of the prefactor $\alpha^2$ all vanish. Only the variation of~$E_u(\mathcal I,L)$ at fixed~$(\mathcal I,L)$ remains.

The density of~$z_s$ gives an approximate kernel vector for the reduced form. There are two errors in using its energy to compute the crossing. First,~$z_s$ may differ from the optimal lift of its density. Second, the density may have a component outside the eigenspace near zero. The fibre decomposition makes the first error quadratic in the norm of the difference. Orthogonal spectral projection gives the same gain for the second. It will therefore suffice to bound both norms by~$C|\dot\alpha_s|$.

\begin{theorem}[A local turning-point criterion for the negative index]
\label{act:turning}
Suppose a curve of equilibria satisfying the preceding first-order identities has $\alpha\in C^1$ with $\dot\alpha$ differentiable at zero.
On a fixed density hyperplane with locally uniformly equivalent norms
let the representatives $K_s^\circ$ be bounded self-adjoint Fredholm
operators of finite negative index. Assume either norm continuity at zero
or a decomposition $K_s^\circ=J_s^\circ-G_s^\circ$ with
$cI\leqslant J_s^\circ\leqslant CI$ strongly continuous at zero and $G_s^\circ$
compact and norm continuous there. Write $\zeta_s=\mathfrak P_s\widehat\sigma_s$. Suppose
\[
 \dot\alpha_0=0,\qquad \zeta_s\longrightarrow\zeta_0\ne0,\qquad
 \ker K_0^\circ=\operatorname{span}\{\zeta_0\},\qquad
 \ddot\alpha_0\dot\Xi_0\ne0.
\]
Assume $\beta(s)\to\dot\Xi_0$, $\|k_s\|_{X_s}\leqslant C$, and the functionals
$\eta\mapsto\widehat Q_s[k_s,\mathsf R_s\mathfrak P_s^{-1}\eta]$ are uniformly bounded on the fixed space. Then the eigenvalue $\lambda(s)$ of $K_s^\circ$ with $\lambda(0)=0$ is simple for small $|s|$ and satisfies $\lambda'(0)=-\ddot\alpha_0\dot\Xi_0/\|\zeta_0\|^2$. For sufficiently small $\varepsilon>0$,
\begin{equation}
 n_-(\mathsf K_{\varepsilon})-n_-(\mathsf K_{-\varepsilon})
          =\operatorname{sgn}(\ddot\alpha_0\dot\Xi_0).
 \label{act:index}
\end{equation}
When the dynamical hypotheses above hold on the relevant backgrounds, this equals the change in the number of growing radial modes.
\end{theorem}

\begin{proof}
Put $w_s=z_s-\mathsf R_s\widehat\sigma_s\in H_s\cap\ker C_s$. Equation~\eqref{act:static-pair} gives $\widehat Q_s[g_s,h]=0$ on $H_s$. Testing this identity against $w_s$, using optimal-lift orthogonality and $C_sw_s=0$, yields $\|w_s\|_{X_s}^2=-\dot\alpha_s(k_s,w_s)_{X_s}$. For $h_\eta=\mathsf R_s\mathfrak P_s^{-1}\eta$, lift orthogonality gives $\widehat Q_s[w_s,h_\eta]=0$. Testing $g_s=z_s+\dot\alpha_s k_s$ against $h_\eta$ and $z_s$ respectively gives
\begin{align*}
 (K_s^\circ\zeta_s,\eta)&=-\dot\alpha_s\widehat Q_s[k_s,h_\eta],\\
 (K_s^\circ\zeta_s,\zeta_s)+\|w_s\|_{X_s}^2
 &=\widehat Q_s[z_s,z_s]=-\dot\alpha_s\widehat Q_s[k_s,z_s].
\end{align*}
Taking the supremum over unit $\eta$ in the first identity and using the assumed uniform bounds gives
\begin{align}
  \|K_s^\circ\zeta_s\|&=O(|\dot\alpha_s|),\nonumber\\
 (K_s^\circ\zeta_s,\zeta_s)
       &=-\dot\alpha_s\beta(s)-\|w_s\|_{X_s}^2,\qquad
 \|w_s\|_{X_s}\leqslant C|\dot\alpha_s|.
 \label{act:residual}
\end{align}
Choose a radius~$d>0$ so small that zero is the only spectral point of~$K_0^\circ$ in~$[-2d,2d]$. We use the circle~$|z|=d$ to follow this eigenvalue and a rectangle with right edge on~$\Re z=-d$ to count the remaining negative eigenvalues. Take the left edge beyond the common lower spectral bound. Both spectral projections converge in norm as~$s\to0$. For a norm-continuous family this follows from the resolvent identity~\cite[Chap.~IV, Thm.~3.16]{KatoPT}. In the second case keep both contours
in $\Re z<c/2$ by choosing $d<c/2$. Write $R_s=(J_s^\circ-zI)^{-1}$. Then
\[
 (K_s^\circ-zI)^{-1}
 =R_s+(I-R_sG_s^\circ)^{-1}R_sG_s^\circ R_s .
\]
The resolvent identity gives strong convergence of $R_s$ and its adjoint,
uniformly on the contours by a finite net. Finite-rank approximation of
$G_0^\circ$ now gives norm convergence of both compact products
$R_sG_s^\circ$ and $R_sG_s^\circ R_s$. Invertibility of $I-R_0G_0^\circ$
therefore persists uniformly on the contours. The integral of $R_s$
vanishes, so the second term alone gives norm convergence of the
projections.

The projections retain their ranks. The rectangle accounts for $n_-(\mathsf K_0)$ eigenvalues, and the projection~$\Pi_s$ for the circle has rank one. On its orthogonal complement the spectrum stays at distance at least~$d$ from zero. Thus, with $r_s=(I-\Pi_s)\zeta_s$, equation~\eqref{act:residual} gives
\begin{equation*}
 d\|r_s\|\leqslant\|K_s^\circ r_s\|\leqslant\|K_s^\circ\zeta_s\|=O(|\dot\alpha_s|)\,.
\end{equation*}
Since the two spectral subspaces are orthogonal and invariant, there is no mixed term. We obtain
\begin{align*}
 \lambda(s)\|\Pi_s\zeta_s\|^2
 &= (K_s^\circ\zeta_s,\zeta_s)-(K_s^\circ r_s,r_s)\\
 &=-\dot\alpha_s\beta(s)+O(|\dot\alpha_s|^2)\,.
\end{align*}
Now $\dot\alpha_s=s\ddot\alpha_0+o(|s|)$ and $\Pi_s\zeta_s\to\zeta_0\ne0$. Division by~$s$ gives the asserted derivative. If $\ddot\alpha_0\dot\Xi_0>0$, the eigenvalue becomes negative as~$s$ increases through zero and the index increases by one. The opposite sign reverses the crossing, proving~\eqref{act:index}.
\end{proof}

Even when $\alpha$ is only $C^1$, retain the kernel, continuity and
uniform bounds above and suppose $\dot\alpha_0=0$ and
$\beta(s)\to\beta(0)\ne0$. The last estimate, including at each zero
of $\dot\alpha_s$, gives the sign law
\begin{equation}
 n_-(\mathsf K_s)=n_-(\mathsf K_0)+
             {\bf1}_{\{\dot\alpha_s\beta(0)>0\}} .
 \label{act:C1sign}
\end{equation}
It requires no derivative of the optimal lift.

\section{Detecting a fold on a continued branch}
\index{fold!certification conditions}

\label{act:cert}

The graph of Theorem~\ref{act:seed} is parametrized by $\alpha$ and has $\mathfrak M'(\alpha)>0$. A fold of its continuation would therefore require another parameter. On the physical mixed field space choose a continuous linear functional $\ell$ and solve
\[
 \mathfrak F(u,\alpha)=0,\qquad \ell(u-u_{\rm ref})=s .
\]
At an exact solution write $A=D_u\mathfrak F$, $f_\alpha=\partial_\alpha\mathfrak F$. A bounded inverse of the bordered derivative gives the tangent from
\begin{equation}
 \begin{pmatrix} A& f_\alpha\\ \ell&0\end{pmatrix}
 \binom{\dot u}{\dot\alpha}=\binom0{1}.
 \label{act:border}
\end{equation}
The implicit function theorem then gives a local curve of equilibria. At $\dot\alpha=0$ its nonzero tangent $v=\dot u$ satisfies $Av=0$ and $\ell v=1$. Any second vector in~$\ker A$ independent of $v$ could be adjusted into $\ker\ell$, contradicting bordered invertibility. Since $A$ has Fredholm index zero its cokernel is one-dimensional, and $f_\alpha$ is transverse to its range.

For this problem the normalization of the cokernel affects the reported sign. Write $v=(\xi_v,\nu_v)$, and denote by $\sigma_v,\pi_v$ the density and radial pressure of the associated phase tangent. With $a=\rho+p_r$ the normalization compatible with~\eqref{act:beta} is
\begin{equation}
 \eta_v(h_\mu,h_\lambda)=4\pi\int_0^{R_b}r^2e^{\mu+\lambda}
 \left[h_\mu(\sigma_v+a\nu_v)-h_\lambda(\pi_v+a\xi_v)\right]dr .
 \label{act:cokernel-functional}
\end{equation}
We verify the sign for an arbitrary trial variation $(h,t)$ of field and
scale. Write $h=(\xi,\nu)$, $B=e^\mu w^2/\epsv$, and let
$h_g=(\xi_g,\nu_g)$ be the field reconstructed from the matter response
$g=q\psi$. The action derivative at a fixed phase point gives
\[
 \psi=\mathcal O(E\xi-B\nu)-E\xi+t\tau,\qquad
 \mathfrak r=Ah+t f_\alpha=h-h_g .
\]
For the null direction $v$, set
$\psi_v=g_v/q$ and $\upsilon_v=\psi_v+E\xi_v=\mathcal O(E\xi_v-B\nu_v)$.
For any even perturbation $z$ put $D(z)=z/q+\mathcal W Cz$.
The integration of the lapse equation leading to~\eqref{act:static-pair}
used only the pressure identity
$p_g=p_{q(\psi+E\xi_g)}-a\xi_g$. Before imposing orbit invariance it gives
\[
 \widehat Q[g,z]=(\psi+E\xi_g,D(z))_Y .
\]
Now $\mathcal O D(g_v)=0$ by accessibility,
$\psi+E\xi_g=\mathcal O(E\xi-B\nu)+t\tau-E \mathfrak r_\mu$, and
$\mathcal O D(g)=t\tau-\mathcal O(B\mathfrak r_\lambda)$.
Evaluating the two orders of the pairing yields
\begin{align*}
 \widehat Q[g,g_v]&=-(E \mathfrak r_\mu,D(g_v))_Y,\\
 \widehat Q[g_v,g]&=t(\upsilon_v,\tau)_Y-(\upsilon_v,B\mathfrak r_\lambda)_Y .
\end{align*}
The density of $qD(g_v)$ is $\sigma_v+a\nu_v$, and the radial pressure
of $q\upsilon_v$ is $\pi_v+a\xi_v$. Thus symmetry and
\eqref{act:cokernel-functional} give $\eta_v(\mathfrak r)=-t(\upsilon_v,\tau)_Y$.
Differentiating~$E_u(\mathcal I,L)$ at fixed~$(\mathcal I,L)$ as
in~\eqref{act:beta} identifies the last pairing with $D_u\Xi[v]$.
Taking $t=0$ and then $(h,t)=(0,1)$ proves
\begin{equation}
 \eta_v A=0,\qquad \eta_v(f_\alpha)=-D_u\Xi[v].
 \label{act:cokernel-sign}
\end{equation}
The coefficients of the radial integral are integrable, so $\eta_v$ is
continuous. If it vanished, testing with compactly supported lapse
variations would give $\mathcal M\sigma_v=\sigma_v+a\lambda_{\sigma_v}=0$.
The inverse~\eqref{lift:volterra-inverse} would force $\sigma_v=0$,
contrary to Proposition~\ref{act:mixed-fredholm}. Since the range of $A$
has codimension one, it equals $\ker\eta_v$.

At a stationary scale where the curve and the field equation admit the following second derivatives, put $a_v=\eta_v(f_\alpha)$ and $b_v=\eta_v(D_{uu}^2\mathfrak F[v,v])$. At $\dot\alpha=0$ the twice differentiated field equation is
$A\ddot u+f_\alpha\ddot\alpha+D_{uu}^2\mathfrak F[v,v]=0$. Applying $\eta_v$ gives $a_v\ddot\alpha+b_v=0$. Since $f_\alpha$ is
transverse to $\operatorname{Ran}A=\ker\eta_v$, we have $a_v\ne0$.
Together with~\eqref{act:cokernel-sign} this yields
\[
 \ddot\alpha=-b_v/a_v,\qquad \dot\Xi=-a_v,\qquad
 \ddot\alpha\dot\Xi=b_v\,.
\]
Under the remaining hypotheses of Theorem~\ref{act:turning},
$b_v\ne0$ therefore gives a quadratic fold. As $s$ increases through
zero, the negative index changes by $\operatorname{sgn} b_v$. Under the dynamical hypotheses of that
theorem the same change holds for the number of growing radial modes.
A mass maximum alone does not determine the sign of $\dot\Xi$.

On a compact interval of the continued branch, a first-order test suffices under the following hypotheses. Assume that~\eqref{act:border} has a bounded inverse and the static kernel correspondence holds at every point of the interval. Assume also that the hypotheses of~\eqref{act:C1sign} on the kinetic normalization, the compact gravitational term and the comparison perturbation hold on the interval as required at its critical points. If the critical set is nonempty and $\sigma_b\beta(s)>0$ at every critical point for one sign $\sigma_b$, then
\[
 n_-(\mathsf K_s)=m+{\bf1}_{\{\sigma_b\dot\alpha_s>0\}},\qquad
 \dim\ker\mathsf K_s={\bf1}_{\{\dot\alpha_s=0\}}
\]
for a single integer $m\geqslant0$. Bordered invertibility and kernel correspondence give the nullity formula. Away from the critical set the normalized operator remains invertible locally. At critical points~\eqref{act:C1sign} gives the same local constancy for the index minus the indicator. Connectedness makes the integer constant throughout the interval. Opposite signs of the endpoint slopes therefore imply different indices at the two endpoints under these hypotheses even if individual stationary points have not been isolated.

\begin{proposition}[A sufficient condition for continuation on a compact interval]
\label{act:window-certificate}
Write $x=(u,\alpha)$ and
$\mathfrak H_s(x)=(\mathfrak F(u,\alpha),\ell(u-u_{\rm ref})-s)$
on the physical mixed space times $\mathbb R$. Suppose
$\mathfrak H$ is $C^1$ on an open set containing a continuous tube
$\|x-\bar x_s\|\leqslant r$ for $s$ in a compact interval. For each $s$ let $R_s$ be a
bounded linear bijection from the residual space to the space of fields and scale.
If there are constants~$Y,Z$ such that throughout the tube
\begin{equation}
 \|R_s\mathfrak H_s(\bar x_s)\|\leqslant Y,\qquad
 \|I-R_sD_x\mathfrak H_s(x)\|\leqslant Z<1,
 \qquad Y+Zr<r,
 \label{act:radii-certificate}
\end{equation}
then each closed ball contains exactly one solution. These solutions form a $C^1$ curve. Along it the continuous bordered
inverse obeys
\[
 \|(D_x\mathfrak H_s)^{-1}\|\leqslant\frac{\|R_s\|}{1-Z}.
\]
\end{proposition}
\begin{proof}
The map $x\mapsto x-R_s\mathfrak H_s(x)$ contracts each closed ball
with Lipschitz constant $Z$, and its image lies strictly inside by the
last inequality. The contraction theorem~\cite[Sect.~7.1]{DeimlingNFA} gives a unique fixed point.
Since $R_s$ is injective, that fixed point solves the actual equations.
The Neumann series for $R_sD_x\mathfrak H_s$ and bijectivity of $R_s$
give the asserted inverse and its bound. The solution lies strictly
inside the ball, so the implicit function theorem gives a local $C^1$
curve which stays inside the neighbouring balls by continuity of their
centres. Uniqueness in each ball identifies this curve with the selected
solutions. These local curves therefore agree on overlaps. The bordered
inverse varies continuously along the curve by continuity of $D_x\mathfrak H_s$
and of inversion on the set of isomorphisms.
\end{proof}

The second bound in~\eqref{act:radii-certificate} is an operator norm bound on the full product of the mixed field space and~$\mathbb R$. A finite-dimensional calculation must therefore be supplemented by estimates on the complementary subspace and on the coupling between the two subspaces.
A stationary scale identifies a kernel under the hypotheses above,
whereas the direction of the index change depends on the pairing
in the turning-point law.

\paragraph{The choice of reference star.}
Theorem~\ref{act:seed} gives a common lower bound for the form, but
no common width for the interval of action scales. The distribution $\mathscr F$
is part of the data of that family.

In Chapter~\ref{ch:critical} the reference star itself is critical.
Its distribution in action variables defines a family on which the number of growing radial modes changes by one at a local mass maximum. The two constructions start from different stars. The local result neither identifies the two families nor locates the first loss of stability on a continuation from the weak-field regime.

\section{Varying the speed of light at fixed profile in rescaled actions}\label{speed:action}
\index{action-based distribution function!physical scale}
\index{speed of light!first law}
Return to the physical variables of Sect.~\ref{speed:scaling}. Use $M$ for the ADM mass $\mathfrak M$ and $\gamma=c^{-2}$. On a regular bound orbit in a specified radial well set
\[
 \mathcal I=\frac{1}{\pi}\int_{r_-}^{r_+}e^\lambda
      \sqrt{\frac{E^2e^{-2\mu}-1}{\gamma}-\frac{L}{r^2}}\,\dd r,\qquad
 f=\mathscr F(\mathcal I/\alpha,L/\alpha^2).
\]
To compute $N$, assume that almost every label $(J,K)$ with $\mathscr F(J,K)>0$ determines a unique orbit of the reduced radial motion. We count orbits in distinct wells separately. Assume also that almost every occupied point lies on a regular bound orbit. In canonical momentum $P=e^\lambda w$, the proper phase measure after angular integration is $4\pi^2\dd r\,\dd P\,\dd L$. The enclosed area at fixed $L$ is $2\pi\mathcal I$, so the number formula~\eqref{act:number} holds at every $c$ with the same $N_{\rm ref}$.

\begin{proposition}[First variation of the mass when the speed of light varies]\label{speed:first}
Along a $C^1$ curve with~$\mathscr F$ fixed in the rescaled action variables, assume the differentiation and integration hypotheses of Theorem~\ref{act:first-law-thm} and the binding identity~\eqref{act:binding} after transformation to units with~$c=1$. In particular the well topology persists and the boundary flux in the action integration by parts vanishes. Put
\[
 \mathcal P_c=\gamma\int e^{\mu+\lambda}(p_r+2p_T)\,\dd x .
\]
Then
\begin{align*}
 \dd M&=(3M-2\mathcal P_c)\,\dd\log\alpha+
                \mathcal P_c\,\dd\log c,\\
 \dd b&=\frac{\mathcal P_c}{N}\big(2\,\dd\log\alpha-\dd\log c\big).
\end{align*}
\end{proposition}
\begin{proof}
At each point apply Proposition~\ref{speed:finite} with $h=1/c$ and $\ell=\sqrt c$. Phase density keeps its value. The three quantities $\alpha,M,\mathcal P_c$ become $\alpha/\sqrt c,c^{-3/2}M,c^{-3/2}\mathcal P_c$. Substitution into the identity for~$c=1$ gives
\[
 \dd(c^{-3/2}M)
  =c^{-3/2}(3M-2\mathcal P_c)\,\dd\log(\alpha/\sqrt c).
\]
Expanding proves the mass formula. Since $\dd N=3N\,\dd\log\alpha$, the formula for $b$ follows.
\end{proof}

At fixed $\alpha$ the number is constant and $\dd M/\dd c=\mathcal P_c/c>0$ wherever $c$ is a coordinate on a nontrivial curve. Conversely, a family with scale~$A(s)$ in units with~$c=1$ can be represented at a fixed physical scale $\alpha$ by setting $c(s)=(\alpha/A(s))^2$. At a stationary point where $A$ is twice differentiable, $c''=-2c A''/A$ and $M''=(\mathcal P_c/c)c''$ for this new curve. Thus a nondegenerate local maximum of the action scale~$A$
gives a nondegenerate local minimum of the physical mass on the
rescaled curve. More generally, if $A$ increases strictly to the
stationary point and decreases strictly after it, then $c$ decreases
and then increases strictly. Since $M'=(\mathcal P_c/c)c'$ with
$\mathcal P_c/c>0$, integration on each side gives a strict local
minimum of $M$ also in this case.

\begin{theorem}[Number at bounded actions]\label{speed:bound}
\index{particle number!bounded actions}
For any nonnegative regular spherical steady state with compact phase support and almost all occupied points on bound orbits of the reduced radial motion, the particle number $N_D$ in $\mathcal I+\sqrt L/2\leqslant D$ satisfies
\begin{equation}\label{speed:nbound}
 N_D\leqslant \frac{3\pi}{\sqrt8}\,cD \qquad (D>0).
\end{equation}
The action uses the well of each point. Labels need not be unique here.
\end{theorem}

\begin{proof}
Write $v_0=|v|>0$, $j=\sqrt L$ and $x_0=rv_0$. Since $\mu$ increases weakly, the segment from $j/v_0$ to $r$ lies in the closure of the same allowed radial interval. The squared radial momentum there is at least $v_0^2-j^2/s^2$. Consequently
\[
 \pi\mathcal I\geqslant\sqrt{x_0^2-j^2}-j\arccos(j/x_0)
              \geqslant x_0-\pi j/2 .
\]
For the last inequality, the middle expression minus $x_0$ decreases to $-\pi j/2$. Hence $r|v|\leqslant\pi D$ for the selected particles.

Let a subscript $D$ denote moments of the distribution restricted to those particles, keeping the metric of the full star. Put $p_D=p_{r,D}+2p_{T,D}$. For $k=3,5$ the radial moment identities are
\begin{equation}\label{speed:virial}
 \int r^k\mu'(\rho_D+\gamma p_{r,D})\,\dd r
   =\gamma\int r^{k-1}\big((k-2)p_{r,D}+2p_{T,D}\big)\,\dd r .
\end{equation}
Indeed the static transport field
\[
 e^\mu\left[\frac{w}{\epsilon_c}\partial_r+
     \left(\frac{L}{r^3\epsilon_c}-\frac{\mu'\epsilon_c}{\gamma}\right)
        \partial_w\right]
\]
is divergence free in $\dd r\,\dd w\,\dd L$ and the indicator of the selected orbits is invariant. Test with $e^{-\mu}r^{k-2}w$ and use $\dd v=\pi r^{-2}\dd w\,\dd L$. One may first restrict to complete orbits with $1/n\leqslant r\leqslant n$ and $|v|\leqslant n$ and cut off the test outside a larger compact set. Compact support and regularity at the centre allow passage to the limit since $L=0$ is null. No flux at the action cutoff occurs.

Suppose $M_D=m_D(\infty)>0$ and put $X=\gamma\int p_D\,\dd x/M_D<1$. The first identity gives $\int r\mu'\,\dd m_D\leqslant X M_D$. Using $e^{2\lambda}\leqslant1+2r\mu'$ and $\int f_D/\epsilon_c\,\dd v=\rho_D-\gamma p_D$, Cauchy--Schwarz gives
\begin{equation}\label{speed:masscompare}
 N_D^2\leqslant(1+2X)(1-X)M_D^2\leqslant\tfrac{9}{8} M_D^2 .
\end{equation}
Since $r e^{2\lambda}=r^2/(r-2\gamma m)\geqslant8\gamma m_D$, the second identity implies
\begin{align*}
 \frac{8\gamma^2}{3}M_D^3
 &\leqslant \int r^3\mu'\,\dd m_D
 \leqslant\gamma\int r^2(3p_{r,D}+2p_{T,D})\,\dd x\\
 &\leqslant3\gamma\pi^2D^2(1-X)M_D .
\end{align*}
Combine this with the first inequality in~\eqref{speed:masscompare} and $(1+2X)(1-X)^2\leqslant1$ to obtain~\eqref{speed:nbound}.
\end{proof}

For fixed $N>0$ the fraction of particles in any bounded action region must therefore tend to zero along a sequence with $c\downarrow0$. Assuming again that almost every occupied action label corresponds to exactly one orbit of the reduced radial motion, choose $d>0$ large enough that
\[
 N_{\rm ref}(d)=8\pi^3\int_{J+\sqrt K/2\leqslant d}\mathscr F(J,K)\,\dd J\,\dd K>0.
\]
Taking $D=\alpha d$ gives $\alpha^2 N_{\rm ref}(d)\leqslant3\pi c d/\sqrt8$. At a fixed nonzero profile and fixed positive scale this rules out arbitrarily small $c$. At the opposite end, in Sect.~\ref{speed:limit} we prove subsequential convergence to a Vlasov--Poisson steady state under explicit existence and occupation hypotheses. Neither comparison is needed to construct the local turn in Chapter~\ref{ch:critical}. We now set $c=1$ again.

\addtocontents{toc}{\protect\newpage}
\chapter[Two Equilibrium Sequences through One Critical Star]{Two Equilibrium Sequences\\through One Critical Star}
\label{ch:critical}
\index{mass!turning point}\index{polytropic models!fixed-$a$ sequence}
\index{action-based distribution function!critical star}
\begingroup
\setlength{\emergencystretch}{1.6em}
\allowdisplaybreaks[2]
\renewcommand{\arraystretch}{1.1}
\newcommand{\OO}{\mathcal O}
\newcommand{\BB}{\Bop}
\newcommand{\LL}{\mathcal L}
\newcommand{\FF}{\mathfrak F}
\newcommand{\br}[2]{\{#1,#2\}}
\newcommand{\sg}{\operatorname{sgn}}
\newcommand{\Fref}{\mathscr F}
\newcommand{\sA}{s_A}
\newcommand{\kk}{[0.35499618,0.35499621]}

The number of growing radial modes is a property of an individual star. To speak of the slope of its mass curve we must also specify a sequence through that star. We construct two such sequences. Along the fixed-$a$ sequence the mass and the fractional binding energy both decrease as the mode count changes. Along a second sequence, obtained by rescaling the actions, both observables attain strict local maxima at the very same star. The two branches near this maximum contain pairs of stars at the same scale with the same distribution function in physical action variables and different masses. Only the heavier star has a growing radial mode.

\section{What changes when the distribution in rescaled actions is fixed?}
We use $G=c=m_0=1$, the normalization $\mu(\infty)=0$, and
$u=(\mu,\lambda)$ as in Chapter~\ref{ch:actions}. We count the eigenvalues of the radial linearization in the open right half-plane with algebraic multiplicity and denote their number by $n_{\rm grow}$.
In Sect.~\ref{actnew:sec:kin}, we specify the weighted space and the operator domain.
Consider the isotropic sequence
\begin{equation}
 f_\kappa=(1-E/E_0)_+^{5/4},\qquad
 \kappa=\log E_0-\mu(0),\qquad I=\kk .
 \label{actnew:ordlaw}
\end{equation}
Write $I=[\kappa_-,\kappa_+]$. This is the fixed-$a$ sequence of Chapter~\ref{mod:polytropes} with $A_0=a=1$. The cutoff $E_0$ depends on the star through the normalization at infinity. We have~$\kappa=\log(1+z_{\rm surf})$, where~$z_{\rm surf}$ is the redshift from the centre to the surface.

\begin{theorem}[The fixed-$a$ sequence]\label{act:ordinary-counter}
On the interval $I$ of~\eqref{actnew:ordlaw},
\begin{alignat*}{2}
 &{-1.479448}<(\log M_{a=1})'<-1.479446,\qquad
 &&{-0.003787}<b_{a=1}'<-0.003785,\\
 &n_{\rm grow}(\kappa_-)=0,\qquad &&n_{\rm grow}(\kappa_+)=1 .
\end{alignat*}
The subscript $a=1$ identifies the sequence~\eqref{actnew:ordlaw}. Primes denote differentiation with respect to $\kappa$ along this sequence.
There is a $\kappa_\star\in(\kappa_-,\kappa_+)$ such that $n_{\rm grow}=0$ on $[\kappa_-,\kappa_\star]$ and $n_{\rm grow}=1$ at points arbitrarily close to $\kappa_\star$ from the right.
\end{theorem}

On the fixed-$a$ sequence the first maximum of the binding fraction precedes~$I$. Its derivative is positive at small depth, negative on~$I$ and analytic throughout the interval of central depths giving compactly supported equilibria. For this exponent the interval contains every positive depth. We select the infimum of the depths in~$I$ admitting a growing mode. There may be other transitions in~$I$ or an earlier unstable interval between the Newtonian end and~$\kappa_-$. To obtain a mass extremum at the selected star, we use the action $\mathcal I_u$ of~\eqref{act:I} to construct a second family as in~\eqref{act:family}.

\begin{theorem}[A local mass maximum]\label{act:realized}
There is a choice of $\kappa_\star$ in Theorem~\ref{act:ordinary-counter}
with the following property. Let $E_\star(J,K)$ denote the energy of
the selected star as a function of radial action and squared angular
momentum, and let $E_{0,\star}$ be its cutoff. Put $\Fref(J,K)=(1-E_\star(J,K)/E_{0,\star})_+^{5/4}$. A local family of compactly supported spherical steady states through this star has the form
\begin{equation}
 f_\zeta=\Fref\left(\frac{\mathcal I_{u_\zeta}(E_\zeta,L)}{\alpha_\zeta},
                         \frac{L}{\alpha_\zeta^2}\right),\qquad
 \zeta=\mu_\star(0)-\mu_\zeta(0),\qquad \alpha_0=1 .
 \label{actnew:mainfamily}
\end{equation}
Here $E_\zeta=e^{\mu_\zeta}\epsv$ and $f_\zeta=0$ outside the matching region of Sect.~\ref{actnew:sec:act}. The fields and scale are $C^1$ in $\zeta$ in $\mathcal U\times\mathbb R$ defined there. Each distribution is $C^1$ in phase space, and the family is $C^1$ into $C^0$. For some $\delta>0$ the mass $M(\zeta)$ and the mode count satisfy
\begin{equation}
 \begin{aligned}
 M^\prime(0)&=0,\qquad -0.696<M^{\prime\prime}(0)<-0.365,\\
 n_{\rm grow}(\zeta)&=
 \begin{cases}
 0 & -\delta<\zeta\leqslant0,\\
 1 & 0<\zeta<\delta .
 \end{cases}\end{aligned}\label{actnew:maincount}
\end{equation}
The lowest eigenvalue of the self-adjoint pulsation operator~$L_A$ on odd perturbations, defined in~\eqref{actnew:eq:pulse}, is simple near~$\zeta=0$ and crosses zero with negative derivative in~$\zeta$. At~$\zeta=0$ the space of dynamically accessible stationary solutions of the linearized equations is one-dimensional.
\end{theorem}

The coordinate $\zeta$ increases with the redshift to infinity. The redshift to the surface also increases along the family. Formula~\eqref{actnew:mainfamily} allows anisotropy and scales the radial action and the angular momentum by the same factor. In particular, the second argument involves the square of this factor.

At $\zeta=0$ the critical star has no exponentially growing mode. Its static mode nevertheless belongs to a chain of generalized eigenvectors. We construct the chain in Sect.~\ref{actnew:sec:cross} and Corollary~\ref{actnew:chain}, which gives the exact growth orders of the two group norms.

\paragraph{From the constraint to the second derivative of the mass.}
By Proposition~\ref{actnew:modes} an exponentially growing radial mode is detected by the energy form on perturbations with zero orbital mean in canonical coordinates. We enlarge this constrained space by one explicit negative direction. The radial comparison systems for~$(J_\sigma,m_\sigma)$ at~$\sigma=15/16$ and~$\sigma=6$ in the proof of Lemma~\ref{actnew:gap} give a uniform inverse estimate there, even when the constrained form has a kernel. A trial transport derivative satisfies all orbital constraints exactly. Its residual enters the sign test quadratically, which is essential on the interval of width $3\cdot10^{-8}$ in~\eqref{actnew:ordlaw}.

We use the same construction to supplement the field equation with a scalar constraint. At a star where the constrained form has a nontrivial kernel, the implicit function theorem gives a curve tangent to the kernel vector. The first law makes the mass stationary on that curve. To determine the curvature we pair the differentiated response with one cokernel functional. Two integrations by parts remove the derivative of an unknown orbital average from the resulting cubic expression. The kinetic error bound now suffices even near circular orbits. The bounded odd primitive transfers the sign change to a simple eigenvalue of the pulsation operator.

The proof uses the sign test of Sect.~\ref{actnew:augmented-test}
and the first law of Theorem~\ref{act:first-law-thm}. We verify the
spectral crossing directly, taking the second derivative of the mass
only at its stationary point. Appendix~\ref{app:action-check} gives
the comparison inequalities, arithmetic assumptions and error bounds
for the computer-assisted parts of both proofs.

\section{Radial dynamics and the constrained index}\label{actnew:sec:kin}
The index in Proposition~\ref{act:anisotropic-count} admits a
description in the kinetic variables alone. We use it here to avoid
estimating the optimal lift as the star varies. In particular the
inverse estimate below involves only periods of occupied orbits.

\subsection{The field equations}
In Schwarzschild coordinates, write $x$ for the
spatial variable and $v$ for the spatial momentum in the local orthonormal frame. Set
\begin{equation*}
 r=|x|,\quad w=x\cdot v/r,\quad L=|x\times v|^2,\quad
 \epsv=\sqrt{1+w^2+L/r^2},\quad E=e^\mu\epsv .
\end{equation*}
The energy density, radial pressure, tangential pressure per direction and radial energy flux are
\begin{equation*}
 (\rho,p_r,p_T,j)=\int \left(\epsv,\frac{w^2}{\epsv},\frac{L}{2r^2\epsv},w\right) f\,dv .
\end{equation*}
With $S=4\pi r^2$, $m=\int_0^r S\rho\,dr$, $D_r=r-2m$ and $D_b=D_r/r$, the equations we use are
\begin{align}
 e^{-2\lambda}&=D_b,\qquad D_r\mu'=m/r+Sp_r,\qquad
 \partial_t\lambda=-4\pi r e^{\mu+\lambda}j,\label{actnew:field}\\
 0&=\partial_t f+\mathcal A_{\rm fl} f-(\partial_t\lambda)w\partial_w f,\nonumber\\
 \mathcal A_{\rm fl}
 &=e^{\mu-\lambda}\left(\frac{w}{\epsv}\partial_r+
 \left(\frac{L}{r^3\epsv}-\mu'\epsv\right)\partial_w\right).\label{actnew:Vlasov}
\end{align}
A prime denotes a radial derivative unless specified otherwise. We consider regular static fields $u=(\mu,\lambda)$ with $D_b>0$, and compactly supported distributions $f=f(E,L)$, of class $C^1$ in phase space. The function $q=-f_E$ is positive on $\{f>0\}$ and extends continuously by zero. Almost every occupied label $(E,L)$ has a single radial well. The occupied radial motions are periodic with uniformly bounded periods, up to null sets. In Sects.~\ref{actnew:sec:ord} and~\ref{actnew:sec:act}, we verify these properties for our stars. The flow in~\eqref{actnew:Vlasov} preserves $E,L$ and
\begin{equation*}
 d\Gamma=e^\lambda dx\,dv=4\pi^2\,dr\,dp_c\,dL,\qquad p_c=e^\lambda w ,
\end{equation*}
where the last equality is for spherical integrands. We write $\OO$ for the time average along the radial motion. It is the orthogonal projection onto functions of $E,L$ in each weighted space below, as follows by integrating first in orbital time.

We use $\tau$ below for the radial function $r\mu'$ and
$\Theta^{\rm act}$ for the orbit response denoted by $\tau$
in~\eqref{act:period-ratio}.
Put $\phi=e^{\mu+\lambda}$, $A_r=\rho+p_r$, $H_0=1+2Sp_r$, $\tau=r\mu'$ and $B=e^\mu w^2/\epsv$. The field equations give $\phi'/\phi=SA_r/D_r$ and $H_0=D_b(1+2\tau)$. The radial momentum equation for anisotropic matter
\begin{equation}
 rp_r'=-\tau A_r+2(p_T-p_r)\label{actnew:jeans}
\end{equation}
follows by testing the static transport equation against $w\psi(r)$ with the invariant measure. In particular
$(r^2e^{\mu-\lambda}\mu')'=S\phi(\rho+p_r+2p_T)$. Thus the ADM mass and particle number satisfy
\begin{equation}
 M=m(\infty)=\int_0^\infty S\phi(\rho+p_r+2p_T)\,dr,\qquad N=\int f\,d\Gamma .
 \label{actnew:komar}
\end{equation}
The metric outside the support is Schwarzschild.

\subsection{A static pairing}
Let $X=L^2_{\rm sph}(d\Gamma/q)$ and $Y=L^2_{\rm sph}(q\,d\Gamma)$ on the occupied set. Subscripts $+$ and $-$ denote parity in $w$. We use real spaces for quadratic forms and their complexifications for spectra. For $g\in X$ put
$(\sigma_g,\pi_g,j_g)=\int(\epsv,w^2/\epsv,w)g\,dv$.
The field variation $\LL_{\rm f}g=(\xi_g,\nu_g)$ is given by
\begin{equation}
 m_g=\int_0^r S\sigma_g\,dr=D_r\nu_g,\qquad
 D_r\xi_g'=H_0\nu_g+S\pi_g,\qquad \xi_g=-\nu_g\quad(r\geqslant R),
 \label{actnew:eq:field}
\end{equation}
where $R$ is the outer matter radius. Define
\begin{equation}
 Tg=g/q+B\nu_g,\qquad
 Q[g,z]=(g,z)_X-\int_0^\infty \phi H_0\nu_g\nu_z\,dr .
 \label{actnew:form}
\end{equation}
At fixed $(r,p_c,L)$, $\delta w=-w\nu_g$ gives $\delta f_{\rm can}=g+qB\nu_g=qTg$. Here $T$ maps a perturbation to its canonical variation divided by
$q$. We write $\mathcal A_{\rm fl}$ for free transport to distinguish
these operations. The exterior integral is included in $Q$. Write $Q[g]=Q[g,g]$ and $H_+=\ker(\OO T|_{X_+})$.

\begin{lemma}[Canonical variation and energy pairing]\label{actnew:pair}
The map $T:X\to Y$ is an isomorphism. With the field varied according to~\eqref{actnew:eq:field},
\begin{equation}
 DM[g]=(E,Tg)_Y,\qquad DN[g]=(1,Tg)_Y,\qquad
 Q[g,z]=(g/q+E\xi_g,Tz)_Y .\label{actnew:pairing}
\end{equation}
\end{lemma}
\begin{proof}
Integrating by parts in $w$ gives $e^\mu\int qw^2\,dv=A_r$ and $\int q B\,dv=\int f\,dv$. Thus
\begin{equation}
 (\phi m_g)'=\phi S\int\epsv qTg\,dv .\label{actnew:volterra}
\end{equation}
Given $Tg$, integrate from the centre and set $g=q(Tg-B\nu_g)$. The estimate $|m_g(r)|\leqslant Cr^{3/2}\|g\|_X$ on the matter interval, and its analogue from~\eqref{actnew:volterra}, give boundedness in both directions. Integrating~\eqref{actnew:volterra} proves the mass identity. Variation of $d\Gamma$ gives the number identity. In the last pairing the two extra terms are $\int\phi S\pi_g\nu_z\,dr$ and $\int \xi_g(\phi m_z)'\,dr$. Integration by parts and~\eqref{actnew:eq:field} cancel the pressure term. The boundary terms vanish at zero and infinity.
\end{proof}

\subsection{Transport and growing modes}
With the sign convention of~\eqref{act:odd-flux}, the corrected transport and the gravitational coupling are
\begin{align*}
 \BB h&=-\mathcal A_{\rm fl}h-4\pi rqe^{2\mu+\lambda}
 \left(w\pi_h-\frac{w^2}{\epsv}j_h\right),\\
 D_{\rm g}g&=qe^{2\mu-\lambda}w(2\mu'+1/r)\nu_g .
\end{align*}
Indeed, the variation of the factor $e^{\mu-\lambda}$ in~\eqref{actnew:Vlasov} multiplies a vanishing derivative. The remaining terms use $\partial_w f=-qe^\mu w/\epsv$, $\xi_g'$ in~\eqref{actnew:eq:field} and the last equation in~\eqref{actnew:field}. Angular momentum is conserved also for time-dependent spherical fields. The linearized generator therefore acts by
\begin{equation}
 \mathcal D(g,h)=\big(\BB_-h,(\BB_+-D_{\rm g})g\big),\qquad
 \BB_\pm=\BB|_{X_\pm} .\label{actnew:gen}
\end{equation}
Write $D_\pm=D(\mathcal A_{\rm fl})\cap X_\pm$, with
$\mathcal A_{\rm fl}$ the generator of translation along the complete
characteristic flow in $X$. Then $D(\BB_\pm)=D_\pm$ and
$D(\mathcal D)=D_+\oplus D_-$. The free term is skew-adjoint by flow invariance, and the bounded moment term is skew-symmetric by direct integration. Smooth functions compactly supported in the interior form a core. To see this, first convolve in time with a smooth approximate identity $\eta_\delta$ in the flow group. At fixed $\delta$ the graph error from approximating the input is bounded by $(\|\eta_\delta\|_1+\|\eta_\delta'\|_1)$ times the input error. One can thus first cut off to compact regular labels away from $L=0$, then use smooth interior inputs. Their convolutions are $C^1$ with compact interior support and admit spatial mollification, rotation averaging and parity projection. The cutoff commutes with the flow.

\begin{proposition}[Counting growing modes by the negative index on~$H_+$]\label{actnew:modes}
The range of $\BB_-$ is $H_+$, with bounded inverse into $X_-$. The number $n_{\rm grow}$ of modes of~\eqref{actnew:gen} in the open right half-plane, counted with algebraic multiplicity, equals $n_-(Q|_{H_+})$, the maximum dimension of a negative subspace.
\end{proposition}
\begin{proof}
For odd $h=q\chi$ one has
\begin{equation}
 \nu_{\BB h}=-4\pi r e^{\mu+\lambda}j_h,\qquad
 T\BB(q\chi)=-\mathcal A_{\rm fl}\chi .\label{actnew:eq:primitive}
\end{equation}
The first identity is~\eqref{act:odd-flux}, with the integration
constant fixed at the regular centre. In the second, $B\nu_{\BB h}$
cancels the energy flux term in $\BB h/q$, and $q$ is constant on each orbit. On each regular orbit an even function of mean zero has a unique odd periodic primitive, with norm bounded by the period divided by $2\pi$ times the norm of the source. The direct integral of these primitives lies in the flow domain by the one-dimensional translation formula. This proves the asserted range and inverse estimate. We call $H_+\oplus X_-$ the accessible space.

By~\eqref{actnew:eq:primitive}, $R_{\rm dyn}=-D_{\rm g}\BB_-$ has a bounded self-adjoint extension given by \mbox{$h\mapsto 4\pi q e^{3\mu}(1+2\tau)wj_h$}. On the odd space the closed form and its associated self-adjoint pulsation operator of Antonov type are
\begin{equation}
 \mathfrak l[h]=Q[\BB_-h]=\|\BB_-h\|_X^2-(R_{\rm dyn}h,h)_X,\qquad
 L_A=-\BB^2-R_{\rm dyn} .\label{actnew:eq:pulse}
\end{equation}
Their domains are the odd parts of $D(\BB)$ and $D(\BB^2)$, respectively. The map $g\mapsto\sqrt{\phi H_0}\nu_g$ is compact into $L^2(dr)$. After the isometry $g\mapsto(e^\lambda/q)^{1/2}g$, its kernel on the interior is bounded by $C\mathbf1_{t<r}/r$ with input radial measure $t^2dt$, and the exterior has rank one. Thus $Q$ has finite negative index. By the range statement this is also true for $\mathfrak l$, whose negative spectrum consists of eigenvalues with total multiplicity $n_-(Q|_{H_+})$.

The kernel of $D_{\rm g}$ in the same coordinates is bounded by $C\mathbf1_{t<r}/r^2$, square integrable against $r^2t^2\,dr\,dt$ on the bounded box. Thus $\mathcal D$ is a compact perturbation of a skew-adjoint operator. The analytic Fredholm theorem~\cite[Thm.~VI.14]{ReedSimonI} applies in the right half-plane since large positive reals belong to the resolvent set. For $\Re\omega>0$ the parity equations are equivalent to
$L_A h=-\omega^2h$ and $g=\BB_-h/\omega$. The second equality implies
$h\in D(\BB^2)$ for eigenvectors of~\eqref{actnew:gen}. The final
argument of Proposition~\ref{act:anisotropic-count} now gives
$\omega>0$ and excludes generalized eigenvectors of rank two.
That argument uses only the parity equations and the domains just
verified. This proves the count in $X$.
\end{proof}

\section{The isotropic sequence}\label{actnew:sec:ord}
We locate the critical star on the fixed-$a$ sequence of
Chapter~\ref{mod:polytropes}. The difficulty is to exclude every negative direction on the stable side. We add one known negative direction to $H_+$ and estimate the inverse on this larger space. The residual of the trial perturbation then enters the stability test quadratically.

\subsection{Background estimates}
Take $k=5/4$, $f=(1-E/E_0)_+^k$, $y=\log E_0-\mu$ and $y(0)=\kappa$. The pressures coincide and are denoted by $p$. Solve~\eqref{actnew:field} up to the first zero $R$ of $y$, then set $E_0=\sqrt{D_b(R)}$. Near the centre one may use $x=r^2$ and
\begin{equation*}
 m/r^3=4\pi\int_0^1t^2\rho(y(rt))\,dt,\qquad
 y_x=-(m/r^3+4\pi p)/(2D_b).
\end{equation*}
Integration of the second equation is a contraction on a small interval since the moment functions are smooth near $\kappa>0$. This gives smooth dependence there and smoothness in $x$ by differentiation. Away from the centre the ODE is regular, including across $y=0$ since $\rho$ and $p$ are smooth factors times $y_+^{11/4}$ and $y_+^{15/4}$, respectively. In Sect.~\ref{actnew:app:ode}, we prove continuation to a transverse surface for $0.34\leqslant\kappa\leqslant0.36$. In this range let
\begin{equation*}
 \mathcal P=\int S\phi p\,dr,\qquad \Xi=3M-6\mathcal P,\qquad
 C=\phi H_0/D_r^2,\qquad W=S\rho_y/\phi .
\end{equation*}
Unless limits are given, all radial integrals extend over the positive half-line. The bounds obtained in that section by outward rounding are
\begin{equation}\label{actnew:data}
 \begin{alignedat}{2}
 &R<2,\quad \tau<0.222,\qquad &&D_b>0.702,\quad Sp<0.0163,\\
 &0.00464<\mathcal P<0.00643,\qquad &&0.292<\Xi<0.387,\\
 &\int W\,dr<3.16,\qquad && \int Wr^{-2}\,dr<26,\\
 &\int W\phi^2\,dr<2.60,\qquad && \int W\phi^2\tau^2\,dr<0.086 .
 \end{alignedat}
\end{equation}
The period hypothesis follows from $\tau<1/4$ as proved in Sect.~\ref{actnew:sec:act} independently of the index calculation.

\Needspace{6\baselineskip}
\begin{lemma}[A uniform bound away from one direction]\label{actnew:gap}
One has $-5I\leqslant Q\leqslant I$ on $X$, and $Q\geqslant I/16$ on a closed subspace of codimension at most one.
\end{lemma}
\begin{proof}
Solve $J_\sigma'=-Cm_\sigma$, $m_\sigma'=WJ_\sigma/\sigma$ with $J_\sigma(0)=e^{\mu(0)}$ and $m_\sigma(0)=0$. Sect.~\ref{actnew:app:ode} gives the following bounds. In vacuum $J_\sigma=d_\sigma+m_\sigma(R)/(r-2M)$.
\begin{center}
\begin{tabular}{cccc}
\toprule
$\sigma$ & $J_\sigma(R)$ & $d_\sigma$ & interior zeros\\
\midrule
$15/16$ & $[-0.157,-0.144]$ & $[-0.031,-0.011]$ & one, simple\\
$6$ & $[0.118,0.133]$ & $[0.004,0.031]$ & none\\
\bottomrule
\end{tabular}
\end{center}
There are no exterior zeros. Put $U_g(r)=\int_r^\infty C m_g\,dr$ and require $U_g=0$ at the interior zero if present. Completing the square on each nodal interval gives
\begin{equation*}
 \mathfrak d_g-\sigma^{-1}\int WU_g^2\,dr
 =\int C^{-1}J_\sigma^2((U_g/J_\sigma)')^2\,dr,\qquad
 \mathfrak d_g=\int C m_g^2\,dr .
\end{equation*}
The boundary expression $-m_\sigma U_g^2/J_\sigma$ vanishes at the centre since $m_\sigma=O(r^3)$ and $U_g$ is bounded. It vanishes at the simple zero by $C^1$ regularity of $U_g$ there, and at infinity since $U_g=DM[g]/(r-2M)$. As $\rho_y=e^\mu\int q\epsv^2\,dv$, we have
$\mathfrak d_g=\int U_g\,dm_g\leqslant\|g\|_X(\int WU_g^2\,dr)^{1/2}$. Hence $\mathfrak d_g\leqslant\sigma\|g\|_X^2$.
\end{proof}

For later use, $e^\mu\int qw^4/\epsv^2\,dv\leqslant3p$ by integration by parts. Thus $\|B\nu_g\|_Y^2\leqslant0.0489\mathfrak d_g$ and $\|T\|<1.55$. Moreover
\begin{equation}
 \|\nu_g\|_\infty\leqslant7.3\|g\|_X,\qquad
 \|\xi_g\|_\infty\leqslant14.3\|g\|_X .\label{actnew:fieldnorm}
\end{equation}
Indeed $\int |m_g|r^{-2}\,dr\leqslant\int S\sigma_{|g|}/r\,dr\leqslant\sqrt{26}\|g\|_X$. Apply~\eqref{actnew:eq:field} using $\pi_{|g|}\leqslant0.52\sigma_{|g|}$ and~\eqref{actnew:data}. The factor for $\xi_g$ is bounded by $(1+2\cdot0.222+0.52)\sqrt{26}/0.702<14.3$.

\subsection{An augmented space}
The extra direction must serve two purposes. Its energy must be negative in order to use the inverse estimate of Sect.~\ref{actnew:augmented-test}, and its normalized canonical variation must have the orbital mean produced by a unit change of scale. At the reference star the two periods in~\eqref{act:period-ratio} agree, so this mean is the average of~$E|v|^2/\epsv^2$.
Let $\Theta=\OO(E|v|^2/\epsv^2)$ and set
\begin{equation*}
 \mathcal E=\{g\in X_+:\OO Tg\in\mathbb R\Theta\},\qquad c(g)=DM[g]/\Xi .
\end{equation*}
Here and in the spectral comparison below $K$ denotes a perturbation
when it occurs as an argument of $Q$. Set $K=2(h-\sA)$ where $Th=f/q$ and $\sA=f+(r/2)f_r$ at fixed momentum~$v$. The latter is the derivative at $A=1$ of $Af(\sqrt A r,v)$ with fields $u(\sqrt A r)$. This scaling preserves the equations and multiplies $M,N$ by $A^{-1/2}$. Hence $\xi_{\sA}=\tau/2$, $\nu_{\sA}=r\lambda'/2$ and
\begin{equation*}
 Q[\sA,z]=(E_0DN[z]-DM[z])/k,\qquad TK=E\tau-Br\lambda' .
\end{equation*}
The orbital derivative of $e^\lambda rw$ equals $E|v|^2/\epsv^2-TK$. Its mean vanishes, so $\OO TK=\Theta$.

Integrating by parts in the momentum magnitude~$|v|$ gives $\int(E_0-E)f\,d\Gamma=(k+1)\mathcal P$. Equation~\eqref{actnew:komar} now gives $M-E_0N=(2-k)\mathcal P$, while $DM[h]=M-3\mathcal P$ and $DN[h]=N$. Thus
\begin{equation*}
 DM[K]=(E,\Theta)_Y=\Xi,\qquad
 Q[\sA,h]=(k+1)\mathcal P/k,\quad Q[\sA]=(2-k)\mathcal P/(2k).
\end{equation*}
Since $m_h=\phi^{-1}\int_0^r\phi\,dm$, we have $0\leqslant\nu_h\leqslant m/D_r\leqslant\tau$. In $\|h\|_X^2=\|f/q-B\nu_h\|_Y^2$ the cross term is nonpositive and the square of the correction is absorbed by $\mathfrak d_h$. Consequently $Q[h]\leqslant(k+1)\mathcal P/k$ and
\begin{equation}
 Q[K]\leqslant-6\mathcal P,\qquad \|K\|_X^2<0.086 .\label{actnew:neg}
\end{equation}
For the norm bound use $|K/q|=|E\tau-2B\nu_h|\leqslant E\tau$ and~\eqref{actnew:data}.

Let $\mathcal J$ represent $Q$ on $\mathcal E=H_+\oplus\mathbb RK$ in the kinetic inner product. We have $\OO Tg=c(g)\Theta$ there. By Lemma~\ref{actnew:gap} the spectral subspace below $1/16$ has dimension at most one, and~\eqref{actnew:neg} gives a Rayleigh quotient below $-0.32$. Hence
\begin{equation}
 \|\mathcal J^{-1}\|\leqslant16,\qquad
 y_*=\mathcal J^{-1}c^\sharp,\qquad a_*=c(y_*)=Q[y_*],\label{actnew:inverse}
\end{equation}
where~$c^\sharp$ denotes the Riesz representative on~$\mathcal E$. Both~$y_*$ and~$a_*$ depend on~$\kappa$. Since~$Q[y_*,z]=c(z)$ and~$H_+=\ker(c|_{\mathcal E})$, the test of Sect.~\ref{actnew:augmented-test} applies. For~$a_*<0$ the restriction to~$H_+$ is positive, for~$a_*>0$ it has index one, and for~$a_*=0$ it is nonnegative with radical spanned by~$y_*$.

\subsection{A sign test with a quadratic residual bound}
We use three trial functions $F(r,E,L),U(E,L),\xi_t(r)$, specified in Sect.~\ref{actnew:app:mom}. The subscript $t$ denotes a trial field, with $\xi_t(R)=0$. Take
\begin{equation}
 \chi=e^\lambda rwF,\quad D=\mathcal A_{\rm fl}\chi,\quad
 z=T^{-1}(-D),\quad \nu_t=\nu_z,\quad \mathfrak{b}=(EU,\Theta)_Y .\label{actnew:trial}
\end{equation}
The integral of~$D$ over a full period is the change of~$\chi$ over that period, hence zero. Thus~$\OO Tz=0$ and~$DM[z]=0$ for every choice of the trial coefficients. In particular the mixed term~$Q[y_*,z]=c(z)$ vanishes exactly. The flux formula~\eqref{actnew:eq:primitive} gives
\begin{align}
 D/E&=\mathcal N/\epsv^2,\quad
 \mathcal N=(|v|^2-\tau\epsv^2+r\lambda'w^2)F+w^2r\partial_r F|_{E,L},\nonumber\\
 \nu_t&=-\frac{S}{D_b}e^\mu\int qw^2 F\,dv .\label{actnew:flux}
\end{align}
In this calculation and in the cubic variation below, $a=w^2/\epsv^2$ denotes the squared radial component of the local three-velocity. The dilation parameter of the reference sequence remains one. Put $d\omega=e^\mu q\epsv^2\,dv$. Since $z/q=-D-B\nu_t$,
\begin{equation}
 Q[z]=\int_0^R\phi\left\{S\int (D/E+a\nu_t)^2\,d\omega-H_0\nu_t^2\right\}dr .
 \label{actnew:Qtest}
\end{equation}
Define the defects
\begin{align}
 \Delta_t&=E\xi_t-B\nu_t-D-EU,\qquad
 r_2=H_0\nu_t+S\pi_{qEU}-D_r\xi_t'-SA_r\xi_t,\nonumber\\
 e&=\|\Delta_t\|_Y+\left(6\int_0^R\phi r_2^2/H_0\,dr\right)^{1/2} .\label{actnew:defects}
\end{align}
For $x\in\mathcal E$, $(EU,Tx)_Y=\mathfrak{b}\,c(x)$. Integrating $-\int\phi\xi_t\,dm_x$ by parts we obtain
\begin{equation*}
 Q[z,x]-\mathfrak{b}\,c(x)=(\Delta_t,x/q)_Y-\int_0^R\phi r_2\nu_x\,dr .
\end{equation*}
Lemma~\ref{actnew:gap} bounds the dual norm by $e$. Applying~\eqref{actnew:inverse} and pairing the defect with $z-\mathfrak{b}y_*$ gives
\begin{equation}
 \|z-\mathfrak{b}y_*\|_X\leqslant16e,\qquad |Q[z]+\mathfrak{b}^2a_*|=|Q[z-\mathfrak{b}y_*]|\leqslant16e^2 .\label{actnew:quadratic}
\end{equation}
For the positive scale $\Lambda=E_0(4\pi C_0(e^\kappa-1)^{7/4})^{-1/2}$ of Sect.~\ref{actnew:app:ode}, Sect.~\ref{actnew:app:mom} gives
\begin{center}
\begin{tabular}{ccc}
\toprule
$\kappa$ & $10^9 Q[z]/\Lambda$ & upper bound on $10^9\cdot16e^2/\Lambda$\\
\midrule
$0.35499618$ & $[3.72,11.69]$ & $2.50$\\
$0.35499621$ & $[-8.93,-0.960]$ & $2.50$\\
\bottomrule
\end{tabular}
\end{center}
At~$\kappa_-$ the lower bound~$3.72$ exceeds the error bound~$2.50$ in the same units. Thus~\eqref{actnew:quadratic} gives~$\mathfrak b^2 a_*<0$. At~$\kappa_+$ we can use~$z$ directly. We have~$z\in H_+$ with~$Q[z]<0$, and Lemma~\ref{actnew:gap} excludes a two-dimensional negative subspace. Hence the index is one and~$a_*>0$. Proposition~\ref{actnew:modes} and~\eqref{actnew:ordinary}--\eqref{actnew:binding} give the endpoint assertion of Theorem~\ref{act:ordinary-counter}. Throughout $I$ we obtain
\begin{equation*}
 0.27<\Lambda<0.28,\quad -0.258<\mathfrak{b}/\Lambda<-0.257,\qquad
 16e/\sqrt{\Lambda}<0.00029 .
\end{equation*}
In particular
\begin{equation}
 -0.07224<\mathfrak{b}<-0.06939,\qquad \|z-\mathfrak{b}y_*\|_X<0.000154 .\label{actnew:eq:inputs}
\end{equation}
It remains to prove continuity of $a_*$ and realize the resulting null vector as the tangent to an equilibrium curve.

\section{A curve with fixed distribution function in rescaled actions}\label{actnew:sec:act}
We apply the construction of Sect.~\ref{act:scaling} on the
interval~\eqref{actnew:ordlaw}. The estimates for the potential well below justify differentiating the orbit integrals as in Chapter~\ref{ch:actions}. Since the reference star will have a static null vector, we give the regularity and invertibility arguments in detail. When differentiating with respect to the metric, we use a weaker topology for the distribution than for the field.

\subsection{Orbits and the axes}
Choose a reference star on the isotropic sequence and mark its metric and orbit functions with $\star$. In this subsection we set $x=r^2$ and $F(x)=x(E^2e^{-2\mu}-1)$ for fixed $E$. The field equations and radial momentum balance give
\begin{align}
 C_{\rm orb}&=2\tau(1-\tau)+r\tau',\qquad
 F''(x)=-E^2e^{-2\mu}C_{\rm orb}/(2x),\nonumber\\
 D_b C_{\rm orb}&=(1+\tau)S\rho+(1-4\tau)m/r+(4-3\tau)Sp .\label{actnew:concave}
\end{align}
The right-hand side is positive for $r>0$ by~\eqref{actnew:data}, even in the vacuum region. At zero $\mu_x(0)>0$ and $F''(0)=-4E^2e^{-2\mu(0)}\mu_x(0)$. Thus, for energies in a compact interval containing the occupied energies in its interior and for $0\leqslant r\leqslant R_b=2$, the function $-F''$ has a positive lower bound and a finite upper bound. They persist for nearby fields in
\begin{equation*}
 \mathcal U=\{u\in C^2[0,R_b]\times C^1[0,R_b]:
 \mu'(0)=\lambda(0)=\lambda'(0)=0,\ \mu(R_b)+\lambda(R_b)=0\}.
\end{equation*}
Indeed $F''=E^2e^{-2\mu}((\mu')^2-(3\mu'/r+\mu'')/2)$, a continuous expression in this norm.

For the two roots $l\leqslant h$ of $F=L$ the radial action is
\begin{equation}
 \mathcal I_u(E,L)=\frac{1}{2\pi}\int_l^h e^{\lambda(\sqrt x)}
 \frac{\sqrt{F(x)-L}}{x}\,dx .\label{actnew:action}
\end{equation}
For $L=0$ take $l=0$. With $x=(1-t)l+th$ and $D(x)=-F[l,x,h]$ the negative second divided difference, we have $F-L=(x-l)(h-x)D(x)$. The time measure on a half orbit becomes
\begin{equation}
 \frac{E e^{\lambda(\sqrt x)-2\mu(\sqrt x)}}{2\sqrt{D(x)}}
 \frac{dt}{\sqrt{t(1-t)}} .\label{actnew:time}
\end{equation}
Thus $2\pi\mathcal I_{u,E}$, the full radial period, is bounded above and away from zero. This representation includes the limiting period as roots coalesce. Strict concavity gives a single well, and all occupied orbits lie inside $R_b$ since the exterior potential is above $E_0$ for $r>R$.

Inverting the action at fixed squared angular momentum gives the energy $E_u(J,K)$, so that $\mathcal I_u(E_u(J,K),K)=J$. Choose a cap energy $E_{\rm cap}$ between $E_0$ and $e^{\mu_\star(R_b)}$. For all reference labels of occupied orbits,
$\mathcal I_\star(E_{\rm cap},K)-J\geqslant c(E_{\rm cap}-E_0)$. By compactness, the rescaled labels $(\alpha J,\alpha^2 K)$ remain admissible for all nearby metrics when $\alpha$ is close to one. Conversely, using a smaller cap for current phase points gives a common neighbourhood of the support with a matched reference energy. These statements follow from continuity of the roots and~\eqref{actnew:action}, using $\sqrt{F-L}/x\leqslant C/\sqrt x$. Define
\begin{equation}
 \Fref(J,K)=(1-E_\star(J,K)/E_0)_+^k,\qquad
 f[u,\alpha]=\Fref(\mathcal I_u(E,L)/\alpha,L/\alpha^2) .\label{actnew:law}
\end{equation}
We extend the distribution by zero outside the matching neighbourhood and keep the reference profile fixed in~\eqref{actnew:law}.

To verify phase regularity, we show that the singular terms at~$L=0$ cancel as in Sect.~\ref{act:scaling}, uniformly up to the central rest orbit. Put $\mathcal A_u=\mathcal I_u+\sqrt L/2$. Suppose $\lambda=O(x)$, as follows for any field produced by bounded matter. With $W_1(x)=e^{\lambda(\sqrt x)}/\sqrt{D(x)}$ we have $D(0)=L/(lh)$ for $L>0$. Since the integral of $1/x$ against $dx/\sqrt{(x-l)(h-x)}$ is $\pi/\sqrt{lh}$,
\begin{equation}
 \mathcal A_{u,L}=-\frac{1}{4\pi}\int_l^h
 \frac{W_1(x)-W_1(0)}{x}\frac{dx}{\sqrt{(x-l)(h-x)}} .\label{actnew:axis}
\end{equation}
The recurrence for divided differences gives $|D(x)-D(0)|=x|F[0,l,x,h]|\leqslant Cx/h$, by bounding the two second differences separately. Thus $|\mathcal A_{u,L}|\leqslant C(1+1/h)$. The derivative extends continuously to $L=0$ away from the central rest orbit by dominated convergence in~\eqref{actnew:axis}. Circular limits follow in the same way. Let $x_m$ maximize $F$. The curvature bounds give $F'(0)\asymp x_m$, and $x_m\leqslant h$. Since $F(0)=0$ and $F(h)=L\geqslant0$, the bound $F''\leqslant-c<0$ gives $0\leqslant hF'(0)-ch^2/2$. Hence $h\asymp x_m\asymp F'(0)\asymp E-e^{\mu(0)}$. The maximum value of $F$ is comparable to $(E-e^{\mu(0)})^2$. Hence the circular energy excess is comparable to $\sqrt L$, and the period bounds yield $\mathcal A_u\asymp E-e^{\mu(0)}$.

Write $\widehat E=E_\star(\mathcal I_u/\alpha,L/\alpha^2)$. The corrected actions satisfy $\mathcal A_\star(\widehat E,L/\alpha^2)=\mathcal A_u(E,L)/\alpha$. Their outer roots are therefore comparable. At a phase point, $E-e^{\mu(0)}\asymp r^2+|v|^2$ near the centre, giving
\begin{equation*}
 |\widehat E_E|\leqslant C,\qquad |\widehat E_L|\leqslant C/(r^2+|v|^2) .
\end{equation*}
Together with $|\nabla_x L|\leqslant2r|v|^2$ and $|\nabla_v L|\leqslant2r^2|v|$, now in Cartesian variables, these bounds give $|\nabla_x\widehat E|\leqslant Cr$ and $|\nabla_v\widehat E|\leqslant C|v|$. Derivatives computed in the interior extend across the axes. At a circular orbit one uses the one-sided energy derivative from the minimum, where the excess vanishes to first order in phase coordinates. The cutoff is $C^1$ because $k>1$. This proves $C^1$ phase regularity for each self-consistent distribution.

\subsection{Field differentiability}
We spell out the estimates for Lemma~\ref{act:detail-composition}
in the norm of $\mathcal U$. For a field direction $v=(\xi,\nu)$ write $h_v=E\xi-B\nu$, $P_v=\OO h_v$. On simple orbits, differentiation of~\eqref{actnew:action} at fixed $(E,L)$ gives $-\mathcal I_{u,E}P_v$. At a fixed phase point in orthonormal coordinates one adds $\mathcal I_{u,E}E\xi$. Moreover
\begin{equation*}
 \frac{\mathcal I_u-2L\mathcal I_{u,L}}{\mathcal I_{u,E}}
 =\OO(E|v_{\rm p}|^2/\epsv^2),
\end{equation*}
where~$v_{\rm p}$ denotes the particle momentum in the local orthonormal frame, by combining the two integrands in~\eqref{actnew:action}. Thus the derivative of~\eqref{actnew:law} in direction $(v,a')$ is
\begin{align}
 g[v,a']&=q(P_v-E\xi+a'\Theta^{\rm act}),\qquad
 \Theta^{\rm act}=\frac{\mathcal I_{\star,E}}{\mathcal I_{u,E}}\Theta_\star,\label{actnew:response}\\
 q&=\frac{k}{\alpha E_0}(1-\widehat E/E_0)_+^{k-1}
 \frac{\mathcal I_{u,E}}{\mathcal I_{\star,E}} .\nonumber
\end{align}
The starred quantities are evaluated on the matched reference orbit. At the reference star $\Theta^{\rm act}=\Theta$.

These are continuous Fr\'echet derivatives into $C^0$ on a common phase box. Indeed $L\mathcal I_{u,L}=O(\sqrt L)$ follows directly from the integral with weight $1/x$, even for trial fields. In~\eqref{actnew:time} the test functions for $P_v$, for $v$ in the unit ball of $\mathcal U$, are uniformly bounded and equicontinuous in phase space. At the centre $\nu(0)=0$ removes the directional ambiguity of $w^2\nu$. In the limit of a radial orbit, the exceptional endpoint has measure zero. In the limit of a circular orbit, the measure concentrates at a single radius and $w$ tends to zero. Approximating the test functions in the uniform norm by a finite set to any prescribed accuracy gives continuity in operator norm, uniformly on the compact box. The fundamental theorem of calculus along field segments first applies on $r>0$, $L>0$, $w\ne0$, a dense set where the turning points are simple throughout. Passing to the limit gives the assertion on the full box.

To apply the field argument of Lemma~\ref{act:detail-field},
let $\mathscr S$ recover the static fields from $f[u,\alpha]$ and $\FF=u-\mathscr S$. For $z=4\pi\int_0^1t^2\rho(rt)\,dt$ and $D_F=1-2r^2z$ the updated fields satisfy
\begin{align*}
 &\begin{alignedat}{2}
 \lambda_F&=-\tfrac{1}{2}\log D_F,\qquad &\mu_F(R_b)&=-\lambda_F(R_b),\\
 \lambda_F'&=r(4\pi\rho-z)/D_F,\qquad &\mu_F'&=r(z+4\pi p_r)/D_F,
 \end{alignedat}\\
 &\mu_F''=\frac{4\pi\rho-2z+4\pi p_r-4\pi r\mu' A_r+8\pi(p_T-p_r)}{D_F}
 +\frac{2r^2(z+4\pi p_r)(4\pi\rho-z)}{D_F^2}.
\end{align*}
Here~\eqref{actnew:jeans} uses the input metric and holds weakly by invariance of the continuous trial density. The formula extends to zero since $p_T(0)=p_r(0)$. In the uniform norm the moments are $C^1$ functions of the inputs. Thus $\FF$ is $C^1$ as a map into $\mathcal U$. Its field derivative is the identity minus a compact operator, since the weaker $C^1\times C^0$ norm of the direction controls the derivative of the update by~\eqref{actnew:response} and the formulas above.

For nearby solutions the outer radius is determined by $e^{\mu(R)}=e_u(0)$, where $\mathcal A_u(e_u(L),L)=\alpha\mathcal A_\star(E_0,L/\alpha^2)$ near $L=0$. Equation~\eqref{actnew:axis} gives $e_u\to E_0$ in $C^1_L$ there, with uniform $\lambda=O(r^2)$. Near the surface of the reference star the excess $e_u(r^2|v_T|^2)-e^\mu\epsv$ has strictly negative derivatives in $w^2$ and $|v_T|^2$ and a negative radial derivative at~$v=0$. Outside this small neighbourhood in momentum space the outer layer stays empty by compactness. Inside, $\mu'>0$ for $r>0$ by~\eqref{actnew:field} and positive central density, so~$v=0$ lies in the support up to the new surface. Matching to Schwarzschild in the vacuum layer gives a global steady state. The cutoff is a null set in phase space by energy monotonicity at fixed $L$.

\subsection{Selecting the star}
The endpoint test gives opposite signs of~$a_*(\kappa)$, but its definition involves the varying kinetic space~$\mathcal E$. To prove continuity we recover the same scalar from an equation on the fixed field space. For each~$\kappa\in I$ we use the star on the fixed-$a$ sequence as reference, keeping its profile fixed when taking the field derivative. Add a scalar row to the derivative of~$\FF$ at~$(u_\star,1)$, obtaining
\begin{equation}
 (v,a')\longmapsto
 \left(v-\LL_{\rm f}g[v,a'],\ (P_v+a'\Theta,\Theta)_Y\right) .
 \label{actnew:border}
\end{equation}
As in Proposition~\ref{act:mixed-fredholm}, this is the identity
plus a compact operator on $\mathcal U\times\mathbb R$. If the first component vanishes, $g=g[v,a']$ satisfies $\OO Tg=a'\Theta$, hence $g\in\mathcal E$. By~\eqref{actnew:pairing},
\begin{equation*}
 Q[g,z]=(P_v+a'\Theta,\Theta)_Y\,c(z)\qquad(z\in\mathcal E).
\end{equation*}
If both components vanish,~\eqref{actnew:inverse} forces~$g=0$, then~$v=0$ and~$a'=0$. Thus~\eqref{actnew:border} is invertible. For right-hand side~$(0,1)$ the pairing reads~$Q[g,z]=c(z)$ on~$\mathcal E$, so~$g=y_*$. The first row gives~$v=\LL_{\rm f}y_*$, while~$\OO Tg=a'\Theta$ gives~$a'=c(y_*)=a_*$.

Along the fixed-$a$ sequence these operators on the fixed field space vary continuously in norm. Indeed the fixed-$a$ solutions vary continuously in $\mathcal U$ by the centre equation and the transverse surface. The orbit averages in~\eqref{actnew:response} have the uniform continuity just proved on a common enlarged energy range, and the zero extension of $q$ is continuous. The formulas for the updated fields and their derivatives then give norm continuity of the first row. The second follows by integration over the fixed box. This proves continuity of $a_*$.

Choose $\kappa_\star=\inf\{\kappa\in I:a_*(\kappa)>0\}$. The endpoint inequalities show that this point lies in the interior of the interval and that $a_*(\kappa_\star)=0$. For every $\kappa\in[\kappa_-,\kappa_\star]$ we have
$a_*(\kappa)\leqslant0$, so there are no growing radial modes on this interval. By the definition of the infimum, there are points arbitrarily close to the selected point on the right where $a_*(\kappa)>0$ and there is exactly one growing radial mode. Together with~\eqref{actnew:ordinary} this proves Theorem~\ref{act:ordinary-counter}.

\subsection{Freezing the selected distribution}
We now fix the profile of the selected star. We apply the second row of~\eqref{actnew:border} to $(u-u_\star,\alpha-1)$ and use the resulting scalar as a parameter in the augmented system for $\FF=0$. The implicit function theorem~\cite[Thm.~15.1 and Cor.~15.1]{DeimlingNFA} gives a local $C^1$ curve with tangent $(v_*,0)$, where $v_*=\LL_{\rm f}y_*$. The corresponding derivative of the distribution is $y_*$.

\subsection{A first law and a coordinate}
Along the curve put
\begin{equation}
 \Xi=(E,\Theta^{\rm act})_Y,\qquad
 \mathcal P_{\rm tr}=\int S\phi(p_r+2p_T)\,dr .
\end{equation}
For any parametrization, write $G_s=\dot f_s$ and $a_s=\dot\alpha_s$. Equations~\eqref{actnew:response} and~\eqref{actnew:pairing} give
\begin{equation}
 \OO TG_s=a_s\Theta^{\rm act},\quad Q[G_s,H_+]=0,\quad
 \dot M=\Xi a_s,\quad \Xi>0 .\label{actnew:first}
\end{equation}
Thus the kinetic pairing gives the mass identity
of Theorem~\ref{act:first-law-thm} directly in this setting. To differentiate $\Xi$, use $4\pi^2 dr\,dp_c\,dL$ and integrate over the orbit. Since the period is $2\pi\mathcal I_E$, the resulting measure is $8\pi^3\,d\mathcal I\,dL$. With $\mathscr D=J\partial_J+2K\partial_K$ this gives
\begin{equation}
 \Xi=-8\pi^3\alpha^2\int E_u(\alpha J,\alpha^2K)\,\mathscr D\Fref(J,K)\,dJ\,dK .
 \label{actnew:labels}
\end{equation}
Indeed $q\Theta^{\rm act}=-\mathscr D\Fref/\alpha$. The integrand is bounded by the period and momentum estimates. At fixed labels the derivative of the energy with respect to the field is $P_v$, and its derivative with respect to the scale, multiplied by $\alpha$, is $\OO(E|v_{\rm p}|^2/\epsv^2)$. These bounded derivatives make~\eqref{actnew:labels} continuously differentiable. Integration by parts in the labels gives $\alpha\Xi=3M-2\mathcal P_{\rm tr}$ by~\eqref{actnew:komar}. The axis fluxes vanish because of the factors $J,K$ and the outer trace is zero. In particular this agrees with~\eqref{actnew:data} at the reference star on the fixed-$a$ sequence.

At the base point the derivative of~\eqref{actnew:labels} in direction $(v_*,0)$ is $(P_{v_*},\Theta)_Y=1$ by~\eqref{actnew:border}. We may therefore use $s=\Xi-\Xi_0$ as a local coordinate, with $\Xi_0$ the value at the selected star. The tangent is unchanged and $\dot M_0=\dot\alpha_0=0$.

\section{Curvature at the stationary star}\label{actnew:sec:curv}
The implicit function theorem gives a $C^1$ curve, and we seek the second derivative of the mass at just one point. The first law reduces the calculation to a single scalar limit. Since $\dot M_s=\Xi_s\dot\alpha_s$ and $\dot\alpha_0=0$, it suffices to compute the limit of $\dot\alpha_s/s$. The derivative of the kinetic weight $q$ is singular at the cutoff. We take the limit after pairing the field equation with a functional for which the singularity is integrable.

\begin{proposition}[Second derivative of the mass with respect to~$s$]\label{actnew:curvature}
In the coordinate $s=\Xi-\Xi_0$ the mass derivative is differentiable at zero and
\begin{equation}
 -143.62<M_{ss}(0)<-70.49 .\label{actnew:masscurv}
\end{equation}
\end{proposition}

The order of the variation can be seen from the field equations. On the line tangent to the equilibrium curve, the field residual and its first derivative vanish at the selected star. We construct a scalar functional whose first derivative pairs the residual with the direction of the line. Its third derivative then measures the second-order defect in the field equations. We first justify passing from the curve to the line, and then estimate the cubic expression by means of~\eqref{actnew:eq:inputs}.

\subsection{Differentiating the response}
Let $v=(\xi,\nu)$ be a field direction and put $h=E\xi-B\nu$ and $P=\OO h$. At fixed canonical momentum $p_c=e^\lambda w$ we have $\dot w=-w\nu$, so the energy derivative changes from $E\xi$ to $h$. At fixed orbital labels it equals the average~$P$. Thus~\eqref{actnew:response} gives the following derivatives at the reference star with the scale held fixed.
\begin{center}
\begin{tabular}{@{}ll@{}}
\toprule
Variables held fixed & First variation\\
\midrule
$(r,w,L)$ & $\dot f=q(P-E\xi)$\\
$(r,p_c,L)$ & $\dot f_{\rm can}=-q(h-P)$\\
$(J,L)$ & $\dot E=P$\\
\bottomrule
\end{tabular}
\end{center}

For a $C^1$ curve through $(u_\star,1)$ with tangent $(v,0)$ let $\mathscr R_s=D_u\mathscr S(u_s,\alpha_s)$. For each fixed $w_1\in\mathcal U$ we will prove that
\begin{equation*}
 \frac{(\mathscr R_s-\mathscr R_0)w_1}{s}
    \longrightarrow \mathscr R^{(1)}_v w_1
 \quad\text{pointwise},\qquad
 \left\|\frac{(\mathscr R_s-\mathscr R_0)w_1}{s}\right\|_\infty
    \leqslant C\|w_1\|_{\mathcal U}.
\end{equation*}
The limit depends on the curve only through its tangent~$(v,0)$. This is what permits us to replace the equilibrium curve by the line of trial fields~$u_\star+sv$ in the scalar calculation below.

Fix a phase point with momentum expressed in the local orthonormal frame, put $x_0=r_0^2$, and write
\begin{equation*}
 E_s=e^{\mu_s(\sqrt{x_0})}\epsv,\qquad
 F_s(x)=x(E_s^2e^{-2\mu_s(\sqrt x)}-1).
\end{equation*}
On the enlarged energy range, $s\mapsto F_s$ is $C^1$ with values in $C^2_x$ by~\eqref{actnew:concave} and the centre conditions. The moment powers and~\eqref{actnew:field} give $\mu_\star\in C^4$ and $\lambda_\star\in C^3$ across the surface. Both are smooth in $x$ near zero, so $F_0\in C^4_x$.

The factor $E_s^2e^{-2\mu_s(\sqrt x)}$ has logarithmic derivative $2(\dot\mu_s(\sqrt{x_0})-\dot\mu_s(\sqrt x))$ in $s$. Since $\dot\mu_s'(0)=0$ and $\dot\mu_s''$ is bounded, $|\partial_s F_s(x)|\leqslant Cx|x-x_0|$. At either simple root of $F_s=L$ the slope has modulus at least $c(h_s-l_s)/2$ by concavity. As $l_s\leqslant x_0\leqslant h_s$, implicit differentiation gives
\begin{equation}
 |\dot l_s|\leqslant Cl_s,\qquad |\dot h_s|\leqslant Ch_s .\label{actnew:root}
\end{equation}
At fixed $p_c$ the extra term in $\partial_s F_s$ is $O(xw_s^2)$. The estimate $x_0w_s^2\leqslant C(x_0-l_s)(h_s-x_0)$ gives $w_s^2\leqslant C(h_s-l_s)$, so~\eqref{actnew:root} still holds.

Write $X_s(t)=(1-t)l_s+th_s$ in~\eqref{actnew:time}. Then $|\partial_s X_s|\leqslant CX_s$. At the nodes $l_s,X_s(t),h_s$, the second divided difference of $F_s-F_0$ is bounded by $\|F_s-F_0\|_{C^2}/2$. Moving the nodes in the divided difference of $F_0$ costs at most $C\|F_0\|_{C^3}(|l_s-l_0|+|X_s(t)-X_0(t)|+|h_s-h_0|)$ by the Genocchi--Hermite formula~\cite[Eq.~(52)]{deBoor2005}. After division by $s$ both contributions have limits on regular orbits and remain bounded as the roots approach each other. The same holds for the factors involving $\sqrt{X_s}$ and $L/X_s$, by the relative bound on $\partial_s X_s$ and the momentum bound. The weight $[t(1-t)]^{-1/2}$ is integrable. Hence the period and the averages of $E\xi$ and $B\nu$ have bounded difference quotients, with bounds for the averages proportional to the norm of the test field.

The reference period is also $C^1$ in $(E,L)$ up to the orbit boundaries. At simple roots use~\eqref{actnew:time}. Near a double root write the roots as $p\pm d$. The equations
\begin{equation*}
 \frac{F(p+d)-F(p-d)}{2d}=0,\qquad
 \frac{F(p+d)+F(p-d)}{2}=L
\end{equation*}
are $C^1$ in $p,d^2,E,L$ with determinant $F''(p)^2/2$ in $p,d^2$ at $d=0$. The period integral is even and $C^2$ in $d$ after the affine substitution, by $F\in C^4_x$. An even $C^2$ function of $d$ is $C^1$ in $d^2$ on the closed half-line and admits a $C^1$ extension by reflection about its endpoint value. At the central corner extend the smooth reference fields locally to negative $x$. Compactness gives uniform bounds. Together with the lower period bound and $L\mathcal I_{\star,L}=O(\sqrt L)$, this controls the matched period in~\eqref{actnew:response}.

Write $S_s=1-\widehat E_s/E_0$, so $S_0=1-E/E_0$. The action derivative gives $|S_s-S_0|\leqslant C|s|$. Where $|S_0|>2C|s|$, the mean value theorem bounds the difference quotient of $(S_s)_+^{1/4}$ by $C'|S_0|^{-3/4}$. In the remaining strip the quotient is $O(|s|^{-3/4})$, also bounded by a constant times $|S_0|^{-3/4}$. Applying the period and average estimates to~\eqref{actnew:response} gives
\begin{equation}
 \left|\frac{g_s[w_1,0]-g_0[w_1,0]}{s}\right|
 \leqslant C\|w_1\|_{\mathcal U}(1+|S_0|^{-3/4}) .\label{actnew:majorant}
\end{equation}
The quotient converges at almost every phase point. The momentum integral of the majorant is bounded uniformly in the radius. Indeed, in $t=|v|^2$ angular integration gives the measure $2\pi\sqrt t\,dt$, and $|\partial_t S_0|$ is bounded below on the common box. The same domination holds in canonical coordinates by changing variables at the reference star.

The density and pressure quotients are thus bounded by $C\|w_1\|_{\mathcal U}$, and radial integration gives a mass quotient of order $r^3\|w_1\|_{\mathcal U}$. In~\eqref{actnew:eq:field} use the fields updated by $\mathscr S$ as the background. Since $D_r$ is comparable to $r$ and its variation is $O(r^3)$, the quotient of the radial metric response is $O(r^2)\|w_1\|_{\mathcal U}$ and that of the radial derivative of the lapse response is $O(r)\|w_1\|_{\mathcal U}$. Integration from $R_b$ and dominated convergence prove the asserted limit and bound. Each pointwise derivative uses only the tangent $(v,0)$.

\subsection{A scalar third variation}
Let $g$ be a multiple of $y_*$ and take $v=\LL_{\rm f}g=(\xi,\nu)$. Then $g/q=P-E\xi$. With the normalization of~\eqref{act:cokernel-functional}, the functional in~\eqref{act:cokernel-sign} becomes
\begin{align*}
 \eta_v(w_1)&=\int \phi S\{w_{1,\mu}(\sigma_g+A_r\nu)
                         -w_{1,\lambda}(\pi_g+A_r\xi)\}\,dr\\
 &=(P,h_{w_1})_Y-(h,Ew_{1,\mu})_Y .
\end{align*}
For $w_1=\LL_{\rm f}z$, write $\phi S(\sigma_g+A_r\nu)=(\phi D_r\nu)'$ and integrate by parts. Substituting the lapse equations for $\xi_z$ and $\xi$ reduces the pairing to
\begin{equation*}
 \eta_v(\LL_{\rm f}z)
  =-\int\bigl\{\phi S\nu\pi_z+D_r\nu_z(\phi\xi)'\bigr\}\,dr
  =\int\phi S(\xi\sigma_z-\nu\pi_z)\,dr .
\end{equation*}
The boundary terms vanish since the mass variations vanish at the centre and $\xi=\nu=0$ in the exterior by $DM[g]=0$. This calculation uses only the moments of $z$ and applies also to the integrable derivative in~\eqref{actnew:majorant}. For $z\in X$ the last integral is $(h,z/q)_Y$. Using~\eqref{actnew:response} and self-adjointness of $\OO$ gives
\begin{equation*}
 \eta_v(I-\mathscr R_0)=0,\qquad
 \eta_v\FF_\alpha=-(P,\Theta)_Y
\end{equation*}
at the base point. In particular $\eta_{v_*}\FF_\alpha=-1$ by~\eqref{actnew:border}. Along the equilibrium curve the tangent equation is $(I-\mathscr R_s)\dot u_s+\FF_\alpha(u_s,\alpha_s)\dot\alpha_s=0$. Applying $\eta_{v_*}$ eliminates the term $(I-\mathscr R_0)\dot u_s$ and gives
\begin{equation*}
 \frac{\dot\alpha_s}{s}=
 \frac{\eta_{v_*}((\mathscr R_s-\mathscr R_0)\dot u_s)}{s\,\eta_{v_*}\FF_\alpha(u_s,\alpha_s)} .
\end{equation*}
The functional integrates the two field components against fixed integrable weights. The preceding supremum bound therefore allows us to replace $\dot u_s$ by $v_*$ in the numerator with an error, after division by $s$, of at most $C\|\dot u_s-v_*\|_{\mathcal U}=o(1)$. Dominated convergence applies to the fixed direction $v_*$. Since $\dot\alpha_0=0$ and $\eta_{v_*}\FF_\alpha(u_s,\alpha_s)\to-1$, we obtain
\begin{equation*}
 \ddot\alpha_0=-\eta_{v_*}(\mathscr R^{(1)}_{v_*}v_*),
 \qquad M_{ss}(0)=\Xi_0\ddot\alpha_0 .
\end{equation*}
The cokernel identity eliminates the second-order field increment. Only the tangent~$v_*$ enters this limit.

To evaluate the pairing, vary the trial field along $u_\star+tv$ at scale one. With $m=r(1-e^{-2\lambda})/2$ computed from the trial field, define
\begin{equation*}
 G=\int_0^{R_b}\phi m'\,dr-m(R_b),\qquad
 \mathcal K=8\pi^3\int\Fref(J,L)E_u(J,L)\,dJ\,dL .
\end{equation*}
Primes on $G$ and $\mathcal K$ denote differentiation in $t$. The energy derivative at fixed labels is the orbit average of $h$. Since the distribution is constant on orbits, integration gives $\mathcal K'=\int fh\,d\Gamma=\int\phi S(\rho\xi-p_r\nu)\,dr$ with all quantities evaluated at the current trial field. In $G'$ the endpoint term cancels the derivative of $m(R_b)$ because $\phi(R_b)=1$. Using $D_r\lambda'=m'-m/r$ gives
\begin{equation}
 (G-\mathcal K)'=\int_0^{R_b}\phi\{(m'-S\rho)\xi+(m/r-D_r\mu'+Sp_r)\nu\}\,dr .
 \label{actnew:station}
\end{equation}
The two residuals vanish at zero. Their first derivatives vanish there as well, since the metric reconstructed from the moments has tangent $\LL_{\rm f}g=v$. Let $\widehat g$ denote the limit in~\eqref{actnew:majorant} along the line, with $w_1=v$, and write $\widehat\sigma,\widehat\pi$ for its density and radial pressure. Using $m_t=D_r\nu$ and $m_{tt}=-2D_r\nu^2$ at zero, the second derivatives of the residuals are
\begin{equation*}
 -2(D_r\nu^2)'-S\widehat\sigma,\qquad
 -2H_0\nu^2+4D_r\nu\xi'+S\widehat\pi .
\end{equation*}
For the updated fields, differentiate~\eqref{actnew:eq:field} along the line. The first variation of $D_r$ is $-2D_r\nu$ and that of $H_0$ is $2S\pi_g$. We obtain
\begin{equation*}
 \mathscr R^{(1)}_v v=\LL_{\rm f}\widehat g+(k_1,2\nu^2),
 \qquad k_1'=4\nu\xi',\qquad k_1(R_b)=0 ,
\end{equation*}
where $\LL_{\rm f}\widehat g$ is defined through the moments above. Indeed the additional terms in the lapse equation give $D_r k_1'=2\nu(D_r\xi'+S\pi_g+H_0\nu)=4D_r\nu\xi'$, and the exterior matching gives $k_1(R_b)=-2\nu(R_b)^2=0$. Substituting the residual derivatives into~\eqref{actnew:station} yields
\begin{align}
 C_3(v)&:=(G-\mathcal K)'''(0)=-\eta_v(\mathscr R^{(1)}_v v)\nonumber\\
 &=\int_0^{R_b}\phi\{S(-\xi\widehat\sigma+\nu\widehat\pi+
             2\nu^2(\pi_g+A_r\xi))+4D_r\nu^2\xi'\}\,dr .\label{actnew:convert}
\end{align}
The integral follows from the two identities
\begin{align*}
 -2\int\phi\xi(D_r\nu^2)'\,dr
    &=2\int\phi(D_r\xi'+SA_r\xi)\nu^2\,dr,\\
 6D_r\nu^2\xi'-2H_0\nu^3
    &=4D_r\nu^2\xi'+2S\pi_g\nu^2 .
\end{align*}
To identify the same expression in the cokernel pairing, use $(\phi D_r\nu)'=\phi S(\sigma_g+A_r\nu)$ once more. This gives
\begin{equation*}
 -\eta_v(k_1,2\nu^2)=
 \int\phi\{D_r\nu k_1'+2S\nu^2(\pi_g+A_r\xi)\}\,dr.
\end{equation*}
The boundary terms vanish as before. Inserting $k_1'=4\nu\xi'$ and adding $-\eta_v(\LL_{\rm f}\widehat g)$ recovers~\eqref{actnew:convert}.

We now use the normalization of the trial perturbation, $g_0=\mathfrak{b}y_*$ and $v_0=\mathfrak{b}v_*=(\xi,\nu)$. Rescaling the direction multiplies the third derivative on the line by $\mathfrak b^3$. Thus~\eqref{actnew:convert} and~\eqref{actnew:first} give
\begin{equation}
 M_{ss}(0)=\Xi_0 C_3(v_0)/\mathfrak{b}^3 .\label{actnew:eq:conversion}
\end{equation}
Since $\Xi_0>0$ and $\mathfrak b<0$, a positive value of~$C_3(v_0)$ gives~$M_{ss}(0)<0$.

\subsection{Two integrations by parts}
To compare~$C_3(v_0)$ with the trial calculation, we need to eliminate the energy derivative of the orbit average. Along $u_\star+tv_0$ write $a=w^2/\epsv^2$, $h=E(\xi-a\nu)$, $P=\OO h$ and $\delta=h-P$, with the quantities evaluated at the current field. At fixed $(r,p_c,L)$ we have $\dot a=-2a(1-a)\nu$. The first derivative of the particle Hamiltonian is~$h$. Writing $l=\xi-a\nu$, we find that the next two derivatives are
\begin{equation*}
 h_2=E(l^2+2a(1-a)\nu^2),\qquad
 h_3=E(l^3+6la(1-a)\nu^2-4a(1-a)(1-2a)\nu^3).
\end{equation*}
At $t=0$ the two contributions to the third variation are
\begin{align}
 G'''&=\begin{aligned}[c]\int_0^R\phi\big\{&(\xi+\nu)^3S\rho-SA_r(3\xi^2\nu+\nu^3)\\
                         &{}-6\xi\nu\,[2SA_r\nu+S(\sigma_{g_0}+\pi_{g_0})]\big\}\,dr,
 \end{aligned}\label{actnew:eq:geom}\\
 \mathcal K'''&=\int(fh_3-3q\delta h_2)\,d\Gamma+I_3,\qquad
 I_3=\int(-q_E\delta^3+3qP_E\delta^2)\,d\Gamma .\label{actnew:eq:kin}
\end{align}
For~\eqref{actnew:eq:geom}, the three derivatives of $m$ at zero are $D_r\nu$, $-2D_r\nu^2$ and $4D_r\nu^3$. Integrating their radial derivatives by parts in $G'''$ gives
\begin{equation*}
 G'''=\int_0^R \bigl\{\phi(\xi+\nu)^3 S\rho
  -D_r\phi'(3\xi^2\nu+\nu^3)
  -6\phi D_r\xi\nu(\xi'+\nu')\bigr\}\,dr .
\end{equation*}
Substitute $D_r\phi'=\phi SA_r$ and $D_r(\xi'+\nu')=S(\sigma_{g_0}+\pi_{g_0}+2A_r\nu)$.

For~\eqref{actnew:eq:kin} keep the canonical coordinates fixed, so the volume element $d\Gamma$ is independent of $t$. Since $\dot f=-q\delta$ and $\OO\delta=0$, we have
\begin{equation*}
 \mathcal K'=\int f h\,d\Gamma,\qquad
 \mathcal K''=\int(f h_2-q\delta^2)\,d\Gamma .
\end{equation*}
To differentiate $q$, write $\mathscr E_t(E,L)=E_\star(\mathcal I_{u_\star+tv_0}(E,L),L)$ for the matched energy. At fixed regular $(E,L)$,
\begin{equation*}
 \mathscr E_0(E,L)=E,\qquad
 \left.\partial_t \mathscr E_t\right|_0=-P,\qquad
 \left.\partial_t \mathscr E_{t,E}\right|_0=-P_E .
\end{equation*}
For the last identity, write $\mathscr E_{t,E}$ as the period quotient $\mathcal I_{u_\star+tv_0,E}/\mathcal I_{\star,E}(\mathscr E_t,L)$. On compact sets of simple roots the divided differences in~\eqref{actnew:time} have difference quotients converging uniformly at zero, as in the argument following~\eqref{actnew:root}. We may therefore pass to the limit in the integral of the period quotient over any such energy interval, which identifies its derivative with $-P_E$.

At a fixed canonical phase point let $E_t$ be the current energy. Then $\partial_t \mathscr E_t(E_t,L)|_0=\delta$, and $\partial_t \mathscr E_{t,E}(E_t,L)|_0=-P_E$ since $\mathscr E_{0,E}$ is constant. The bounds following~\eqref{actnew:root} give $|\mathscr E_{t,E}(E_t,L)-1|\leqslant C|t|$ independently of the root separation. Every regular orbit contains a point with $p_c\ne0$, which keeps both roots simple along the field segment. Evaluating there gives $|P_E|\leqslant C$ on all regular orbits. With $\varphi(E)=(1-E/E_0)_+^k$, differentiation of $q_t=-\varphi'(\mathscr E_t(E_t,L))\mathscr E_{t,E}(E_t,L)$ yields
\begin{equation*}
 \dot q=q_E\delta-qP_E,\qquad
 \dot\delta=h_2-P_E\delta-\left.\dot P\right|_{J,L}.
\end{equation*}
Indeed, the energy of a fixed label changes at rate $P$, whereas $E_t$ changes at rate $h$. The difference quotients of the average at fixed canonical points are uniformly bounded by the same period estimates. Thus $\dot P|_{J,L}$ is bounded and constant on each orbit. Its pairing with $q\delta$ vanishes. The cutoff estimate in~\eqref{actnew:majorant} bounds the difference quotient $(q_t-q)/t$ in absolute value by $C(1+|S_0|^{-3/4})$. Differentiating under the integral, the terms $-\dot q\delta^2$ and $-2q\delta\dot\delta$ contribute one and two copies of $qP_E\delta^2$, respectively. This proves~\eqref{actnew:eq:kin}.

Use the canonical bracket $\br{\chi}{H}=\chi_r H_{p_c}-\chi_{p_c}H_r$ at fixed $L$. Set $X_\chi=\br{\chi}{\,\cdot\,}$, so $D=X_\chi E$ is the trial derivative in~\eqref{actnew:trial}. As $Tg_0=-\delta$,
\begin{equation}
 d=\delta-D=-T(g_0-z),\qquad \|d\|_Y<1.55\cdot0.000154<0.00024 .\label{actnew:eq:small}
\end{equation}
The purpose of the first integration by parts is to replace the coefficient of $P_E$ by a quantity quadratic in the small error~$d$. Factor $\delta^3-d^3=DB_3$ with $B_3=3\delta^2-3\delta D+D^2$. The canonical field $X_\chi$ has zero divergence, $X_\chi q=q_E D$ and $X_\chi P=P_E D$. Thus $-q_EDB_3$ contributes $q X_\chi B_3$ after integration by parts. Since
\begin{equation*}
 X_\chi B_3=(3D+6d)(X_\chi h-P_ED)-(D+3d)X_\chi D ,
\end{equation*}
the coefficient of $qP_E$ becomes $3\delta^2-(3D+6d)D=3d^2$. We obtain
\begin{align}
 I_3&=\int q\{(3D+6d)X_\chi h-(D+3d)X_\chi D\}\,d\Gamma+I_d,\label{actnew:eq:split}\\
 I_d&=\int(-q_Ed^3+3qP_Ed^2)\,d\Gamma .\nonumber
\end{align}
The factor~$D$ allowed us to move the derivative from~$q$ to~$B_3$ by means of~$X_\chi$. In~$I_d$ this factor is absent, and~$D$ may vanish. We therefore seek a vector field~$V$ with~$VE=1$ and~$VL=0$. Then~$Vq=q_E$ and~$VP=P_E$, so differentiating~$d^3$ will give exactly the term needed for cancellation. We must also arrange that~$V$ extends through simple turning points, where~$E$ ceases to be a coordinate at fixed radius.

For this calculation~$u$ and~$g$ denote scalars on phase space. Set $x=r^2$, $u=rw$, $g=\epsv^2=E^2e^{-2\mu}$, $\gamma_\lambda=r\lambda'$ and, at fixed $E,L$, put
\begin{alignat*}{2}
 F_0&=x(g-1),\quad u^2=F_0-L,\qquad &a_0&=F_{0,x}=g(1-\tau)-1,\\
 \mathfrak a&=-2F_{0,xx}=gC_{\rm orb}/x,\qquad
 &\sigma^2&=a_0^2+\mathfrak a u^2 .
\end{alignat*}
Away from the set~$\{\sigma=0\}$ of phase points on circular orbits use the vector field
\begin{equation*}
 V=\partial_E|_{r,L}-\frac{rga_0}{E\sigma^2}\partial_r|_{E,L}.
\end{equation*}
Then $VE=1$ and $VL=0$. Applying $V$ to $u^2=F_0-L$ gives $EVu=xg\mathfrak a u/\sigma^2$. Thus in the regular coordinates $(r,u,L)$ the two branches define a single field across each simple turning point. On each branch $d\Gamma$ has density proportional to $e^\lambda rg/(E|u|)$ in $(r,E,L)$. The logarithmic derivative of this density along $EV$ is
\begin{equation*}
 1+(1+\gamma_\lambda-2\tau)\frac{EVr}{r}
   -\frac{xg\mathfrak a}{\sigma^2}.
\end{equation*}
The last term cancels the contribution of $a_{0,x}=-\mathfrak a/2$ in $\partial_r(EVr)|_{E,L}$. Using $(\sigma^2)_x=\mathfrak a_x u^2$ gives
\begin{equation}
 E\operatorname{div}_\Gamma V
 =1-\frac{2ga_0}{\sigma^2}
 \left(1+\frac{\gamma_\lambda}{2}-2\tau-\frac{x\mathfrak a_x u^2}{\sigma^2}\right).
 \label{actnew:eq:div}
\end{equation}
In $I_d$ we can now integrate $-(Vq)d^3$ by parts. Since \mbox{$Vd=V(h-D)-P_E$}, the term $-3qd^2P_E$ cancels the remaining derivative of the average, leaving
\begin{equation}
 I_d=\int q\left[3d^2 V(h-D)+d^3\operatorname{div}_\Gamma V\right]d\Gamma .\label{actnew:eq:rem}
\end{equation}
In terms of $A=(h-D)/E$ and $R_E=r\partial_r|_{E,L}$ we have
$V(h-D)=A+EA_E-ga_0R_E A/\sigma^2$.

We justify both integrations first on $L\geqslant L_0>0$. Both vector fields preserve $L$, and this restriction separates the occupied region from the centre. The zero extension of $q$ has an integrable weak energy derivative of order $(E_0-E)^{-3/4}$ on the occupied side, so the energy cutoff contributes no boundary term.

To excise the circular orbits, insert a smooth function of $\sigma^2/\eta^2$ which vanishes for $\sigma<\eta$ and equals one for $\sigma>2\eta$. Write $x_m$ for the maximizer of $F_0$ and $x_-,x_+$ for the roots. Uniform concavity gives $|a_0|\asymp|x-x_m|$, $u^2\asymp(x-x_-)(x_+-x)$ and $x_m-x_-\asymp x_+-x_m\asymp x_+-x_-$. Hence $\sigma\asymp x_+-x_-$ and $w^2=O(\sigma^2)$ for fixed $L_0$. The oscillation of $E(\xi-a\nu)$ on the orbit is $O(\sigma)$, while~\eqref{actnew:flux} gives $D=O(\sigma)$ because $|v|^2-\tau\epsv^2=a_0$. Thus $\delta,d=O(\sigma)$.

On the transition annulus $X_\chi\sigma^2=O(\sigma)$ by smoothness in $(r,u,L)$, and $V\sigma^2=O(1)$ by the formulas for $Vr$ and $Vu$. Multiplying the differentiated cutoffs by $B_3=O(\sigma^2)$ and $d^3=O(\sigma^3)$, respectively, gives $O(\eta)$ in both integrals. We may therefore send $\eta$ to zero. The bounds in Sect.~\ref{actnew:app:errors}, in particular~\eqref{actnew:smallrem}, give absolute integrability as $L_0\downarrow0$.

\subsection{The sign of the cubic functional}
Combining~\eqref{actnew:eq:kin} and~\eqref{actnew:eq:split} gives, with $T_3=h_2-2X_\chi h+X_\chi D$,
\begin{align}
 C_3(v_0)&=\mathcal C+3(d,T_3)_Y-I_d,\label{actnew:eq:finalC}\\
 \mathcal C&=G'''-\int fh_3\,d\Gamma+3(D,h_2)_Y-3(D,X_\chi h)_Y+(D,X_\chi D)_Y .\nonumber
\end{align}
The only term linear in~$d$ is now a kinetic inner product, bounded by~$3\|d\|_Y\|T_3\|_Y$. The remainder~$I_d$ contains at least two factors of~$d$ and a possible singularity at circular orbits. All terms of~$\mathcal C$ are local. To evaluate the brackets set $Z_1=D/E$ and $J_F=F+aEF_E$, where $F$ is the polynomial in~\eqref{actnew:trial}. As $\chi_{p_c}=rJ_F$, for any function $H(r,E,L)$ we get $X_\chi H=D H_E-J_F R_E H$, whence
\begin{align}
 Z_1&=(1-1/g-\tau)F+a(\gamma_\lambda F+R_EF),\nonumber\\
 X_\chi h/E&=Z_1\{\xi+(a-2)\nu\}-J_F\{r\xi'-ar\nu'-(R_Ea)\nu\},\label{actnew:local}\\
 X_\chi D/E&=Z_1(Z_1+EZ_{1,E})-J_F R_E Z_1 .\nonumber
\end{align}
Use~\eqref{actnew:eq:field} for the radial derivatives. A tilde indicates that only the two moments $\sigma_{g_0},\pi_{g_0}$ in these derivatives and in~\eqref{actnew:eq:geom} are replaced by $\sigma_z,\pi_z$. The fields themselves range over intervals enclosing the exact fields. In Sect.~\ref{actnew:app:errors}, we prove
\begin{equation}
 0.094<\widetilde{\mathcal C}<0.121,\qquad
 |C_3(v_0)-\widetilde{\mathcal C}|<0.00299 .\label{actnew:cerr}
\end{equation}
Consequently $0.09101<C_3(v_0)<0.12399$. Since $\mathfrak b<0$, equations~\eqref{actnew:data}, \eqref{actnew:eq:inputs} and~\eqref{actnew:eq:conversion} yield
\begin{equation*}
 \frac{0.292\cdot0.09101}{0.07224^3}
 < -M_{ss}(0) <
 \frac{0.387\cdot0.12399}{0.06939^3}.
\end{equation*}
This proves~\eqref{actnew:masscurv} and hence Proposition~\ref{actnew:curvature}. The expansion $\dot M_s=M_{ss}(0)s+o(|s|)$ gives strict increase to the left of zero and strict decrease to the right.

\section{Spectral crossing and orientation}\label{actnew:sec:cross}
We now show that the kernel vector of the constrained form gives rise to a single radial mode for which the corresponding eigenvalue of~$L_A$ crosses zero. Both the support of the distribution in phase space and the domain of the transport operator vary along the curve. We use the unconstrained form on a fixed box to separate the rest of the spectrum from zero.

\subsection{The isolated mode}
Restore the parameter $s$ and write $K_s=T_s^{-1}\Theta_s^{\rm act}$. At zero,~$K_0$ and the negative direction~$K$ in~\eqref{actnew:neg} have the same normalized orbit average~$\OO TK_0=\OO TK=\Theta$. Their difference belongs to~$H_+$, so they have the same pairing with~$y_*$. With $G_s=\dot f_s$, $a_s=\dot\alpha_s$ set
\begin{equation*}
 Z_s=G_s-a_sK_s,\qquad \beta_s=Q_s[K_s,Z_s] .
\end{equation*}
By~\eqref{actnew:first} we have $Z_s\in H_{+,s}$ and $Q_s[Z_s]=-a_s\beta_s$. At zero $Z_0=G_0=y_*$ and $\beta_0=c(K_0)=1$ by~\eqref{actnew:inverse}. Embed $X_s$ isometrically in a common unweighted phase box by multiplication by $\sqrt{e^{\lambda_s}/q_s}$ and extension by zero. In this representation $K_s,G_s,Z_s$ converge strongly to their base values by~\eqref{actnew:volterra}, \eqref{actnew:response}, the period bounds and dominated convergence. Indeed the ratios to $q_s$ are uniformly bounded, and convergence on regular phase points suffices. Thus $\beta_s\to1$.

Let $\LL_s$ represent $Q_s$ on this box, extended by the identity on the orthogonal complement. The kernel estimate in Proposition~\ref{actnew:modes} gives norm continuity of the compact part by dominated convergence in Hilbert--Schmidt norm, taking the exterior beyond $R_b$ as a rank-one term. By Lemma~\ref{actnew:gap} and~\eqref{actnew:neg}, $\LL_0$ has one negative eigenvalue and no kernel. On the joint orthogonal complement of $y_*$ and $\LL_0y_*$ it is strictly positive, since any nonzero vector there on which the form is nonpositive would span a nonpositive plane together with $y_*$. Compactness makes this positivity uniform. The two normals $Z_s,\LL_sG_s$ converge to the two nonzero orthogonal normals at zero. The associated projections therefore converge in norm. Since $Q_s[G_s,H_{+,s}]=0$, some $\delta_1>0$ satisfies
\begin{equation}
 Q_s[z]\geqslant\delta_1\|z\|^2\quad
 (z\in H_{+,s},\ z\perp Z_s)\label{actnew:eq:uniform}
\end{equation}
for all small $s$. Norms in this section are kinetic norms.

Put $h_s=\BB_{-,s}^{-1}Z_s$ and $H_s^{\rm f}=E_s\dot\mu_s-B_s\dot\lambda_s$. Equation~\eqref{actnew:eq:primitive} and $T_sZ_s=\OO_s H_s^{\rm f}-H_s^{\rm f}$ give, at fixed $E_s,L$ in the integral,
\begin{equation*}
 \frac{h_s}{q_s}=\sg(w)\int_{r_-}^{r}
 (H_s^{\rm f}-\OO_s H_s^{\rm f})
 \frac{E_s e^{\lambda_s-2\mu_s}}{\sqrt{E_s^2e^{-2\mu_s}-1-L/r^2}}\,dr .
\end{equation*}
The primitive vanishes at both turning points. The right side is uniformly bounded by the period estimate, and~\eqref{actnew:time} gives pointwise convergence on regular orbits. Thus $h_s\to h_0\ne0$ strongly.

Write any real odd vector in the form domain uniquely as $u=c h_s+v$, with $\BB_s v\perp Z_s$. Put $t_s=-a_s\beta_s/\|h_s\|^2$. By~\eqref{actnew:eq:uniform} and $\|v\|\leqslant C\|\BB_s v\|$,
\begin{align*}
 \mathfrak l_s[u]&=-a_s\beta_s c^2-2a_s c Q_s[K_s,\BB_s v]+Q_s[\BB_s v],\\
 \mathfrak l_s[u]-t_s\|u\|^2
 &\geqslant\delta_1\|\BB_s v\|^2-C|a_s|\big(|c|\|\BB_s v\|+\|\BB_s v\|^2\big)\\
 &\geqslant -C' a_s^2\|u\|^2 .
\end{align*}
The middle line includes the cross term in $\|u\|^2$. For the last line use \mbox{$|c|\leqslant C(\|u\|+\|\BB_s v\|)$} and absorb the error terms. Testing with $h_s$ gives the upper bound $t_s$. Every two-plane contains a nonzero vector with $c=0$, so the second min--max level is uniformly positive. We use the form-domain version of the min--max principle~\cite[Thm.~4.10 and the remark following it]{TeschlQM2009}. Thus the lowest spectral point is a simple isolated eigenvalue with
\begin{equation}
 \lambda_1(s)=t_s+O(a_s^2),\qquad
 \lambda_1'(0)=-\frac{M_{ss}(0)}{\Xi_0\|h_0\|^2}>0 .\label{actnew:slope}
\end{equation}
Here $a_s=M_{ss}(0)s/\Xi_0+o(|s|)$ by~\eqref{actnew:first}.

To prove continuity at a nearby point $\bar s$, take a sequence $s_n\to\bar s$ along which the lowest eigenvalues converge. Choose corresponding unit eigenvectors $u_n$ and set $z_n=\BB_{s_n}u_n$. Both sequences are bounded by~\eqref{actnew:eq:pulse}. Passing to a subsequence, we obtain weak limits $u,z$ on the common box. Since the characteristic functions of the supports converge almost everywhere, these limits belong to the corresponding spaces for the limiting star. Fix a smooth test function in physical variables with support in the interior of that star. Apply the isometry for each $s_n$ to both the test and its transport derivative. On the support, $q_{s_n}$ has a common positive lower bound. The free terms converge strongly there and the moment terms converge strongly on the box by bounded convergence after multiplication by the isometry. Testing with even functions and using a core for $\BB_{\bar s}$ gives $z=\BB_{\bar s}u$. Testing
$Q_{s_n}[z_n,\BB_{s_n}\varphi]=\lambda_1(s_n)(u_n,\varphi)_{X_{s_n}}$
with odd functions then gives the limiting eigenvalue equation. If $u=0$, also $z=0$, so compactness of the gravitational term implies $\liminf\lambda_1(s_n)\geqslant C^{-2}$ by the uniform inverse estimate for $\BB_-$. Shrink the neighbourhood so that $|\lambda_1|<C^{-2}/2$. The limiting eigenvector is therefore nonzero. Since there is only one spectral point near zero, every convergent subsequence of the lowest eigenvalues has the same limit.

At zero $h_0\in\ker L_{A,0}$ by nonnegativity. Hence $\mathcal D(0,h_0)=(y_*,0)$ and $\mathcal D(y_*,0)=0$. For even $y$ in the domain and odd $h$ in the form domain,
\begin{equation*}
 ((\BB_+-D_{\rm g})y,h)=-Q[y,\BB_-h]
\end{equation*}
by~\eqref{actnew:eq:primitive}. Thus any accessible static kernel vector is a multiple of $(y_*,0)$, and extending this chain within the accessible space would give $\|h_0\|^2=-Q[y,y_*]=0$. There is linear growth at the critical star even though there is no exponentially growing mode there.

\subsection{Two logarithmic redshift parameters}
For the exact direction $v_0=\mathfrak{b}v_*$, Sect.~\ref{actnew:app:errors} gives $\|\xi-\xi_t\|_\infty<0.0031$ and $|P/E-U|<0.005$ in the interior. Evaluating the polynomials of Sect.~\ref{actnew:app:mom} at the centre and the limiting radial cutoff gives
\begin{align*}
 \xi_t(0)&=-2\sum_{i\ {\rm odd}}\xi_i,\qquad |\xi_t(0)+1|<5\cdot10^{-17},\\
 U(E_0,0)&=\sum_{i,j}(-1)^{i+j}u_{ij}\in(-0.115895,-0.115894).
\end{align*}
These are rational sums of the binary coefficients. Hence $-1.0032<\xi(0)<-0.9968$. For $\zeta=\mu_\star(0)-\mu_s(0)$, equations~\eqref{actnew:eq:inputs} and~\eqref{actnew:eq:conversion} give
\begin{equation}
 \begin{aligned}
 -14.46<\zeta'(0)&=-\xi(0)/\mathfrak{b}<-13.79,\\
 M_{\zeta\zeta}(0)&=\frac{\Xi_0 C_3(v_0)}{\mathfrak{b}\,\xi(0)^2}
 \in(-0.696,-0.365).
 \end{aligned}
 \label{actnew:orientation}
\end{equation}
We obtain the second derivative by taking the difference quotient of $\dot M_s/\zeta'(s)$. Since $\dot M_0=0$, we need only $C^1$ regularity of the coordinate. The central redshift to infinity satisfies $1+z_\infty=(1+z_{\infty,\star})e^\zeta$.

The logarithmic redshift from the centre to the surface is
\[
 \kappa_{\rm act}=\mu_s(R_s)-\mu_s(0)=\log(1+z_{\rm surf}).
\] The radial cutoff satisfies $\mathcal I_{u_s}(e_{u_s}(0),0)=\alpha_s\mathcal I_\star(E_0,0)$. At this nonstationary radial orbit, differentiation in $s$ by~\eqref{actnew:time} gives \mbox{$\mathfrak{b}\,\partial_s\log e_{u_s}(0)|_0=P(E_0,0)/E_0$}. The estimate for $P/E-U$ extends to the boundary with a non-strict inequality. Thus $d_R=P(E_0,0)/E_0-\xi(0)\in(0.8758,0.8925)$, $\kappa_{\rm act}'(0)=d_R/\mathfrak{b}<0$ and
\begin{equation*}
 M_{\kappa_{\rm act}\kappa_{\rm act}}(0)=\Xi_0 C_3(v_0)/(\mathfrak{b}\,d_R^2)\in(-0.902,-0.461).
\end{equation*}
Both coordinates reverse the orientation in~\eqref{actnew:slope}. For $s<0$ sufficiently close to zero the lowest eigenvalue of~$L_A$ is
negative, and the next min--max level remains positive. Since
$\zeta'(0)<0$, precisely this side has $\zeta>0$. For $s>0$ sufficiently
close to zero the entire odd form is positive. Together with the kernel
calculation and Proposition~\ref{actnew:modes}, this proves
Theorem~\ref{act:realized}.

\Needspace{10\baselineskip}
\section{The two tangents at the critical star}
At the common equilibrium $u_\star$ the two linearized operators coincide.
On the fixed-$a$ sequence the mass derivative is strictly negative by
Theorem~\ref{act:ordinary-counter}. Equation~\eqref{actnew:pairing} shows that an accessible
tangent would have zero mass derivative, since $E$ is constant along
each orbit. Thus the tangent at fixed~$a$ cannot be the accessible null
vector. On the new sequence $\dot\alpha_0=0$, so~\eqref{actnew:first} gives
an accessible tangent. The scalar row in~\eqref{actnew:border} normalizes
that tangent, and~\eqref{actnew:slope} determines the orientation of the
crossing. The crossing of the eigenvalue of~$L_A$ thus gives the same change in index as the reduced form in Theorem~\ref{act:turning}.

Figure~\ref{fig:critical-cuts} compares the mass derivatives at $u_\star$. On the fixed-$a$ sequence we show the computed mode counts only at the two endpoints.
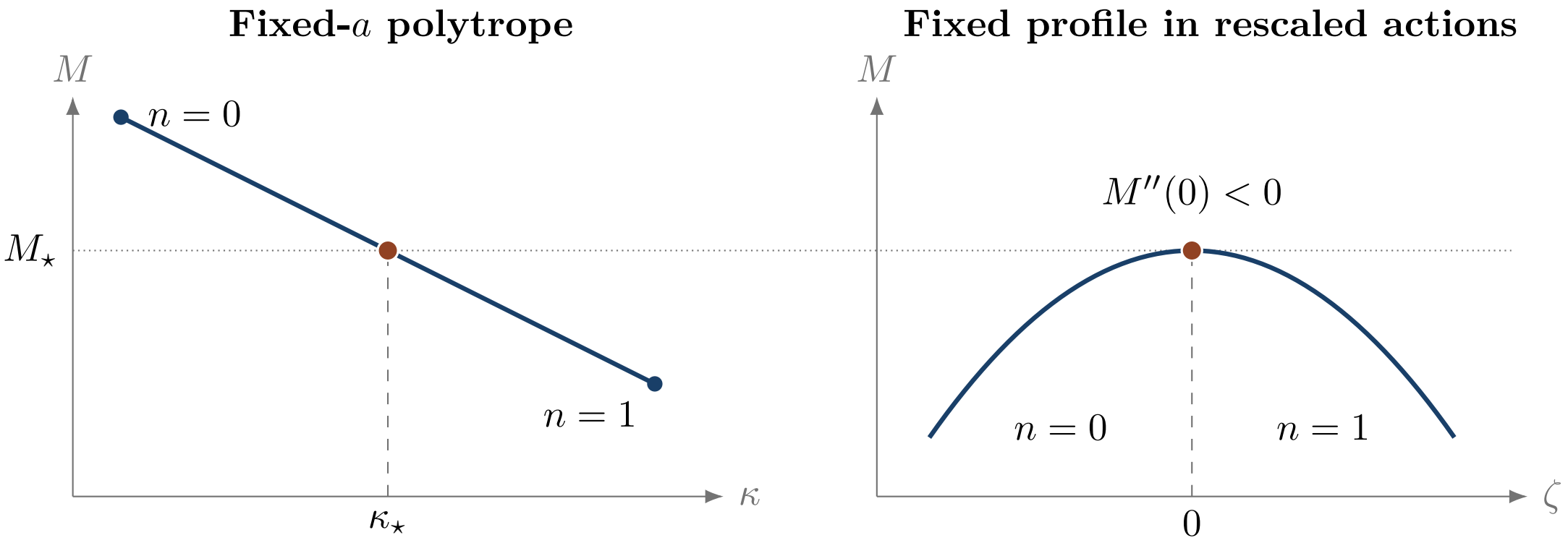
\begin{figure}[htb!]
\centering
\begin{tikzpicture}[font=\small,>=Latex]
 \node at (3,4.3) {\textbf{Fixed-$a$ polytrope}};
 \node at (10.4,4.3) {\textbf{Fixed profile in rescaled actions}};
 \draw[densely dotted,EVguide] (0,2.25)--(13.15,2.25);
 \node[left] at (0,2.25) {$M_\star$};
 \foreach \x/\a in {0/\kappa,7.35/\zeta}{
   \begin{scope}[shift={(\x,0)}]
   \draw[EVguide,->] (0,0)--(5.95,0) node[right] {$\a$};
   \draw[EVguide,->] (0,0)--(0,3.66) node[above] {$M$};
   \draw[EVguide,dashed] (2.88,0)--(2.88,2.25);
   \end{scope}
 }
 \draw[linkblue,very thick] (.44,3.47)--(5.32,1.03);
 \foreach \x/\y in {.44/3.47,5.32/1.03} \fill[linkblue] (\x,\y) circle(2pt);
 \node[right] at (.55,3.5) {$n=0$};
 \node[left] at (5.29,.75) {$n=1$};
 \node[below] at (2.88,0) {$\kappa_\star$};
 \begin{scope}[shift={(10.23,2.25)}]
   \draw[linkblue,very thick,domain=-2.4:2.4,samples=61] plot (\x,{-.297*\x*\x});
   \node at (-1.2,-1.62) {$n=0$};
   \node at (1.2,-1.62) {$n=1$};
   \node[below] at (0,-2.25) {$0$};
   \node[above] at (0,.2) {$M''(0)<0$};
 \end{scope}
 \foreach \x in {2.88,10.23} \filldraw[draw=white,fill=EVaccent,line width=.6pt] (\x,2.25) circle(2.65pt);
\end{tikzpicture}
\caption{Schematic mass curves through the marked star, where the
accessible kernel is one-dimensional. Here $n=n_{\rm grow}$. In the right panel the indicated counts hold throughout the corresponding one-sided intervals. The horizontal
scales are independent.}
\label{fig:critical-cuts}
\end{figure}

The distinction persists even when both curves are parametrized by
the redshift to the surface. On the fixed-$a$ sequence the microscopic law and its amplitude are fixed. On the second sequence we fix the shape of the distribution as a function of the jointly rescaled actions. Its particle number is
$N_\star\alpha^3$ by~\eqref{act:number}. The crossing concerns the local family through $u_\star$. Continuation from the branch of Theorem~\ref{act:seed} is a separate question.

\Needspace{15\baselineskip}
\section{Two equilibria with the same distribution in physical actions}
\index{action-based distribution function!nonuniqueness}
\index{binding energy!on the action family}
Fix a scale slightly below its critical value. The two nearby stars at this scale have the same particle number, and their masses agree to first order in the scale deficit. The first law distinguishes them at the next order because the factor $\Xi$ takes different values on the two branches.

\begin{theorem}[The two branches at fixed scale]\label{actnew:split}
On the family of Theorem~\ref{act:realized}, $\alpha$, $N$, $M$ and
$b$ have nondegenerate local maxima at the selected star. Put
\mbox{$A=-M_{ss}(0)/(2\Xi_0)>0$}. For every sufficiently small $\varepsilon>0$
the scale $1-\varepsilon$ occurs exactly twice locally, at
$s_-<0<s_+$. All Casimirs and angular Casimirs agree at the two stars. Their masses satisfy
\[
 M(s_\pm)=M(0)-\Xi_0\varepsilon
             \mp\frac{2}{3\sqrt A}\varepsilon^{3/2}
             +o(\varepsilon^{3/2}).
\]
The lighter star has higher fractional binding energy and no growing
radial mode. The heavier star has one.
\end{theorem}
\begin{proof}
Use the coordinate $s=\Xi-\Xi_0$ from Sect.~\ref{actnew:sec:act}. Differentiating $b=1-M/N$ with $N=N_\star\alpha^3$, $\dot M=\Xi\dot\alpha$ and $\alpha\Xi=3M-2\mathcal P_{\rm tr}$ gives
\[
 \dot b=\frac{2\mathcal P_{\rm tr}}{\alpha N}\dot\alpha,\qquad
 b_{ss}(0)=\frac{2\mathcal P_{\rm tr}(0)}{N_\star\Xi_0}M_{ss}(0)<0 .
\]
The same first law gives $\dot\alpha=-2As+o(|s|)$, hence
$1-\alpha=As^2+o(s^2)$. These two expansions give strict monotonicity
on either side, the four maxima and
$s_\pm=\pm\sqrt{\varepsilon/A}+o(\sqrt\varepsilon)$.
Since $\Xi-\Xi_0=s$ exactly,
\[
 M(s)-M(0)-\Xi_0(\alpha(s)-1)
    =\int_0^s t\dot\alpha(t)\,dt=-\tfrac{2}{3} As^3+o(|s|^3).
\]
Substituting the leading terms of $s_\pm$ gives the splitting. The common term $-\Xi_0\varepsilon$ is exact, so the quadratic expansion of the scale suffices.

For every angular Casimir with integrable density and $\chi(0,L)=0$, the orbit measure in
\eqref{actnew:labels} gives
\[
 \mathcal C_\chi=8\pi^3\alpha^3
       \int\chi(\Fref(J,K),\alpha^2 K)\,dJ\,dK .
\]
Both stars therefore have identical values, including $N$. Their
binding energies are ordered oppositely to their masses. Since $\zeta'(0)<0$, the heavier star at $s_-$ lies on the side $\zeta>0$ and has one growing radial mode by Theorem~\ref{act:realized}. The lighter star at $s_+$ lies on the side $\zeta<0$ and has none.
\end{proof}

\Needspace{23\baselineskip}
\section{Sharp growth at the critical star}
\index{linear evolution!quadratic growth}
At the critical star both bounds of Theorem~\ref{lin:stability-levels} are sharp. The chain through $y_*$ extends one step further in $X$ than in $H$.

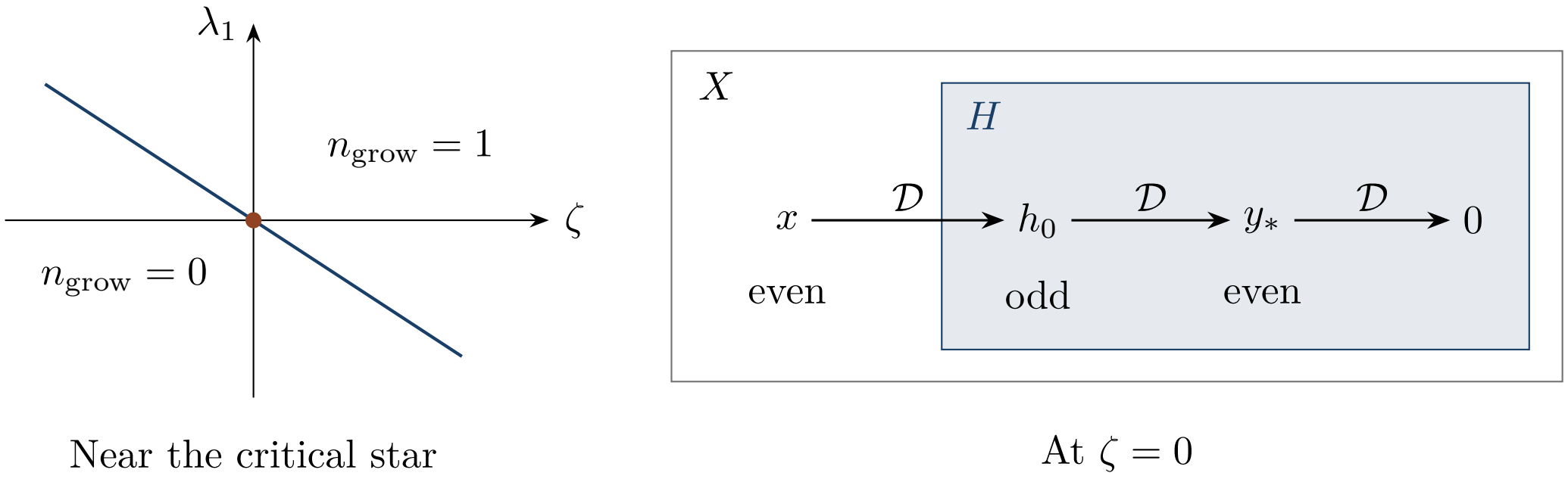
\begin{figure}[H]
\centering
\begin{tikzpicture}[>=Stealth,x=1cm,y=1cm,font=\small]
 \draw[->] (0,0)--(4.75,0) node[right] {$\zeta$};
 \draw[->] (2.17,-1.55)--(2.17,1.72) node[left] {$\lambda_1$};
 \draw[linkblue,thick] (.35,1.19)--(3.99,-1.19);
 \fill[EVaccent] (2.17,0) circle(2pt);
 \node at (1.04,-.5) {$n_{\rm grow}=0$};
 \node at (3.54,.62) {$n_{\rm grow}=1$};
 \node at (2.17,-2.04) {Near the critical star};
 \draw[EVguide] (5.82,-1.41) rectangle (13.6,1.48);
 \node[anchor=north west] at (5.92,1.43) {$X$};
 \filldraw[fill=EVpale,draw=linkblue] (8.18,-1.13) rectangle (13.31,1.20);
 \node[anchor=north west,text=linkblue] at (8.25,1.17) {$H$};
 \foreach \x/\symb/\key in {6.83/x/xx,9.02/{h_0}/hh,10.98/{y_*}/yy,12.82/0/zz}{
    \node[inner sep=3pt] (\key) at (\x,0) {$\symb$};
 }
 \foreach \p/\q in {xx/hh,hh/yy,yy/zz}{
    \draw[->,semithick] (\p)--(\q) node[midway,above,inner sep=2pt] {$\mathcal D$};
 }
 \node at (6.83,-.65) {even};
 \node at (9.02,-.65) {odd};
 \node at (10.98,-.65) {even};
 \node at (9.71,-2.04) {At $\zeta=0$};
\end{tikzpicture}
\caption{The lowest pulsation eigenvalue crosses zero with negative slope in $\zeta$ (schematic). At $\zeta=0$ the data $h_0$ and $x$ give the terms $t y_*$ and $t^2 y_*/2$, respectively.}
\label{act:chain-figure}
\end{figure}

\begin{corollary}\label{actnew:chain}
At the selected star the norms of the linearized group on the accessible
space and on the full kinetic space are respectively comparable to
$1+|t|$ and $1+t^2$.
\end{corollary}
\begin{proof}
The upper bounds follow from Theorem~\ref{lin:stability-levels}. We identify each vector with its nonzero parity component. In $H$ we already have
\[
 \mathcal D y_*=0,\qquad \mathcal D h_0=y_*.
\]
To extend the chain in $X$, recall from Proposition~\ref{actnew:modes} that $\BB_-$ is injective with closed range. Since $\BB_+=-\BB_-^*$, the closed range theorem gives an even $p\in D(\BB)$ such that $\BB_+p=h_0$.

On the full even space the spectral subspace of $\LL$ below $1/16$ has dimension at most one by Lemma~\ref{actnew:gap}. The negative direction in~\eqref{actnew:neg} forces its sole eigenvalue to be negative. Hence $\LL$ is
invertible. Set $x=\LL^{-1}p$. The domain inclusion for
$I-\LL$ in Chapter~\ref{ch:evolution} gives
$x=p+(I-\LL)x\in D(\BB)$. Hence
\[
 \mathcal D x=\BB\LL x=h_0,\qquad
 Q[x,y_*]=(p,\BB_-h_0)_X=-\|h_0\|_X^2 .
\]
Since $y_*$ lies in the radical of $Q|_H$, the nonzero pairing shows that $x\notin H$.

The two initial data give the exact solutions
\[
 U(t)h_0=h_0+t y_*,\qquad
 U(t)x=x+t h_0+\frac{t^2}{2}y_*.
\]
Dividing by $t$ and $t^2$, respectively, gives the nonzero limits $y_*$ and $y_*/2$ as $|t|\to\infty$. These yield the lower bounds for large $|t|$. On bounded intervals the static vector gives a lower bound of one for both norms.

The chain in Figure~\ref{act:chain-figure} cannot extend further. Every solution of $\mathcal D z=h_0$ has the same nonzero pairing with $y_*$ under $Q$, whereas every vector in the range of $\mathcal D$ belongs to~$H$.
\end{proof}

\endgroup

\chapter*{Concluding Remarks}
\addcontentsline{toc}{chapter}{Concluding Remarks}
\markboth{Concluding Remarks}{}

The mass and the binding energy of an isolated cluster are conserved during its evolution. Yet both can vary along a sequence of equilibria. A turning-point principle links the geometry of this sequence to the motion of an individual star.

Consider the critical star in Chapter~\ref{ch:critical}. The linearized equations at this star are the same whichever sequence we follow. Why does the mass decrease along the fixed-$a$ sequence and attain a strict local maximum along the other? The tangent at fixed~$a$ changes the mass to first order. The tangent obtained by rescaling the actions is an accessible static mode. At the same scale on the two sides of the turn, the stars have identical angular Casimirs, yet only the heavier one has a growing radial mode.

The fixed-number graphs of Chapter~\ref{fp:chapter} show why the two scalar constraints alone cannot settle the question. At the first binding maximum the tangent preserves mass and particle number to first order but changes an angular Casimir. The energy form restricted to the dynamically accessible subspace thus has a positive lower bound on the unit sphere that persists beyond the maximum.

\paragraph{Three questions about the first maximum.}
For $k=5/4$, does the central depth of the critical star in Chapter~\ref{ch:critical} coincide with the onset of radial instability along the fixed-$a$ sequence? One would need to bridge the interval between the region of proved stability and the short interval containing that star. A bound strictly below one on the largest field eigenvalue throughout the intervening interval, followed by a derivative of fixed strict sign for $a_*$ on the critical interval, would settle the question.

For the King law at prescribed particle number, can we continue the weak-field branch to a first maximum? A zero of $N_a$ may prevent us from using the central depth as a coordinate while the level curve itself remains regular.

For the law in Chapter~\ref{ch:early}, how much can we smooth the two energy layers while retaining a dynamically accessible perturbation of negative energy before the first peak? Quantitative control of the smoothing width would give a specific smooth example with certified parameters.

\index{orbital stability!nonlinear dynamics}
How long can a collisionless cluster retain its structure under
nonlinear evolution? Individual particles may travel far while the
macroscopic appearance changes very little.
Under assumptions on the maximum and local regularity of the orbital
period, Had\v{z}i\'c, Rein, and Straub~\cite[Thm.~8.15]{HRS2022}
found a linear oscillation mode in certain polytropic Vlasov--Poisson shells. In sufficiently light Newtonian shells around a point mass, when all particles have angular momenta of the same magnitude, the cutoff exponent can determine whether oscillations persist or linear damping occurs~\cite[Thm.~1.2]{HRSS2025}.
Near a Schwarzschild black hole, Eo~\cite[Thms.~1.1 and~1.4]{Eo2026}
proved linear phase mixing and obtained a nonlinear estimate on a time interval whose length depends on the size of the initial data.

\index{axisymmetry!rotating equilibria}
How does stability change under nonspherical perturbations or
when the star itself rotates? Andr\'easson, Kunze, and Rein~\cite{AKRrotating2014}
constructed stationary axisymmetric Einstein--Vlasov equilibria with
nonzero total angular momentum. For a survey see Ames and
Andr\'easson~\cite[Sects.~2--3]{AmesAndreasson2024}.

We return to the observation with which we began. A spherical star has zero total angular momentum, but each particle conserves its own angular momentum. The distinction matters even for radial motion. On the fixed-number graphs of Chapter~\ref{fp:chapter}, at the first binding maximum a single conserved integral involving both the phase density and the angular momentum can exclude the tangent to the sequence of equilibria.

\appendix
\chapter[Weak-Field Estimates and Polytropic Endpoints]{Weak-Field Estimates\\and Polytropic Endpoints}\label{app:weak-inputs}
The weak-field argument in Chapter~\ref{ch:weak-backgrounds} requires control of two limits as the central potential tends to zero. The first concerns derivatives of observables at a moving vacuum surface. The second concerns the norm of a gravitational field operator on a moving phase-space support. We prove both limits in the first two sections, using the normalization of Sect.~\ref{weak:normalize}. They provide the endpoint estimates used in Proposition~\ref{weak:observables} and Theorem~\ref{weak:seed}.

\section{Moments and the matter surface}\label{app:sec:moments}
\index{Lane--Emden limit!matter moments}

Write $\Psi_a(\eta)=\eta\psi_a(\eta)$ in the occupied region, with
\begin{equation*}
 \psi_a(\eta)=\frac{1}{c_1}\int_0^1\Phi'(ta\eta)\,\dd t,\qquad
 \psi_0(\eta)=1\,.
\end{equation*}
Fix a sufficiently small compact interval $0\leqslant a\leqslant a_0$ on which $\Phi$ is analytic and increasing on the range of its argument. For $y>0$ let $h=e^y-1$ and $d=1-e^{-y}$. The substitution $\epsilon_v=1+ht$ reduces the momentum integral to an integral over a fixed interval. For example,
\begin{equation}\label{app:eq:int}
 \rho=4\pi e^{-y}h^{5/2}\int_0^1(1-t)t^{1/2}(1+ht)^2
 (2+ht)^{1/2}\psi_a\bigl(d(1-t)\bigr)\,\dd t\,.
\end{equation}
With $J(t)=(1-t)t^{1/2}(2+ht)^{1/2}\psi_a(d(1-t))$, the other two moments and the difference that enters the binding energy are
\begin{align*}
 n&=4\pi e^{-y}h^{5/2}\int_0^1 J(t)(1+ht)\,\dd t,\\
 \rho-n&=4\pi e^{-y}h^{7/2}\int_0^1 J(t)t(1+ht)\,\dd t,\\
 p&=\tfrac{4\pi}{3}e^{-y}h^{7/2}\int_0^1 J(t)t(2+ht)\,\dd t .
\end{align*}
At $h=0$ we have $\int_0^1(1-t)t^{1/2}\dd t=4/15$ and $\int_0^1(1-t)t^{3/2}\dd t=4/35$. Put $n_0=5/2$, $c_\rho=16\pi\sqrt{2}/15$ and $\ell=(4\pi c_\rho)^{-1/2}$. Integration of the leading terms gives
\begin{equation}\label{app:eq:moments}
 \begin{alignedat}{2}
  \rho&=c_\rho y^{n_0}H_\rho,\qquad\quad & n&=c_\rho y^{n_0}H_n,\\
  p&=\frac{c_\rho y^{n_0+1}}{n_0+1}H_p,\qquad\quad &
  \rho-n&=\frac{3c_\rho y^{n_0+1}}{2(n_0+1)}H_d\,.
 \end{alignedat}
\end{equation}
Each $H=H(y,a)$ is analytic near the matter side of $y=0$ and satisfies $H(0,a)=1$. Indeed $h/y$ is analytic there, and the factors multiplying the fixed integrable endpoint weights in~\eqref{app:eq:int} are analytic on a common neighbourhood of the parameter rectangle.

Put $r=\ell\kappa^{-3/4}s$, $m=\ell\kappa^{1/4}P$, and $y=\kappa\theta$. The interior equations are
\begin{equation}\label{app:eq:scaled}
 P'=s^2\theta^{n_0}H_\rho,\qquad
 \theta'=-\frac{P+\kappa s^3\theta^{n_0+1}H_p/(n_0+1)}{s^2(1-2\kappa P/s)},\qquad (P(0),\theta(0))=(0,1)\,,
\end{equation}
with factors evaluated at $(\kappa\theta,a)$. For $1/2\leqslant u\leqslant3/2$ set $F(u)=u^{n_0}H_\rho(\kappa u,a)$ and $G(u)=u^{n_0+1}H_p(\kappa u,a)/(n_0+1)$. These functions and their first derivatives are uniformly bounded. For a trial function $u$ on $[0,h_0]$ put
\[
 P_u(s)=\int_0^s t^2 F(u(t))\,\dd t,\quad
 A_u=P_u/s^2+\kappa sG(u),\quad D_u=1-2\kappa P_u/s.
\]
Then $|P_u(s)|\leqslant Cs^3$, $|A_u(s)|\leqslant Cs$ and $D_u\geqslant1/2$ for small $h_0$. Writing $d_{uv}=\|u-v\|_\infty$, we obtain
\begin{equation*}
 \begin{alignedat}{2}
  |P_u-P_v|&\leqslant Cs^3d_{uv},\qquad\quad &
  |D_u^{-1}-D_v^{-1}|&=\frac{2\kappa|P_u-P_v|}{sD_uD_v}\leqslant Cs^2d_{uv},\\
  |A_u-A_v|&\leqslant Cs d_{uv},\qquad\quad &
  |A_u/D_u-A_v/D_v|&\leqslant C(s+s^3)d_{uv}.
 \end{alignedat}
\end{equation*}
Thus $\mathcal T u(s)=1-\int_0^s A_u/D_u\,\dd t$ stays within $Ch_0^2$ of one and $\|\mathcal T u-\mathcal T v\|_\infty\leqslant Ch_0^2 d_{uv}$. For $b=\kappa,a$, differentiating the fixed-point equation gives $(I-D_u\mathcal T)\partial_b\theta=\partial_b\mathcal T$, where the derivative on the right is taken with the trial function fixed. The inverse has norm at most $(1-Ch_0^2)^{-1}$. This is the implicit function argument in the space of continuous functions~\cite[Sect.~15.1]{DeimlingNFA}. Away from the centre we use differentiable dependence for regular initial value problems~\cite[Theorem~2.11]{TeschlODE}. Zero extension of the matter moments is $C^1$ across the surface.

At $\kappa=0$ write $(P_0,\theta_0)$ for the Lane--Emden solution. If $\theta_0$ stayed positive, monotonicity would give $P_0(s)\geqslant s^3\theta_0(s)^{n_0}/3$. Integrating $-\theta_0'=P_0/s^2$ gives $\theta_0(s)\leqslant C s^{-2/(n_0-1)}$ for large $s$. In particular $\theta_0$ tends to zero, and integrating its derivative from $s$ to infinity also gives $\theta_0(s)\geqslant P_0(1)/s$ for $s\geqslant1$. The two estimates contradict $2/(n_0-1)>1$. At the finite first zero $s_1$ of $\theta_0$, one has $P_1=P_0(s_1)>0$ and $\theta_0'(s_1)=-P_1/s_1^2$. The implicit function theorem thus yields a transverse $C^1$ surface $S(\kappa,a)$ near $s_1$. Uniformity in $a$ follows from the compact parameter interval and the common limiting solution.

Inserting these variables into the normalized number integral gives $\mathcal N=\kappa^{1/4}V_0$, where
\begin{equation*}
 V_0=\ell\int_0^{S(\kappa,a)}
       \frac{s^2\theta^{n_0}H_n}{\sqrt{1-2\kappa P/s}}\,\dd s,
 \qquad V_0(0,a)=\ell P_1=:V_{00}\,.
\end{equation*}
In $N-M=4\pi\int r^2[(e^\lambda-1)n-(\rho-n)]\,\dd r$, extract $\ell\kappa^{5/4}$ by~\eqref{app:eq:moments}. The remaining integral is $C^1$ up to $\kappa=0$. In fact, if $D=1-2\kappa P/s$, then
\[
 \frac{\mathcal N-\mathcal M}{\ell\kappa^{5/4}}
 =\int_0^{S(\kappa,a)}s^2\left[
 \frac{2(P/s)\theta^{n_0}H_n}{\sqrt D(1+\sqrt D)}
 -\frac{3\theta^{n_0+1}H_d}{2(n_0+1)}\right]\dd s ,
\]
where $\mathcal M$ is the normalized mass. Here $(D^{-1/2}-1)/\kappa=2(P/s)/[\sqrt D(1+\sqrt D)]$. Since the integrand vanishes at the moving endpoint, the boundary term proportional to $\partial_b S$ vanishes for either parameter $b$. The endpoint value of the integral is
\begin{equation*}
 \int_0^{s_1}sP_0\theta_0^{n_0}\,\dd s
   -\frac{3}{2(n_0+1)}\int_0^{s_1}s^2\theta_0^{n_0+1}\,\dd s
 =\frac{3}{2(n_0+1)}\int_0^{s_1}s^2\theta_0^{n_0+1}\,\dd s>0\,.
\end{equation*}
The equality uses $P_0=-s^2\theta_0'$ and the vanishing of $s^3\theta_0^{n_0+1}$ at both ends. Dividing by $\mathcal N$ gives the factorization $B=\kappa W_0$, with a common strictly positive $W_{00}$.

At a positive central parameter choose a regular interior level $y_*>0$. On a short radial interval the integral equation at the centre remains uniformly contractive for parameters in a small complex neighbourhood of their positive real values. The holomorphic Picard iterates and the analytic interior flow therefore give analytic data at $y_*$. In the outer layer use $y$ as the independent variable, writing $N(r)$ for the particle number inside radius $r$. On $[0,y_*]$ the equations are
\begin{equation*}
 r_y=-\frac{r(r-2m)}{m+4\pi r^3p},\qquad
 m_y=4\pi r^2\rho r_y,\qquad N_y=4\pi r^2e^\lambda n r_y\,.
\end{equation*}
On a neighbourhood of the regular solution their coefficients are continuous in $y$, analytic in the dependent variables and in $a$, and their denominators stay away from zero. We use the Picard argument for analytic dependence~\cite[proof of Theorem~4.2]{TeschlODE} componentwise, keeping $y$ real. Each iterate is holomorphic in the initial data and parameters, since integration is over a fixed real interval. On finitely many successive short intervals the iterates converge locally uniformly on a common complex neighbourhood, giving analytic endpoint values. Matching to the exterior then gives analytic $E_0=\sqrt{1-2M/R}$. This proves analyticity of the observables at positive parameter values despite the fractional powers of the density at the vacuum interface.

\section{Convergence on the mass constraint}\label{app:sec:seed}
\index{coercivity!Newtonian mass constraint}

In the Newtonian ball $\Omega_0=\{(x,u):|u|^2<2Y(|x|)\}$ let $Y(r)=\theta_0(r/\ell)$ and $R_0=\ell s_1$. At a prescribed density change $\sigma$, projection onto velocity-independent perturbations gives $g=\sigma/\rho_Y$ on the occupied velocity ball, whose volume is $\rho_Y=c_\rho n_0Y^{n_0-1}$. The complementary perturbation contributes its squared norm to the energy. For the enclosed variation $m$ with $m'=4\pi r^2\sigma$, the remaining energy is~\eqref{weak:newtonian-form}.

To estimate the boundary terms in the square identity, put $p_0=(4\pi r^2\rho_Y)^{-1}$ and $z=4\pi r^3\rho$. Then $p_0z'=3Y/n_0+rY'$ and $Y''+2Y'/r=-4\pi\rho$ give
\begin{equation*}
 -(p_0z')'-z/r^2=(1-3/n_0)Y'>0\qquad (0<r<R_0)\,.
\end{equation*}
On a truncated interval the boundary term is $[p_0z'm^2/z]$. For $I_r=(0,r)$ near the centre and $I_r=(r,R_0)$ near the surface, Cauchy--Schwarz gives
\[
 |m(r)|^2\leqslant \int_{I_r}p_0|m'|^2\,\dd t\int_{I_r}4\pi t^2\rho_Y(t)\,\dd t .
\]
The first factor tends to zero. Since $Y(0)=1$ and $Y(r)\asymp R_0-r$ at the surface, the second factor is $O(r^3)$ or $O((R_0-r)^{n_0})$, respectively. In the same two limits,
\[
 \left|\frac{p_0z'}{z}\right|
 =\frac{|3Y/n_0+rY'|}{4\pi r^3c_\rho Y^{n_0}}
 =\begin{cases}O(r^{-3}),&r\downarrow0,\\
 O((R_0-r)^{-n_0}),&r\uparrow R_0.
 \end{cases}
\] Thus both boundary terms vanish and the form is strictly positive on each nonzero mass-preserving perturbation. The limiting field map $g\mapsto m_g(r)/r$ is Hilbert--Schmidt. For every target radius $r>0$ the integral of its squared kernel over phase space is
\[
 r^{-2}\iint_{\Omega_0}\mathbf1_{|x|<r}\,dx\,du
 =\frac{4\pi}{r^2}\int_0^{\min(r,R_0)}s^2\rho_Y(s)\,ds
 \leqslant C\min(r,r^{-2}).
\] The compressed energy operator is the identity minus a compact self-adjoint operator on the mass kernel. Its strict positivity gives a positive spectral gap.

To transfer the gap, use $x=\kappa^{-3/4}z_1$, $v=\sqrt\kappa\,u$ and $g=\kappa G$. The scaled spatial radius $\kappa^{3/4}r$ includes the factor $\ell$ from~\eqref{app:eq:scaled}. The phase volume acquires a factor $\kappa^{-3/4}$ and $m_g(\kappa^{-3/4}s)$ a factor $\kappa^{1/4}$. The squared kinetic norm and the field term both acquire the factor $\kappa^{5/4}$.

Write $q_\kappa=-\partial_E f$ for the normalized star, extended by zero off its rescaled support. On a fixed bounded box in phase space, set $G=\sqrt{q_\kappa}\,e^{-\lambda_\kappa/2}h$ on the occupied subset. Extend the energy form by the identity on the unused directions. The scaled field map on $h$ has kernel
\begin{equation*}
 \mathbf1_{|z_1|<s}\,
 \frac{e^{(\mu_\kappa(s)+3\lambda_\kappa(s))/2}
       \sqrt{1+2s\partial_s\mu_\kappa(s)}}{s}\,
 \sqrt{1+\kappa|u|^2}\,\sqrt{q_\kappa(z_1,u)}\,
 e^{-\lambda_\kappa(|z_1|)/2}\,.
\end{equation*}
The rescaled metric functions tend uniformly to zero, and $s\partial_s\mu_\kappa=O(\kappa)$ by the scaled equations and vacuum matching. In the notation of~\eqref{app:eq:scaled} the radial coordinates of occupied phase points satisfy $|z_1|<\ell S(\kappa,a)$, and their rescaled momenta satisfy $|u|^2<(\exp(2\kappa\theta)-1)/\kappa\leqslant(\exp(2\kappa)-1)/\kappa$. The uniform convergence of the scaled potential and surface therefore implies that the occupied sets converge to $\Omega_0$ off its boundary, and $q_\kappa\to\mathbf1_{\Omega_0}$. Indeed, on the occupied region $q_\kappa=\Psi_a'(\eta)/E_0$, where $\eta=O(\kappa)$ and $E_0\to1$. The normalized profile has $\Psi_a'(0+)=1$ uniformly on the compact $a$ interval. After integration over angles and velocities, the square of the kernel times the integration measure is bounded above by
\begin{equation*}
 C s^{-2}\mathbf1_{r_1<\min(s,\bar R)}\,r_1^2\,\dd r_1\,\dd s,
 \qquad r_1=|z_1|\,,
\end{equation*}
where $\bar R$ bounds the scaled supports. Its integral over $0<s<\infty$ is finite. Dominated convergence gives Hilbert--Schmidt convergence along every sequence $\kappa\downarrow0$ with $0\leqslant a\leqslant a_0$, hence uniform convergence in $a$.

Up to a scalar factor the scaled mass gradient is $\sqrt{1+\kappa|u|^2}\sqrt{q_\kappa}e^{-\lambda_\kappa/2}$. It converges in $L^2$ to the nonzero function $\mathbf1_{\Omega_0}$. Writing $e_\kappa$ for this gradient divided by its norm, we have $e_\kappa\to e_0$ and $P_\kappa=I-e_\kappa\otimes e_\kappa$ satisfies $\|P_\kappa-P_0\|\leqslant2\|e_\kappa-e_0\|$. On the fixed box the limiting estimate also controls the unused directions, which contribute their squared norms. If $F_\kappa$ denotes the displayed field map, then
\[
 \|F_\kappa P_\kappa-F_0P_0\|
 \leqslant\|F_\kappa-F_0\|_{\rm HS}+\|F_0\|\,\|P_\kappa-P_0\|\to0.
\]
The optimal lower bound on the unit sphere in the kernel of the mass constraint is $1-\|F_\kappa P_\kappa\|^2$, hence it stays above half its positive limiting value. Restoring the common factor $\kappa^{5/4}$ proves the estimate in the kinetic norm.

\section{Passage and tail matching near the critical polytrope}\label{pol:passage-appendix}
\index{polytrope!return estimates}
Theorem~\ref{pol:successive-components} identifies successive intervals of central depth on which the stars have compact support. Its proof uses two local facts about an orbit near an equilibrium of finite mass and infinite radius with a Keplerian tail. We first work in the physical radial coordinate and use the sign of a mass difference on a distant sphere to determine on which side of the match an outer halo forms. We then pass to Fowler variables and estimate the error uniformly as the time spent near the saddle tends to infinity. In the first argument \(g\) denotes the scalar displacement from the matching set. In the second we use the variables \(w,q_{\mathrm F},z_{\mathrm F}\) and energy \(E_\delta\) of Chapter~\ref{mod:polytropes}.

\subsection*{Matching the core to its tail}
\addcontentsline{toc}{subsection}{Matching the core to its tail}
Fix the amplitude $A_0>0$ throughout.  The result below treats any regular
finite-mass equilibrium of infinite radius with a Keplerian tail and~$3<n=k+3/2<5$. The central depth need not be small. At fixed~$y$ we measure the difference in enclosed mass between the tail and the central solution.  Consequently the argument applies to contacts of higher order as well as to an ordinary transverse endpoint.

\paragraph{The mass difference and its sign}
At such an equilibrium the two exterior integral equations give a parametrization of the finite-mass tails by the weighted contraction in Lemma~\ref{mod:tail-chart}. At a fixed \(3<n<5\) the same proof uses \(\int_L^\infty r^{2-n}dr<\infty\), so \(L\) can be chosen sufficiently large for that star. Use the resulting enthalpy matching, writing its selected tail as $(y_T,m_T)$,
its central solution as $(y_C,m_C)$, and $(Y,Z)=\partial_M(y_T,m_T)$.
The common large section is $r=L$ and $Y(L)>0$.
The physical equations are
\begin{equation}\label{pol:eq:physicalode19}
 m'=4\pi r^2\rho_k(y),\qquad
 y'=-\frac{m/r^2+4\pi rp_k(y)}{1-2m/r}.
\end{equation}
At the matching radius we take the difference of the enclosed masses of the tail and central solutions at equal enthalpy. Near the Plummer match it has the same sign as the conformal mass difference. With this choice of sign,
\begin{equation}\label{pol:eq:matchingg19}
 g(k,\kappa)=m_T(L;k,\widehat M(k,\kappa))-m_C(L;k,\kappa),
 \qquad y_T(L)=y_C(L).
\end{equation}
At a matched star $E_0=1$ and $\mu_T=-y_T$. Away from the matching set, the mass parameter of the selected tail and the mass of a compact star must be distinguished.
\begin{lemma}[Derivative of the mass difference at a match]\label{pol:lem:normalorientation19}
At a matched solution let
$\xi=\partial_\kappa y_C$, $\eta=\partial_\kappa m_C$, and
$A_c=\lim_{r\to\infty}\xi(r)$.  Then
\begin{equation}\label{pol:eq:gAc19}
 g_\kappa=\frac{e^{-\mu_c(L)-\lambda_c(L)}}{Y(L)}A_c.
\end{equation}
More generally, the homogeneous Jacobi solution $(u,v)$ along a reference
Keplerian tail, with $u(L)=0$, $v(L)=-1$, has a finite limit
\begin{equation}\label{pol:eq:normalgamma19}
 \gamma:=\lim_{r\to\infty}u(r)
       =Y(L)e^{\mu_T(L)+\lambda_T(L)}>0.
\end{equation}
These identities are valid throughout $3<n<5$, including the range
where the mass derivative at fixed~$a$ has no finite limit.
\end{lemma}
\begin{proof}
Put $d=1-2m_T/r$.  The homogeneous variational equations along the tail are
\[
 u'=-a u-bv,\qquad v'=c u,
\]
where
\begin{equation}\label{pol:eq:jacobicoeff19}
 a=\frac{4\pi r(\rho+p)}{d}=\mu_T'+\lambda_T',\quad
 b=\frac{1+8\pi r^2p}{r^2d^2},\quad
 c=4\pi r^2\rho_y.
\end{equation}
The Kepler bounds give $a=O(r^{1-n})$, $b=O(r^{-2})$ and
$c=O(r^{3-n})$.  Inserting $v(t)=v(L)+\int_L^t c(s)u(s)\,ds$ and reversing the order of integration gives
\[
 u(r)=u(L)-v(L)\int_L^r b(t)\,dt
  -\int_L^r\left[a(s)+c(s)\int_s^r b(t)\,dt\right]u(s)\,ds .
\]
Here $\int_s^r b(t)\,dt\leqslant C/s$ and $a(s)+Cc(s)/s=O(s^{1-n}+s^{2-n})$ is integrable at infinity for $n>3$. Gronwall's inequality therefore bounds $\sup_{r\geqslant L}|u(r)|$. Returning to the equation for $v$ gives
\[
 |v(r)|\leqslant |v(L)|+C\|u\|_\infty\int_L^r s^{3-n}\,ds
 \leqslant C H_n(r),\qquad H_n(r)=1+\int_L^r s^{3-n}\,ds .
\]
Since $\int_L^\infty t^{-2}H_n(t)\,dt=L^{-1}+\int_L^\infty s^{2-n}\,ds$, both $au$ and $bv$ are integrable. Hence $u$ has a finite limit.
In particular $v/r\to0$.  The same argument applies to the central
Jacobi solution after it reaches $L$.

For $W=uZ-vY$, the two homogeneous systems give $W'=-aW$.
Since $Y\sim1/r$, $Z\to1$, and $v/r\to0$, its limiting value is
$\lim u$.  Moreover
$\int_L^\infty a=-\mu_T(L)-\lambda_T(L)$.
For $(u(L),v(L))=(0,-1)$ this gives \eqref{pol:eq:normalgamma19}.
For the variation~$(\xi,\eta)$ of the regular central solution with respect to~$\kappa$,
$W(L)=e^{-\mu_c(L)-\lambda_c(L)}A_c$.
Differentiating the matched $y$ coordinate gives
$\partial_\kappa\widehat M=\xi(L)/Y(L)$, so
$g_\kappa=Z(L)\xi(L)/Y(L)-\eta(L)=W(L)/Y(L)$.
This proves \eqref{pol:eq:gAc19} without assuming boundedness of $\eta$.
\end{proof}

\subparagraph*{Uniformity convention.}
Choose once and for all a compact parameter box around the reference
$(k_0,M_0)$ with $3<n_-\leqslant n\leqslant n_+<5$ and
$0<M_-\leqslant M\leqslant M_+$. Shrink its central-data neighbourhood to remain
in the matching chart, and then fix a sufficiently large
physical section $L$. The estimates on both sides of the matching set have constants that may depend on this box and $L$. They are independent of the signed mismatch and remain uniform as the surface radius tends to infinity. To use the same exponent throughout the box in the plateau estimate, choose $1<\alpha<(n_--1)/2$. No uniformity is
claimed as $n_-\downarrow3$, $n_+\uparrow5$, or $M_-\downarrow0$.

\paragraph{A region of nearly constant potential for positive mass difference}
\begin{lemma}[Plateau lemma]\label{pol:lem:plateau19}
Work in a sufficiently small compact parameter neighbourhood of a regular
finite-mass Kepler match with $3<n<5$.  Let a central trajectory have
$g>0$ in \eqref{pol:eq:matchingg19}, and compare it on $r\geqslant L$ with its
selected reference tail.  Fix
\[
 1<\alpha<\frac{n-1}{2}
\]
(or one fixed $\alpha$ satisfying this inequality throughout the
parameter neighbourhood), put $R_g=g^{-\alpha}$ and
$\varepsilon=\gamma g$, with $\gamma$ from
\eqref{pol:eq:normalgamma19}.  As $g\downarrow0$, uniformly in that
neighbourhood, the central trajectory remains positive up to $R_g$ and
\begin{equation}\label{pol:eq:plateau19}
 \frac{y_C(R_g)}{\varepsilon}\longrightarrow1,\qquad
 \frac{m_C(R_g)}{\varepsilon R_g}\longrightarrow0.
\end{equation}
In addition, $y_C(r)\leqslant C(r^{-1}+\varepsilon)$ on $L\leqslant r\leqslant R_g$.
The second limit controls the potential of the collapsed core in the
outer scaling, and is stronger than just a small scaled core mass.
\end{lemma}
\begin{proof}
Write $h=y_C-y_T$, $z=m_C-m_T$.  At $L$ they satisfy
$h(L)=0$, $z(L)=-g$.  Let $(u,v)$ be the Jacobi solution in
Lemma~\ref{pol:lem:normalorientation19}.  We prove on $[L,R_g]$ that
\begin{equation}\label{pol:eq:uniformlinear19}
 \sup|h-gu|=o(g),\qquad
 |h|\leqslant Cg,\qquad |z|\leqslant CgH_n(r)+Cg^nr^3.
\end{equation}
All estimates below are uniform after restricting $n$ to a compact
subinterval of $(3,5)$.

For a continuation bootstrap assume $|h|\leqslant C_0g$, positivity of the
trajectory, and $d_C=1-2m_C/r\geqslant1/2$.  The density mean-value estimate
and the exact cutoff expansion imply
\[
 |z(r)|\leqslant g+Cg\int_L^r s^2(s^{-1}+g)^{n-1}\,ds
            \leqslant CgH_n(r)+Cg^nr^3.
\]
Thus $|z|/r=o(1)$ on $[L,R_g]$.  The metric denominator bound improves
for small $g$ because the reference tail has a uniformly small $m_T/r$
after $L$ is chosen large.

Taylor expansion of \eqref{pol:eq:physicalode19} about the reference tail
has the form
\[
 h'=-ah-bz+R_y,\qquad z'=ch+R_m,
\]
with the coefficients \eqref{pol:eq:jacobicoeff19}.  Its remainders obey
\begin{align*}
 |R_m|&\leqslant Cr^2(r^{-1}+g)^{n-2}h^2,\\
 |R_y|&\leqslant C\left[
 r(r^{-1}+g)^{n-1}h^2+(r^{-1}+g)^n|hz|
 +(r^{-3}+(r^{-1}+g)^{n+1}/r)z^2\right].
\end{align*}
Indeed let $B(r,y,m)=-(m/r^2+4\pi rp_k(y))/(1-2m/r)$ and $d_m=1-2m/r$. Its second derivatives in the two unknowns are
\[
 B_{yy}=-\frac{4\pi r p_k''}{d_m},\qquad
 B_{ym}=-\frac{8\pi p_k'}{d_m^2},\qquad
 B_{mm}=-\frac{4(1+8\pi r^2p_k)}{r^3d_m^3}.
\]
In the integral Taylor remainder, evaluate these derivatives at $(y_T+th,m_T+tz)$ for $0\leqslant t\leqslant1$. Both endpoint denominators exceed a fixed positive constant. Throughout the segment, $y\leqslant C(r^{-1}+g)$ and $|p_k^{(j)}(y)|\leqslant C y^{n+1-j}$ for $0\leqslant j\leqslant2$. Substitution in $\int_0^1(1-t)(B_{yy}h^2+2B_{ym}hz+B_{mm}z^2)\,dt$ gives the asserted bound on $R_y$. For $R_m$ the integrand is $4\pi r^2(1-t)\rho_k''(y_T+th)h^2$, with $|\rho_k''(y)|\leqslant C y^{n-2}$.
The same eliminated Volterra equation used in
Lemma~\ref{pol:lem:normalorientation19}, now for $h-gu$ and $z-gv$ with
zero initial data, yields
\[
 \sup_{L\leqslant r\leqslant R_g}|h-gu|
 \leqslant C\left(\int_L^{R_g}|R_y|\,dr
                  +\int_L^{R_g}\frac{|R_m|}{r}\,dr\right).
\]
More explicitly, for $e=h-gu$, variation of the mass equation gives
\[
 e(r)=\int_L^r\!\left[R_y(s)-R_m(s)\int_s^r b(t)\,dt\right]ds
 -\int_L^r\!\left[a(s)+c(s)\int_s^r b(t)\,dt\right]e(s)\,ds .
\]
The bound $\int_s^r b(t)\,dt\leqslant C/s$ controls both the inhomogeneous term and the Gronwall exponent uniformly in $R_g$.
To estimate the mixed term put $B_0=r^{-1}+g$. Since $r\leqslant g^{-\alpha}$
and $2\alpha<n_--1$, we have $r^2B_0^{n+1}\leqslant C$. Thus
\[
 B_0^n|hz|\leqslant Cg^2r^3B_0^{2n}+Cz^2/r^3
              \leqslant Cg^2rB_0^{n-2}+Cz^2/r^3 .
\]
For $L\geqslant1$, $H_n\leqslant H_{n_-}$ and $H_{n_-}^2/r^3$ is integrable
at infinity. The bound on $z$ therefore gives
$\int_L^{R_g}z^2r^{-3}\,dr\leqslant Cg^2+Cg^{2n}R_g^4$.
Combining these estimates bounds the error in the Volterra equation by
\begin{equation}\label{pol:eq:remainderplateau19}
 Cg^2\left[1+\int_L^{R_g}r(r^{-1}+g)^{n-2}\,dr\right]
       +Cg^{2n}R_g^4=o(g).
\end{equation}
To see the uniformity as $n$ passes through $4$, split at $r=g^{-1}$.
The inner contribution is bounded by
\[
 Cg^2\int_L^{1/g}r^{4-n}\,\frac{dr}{r}
 \leqslant Cg^2\log(1/g)\max\{1,g^{n_--4}\}=o(g)
\]
because $n_->3$. The outer contribution is at most
$Cg^n R_g^2\leqslant Cg^{n_--2\alpha}=o(g)$, and
$g^{2n}R_g^4=o(g^2)$ by the same choice of $\alpha$.

Consequently the first bound in \eqref{pol:eq:uniformlinear19} improves the
bootstrap for $C_0>\sup|u|+1$.  Since $u(r)\to\gamma>0$, choose a
fixed larger section $L_1$ on which $u\geqslant\gamma/2$ for $r\geqslant L_1$.
The central solution is positive up to $L_1$ by finite-interval
continuous dependence.  The improved remainder estimate then gives
$h>0$ on $[L_1,R_g]$.  This prevents a matter boundary before $R_g$
and closes the continuation argument.

At $R_g$, $y_T(R_g)/g=O(g^{\alpha-1})\to0$, and
$u(R_g)\to\gamma$, proving the first limit of \eqref{pol:eq:plateau19}.
For the second, use bounded $m_T$ and
\[
 \frac{|z(R_g)|}{gR_g}
 \leqslant C\frac{H_n(R_g)}{R_g}+Cg^{n-1}R_g^2\longrightarrow0.
\]
The reference contribution is $O((gR_g)^{-1})\to0$.
Since $\gamma$ stays bounded above and below by positive constants,
\eqref{pol:eq:plateau19} follows.
\end{proof}

\paragraph{The Newtonian halo and its compact surface}
Let $\vartheta_n$ be the regular Lane--Emden solution
\[
 \vartheta_n''+\frac{2}{x}\vartheta_n'+(\vartheta_n)_+^n=0,
 \qquad \vartheta_n(0)=1,\quad \vartheta_n'(0)=0.
\]
For $3<n<5$ its first zero $X_n$ is finite and simple; put
$U_n=-X_n^2\vartheta_n'(X_n)>0$.

We prove finiteness directly from the Newtonian equation. If $\vartheta>0$ at all radii, set $u=-x^2\vartheta'$.
Monotonicity gives $u\geqslant x^3\vartheta(x)^n/3$, hence
$\vartheta(x)\leqslant Cx^{-2/(n-1)}$ for $x\geqslant1$.
Integration of $u'=x^2\vartheta^n$ then gives
$u\leqslant Cx^{(n-3)/(n-1)}$ because $n>3$.
The exact Pohozaev expression
\[
 \mathcal P=x^3\left(\frac{(\vartheta')^2}{2}
                  +\frac{\vartheta^{n+1}}{n+1}\right)
                 +\frac{x^2}{2}\vartheta\vartheta'
\]
has $\mathcal P(0)=0$ and
$\mathcal P'=(5-n)x^2\vartheta^{n+1}/[2(n+1)]>0$.
But the preceding bounds make every term
$O(x^{(n-5)/(n-1)})\to0$, a contradiction.
At the first zero $u>0$, so $\vartheta'=-u/x^2<0$.
Continuous dependence on the exponent over finite radial intervals and the simplicity of the first zero imply that $X_n,U_n$ vary continuously. The surface estimates are uniform on compact subintervals of $(3,5)$.

\begin{theorem}[Finite radius and divergence of the halo mass in the limit]\label{pol:halo-edge}
In the neighbourhood and conventions of Lemma~\ref{pol:lem:plateau19}, every
central trajectory with sufficiently small $g>0$ is compact.  Define
\[
 \varepsilon=\gamma g,
 \qquad L_\varepsilon=(4\pi c_n\varepsilon^{n-1})^{-1/2},
 \qquad c_n=\lim_{y\downarrow0}\rho_k(y)/y^n.
\]
Then its surface radius, ADM mass and physical particle number satisfy
\begin{equation}\label{pol:eq:haloscales19}
 \frac{R}{L_\varepsilon}\longrightarrow X_n,\qquad
 \frac{M}{\varepsilon L_\varepsilon}\longrightarrow U_n,\qquad
 \frac{N}{\varepsilon L_\varepsilon}\longrightarrow U_n.
\end{equation}
Moreover
\begin{equation}\label{pol:eq:halosurfacecutoff19}
 \frac{1-E_0}{\varepsilon}\longrightarrow\frac{U_n}{X_n}.
\end{equation}
The limits are uniform on sufficiently small compact parameter boxes
inside $3<n<5$, with the corresponding $X_n,U_n$.
In particular $R,M,N\to\infty$ as $g\downarrow0$. Along any such
sequence whose central parameters converge to a given match, the
backgrounds converge locally to the finite-mass equilibrium at that match.
On the full outer matter region one also has
$y_C(r)\leqslant C(r^{-1}+\varepsilon)$, $R\leqslant C L_\varepsilon$,
and a uniform lower bound on $1-2m_C/r$.
As $g\downarrow0$, the outer halo escapes to infinity and the particle number diverges. These estimates leave open whether the leading coefficients of the pressure integral and the binding fraction agree with those for a regular Newtonian star.
\end{theorem}
\begin{proof}
Use $r=L_\varepsilon x$, $y=\varepsilon\Theta$ and
$m=\varepsilon L_\varepsilon U$ outside $R_g$.  Let
$x_g=R_g/L_\varepsilon$.  The choices of $\alpha$ and $\varepsilon$
imply $x_g\to0$.  The plateau lemma gives
\begin{equation}\label{pol:eq:haloinnerdata19}
 \Theta(x_g)\to1,\qquad
 \frac{U(x_g)}{x_g}
      =\frac{m(R_g)}{\varepsilon R_g}\to0.
\end{equation}
Write the exact moment factors as
$\rho(y)=c_n y_+^nG_k(y_+)$ and
$p(y)=c_n y_+^{n+1}H_k(y_+)/(n+1)$, with $G_k(0)=H_k(0)=1$.
The outer equations are
\begin{align*}
 U'&=x^2\Theta_+^nG_k(\varepsilon\Theta_+),\\
 \Theta'&=-\frac{U/x^2+
       \varepsilon x\Theta_+^{n+1}H_k(\varepsilon\Theta_+)/(n+1)}{1-2\varepsilon U/x}.
\end{align*}
They may be continued into vacuum with the positive-part convention.
On any fixed interval $x_g\leqslant x\leqslant X$, monotonicity gives
$\Theta_+\leqslant2$ for small $g$, hence
$U(x)\leqslant U(x_g)+Cx^3$ and
\[
 2\varepsilon U(x)/x
 \leqslant2\varepsilon\{U(x_g)/x_g+CX^2\}\longrightarrow0.
\]
To compare the enthalpies write $u_n(x)=-x^2\vartheta_n'(x)$ and $e(x)=|\Theta(x)-\vartheta_n(x)|$. For fixed $X$, set
\[
 \eta_g=\varepsilon+\sup_{0\leqslant t\leqslant2\varepsilon}|G_k(t)-1|
       +|\Theta(x_g)-\vartheta_n(x_g)|+U(x_g)/x_g+x_g^2 .
\]
All these terms tend to zero by~\eqref{pol:eq:haloinnerdata19}. Since $u_n(x_g)=O(x_g^3)$ and $t\mapsto t_+^n$ is Lipschitz on the occupied range,
\[
 |U(s)-u_n(s)|\leqslant U(x_g)+Cx_g^3+C_X\eta_g s^3
                          +C_X\int_{x_g}^s t^2e(t)\,dt .
\]
In the $\Theta$ equation the pressure contributes at most $C_X\varepsilon$ after integration. The reciprocal factor differs from one by at most $C_X\varepsilon$ since $U(s)/s$ is bounded. It multiplies an integrable force, with
$\int_{x_g}^X U(s)s^{-2}\,ds\leqslant U(x_g)/x_g+C_X$.
Thus integration of the last bound against $s^{-2}\,ds$ gives
\[
 e(x)\leqslant C_X\eta_g+C_X\int_{x_g}^x
 t^2 e(t)\left(\int_t^x s^{-2}ds\right)dt
 \leqslant C_X\eta_g+C_X\int_{x_g}^x t e(t)\,dt .
\]
Gronwall now gives $\sup_{x_g\leqslant x\leqslant X}e(x)\leqslant C_X\eta_g$. Consequently, on each fixed outer interval,
\[
 \Theta\longrightarrow\vartheta_n,\qquad
 U\longrightarrow-x^2\vartheta_n',
\]
with convergence of the derivatives away from $x=0$.  The convergence
extends across the simple Lane--Emden surface by the positive-part
formulation.  The first zero therefore exists and tends to $X_n$;
there is no earlier surface because the central solution was positive
through $R_g$ and the limiting outer solution is positive before $X_n$.
This proves the first two limits of \eqref{pol:eq:haloscales19}.

For particle number, the inner contribution is at most
$C m(R_g)$: the metric denominator has a uniform positive lower
bound on the fixed core by continuous dependence and on the remaining
inner region by the plateau bootstrap, while $\nu\leqslant\rho$.  Dividing
by $\varepsilon L_\varepsilon$ makes it vanish, by
\eqref{pol:eq:haloinnerdata19}.  On the outer region the proper-volume
factor tends uniformly to one and
$\nu(y)/\rho(y)\to1$ uniformly for $0\leqslant y\leqslant2\varepsilon$.
Set $x_R=R/L_\varepsilon$. Using
$4\pi L_\varepsilon^2c_n\varepsilon^{n-1}=1$, the number outside $R_g$, divided by $\varepsilon L_\varepsilon$, equals
\[
 \int_{x_g}^{x_R}x^2\,
    \frac{\nu(\varepsilon\Theta)}{\rho(\varepsilon\Theta)}
    \frac{\Theta^n G_k(\varepsilon\Theta)}{\sqrt{1-2\varepsilon U/x}}\,dx
 \longrightarrow\int_0^{X_n} x^2\vartheta_n^n\,dx=U_n .
\]
The quotient of the moments is taken on the occupied interval and extended to its limiting value one at the endpoint.
Finally Schwarzschild matching yields
$E_0=\sqrt{1-2M/R}$ and the preceding mass-radius limits prove
\eqref{pol:eq:halosurfacecutoff19}.
Since
$\varepsilon L_\varepsilon=(4\pi c_n)^{-1/2}
\varepsilon^{(3-n)/2}\to\infty$, both masses diverge.
\end{proof}

Both the mass and the particle number diverge in this limit. Their difference has a finite limit because the pressure integral outside a large fixed radius becomes small. The following calculation separates this contribution from the effect of the halo on the denominator of~$b$.

\begin{corollary}[Total and fractional binding energies in the halo limit]\label{pol:halo-binding}
At fixed $3<n<5$ on the $g>0$ side of a match let $\mathcal P_c$
be the integrated redshifted pressure of the limiting equilibrium.
As $g\downarrow0$,
\[
 N-M\longrightarrow(k-2)\mathcal P_c,\qquad
 (\varepsilon L_\varepsilon)b\longrightarrow
                (k-2)\mathcal P_c/U_n .
\]
For $k=2$ the leading term vanishes and $b/\varepsilon\to U_n/X_n$.
\end{corollary}
\begin{proof}
For fixed large $B$ use $e^{\mu+\lambda}\leqslant1$, $p\leqslant C y^{n+1}$
and Theorem~\ref{pol:halo-edge}. The pressure outside $B$ is bounded by
\[
 C\int_B^{C L_\varepsilon}r^2(r^{-1}+\varepsilon)^{n+1}\,dr
 \leqslant C'\big(B^{2-n}+\varepsilon^{(5-n)/2}\big).
\]
Local convergence, then $B\to\infty$, gives $\mathcal P\to\mathcal P_c$.
Also $(1-E_0)N=O(\varepsilon^2L_\varepsilon)=o(1)$.
Now $N-M=(1-E_0)N+(k-2)\mathcal P$. Divide by the number scale
in~\eqref{pol:eq:haloscales19}. When $k=2$, $b=1-E_0$ exactly,
so~\eqref{pol:eq:halosurfacecutoff19} applies.
\end{proof}

\Needspace{6\baselineskip}
\paragraph{The bounded-mass side.}
\begin{lemma}[Negative mass difference]\label{pol:finite-edge}
In the same matching neighbourhood, every sufficiently small $g<0$
central trajectory is compact.  Put $h_g=-g>0$, and let $M_T$ denote the
mass parameter of its selected reference tail.  As the central
parameters approach the matched star,
\begin{equation}\label{pol:eq:negativeasymptotics19}
 h_g R\longrightarrow M_c/\gamma_c,\qquad M\longrightarrow M_c,
 \qquad N\longrightarrow N_c.
\end{equation}
In particular this side has bounded physical particle number.  The
radius limit is also uniform in a local matched family, with its
corresponding $M_T/\gamma$.
\end{lemma}
\begin{proof}
The estimates in the plateau proof, before its final positivity
argument, apply with $|g|=h_g$ up to the first surface and any fixed
radius $D/h_g$.  The remainder in \eqref{pol:eq:remainderplateau19}, with
$R=D/h_g$, is $o(h_g)$ uniformly on the chosen parameter box.
Indeed the inner estimate is unchanged and the outer contribution
is at most $C_D h_g^{n_--2}$.  Thus, up to the first surface,
\[
 h=-h_g u+o(h_g),\qquad |h|\leqslant C h_g,\qquad
 |z|\leqslant C h_g H_n(r)+C h_g^n r^3
\]
uniformly to $D/h_g$.  The denominator remains bounded away from zero
by the same bootstrap.  Choose $D>2\sup M_T/\inf\gamma$.
If there were no surface before $D/h_g$, the Kepler expansion and
$u(r)\to\gamma$ would give
\[
 y_C(D/h_g)=h_g(M_T/D-\gamma)+o(h_g)<0,
\]
a contradiction.  Hence a finite first surface exists.
Conversely, the lower bound $y_T\geqslant c/r$ together with $|h|\leqslant C h_g$
and finite-interval positivity gives $R\geqslant c_1/h_g$ for a fixed
$c_1>0$.  Evaluating $y_C(R)=0$ now shows
$M_T/(h_g R)-\gamma=o(1)$; this proves the radius asymptotic.

On $r\leqslant D/h_g$ the mass difference at the surface tends to zero,
because
\[
 h_g H_n(D/h_g)+h_g^n(D/h_g)^3=o(1)\qquad(n>3).
\]
Also $m_T(R)\to M_T$, proving $M\to M_c$.  For particle number,
choose a large fixed $L_1\geqslant L$.  On the exterior region before the
surface, $y_C\leqslant C(r^{-1}+h_g)$, $d_C\geqslant1/2$, and $\nu\leqslant\rho$.
Therefore the particle number outside $L_1$ is at most
\[
 C\int_{L_1}^{D/h_g}r^2(r^{-1}+h_g)^n\,dr
       \leqslant C L_1^{3-n}+C h_g^{n-3}.
\]
The Keplerian tail is also $O(L_1^{3-n})$. By continuous dependence
on $[0,L_1]$ we obtain $N\to N_c$ on letting $h_g\downarrow0$ and
then $L_1\to\infty$.
\end{proof}

\subsection*{The duration and error of a single passage}
\addcontentsline{toc}{subsection}{The duration and error of a single passage}

The time between two crossings can grow without bound as the incoming orbit approaches the stable graph. We need the change of energy over this whole interval. A bound on the integrand times the duration would lose uniformity. We shall compare the incoming part with the tail having the same initial value of $z_{\mathrm F}$ and use the displacement from the graph to estimate the difference.

We fix the sections before taking the small-parameter limit.  To specify
this choice, initially restrict $19/4\leqslant n\leqslant5$, so
\[
 \tfrac{1}{2}\leqslant\alpha\leqslant\tfrac{8}{15},\qquad
 \tfrac{7}{15}\leqslant\beta_{\mathrm F}\leqslant\tfrac{1}{2},
 \qquad \tfrac{7}{8}\leqslant\beta_{\mathrm F}/\alpha\leqslant1.
\]
The functions $G_n,H_n$ and their first three derivatives are bounded
on a common fixed neighbourhood of zero.  Let $C_0$ be a bound for
these functions, the resulting vector-field derivatives, and the local
graph estimates below.  Choose and then keep fixed $a,z_0>0$ such that
$z_0\leqslant a$, the critical orbit crosses $w=a$ twice transversely,
$8az_0<1/4$, and
\begin{equation}\label{pol:eq:neck-box-choice}
 C_0\{(8a)^{15/4}+8az_0\}<1/100.
\end{equation}
We work in $0\leqslant w\leqslant4a$, $0\leqslant q_{\mathrm F}\leqslant2a$, $0\leqslant z_{\mathrm F}\leqslant z_0$.
We may increase $C_0$ and decrease $a,z_0$ once in constructing
the graph. These choices are independent of the displacement, the time spent near the saddle, and the number of returns.  All constants $C_a$
below can depend on this fixed choice.  Only the bounds~$C_J$ and the smallness threshold~$\delta_J$ for the iteration depend on the number of returns~$J$.

\begin{lemma}[Passage near the saddle and estimates for one return]\label{pol:lem:neck20}
In this fixed box, for $0\leqslant\delta\leqslant\delta_0$ and
$0\leqslant z_{\mathrm F}\leqslant z_0$, the positive Keplerian tails that remain in the box for all forward
times form a $C^3$ graph
\begin{equation}\label{pol:eq:stablegraph20}
 w=q_{\mathrm F}+\chi_\delta(q_{\mathrm F},z_{\mathrm F}),\qquad
 0\leqslant\chi_\delta\leqslant C_a(q_{\mathrm F}^{n}+z_{\mathrm F}q_{\mathrm F}^{2}).
\end{equation}
At the downward section $w=a$ write its intersection as
$q_{\mathrm F,s}(a,z;\delta)$, and define
\begin{equation}\label{pol:eq:Delta20}
 \Delta=E_\delta(a,q_{\mathrm F})-
              E_\delta(a,q_{\mathrm F,s}(a,z;\delta)).
\end{equation}
A positive displacement $\Delta$ gives a finite surface.
At $\Delta=0$ the orbit follows the selected finite-mass Keplerian tail.  Negative $\Delta=-h$, with
$0<h<h_0(a)$, gives a positive passage to the upward section $w=a$,
followed by a further downward crossing.  These statements hold for
all such $h$, however small relative to $\delta$.

Let~$T$ be the passage time near the saddle, $P(h,z;\delta)$ the upward $q_{\mathrm F}$,
and $Z(h,z;\delta)$ the upward $z_{\mathrm F}$.  There are constants
$0<\eta<1/8$ and $C_a$ such that
\begin{gather}
 T=\alpha^{-1}\log(1/h)+O_a(1),\qquad
 Z\leqslant C_a zh,\label{pol:eq:neck-z20}\\
 |h\partial_h P|\leqslant C_a h^\eta,\quad
 |\partial_zP|\leqslant C_a,\quad
 |h\partial_h Z|\leqslant C_a zh,\quad |\partial_zZ|\leqslant C_a h.
 \label{pol:eq:neck-P-jets20}
\end{gather}
In particular $P$ tends to the corresponding small unstable-branch
value, uniformly as $(\delta,z,h)\to0$.

For the selected downward tail define
\[
 A_\delta(z)=\int_{T(z)}v^2\,dt,\qquad
 B_\delta(z)=\int_{T(z)}z_{\mathrm F}\mathscr R_\delta\,dt.
\]
Let $\mathcal L$ be the path from one downward section to the next,
and let $z_+$ be its terminal $z_{\mathrm F}$.  The action integral and the relativistic remainder, both corrected for the two tails, are
\begin{align}
 S&=\int_{\mathcal L}v^2\,dt+A_\delta(z_+)-A_\delta(z),\label{pol:eq:completed-action-neck}\\
 R&=\int_{\mathcal L}z_{\mathrm F}\mathscr R_\delta\,dt
                         +B_\delta(z_+)-B_\delta(z).\label{pol:eq:tail-subtracted-neck}
\end{align}
With $\omega(h)=h^\eta(1+|\log h|)$, after reducing $h_0$ if necessary,
\begin{align}
 |S-\mathscr I|&\leqslant C_a\{\delta+z+\omega(h)\},&
 |h\partial_hS|&\leqslant C_a\omega(h),& |\partial_zS|&\leqslant C_a,
 \label{pol:eq:neck-action-jets20}\\
 |R|+|h\partial_hR|&\leqslant C_a z\omega(h),&
 |\partial_zR|&\leqslant C_a\omega(h),& z_+&\leqslant C_a zh.
 \label{pol:eq:neck-cancel-estimate}
\end{align}
Only fixed-$\delta$ derivatives occur here.  In particular, if
$h\in[c\delta,C\delta]$, $z\leqslant C\delta$ and
$|h_\sigma|+|z_\sigma|\leqslant C\delta$, then
\[
 S=\mathscr I+o(1),\quad S_\sigma=o(1),\qquad
 R=o(\delta),\quad R_\sigma=o(\delta),\quad
 z_++|(z_+)_\sigma|=o(\delta).
\]
The value assertions are uniform on $0<h\leqslant C\delta$ without a
lower bound on $h/\delta$.  For derivatives on this larger range the uniform estimates retain
the weight $h$ in $h\partial_h$.
\end{lemma}

\begin{proof}
Measure time from the incoming section, so $t=\log(x/x_{\rm in})$, and abbreviate $q_{\mathrm F},z_{\mathrm F}$ to $q,z$. The small displacement fixes the time spent near the saddle. To control derivatives over this long interval, we use the displacement from the stable graph as an independent variable. We return to elapsed time to compare the relativistic integral with the one along the incoming Keplerian tail.

\emph{Graph and sign.}
The eigenvalues at the origin are $\alpha,-\beta_{\mathrm F},-\alpha$.
For $u=w-q$, the exact equation is
\[
 \dot u=\alpha u-w^nG_n(zw)-zd.
\]
A decaying tail therefore satisfies
\[
 u(t)=\int_t^\infty e^{-\alpha(s-t)}
                   \{w(s)^nG_n(z(s)w(s))+z(s)d(s)\}\,ds.
\]
For prescribed $q(0)=q_0\in(0,2a]$, $z(0)=\zeta$, put $\beta=\beta_{\mathrm F}$, $z(t)=\zeta e^{-\alpha t}$ and $\Phi(w,z)=w^nG_n(zw)$. With $w=q+u$, the other integral equation is
\[
 q(t)=e^{-\beta t}q_0+
            \int_0^t e^{-\beta(t-s)}\Phi(w(s),z(s))\,ds .
\]
Use the norm $\|(q,u)\|_\beta=\sup_{t\geqslant0}e^{\beta t}\max(|q(t)|,|u(t)|)$ on the ball of radius $2q_0$ about zero. On this ball $|w|\leqslant4q_0\leqslant8a$. For two trial pairs on this ball, let $D$ be the norm of their difference. The explicit formula for $d$ below~\eqref{pol:eq:Fowler-energy20} and $1-2zq\geqslant1/2$ give, for $s\geqslant0$,
\begin{align*}
 |\Phi(w_1,z)-\Phi(w_2,z)|
     &\leqslant C q_0^{n-1}e^{-n\beta s}D,\\
 |z\,d(w_1,q_1,z)-z\,d(w_2,q_2,z)|
     &\leqslant C\zeta q_0 e^{-(\alpha+2\beta)s}D .
\end{align*}
Use the $C^3$ extension at zero specified after~\eqref{pol:eq:Fowler-qz20} when evaluating trial pairs. Multiplication by $e^{\beta t}$ and integration against the forward kernel for $q$ and the backward kernel for $u$ bound the norm of the difference of the images by $C(q_0^{n-1}+\zeta q_0)D$. For instance the forward $\Phi$ integral contributes at most $Cq_0^{n-1}D/[(n-1)\beta]$. Both image components other than $e^{-\beta t}q_0$ vanish at the zero trial pair. By~\eqref{pol:eq:neck-box-choice}, after the stated choice of box the map is a contraction into the ball. Its $C^3$ dependence follows by differentiating these two integrals: a derivative of order $j\leqslant3$ of $w_+^n$ on positive $w$ is $O(w^{n-j})$, and each differentiated trial argument supplies the weight $e^{-\beta s}$; differentiation in $\zeta$ supplies $e^{-\alpha s}$ from $z$. The resulting kernels are integrable in the weighted norm and the derivative in $(q,u)$ has norm less than one.

Iteration from $q=e^{-\beta t}q_0$, $u=0$ preserves nonnegativity since $\Phi,d\geqslant0$ on positive arguments. At $t=0$ the backward integral gives $0\leqslant\chi_\delta(q_0,\zeta)=u(0)\leqslant C(q_0^n+\zeta q_0^2)$. To see smooth dependence also at $q_0=0$, take a common ball of radius $4a$ for $0\leqslant q_0\leqslant2a$. The same difference estimates with $2a$ in place of $q_0$ give a uniform contraction there. Uniqueness identifies its fixed point with the one in the smaller ball. At $q_0=0$ the solution is identically zero in $(q,u)$. For $q_0>0$ we have
\[
 e^{\beta t}q(t)\longrightarrow Q=q_0+\int_0^\infty e^{\beta s}\Phi(w(s),z(s))\,ds>0.
\]
The backward integral gives $u(t)=O(q_0^n e^{-n\beta t}+\zeta q_0^2 e^{-(\alpha+2\beta)t})$. Since $q(t)\geqslant q_0e^{-\beta t}$, this estimate gives $u(t)\leqslant q(t)/4$ for the chosen small $a,z_0$. Thus $w\leqslant5q/4$, $\dot q\leqslant-\beta q/2$ and $\dot w<0$. In particular the fixed point satisfies $q\leqslant2a$ and $w\leqslant4a$ at all forward times. Since $x=x_{\rm in}e^t$ and $\alpha+\beta=1$, the two limits in
the original radial variable are
\[
 U=x^\beta q\longrightarrow x_{\rm in}^{\beta}Q,\qquad
 x\theta=x^\beta(q+u)\longrightarrow x_{\rm in}^{\beta}Q .
\]
For $\kappa>0$ the total mass of the matched star is therefore
$M=\kappa\ell x_{\rm in}^{\beta}Q=r_{\rm in}\zeta Q$, where
$r_{\rm in}=\ell x_{\rm in}$ and $\zeta=\kappa x_{\rm in}^{-\alpha}$.

Put $\xi=w-q-\chi_\delta(q,z)$.  Graph invariance gives
\begin{equation}\label{pol:eq:xi20}
 \dot\xi=(\alpha+\mathfrak a)\xi,\qquad
 |\mathfrak a|\leqslant C_a\{(q+|\xi|)^{n-1}+z(q+|\xi|)\}.
\end{equation}
In a sufficiently small box $\alpha+\mathfrak a$ is bounded
below by a positive constant. Thus an orbit remaining in the box
for all forward times must have $\xi=0$.

At $w=a$ write $q_s=q_{\mathrm F,s}(a,z;\delta)$. The graph equation gives
$q_s=a+O(a^n+za^2)$, and the differentiated contraction gives
$1+\chi_q\geqslant1/2$ (see the estimates below).
At a downward crossing $\dot w=\alpha a-q-zd<0$.
Since $q\leqslant2a$, we have $d\leqslant Ca^2$ and hence $q>\alpha a-Cza^2$. It follows that
\[
 q+q_s-2\alpha a\geqslant\beta a-C(a^n+za^2)\geqslant ca,\qquad
 2\Delta=(q-q_s)(q+q_s-2\alpha a).
\]
Thus $\Delta$ has the sign of $q-q_s$, while
$\xi_{\rm in}=a-q-\chi_\delta(q,z)$ has the opposite sign.

At the match $\partial_q E_\delta(a,q_s)=q_s-\alpha a\geqslant ca$.
For $\Delta=-h$ the factorisation above gives $|q-q_s|\leqslant C h/a$.
Choose $h_0(a)>0$ so that for $0<h<h_0(a)$ the entrance lies
on the smooth local branch with $q_{\rm in}-\alpha a\geqslant ca/2$.
There
\[
 \partial_h\xi_{\rm in}
 =\frac{1+\chi_q(q_{\rm in},z)}{q_{\rm in}-\alpha a}.
\]
Integration from $0$ to $h$ gives $\xi_{\rm in}=h\,b(h,z;\delta)$,
where $b$ is bounded above and below by positive constants depending
on $a$ and has bounded first derivatives in $h,z$. In particular
$|h\partial_h\xi_{\rm in}|+|\partial_z\xi_{\rm in}|\leqslant C_a\xi_{\rm in}$.
Equation~\eqref{pol:eq:xi20} preserves the sign of $\xi$, and
$w=q+\chi+\xi>0$ on this return passage.
For the opposite sign, while $w>0$ one has $w\leqslant q+\chi\leqslant2q$,
so $\dot q\leqslant-\beta_{\mathrm F}q/2$ whereas $|\xi|$ grows at
rate at least $\alpha-1/100$.  The equality $w=0$ is therefore
reached inside the box in finite time, and there
$\dot w=-q/(1-2zq)<0$.  This direct sign proof applies also at
$n=5$ or $z=0$, without assigning a physical length scale to
$\kappa=0$.  For physical $3<n<5$ this is the bounded-moment
normal side of Lemma~\ref{pol:finite-edge}.  Zero displacement
stays on the graph.

\emph{Duration-independent integral bound.}
Until a fixed small positive exit value of $\xi$, comparison in the
$q$ equation and \eqref{pol:eq:xi20} gives
\begin{equation}\label{pol:eq:neck-bounds20}
 \begin{gathered}
 \xi_0e^{(\alpha-1/100)t}\leqslant\xi(t)
       \leqslant\xi_0e^{(\alpha+1/100)t},\\
 q(t)\leqslant C_a a e^{-(\beta_{\mathrm F}-1/100)t}+C_a\xi(t)^n,
 \quad z(t)=z e^{-\alpha t}.
\end{gathered}
\end{equation}
Indeed $\Phi_n(q+\chi+\xi,z)\leqslant Cq^n+C\xi^n$ and $Cq^n\leqslant q/100$ in the box, where here $\Phi_n(w,z)=w^nG_n(zw)$. With $\beta_-=\beta_{\mathrm F}-1/100$ and $\alpha_-=\alpha-1/100$, integration gives
\[
 q(t)\leqslant q(0)e^{-\beta_-t}
   +C\xi(t)^n\int_0^t e^{-(\beta_-+n\alpha_-)(t-s)}ds
 \leqslant q(0)e^{-\beta_-t}+\frac{C\xi(t)^n}{\beta_-+n\alpha_-}.
\]  Consequently
\begin{equation}\label{pol:eq:neck-integrable-majorant}
 \int_0^T\{q^{n-1}+\xi^{n-1}+z(t)(q+\xi)\}\,dt
       \leqslant C_a\{a^{n-1}+za\},\quad
 \int_0^T(q^2+\xi^2)\,dt\leqslant C_a a^2.
\end{equation}
For each $p>0$ used here,
\[
 \int_0^T \xi(t)^p\,dt\leqslant \xi(T)^p\int_0^T e^{-p\alpha_-(T-t)}dt
       \leqslant \frac{\xi(T)^p}{p\alpha_-},\qquad
 \int_0^T a^p e^{-p\beta_-t}\,dt\leqslant\frac{a^p}{p\beta_-}.
\]
Apply~\eqref{pol:eq:neck-bounds20} for $p=n-1,2$ while $\xi\leqslant2a$. The remaining integral is bounded by $\int_0^T z(t)(q+\xi)\,dt\leqslant\zeta\sup(q+\xi)/\alpha$, where $\zeta=z(0)$. These estimates hold up to any stopping time in the box with $\xi\leqslant2a$.

To locate the exit, first fix a time large enough that the decaying term in the bound for $q$ is less than $\alpha a/8$. On this fixed interval the trajectory tends in $C^1$ to the strictly decreasing Keplerian tail as $h\downarrow0$. For later times with $\xi\leqslant2a$, the bound for $q$ gives $q<\alpha a/4$ after reducing $a$. Hence $w<a$ while $\xi\leqslant a/2$, and $\dot w=\alpha w-q-zd>0$ for $a/2\leqslant\xi\leqslant2a$ since $w\geqslant\xi$ and $d=O(a^2)$. These bounds keep the orbit in the box until it crosses $w=a$ upwards, exactly once.

Write $\xi_{\rm out}=\xi(T)$ at that crossing. Integrating~\eqref{pol:eq:xi20} gives the exact identity
\begin{equation*}
 e^{-\alpha T}=\frac{\xi_{\rm in}}{\xi_{\rm out}}
                \exp\left(\int_0^T\mathfrak a\,dt\right)\,.
\end{equation*}
By~\eqref{pol:eq:neck-integrable-majorant} the exponent is bounded independently of $T$. Since $\xi_{\rm out}\asymp a$ and $\xi_{\rm in}\asymp_a h$, we have $e^{-\alpha T}\asymp_a h$. This proves~\eqref{pol:eq:neck-z20} with $Z=\zeta e^{-\alpha T}$.

\emph{Variations at fixed $\xi$ and at fixed time.}
Write $\zeta=z_{\rm in}$ for the input value, keeping $z$ for the
coordinate along the orbit, and put $\beta=\beta_{\mathrm F}$.
Throughout the following estimates $\delta$ is fixed.  Set
\[
 w_s=q+\chi_\delta(q,z),\quad
 \Phi_n(w,z)=w^nG_n(zw),\quad
 \mathfrak f=\alpha+\mathfrak a,
\quad \mathfrak Q=-\beta q+\Phi_n(w_s+\xi,z).
\]
The differentiated contraction defining the stable graph gives
\[
 |\chi_q|\leqslant C_a(q^{n-1}+zq),\quad
 |\chi_{qq}|\leqslant C_a(q^{n-2}+z),\quad
 |\chi_z|\leqslant C_aq^2,\quad |\chi_{qz}|\leqslant C_aq.
\]
To obtain these bounds, denote the pair of integral operators above by $\mathcal T$ and its fixed point by $X=(q,u)$. The inverse of $I-\mathcal T_X$ is uniformly bounded in the weighted norm. The free term gives $\|X_{q_0}\|_\beta\leqslant C$, and the explicit factor $z=\zeta e^{-\alpha t}$ gives $\|\mathcal T_\zeta\|_\beta\leqslant C q_0^2$, hence $\|X_\zeta\|_\beta\leqslant Cq_0^2$. For a second derivative the source terms involve $\mathcal T_{XX}$ and $\mathcal T_{X\zeta}$. Their norms are bounded by $C(q_0^{n-2}+\zeta)$ and $Cq_0$, respectively, by differentiating $\Phi$ and $zd$ under the integrals. This proves the second derivative bounds at $t=0$. For $\chi_q$ use the backward component, whose free term is zero and whose first derivative in $X$ has norm at most $C(q_0^{n-1}+\zeta q_0)$.
Graph invariance gives the more precise coefficient identity
\[
 \mathfrak a=-(1+\chi_q)\int_0^1
       \partial_w\Phi_n(w_s+s\xi,z)\,ds
       -z\int_0^1\partial_wd(w_s+s\xi,q,z)\,ds.
\]
The term $2q^2/(1-2zq)$ in $d$ disappears from its $w$ derivative.
Consequently, on the positive neck,
\begin{alignat*}{3}
 |\mathfrak a|&\leqslant C_a(q+\xi)^{n-1},\quad &
 |\mathfrak f_q|&\leqslant C_a(q+\xi)^{n-2},\quad &
 |\mathfrak f_z|&\leqslant C_a(q+\xi)^n,\\
 \mathfrak F&:=\mathfrak Q/\mathfrak f,\quad &
 \mathfrak F_q&=-\beta/\alpha+O_a((q+\xi)^{n-1}),\quad &
 |\mathfrak F_z|&\leqslant C_a(q+\xi)^{n+1}.
\end{alignat*}
All coefficient derivatives in this display hold at fixed $\xi$.

Use $\ell=\log\xi$, $\ell_{\rm in}=\log\xi_{\rm in}$ and
$\tau=\ell-\ell_{\rm in}$. Here and below, equations involving
$\log z$ apply for $\zeta>0$. At $\zeta=0$ both $z$ and its
$h$-derivative vanish identically. We have
\[
 q_\ell=\mathfrak F,\qquad
 (\log z)_\ell=-\alpha/\mathfrak f.
\]
The second equation and~\eqref{pol:eq:neck-integrable-majorant} give
$z(\tau)\leqslant C_a\zeta e^{-\tau}$ and
$\int(q^{n-1}+\xi^{n-1})\,d\tau\leqslant C_a$.

We next describe the outgoing orbit at $z=0$. Take the regular
Lane--Emden solution with central value one. Near $x=0$ its equations
give $\theta=1+O(x^2)$ and $U/x^3=1/3+O(x^2)$, with the same
remainder bounds after one $n$ derivative. Indeed,
$U/x^3=\int_0^1 t^2\theta(xt)^n\,dt$ and $\theta'=-U/x^2$.
Putting $y_0=x^\alpha$ gives
\[
 w=y_0\bigl(1+O(y_0^{n-1})\bigr),\qquad
 q=y_0^n\bigl(1/3+O(y_0^{n-1})\bigr).
\]
Since $\xi=w-q-\chi_\delta(q,0)$ has derivative
$1+O(y_0^{n-1})$ in $y_0$, the unstable graph is
\[
 q=p_\delta(\xi)=\xi^n\bigl(1/3+O(\xi^{n-1})\bigr),\qquad
 |\partial_\delta p_\delta(\xi)|
       \leqslant C_a\xi^n(1+|\log\xi|).
\]
For the derivative, use the fixed weight $e^{s/3}$ in the tail
contraction above, with $s$ denoting elapsed time. Differentiating
the kernels costs at most a factor proportional to the time
difference, and $\partial_n w^n=w^n\log w$ for $w>0$.
The differentiated map at fixed $q_0$ has norm $O(q_0)$ at the
fixed point, so $|\partial_\delta\chi_\delta(q_0,0)|\leqslant Cq_0$.
Differentiating once more in $q_0$ gives
$|\partial_\delta\partial_q\chi_\delta(q_0,0)|\leqslant C$ by the same
kernel bounds, since $w^{n-2}(1+|\log w|)$ is bounded near zero.
Solving for $y_0$ at fixed $\xi$ gives
$|\partial_\delta y_0|\leqslant C_a\xi^n(1+|\log\xi|)$ and hence the stated
bound on $\partial_\delta p_\delta$. In particular the outgoing action
near zero can be differentiated in $\delta$ since its density
$v^2/\mathfrak f$ and its derivative are bounded by
$C_a\xi^2(1+|\log\xi|)$ in the measure $d\xi/\xi$.

For comparison with this graph the difference
$e=q-p_\delta(\xi)$ satisfies a scalar variation-of-constants
formula with homogeneous factor
\[
 \exp\left[-\frac{\beta}{\alpha}(\tau-s)+\int_s^\tau b(u)\,du\right],
 \qquad |b|\leqslant C_a(q+\xi)^{n-1}.
\]
The forcing is $zc$ with $|c|\leqslant C_a(q+\xi)^2$; the stronger bound
for $\mathfrak F_z$ also implies this coarser bound.
Since $\beta/\alpha\geqslant7/8$, we may fix $r_0=3/4$ and obtain
\begin{equation}\label{pol:eq:neck-volterra}
 |e(\tau)|\leqslant C_ae^{-r_0\tau}|e(0)|+
 C_a\zeta\int_0^\tau e^{-r_0(\tau-s)}e^{-s}
                       (q(s)+\xi(s))^2\,ds
 \leqslant C_ae^{-r_0\tau}.
\end{equation}

Let $D_\xi=h\partial_h|_\xi$, and first take $\zeta>0$.
For $Q_D=D_\xi q$ and $V_D=D_\xi\log z$, the exact variational
system, including the moving initial point, is
\begin{equation*}
 \begin{alignedat}{2}
  (Q_D)_\ell&=\mathfrak F_qQ_D+\mathfrak F_z zV_D,\qquad\quad &
  Q_D(\ell_{\rm in})&=h\partial_hq_{\rm in}
                          -\mathfrak F_{\rm in}h\partial_h\ell_{\rm in},\\
  (V_D)_\ell&=\frac{\alpha}{\mathfrak f^2}
                   (\mathfrak f_qQ_D+\mathfrak f_z zV_D),\qquad\quad &
  V_D(\ell_{\rm in})&=\frac{\alpha}{\mathfrak f_{\rm in}}
                                       h\partial_h\ell_{\rm in}.
 \end{alignedat}
\end{equation*}
These initial values are bounded, because
$h\partial_hq_{\rm in}=O_a(h)$ and
$h\partial_h\ell_{\rm in}=O_a(1)$.
Variation of constants for $Q_D$, with its exact diagonal coefficient,
and multiplication by $e^{r_0\tau}$ leave a coupled integral inequality
for $X_1=e^{r_0\tau}|Q_D|$, $X_2=|V_D|$. Writing $W(s)=q(s)+\xi(s)$, the two components satisfy
\begin{align*}
 X_1(\tau)&\leqslant C_a+C_a\int_0^\tau \zeta e^{-(1-r_0)s}W(s)^{n+1} X_2(s)\,ds,\\
 X_2(\tau)&\leqslant C_a+C_a\int_0^\tau
  \big[e^{-r_0s}W(s)^{n-2}X_1(s)+\zeta e^{-s}W(s)^n X_2(s)\big]\,ds .
\end{align*}
Here the integrating factor of $\mathfrak F_q$ is bounded by $C_a e^{-r_0(\tau-s)}$ by the same estimate as in~\eqref{pol:eq:neck-volterra}. Each displayed coefficient has bounded integral independently of the final $\tau$.
The integral form of Gronwall's inequality~\cite[Lemma~2.7]{TeschlODE} therefore yields
\[
 |D_\xi q|\leqslant C_ae^{-r_0\tau},\qquad
 |D_\xi z|\leqslant C_a\zeta e^{-\tau}.
\]
For the input derivative, put $Q_\zeta=\partial_\zeta q|_\xi$ and
$Z_\zeta=\partial_\zeta z|_\xi$.  Differentiating $z$ itself gives
\begin{align*}
 (Q_\zeta)_\ell&=\mathfrak F_qQ_\zeta+\mathfrak F_zZ_\zeta,\\
 (Z_\zeta)_\ell&=
 \left(-\frac{\alpha}{\mathfrak f}
             +\frac{\alpha z\mathfrak f_z}{\mathfrak f^2}\right)Z_\zeta
       +\frac{\alpha z\mathfrak f_q}{\mathfrak f^2}Q_\zeta,\\[2pt]
 Q_\zeta(\ell_{\rm in})&=\partial_\zeta q_{\rm in}
                    -\mathfrak F_{\rm in}\partial_\zeta\ell_{\rm in},\\
 Z_\zeta(\ell_{\rm in})&=1+
      \frac{\alpha\zeta}{\mathfrak f_{\rm in}}
                                      \partial_\zeta\ell_{\rm in}.
\end{align*}
The initial data are bounded since
$\partial_\zeta\ell_{\rm in}=O_a(1)$.
Weight $Q_\zeta$ by $e^{r_0\tau}$ and $Z_\zeta$ by $e^\tau$. The new diagonal coefficient in the second equation is
\begin{equation*}
 1-\frac{\alpha}{\mathfrak f}
       +\frac{\alpha z\mathfrak f_z}{\mathfrak f^2}
       =O_a(W^{n-1})\,.
\end{equation*}
Its integral is bounded by~\eqref{pol:eq:neck-integrable-majorant}. The two off-diagonal coefficients are bounded by $C_a e^{-(1-r_0)\tau}W^{n+1}$ and $C_a\zeta e^{-r_0\tau}W^{n-2}$, respectively. Thus Gronwall gives
\begin{equation}\label{pol:eq:neck-fixed-xi-jets20}
 |\partial_\zeta q|_\xi\leqslant C_ae^{-r_0\tau},\qquad
 |\partial_\zeta z|_\xi\leqslant C_ae^{-\tau}.
\end{equation}
This argument extends to $\zeta=0$ since it uses the equation for $z$ itself. At $\zeta=0$ the derivative $D_\xi z$ vanishes identically.

The time function in this chart is
\[
 t(\xi;h,\zeta)=\int_{\ell_{\rm in}}^{\log\xi}
                                  \frac{d\ell}{\mathfrak f}.
\]
For $\partial_p$ equal to $h\partial_h$ or $\partial_\zeta$, its
fixed-$\xi$ derivative is exactly
\[
 \partial_p t|_\xi=-\frac{\partial_p\ell_{\rm in}}{\mathfrak f_{\rm in}}
 -\int_{\ell_{\rm in}}^{\log\xi}
       \frac{\mathfrak f_q\partial_pq|_\xi
                  +\mathfrak f_z\partial_pz|_\xi}{\mathfrak f^2}\,d\ell.
\]
The integral is uniformly bounded, so
$|h\partial_ht|_\xi+|\partial_\zeta t|_\xi\leqslant C_a$.
For any state coordinate $u$ the conversion to a derivative at fixed
Fowler time is
\begin{equation}\label{pol:eq:neck-derivative-conversion20}
 \partial_pu|_t=\partial_pu|_\xi-\dot u\,\partial_pt|_\xi.
\end{equation}
In particular the fixed-time first variations of $q,\xi,w$ are
uniformly bounded throughout the neck.

At the upward section, $\xi_{\rm out}\asymp_a a$ and
\eqref{pol:eq:neck-volterra} gives
$q=p_\delta(\xi)+O_a(h^{r_0})$.  By decreasing the fixed box and
then $h_0$, one has $\partial_\xi w\geqslant1/2$ there and hence
$\dot w\geqslant c_a>0$.  Implicit differentiation at this fixed-$w$ exit
gives, for either parameter derivative,
\[
 \partial_p\xi_{\rm out}
       =-\frac{\partial_pw|_\xi}{\partial_\xi w},\qquad
 \partial_pT=\partial_pt|_\xi
                      -\frac{\partial_pw|_\xi}{\dot w}.
\]
Since $e^{-\tau_{\rm out}}\leqslant C_ah$, these formulas show
\[
 |h\partial_hT|+|\partial_\zeta T|\leqslant C_a,\qquad
 |h\partial_h\xi_{\rm out}|+|\partial_\zeta\xi_{\rm out}|
                                      \leqslant C_ah^{r_0},
\]
and
\[
 |hP_h|\leqslant C_ah^{r_0},\quad |P_\zeta|\leqslant C_a,
 \qquad |hZ_h|\leqslant C_a\zeta h,\quad |Z_\zeta|\leqslant C_ah.
\]
This proves~\eqref{pol:eq:neck-P-jets20}. Let $P_\delta^0$ denote the value of $q$ on the outgoing orbit at $z=0$ and $w=a$. By~\eqref{pol:eq:neck-volterra} and transversality at $w=a$, $P=P_\delta^0+O_a(h^{r_0})$.

\emph{From the upward crossing to the next downward crossing.}
At $\delta=0$, the orbit starting at $(w,q,z)=(a,P_0^0,0)$ traverses a compact arc of the homoclinic orbit and returns transversely to $w=a$. The inequality $w>a$ between the two crossings and transversality at both ends give a $C^1$ return time $\Theta=\Theta(P,Z,\delta)$ with bounded derivatives for nearby data. The same holds for the action on this arc. For $D=h\partial_h$ the estimates at the upward crossing give $D\Theta=O_a(h^{r_0})$ and $\partial_\zeta\Theta=O_a(1)$. At the next downward section,
\begin{equation*}
 z_+=Z e^{-\alpha\Theta},\qquad
 \partial_p z_+=e^{-\alpha\Theta}
   \bigl(\partial_p Z-\alpha Z\,\partial_p\Theta\bigr)
       \quad(\partial_p\in\{D,\partial_\zeta\})\,.
\end{equation*}
Consequently $z_++|Dz_+|\leqslant C_a\zeta h$ and $|\partial_\zeta z_+|\leqslant C_a h$. When elapsed time is reset to zero here, the next passage begins with precisely this value of $z_+$.

\emph{The action and its moving endpoints.}
On the incoming portion $q\geqslant\xi$, use $q$ as independent variable;
there $-\dot q\geqslant\beta q/2$.  On the outgoing portion $\xi\geqslant q$,
use $\xi$, for which $\dot\xi=\xi\mathfrak f>0$.
The two action densities are
\[
 \mathcal A_{\rm in}=-\frac{v^2}{\mathfrak Q},\qquad
 \mathcal A_{\rm out}=\frac{v^2}{\xi\mathfrak f}.
\]
The incoming logarithmic equations have the form
\[
 \frac{d\log\xi}{d\log q}=-\frac{\alpha}{\beta}+b_1,
 \qquad
 \frac{d\log z}{d\log q}=\frac{\alpha}{\beta}+b_2,
\]
where, with $q$ fixed,
\[
 |b_i|\leqslant C_aq^{n-1},\qquad
 |\partial_\xi b_i|\leqslant C_aq^{n-2},\qquad
 |\partial_zb_i|\leqslant C_aq^n.
\]
Their errors have bounded integrals against $|d\log q|$.
Since $1\leqslant\alpha/\beta\leqslant8/7$, integration gives
\begin{equation}\label{pol:eq:neck-incoming-comparison20}
 c_a h/q\leqslant\xi(q)\leqslant C_a hq^{-8/7}.
\end{equation}
Let $D_q=h\partial_h|_q$.  The equations for
$X=D_q\log\xi$ and $Y=D_q\log z$ are
\[
 \frac{dX}{d\log q}=(\partial_\xi b_1)\xi X
                                  +(\partial_zb_1)zY,
 \qquad
 \frac{dY}{d\log q}=(\partial_\xi b_2)\xi X
                                  +(\partial_zb_2)zY.
\]
The moving entrance gives $X(q_{\rm in})=O_a(1)$ and
$Y(q_{\rm in})=O_a(h)$, because $Dq_{\rm in}=O_a(h)$.
The integrable coefficients first give $|X|+|Y|\leqslant C_a$.
Using \eqref{pol:eq:neck-incoming-comparison20} in the second
equation then improves this to
\[
 |D_q\xi|\leqslant C_a\xi,\qquad |D_qz|\leqslant C_a zh,
\]
since
$\int q^{n-2}\xi\,|d\log q|
 \leqslant C_ah\int_0^{C_aa}q^{n-3-8/7}\,dq\leqslant C_ah$.
For the input derivative at fixed $q$ write $X_\zeta=\partial_\zeta\log\xi$ and $Y_\zeta=\partial_\zeta z$. Denoting differentiation in $\log q$ by a prime and setting $c=\alpha/\beta$, one has
\[
 X_\zeta'= b_{1,\xi}\xi X_\zeta+b_{1,z}Y_\zeta,\qquad
 Y_\zeta'=(c+b_2+zb_{2,z})Y_\zeta+zb_{2,\xi}\xi X_\zeta .
\]
The homogeneous factor from the constant $c>0$ is $(q/q_{\rm in})^c\leqslant1$ in the direction of integration. The remaining coefficients are integrable against $|d\log q|$, using $\xi\leqslant q$ on this part. At the moving entrance $|\partial_\zeta q_{\rm in}|\leqslant C_a$, $\xi_{\rm in}\asymp_a h$, $|\partial_\zeta\xi_{\rm in}|\leqslant C_a h$ and $q_{\rm in}$ is bounded away from zero. Thus the initial values at fixed $q$ are bounded. Gronwall gives, including at $\zeta=0$,
\[
 |\partial_\zeta\xi|_q\leqslant C_a\xi,
 \qquad |\partial_\zeta z|_q\leqslant C_a.
\]
For the selected stable tail, parameterized by $q$ and starting at
the same $w=a,\zeta$, the incoming $z$ coordinate differs by at most
$C_a\zeta h$ on the common $q$ interval.  Indeed, for $\zeta>0$, subtract the two equations for $\log z$. At common $q$ the additional integrand is bounded by
\[
 |b_2(q,\xi,z)-b_2(q,0,z_s)|
 \leqslant C_a q^{n-2}\xi+C_a q^n|z-z_s| .
\]
The integral of the first term is $O_a(h)$, and the change in the initial logarithmic values due to the $O_a(h)$ shift of the entrance is also $O_a(h)$. Since $0<z,z_s\leqslant C_a\zeta$, $|z-z_s|\leqslant C_a\zeta|\log z-\log z_s|$. Gronwall gives $|\log z-\log z_s|\leqslant C_a h$, hence $|z-z_s|\leqslant C_a\zeta h$. At $\zeta=0$ both coordinates vanish.

The common section is crossed exactly once: at $q=\xi$,
\[
 \frac{d}{dt}(q-\xi)=-q+O_a(q^n)<-q/2.
\]
Writing its value as $q_*=\xi_*$,
\eqref{pol:eq:neck-incoming-comparison20} gives
\[
 c_ah^{1/2}\leqslant q_*\leqslant C_ah^{7/15},\qquad
 \int_{q_*}^{q_{\rm in}}\xi(q)\,dq\leqslant C_ah^{13/14}.
\]
Implicit differentiation of $\xi(q_*,h,\zeta)=q_*$, using
$\partial_q\xi<0$, gives
$|h\partial_hq_*|+|\partial_\zeta q_*|\leqslant C_aq_*$.

On the incoming part,
$\mathcal A_{\rm in}=O_a(q)$,
$|\partial_\xi\mathcal A_{\rm in}|\leqslant C_a$ and
$|\partial_z\mathcal A_{\rm in}|\leqslant C_aq^2$.
Let $z_s(q)$ be the $z$ coordinate on the selected stable tail. At fixed $q$ set
\[
 d_{\rm in}(q)=\mathcal A_{\rm in}(q,\xi(q),z(q))
                      -\mathcal A_{\rm in}(q,0,z_s(q)).
\]
The derivative bounds just obtained give
\begin{align*}
 |d_{\rm in}(q)|&\leqslant C_a|\xi(q)|+C_a q^2|z(q)-z_s(q)|
                      \leqslant C_a(\xi+q^2\zeta h),\\
 |D_q d_{\rm in}(q)|&\leqslant C_a|D_q\xi|+C_a q^2|D_qz|
                      \leqslant C_a(\xi+q^2zh).
\end{align*}
The stable tail at fixed $\zeta$ is independent of $h$. For the input derivative, $\partial_\zeta z_s$ is bounded, so $|\partial_\zeta d_{\rm in}|\leqslant C_a(\xi+q^2)$. The first two bounds are integrable with integrals tending to zero by~\eqref{pol:eq:neck-incoming-comparison20} and the bound on $\int_{q_*}^{q_{\rm in}}\xi\,dq$ above.
On the outgoing part,
\[
 |\partial_q\mathcal A_{\rm out}|\leqslant C_a,
 \qquad |\partial_z\mathcal A_{\rm out}|\leqslant C_a\xi^2,
\]
so the fixed-$\xi$ estimates give
\[
 \int_{\xi_*}^{\xi_{\rm out}}
             |D_\xi\mathcal A_{\rm out}|\,d\xi
 \leqslant C_ah^{r_0}\int_{\xi_*}^{C_aa}\xi^{-r_0}\,d\xi
                  +C_a\zeta h\int_{\xi_*}^{C_aa}\xi\,d\xi
 \leqslant C_a(h^{r_0}+\zeta h).
\]
For the input derivative,~\eqref{pol:eq:neck-fixed-xi-jets20} gives $|\partial_\zeta q|_\xi\leqslant C_a(h/\xi)^{r_0}$ and $|\partial_\zeta z|_\xi\leqslant C_a h/\xi$. Hence
\[
 \int_{\xi_*}^{\xi_{\rm out}}|\partial_\zeta\mathcal A_{\rm out}|_\xi\,d\xi
 \leqslant C_a\int_{\xi_*}^{C_a a}
     \big[(h/\xi)^{r_0}+h\xi\big]\,d\xi\leqslant C_a(h^{r_0}+h).
\]
For the moving limits at the common section, both densities are $O_a(q_*)$ and both derivatives of $q_*$ are $O_a(q_*)$. The endpoint contributions are therefore $O_a(q_*^2)$. At the entrance and exit the contributions to $D$ are $O_a(h)$ and $O_a(h^{r_0})$, respectively, and those to $\partial_\zeta$ are bounded.

To identify the limiting action, let $I_{\rm u}(\delta)$ be the action of the outgoing orbit at $z=0$ up to $w=a$, and let $I_{\rm e}(P,Z,\delta)$ be the action on the finite segment up to the next downward crossing. Subtracting the incoming tail leaves
\begin{equation*}
 \int_0^T v^2\,dt-A_\delta(\zeta)=I_{\rm u}(\delta)+O_a(h^{r_0})\,.
\end{equation*}
Indeed the missing stable and unstable pieces below $q_*=\xi_*$ each contribute $O_a(q_*^2)$. Above this section the incoming comparison costs $O_a(h^{13/14}+h)$ including the shift of $q_{\rm in}$. On the outgoing side~\eqref{pol:eq:neck-volterra} and the density derivative bounds give an integrated error $O_a(h^{r_0}+\zeta h)$, including the shift at $w=a$. Here $q_*^2=O_a(h^{14/15})$ and $r_0=3/4$.

Adding the excursion and the next tail gives
\begin{equation*}
 S=I_{\rm u}(\delta)+I_{\rm e}(P_\delta^0,0,\delta)+A_\delta(0)
      +O_a(h^{r_0})\,.
\end{equation*}
The three terms are $C^1$ in $\delta$ by the outgoing density estimate, transversality and the fixed-weight tail contraction. At $\delta=0$ they add up to $\mathscr I$. For the derivatives of $S$, use the integral and endpoint estimates above on the neck. The remaining terms $I_{\rm e}(P,Z,\delta)+A_\delta(z_+)$ have bounded $\partial_\zeta$ derivative and $D$ derivative of order $O_a(h^{r_0})$ by the section estimates. This proves~\eqref{pol:eq:neck-action-jets20}.

\emph{Subtraction of the incoming relativistic integral.}
Write $X_h(t)$ for the neck orbit and $X_s(t)$ for the stable tail starting at the same $w=a$ and $z=\zeta$. They have the same $z(t)=\zeta e^{-\alpha t}$ at every common time. The neck integral minus $B_\delta(\zeta)$ is $\zeta \mathscr J$, where
\begin{align*}
 \mathscr J&=\int_0^T e^{-\alpha t}
       \bigl[\mathscr R_\delta(X_h(t))-\mathscr R_\delta(X_s(t))\bigr]\,dt\\
     &\quad{}-\int_T^\infty e^{-\alpha t}\mathscr R_\delta(X_s(t))\,dt\,.
\end{align*}
This representation remains valid at $\zeta=0$. We first compare the two trajectories while their separation and its derivatives are small. For the rest of the passage the exponential weight controls the integrals.

The initial data and their $\zeta$ derivatives differ by $O_a(h)$, and $Dq_{\rm in}=O_a(h)$. On the fixed box the first and second derivatives of the vector field and of $\mathscr R_\delta$ are bounded. Gronwall applied to the difference of the two flow equations gives $|X_h-X_s|\leqslant C_ahe^{L_0t}$. In the difference of the first variation equations the extra forcing is bounded by $C_a|X_h-X_s|e^{L_0t}$. Thus the bracket in $\mathscr J$ and its two fixed-time derivatives are $O_a(he^{Lt})$ for a fixed $L>2L_0+1$. Put
\begin{equation*}
 T_0=\frac{\log(1/h)}{4(L+2)}\,.
\end{equation*}
For small $h$, $T_0<T$. On $[T_0,T]$ the fixed-time variations of the neck orbit are uniformly bounded by~\eqref{pol:eq:neck-derivative-conversion20}. The weighted tail contraction gives the same bound on the stable orbit for all $t\geqslant0$. We differentiate the original integrals before splitting the estimates at~$T_0$. This avoids any derivative of the auxiliary splitting time. The integral terms for $\mathscr J$ and its two derivatives are bounded by
\begin{equation}\label{pol:eq:neck-tail-residual-majorant}
 C_a\left\{h\int_0^{T_0}e^{(L-\alpha)t}\,dt
                       +\int_{T_0}^{\infty}e^{-\alpha t}\,dt\right\}
 \leqslant C_ah^\eta.
\end{equation}
Here $0<\eta<\min\{1/8,1/[8(L+2)]\}$. Indeed, the two terms are $O_a(h^{3/4})$ and $O_a(h^{1/[8(L+2)]})$, respectively. The stable-tail terms at $T$ cancel, leaving
\begin{equation*}
 e^{-\alpha T}\mathscr R_\delta(X_h(T))\,\partial_p T=O_a(h)
 \qquad(\partial_p\in\{D,\partial_\zeta\})\,.
\end{equation*}
Hence $|\mathscr J|+|D\mathscr J|+|\partial_\zeta \mathscr J|\leqslant C_a h^\eta$.

On the finite segment between crossings the relativistic integral has the form $Z\,b_{\rm e}(P,Z,\delta)$ since the field along it is $Ze^{-\alpha t}$ in elapsed time. The next tail contributes $B_\delta(z_+)=z_+ b_{\rm s}(z_+,\delta)$. Both factors $b_{\rm e},b_{\rm s}$ and their first input derivatives are bounded by transversality and the weighted contraction, respectively. Thus
\begin{equation*}
 R=\zeta \mathscr J+Z\,b_{\rm e}(P,Z,\delta)+z_+ b_{\rm s}(z_+,\delta)\,.
\end{equation*}
The last two summands and their $D$ derivatives are $O_a(\zeta h)$, and their $\zeta$ derivatives are $O_a(h)$. Since $\partial_\zeta(\zeta \mathscr J)=\mathscr J+\zeta\partial_\zeta \mathscr J$, we obtain~\eqref{pol:eq:neck-cancel-estimate} with input $z=\zeta$, uniformly for $0<h<h_0(a)$.
\end{proof}

\section{A Newtonian limit at fixed physical actions}\label{speed:limit}
\index{Newtonian limit!fixed distribution in action variables}
We use the units of Sect.~\ref{speed:scaling}. This limit keeps $\alpha$ and $\mathscr F$ fixed, so the spatial and momentum supports must be controlled in physical variables. The estimates below concern classical, regular, asymptotically flat static solutions, normalized by $\mu(\infty)=0$. Write
\[
 \gamma=c^{-2},\quad p=p_r+2p_T,\quad
 \tau=r\mu',\quad
 A=m+4\pi\gamma r^3p_r,\quad F=e^{\mu+\lambda}.
\]
The static radial momentum equation and the integrated field equation are
\begin{align}
 p_r'&=-(\rho/\gamma+p_r)\mu'+2(p_T-p_r)/r,\nonumber\\
 (FA)'&=4\pi r^2F(\rho+\gamma p).\label{speed:komar}
\end{align}
The first equation follows by testing the stationary transport equation against the radial momentum. To derive the second, differentiate $A$ to obtain
$A'=4\pi r^2(\rho+\gamma p-\tau(\rho+\gamma p_r))$.
Use $F'/F=4\pi\gamma r e^{2\lambda}(\rho+\gamma p_r)$ and
$\tau=\gamma A/(r-2\gamma m)$ to cancel the last term.

\begin{lemma}[The mass deficit~$N-M$ at small momenta]\label{speed:mass}
Assume compact phase support for each star. Let $V$ be the essential supremum of $|v|$ on the occupied set and let $\delta=V^2/c^2$. As $\delta\to0$,
\[
 N-M=\gamma K_{\rm kin}(f)(1+O(\delta)),\qquad
 K_{\rm kin}(f)=\tfrac{1}{2}\iint |v|^2 f\,\dd x\,\dd v .
\]
\end{lemma}
\begin{proof}
Multiplying the radial momentum equation by $4\pi\gamma r^3$ and integrating gives
\begin{equation}\label{speed:local}
 \int_0^r \tau\,\dd m +4\pi\gamma r^3p_r(r)
 \leqslant\gamma\int_{|x|\leqslant r}p\,\dd x\leqslant\min(\delta,1)m(r).
\end{equation}
The discarded term is nonnegative. Since $\tau\geqslant\gamma m/r$, the first term is at least $\gamma m(r)^2/(2r)$. Hence $\gamma m/r\leqslant2\delta$, $A=m(1+O(\delta))$ and $\tau=(\gamma m/r)(1+O(\delta))$. The full identity~\eqref{speed:virial} at $k=3$, with $\gamma p_r\leqslant\delta\rho$, now gives
\[
 \int(\gamma m/r)\,\dd m=(1+O(\delta))\gamma\int p\,\dd x
   =2\gamma K_{\rm kin}(f)(1+O(\delta)).
\]
In the identity
\[
 N-M=\int(e^\lambda-1)\,\dd m
     -\iint e^\lambda(\epsilon_c-1)f\,\dd x\,\dd v
\]
use $e^\lambda-1=(\gamma m/r)(1+O(\delta))$ and
$\epsilon_c-1=\gamma |v|^2/(\epsilon_c+1)$. The two leading coefficients are $2$ and $1$.
\end{proof}

Rein and Rendall~\cite{RR1992Newton} studied the Newtonian limit of the spherical initial value problem. Here we seek compactness of steady states with a prescribed distribution of physical actions. We use the prescription for populating bound orbits first to exclude repeated orbit labels in a compact core and then to identify the limiting distribution. The compactness argument presupposes a sequence of steady states and leaves uniqueness and spectral convergence open.

The bound on the number at bounded actions uses the well containing
each particle. For compactness we also require that almost every occupied action label correspond to exactly one orbit of the reduced radial motion. This is what rules out
a second population in an inner well with labels already realized by
the outer well.

\begin{theorem}[Compactness for an existing sequence]\label{speed:vp}
Let $c_n\to\infty$. Suppose there is a sequence of regular spherical steady states with compact phase support at each $c_n$. Fix $\alpha>0$ and a continuous, nonnegative, compactly supported distribution function in the rescaled action variables $\mathscr F$ with positive integral. On every regular bound orbit prescribe
\[
 f_n=\mathscr F(\mathcal I_n/\alpha,L/\alpha^2).
\]
Assume that almost every occupied point lies on such an orbit and that for almost every $(J,K)$ with $\mathscr F(J,K)>0$ there is exactly one such orbit of the reduced radial motion with physical labels $(\mathcal I_n,L)=(\alpha J,\alpha^2 K)$, counting distinct wells separately. Then $N=\alpha^3N_{\rm ref}$ is fixed. Along a subsequence,
\begin{alignat*}{2}
 U_n=c_n^2\mu_n&\longrightarrow U\quad\text{in }C^1([0,\infty)),\qquad &
 \lambda_n&\longrightarrow0\quad\text{uniformly},\\
 f_n&\longrightarrow f_\infty\quad\text{in }L^q(\dd x\,\dd v)
                    \quad(1\leqslant q<\infty),\qquad &
 c_n^2(N-M_n)&\longrightarrow K_{\rm kin}(f_\infty).
\end{alignat*}
The limit is a weak Vlasov--Poisson steady state with the same action profile. Its distribution vanishes at every nonnegative Newtonian energy.
\end{theorem}
\begin{proof}
All constants below are uniform in $n$ and may depend on the given profile and scale. Suppress the subscript $n$.

\paragraph{Bounds before passing to the weak field.}
Choose $D$ so that $\mathcal I+\sqrt L/2\leqslant D$ on the occupied set. The $k=5$ estimate in the proof of Theorem~\ref{speed:bound} yields $M\leqslant Cc$. Put $g=\gamma m/r$. From~\eqref{speed:local}, $A\leqslant2m$. By~\eqref{speed:komar}, $m\leqslant A$ and $\gamma p\leqslant\rho$,
\[
 m(r)\leqslant 2\int_0^r \frac{F(s)}{F(r)}\,\dd m(s),\qquad
 \frac{F(s)}{F(r)}\leqslant
   \sqrt{\frac{r-2\gamma m(r)}{r-2\gamma m(s)}} .
\]
The ratio bound follows by integrating
$(\log F)'(t)\geqslant\gamma m'(t)/(r-2\gamma m(t))$ for $s\leqslant t\leqslant r$.
Changing variable to $m(s)$ yields $1-z^2\leqslant4z(1-z)$ for
$z=\sqrt{1-2g(r)}$. Thus $g\leqslant4/9$ and $\tau\leqslant8$.

\paragraph{Outer wells.}
Let $\eta=1/16$ and let $a$ be the outermost solution of $g(a)=\eta$, or zero if there is none. Then $a\leqslant C/c$. For $r\geqslant a$, $g\leqslant\eta$, $\tau\leqslant2\eta/(1-2\eta)<1$, and
\[
 D_1=1-2g-\gamma A/r\geqslant3/4 .
\]
The formula for $A'$ gives $A'\geqslant0$ there and $rD_1'\leqslant1-D_1$. The derivative of the effective potential $e^{2\mu}(1+\gamma L/r^2)$ has the sign of $L_c-L$, where
\[
 L_c=rA/D_1,\qquad L_c'\geqslant A(2D_1-1)/D_1^2.
\]
Thus $L_c$ increases strictly once the mass is positive and tends to infinity. In the exterior range the potential increases, or decreases to one minimum and then increases, approaching one from below. A regular bound orbit entering this range has $E<1$.

If $a>0$ and $j=\sqrt L>ca e^{-\mu(a)}$, the effective potential at $a$ exceeds one. The outer well then realizes every positive radial action at this $L$. Indeed the action increases continuously from zero at the minimum and diverges as $E\uparrow1$. At $E=1$ the squared radial momentum in the vacuum tail is bounded below by $2M/r-L/r^2$, so the divergence follows by Fatou's lemma~\cite[Lemma~2.18]{FollandRA}. A positive label in a distinct inner well at the same $j$ would now occur twice. Hence $j\leqslant ca e^{-\mu(a)}$ almost everywhere on occupied points with $r\leqslant a$. Here uniqueness of the occupied orbit holds almost everywhere with respect to~$dJ\,dK$. By the area formula of Sect.~\ref{speed:action}, the preimage in each regular orbit chart of a set of measure zero in action space has phase-space measure zero. A countable cover suffices. At fixed $L$ the critical values of the one-dimensional effective potential form a null set, and one can change variables from $w$ to energy away from $w=0$.

\paragraph{Excluding a concentrated core.}
Choose $r_0=C_0/c>a$ with $C_0$ so large that
$-\mu(r_0)\leqslant 2\gamma M/((1-2\eta)r_0)\leqslant1/4$. Proceed inwards while $r\geqslant a$, $r>0$ and $-\mu\leqslant1$ on $[r,r_0]$. The energy cutoff just proved and the uniform bound on $f$ give $\rho\leqslant Cc^3$ on this interval. Thus $m(s)\leqslant m(r)+Cc^3s^3$. Integrating $\mu'(s)\leqslant 2\gamma m(s)/((1-2\eta)s^2)$ gives
\[
 -\mu(r)\leqslant \tfrac{1}{4}+\frac{2}{1-2\eta}(\eta+Ccr_0^2)<1
\]
for large $c$. Continuity extends the estimate to $a$.

If $a>0$, then $-\mu\leqslant1+8\log(1/\eta)$ on $\eta a\leqslant r\leqslant a$ by the bound on $\tau$. A particle in this shell has apocentre $b_+\geqslant\eta a$. The angular momentum bound gives
\[
 E=e^{\mu(b_+)}\sqrt{1+\gamma L/b_+^2}
       \leqslant\sqrt{1+\exp(2)/\eta^2}.
\]
Hence $\epsilon_c$ is uniformly bounded there and $\rho\leqslant Cc^3$. Since $2\gamma m(\eta a)<\eta a$, we find
$\eta=g(a)\leqslant\eta/2+Cca^2\leqslant\eta/2+C/c$, a contradiction. For large $c$ we have $a=0$, $g\leqslant\eta$, $-\mu(0)\leqslant1$ and $E<1$ on regular occupied orbits. Integrating~\eqref{speed:komar} gives $M\leqslant 2\iint e^\lambda E f\,\dd x\,\dd v\leqslant2N$.

\paragraph{Uniform phase support.}
Since $\epsilon_c$ is bounded, $m(r)\leqslant\min(2N,CV^3r^3)$. Split the integral of $m/r^2$ where the two bounds meet. This yields
\[
 -\mu(0)\leqslant\frac{2\gamma}{1-2\eta}\int_0^\infty\frac{m(r)}{r^2}\,\dd r
 \leqslant C\gamma V,\qquad
 V^2\leqslant c^2(e^{-2\mu(0)}-1)\leqslant C V .
\]
For the spatial support put $B=\pi D$. The action bound gives $r|v|\leqslant B$. Applying~\eqref{speed:masscompare} to all occupied particles gives $M\geqslant\sqrt{8/9}\,N$. From~\eqref{speed:virial} at $k=5$ and $\mu'\geqslant\gamma m/r^2$ one gets $\int rm\,\dd m\leqslant3B^2M$, so the half-mass radius $r_h$ is at most $8B^2/M$. Consider an orbit with $b_+>2r_h$. If it reaches $b_+/2$, energy conservation gives
\[
 |v(b_+/2)|^2\geqslant 2\gamma^{-1}(\mu(b_+)-\mu(b_+/2))\geqslant M/b_+,
\]
whence $b_+\leqslant4B^2/M$. Otherwise at its pericentre $a_->b_+/2$ the effective potential has nonpositive derivative, so
\[
 \gamma M/(2a_-)\leqslant\tau(a_-)\leqslant\gamma L/(a_-^2+\gamma L).
\]
Since $L\leqslant B^2$, again $b_+\leqslant4B^2/M$. The common support radius is therefore bounded by $16B^2/M$ for each star.

\paragraph{Passing the orbit integral to the limit.}
The two support bounds give a common bound on $\rho_n,p_{r,n}$. Since $|m_n'(r)|\leqslant Cr^2$ and the masses are constant outside a common radius, the Arzel\`a--Ascoli theorem on the common radial interval~\cite[Theorem~7.25]{RudinPMA} gives a uniformly convergent subsequence $m_n\to m$. Using $m_n(r)\leqslant Cr^3$ at the centre in~\eqref{speed:field} gives $\lambda_n\to0$ and $U_n'\to m/r^2$ uniformly. The common tail bound $C/r^2$ and normalization at infinity give uniform convergence of $U_n$. Lemma~\ref{speed:mass} gives $m(\infty)=N$.

Fix a phase point with $L>0$ and $w\ne0$, and put $H=U(r)+|v|^2/2$. On compact subintervals of $s>0$ the squared radial momentum of its orbit satisfies
\[
 \frac{(1+\gamma_n|v|^2)e^{2\gamma_n(U_n(r)-U_n(s))}-1}{\gamma_n}
       -\frac{L}{s^2}
 \ \longrightarrow\ 2(H-U(s))-\frac{L}{s^2}
\]
in $C^1$. The Newtonian effective potential has a single minimum since its derivative is $(s m(s)-L)/s^3$. For $H<0$ the two enclosing roots are simple. Their convergence and dominated convergence in the action integral give
\[
 \mathcal I_n\to\mathcal I_{\rm VP}
   =\frac{1}{\pi}\int_{s_-}^{s_+}\sqrt{2(H-U(s))-L/s^2}\,\dd s .
\]
For $H\geqslant0$ the limiting squared momentum stays positive from $r$ to any fixed larger radius. Choose that radius beyond the common support. Invariance along orbits gives $f_n=0$ eventually at the chosen point. The prescription for populating bound orbits and continuity of $\mathscr F$ now imply almost everywhere convergence to $\mathscr F(\mathcal I_{\rm VP}/\alpha,L/\alpha^2)$ for $H<0$, with zero elsewhere. The common compact support gives the stated $L^q$ convergence and permits passage to $\Delta U=4\pi\int f_\infty\,\dd v$. Bounded radial density gives a Lipschitz force by the mass formula. The limiting distribution is invariant along the volume-preserving Newtonian flow, hence is a weak steady state. Lemma~\ref{speed:mass} gives the asserted mass-deficit limit.
\end{proof}

\chapter{Weighted Spaces and Closed Operators}\label{app:operators}

Two different limits occur in the stability proof. For a fixed star we approximate a perturbation and its transport derivative by smooth interior data and their derivatives. As the star varies, we need norm convergence of the field operators and of a finite collection of linear constraints. The first limit concerns an unbounded operator. The second can be taken in ordinary $L^2$ after a change of weight. We specify the measure in each construction.

\section{Weighted spaces on moving supports}\label{ops:weights}
\index{kinetic norm!moving supports}

For a star indexed by $\tau$, let $q_\tau=-\partial_E f_\tau>0$ on $\Omega_\tau$, with zero extension off that set. Write $X_\tau=L^2_{\sph}(\Omega_\tau,e^{\lambda_\tau}/q_\tau)$, with underlying measure $dx\,dv$. On a fixed bounded rotation-invariant box $\mathcal D$ containing all nearby supports, consider $\mathcal Z=L^2_{\sph}(\mathcal D,dx\,dv)$. The change of weight
\begin{equation}
 h\longmapsto g=\sqrt{q_\tau}\,e^{-\lambda_\tau/2}h
 \label{ops:isometry}
\end{equation}
is unitary from $L^2_{\sph}(\Omega_\tau)$ to $X_\tau$. On the entire box it has kernel $L^2_{\sph}(\mathcal D\setminus\Omega_\tau)$. To represent energies on all of $\mathcal Z$, use $\|h\|^2_{\mathcal Z}-\|\mathcal F_\tau h\|^2$ with the field map transformed by~\eqref{ops:isometry}. A vector supported outside the occupied set contributes its squared norm to the energy and satisfies every transformed homogeneous constraint. This extension preserves the negative index and nullity. The smaller of the original positive lower bound and one is a lower bound for the extended form.

Consider first a continuous family of regular stars with compact matter support and a simple zero of the profile at the cutoff in a positive-parameter neighbourhood. Assume that the metrics and cutoff energies vary continuously and that the profiles and their energy derivatives are jointly continuous in energy and parameter up to the cutoff from the occupied side. The analytic families of Chapters~\ref{ch:weak-backgrounds} and~\ref{fp:chapter} have this property. On a compact parameter interval the common box then gives a uniform bound for $q_\tau$ on the occupied sets. Off the limiting cutoff the extended weights converge pointwise, so the local moments converge by dominated convergence. The Riesz representative of the mass differential on $\mathcal Z$ is
\begin{equation*}
 d_\tau=\epsv\sqrt{q_\tau}\,e^{-\lambda_\tau/2},
\end{equation*}
with zero extension. Parameter convergence gives $d_\tau\to d_0$ pointwise off the cutoff and in $L^2$ by dominated convergence. For a fixed smooth test function~$\chi(u,L)$, the transformed gradient of~\eqref{co:gradient} is
\[
 k_{\chi,\tau}
 =\sqrt{q_\tau}e^{-\lambda_\tau/2}
     (e^{\lambda_\tau}\chi_u(f_\tau,L)+\epsv V_{\chi,\tau}).
\]
Formula~\eqref{co:potential} integrates over $s\leqslant\bar R$, $|v|\leqslant\bar v$ for common $\bar R,\bar v$. Its integrand is uniformly bounded there and converges almost everywhere, so $V_{\chi,\tau}(r)\to V_{\chi,0}(r)$. Thus $|k_{\chi,\tau}-k_{\chi,0}|^2\leqslant C\mathbf1_{\mathcal D}$ and $\|k_{\chi,\tau}-k_{\chi,0}\|_2\to0$, including the number gradient given by $\chi(u,L)=u$. The indicator of the cutoff converges almost everywhere since the level $E=E_0$ has phase volume zero. At fixed $x$ it is a sphere in momentum space, a singleton, or empty.

The projections given by multiplication by the indicators of two occupied sets can differ by one in operator norm even if the symmetric difference has arbitrarily small positive measure. To see this, test their difference on a unit vector supported in the symmetric difference. We therefore project onto the common kernel of finitely many constraints whose gradients converge in norm. For the mass constraint alone, with nonzero gradient, this projection is
\begin{equation*}
 P_\tau h=h-\frac{(h,d_\tau)}{\|d_\tau\|^2}d_\tau .
\end{equation*}
If $d_\tau\to d_0\ne0$, the formula proves $P_\tau\to P_0$ in norm. For linearly independent limiting gradients, let $D_\tau c=\sum_j c_j k_{j,\tau}$ and $G_\tau=D_\tau^*D_\tau$. Then $\|D_\tau-D_0\|^2\leqslant\sum_j\|k_{j,\tau}-k_{j,0}\|^2$, so $G_\tau\to G_0$. Since $G_0$ is invertible, $G_\tau^{-1}-G_0^{-1}=G_\tau^{-1}(G_0-G_\tau)G_0^{-1}\to0$. Hence $P_\tau=I-D_\tau G_\tau^{-1}D_\tau^*\to P_0$. In normalized weak-field coordinates the same conclusion applies to the rescaled $d_\tau$ of Sect.~\ref{app:sec:seed}; a nonzero scalar multiplier of the gradient changes neither kernel nor projection.

If a cutoff exponent makes $q_\tau$ unbounded near its moving boundary, pointwise convergence alone does not justify this argument. It suffices to have $L^2$ convergence of the transformed gradients outside each fixed boundary layer and a uniform bound on their squared $L^2$ norms inside the layer that tends to zero with its width. For field maps the corresponding requirement concerns their squared kernels in both the radial target and phase variables. If $U_\epsilon$ is such a layer in the integration domain $D$ and $k_\tau$ denotes a transformed gradient or a field kernel, then
\begin{align*}
 \|k_\tau-k_0\|_2^2
 &\leqslant\int_{D\setminus U_\epsilon}|k_\tau-k_0|^2
       +2\int_{U_\epsilon}(|k_\tau|^2+|k_0|^2).
\end{align*}
Take $\limsup_{\tau\to0}$ first, using convergence on the complement, then send $\epsilon\downarrow0$ in the tail bound. For instance, for an isotropic power law with $0<k<1$, the squared mass gradient in~\eqref{ops:isometry} has weight bounded by $C(E_0-E)^{k-1}$ on a compact set of regular backgrounds with bounded positive amplitudes and cutoff energies bounded away from zero. At fixed $r$ the substitution $E=e^\mu\sqrt{1+|v|^2}$ gives $dv=4\pi e^{-2\mu}E|v|\,dE$ after angular integration. The Jacobian is uniformly bounded, even as the ball in momentum space shrinks to a point. The squared norm on $0<E_0-E<\epsilon$ is therefore at most $C\epsilon^k/k$. The same estimate applies to test functions~$\chi(u,L)$ with uniformly bounded factors in the transformed gradient.

\Needspace{7\baselineskip}
\section{Transport domains, compact forms and common realizations}\label{ops:flow}
\index{transport operator!core}

For a fixed star, let $\varphi_t$ be the flow with velocity $e^{-\lambda}(\nabla_v E,-\nabla_x E)$ in the variables $x,v$. Its action on spherical functions is the projected geodesic flow of Chapter~\ref{ch:spherical}. The divergence of $e^\lambda$ times this vector field vanishes by equality of the mixed derivatives of $E$. Along each characteristic the derivative of $E$ vanishes by the Hamiltonian equations and that of $L$ by rotational invariance. Thus the flow preserves $q(E)e^\lambda dx\,dv$ and $E$. A compact subset of the occupied interior lies in an invariant energy truncation $E\leqslant E_0-\delta$. This set is compact because $E_0<1$, $e^\mu\to1$ at infinity and $E$ bounds $|v|$ on bounded spatial sets. Regular Cartesian coefficients at the centre ensure that the flow continues through radial turning points and the centre. These facts give completeness on each truncation and hence throughout $\Omega$.

\begin{proposition}\label{ops:core}
Under the fixed-star regularity assumptions of Chapter~\ref{ch:evolution}, the operators $S(t)u=u\circ\varphi_{-t}$ form a strongly continuous orthogonal group on $Y=L^2_{\sph}(\Omega,q e^\lambda dx\,dv)$. Its generator is the maximal weak operator $T$ of~\eqref{lin:domain}. The smooth compactly supported spherical interior functions form a core for~$T$, that is, they are dense in~$D(T)$ in the graph norm.
\end{proposition}
\begin{proof}
Invariance of the measure gives isometry and the inverse is $S(-t)$. Dominated convergence~\cite[Thm.~2.24]{FollandRA} gives strong continuity on continuous functions of compact support in the interior, and density extends it to all of $Y$. On interior test functions, differentiation gives $-e^{-\lambda}\{\cdot,E\}$. If a vector belongs to the domain of the group generator, differentiate its pairing with any test at zero to get~\eqref{lin:domain}. Conversely, given a weak pair $(u,h)$ satisfying that identity, test against $S(-t)\phi$. The transported test has compact support in the invariant energy truncation. For a $C^1$ flow we approximate it in $C^1$ by smooth spherical tests supported in a slightly larger compact subset of the interior. Differentiating yields $d(S(t)u,\phi)_Y/dt=(S(t)h,\phi)_Y$. Integrating in $t$ and using density gives $S(t)u-u=\int_0^t S(s)h\,ds$ in $Y$. Strong continuity then proves that the group derivative is $h$. After complexification of $Y$, Stone's theorem~\cite[Thm.~5.2]{TeschlQM2009} now gives skew-adjointness of the generator $T$.

For a smooth compactly supported approximate identity $\eta_\epsilon$, put $u_\epsilon=\int\eta_\epsilon(t)S(t)u\,dt$. For $u\in D(T)$,
\[
 Tu_\epsilon=\int\eta_\epsilon(t)S(t)Tu\,dt
             =-\int\eta_\epsilon'(t)S(t)u\,dt .
\]
The first formula gives $u_\epsilon\to u$ in graph norm. For an interior test $v$ and fixed $\epsilon$, the second gives
\[
 \|v_\epsilon-u_\epsilon\|_Y+\|Tv_\epsilon-Tu_\epsilon\|_Y
 \leqslant (\|\eta_\epsilon\|_1+\|\eta_\epsilon'\|_1)\|v-u\|_Y .
\]
Choose $v$ by density for this fixed $\epsilon$. The finite-time images of the support lie in one compact interior set. For a smooth flow the convolution is itself a smooth interior test. For a $C^1$ flow one can first mollify the resulting compactly supported $C^1$ function in Cartesian coordinates and then average over simultaneous rotations of $x$ and $v$. The approximants converge in $C^1$ with supports in a common compact subset of the interior. Since $T$ is first order with bounded coefficients there, this implies graph convergence. This proves the core assertion. The bounded skew metric correction gives the same core for $q^{-1}\mathcal B q$ on $Y$. In $X$ multiplication by $q$ transports this core, also when $q$ has a singular boundary limit.
\end{proof}

The energy cutoff is constant along characteristics. A cutoff that varies along the flow would introduce an extra derivative to estimate. Rein and Straub~\cite{RS2020} proved skew-adjointness of transport along geodesics of the fixed metric with respect to its invariant measure for relativistic isotropic equilibria. For the polytropes of Chapter~\ref{mod:polytropes}, the cutoff factor in $q$ depends only on $E$. It stays bounded above and below on each truncated occupied region, for every fixed positive exponent.

To compare two stars, we estimate the field operators directly. On $\mathcal Z$ define $F_\tau h(s)=\sqrt{c_{{\rm grav},\tau}(s)}\,m_g(s)$, with $g$ from~\eqref{ops:isometry}. Its integral kernel is~\eqref{resp:kernel}. After integration over angles and momentum an upper bound for the squared kernel on a bounded simple-cutoff family is $C s^{-2}r^2\mathbf1_{r<\min(s,\bar R)}$. Integration first in $s$ yields a constant times $r\,dr$ on $0<r<\bar R$, proving integrability both at the centre and at infinity. Pointwise convergence and this majorant imply $\|F_\tau-F_0\|_{\rm HS}\to0$, so that $F_\tau^*F_\tau$ converges in operator norm. For finitely many constraints we can therefore track the optimal lower bound on their common kernel using
\begin{equation*}
 \inf_{P_\tau h=h,\ \|h\|=1}
      \bigl(1-\|F_\tau h\|^2\bigr)=1-\|F_\tau P_\tau\|^2 .
\end{equation*}
Extending by the identity handles any unused directions as above. The argument with finitely many constraints suffices for persistence of the lower bound at the first binding maximum. Comparing the projections onto the full accessible spaces would also require control of $\ker\mathcal B_\tau$ as the orbits vary.

\paragraph{When an even accessible perturbation has an odd generator.}
The closure in $H=\overline{\operatorname{Ran}\mathcal B}$ suffices for the energy criterion. For the local action families one also needs to represent an even accessible perturbation by a single odd generator. We give the fixed-star argument under the orbit and moment assumptions of Chapters~\ref{ch:optimal-lift} and~\ref{ch:actions}. Write $Uu=qu$, $B_Y=U^{-1}\mathcal B U$ and $Y_\pm$ for the two parity sectors. Assume the bounded Volterra factors and complete transport realization of those chapters, and decompose the occupied set into periodic orbits of the reduced radial motion up to a set of zero measure, with time measure on each orbit. The odd sector has zero mean on each orbit by reversal of the radial momentum.

On the even sector define
\begin{equation*}
 (\mathcal J u)(r,w,L)
   =u(r,w,L)-E\int_r^R4\pi s e^{2\lambda(s)}p_{qu}(s)\,ds .
\end{equation*}
For a radial function $h(r)$, $T(Eh)=-e^{2\mu-\lambda}w h'$. Differentiation of the integral gives $B_Yu=T\mathcal J u$ on even core functions. To invert $\mathcal J$, put $u=v+E h$ and require $\mathcal J u=v$. Then $p_{qu}=p_{qv}+(\rho+p_r)h$, so
\begin{equation*}
 h'+(\mu'+\lambda')h=-4\pi r e^{2\lambda}p_{qv},\qquad h(R)=0.
\end{equation*}
Multiplication by $e^{\mu+\lambda}$ gives
\[
 h(r)=e^{-\mu(r)-\lambda(r)}
       \int_r^R4\pi s e^{\mu(s)+3\lambda(s)}p_{qv}(s)\,ds .
\]
Consequently $u=v+Eh=\mathcal Vv$ for the bounded integral transformation~$\mathcal V$ defined before~\eqref{lift:orbit-test}, where~$\mathcal J$ is denoted by~$\mathcal U$. The boundedness of the transformations and of $T(\mathcal J-I)$ extends the identity to the graph domain. In fact both $\mathcal J$ and $\mathcal V$ preserve that domain. Approximation on the core and the derivative bound give~$(\mathcal J-I)Y_+\subset D(T)$, and $\mathcal V-I=-(\mathcal J-I)\mathcal V$ has the same property. Taking adjoints and using skew-adjointness across the two parity sectors now gives
\begin{equation}
 B_Y|_{Y_-}=\mathcal J^*T|_{Y_-}
          =(\mathcal V^*)^{-1}T|_{Y_-},\qquad
 D(B_Y)\cap Y_-=D(T)\cap Y_- .
 \label{ops:oddfactor}
\end{equation}
Indeed the adjoint of $T|_{Y_+}$ is $-T|_{Y_-}$, and the boundedly invertible $\mathcal J$ transports the even graph domain onto itself. In particular $B_Yu=0$ on the odd sector implies $Tu=0$ by invertibility of $\mathcal J^*$. On each regular bound orbit of the reduced radial motion the two points $(r,w,L)$ and $(r,-w,L)$ lie on the same connected component, joined through a turning point. A function constant along the orbit takes equal values on the two legs. An odd function takes opposite values there, so an odd function constant along orbits vanishes almost everywhere.

\paragraph{Which canonical tangents generate the accessible space?}
For a compact isotropic background, let $\mathscr T_{\rm can}$ be the
linear space of tangents in orthonormal momentum coordinates arising from smooth spherically symmetric canonical generating functions supported in the occupied interior away from the centre.
Then
\[
                 \overline{\mathscr T_{\rm can}}^{\,X}=H .
\]
Indeed let $\zeta$ be the pullback of the generating function. For odd $\zeta$,
\eqref{var:generated-g}--\eqref{var:generated-nu} give the tangent
$\mathcal B(q\zeta)$. For even $\zeta$ the metric variation is zero
and the tangent is $qT\zeta=\mathcal B(q\mathcal V\zeta)$, by the
even factorization. The tests $\zeta$ are graph dense in each parity
sector: in the core of Proposition~\ref{ops:core} first cut off near
$L=0$ by an invariant multiplier tending to one almost everywhere.
This also removes $r=0$ on the bounded momentum box. In the resulting
regular chart the change of momentum is $C^1$; smooth approximation
in canonical coordinates, followed by parity projection, gives graph
convergence. Since $\mathcal V$ and its inverse preserve the graph
domain and are bounded there by the closed graph theorem, these two
families are dense in the respective parity ranges. Taking closures
proves the assertion without a bound on periods.

\paragraph{An actual primitive under a period bound.}
Suppose in addition that almost every orbit has period at most $P_{\max}<\infty$. Let $g=qv\in H\cap X_+$ and $b=\mathcal V^*v$. The orbit-average criterion for dynamical accessibility~\eqref{lift:orbit-test} gives zero time mean of $b$ on almost every connected orbit, with the components at given $E,L$ treated separately. Set $\tau=0$ at a turning point and let time increase in the direction of the physical flow, so $T=-\partial_\tau$. On such an orbit of period $P$ let $u$ be the zero-mean primitive of $-b$. It is odd since $b$ is even and has mean zero. Equivalently, its Fourier coefficients at nonzero frequencies are $-P b_n/(2\pi i n)$ and the constant coefficient is zero. On almost every orbit Parseval's identity~\cite[Thm.~5.27]{FollandRA} gives
\[
 \int_0^P |u|^2d\tau
 =P\sum_{n\ne0}\frac{P^2|b_n|^2}{4\pi^2 n^2}
 \leqslant \frac{P_{\max}^2}{4\pi^2}\int_0^P |b|^2d\tau .
\]
Integrating over orbit labels with the invariant measure gives a function $u\in Y_-$ with
\begin{equation*}
 Tu=b,\qquad \|u\|_Y\leqslant \frac{P_{\max}}{2\pi}\|b\|_Y .
\end{equation*}
The derivative identity holds weakly against interior tests by orbitwise integration and Fubini, so $u\in D(T)$. Equation~\eqref{ops:oddfactor} gives $\mathcal B(qu)=g$. This provides a bounded inverse from $H\cap X_+$ to the odd graph domain for this fixed star. If a uniform period bound is unavailable, the parity and skew-adjointness identities still give $\overline{\mathcal B(D(\mathcal B)\cap X_-)}=H\cap X_+$. To see this, approximate a vector on the right by vectors in the range and take their even parts. The closure identity alone gives no bound for an odd primitive.

\Needspace{7\baselineskip}
\section{Phase-preserving displacements in Ipser's variables}\label{ip:generators}
\index{Ipser's criterion!phase-preserving displacements}
Ipser compared variations satisfying the global constraints with those induced by a phase-volume-preserving flow. We refer to the corresponding displacements as \emph{phase-preserving}. We compare his equations (53)--(59) with the transport operator of Sect.~\ref{lin:transport-section} at a compact isotropic equilibrium~\cite[pp.~1107--1108]{Ipser80}. Use unit particle mass, $w=x\cdot v/r$, $\epsv=\sqrt{1+|v|^2}$ and $q=-F_E$ in the occupied region. Ipser uses the opposite metric signature, with time and radial metric exponents $2\mu$ and $2\lambda$. In his signature the corresponding momenta satisfy
\begin{equation*}
 p^0=e^{-\mu}\epsv,\quad p_0=e^\mu\epsv=E,\qquad
 p^r=e^{-\lambda}w,\quad p_r=-e^\lambda w .
\end{equation*}
If $\tau$ is the particle's proper time, then $dt/d\tau=p^0$. For a time-independent function~$h$ the derivative along the background characteristics per unit coordinate time is $e^{-\lambda}\{h,E\}=-Th$ in the convention of Chapter~\ref{ch:evolution}. This conversion fixes the lapse factor in the transport operator.

Take $h$ smooth, spherical, supported in the occupied interior and odd in $w$. Then $p_h=\int w^2 h/\epsv\,dv=0$, while the radial energy flux moment~$j_h=\int w h\,dv$ may be nonzero. Choose the sign of the displacement so that its perturbation is $g=-\mathcal B h$. Substitution in~\eqref{lin:corrected} gives
\begin{equation*}
 g=e^{-\lambda}\{h,E\}
       -4\pi r q e^{2\mu+\lambda}\frac{w^2}{\epsv}j_h .
\end{equation*}
The second term expresses the change in the radial metric. Indeed the integrated mass flux~\eqref{lin:flux} and the radial Einstein constraint give
\begin{equation*}
 m_g(r)=4\pi r^2 e^{\mu-\lambda}j_h(r),\qquad
 2\delta\lambda_g=2e^{2\lambda}m_g/r=8\pi r e^{\mu+\lambda}j_h .
\end{equation*}
The last expression gives the perturbation of Ipser's radial exponent and confirms the sign of the metric term in his equation (55). This calculation uses coordinate time throughout, so it also specifies which energy factor is needed when converting from the proper-time streaming operator.

For a general~$h$, write $w'=x\cdot v'/r$. The same orientation gives
\[
 -\mathcal B h=e^{-\lambda}\{h,E\}
      +4\pi r q e^{2\mu+\lambda}
           \left(w\int\frac{w'^2}{\epsilon_{v'}}h(x,v')\,dv'
                   -\frac{w^2}{\epsv}\int w'h(x,v')\,dv'\right).
\] Skew-adjointness on the domain of Sect.~\ref{ops:flow} gives the closed subspace of dynamically accessible perturbations $H=\overline{\operatorname{Ran}\mathcal B}^{\,X}=(\ker\mathcal B)^{\perp_X}$. Every smooth angular Casimir differential studied in Sect.~\ref{lin:accessible-section} annihilates that range and extends continuously to its closure. At a binding maximum on a fixed-number graph of Chapter~\ref{fp:chapter}, the static tangent lies in $\ker DM\cap\ker DN$. A single angular Casimir differential that is nonzero on this tangent suffices to exclude it from the entire closed space $H$.

\chapter{Validated King Computations}
\label{mod:certificate}

The two King estimates use the same surface values and their parameter derivatives. For all~$a>0$ we follow the rays~$u=ad$ of~\eqref{kingall:ray}. Proposition~\ref{kingall:sign} controls the direction of crossing at every zero of~$S$ and the sign of the remainder~$H$ in~\eqref{kingall:split}. For~$|a-1|\leqslant2^{-10}$ we follow each ray as far as~$\kappa=1044/3125$, where~$S$ is already negative. We then need a lower bound for the sum of the two terms in~\eqref{kingall:split}. Section~\ref{kc:edition-audit} gives this bound using the same radial equations.

\section{The parameter rectangle for all positive King parameters}\label{kingall:static}

\index{interval certificate!all positive King parameters}
The variable $v$ below represents the rescaled enclosed mass.
We use $p$ for momentum, $p_r$ for pressure and $x$ for a radial
coordinate. We now construct the functions in~\eqref{kingall:scale} and prove Proposition~\ref{kingall:sign}. We work on a fixed radial interval. The normalization keeps the denominators regular as the shape parameter and the central depth approach zero. Computing the local difference of energy and number densities directly also avoids subtracting the two total masses at the surface.

\subsection{Matter integrals}

Write~$\rho,\nu,p_r$ for the physical energy density, number density and pressure. Set
\begin{equation*}
 h_0=1-e^{-y}=d(1-x)^2,\qquad k_0=u(1-x)^2,\qquad
 e=1-h_0,\qquad h=h_0/e\,.
\end{equation*}
The centre is~$x=0$ and the surface is~$x=1$. With~$C_0=4\pi\sqrt2 A_0 a d^{5/2}$ define
\begin{equation*}
 R=\rho/C_0,\quad n=\nu/C_0,\quad
 \Delta=(\rho-\nu)/(d C_0),\quad P=p_r/(d C_0),\qquad p_*=dP\,.
\end{equation*}
Put~$\Psi(s)=(e^s-1)/s$, with~$\Psi(0)=1$. The substitution~$\sqrt{1+|p|^2}=1+ht$ gives~$\eta=h_0(1-t)$ and the volume element~$4\pi h^{3/2}t^{1/2}(1+ht)\sqrt{2+ht}\,\dd t$. Consequently
\begingroup\small
\begin{equation}
 \begin{pmatrix}R/(1-x)^5\\ n/(1-x)^5\\ \Delta/(1-x)^7\\P/(1-x)^7\end{pmatrix}
 =
 \int_0^1\frac{t^{1/2}(1-t)\Psi(k_0(1-t))\sqrt{1-h_0(1-t/2)}}{e^2}
 \begin{pmatrix}
 (1+ht)^2\\1+ht\\t(1+ht)/e\\ t(2+ht)/(3e)
 \end{pmatrix}\dd t\,.
 \label{kingall:mom}
\end{equation}
\endgroup
The left side is interpreted by continuity at~$x=1$.

\subsection{Radial equations}

Let~$\ell=\sqrt{d/(4\pi C_0)}$, $s=r/\ell$, $z=x(2-x)$ and~$G_x=2(1-x)/(2-x)$. The enclosed number~$\mathcal N$ and mass~$m$ satisfy
\begin{equation*}
 m'=4\pi r^2\rho,\quad
 \mathcal N'=4\pi r^2\nu(1-2m/r)^{-1/2},\quad
 y'=-\frac{m+4\pi r^3p_r}{r(r-2m)}
\end{equation*}
with derivatives in~$r$. For positive~$x$ use the variables
\begin{equation*}
 s^2=zW,\qquad m=rdzv,\qquad \mathcal N-m=rd^2zZ\,.
\end{equation*}
Set
\begin{equation*}
 D=1-2dzv,\qquad
 U=\frac{2zvn}{\sqrt D(1+\sqrt D)}-\Delta,\qquad
 \Lambda=\frac{D}{e(v+Wp_*)}\,.
\end{equation*}
Indeed~$C_0dU=\nu/\sqrt D-\rho$. For~$\dot f=x\,\dd f/\dd x$ we have~$\dot z=G_xz$, $\dot y=-dG_xz/e$ and~$\dot r/r=G_x\Lambda$. Thus
\begin{equation}
 \begin{aligned}
 \dot W&=G_xW(2\Lambda-1)\,,\\
 \dot v&=G_x\{\Lambda(WR-v)-v\}\,,\\
 \dot Z&=G_x\{\Lambda(WU-Z)-Z\}\,.
 \end{aligned}\label{kingall:outer}
\end{equation}
We obtain~\eqref{kingall:scale} at~$x=1$. For the central equations set~$A=v/W$, $B=Z/W$ and~$C=D/[e(A+p_*)]$. Then~$\Lambda=C/W$ and
\begin{equation}
 \dot W=G_x(2C-W),\qquad
 \dot A=G_x\Lambda(R-3A),\qquad
 \dot B=G_x\Lambda(U-3B)\,.
 \label{kingall:inner}
\end{equation}
At~$x=0$ the data are
\begin{equation}
 A=R/3,\qquad B=-\Delta/3,\qquad W=2/[e(A+p_*)]\,.
 \label{kingall:central}
\end{equation}
These are the regular central values by the mass and number integrals. We switch from~\eqref{kingall:inner} to~\eqref{kingall:outer} at~$x=1/16$.

\section{Validation of the signs}\label{kingall:validation}

Each cell has a real centre~$(d_c,u_c)$ and half-widths~$(h_d,h_u)$. The integration is uniform on the complex bidisk
\begin{equation}
 d=d_c+r_d\xi,\qquad u=u_c+r_u\zeta,\qquad
 r_i=5h_i/4,\quad |\xi|,|\zeta|\leqslant1\,.
 \label{kingall:disk}
\end{equation}
The radial variable remains real, so we can bound~$(1-x)^j$ directly. Enlarging each parameter radius from~$h_i$ to~$5h_i/4$ leaves a distance of at least~$h_i/4$ from the real cell to the corresponding circle. We use this distance in Cauchy's estimates to turn the uniform error in a surface value into bounds for the errors in its first and second derivatives.

\subsection{Holomorphic dependence at the centre}

Write~\eqref{kingall:inner} as~$\dot Y=F(x,Y)$ and subtract the central vector~$Y_0$ in~\eqref{kingall:central}. The denominators at the centre have strictly positive real part by the tests below. The Jacobian~$J=F_Y(0,Y_0)$ is upper triangular with diagonal~$(-1,-3/2,-3/2)$ and only its entry~$J_{12}$ can be nonzero off the diagonal. In fact~$z=0$, $\Lambda=1/2$ and the last two source differences vanish there. For~$w=Y-Y_0$ put~$R_0(x,w)=F(x,Y_0+w)-Jw$. Then~$R_0(0,0)=0$ and~$\partial_w R_0(0,0)=0$. The regular solution satisfies
\begin{equation*}
 w(x)=\int_0^1 t^{-J}R_0(tx,w(tx))\,\frac{\dd t}{t}\,.
\end{equation*}
The explicit triangular form gives~$\|t^{-J}\|\leqslant C_1 t$ uniformly on each compact bidisk. For a sufficiently small ball in the sup norm and a sufficiently short interval in~$x$, the map preserves the ball and its Lipschitz constant is at most~$C_1\sup\|\partial_wR_0\|<1$. Iteration from zero converges uniformly on compact bidisks by the contraction principle~\cite[Thm.~9.23]{RudinPMA}. Applying the uniform limit theorem~\cite[Chap.~2, Thm.~5.2]{SteinShakarchiCA} in each parameter and iterating the Cauchy formula gives joint holomorphy. Every continuous solution with these central values satisfies the integral identity by variation of constants, hence is locally unique. The tube bounds below keep the solution in the analytic domain of the equations until the surface. For real positive parameters uniqueness identifies it with the original star.

\subsection{Matter coefficients and the infinite tail}

The implementation in \texttt{analytic/matter.h} encloses the coefficients of~$h_0^i k_0^j$ in~\eqref{kingall:mom} for~$i+j\leqslant86$. Put~$D_t=1-h_0(1-t/2)$. We use the positive expansion
\begin{equation*}
 \frac{\sqrt{D_t}}{e^2}
 =D_t^{-1/2}\left(e^{-1}+\frac{h_0 t}{2e^2}\right),\qquad
 D_t^{-1/2}=\sum_{i\geqslant0}\frac{\binom{2i}{i}}{8^i}h_0^i(1+(1-t))^i\,.
\end{equation*}
After multiplying by the exponential series and powers of~$e^{-1}$, each integral reduces to~$\mathrm B(3/2+p,2+m)$ for integers~$0\leqslant p\leqslant3$, $m\geqslant0$. For each fixed index the sequence starts at~$1/[(p+3/2)(p+5/2)]$ and the ratio of consecutive terms is~$(m+2)/(m+p+7/2)$.

All coefficients are nonnegative. In the original integrand the nonconstant coefficients of~$\sqrt{D_t}$ are nonpositive. Dropping this factor and evaluating the remaining rational factors at~$t=1$ bounds their coefficients by those of~$(1-h_0)^{-4}$. Thus each coefficient is at most
\begin{equation*}
 \binom{i+3}{3}\frac{\mathrm B(3/2,j+2)}{(j+1)!}\,.
\end{equation*}
The bounds $|h_0|\leqslant r_0=39/100$ and $|k_0|\leqslant r_1=17/2$ hold on every bidisk used here. Write~$a_j=\mathrm B(3/2,j+2)r_1^j/(j+1)!$. Since~$\binom{m+i+3}{3}\leqslant\binom{m+3}{3}\binom{i+3}{3}$ and~$a_{j+1}/a_j=r_1/(j+7/2)$, the omitted sum is bounded by
\begin{equation}
 (1-r_0)^{-4}\left[
 \sum_{j=0}^{87} a_j\binom{90-j}{3}r_0^{87-j}
 +\frac{a_{88}}{1-r_1/(88+7/2)}\right]<2\cdot10^{-24}\,.
 \label{kingall:tail}
\end{equation}
The last comparison uses rational arithmetic in \texttt{analytic/tail.py}.

\subsection{A posteriori bounds for each radial step}

On a step~$x=x_0+h_s\tau$, $0\leqslant\tau\leqslant1$, we work with real polynomials in~$(\tau,\xi,\zeta)$ of total degree at most~$m$ and a uniform absolute error. Let~$\widehat Y$ be a polynomial predictor. We use the Taylor recurrence to construct this polynomial and then calculate the defect independently from all its coefficients, including the initial data. Write~$f$ for the appropriate right side of~\eqref{kingall:inner} or~\eqref{kingall:outer}. The code bounds the components of
\begin{equation*}
 \mathfrak r=\frac{x\partial_\tau\widehat Y-h_s f(x,\widehat Y)}{h_s}\,.
\end{equation*}
The derivative acts on the polynomial alone. Errors inherited at the start enter the initial comparison separately.

In the inner coordinates take the error~$E=Y-\widehat Y$. A nonnegative vector~$b$ specifies a tube~$|E_i|\leqslant b_i$. Enclose the real part of each diagonal Jacobian entry from above by~$M_{ii}$, and the modulus of each off-diagonal entry by~$M_{ij}$. Integrating the Jacobian along the segment from predictor to solution and using the upper right derivative of the modulus gives
\begin{equation}
 xD^+|E_i|\leqslant\sum_j M_{ij}|E_j|+\rho_i,\qquad
 \rho_i\geqslant|\mathfrak r_i|\,.
 \label{kingall:compare}
\end{equation}
In computing the inner Jacobian we use~$U_v=zn/D^{3/2}$ and~$v=WA$. The two combinations~$R-3A$ and~$-\Delta-3B$ are formed at the polynomial level before enclosing their ranges.

For the outer coordinates the first error is relative, $E_1=W/\widehat W-1$. Let~$\omega=1+E_1$, $k=2dz$, $B_*=v+Wp_*$ and evaluate~$\widehat\Lambda$ on the predictor. The exact identity
\begin{equation*}
 \Lambda-\widehat\Lambda
 =-\frac{\widehat\Lambda\widehat W p_*E_1+(k/e+\widehat\Lambda)E_2}{B_*}
\end{equation*}
gives~$\dot E_1=2G_x\omega(\Lambda-\widehat\Lambda)-\omega\mathfrak r_1/\widehat W$. We bound the first row of~\eqref{kingall:compare} from these coefficients and take~$\rho_1\geqslant(1+b_1)|\mathfrak r_1|/|\widehat W|$. For the two remaining rows, the derivatives after factoring out~$G_x$ are
\begin{equation*}
 \begin{pmatrix}
 \widehat W\Lambda(R+p_*)v/B_* &
 k/e-1-(k/e+\Lambda)W(R+p_*)/B_* &0\\
 \widehat W\Lambda(U\cdot v+p_*Z)/B_* &
 \Lambda WU_v-(k/e+\Lambda)(WU-Z)/B_* &-1-\Lambda
 \end{pmatrix}.
\end{equation*}
All entries are enclosed on the full tube. 

To integrate~\eqref{kingall:compare}, use an affine nonnegative envelope~$a(x)$ between prescribed left and trial right radii. Its left value dominates the initial errors. We verify~$a\leqslant b$ and, componentwise,
\begin{equation}
 xa'(x)>Ma(x)+\rho
 \label{kingall:barrier}
\end{equation}
at both ends, which suffices by affinity. On the first step take~$a$ constant, strictly above the errors of the central formulas~\eqref{kingall:central}, and check~$Ma+\rho<0$. A first contact at positive~$x$ is impossible by~\eqref{kingall:compare} and~\eqref{kingall:barrier}. This also handles the singular step since the central solution is continuous. If the envelope starts at equality at a positive radius, strict inequality gives immediate separation. During this argument all inverses and principal roots are taken on disks contained in the right half-plane. Finite bounds and the strict domain checks permit continuation.

At each right endpoint the predictor polynomial is summed in~$\tau$ and the summation error added to the envelope. For a relative error~$e_1$, replacing the reference value by~$W_{\rm new}$ at distance at most~$\sigma$ costs at most~$(1+e_1)\sigma/|W_{\rm new}|$ in additional relative error. The switch at~$1/16$ uses interval products~$WA,WB$ before converting the first error to relative form. At the surface the first error is converted back to an absolute bound.

\subsection{Arithmetic bounds and surface derivatives}

In \path{king.cpp} a model~$(p,\varepsilon)$ satisfies~$|f-p|\leqslant\varepsilon$ on the specified domain. Write~$|p|_1$ for the sum of absolute coefficients. To bound the discarded terms in a product of two models, sum the products of the norms of the homogeneous parts over all pairs of degrees whose sum exceeds~$m$. The remaining input error is at most
\begin{equation*}
 \varepsilon_p(|q|_1+\varepsilon_q)+\varepsilon_q|p|_1\,.
\end{equation*}
For an inverse predictor~$z$ and input model~$f$ with~$\operatorname{Re} f\geqslant l>0$, the error is bounded by~$\|1-fz\|_\infty/l$. For a square-root predictor~$z$ of positive real part the bound is~$\|f-z^2\|_\infty/(\sqrt l+\inf\operatorname{Re} z)$. These use residuals with the same product rule. To form a complex disk with real centre, each pure radial power~$\tau^j$ for~$j>0$ is enclosed by~$1/2$ with radius~$1/2$. All terms with nonzero parameter degree contribute their absolute coefficients to the radius. For a disk of real centre~$c$ and radius~$r<c$, reciprocal and principal square root have radii bounded by~$r/[c(c-r)]$ and~$r/(\sqrt c+\sqrt{c-r})$ about the respective functions of~$c$.

We assume IEEE binary64 arithmetic~\cite[Clauses~3--5 and~7]{IEEE754}, rounding to nearest, gradual underflow and correctly rounded basic operations and square root. The build disables floating-point contraction and fast-math optimizations. Scalar interval operations expand the endpoints by one adjacent float. For polynomial and disk operations we also allow for the following errors.
\begin{itemize}
\item A sum, difference or product of two coefficients incurs at most~$2\cdot10^{-16}$ times the resulting magnitude, apart from underflow. A retained coefficient of total degree~$j$ in a product is a dot product of length at most~$(1+j/3)^3$, by the arithmetic--geometric mean inequality on its three indices incremented by one. The multiplier~$(2+(1+j/3)^3)1.2\cdot10^{-16}$ on the sum of absolute products dominates~$\gamma_{l+1}$ for length~$l$, where~$\gamma_n=n2^{-53}/(1-n2^{-53})$ as in~\cite[Sect.~3.1]{HighamASNA}. The endpoint sum and disk centring use allowances~$4\cdot10^{-15}$ and~$5\cdot10^{-15}$ times the polynomial norm.
\item In~\eqref{kingall:mom} each checked midpoint coefficient has relative radius below~$10^{-13}$. Binomial shifts of~$d,u$ and then~$1-x$ accumulate nonnegative terms, with the radial signs applied at the end. Each retained path uses fewer than~$800$ rounded operations, from at most~$86$ parameter factors, $179$ radial factors and two accumulations of at most~$87$ terms each. The error bound includes~$3\cdot10^{-13}$ times the resulting norm, all discarded positive contributions and the tail in~\eqref{kingall:tail}.
\item Nonnegative errors and norm sums are rounded up with a factor~$1+10^{-9}$ and an additive~$10^{-280}$. The relative margin exceeds~$\gamma_{100000}$ and covers the shorter accumulations between inflations. The additive margin absorbs subnormal absolute losses in the ordinary coefficient sums and products. For the longer matter expansion an absolute underflow error can grow by binomial propagation. Even bounding a parameter shift by~$9^{86}$, a radial shift by~$2^{179}$ and the total multiplicity by~$10^{12}$ gives less than~$10^{-170}$ for the accumulated losses at scale~$2^{-1074}$. The rational bound in~\eqref{kingall:tail} is below~$1.28\cdot10^{-24}$, within the stated allowance for the tail.
\end{itemize}

For each surface function the final error~$f-p$ is holomorphic in the two parameters and bounded by~$\varepsilon$ on~\eqref{kingall:disk}. On the contracted disks~$|\xi|,|\zeta|\leqslant4/5$ its first, mixed and repeated second derivative errors are respectively bounded by
\begin{equation*}
 \frac{5\varepsilon}{r_i},\qquad
 \frac{25\varepsilon}{r_dr_u},\qquad
 \frac{50\varepsilon}{r_i^2}\,.
\end{equation*}
These are Cauchy's estimates~\cite[Chap.~2, Cor.~4.3]{SteinShakarchiCA} on circles of radii~$r_i/5$, with a limiting argument at the boundary. The polynomial part is differentiated explicitly. The calculation of the powers of~$4/5$ (including conversion to binary), followed by differentiation and rescaling, takes fewer than~$40$ rounding operations per coefficient for~$m\leqslant12$. The allowance is at least~$10^{-14}$ times the resulting norm. The contracted disks contain the whole real cell, including its boundary. To test the derivative of~$S$ the program uses
\begin{align*}
 {\mathscr D} S&=({\mathscr D} v)Z+v{\mathscr D} Z+v{\mathscr D}^2 Z-Z{\mathscr D}^2 v\,,\\
 {\mathscr D}^2 f&={\mathscr D} f+d^2 f_{dd}+2du f_{du}+u^2f_{uu}\,.
\end{align*}

\subsection{Finite verification}

\begin{proof}[Proof of Proposition~\ref{kingall:sign}]
Start with~$16\times32$ congruent closed cells in~\eqref{kingall:box}. Use \mbox{$m=11$} and~$128$ equal radial steps. In each cell enclose~$W,L,C_z,H,S,{\mathscr D} S$ by the preceding construction. Require the lower bounds of the first four to be positive. If the cell touches either outer edge, require the upper bound of~$S$ to be negative on the entire cell. If the enclosure of~$S$ contains zero, require the upper bound of~${\mathscr D} S$ to be negative. Subdivide a cell into four equal children if any sign or intermediate bound fails. Every test must pass by depth three.

In \path{supplement/king/} run the following commands with a C++17
compiler, Python~3 with assertions enabled and the arithmetic
assumptions above.
\begin{verbatim}
sh verify.sh main
sh verify.sh fine
\end{verbatim}
Each command checks~\eqref{kingall:tail} in rational arithmetic, computes
the enclosures and verifies the signs and coverage. The second run uses~$m=12$, $256$ steps and~$32\times64$ initial cells. Bounds are rounded outwards.
\begin{center}
\begin{tabular}{@{}lrr@{}}
\toprule
 & Main & Refined\\
\midrule
Accepted cells &644&2072\\
Cells on the two outer edges &73&103\\
Cells whose slope enclosure contains zero &84&107\\
Lower bound for~$W$ &52.43&52.43\\
Lower bound for~$L$ &0.0363&0.0366\\
Lower bound for~$C_z$ &0.833&0.833\\
Lower bound for~$H$ &$4.31\cdot10^{-5}$&$8.92\cdot10^{-4}$\\
Upper bound for~$S$ on exit cells &$-7.85\cdot10^{-7}$&$-7.86\cdot10^{-7}$\\
Upper bound for~${\mathscr D} S$ on possible zero cells &$-0.00110$&$-0.00126$\\
\bottomrule
\end{tabular}
\end{center}
The last row applies to all~$84$ possible zero cells in the first computation and all~$107$ in the second. Every zero of~$S$ lies in such a cell, so the bound on~$\mathscr D S$ holds at every zero.

In the first computation~$476$, $136$ and~$32$ accepted cells occur at depths zero, one and two, respectively. There are no unresolved cells. The dyadic cell boundaries are represented exactly. The program writes binary64 endpoints with 17 significant digits.
The script \path{check.py} recovers the binary values and represents
each as an exact rational. It sorts all distinct horizontal coordinates and checks that, in each consecutive strip, the vertical intervals concatenate from~$0$ to~$7$ without gaps or interior overlaps. It also checks each sign from the cell records. Since the enclosures hold on closed cells, their union proves all three assertions.
\end{proof}

\paragraph{What the verification runs establish.}
Either complete calculation proves the proposition. The refined
calculation changes the mesh and order while using the same arithmetic
implementation. Running \path{check.py} on \path{records/main.csv} or
\path{records/fine.csv} alone checks the recorded signs and exact
subdivision, taking the numerical enclosures as inputs. An additional
integration in physical radius samples the four corners and centre of
each of the 644 main cells. These 3220 comparisons test the
normalization and transcription. The proof uses the uniform bounds
on the closed cells. It assumes the stated floating-point semantics
and the correct implementation of the error bounds.

\section{A depth between the first peak and the instability threshold}\label{kc:edition-audit}
\index{King law!lower bound for instability onset}
\begin{proof}[Proof of Proposition~\ref{mod:king:prop:king-complete-J-certificate}]
Let $K=1044/3125$, $\eta_0=2^{-10}$, $d=1-e^{-\kappa}$ and $u=ad$.
By~\eqref{kingall:scale} and~\eqref{kingall:split},
\begin{align*}
 D_J&=[4(1-d)+3du]WS+uH,\\
 \mathcal J&=\frac{\sqrt d\, D_J}{128\pi^2\sqrt2\, A_0a^2},
 \qquad b_\kappa=\frac{(1-d)S}{L^2}.
\end{align*}
Once~$S<0$, positivity of~$D_J$ requires~$uH$ to exceed~$[4(1-d)+3du]W|S|$. We form~$D_J$ before enclosing its range, since bounding the two determinant products separately loses accuracy near the peak. Set~$A_0=1$.
Alternating Taylor sums through degrees 18 and 19 for $e^{-K}$ give
\[
 297799<2^{20}d(K)<297800 .
\]
The degree-six upper sum for $e^{-1/100}$ gives $d(1/100)>1/128$.

\paragraph{Enclosing the rays.}
For $l\leqslant d\leqslant r$ put $c=(l+r)/2$, $h=(r-l)/2$ and $k=h+\eta_0r$.
The rectangle~$|d-c|\leqslant h$, $|u-c|\leqslant k$ contains every ray segment with~$|a-1|\leqslant\eta_0$ in this interval, since~$|ad-c|\leqslant|d-c|+d|a-1|$. Use degree 12 and the 256-step
setting of the preceding calculation. For narrow rectangles choose
the largest integer $m\geqslant0$ with $2^m k\leqslant1/256$, or zero if the
inequality already fails at zero. Use parameter radii
$(5/4)2^m(h,k)$ for the complex enclosure at the common centre $c$.
Evaluate both final polynomials and their physical partial derivatives
on normalized radii $(4/5)2^{-m}$. The derivatives are divided by
the original enlarged radii. The Cauchy errors for the normalized
$4/5$ disks remain upper bounds on these smaller disks. The program
checks dyadic representability of the centres and the enlarged radii;
$0\leqslant m\leqslant27$. The power-of-two rescaling of the contracted radii is
exact, with the same allowance for the rounded powers of $4/5$ as above.

For a positive lower endpoint $D_-$ use
\[
 \frac{\sqrt l\,D_-}{128(3.1415927)^2(1.4142136)(1+\eta_0)^2}
\]
as a lower bound. Square roots are rounded down or up on the grid
$10^{-15}\mathbb Z$ by integer square root. The rational brackets for
$\pi$ follow from Machin's formula and alternating arctangent sums.
All scalar comparisons decode the printed 17-digit endpoints back to
binary64 and use their exact rational values.

\paragraph{Cover and endpoint.}
Start at $1/128$ with steps $1/128$ truncated at $297800/2^{20}$.
Bisect a cell unless the lower bound exceeds $10^{-7}$. With the
arithmetic assumptions of Sect.~\ref{kingall:validation} the run gives
43 accepted intervals with disjoint interiors and common successive
endpoints. Their smallest lower bound exceeds $1.0014\cdot10^{-7}$.
On $[297799,297800]/2^{20}$ the same shape band gives
$S<-2.05\cdot10^{-6}$ and $L>0$. For $a=1$ repeat with width parameter
zero on $[4879142974,4879142975]/2^{34}$, which contains $d(K)$ by the
same alternating sums. Applying the upper and lower scalar bounds gives
\begin{equation}\label{kc:validated-endpoint}
 \begin{aligned}
  10^7\mathcal J(K,1)&\in[1.13535,1.13605],\\
  10^5 b_\kappa(K,1)&\in[-2.34953,-2.34898].
 \end{aligned}
\end{equation}
Since~$S<0$, the lower bound for~$b_\kappa$ uses~$1-l$ and the lower endpoint of~$L$. The upper bound uses~$1-r$ and the upper endpoint of~$L$. This proves the asserted estimates.
\end{proof}

\Needspace{17\baselineskip}
\begin{table}[htb]
\centering
\caption{One-sided bounds on the slope numerator.}\label{kc:peak-brackets}
\begin{tabular}{@{}cccc@{}}
\toprule
$x$ & $p$ & bound on $|a-1|$ & enclosure for $S$\\
\midrule
$0.33403217$ & 34 & 0 & $>1.15\cdot10^{-10}$\\
$0.33403219$ & 34 & 0 & $<-3.49\cdot10^{-10}$\\
$0.334025$ & 20 & $2^{-10}$ & $>6.93\cdot10^{-8}$\\
$0.334040$ & 20 & $2^{-10}$ & $<-8.91\cdot10^{-8}$\\
\bottomrule
\end{tabular}
\end{table}
For the peak, use the four rational depths $x$ in Table~\ref{kc:peak-brackets}. Set
\[
 d_j(x)=1-\sum_{i=0}^j\frac{(-x)^i}{i!},\qquad
 l=2^{-p}\lfloor2^p d_{18}(x)\rfloor,\qquad r=l+2^{-p}.
\]
In each
case the rational tests give $l<d_{18}(x)<d_{19}(x)<r$. Apply the
same radial calculation to $[l,r]$ with the indicated shape width.
Since $L>0$, the sign of $S$ is the sign of~$b_\kappa$.

To run both meshes, the band calculation, and the arithmetic checks, use
\begin{center}
\texttt{python3 supplement/reproduce.py king}
\end{center}
In the directory \path{supplement/king/}, the script \path{separator.py} compiles \path{king.cpp}
with \texttt{EV\_SEPARATOR}. The output \path{king-separator.log}
includes rejected parent cells. The separate script
\path{check_separator.py} recomputes the final inequalities and checks
the exact partition; \path{accepted.tsv} gives the accepted intervals
and source lines. Both tests share the radial error estimates.

\chapter{Verification of the Two-Layer Estimates}\label{app:layers-check}
\begingroup
\newcommand{\earlyavg}[1]{\left\langle#1\right\rangle}
\allowdisplaybreaks[1]

\index{energy layers!interval verification}
This appendix proves Proposition~\ref{early:finite}. We carry out the calculations for the measure~\eqref{early:reference}. In Chapter~\ref{ch:early} we transfer the estimates to a fixed smooth distribution law. We first enclose the slope on the rising part through the test depth $K$, the redshift derivative on $(0,K_{\rm end}]$ and the trial energy at $K$. An independent integration checks the sign of the energy by accumulating the perturbed mass. A second method for the binding curve uses the population identity~\eqref{early:layer-law} and encloses the second derivative of the binding fraction on~\eqref{early:bracket}. Together the estimates account for all depths up to $K_{\rm end}$.

\section{Equations for the first interval calculation}\label{early:charts}

The matter moments change regularity at the outer edge of each layer. For the second layer this edge approaches the centre as the central depth decreases to the threshold at which the layer appears. We use depth as the radial coordinate, map each occupied layer to a fixed interval and derive a separate enclosure near this threshold.

\subsection{Responses at fixed physical radius}

Reserve~$x$ for the new radial coordinate. In this section~$c$ denotes a scaling constant for the current background, and~$v$ a scalar mass variable. Put
\begin{alignat*}{2}
 z&=(\kappa-y)/c,&\qquad r^2&=zW/\sqrt c\,,\\
 m/r&=czv,& (\mathcal N-m)/r&=c^2z Z\,,\\
 \theta&=\partial_\kappa y\big|_r,& (\partial_\kappa m)/r&=zJ\,,\\
 && \partial_\kappa(\mathcal N-m)/r&=cz B\,.
\end{alignat*}
We take all three $\kappa$-derivatives at fixed $r$, before changing coordinates or applying any scaling. In the program~$B$ is the last state component, denoted by \texttt{K} locally. For the matter use
\begin{equation*}
 R_m=c^{-3/2}\varrho,\qquad n=c^{-3/2}\nu,\qquad
 p_*=c^{-3/2}P,\qquad \Delta=(R_m-n)/c\,.
\end{equation*}
A subscript~$Y$ on a moment means differentiation with respect to~$y/c$ with~$c$ fixed. Define
\begin{alignat*}{2}
 D&=1-2czv,&\qquad H&=v+Wp_*\,,\\
 \Lambda&=D/H,& \tau&=czH/D\,,\\
 u_0&=\frac{2zv}{\sqrt D(1+\sqrt D)},& U&=u_0n-\Delta\,,\\
 && U_1&=(u_0n_Y-\Delta_Y)\theta+zJ nD^{-3/2}\,.
\end{alignat*}
Here~$c u_0=D^{-1/2}-1$. In particular~$c^{5/2}U=\nu/\sqrt D-\varrho$ and its physical depth derivative is~$c^{3/2}U_1$.

On each fixed interval let~$s_0\geqslant0$ be a constant shift, $\dot f=(x+s_0)\partial_x f$, $G_x=(x+s_0)z_x/z$. The static equation gives~$r_x/r=z_x\Lambda/z$. Differentiating the physical lapse equation at fixed~$r$ gives
\begin{equation*}
 r\theta_r=-\frac{(1+2\tau)zJ+czW(R_m+p_*)\theta}{D}\,.
\end{equation*}
Together with the mass and number variations this yields
\begin{equation}
 \begin{aligned}
 \dot W&=G_xW(2\Lambda-1),&
 \dot v&=G_x\{\Lambda(WR_m-v)-v\},\\
 \dot Z&=G_x\{\Lambda(WU-Z)-Z\},&
 \dot J&=G_x\{\Lambda(WR_{m,Y}\theta-J)-J\},\\
 \dot B&=G_x\{\Lambda(WU_1-B)-B\},&
 \partial_x\theta&=-z_x\left[\frac{J+cW(R_m+p_*)\theta}{H}+\frac{2czJ}{D}\right].
 \end{aligned}
 \label{early:outer}
\end{equation}
On the right of the second equation the code uses~$\Lambda W(R_m+p_*)-D-v$ inside the braces. Near the centre use~$(A,C,J_0,B_0)=(v,Z,J,B)/W$. Then
\begin{equation}
 \begin{aligned}
 \dot W&=G_x\{2D/(A+p_*)-W\}\,,\\
 (\dot A,\dot C,\dot J_0,\dot B_0)
 &=G_x\Lambda\{(R_m,U,R_{m,Y}\theta,U_1)-3(A,C,J_0,B_0)\}\,.
 \end{aligned}\label{early:centre}
\end{equation}
The~$\theta$ equation is unchanged after substitution. The central limits follow from~\eqref{early:staticode} and its variation.
\begin{equation}
 (A,C,J_0,B_0)=\tfrac{1}{3}(R_m,-\Delta,R_{m,Y},-\Delta_Y),\quad
 W=\frac{2}{A+p_*},\quad\theta=1.
 \label{early:initial}
\end{equation}
The switch to~\eqref{early:outer} is made at~$x=1/16$ on the first interval. At the surface we obtain
\begin{equation}
 b=\frac{cZ}{v+cZ},\qquad b_\kappa=\frac{vB-ZJ}{(v+cZ)^2},\qquad
 \partial_\kappa\log(1+z_c)=1-\theta+\frac{zJ}{D}\,.
 \label{early:surface}
\end{equation}
The radial derivatives of the enclosed mass and particle number vanish at the surface. The last formula follows by differentiating~$E_0^2=D(R)$ and using~$R_\kappa=-\theta(R)/y'(R)$. Equivalently~$(\log E_0)_\kappa=\theta(R)-m_\kappa(R)/(RD(R))$ by the vacuum equation.

\subsection{Radial coordinates near the onset of the inner layer}

Write~$l=(1-x)^2$ and~$p_0=x(2-x)$ for~$0\leqslant x\leqslant1$. The three depth ranges in the code use the following coordinates.
\begin{enumerate}
\item For~$0<\kappa\leqslant h$ use~$c=\kappa$, $y=\kappa l$, $z=p_0$. Only the first layer contributes. The normalized equations are regular in the limit~$\kappa\downarrow0$. We verify the normalized equations on the closed parameter interval and apply~\eqref{early:surface} only for positive~$\kappa$.
\item For~$h\leqslant\kappa\leqslant h+10^{-4}$ use the same coordinates. In a step where~$y-h$ can be positive, enclose~$(y-h)_+$ between zero and the positive part of its upper bound. Use interval bounds for this argument, its quotient by~$c$ and the square root of that quotient. The second layer then contributes an interval error to the smooth first layer. The sensitivity equations use~\eqref{early:momder} directly and never differentiate an interval error.
\item Above~$h+10^{-4}$ use~$c=1$. On the central portion take~$y=h+(\kappa-h)l$ and~$z=(\kappa-h)p_0$. Continue at~$x=1$ with~\eqref{early:outer} in a new coordinate~$0\leqslant x\leqslant1$ on the shell, where~$y=hl$ and~$z=\kappa-h+hp_0$. All six components agree at the common endpoint. The fixed-radius response variables require no derivative of the interface radius.
\end{enumerate}
For an interval starting at the centre, $s_0=0$ and~$G_x=2(1-x)/(2-x)$ after cancellation. On the shell the positive shift is chosen close to~$(\kappa_{\rm mid}-h)/(2h)$, with its computed binary value used on both sides of the equation. This choice multiplies both sides of the equation by the same nonzero function.

\subsection{Evaluation of the matter}

Let~$s$ denote the positive part of~$y$ or~$y-h$ for the respective layer. Put~$t=s/c$, $E_s=e^s$, $\operatorname{expc}(s)=(e^s-1)/s$ with value one at zero, and
\begin{equation*}
 w_s=\sqrt t\sqrt{2\operatorname{expc}(2s)},\qquad H_s=t\operatorname{expc}(s),\qquad E_s=1+cH_s\,.
\end{equation*}
The square root of~$t$ is evaluated by factoring out~$1-x$ whenever the layer terminates at~$x=1$. The remaining layer in the core has~$s\geqslant h$. For a unit contribution write~$g_i$ for the coefficient of~$s^i$ in~$e^s\operatorname{expc}(2s)^{3/2}$. Integrating~$(P_\xi)_y$ in~\eqref{early:momder} gives
\begin{equation}
 \begin{alignedat}{3}
 n&=w_s^3,\qquad & P_c&=2\sqrt2\,t^{5/2}\sum_{i\geqslant0}\frac{g_is^i}{i+5/2},\qquad &
 p_*&=cP_c,\\
 \Delta&=H_s n-P_c,\qquad & R_m&=n+c\Delta,\qquad & n_Y&=3w_s E_s^2,\\
 R_{m,Y}&=E_s n_Y,\qquad & \Delta_Y&=H_s n_Y .
 \end{alignedat}
 \label{early:series}
\end{equation}
The code adds these quantities with weights~$1,14$. The formulas remain valid at the layer edges and avoid subtracting the two leading density terms.

For the coefficient construction let~$A(s)=\operatorname{expc}(2s)$ and~$B(s)=A(s)^{3/2}$. The identity~$AB'=\frac{3}{2} A'B$ gives~$B_0=1$ and
\begin{equation*}
 B_i=\frac{1}{i}\sum_{j=1}^i(5j/2-i)A_j B_{i-j},\qquad A_j=\frac{2^j}{(j+1)!}\,.
\end{equation*}
The zeros of~$\operatorname{expc}(2s)$ nearest the origin lie at distance~$\pi$. Thus the positive branch at the origin continues holomorphically to~$|s|\leqslant5/2$. On this disk~$|\operatorname{expc}(s)|\leqslant e^{5/2}<13$ and~$|e^sB(s)|\leqslant e^{10}<23000$, using the integral representation of~$\operatorname{expc}$. For the two series retained through degree~$34$ the code checks argument bounds~$0.81$ and~$0.405$, respectively. Cauchy's estimate~\cite[Chap.~2, Cor.~4.3]{SteinShakarchiCA} bounds the tails by~$C r^{35}/(1-r)$ with~$(C,r)=(13,0.81/2.5)$ and~$(23000,0.405/2.5)$. The two error allowances, $3\cdot10^{-16}$ and $2\cdot10^{-22}$, exceed the respective bounds.

\section{Interval validation}\label{early:certificate}

\subsection{Defects and comparison at a singular endpoint}

A step is~$x=x_0+\delta t$ for~$0\leqslant t\leqslant1$. Map a closed depth cell affinely to~$-1\leqslant\alpha\leqslant1$. A model consists of a polynomial in~$(t,\alpha)$ of respective degrees at most~$14,m$ and a uniform absolute error. The degree~$m$ is zero for the energy integral at a single depth. Step sizes are dyadic and shortened near zero or near the beginning of the shell. The code checks exact endpoint addition.

For the six states~$Y$ write~$d_i\partial_x Y_i=f_i(x,Y)$, where~$d_i=x+s_0$ except that~$d_\theta=1$. The routine \texttt{predict} generates a trial polynomial~$p$ by radial Taylor recurrence. We can omit remainders when constructing the predictor because a separate evaluation at full degree bounds each defect
\begin{equation*}
 \rho_i\ \geqslant\
 \left\|d_i\partial_t p_i-\delta f_i(x,p)\right\|_\infty/\delta\,.
\end{equation*}
Only the predictor polynomial is differentiated. Left-endpoint errors are inherited from~\eqref{early:initial} or from the previous step. At the coordinate change the products converting~\eqref{early:centre} to~\eqref{early:outer} include these errors.

On the trial tube~$|Y_i-p_i|\leqslant T_i$, interval differentiation of the right sides supplies upper bounds~$M_{ii}$ on diagonal Jacobian entries and bounds~$M_{ij}$ on absolute off-diagonal entries. In particular the signs of the diagonal terms are retained. With~$e_i=|Y_i-p_i|$ the upper right derivatives obey
\begin{equation*}
 d_i D_x^+ e_i\leqslant\sum_jM_{ij}e_j+\rho_i
\end{equation*}
by integrating the Jacobian along a segment. All inverse and root arguments used for positive quantities are checked on the tube. Seek an affine bound~$w(t)=(1-t)a+t b$ with~$0\leqslant w\leqslant T$, left value dominating the inherited errors, and
\begin{equation}
 d_i(b_i-a_i)>\delta\big((Mw)_i+\rho_i\big),\qquad t=0,1.
 \label{early:affine}
\end{equation}
Both sides are affine, so this check suffices throughout the step.

For precision, put~$O_i(w)=\rho_i+\sum_{j\ne i} M_{ij}w_j$. On a regular row the two tests for the new radius~$b_i$ are
\begin{equation*}
 b_i>a_i+\frac{\delta}{d_i(0)}(M_{ii}a_i+O_i(a)),\qquad
 b_i>\frac{d_i(1)a_i+\delta O_i(b)}{d_i(1)-\delta M_{ii}}\,,
\end{equation*}
with positive denominators. On the first central step each singular row takes~$a_i=b_i$ strictly above its initial error and both~$O_i(a)/(-M_{ii})$ and~$O_i(b)/(-M_{ii})$, checking~$M_{ii}<0$. The regular lapse row still uses the regular tests. The routine \texttt{advance} accepts a step once a full pass leaves all the radii unchanged and the bounds at both endpoints lie inside the tube. By continuity of the regular central solution the singular rows begin strictly inside their bounds. Any regular row starting at equality immediately enters the bounds by the strict differential inequality. A first contact at positive radius contradicts~\eqref{early:affine}. The accepted radii therefore enclose the true solution, and no integration of a singular absolute Lipschitz constant at zero is required.

\subsection{Enclosing the trial integral}

At~$\kappa=K$ use the bounds over the entire step for~$W$ and~$v$, converting~$v=WA$ where necessary. In~\eqref{early:trial} substitute~$L=r^2u^2(1-c^2)$ after differentiating. The quantity $B_\xi$ in~\eqref{early:avg} is~$a+bt+dt^2$ with~$t=c^2$ for the angular variable~$c$. Since~$\earlyavg{t^i}=1/(2i+1)$,
\begin{equation*}
 \earlyavg{(a+bt+dt^2)^2}
 =(a+b/3+d/5)^2+\frac{4}{45}(b+6d/7)^2+\frac{64}{11025}d^2\,.
\end{equation*}
For arbitrary scalars~$C_0,C_1$ we likewise have~$3\earlyavg{c^2(C_0+C_1(1-c^2))}=C_0+2C_1/5$. These exact integrations are implemented in \texttt{trial.h}.

With the scaling constant set to one, the change of coordinates gives the radial weight
\begin{equation*}
 r^2e^{-y}\sqrt D\,\frac{\dd r}{\dd x}
 =\frac{\sqrt z\,W^{3/2}z_xD^{3/2}}{e^y(v+Wp_*)}\,.
\end{equation*}
At the centre~$\sqrt z=\sqrt x\sqrt{(K-h)(2-x)}$. On the first step extract~$\sqrt x$ explicitly. In the radial step variable~$t$ each power~$t^i$ then receives weight~$\delta^{3/2}/(i+3/2)$, and on every other step~$\delta/(i+1)$. The uniform error receives the weight of the constant coefficient. This accounts for the full radial interval including the origin and both layer edges.

\subsection{Arithmetic and finite coverage}

The code assumes IEEE binary64 arithmetic~\cite[Clauses~3--5 and~7]{IEEE754} with round-to-nearest, gradual underflow, correctly rounded elementary arithmetic and square root, and no reassociation or contraction of floating operations. No transcendental library approximation enters the certificate. The series bounds in Sect.~\ref{early:charts} replace the exponentials. For scalar intervals every elementary operation expands the lower and upper endpoints by one adjacent float.

We derive the error bounds used in \texttt{arithmetic.h}. Write~$|p|_1$ for the sum of the absolute values of the coefficients. The sign of a pure radial monomial is retained in the range calculation because~$0\leqslant t\leqslant1$. Other nonconstant terms contribute symmetrically. For a product with uniform input errors~$e_p,e_q$, the error bound includes
\begin{equation*}
 e_p(|q|_1+e_q)+e_q|p|_1+
 \sum_{\text{discarded pairs}}|p_{ij}q_{kl}|
\end{equation*}
in addition to rounding of the retained coefficients. A pair is discarded if either degree bound is exceeded. With~$U=2^{-53}$ the usual rounding factor for~$l$ successive operations in the normal range is~$lU/(1-lU)$~\cite[Sect.~3.1]{HighamASNA}. Each retained coefficient is a dot product of length at most~$D_0=15(m+1)$. The bound~$2.4\cdot10^{-16}D_0 |p|_1|q|_1$ dominates the error of the products and additions. Addition and differentiation use~$3\cdot10^{-16}$ times the output norm and the endpoint sum uses~$4\cdot10^{-15}$ times the input norm. Nonnegative sums of errors are inflated by a factor of~$1+10^{-9}$ and an additive~$10^{-290}$. There are fewer than~$10^5$ products and additions between inflations, so this covers accumulation error and absolute losses from subnormal terms. The coefficient radii of~\eqref{early:series} are included by interval arithmetic.

For a model of~$f$ with range bounded below by~$l>0$ and a polynomial~$p$ proposed as its reciprocal, the error bound is~$\|1-fp\|_\infty/l$. For the positive square root the error is bounded by~$\|f-p^2\|_\infty/(\sqrt l+\inf p)$ with the denominator checked positive. Both residuals use full model arithmetic. The residual bounds apply regardless of how the predictor was computed.

\subsection{First covering of the depth interval}

In {\footnotesize\texttt{supplement/early/Counterexample}}, run {\small\texttt{sh verify.sh main}} and {\small\texttt{sh verify.sh fine}}. The first computation starts with four equal intervals on~$[0,h]$, the single opening interval~$[h,h+10^{-4}]$ and successive intervals up to~$K$. On the latter range the proposed width is the lesser of~$0.008$ and one quarter of the distance from~$h$, rounded down to an integer number of millionths and clipped at~$K$. The remaining endpoints are~$K,0.383,0.39$. A failed cell is bisected on that integer grid or reported as unresolved. The second computation first splits each initial cell except the opening cell. Every depth endpoint is enclosed by division of integers. For each cell the code tests the logarithmic redshift slope. It checks that the binding fraction has positive derivative through~$K$ and requires strictly negative slope on the last cell. The energy test is performed separately at the exact rational~$K$.

\begin{center}
\begin{tabular}{@{}lrr@{}}
\toprule
 & Main & Refined\\
\midrule
Maximum radial step for the depth cells & $1/64$ & $1/128$\\
Parameter degree~$m$ &5&7\\
Accepted cells through~$K$ &64&117\\
Accepted cells through~$K_{\rm end}$ &66&121\\
Total radial steps for the depth cells &8800&30895\\
Lower bound for~$b_{*,\kappa}$ through~$K$ &0.0008823&0.0008837\\
Lower bound for~$\partial_\kappa\log(1+z_{c,*})$ &0.74882&0.74882\\
Upper bound for~$b_{*,\kappa}$ on the last cell &$-0.003609$&$-0.006032$\\
Radial steps for the energy test &261&517\\
Unresolved cells &0&0\\
\bottomrule
\end{tabular}
\end{center}

For the energy the maximum step is halved once more. Both computations give, with outward rounding,
\begin{equation*}
 -2.37601752\cdot10^{-5}
 <\mathcal Q(\beta_*)<
 -2.37601745\cdot10^{-5}\,.
\end{equation*}
In each run the recorded intervals cover the range from zero to~$K_{\rm end}$ without gaps, with~$K$ as a cell boundary. The script \texttt{check.py} checks the coverage using integer endpoints and checks the signs and margins separately.

\section{Independent energy and slope calculations}\label{early:independent}

We return to the physical equations. The energy calculation uses integer arithmetic with the cutoff momentum as the independent variable. A second solver covers the full parameter range and encloses the second derivative of the binding fraction. Both implementations are independent of the code in Sect.~\ref{early:certificate}.

\subsection{The sign of the trial energy by integration of the perturbed mass}

Use a new variable $0\leqslant t\leqslant1$ twice. First set
\[
 u_1=v(1-t) \quad\text{with}\quad v=\sqrt{\exp(2(K-h))-1}
 \quad\text{and}\quad e_0=e^h e_1.
\]
Then set
\[
 u_0=v(1-t) \quad\text{with}\quad v=\sqrt{\exp(2h)-1},
\]
omitting layer one. Here $e_i=\sqrt{1+u_i^2}$ and $e_0=e^y$. In each segment let $u$ denote the linearly decreasing cutoff momentum and $a=-y_t=uv/(1+u^2)$. Direct evaluation of~\eqref{early:layer} gives the unit contributions
\begin{align*}
 \varrho_i&=\tfrac{3}{8}\{u_i e_i(2u_i^2+1)-\operatorname{arsinh}u_i\},\\
 P_i&=\tfrac{1}{8}\{u_i e_i(2u_i^2-3)+3\operatorname{arsinh}u_i\}.
\end{align*}
Use weights $w_0=1$, $w_1=14$ for the sums $\varrho,P$. Write $X=r^2$, $V=m/r$, $Z=V-\alpha X$, with $\alpha$ initially $\varrho(K)/3$ and later zero. Substitution in~\eqref{early:staticode} gives
\begin{equation*}
 G=r r_t=\frac{aD}{\alpha+P+Z/X},\qquad
 X_t=2G,\qquad Z_t=(\varrho-3\alpha-Z/X)G.
\end{equation*}
At the first step boundary with $t\geqslant1/4$ in the first segment, set $Z$ to $Z+\alpha X$ and $\alpha$ to zero.

With the generating function of~\eqref{early:trial}, set
\begin{align*}
 B_i&=(u_i^2-\tau e_i^2)F_i+c^2u_i^2(\dot F_i-\ell A),\\
 H&=-3\sqrt D\sum_i w_i e_i u_i\earlyavg{B_i}.
\end{align*}
Here $B_i=e_i^2B_{\xi_i}$ with $B_{\xi_i}$ from~\eqref{early:avg}. The variable $c$ is the radial direction cosine. Pairing opposite nodes of the five-point Gauss--Legendre rule~\cite[Sect.~3.5(v)]{NISTDLMF} gives the average at $c^2=0,(35\pm2\sqrt{70})/63$ with weights $64/225,(322\mp13\sqrt{70})/900$. Substitution gives the exact moments $1/(2j+1)$ for $0\leqslant j\leqslant4$, which suffice to integrate the squared polynomials as well.

Put $J=\sqrt{XD}\,G/e_0$. Inserting~\eqref{early:pert} directly into the density integral yields the perturbed mass $S=m_g$ from $S_r=r^2 H$. In the $t$ coordinate the normalized kinetic and field integrals obey
\begin{equation*}
 S_t=\sqrt X G H,\qquad
 \mathcal K_t=3J\sum_i w_i u_i\earlyavg{B_i^2}/e_i,\qquad
 \mathcal W_t=J(1+2\tau)\left(\frac{S}{XD}\right)^2.
\end{equation*}
Add $S(R)^2/((R-2M)E_0)$ to $\mathcal W$ for the exterior. This integrates the Schwarzschild kernel $(r-2M)^{-2}$ and allows the full enclosure of $S(R)$, without imposing its exact cancellation.

For $0\leqslant t\leqslant t_*=2^{-38}$ enclose the matter directly. The range of $\varrho$ divided by three encloses $m/r^3$ by radial averaging. First use $D\leqslant1$ and this range in $2t_*\sup G$ to bound $X$ from above. Reinsert this bound in $D$ and $G$ to enclose $X(t_*)$ by $2t_*[G]$. The same averaging gives $|S|\leqslant X^{3/2}\sup|H|/3$, removing the singular denominator in $\mathcal W_t$. Thereafter the code verifies a strict inclusion of the integral equation on a box over each step for $X,Z$ as in the interval approach to initial value problems~\cite[Chap.~10]{MooreKearfottCloud}. It encloses $S$ by one further integration on the box. Taylor coefficients through order $n$ at the initial point and order $n+1$ on the box give the step with its Lagrange remainder. At layer edges the cutoff momentum is linear and the extensions within the separate charts are smooth up to the endpoints.

The script \texttt{verify.py} operates with integers on a $2^{-128}$ lattice, rounding both ways by integer division and square root. For every exponential used here, the tail after degree 40 is bounded by $2/41!$. The series for $2\operatorname{arctanh}(u_i/(e_i+1))$ stops at power 129, with tail at most $2(1/2)^{131}/(1-1/4)$. Both tails fit in one lattice unit.

At $n=9$ the 440 steps give $\mathcal K-\mathcal W<-2.24\cdot10^{-5}$. At $n=14$ the 725 steps give
\begin{alignat*}{2}
 0.01609599902075&<\mathcal K&&<0.01609599902081,\\
 0.01611975919561&<\mathcal W&&<0.01611975919564,\\
 -2.376017488\cdot10^{-5}&<\mathcal K-\mathcal W&&<-2.376017481\cdot10^{-5}.
\end{alignat*}
The output line \texttt{gravity from density / E0} reports~$\mathcal W$ including the exterior term. The last enclosure uses the endpoints before display rounding. A parallel evaluation using~\eqref{lin:flux} is included for comparison. The two computations of gravity share the same background.

\subsection{Differentiating the binding fraction using the inner energy layer}

Return to the notation $c,z,R_m,n,p_*,\Delta$ of Sect.~\ref{early:charts}. We use the following six variables up to the surface. For enclosed quantities the subscript $\kappa$ denotes differentiation at fixed physical radius. The number $\mathcal N_1$ includes the weight of the inner energy layer.
\begin{align*}
 W&=r^2\sqrt c/z,&
 A&=m/(r^3c^{3/2}),&
 S&=(\mathcal N-m)/(r^3c^{5/2}),\\
 T&=m_\kappa/(r^3\sqrt c),&
 U&=(\mathcal N_1)_\kappa/(r^3\sqrt c),&
 \phi&=y_\kappa .
\end{align*}
Put $D=1-2czWA$, $B=A+cS$, $n_1=c^{-3/2}\nu_1$. On segments starting at the centre write $d=x$, and on the outer segment $d=1$. Define
\begin{equation*}
 G=d z_x/z,\qquad L=\frac{GD}{W(A+p_*)},\qquad
 V=\frac{2zWA}{\sqrt D(1+\sqrt D)}.
\end{equation*}
Then $d\,r_x/r=L$. Differentiating the fixed-radius equations before changing variables gives
\begin{alignat*}{2}
 d W_x&=G(2D/(A+p_*)-W),\quad & d A_x&=L(R_m-3A),\\
 d S_x&=L(Vn-\Delta-3S),\quad & d T_x&=L(R_{m,Y}\phi-3T),\\
 d U_x&=L\left(\frac{n_{1,Y}\phi+czWTn_1/D}{\sqrt D}-3U\right),\quad &
 \phi_x&=-z_x\left(\frac{T+c(R_m+p_*)\phi}{A+p_*}+\frac{2czWT}{D}\right).
\end{alignat*}
At the centre $\phi=1$, $3(A,S,T,U)=(R_m,-\Delta,R_{m,Y},n_{1,Y})$ and $W=2/(A+p_*)$.

At the surface the identity $N_\kappa=M_\kappa/E_0+\xi_1(N_1)_\kappa$ from~\eqref{early:layer-law} gives
\begin{equation}
 \begin{aligned}
 b&=\frac{cS}{B},\qquad
 (\log(1+z_c))_\kappa=1-\phi+\frac{zWT}{D},\\[2pt]
 b_\kappa&=\left(\frac{2zWA}{1+\sqrt D}-\frac{S}{B}\right)\frac{T}{B\sqrt D}
       +\frac{A\xi_1 U}{c B^2}.
 \end{aligned}
 \label{early:indfirst}
\end{equation}
The second term of $b_\kappa$ vanishes identically on the one-layer range and is omitted there. The resulting formula extends to zero depth. The derivation of~\eqref{early:indfirst} only uses the derivative of one population together with the mass response.

Use the three cases of Sect.~\ref{early:charts} with two changes. The interval where the inner layer first appears now ends at $h+0.00005$. Replace $l$ by $(1-x)^2(1+x/2)$ and $p_0$ by $1-l=x(3-x^2)/2$. At a centre the ratio $x(p_0)_x/p_0$ is evaluated after cancellation. For each occupied layer evaluate $w_s$ and $E_s$ as in Sect.~\ref{early:charts}. The pressure is now computed by expanding the momentum integral. For $v=c w_s^2/E_s^2$, its unit contribution satisfies
\begin{align*}
 \frac{p_*}{c}&=\frac{w_s^5}{E_s}\int_0^1\frac{t^4\,\dd t}{\sqrt{1-v(1-t^2)}}
 =\frac{w_s^5}{E_s}\sum_{i\geqslant0}a_i v^i\,,\\
 a_0&=\frac{1}{5}\,,\qquad \frac{a_{i+1}}{a_i}=\frac{2i+1}{2i+7}\,.
\end{align*}
Here~$t$ is the magnitude of the local spatial momentum divided by its maximum in the occupied layer. The recurrence follows from the beta integral. The code checks $|v|<0.59$ and bounds the tail after degree 54 by $a_{54}(0.59)^{55}/0.41$. It also checks $|s'|<0.82$ for each argument $s'$ of $\operatorname{expc}$ and uses the remainder $3/21!<10^{-19}$ after degree 19.

\subsection{Step enclosures by scalar comparison}

In \texttt{second.cpp} the polynomials have degrees 12 in step time and 6 in the depth parameter. As in Sect.~\ref{early:certificate}, verify the residual of the complete polynomial on each step. We use constant tubes with a scalar integration formula. For row $i$ let $a$ bound the diagonal Jacobian entry from above. Let $f\geqslant0$ bound the sum of the residual bound and the off-diagonal contributions, each of which is the modulus of a Jacobian entry times the corresponding proposed tube radius. As long as the solution stays in the tube its component error $e$ satisfies
\begin{equation*}
 d_i D_x^+e\leqslant ae+f,\qquad d_i=d\ \text{or}\ 1.
\end{equation*}
For an incoming bound $e_0$ and a regular step $[x,x+\delta]$ the outgoing error is bounded by
\begin{equation*}
 e_0+(ae_0+f)g(a,t),\qquad
 t=\int_x^{x+\delta}\frac{\dd s}{d_i(s)},\qquad
 g(a,t)=\int_0^t e^{a u}\,\dd u.
\end{equation*}
The comparison solution is monotone on the step. Enclose $t$ by $\delta$ or $[\delta/(x+\delta),\delta/x]$. The inequalities
\begin{equation*}
 \frac{t}{1-\min(a,0)t}\leqslant g(a,t)\leqslant\frac{t}{1-\max(a,0)t}
\end{equation*}
follow from $e^v\geqslant1+v$ with the denominator on the right checked positive. For $d_i=x$ starting at zero, check $a<0$ and use $\max(e_0,f/(-a))$ by comparison from a positive point and passage to zero. Acceptance requires every radius to strictly exceed both its incoming and outgoing estimates. First contact thus cannot occur. Each step has checked dyadic endpoints, and failure to cover a whole segment aborts verification.

For each retained product the verifier evaluates its residual by an explicit fused multiply-add with the rounded product subtracted, as in TwoProductFMA~\cite[Alg.~3.5]{OgitaRumpOishi}. For $s=\operatorname{fl}(u+v)$ it adds the absolute value of the TwoSum residual $(u-(s-z))+(v-z)$ with $z=\operatorname{fl}(s-u)$. Under the arithmetic assumptions of Sect.~\ref{early:certificate} this sum is exact as a residual~\cite[Alg.~3.1 and Thm.~3.4]{OgitaRumpOishi}. The product residual may itself incur a rounding error, so we increase each sum of nonnegative terms by a factor of $1+10^{-8}$ and an absolute allowance $10^{-270}$, with fewer than $10^5$ terms per accumulation. These cover the rounding of the residuals, discarded products and propagated errors, including gradual underflow. The reciprocal and positive square root are checked by multiplication. The separate test in \texttt{independent/review} also reruns the signs with bounds from adjacent floating-point numbers and series enclosures for $t$ and $g$.

\paragraph{Real intervals.} The two runs use maximum steps $1/64$ and $1/128$. Each partitions $[0,0.39]$ into 86 closed intervals with endpoints in millionths, using 13\,236 and 23\,548 radial steps, respectively. With the notation of~\eqref{early:bracket}, both runs give
\begin{equation*}
 \begin{alignedat}{2}
  b_*'&>0.00088 \qquad\quad && (0<\kappa\leqslant K),\\
  b_*'&>5\cdot10^{-7} \qquad\quad && (K\leqslant\kappa\leqslant\min I),\\
  b_*'&<-1.6\cdot10^{-7} \qquad\quad && (\max I\leqslant\kappa\leqslant0.39),\\
  (\log(1+z_{c,*}))'&>0.748 \qquad\quad && (0<\kappa\leqslant0.39).
 \end{alignedat}
\end{equation*}
Two further point evaluations by~\eqref{early:indfirst}, now at rational depths in billionths, give $b_*'(a_-)>5.9\cdot10^{-9}$ and $b_*'(a_+)<-7.6\cdot10^{-9}$. These thresholds are enforced by \path{independent/second/check.py}.
The check in \path{review/audit_second.py} certifies
only $5.8\cdot10^{-9}$ at $a_-$, which suffices for the same sign.
Every bound in this paragraph refers to the limiting two-layer star.

\subsection{Enclosing the second derivative}

We also compute derivatives from the binding fraction itself. Use complex central depths
\begin{equation*}
 \kappa=0.3777795+\rho s,\qquad \rho=0.0010005,\qquad |s|\leqslant1.
\end{equation*}
In these two segments $c=1$. The cutoff momentum of the inner layer at its last point is factored as $1-x$ times a holomorphic function of $s$, using the displayed factorization of $l$. The transition is at a fixed coordinate. All active matter functions are holomorphic in $s$ with the indicated branches. Bounds on the real parts of denominators and square root arguments are checked at each step.

We first prove that the regular central solution is holomorphic on this disk for small $x$. Write the physical central equation in $u=r^2$ with $m/r^3$ given by the average~\eqref{early:average}. Both layers are active near the centre. On a small closed ball of holomorphic functions $y(u,s)$ about $\kappa(s)$ in the supremum norm, the right side for $y_u$ is bounded and Lipschitz in $y$. Integration from zero along radial segments in $u$ thus gives a contraction of this ball into itself for a sufficiently small radius in $u$. At zero, $-y_u=(\varrho/3+P)/2$ has positive real part uniformly by the central enclosure. The real implicit function theorem~\cite[Thm.~9.28]{RudinPMA} therefore gives $u$ as a function of $(x,s)$ in real coordinates. Implicit differentiation gives a complex-linear differential since the equation is holomorphic and $y_u\ne0$. Thus $u$ is holomorphic. The quotients defining the averages have removable singularities by radial integration, as does $W$ since $z$ has a simple zero. Uniqueness and compactness give a common small interval. From there the verified tubes extend the solution to both segment endpoints. The Picard argument of~\cite[proof of Thm.~4.2]{TeschlODE} applies componentwise on short real intervals. Each iterate is holomorphic in $s$ and convergence is locally uniform.

The polynomial error estimate still holds on the disk. We bound each term containing a positive power of $s$ by its full modulus. We then enlarge the real interval for the remaining terms by the sum of these bounds and the remainder. The resulting interval encloses the real part, and the larger absolute value of its endpoints bounds the modulus. For Jacobians, \texttt{complex.hpp} uses the same bounds to enclose the imaginary part in a symmetric interval. In a rectangle with $\Re z>0$ one uses
\begin{equation*}
 \sqrt{\Re z}\leqslant\Re\sqrt z\leqslant\sqrt{|z|},\qquad
 \Im\sqrt z=\frac{\Im z}{2\Re\sqrt z}.
\end{equation*}
For componentwise moduli of errors the diagonal bound in scalar comparison is now on the real part, while the off-diagonal bounds are on moduli. This follows by differentiating $|e_i|$ at nonzero $e_i$ and using the upper right derivative at zero. In particular the comparison does not take an absolute value of a dissipative diagonal entry.

The output is a polynomial $p(s)$ and a bound $\epsilon$ on $|b_*(\kappa)-p(s)|$ on the whole disk. For $\kappa\in I$ one has $|s|\leqslant1/2001$. Cauchy's estimate~\cite[Chap.~2, Cor.~4.3]{SteinShakarchiCA} applied to the error yields
\begin{equation*}
 \left|b_*^{(i)}(\kappa)-\rho^{-i}p^{(i)}(s)\right|
 \leqslant\frac{i!\,\epsilon}{\rho^i(1-1/2001)^i},\qquad i=1,2.
\end{equation*}
The commands \texttt{second disk 128} and \texttt{second disk 256} use 273 and 529 steps on the disk. They give $\epsilon<8.95\cdot10^{-11}$ and $\epsilon<4.13\cdot10^{-11}$, respectively. Both give opposite strict signs of $b_*'$ at the two endpoints of $I$, and
\begin{equation}
 -0.6912<b_*''(\kappa)<-0.6907\qquad(\kappa\in I).
 \label{early:curv2}
\end{equation}
The smaller bracket $(a_-,a_+)$ uses the two real point checks above.

\begin{proof}[Conclusion of the proof of Proposition~\ref{early:finite}]
The first cover verifies the redshift bound on the full interval, the derivative of the binding fraction through~$K$ and the endpoint bound at $K_{\rm end}$. Both the first integration and the integer calculation enclose the normalized trial energy inside the claimed interval. The second real cover gives the additional slope bounds on $[K,\min I]$ and $[\max I,K_{\rm end}]$. Its two point evaluations supply the signs and margins at $a_-,a_+$. By~\eqref{early:curv2} the derivative $b_*'$ is strictly decreasing throughout $I$. Its signs at $a_-$ and $a_+$ therefore locate its unique zero in $I$. Together with the bounds on the two adjacent intervals this identifies the first maximum.
\end{proof}

\newpage
\section{Reproducing the checks}\label{early:rerun}
The two commands of Sect.~\ref{early:certificate} reproduce the first cover. For the independent checks, from \texttt{supplement/early} run \texttt{sh independent/rerun.sh}. The subdirectories \texttt{energy} and \texttt{second} implement the two verifications above. A further computation in \texttt{prefix} uses both population responses, with the arithmetic library of Sect.~\ref{early:certificate}, on 134 and 267 parameter intervals. It verifies the slope signs up to $a_-$ and from $a_+$ to $0.39$ separately. The directory \texttt{review} contains alternative rounding and coefficient checks. 
For the additional check in \texttt{prefix}, integrate both number responses at fixed physical radius using
\[
 (N_i)_\kappa
 =\int_0^R\frac{r^2}{\sqrt D}
 \left((\nu_i)_y\theta+\frac{\nu_i m_\kappa}{rD}\right)\dd r .
\]
\Needspace{23\baselineskip}
The surface terms vanish by~\eqref{early:layer}. Compute $N$ and $N-M$ by quadrature as well. This leaves only $W,A,T,\phi$ in the differential system of Sect.~\ref{early:independent}, with $\theta=\phi$. Recover $M_\kappa$ and $b_\kappa$ by~\eqref{early:layer-law} and compare $M_\kappa$ with the value from $T$. The two grids use endpoints in billionths. They give the following outward bounds.
\begin{center}
\begin{tabular}{@{}lrr@{}}
\toprule
 & Main & Refined\\
\midrule
Depth cells &134 &267\\
Radial steps &17\,863&68\,143\\
Lower bound for $b_*'$ through $K$ &$0.00088377$&$0.00088389$\\
Lower bound for $b_*'$ through $a_-$ &$4.40\cdot10^{-9}$&$5.11\cdot10^{-9}$\\
Upper bound for $b_*'$ from $a_+$ &$-6.15\cdot10^{-9}$&$-6.86\cdot10^{-9}$\\
Lower bound for $(\log(1+z_{c,*}))'$ &$0.74898$&$0.74931$\\
\bottomrule
\end{tabular}
\end{center}
To reproduce the illustration in Sect.~\ref{early:static}, supply the input pair \texttt{376499999 376500001} to \texttt{./prefix 128 6 1} in \texttt{independent/prefix}. The columns \texttt{dn0} and \texttt{dn1} enclose the two number responses on this small cell about $K$, where $c=1$. Use the background values at $K$ in \texttt{Counterexample/records/cross.log} for the illustrative decimal contributions. The numerical margins apply to the limiting model. The strict inequalities persist for the approximating fixed profiles, but the argument gives no effective threshold in $j$.
\endgroup

\chapter[The Critical Star and the Second Derivative of the Mass]{The Critical Star and the\\Second Derivative of the Mass}
\label{app:action-check}
\index{computer-assisted proof!critical star}
\begingroup
\setlength{\emergencystretch}{1.6em}
\allowdisplaybreaks[2]
\renewcommand{\arraystretch}{1.1}
\newcommand{\OO}{\mathcal O}

In Chapter~\ref{ch:critical} the mass derivative at fixed~$a$ and the
two endpoint signs locate a change in the number of growing radial modes. The calculation of the second derivative of the mass with respect to~$s$ uses bounds valid for every possible location of
$\kappa_\star$ in $I$. We first enclose the background and the two solutions~$(J_\sigma,m_\sigma)$ of the radial comparison systems, then the residual of a trial vector, and finally the error
in the cubic functional~$C_3$ evaluated at that vector. The normalization
$\mathfrak b$ in~\eqref{actnew:trial} is unrelated to the fractional binding
energy $b$.

\section{Bounds for the polytropes at fixed amplitude}\label{actnew:app:ode}
The computational part of the proof reduces to finitely many inequalities for the residuals of ordinary differential equations and for integrals of polynomials. We describe the normalization, the comparison test and the arithmetic model. The directory \texttt{supplement/action/code/} contains the inputs and verification programs. Its entry
point is \texttt{verify.sh}. All file names below are relative to
that directory. Numbers displayed as bounds below have been rounded outwards. The argument needs only one successful enclosure per inequality.

\subsection{Fixed surface}
Put $n=11/4$, $C_0=4\pi\sqrt2\,{\rm B}(3/2,9/4)$, $d=e^y-1$. Write $\langle\cdot\rangle_b$ for expectation under the beta law with parameters $(3/2,b)$. With $\epsv=1+dt$ and $V_0=\sqrt{1+dt/2}$ put
\begin{equation*}
 R_0=\langle\epsv^2 V_0\rangle_{9/4},\quad
 P_0=\tfrac{1}{3}\langle t(2+dt)V_0\rangle_{9/4},\quad
 Y_0=\langle\epsv^3 V_0\rangle_{5/4}.
\end{equation*}
The angularly integrated measure is $4\pi\sqrt2\,d^{3/2}t^{1/2}\epsv V_0\,dt$. Hence with $H=C_0d^n(1+d)^{-k}$ the moments are $\rho=HR_0$, $p=HdP_0$, $\rho_y=nHY_0/d$. The beta moments $(3/2)_j/(3/2+b)_j$ from~\cite[Eq.~(5.12.1)]{NISTDLMF} give their analytic factors termwise. The coefficients in $d$ of the three factors are bounded by $18$ since the square-root coefficients are bounded by $2^{-j}$. The code checks $|d|<0.45$ and adds $10^{-14}>18(0.45)^{48}/0.55$ after degree 47. The code also evaluates a diagnostic quantity that plays no part in these equations.

For the background use the radial coordinate $x\in[0,1]$ and set
\begin{equation*}
 T=e^\kappa-1,\quad \ell=(4\pi C_0 T^{n-1})^{-1/2},\quad
 u=1-x,\quad z=1-u^4,\quad d=Tu^4,\quad e=1+d .
\end{equation*}
Write $g=4u^3$, $G=4u^3/(1+u+u^2+u^3)$, so $z_x=g$ and $xz_x/z=G$. Define
\begin{equation*}
 R_1=u^{11}e^{-k}R_0,\quad p_0=u^{15}e^{-k}P_0,\quad
 \bar p=Tp_0,\qquad Y_1=nu^7 e^{-k}Y_0 .
\end{equation*}
Here $e^{-k}$ means $(1+d)^{-k}$. The variables $W_1,A,j,B_1,Z$ correspond to \texttt{W,A,j,B,Z} in \texttt{ev\_enclose.cpp} and \texttt{ev\_gap.cpp}. They are defined by
\begin{alignat*}{2}
 s_r&=zW_1=r^2/\ell^2,\qquad & A&=\frac{m}{4\pi C_0T^n r^3},\qquad j=J_\sigma/E_0,\\[2pt]
 B_1&=\frac{m_\sigma}{4\pi C_0 T^{n-1}r^3},\qquad &
 Z&=\frac{\int_0^r S\phi p\,dr}{4\pi C_0 E_0 T^{n+1}r^3}.
\end{alignat*}
Set $D_b=1-2Ts_r A$, $\tau=Ts_r(A+\bar p)/D_b$ and $\mathcal L_b=D_b/(eW_1(A+\bar p))$. Since $xr_x/r=G\mathcal L_b$, substitution into the mass equation and the radial comparison system yields
\begin{alignat*}{2}
  xW_{1,x}&=G(2D_b/(e(A+\bar p))-W_1),\qquad &
  xA_x&=G\mathcal L_b(R_1-3A),\\
  j_x&=-\frac{gW_1(1+2\tau)\mathcal L_b B_1}{eD_b^{3/2}},\qquad &
  xB_{1,x}&=G\mathcal L_b(Y_1e\sqrt{D_b}\,j/\sigma-3B_1),\\
 xZ_x&=G\mathcal L_b(p_0/(e\sqrt{D_b})-3Z).
\end{alignat*}
The regular central values are $A=R_1/3$, $W_1=2/(e(A+\bar p))$, $j=1/e$, $B_1=Y_1/(3\sigma)$ and $Z=p_0/(3e)$. The solution of the comparison system exists there by integrating the linear equations successively, since $W=O(r^2)$ and $C=O(r^{-2})$ give a contraction for $J_\sigma$ on a short interval. At the surface
\begin{equation*}
 E_0=\sqrt{D_b},\quad R=\ell\sqrt{W_1},\quad M=RTW_1 A,\quad
 \mathcal P=RW_1T^2E_0Z,\quad d_\sigma=E_0j-W_1B_1/D_b .
\end{equation*}
For $\sigma=1$, $m_1=\partial_\kappa m$ and $J_1=\phi\partial_\kappa y$ at fixed physical radius, by differentiating~\eqref{actnew:field} and using $p_y=\rho+p$. Since $\rho(R)=0$, the moving surface makes no contribution to $\partial_\kappa M$. Along the sequence~\eqref{actnew:ordlaw} with $a=1$ we thus obtain
\begin{equation}
 \frac{d}{d\kappa}\log M_{a=1}=\frac{B_1}{TA}\in(-1.479448,-1.479446)
 \quad(\kappa\in I,\ x=1,\ \sigma=1).\label{actnew:ordinary}
\end{equation}

The same integration determines the derivative of the binding fraction without a second
linearized equation. Put $v=M'/M$ and $s=(\log E_0)'$, with primes
denoting derivatives with respect to $\kappa$ along the sequence $a=1$. Differentiate $y(R)=0$ and
$E_0^2=1-2M/R$ to eliminate $R'$:
\[
 s=\partial_\kappa y(R)-\frac{M'}{R D_b}=d_1,\qquad
 r_0=\frac{E_0N}{M}=1-\frac{3TE_0Z}{4A}.
\]
The second identity is the pressure formula for $k=5/4$. Using
$M'-E_0N'=5Ms/8$ from Chapter~\ref{mod:polytropes} in $b=1-M/N$ gives
\begin{equation}
 b'_{a=1}=\frac{E_0}{r_0}
       \left(\frac{v-5s/8}{r_0}-v\right)
       \in(-0.003787,-0.003785)\qquad(\kappa\in I).
 \label{actnew:binding}
\end{equation}
The test at fixed~$a$ encloses both derivatives on the entire depth
interval on each mesh.

\subsection{Comparison on each cell}
The first cell has length $2^{-10}$. For each subsequent cell
with left endpoint $x_0>0$ choose the length
\[
 h=\min\bigl(N^{-1},2^{\lfloor\log_2 x_0\rfloor-4},1-x_0\bigr),
 \qquad N\in\{256,512\}.
\]
The two meshes have 337 and 577 cells, respectively. We check that all step sizes are dyadic and that adding a step size to a left endpoint gives the right endpoint exactly. Set $x=x_0+ht$, $0\leqslant t\leqslant1$, and $T=T_m+T_w\theta$, $|\theta|\leqslant1$, enclosing the whole parameter range. For the exponential we use the Taylor polynomial of degree 24 and bound the remainder by twice the first omitted term. The predictor $\widehat y$ is a polynomial of degrees 12 in $t$ and 8 in $\theta$ for the wide interval, with parameter degree 2 for $I$. For the fine endpoint calculations the parameter interval is included in the constant term. On each cell we bound the residual and initial discrepancy of the predictor directly.

Write the system as $w_i y_i'=F_i(x,y)$ with $w_i=1$ for $j$ and $w_i=x$ otherwise. Enclose $\delta_i\geqslant|w_i\widehat y_i'-F_i(x,\widehat y)|$. On a trial box about the polynomial range, interval differentiation gives a matrix $L$ of upper bounds on the diagonal partial derivatives and absolute bounds off the diagonal. Then the componentwise absolute error $e_y$ satisfies $w_i D^+(e_y)_i\leqslant(Le_y)_i+\delta_i$. The routine \texttt{advance} verifies an affine majorant $p(t)=(1-t)a+tc$, with $a$ enclosing the starting errors and $c\geqslant a$. It checks, at both endpoints,
\begin{equation*}
 w_i(c_i-a_i)>h((Lp)_i+\delta_i) .
\end{equation*}
Both sides are affine. For singular rows in the first cell it takes $a_i=c_i$ and checks strict negativity on the right. Regularity at the centre and the initial enclosure now exclude a first crossing. The majorant must stay inside the trial box. The right endpoint error plus the polynomial evaluation error initializes the next cell. Positivity of $W_1,A,D_b$ ensures continuation up to $x=1$ and transversality follows from $M>0$.

For $\sigma=15/16$ the cells that may contain a zero of $j$ lie in $[0.1171875,0.12109375]$ on the wide interval. There $B_1>0$, so $j_x<0$. The other cells have the required strict signs on each side. For $\sigma=6$ the same function is positive on every cell. The four integrals in~\eqref{actnew:data} use the cell ranges and
\begin{equation*}
 dr=2\ell\sqrt{W_1}\mathcal L_b\,d\sqrt z,\qquad
 \phi=E_0/(e\sqrt{D_b}),\qquad W=s_r Y_1/\phi .
\end{equation*}
One factors out $E_0$ until the surface is reached. For $C_0$, bounding the two factors of $4\int_0^1 t^8\sqrt{1-t^4}\,dt={\rm B}(3/2,9/4)$ separately at the endpoints of $65536$ equal cells gives $4.0338<C_0<4.0351$. For example, over $I$ the 337-cell enclosure for~\eqref{actnew:ordinary} lies in $[-1.47944732,-1.47944700]$.

\subsection{Arithmetic model}\label{actnew:arith}
We assume IEEE 754 binary64~\cite[Clauses~3--5 and~7]{IEEE754}, rounding to nearest, gradual underflow, correctly rounded basic operations and square root, with floating-point contraction and fast-math optimizations disabled. The verification scripts use the compiler flags \texttt{-ffp-contract=off} and \texttt{-fno-fast-math}. Scalar intervals expand endpoints by one floating-point step after addition, multiplication, positive reciprocal and square root. Polynomial coefficients are point values with a uniform error radius. The coefficient $\ell^1$ norm bounds the supremum on the reference box. For products, sum the absolute values of discarded terms and include each input error times the other coefficient norm and the product of errors. Each retained coefficient sums at most $m=13\cdot9=117$ products. A bound of $2.4\cdot10^{-16}m$ times the product of the coefficient norms covers the retained roundoff since this factor exceeds $\gamma_{2m}=2m\,2^{-53}/(1-2m\,2^{-53})$~\cite[Sect.~3.1]{HighamASNA}. Addition and predictor differentiation use $3\cdot10^{-16}$ times the output norm, and endpoint summation uses $3\cdot10^{-15}$ times the input norm. Nonnegative error sums use the enlargement $z\mapsto(1+10^{-9})z+10^{-290}$, covering at most $2m^2+100$ operations per accumulation and additive rounding errors of at most $2^{-1075}$ per operation. Reciprocals and square roots use the residuals $1-fp$ and $f-p^2$ of a candidate $p$, divided by positive lower bounds for $f$ and $\sqrt f+p$, respectively.

\section{The trial functions and their defects}\label{actnew:app:mom}
We specify the finite test in~\eqref{actnew:quadratic}. All its coefficients are exact binary64 values as read from \texttt{precise/ev\_orbit.dat}. No accuracy of a fitted eigenfunction is assumed. With $\ell$ from Sect.~\ref{actnew:app:ode} put $s_r=r^2/\ell^2$, $s_R=R^2/\ell^2$ and
\begin{equation*}
 Z=2(1+\sigma_0/s_R)\frac{s_r}{s_r+\sigma_0}-1,\quad
 X=2(1-E/E_0)/c_E-1,\qquad Y_L=2L/(\ell^2 c_L)-1 .
\end{equation*}
The first two entries are $\sigma_0,c_L$ and $c_E$ is the binary64 value of $0.30$. For $\kappa\in I$ the three arguments belong to $[-1,1]$ by monotonicity for $Z$ and cell checks for the other two. In terms of Chebyshev polynomials of the first kind the next entries specify, in the order shown,
\begin{align*}
 \xi_t&=\sum_{i=1}^{40}\xi_i(T_i(Z)-1),\\
 U&=\sum_{i+j\leqslant8,\ j\leqslant4}u_{ij}T_i(X)T_j(Y_L),\\
 F&=\sum_{l=0}^{14}\sum_{i+j\leqslant5,\ j\leqslant4} f_{lij}T_l(Z)T_i(X)T_j(Y_L).
\end{align*}
For $U$ the code checks that all entries of the $9\times5$ array outside the specified index set vanish. The array of $F$ is ordered by $l,i,j$, with $j$ fastest. The sums of the absolute values of the coefficients of $\xi_t,U,F$ are less than $1,2,50$, respectively.

\subsection{Momentum integrals}
Put~$d=e^y-1$. We use the normalized local kinetic energy~$t=(\epsv-1)/d$ and the squared direction cosine~$u=w^2/|v|^2$ relative to the radial direction. With independent beta laws of parameters~$(3/2,5/4)$ and~$(1/2,1)$, respectively, this change of variables gives, for spherical even integrands,
\begin{equation}
 S\int V\,d\omega=L_0\left\langle
 \frac{\sqrt{1+dt/2}}{1+dt}\,\epsv^4 V\right\rangle,\qquad
 L_0=\tfrac{11}{4} s_r(1-x)^7(1+d)^{-5/4} .\label{actnew:speed}
\end{equation}
Here $x$ is the radial coordinate of Sect.~\ref{actnew:app:ode}. In particular $\mathfrak{b}=\int_0^R\phi S\int U|v|^2/\epsv^2\,d\omega\,dr$, retaining the angular dependence of $U$. The factors multiplying the common weight inside the expectation are
\begin{center}
\begin{tabular}{ll}
\toprule
Moment & Polynomial\\
\midrule
$-D_b\nu_t$ & $\epsv^2w^2 F$\\
$S\pi_{qEU}$ & $\epsv^2w^2 U$\\
integrand for $\mathfrak{b}$ before $\phi\,dr$ & $\epsv^2|v|^2 U$\\
kinetic term in~\eqref{actnew:Qtest} & $(\mathcal N+w^2\nu_t)^2$\\
term for $\|\Delta_t\|_Y^2$ & $(\epsv^2(\xi_t-U)-\mathcal N-w^2\nu_t)^2$\\
\bottomrule
\end{tabular}
\end{center}
Since $X$ is linear in $t$ and $Y_L$ has bidegree $(2,1)$, the degrees are at most $(28,10)$. In $v_1=2t-1$ the common weight is $C\sqrt{1+p v_1}/(1+q_0 v_1)$, with $p=d/(4+d)$, $q_0=d/(2+d)$ and $0<C\leqslant1$. For $0<d<0.45$, $q_0<0.184$ and $p/q_0\leqslant2.45/4.45$. Convolution bounds the coefficient of order $j$ by $3(0.184)^j$. The weight is constant at $d=0$. The tail after degree 37 is below $4.26\cdot10^{-28}$. A $34\times6$ Gauss--Jacobi rule is exact through bidegree $(67,11)$~\cite[Sect.~3.5(v)]{NISTDLMF}, which covers $(28+37,10)$.

The identities $T_l'=lU_{l-1}$ and $U_{l-1}(\cos\theta)=\sin(l\theta)/\sin\theta$ for $l\geqslant1$ and $0<\theta<\pi$~\cite[Eqs.~(18.9.21) and~(18.5.2)]{NISTDLMF} give $|T_l'|\leqslant l^2$ on $[-1,1]$ by continuity at the endpoints. Together with $|rZ'|\leqslant4$ this gives $|R_E F|\leqslant39200$. Also $|v|^2<1.11$, $\epsv^2<2.11$, $|\tau|,|r\lambda'|<1$. First enclose the moment for $\nu_t$ and check $|\nu_t|<2$. Each polynomial in the table is then bounded by $2\cdot10^9$. The combined integral and quadrature tails are below $1.71\cdot10^{-18}$, covered by the allowance $10^{-15}$.

The node generators verify orthogonality and norms of monic polynomials $p_n$ by rational beta moments. Following the Jacobi matrix construction of Golub and Welsch~\cite[Sect.~2]{GolubWelsch1969}, we use NumPy~\cite{HarrisNumPy} to compute eigenvalues as initial guesses for the roots. Newton iteration refines these guesses before the rational checks. Opposite endpoint signs on disjoint rational intervals of half-width at most $2^{-210}$ isolate all $n$ roots. The recurrence bounds the coefficient sum by $3^n$, hence the first two derivatives by $n^2 3^n$ on $[0,1]$. At a node $t_i$ the weight is $\|p_{n-1}\|^2/(p_n'(t_i)p_{n-1}(t_i))$ by integrating the Lagrange polynomial against $p_{n-1}$. Rational comparisons check containment in the stored intervals. An independent verification integrates the Lagrange polynomials directly and checks all 155 pairs in the auxiliary, fine and cubic rules.

\subsection{Radial integration}
After enclosing the whole parameter interval, absorb positive powers of its normalized coordinate into the error radius. For $\Lambda=\ell E_0$ the remaining radial measure is
\begin{equation*}
 \frac{\phi\,dr}{\Lambda}
 =\frac{\sqrt{W_1}\,4(1-x)^3\mathcal L_b}{(1+d)\sqrt{D_b}\sqrt{1+(1-x)+(1-x)^2+(1-x)^3}}\frac{dx}{\sqrt x}.
\end{equation*}
On each cell use degree 12 in $\theta$ where $x=x_0+h(1+\theta)/2$. Keep the first-cell singular weight exactly. Its moments $m_j=\int_0^1(2t-1)^j t^{-1/2}\,dt$ satisfy $m_0=2$, $m_j=(1-jm_{j-1})/(j+1/2)$ by parts. Elsewhere expand $x^{-1/2}$ by the residual rule and use the uniform moments, zero for odd $j$ and $1/(j+1)$ for even $j$. For univariate products the retained roundoff factor is $3.2\cdot10^{-15}>\gamma_{26}$, with the other bounds as in Sect.~\ref{actnew:arith}.

The program \texttt{precise/check.cpp} computes lower bounds at the two endpoints. Columns two and three list the bounds at the left and right endpoints, respectively. The last column gives an upper bound for $16e/\sqrt\Lambda$ throughout $I$, obtained from the upper bounds for both squared defects.
\begin{center}
\begin{tabular}{rccc}
\toprule
Cells & $10^9(Q[z]-16e^2)/\Lambda$ at left & $-10^9 Q[z]/\Lambda$ at right & interval bound\\
\midrule
337 & $1.22$ & $0.960$ & $0.000284$\\
577 & $2.04$ & $1.78$ & $0.000279$\\
1073 & $1.71$ & $1.45$ & $0.00029$\\
\bottomrule
\end{tabular}
\end{center}
For example the 337-cell run on $I$ gives $-0.257422<\mathfrak{b}/\Lambda<-0.257421$ and $\|\Delta_t\|_Y^2/\Lambda<2.15\cdot10^{-10}$. These are uniform enclosures over $I$, including the unknown $\kappa_\star$.

\section{Error bounds for the third variation}\label{actnew:app:errors}
The second integration by parts removes~$P_E$ from the cubic functional~$C_3$, at the cost of a singular vector field near circular orbits in~\eqref{actnew:eq:rem}. We control $d$ in the kinetic norm away from this set and use a uniform bound on $d/E$ close to it. To obtain the latter bound we first estimate the errors in both metric components.

\subsection{Field estimates}
At the selected star we compare the exact perturbation~$g_0=\mathfrak b y_*$ with the trial perturbation~$z$ of~\eqref{actnew:trial}. In this appendix~$\widehat g=g_0-z$ denotes their difference. Thus~$\|\widehat g\|_X<0.000154$ by~\eqref{actnew:eq:inputs} and~$d=-T\widehat g$ by~\eqref{actnew:eq:small}. With~$a=w^2/\epsv^2$, write~$A_t=\xi_t-a\nu_t-D/E$ for the trial approximation to~$A=(h-D)/E$. The subscript~$t$ denotes a trial quantity. Over the matter interval and all momenta in the support, \texttt{fifth/geometry.cpp} gives the following bounds uniformly for $\kappa\in I$.
\begin{align}
 D_b&>0.72,\quad C_{\rm orb}/r^2>0.015,\quad |x\mathfrak a_x/\mathfrak a|<2.23,\nonumber\\
 \tau&<0.201,\quad |\gamma_\lambda|<0.132,\quad S\rho<0.21,\quad Sp<0.0145,\quad S\rho_y<2.79,\nonumber\\
 |r_2|&<1.56\cdot10^{-6},\qquad \int_0^R |r_2|/D_r\,dr<1.96\cdot10^{-6},\label{actnew:geometry}\\
 |A_t-U|&<0.00035,\qquad |R_E A_t|<0.00168,\qquad |A_t+EA_{t,E}|<8.13 .\nonumber
\end{align}
For the first line $x=r^2$. Differentiate~\eqref{actnew:concave} with $r\partial_r$ using
\begin{align*}
 r\partial_r(S\rho,Sp,m/r)&=(2S\rho-\tau S\rho_y,2Sp-\tau SA_r,S\rho-m/r),\\
 x\mathfrak a_x/\mathfrak a&=rC_{\rm orb}'/(2C_{\rm orb})-1-\tau .
\end{align*}
Cancel the common $r^2$ at the centre before division. For $S\rho_y,S\sigma_z$ in~\eqref{actnew:speed} the polynomial factors are $\epsv^4$ and $-\epsv^2(gZ_1+w^2\nu_t)$. The quadrature of Sect.~\ref{actnew:app:mom} applies.

Multiplying the three expressions in the last line of~\eqref{actnew:geometry} by $g=\epsv^2$ gives polynomials of bidegree at most $(14,5)$ in~$(t,u)$. Evaluate them on $28\times10$ Chebyshev roots and multiply the largest absolute bound by two. This is the Ehlich--Zeller estimate~\cite{EhlichZeller1964} applied in each variable at twice the degree. For the version with Chebyshev zeros see~\cite[Thm.~1.1 and the remark after Prop.~1.2]{Bos2018}. To verify the factor, normalize a real univariate polynomial $P$ of degree $n$ to supremum one on $[0,1]$ and set $p(\theta)=P((1+\cos\theta)/2)$. The sharpened Bernstein inequality gives $|p'|\leqslant n\sqrt{1-p^2}$~\cite[Satz~8 and correction]{VanDerCorputSchaake}. We give a variant of the zero count in~\cite[pp.~113--114]{Erdos1939Trig}. If the inequality failed at a point, a translated cosine of frequency $n$ and amplitude greater than one could match both the value and the derivative there. The difference alternates strictly in sign at the $2n$ extrema of the comparison cosine and has a multiple zero, giving more than $2n$ zeros counted with multiplicity. Thus $\arccos p$ is $n$-Lipschitz, by first scaling $p$ slightly down. The angular distance to the nearest node is at most $\pi/(4n)$, giving a factor of $\sqrt2$ in each variable. To evaluate the cosines, we reduce the angles by reflection to $[0,\pi/2]$ and use a Taylor polynomial of degree 32 with error below $10^{-28}$.

Write $\Delta\xi=\xi-\xi_t$, $\Delta\nu=\nu-\nu_t$. By~\eqref{actnew:fieldnorm} and~\eqref{actnew:eq:inputs}, $|\Delta\nu|\leqslant7.3\|\widehat g\|_X<0.00114$. Since $z/q=\Delta_t-E\xi_t+EU$,
\begin{equation*}
 D_r(\xi_z-\xi_t)'=r_2+S\pi_{q\Delta_t}.
\end{equation*}
Both fields vanish at the surface. Since $\Delta_t=E(A_t-U)$ and $e^\mu\int qw^2\,dv=A_r$, we have $|\pi_{q\Delta_t}|\leqslant0.00035A_r$. Also $\int_0^R SA_r/D_r\,dr=-\log\phi(0)=\kappa-\log E_0<0.55$ by~\eqref{actnew:data} and the surface formula. Integrating inwards and using $\xi-\xi_z=\xi_{\widehat g}$ gives
\begin{equation}
 |\Delta\xi|\leqslant14.3\|\widehat g\|_X+1.96\cdot10^{-6}+0.00035\cdot0.55<0.0031 .\label{actnew:dxi}
\end{equation}
Now $A-U=(A_t-U)+\Delta\xi-a\Delta\nu$ and $0\leqslant a\leqslant0.52$, so $|A-U|<0.005$. The orbit average of $D$ vanishes and $E,U$ are constant along each orbit. Hence $|P/E-U|=|\OO(A-U)|<0.005$ and $|d/E|=|(I-\OO)(A-U)|<0.01$. Also
\begin{equation*}
 |\widehat g/(qE)|=|\OO(A-U)-\Delta\xi-(A_t-U)|<0.0085 .
\end{equation*}
Taking differences in~\eqref{actnew:eq:field} yields
\begin{align*}
 |r\Delta\nu'|&\leqslant(2.79\cdot0.0085+0.00114)/0.72<0.035,\\
 |r\Delta\xi'|&\leqslant(1.029\cdot0.00114+1.56\cdot10^{-6}+0.2245\cdot0.0081)/0.72<0.0043 .
\end{align*}
The second bound uses $|\pi_{\widehat g}+\pi_{q\Delta_t}|\leqslant(0.005+0.0031)A_r$. The identities $Ea_E=2(1-a)$ and \mbox{$R_E a=2(1-1/g-\tau-(1-\tau)a)$} give $|R_Ea|\leqslant2.5$ and $|a+Ea_E|\leqslant2$. For the radial derivative this gives
\begin{equation*}
 |R_E(A-A_t)|\leqslant |r\Delta\xi'|+0.52|r\Delta\nu'|
                                  +2.5|\Delta\nu| .
\end{equation*}
For $A+EA_E$ the corresponding error is $\Delta\xi-(a+Ea_E)\Delta\nu$. With~\eqref{actnew:geometry} we obtain
\begin{equation}
 |R_E A|<0.1,\qquad |A+EA_E|<10 .\label{actnew:truebound}
\end{equation}

\subsection{A neighbourhood of the circular orbits}
At fixed $r>0$, take $(z_v,w)=(|v|^2,w)$, so $dv=\pi\,dz_v\,dw$. The affine coordinates $a_0=(1-\tau)z_v-\tau$ and $b_0=\sqrt{C_{\rm orb}}w$ satisfy
\begin{equation*}
 \sigma^2=a_0^2+g b_0^2\geqslant a_0^2+b_0^2,\qquad
 dv=\frac{\pi\,da_0\,db_0}{(1-\tau)\sqrt{C_{\rm orb}}}.
\end{equation*}
Enlarge $\{\sigma<h_0\}$ to the disk of radius $h_0$ in these coordinates. The integral of $(a_0^2+b_0^2)^{-1/2}$ over this disk is $2\pi h_0$. Since $qE^2\leqslant1.25$, $e^\lambda<1.2$, $\sqrt{C_{\rm orb}}\geqslant0.1r$ and $R<2$, we obtain
\begin{equation*}
 \int_{\sigma<h_0}\frac{qE^2}{\sigma}\,d\Gamma
 \leqslant8\pi^3\cdot1.25\cdot1.2\,h_0
 \int_0^R\frac{r^2\,dr}{(1-\tau)\sqrt{C_{\rm orb}}}<10^4 h_0 .
\end{equation*}
The apparent singularity at the centre in the velocity Jacobian costs at most one power of~$r$, absorbed by the factor~$r^2$ in the spatial volume element. We have thus gained one power of~$h_0$ near the circular orbits. On the complement we use~$1/\sigma\leqslant1/h_0$. Take $h_0=0.0003$ and use~\eqref{actnew:eq:small} on $\{\sigma\geqslant h_0\}$ and $|d/E|<0.01$ on the remaining set. Together these estimates give
\begin{equation*}
 \int q\,d^2/\sigma\,d\Gamma
 \leqslant(0.00024)^2/h_0+10^4h_0(0.01)^2=0.000492 .
\end{equation*}
In~\eqref{actnew:eq:div} the parentheses have modulus below $4$ by~\eqref{actnew:geometry} and $\mathfrak a u^2\leqslant\sigma^2$. Hence, using $|a_0|\leqslant\sigma$, $g<2.11$ and~\eqref{actnew:truebound}, we have
\begin{align*}
 |V(h-D)|&\leqslant10+2.11\cdot0.1/\sigma ,\\
 |d\,\operatorname{div}_\Gamma V|
 &\leqslant0.01(1+2\cdot2.11\cdot4/\sigma) .
\end{align*}
Inserting these inequalities into~\eqref{actnew:eq:rem} gives
\begin{equation}
 |I_d|\leqslant30.01(0.00024)^2+
 (3\cdot2.11\cdot0.1+2\cdot2.11\cdot4\cdot0.01)\,0.000492<0.0005 .
 \label{actnew:smallrem}
\end{equation}
This is also an absolute integrability estimate independent of the lower cutoff on $L$.

\subsection{Local moments}
The program \texttt{fifth/cubic.cpp} uses the same beta variables.
With $d_b=e^y-1$ and $\epsv=1+d_b t$, the common factor is
$\sqrt{1+d_b t/2}/\epsv^5$. By the degrees of the trial polynomials,
each of $F$, $R_E F$, $R_E^2F$, $EF_E$ and $R_E(EF_E)$ has
bidegree at most $(9,4)$. The polynomials $gJ_F,gZ_1,gEZ_{1,E},gR_E Z_1$ have degrees at most $(11,5)$, and $g^2 X_\chi D/E,g^2\widetilde T_3/E$ at most $(22,10)$. For the distribution term use $f/(qE)=(e^y/\epsv-1)/k$. After denominators are cleared the degrees are at most $(44,20)$.

On the complex disk $|2t-1|\leqslant4$ we have $|\epsv|\geqslant0.325$ and the common factor is analytic with modulus below 400. Truncation at degree 90 gives degrees at most $(134,20)$, within the exactness range of the $68\times12$ Gauss--Jacobi rule. From the coefficient sums, $|R_E Z|\leqslant4$, $|R_E^2 Z|\leqslant8$ and the Chebyshev derivative bounds,
\begin{alignat*}{2}
 |F|&<50,\qquad & |R_E F|&\leqslant39200,\qquad |R_E^2F|<3.1\cdot10^7,\\
 |EF_E|&<8750,\qquad & |R_E(EF_E)|&<6.86\cdot10^6 .
\end{alignat*}
In~\eqref{actnew:local} use $|r\tau'|<5$, $|r\gamma_\lambda'|<10$ from~\eqref{actnew:geometry} and the field equations. This gives $|X_\chi D/E|<10^{12}$ and bounds the cleared polynomials on the real rectangle by $10^{30}$. The integral and quadrature tails together are at most $2\cdot10^{30}\cdot400\cdot(4/3)4^{-91}<10^{-14}$, the allowance per moment.

The enclosures below use the direct sum in~\eqref{actnew:eq:finalC} with its indicated signs. Each individual row lists the quantity in the first column divided by $\Lambda$.
\begin{center}\small
\begin{tabular}{lcc}
\toprule
Quantity & 337 cells & 577 cells\\
\midrule
$\widetilde G'''$ & $[0.68958,0.71280]$ & $[0.68972,0.71266]$\\
$\int fh_3\,d\Gamma$ & $[-0.05804,-0.05637]$ & $[-0.05803,-0.05638]$\\
$3(D,h_2)_Y$ & $[-0.82896,-0.81066]$ & $[-0.82883,-0.81079]$\\
$3(D,\widetilde{X_\chi h})_Y$ & $[-1.61961,-1.58488]$ & $[-1.61941,-1.58508]$\\
$(D,X_\chi D)_Y$ & $[-1.15144,-1.15133]$ & $[-1.15144,-1.15133]$\\
$\widetilde{\mathcal C}$ & $[0.35045,0.42845]$ & $[0.35094,0.42796]$\\
\bottomrule
\end{tabular}
\end{center}
Restoring the scale gives $0.094<\widetilde{\mathcal C}<0.121$. We also get
\begin{align*}
 \|D\|_Y^2/\Lambda&<0.34,\quad \|\widetilde T_3\|_Y^2/\Lambda<4.5,\qquad
 |\xi|<1.01,\quad|\nu|<0.50,\\
 \mathcal M^2&=\sup_r\frac{S^2\rho_y}{D_b^2}\int J_F^2\,d\omega<44 .
\end{align*}

\Needspace{19\baselineskip}
\subsection{Total error in the cubic functional}
Replacing the two moments in~\eqref{actnew:local} changes the bracket by
\begin{equation*}
 \frac{X_\chi h-\widetilde{X_\chi h}}{E}
   =\frac{J_FS}{D_b}\bigl(a\sigma_{\widehat g}-\pi_{\widehat g}\bigr).
\end{equation*}
The momentum integral in parentheses has kernel $\epsilon_{v'}(a(v)-a(v'))$ against $\widehat g(r,v')\,dv'$. Since $|a(v)-a(v')|\leqslant0.52$, Cauchy--Schwarz gives
\begin{equation*}
 |a\sigma_{\widehat g}-\pi_{\widehat g}|^2
 \leqslant0.52^2 e^{-\mu}\rho_y\int\widehat g^2/q\,dv' .
\end{equation*}
Multiplying by $qE^2J_F^2S^2/D_b^2$ and integrating in $d\Gamma$ gives
\[
 \|X_\chi h-\widetilde{X_\chi h}\|_Y\leqslant0.52\mathcal M\|\widehat g\|_X<0.00054.
\]

For the geometric term in~\eqref{actnew:eq:geom}, the bound $|\sigma_{\widehat g}+\pi_{\widehat g}|\leqslant1.52\sigma_{|\widehat g|}$ gives an integral against $\phi S\,dr$ of at most $1.52\|E\|_Y\|\widehat g\|_X$, with $\|E\|_Y^2<2.60$. Restoring $\Lambda<0.28$ gives $\|D\|_Y<0.31$ and $\|\widetilde T_3\|_Y<1.13$. The four errors in~\eqref{actnew:eq:finalC} are therefore bounded as follows.
\begin{center}
\begin{tabular}{lll}
\toprule
Source & Estimate & Upper bound\\
\midrule
$G'''$ & $6\cdot1.01\cdot0.50\cdot1.52\cdot1.62\,\|\widehat g\|_X$ & $0.00116$\\
$3(D,X_\chi h)_Y$ & $3\cdot0.31\cdot0.00054$ & $0.00051$\\
$3(d,T_3)_Y$ & $3\cdot0.00024(1.13+2\cdot0.00054)$ & $0.00082$\\
$I_d$ & \eqref{actnew:smallrem} & $0.00050$\\
\bottomrule
\end{tabular}
\end{center}
Adding the four strict upper bounds gives $|C_3(v_0)-\widetilde{\mathcal C}|<0.00299$, proving~\eqref{actnew:cerr}.

\paragraph{Reproducing the bounds.}
In the directory \texttt{supplement/action/code/}, run the command \mbox{\texttt{sh verify.sh python3}}. The computation uses a C++17 compiler selected by
\texttt{CXX} and Python with NumPy. The script \texttt{ev\_verify.sh}
encloses the background equations and the radial comparison systems on two meshes, regenerates
the quadrature data and evaluates the trial and cubic bounds.
The script \texttt{audit6/ordinary.sh} checks both fixed-$a$ derivatives~\eqref{actnew:ordinary} and~\eqref{actnew:binding}.
The script \texttt{audit6/stress.sh} repeats the critical tests with
1073 cells and checks for undefined behaviour.
Finally \texttt{audit6/nodes\_independent.py} checks the quadrature
intervals by a second rational calculation. The additional meshes
test the implementation. Each inequality in the proof uses a
successful enclosure with the arithmetic assumptions of
Sect.~\ref{actnew:arith}.
\endgroup

\pretolerance=100\tolerance=200\hyphenpenalty=50
\chapter{Notation and Guide to the Proofs}\label{app:guide}

\section{Notation and normalization conventions}
\index{notation!normalizations}

We set the particle rest mass and the gravitational constant \(G\) equal to one. We use \(c=1\) except in
Sects.~\ref{speed:scaling}, \ref{speed:action} and~\ref{speed:limit},
which restore physical momenta and time. Time is normalized by \(\mu(\infty)=0\). Unless explicitly stated otherwise, a star is spherical, static and isotropic, with a regular centre, a finite matter radius and a Schwarzschild exterior. Perturbations in the stability theorem are spherical and may depend on the relative direction of \(x\) and \(v\). The table also specifies which variables we hold fixed when taking derivatives.

\smallskip
\begin{longtable}{@{}p{.22\linewidth}@{\hspace{.025\linewidth}}p{.745\linewidth}@{}}
\caption{Notation for equilibria and radial perturbations.}\label{guide:symbols}\\
\toprule
Symbol & Meaning and normalization\\ \midrule
\endfirsthead
\toprule
Symbol & Meaning and normalization (continued)\\ \midrule
\endhead
\bottomrule\endfoot
\(r,w,L\) & \(r=|x|\), \(w=x\cdot v/r\), \(L=|x\times v|^2\). The angular momentum magnitude is $\sqrt L$. Expressions at the centre are interpreted by the regular limit.\\[.25em]
\(\epsilon_v,E,E_0\) & \(\epsilon_v=(1+|v|^2)^{1/2}\), \(E=e^\mu\epsilon_v\), \(E_0\) is the cutoff energy measured with the same asymptotic time. The occupied region is \(E<E_0\).\\[.25em]
\(m,\lambda,\mu\) & The enclosed mass satisfies \(m'=4\pi r^2\rho\) and \(e^{-2\lambda}=1-2m/r\). The lapse is \(e^\mu\). A prime on these radial fields is a radial derivative.\\[.25em]
\(y,\kappa,R\) & \(y=\log E_0-\mu\), \(\kappa=y(0)\), \(R\) is the first zero of \(y\) on a compact star. At \(R\), \(E_0^2=1-2m(R)/R\).\\[.25em]
\(\eta,\Phi,A_0,a\) & \(\eta=1-E/E_0\). In the matter region the phase density is \(A_0\Phi(a\eta)\). We fix $\Phi,A_0$. A fixed-$a$ sequence keeps the dimensionless ratio $a=E_0/T$ constant. On a fixed-number graph, $a=a(\kappa)$ satisfies $N(\kappa,a)=N_*$.\\[.25em]
\(n,\rho,p\) & Local particle number density, energy density and radial pressure, respectively. In Appendix~\ref{mod:certificate}, \(\nu\) denotes the number density and \(n=\nu/C_0\) its normalized value.\\[.25em]
\(M,N,N_*,b\) & \(M=m(R)\), \(N=\iint e^\lambda f\,dx\,dv\), \(N_*\) is a prescribed number, \mbox{\(b=1-M/N\)}. The factor \(e^\lambda\) in \(N\) contributes to its variation.\\[.25em]
\(J,\widehat b\) & On the two-parameter sheet \(J=M_\kappa N_a-M_aN_\kappa\). Hats indicate restriction to \(N=N_*\). Where \(N_a\ne0\), we have \(\widehat b'=-J/(N_*N_a)\). The partial derivative \(\partial_\kappa b\) holds \(a\) fixed.\\[.25em]
\(C,\chi\) & \(C(u)=A_0\int_0^{u/A_0}\Phi^{-1}(s)\,ds\) is fixed as a function on the occupied range. An angular Casimir of the spherical flow has density \(\chi(f,L)\) and uses proper phase volume. Constancy along a motion and constancy across a family of stars are separate statements.\\[.25em]
\(q,X\) & \(q=-\partial_E f_0\) at the selected equilibrium. \(X\) uses measure \(e^\lambda q^{-1}\,dx\,dv\) on its occupied set and simultaneous rotational invariance. The subscript \(\kappa\) restores the background dependence.\\[.25em]
\(\mathcal B,\mathcal L,Q\) & The skew-adjoint transport operator with its metric correction, the bounded self-adjoint energy operator, and \(Q[g,h]=(\mathcal Lg,h)_X\). The evolution generator uses the ordered product \(\mathcal B\mathcal L\) on its domain.\\[.25em]
\(V,H\) & \(V=\ker DM\cap\ker DN\), \(H=\overline{\mathrm{Ran}\,\mathcal B}^{\,X}\subset V\). A vector in the radical of the constrained form pairs to zero with every vector in the constraint space.\\[.25em]
\(c_1,\Psi_a,\varepsilon\) & For a simple cutoff \(c_1=\Phi'(0)>0\), \(\Psi_a(\eta)=\Phi(a\eta)/(c_1a)\) on \(\eta>0\), \(\Psi_0(\eta)=\eta_+\). The small parameter is \(\varepsilon=(A_0c_1N_*^2)^{-1}\).\\[.25em]
\(\kappa_b,\kappa_*\) & First strict binding maximum and infimum of parameters admitting a dynamically accessible perturbation of negative energy on the specified model curve, respectively, where defined. Superscript \(K\) in the King estimates refers to the normalized sequence with $a=1$.\\[.25em]
\(\xi,\mathbf u,\mathfrak w_\kappa\) & In~\eqref{pol:eq:Cweight17}, $\xi=r/R_\kappa$, $\mathbf u=v/\sqrt{e^{2y}-1}$ in the matter region. The measure becomes $qe^\lambda\,dx\,dv=\mathfrak w_\kappa\,d\varpi$.\\[.25em]
\(d,u\) & In Sect.~\ref{kingall:section}, $d=1-e^{-\kappa}$ and $u=ad$. On a ray the King parameter~$a$ is constant.\\[.25em]
\(\beta,\xi,h\) & In Chapter~\ref{ch:early} a measure of thresholds, one energy threshold and the depth difference $h=3/25$. The test depth $K=753/2000$ is local to that example.\\[.25em]
\(n_{\rm grow},\kappa_\star\) & Radial growing modes counted with algebraic multiplicity and a selected critical depth in Chapter~\ref{ch:critical}. The selected depth $\kappa_\star$ need not coincide with the first onset $\kappa_*$.\\[.25em]
\(\zeta,\mathscr F\) & $\zeta=\mu_\star(0)-\mu(0)$ increases with the central redshift measured relative to infinity. $\mathscr F$ denotes the distribution function in rescaled actions fixed by the reference star.\\[.25em]
\(P,\mathcal I,\alpha\) & The radial action \(\mathcal I=(2\pi)^{-1}\oint P\,dr\) uses the canonical momentum \(P=e^\lambda w\). In Chapter~\ref{ch:actions}, \(\alpha\) scales \(\mathcal I\) and \(\sqrt L\) together. Then \(N=\alpha^3N_{\rm ref}\).\\
\end{longtable}

For King models $\mathcal J=J$, $\mathcal V=V$, and $H_X$ denotes the accessible space in the $X$ representation. A unitary map carries $H_X$ to the corresponding subspace of $Y$. In Chapter~\ref{ch:optimal-lift}, $\mathsf K$ denotes a reduced operator and $K$ an endpoint of a parameter interval.

At a fixed-number peak $M=N_*(1-\widehat b)$ has a local minimum. On a fixed-$a$ King sequence $N$ may vary to first order at a peak of $b$. Along any differentiable sequence,
\[
 (N-M)'=(Nb)'=N b'+N'b .
\]
At fixed particle number this is $N_*\widehat b'$, whereas at a binding peak on a fixed-$a$ sequence it is $N'b$.

\section{How the proofs fit together}\label{guide:proofs}
\index{first-peak theorem!proof dependencies}

Figure~\ref{guide:dependency} in Sect.~\ref{fp:sec:proof} traces the construction of the first binding maximum. The following guide identifies the constraints, spaces and estimates used in each comparison.

\paragraph{Conserved quantities and variations.}
Proposition~\ref{co:first-law} gives the first law for a fixed microscopic law and amplitude. The functional involved in this identity has the same integrand along the family, but its value may vary from one equilibrium to another. For the physical variation of a single equilibrium, the canonical flow in Sect.~\ref{var:lagrangian} preserves every angular Casimir. Equation~\eqref{var:canonical-mass} determines the mass function of the displaced matter and hence the radial metric coefficient. Proposition~\ref{var:canonical-gradients} identifies the mass gradient at fixed canonical momentum. Proposition~\ref{var:hessian} and~\eqref{var:curve-hessian} explain why the second mass derivative along an exact rearrangement agrees with the quadratic energy under the stated regularity conditions.

\paragraph{From the energy to the evolution.}
The flux identity~\eqref{lin:flux} and the angular constraints~\eqref{var:physical-constraints} put the closed accessible space $H$ inside $V$. Proposition~\ref{ops:core} identifies the domain of $\mathcal B$ and a core for this operator. Theorem~\ref{lin:mode-count} counts growing modes on $H$. Coercivity on $H$ gives the all-time bound~\eqref{lin:bound}. Theorem~\ref{lin:stability-levels} applies the same lower bound to $U(t)g-g$ to control the evolution on $X$. Table~\ref{lin:tests} distinguishes the conclusions at zero energy.

\paragraph{The first maximum at fixed number.}
Proposition~\ref{weak:observables} and Theorem~\ref{weak:seed} give the estimates used to construct the fixed-number graph and establish a positive gap at the weak-field end. In Sect.~\ref{app:sec:moments}, we treat the moving boundary. In Sect.~\ref{app:sec:seed}, we prove convergence of the field maps. Proposition~\ref{weak:endpoint} supplies a finite endpoint of negative slope, using the strong-field result of Had\v{z}i\'c, Lin, and Rein~\cite[Theorem~4.3 and corrected Lemma~4.4]{HLRcorrected}. The proof of Theorem~\ref{fp:main} constructs the graph between these regimes. Proposition~\ref{resp:complete} and~\eqref{resp:det} identify the constrained kernel. Proposition~\ref{resp:continue} tracks the negative index of the form on $V$. At each stationary point up to and including the first peak, Lemma~\ref{resp:detect} and Corollary~\ref{resp:persistence} retain the positive gap on $H$.

\paragraph{Changing the law or the sequence.}
For polytropes, Proposition~\ref{pol:mass-critical-pn} computes the initial mass slope at~$k=3/2$. Proposition~\ref{pol:mass-slope} uses the two constraints to determine its sign through the first binding maximum for~$3/2\leqslant k<7/2$ whenever that maximum exists on the initial component. In Sect.~\ref{pol:passage-appendix}, we supply the return estimates at the near-critical endpoints. The radius-independent estimate of Theorem~\ref{pol:uniform-sr-gap} also applies to King models at fixed~$a$ with $0<\kappa\leqslant1/200$. On a level set of the King particle number, Proposition~\ref{mod:gen:prop:king-arbitrary-local} constructs the local curve for every positive pair of data. Conjecture~\ref{fp:king-conjecture} concerns its continuation. Corollary~\ref{mod:king-conditional} applies to each pair for which the curve admits the required continuation. Theorem~\ref{mod:thm:conditional-general} lists the assumptions for other microscopic laws.

\paragraph{Density and orbital actions.}
Theorem~\ref{lift:explicit-theorem} constructs the perturbation of minimum kinetic norm at prescribed accessible density. Equation~\eqref{lift:explicit-energy} evaluates its energy. Proposition~\ref{lift:prop:trace-tail} and Theorem~\ref{lift:thm:first-onset-bracket} give a conditional test for first onset. Along the local family with a fixed profile in rescaled actions in Theorem~\ref{act:seed}, the power laws near the surface in~\eqref{act:edge-powers} and norm continuity of the operator in~\eqref{act:seed-gap-transfer} preserve the positive gap. Theorem~\ref{act:turning} gives a local turning-point criterion under a transversality hypothesis. In Chapter~\ref{ch:critical} we prove the spectral crossing directly for the star of Theorem~\ref{act:realized}.

\section{Computer-assisted proofs and their inputs}
\label{guide:december}
\index{computer-assisted proof}
Program paths below are relative to \path{supplement/} in the book sources. Both King tests use the same radial integrator.

\paragraph{First peaks.}
Theorem~\ref{king:all-shapes} uses the response determinant and
Proposition~\ref{kingall:sign}. Appendix~\ref{mod:certificate} gives
the calculation for this proposition in \path{king/} and the extra tests on $|a-1|\leqslant2^{-10}$. Theorem~\ref{early:main} uses the two-layer
estimates of Appendix~\ref{app:layers-check}. The radial validation
in \path{early/Counterexample/} is checked by additional calculations
in \path{early/independent/}. The strict inequalities persist under polynomial approximation on the occupied side. This proves existence without specifying individual polynomial coefficients. Corollary~\ref{early:twopaths}
then uses Theorem~\ref{fp:main}.

\paragraph{Mass and action.}
The count in Proposition~\ref{actnew:modes} and the sign test in
Chapter~\ref{ch:optimal-lift} are the analytic inputs to the example at fixed~$a$. Appendix~\ref{app:action-check} supplies the estimates obtained
with \path{action/code/}. They control both the sign change at fixed~$a$ and
the curvature of the mass at the extremum on the action family. The Jordan chain at zero explains why the mode count at the critical star alone cannot establish boundedness of the evolution group.
Proposition~\ref{speed:finite}, Theorem~\ref{speed:bound} and
Theorem~\ref{speed:vp} concern the units and limits of the comparison.
Neither mass theorem requires convergence from a Newtonian branch.

\section{Source versions and levels of numerical evidence}
\label{guide:source-audit}
One paper may describe several families of stars, compare several
diagnostics or present the same calculation in two coordinate systems.
The literature register lists 60 sources, while the study of binding peaks records 228 comparisons, some of which overlap.
For example, the 2,234 markers in Figure~4 of
G\"unther--Straub--Rein include samples plotted in two coordinate
systems. Several markers can thus refer to the same equilibrium.

The edition matters when a proof depends on an endpoint condition.
In Ipser's journal article~\cite[pp.~1102--1110]{Ipser80}, the common
functional density, the prescribed mass spectrum and the occupied-side
trace enter the hypotheses. Constancy of a single functional value
does not encode these data. One must also distinguish the sufficient
criterion from its conjectured converse. For the strong-field argument
we use the corrected Lemma~4.4 of Had\v zi\'c, Lin, and Rein~\cite{HLRcorrected}.
In the finite-extent criterion of Fj\"allborg, Heinzle, and Uggla,
the first remark after Theorem~4.2 of~\cite{FHU07} includes $n=3$
under its stated $C^1$ endpoint condition.

Table~\ref{hist:matched-table} compares the fixed-$a$ polytropic ($k=1$) and King
sequences. To compare two numerical results, first identify the
distribution, its cutoff trace, the sequence parameter and the
quantities held fixed. Then compare the perturbations, the observable
and its coordinates, and the duration and resolution of each run.
A typical resolution quoted for a study need not be the resolution
of a particular run. A classifier assigns a label without evolving the star in time. Reading a Ritz graph introduces a plotting uncertainty in addition
to the generally uncontrolled spectral truncation error. A finite
observation time can miss later collapse. Collapse after a
finite-amplitude perturbation does not by itself establish a growing
mode of the linearized equation.

The supplement includes archived mesh refinements, classifier logs
and data extracted from vector graphics. Only some of these calculations
were repeated. For several queries near the threshold, the released
classifier lacks paired particle trajectories. The available data leave the numerical cause of the discrepancy between the figure and the text unresolved. The preprint and journal
figures are tabulated separately. An omitted symbol in the journal
figure gives no evidence that the sample was reclassified.

\section{Further reading on binding and stability}\label{hist:reading}
\index{turning point!fluid comparison}

The binding fraction appears in several questions with different answers. Along a family of equilibria one can ask where its \emph{derivative} changes sign. For initial data that disperse one can ask which \emph{values} of binding allow the particles to escape. In a variational problem one must first decide which data are admissible competitors.

\paragraph{A turning point along a fluid curve.}
For a prescribed barotropic equation of state, the mass and radius of a spherical relativistic fluid star trace a curve as the central redshift varies. Had\v{z}i\'c and Lin proved a turning-point principle for this curve and showed how its orientation determines whether a growing mode is gained or lost. Their paper also contains a kinetic consequence. Under the authors' hypotheses on the associated microscopic profile and the fluid comparison, their Theorem~4.1 gives spectral stability of the Einstein--Vlasov family before the first ADM mass maximum~\cite[Theorems~1.11, 1.13 and~4.1]{HL2021}. On a fixed-$a$ kinetic sequence with varying particle number, \(b'=0\) means \(M'N=MN'\). On a fixed-number sequence this reduces to \(M'=0\). The accessibility of the tangent still requires the test using angular Casimirs in Chapter~\ref{ch:responses}.

\paragraph{The matter model in a nonradial argument.}
Rasio, Shapiro, and Teukolsky evolved collisionless clusters under spherical symmetry. They also discussed nonradial oscillations, appealing to an earlier result of Ipser~\cite[p.~L64]{RST1989}. Ipser linearized the equations of a perfect fluid about a spherical equilibrium~\cite[p.~221, Sect.~II]{Ipser1975}. A collisionless perturbation changes a distribution on phase space. It has degrees of freedom that the perfect-fluid equations do not describe. The particle evolutions in the 1989 study thus provide radial evidence, and extending their conclusion to nonradial kinetic perturbations would require a separate argument.

\paragraph{Minimizers and equilibria.}
\index{Casimir functional!variational construction}
Wolansky introduced a variational approach to static solutions using a particle-number--Casimir functional~\cite{HistWol2001}. Andr\'easson and Kunze later identified difficulties in the obstacle argument, including differentiation of a family of competitors and control of their densities~\cite[Sects.~3--5]{HistAK2020}. In a subsequent formulation they proved the existence of a minimizer and examined whether minimizers are steady states in the small-mass regime~\cite[Theorem~2.2 and Sect.~7]{HistAK2025}. Chapter~\ref{ch:optimal-lift} poses a different minimization problem at a given star. We prescribe a \emph{density variation} and minimize the kinetic norm on its accessible fibre. The minimizer is a perturbation of that star.

In their 2023 study, the same authors
constructed small-density steady states by solving the Euler--Lagrange
equation for the spatial density and then recovering the phase
distribution~\cite[Theorems~3.3--3.4]{HistAK2023}. Solving the Euler--Lagrange equation alone leaves the minimization problem open. Conversely, identifying a minimizer with a steady state requires a separate argument. Their 2025 minimization
theorem concerns its explicitly constrained admissible set and
$0<k\leqslant2$. The authors treated the identification question separately in
Section~7~\cite[Theorem~2.2]{HistAK2025}. Neither result is used here
as a nonlinear stability theorem for the first-peak families.

\paragraph{Binding as an obstruction to dispersal.}
\index{binding energy!dispersal}
Ames, Andr\'easson, and Rinne studied the axisymmetric evolution of nonstationary initial data and gave a necessary condition for complete dispersal. In their convention complete dispersal implies nonpositive binding~\cite{HistAAR2021}. In the normalization \(b=1-M/N\) the sign has a direct interpretation. If particles separate until gravitational binding disappears, their total energy at infinity must be at least their rest energy. The conserved values therefore satisfy \(M\geqslant N\). The dispersal test involves two conserved quantities for a single initial state. The first-peak question requires derivatives along a specified family of equilibria and information about the linearized evolution at each equilibrium.

\paragraph{Historical source register.}
The ancillary files include a register with notes on the distributions, sequence parameters, tests and source locations for the historical comparisons. As of 23 November 2026 the register contained 60 records, including a preprint version, conference material and comparison models. Four full texts were missing from that collection on that date. The 24 November comparison below includes the subsequently recovered BMRV journal paper~\cite{BMRV1998}. For the difficulty in Wolansky's argument, for example, the detailed source here is the published comment~\cite{HistAK2020}. The register and a separate table of source checks are distributed in the \texttt{literature} directory.

\section{Peak criteria by author and family}\label{hist:family-register}
\index{binding energy!historical comparisons}\index{mass maximum!historical criteria}
\index{particle-in-cell method!interpretation of labels}
Merafina and Ruffini used a mass turn for an adiabatic disturbance with collisions. Bisnovatyi-Kogan and collaborators used mass maxima on approximate adiabatic paths. Ipser conjectured exact onset at a binding peak on an appropriately constrained sequence. For the monoenergetic and Fackerell spheres, Shapiro and Teukolsky stated that the onset of instability coincided exactly with the first binding maximum. Rasio, Shapiro, and Teukolsky repeated this claim for the Fackerell spheres. Table~\ref{hist:family-table} identifies the evidence for each attribution. The traceable numerical discrepancies concern equilibrium entries, tabulation precision and classifier predictions. The available runs do not establish the cause of discrepancies in the reported thresholds for linear instability.

The symbol \(z\) denotes central redshift relative to infinity. With unit particle rest mass and \(x=E/E_0\), the logarithm $\kappa=\log(1+z_{cR})$ of the surface-to-centre lapse ratio satisfies \(1+z=e^\kappa/E_0\). Thus comparing the horizontal scales of the two plots requires the surface lapse \(E_0\). The peak ordinate is \(b=(M_0-M)/M_0\) unless another quantity is named. Here \(M\) is the ADM mass and \(M_0=N\) for unit rest mass. Rounding may give several entries the same maximal value in a table.

A stable label records the outcome of the authors' finite-time test under the stated perturbation. In the ApJ experiments this meant survival to the prescribed time. A collapse label likewise records the outcome of a nonlinear evolution. In a variational calculation the signs \(+,-\) refer to the restricted quadratic form. A negative value exhibits a negative direction among the admitted trials, whereas a positive value leaves untested directions open. The table pairs each numerical value with the test that produced it.

\begingroup
\small
\setlength\LTleft{0pt}
\setlength\LTright{0pt plus 1fill}
\begin{longtable}{@{}>{\raggedright\arraybackslash}p{.328\linewidth}@{\hspace{.028\linewidth}}>{\raggedright\arraybackslash}p{.644\linewidth}@{}}
\caption{Radial stability claims and their equilibrium sequences. Selected families, in author order.}\label{hist:family-table}\\
\toprule
Author, family and source & Peak, perturbation and reported samples \\
\midrule
\endfirsthead
\multicolumn{2}{@{}l}{\small\itshape Table~\thetable\ continued}\\[2pt]
\toprule
Author, family and source & Peak, perturbation and reported samples \\
\midrule
\endhead
\midrule
\multicolumn{2}{r@{}}{\small\itshape Continued on next page}\\
\endfoot
\bottomrule
\endlastfoot
Andr\'easson--Rein (2006), shell \((k,l)=(0,0)\) \cite[Eq.~(23), Sect.~4, Table~1]{AR2006}
 & All four shell rows fix \(L_0=0.1\) in \((E_0-E)_+^k(L-L_0)_+^l\) and vary \(z\). A zero power indicates the occupied side of the cutoff. The inward evolutions start from \(Af_s\), \(A>1\). At \(z=0.39,0.43\) the table gives \(b=0.041\) in both cases. The first run is labelled stable and the second unstable. \\\addlinespace[3pt]
Andr\'easson--Rein, shell \((0,1/2)\) \cite[Table~2]{AR2006}
 & The inward run is stable at \(0.39\) and unstable at \(0.42\), where the tabulated binding fraction reaches its maximum of \(b=0.041\). The outward perturbation of the latter star is labelled stable. \\\addlinespace[3pt]
Andr\'easson--Rein, shell \((1,1/2)\) \cite[Table~3]{AR2006}
 & At \(0.42\) the inward run is stable. In the authors' manuscript the next two entries read \(0.045,0.052\), both unstable. The first has the same printed value as the run at \(0.42\), namely \(b=0.039\). We could not verify these two redshifts in the printed table. \\\addlinespace[3pt]
Andr\'easson--Rein, shell \((0,3/2)\) \cite[Table~4]{AR2006}
 & The inward runs at \(0.41,0.44\) are stable and share the largest tabulated value \(b=0.040\). The run at \(0.52\) is unstable. All four shell families have an angular momentum cutoff. \\\addlinespace[3pt]
Bisnovatyi-Kogan, Merafina, Ruffini, and Vesperini (BMRV, 1993), fixed \(W_0\) \cite[Table~2, p.~194]{BMRV1993}
 & For the reference Maxwell sphere with \(E_{\max}=m-T/2\), the comparison holds the central cutoff depth fixed. The mass maximum gives \(z=0.4946\), \(T/m=0.227\). This is the adopted static criterion. \\\addlinespace[3pt]
BMRV (1993), fixed \(S/N\) \cite[Table~3, p.~195]{BMRV1993}
 & At fixed specific entropy \(S/N=4.761\) the mass maximum gives \(z=0.4769\), \(T/m=0.223\). No kinetic spectrum or collapse track accompanies the three mass comparisons. \\\addlinespace[3pt]
BMRV (1993), approximately adiabatic displacement \cite[Table~4, p.~198]{BMRV1993}
 & A trial rescaling preserves the central approximation \(p n_c^{-1/3}\), with particle momentum \(p\) and central number density \(n_c\). The critical reference model has \(z=0.4769\), \(T/m=0.223\). The displaced configurations can leave the Maxwell family. \\\addlinespace[3pt]
BMRV (1998), fixed \(W_0\) \cite[Tables~1, 5]{BMRV1998}
 & The authors used \(E_{\max}=m-\alpha T/2\). At the reference value \(\alpha=1.20\), the comparison at fixed depth gives \((T/m,z)=(0.185,0.496)\). The supplement retains the individual mass triples for every tabulated positive \(\alpha\). \\\addlinespace[3pt]
BMRV (1998), fixed \(S/N\) \cite[Tables~2, 5]{BMRV1998}
 & At the reference value \(\alpha=1.20\), the comparison at fixed specific entropy gives \((0.181,0.474)\). The printed mass exponent for one \(\alpha=0.20\) reference star is checked below. \\\addlinespace[3pt]
BMRV (1998), approximately adiabatic displacement \cite[Tables~3, 5]{BMRV1998}
 & At the reference value \(\alpha=1.20\), the approximate invariant gives \((0.181,0.477)\). Each triple compares small radius changes about a Maxwell reference state. Table~5 of that paper uses a separate fixed-\(W_0\) binding-peak criterion in its low-temperature entries. \\\addlinespace[3pt]
Fackerell (1970), pressure-inverted \((n,\Gamma_4)=(4,5/4)\) \cite[Table~1, pp.~865--868]{Fackerell1970}
 & Fackerell varied the relativistic parameter \(\alpha\) at fixed indices. The distribution has the form \((x^{-2}-1)_+^{5/2}\). The largest printed \(b=0.0302\) occurs at \(z=0.4015,0.4108\). After optimization over a radial factor the restricted trial remains positive at \(0.7003\) and turns negative at \(0.7302\). \\\addlinespace[3pt]
Fackerell--Ipser--Thorne (1969), review of Ipser's tables \cite[pp.~136--137, Fig.~1]{FIT1969}
 & Reviewing Ipser's hard-cut and pressure-inverted examples, the authors reported agreement with the binding peak to within a few per cent. Figure~1 reproduces the earlier test. The six original model rows appear under Ipser below. \\\addlinespace[3pt]
Fackerell--Suffern (1976), dispersed stellar masses \cite[Eqs.~(1)--(4), (21), Fig.~4a]{FackerellSuffern1976}
 & For the spectrum \((n,\gamma)=(0.15,10)\) in their Eq.~(21), \(g(m)e^{-E/(m_0T_\infty)}\) is cut at \(E=m\sqrt\beta\). On the two-parameter surface the restricted node line follows a binding ridge closely. The supplement gives separate rows for the four other spectra, including the visibly separated cold branches. \\\addlinespace[3pt]
G\"unther et al. (CQG, 2021), fixed-$a$ King \cite[Eq.~(2.29), Table~1, Figs.~5--6]{Gnumerical}
 & For \(f=(e^{1-x}-1)_+\) the authors varied \(\kappa\). The table gives \(\kappa_b=0.334\). The nearest inward PIC runs in Figure~5 show oscillations at \(0.324\) and collapse at \(0.344\). In the evolution shown in Figure~6, the drift decreases with the time step. \\\addlinespace[3pt]
G\"unther et al. (CQG), fixed-$a$ polytrope, \(k=1/2\) \cite[Table~1, Sect.~4.2]{Gnumerical}
 & For fixed \(f=(1-x)_+^{1/2}\), the table gives \(\kappa_b=0.298\). The authors described the response to inward perturbations on both sides of the peak but gave no nearest pair of samples for this curve. Corollary~\ref{mod:poly-ranges} separates its kinetic threshold from the peak. \\\addlinespace[3pt]
G\"unther et al. (CQG), fixed-$a$ polytrope, \(k=1\) \cite[Sect.~4.2]{Gnumerical}
 & The authors fixed \(f=(1-x)_+\) and varied \(\kappa\). The section lists this profile among the PIC tests but gives no samples nearest the peak. The separate ApJ figure for this law appears below. \\\addlinespace[3pt]
G\"unther et al. (CQG), fixed-$a$ polytrope, \(k=3/2\) \cite[Sect.~4.2]{Gnumerical}
 & The same section includes \(f=(1-x)_+^{3/2}\) without a numerical pair. For this law Corollary~\ref{mod:poly-ranges} gives finite delayed onset and Proposition~\ref{pol:mass-slope} gives a negative mass slope through the first peak. \\\addlinespace[3pt]
G\"unther--Straub--Rein (ApJ, 2021), fixed-$a$ polytrope, \(k=1\) \cite[Sect.~1.3, Fig.~1]{GSRbinding2021}
 & In order of increasing \(z\), the original figure source places the last stable marker near \(0.5020\) and the first two red markers near \(0.5055,0.5089\). Both collapse samples precede the independently computed \(z_b\simeq0.50985\). One horizontal plotting step is about \(0.00024\). These finite inward perturbations do not settle linear boundedness. \\\addlinespace[3pt]
G\"unther--Straub--Rein, \(\Phi_{200}\) \cite[Sect.~5.1, Figs.~4--5]{GSRbinding2021}
 & First static peak \(z\simeq0.394\). The text reports stability up to about \(0.787\) and instability from about \(0.806\) onwards. The printed figures place the last stable and first unstable symbols near \(0.8055,0.8234\). Both readings exhibit post-peak stability in the evolutions. \\\addlinespace[3pt]
G\"unther--Straub--Rein, \(\Phi_{250}\) \cite[Fig.~4, Sect.~6]{GSRbinding2021}
 & In both coordinate systems the published figure marks \(z\simeq0.9180\) stable and \(0.9369\) unstable. Two earlier maximal-areal crosses occur only in the authors' original plot. \\\addlinespace[3pt]
G\"unther--Straub--Rein, \(\Phi_{270}\) \cite[Figs.~4, 6 and~8]{GSRbinding2021}
 & After the stable sample at \(0.4921\), the published maximal-areal runs mark collapse at sampled \(z=0.5249\) through \(0.6984\), recovery at \(0.7123\) through \(0.9638\), then collapse at \(0.9830\). In Schwarzschild coordinates the corresponding first samples are \(0.5087,0.6983,0.9830\). \\\addlinespace[3pt]
Had\v{z}i\'c--Lin (2021), kinetic family and induced fluid equation of state \cite[Theorems~1.11, 1.13, 4.1]{HL2021}
 & The fluid turning-point theorem counts unstable modes with the orientation of the mass--radius curve. For the corresponding Vlasov family the theorem gives stability before the first mass maximum. Whether a kinetic growing mode exists at the maximum remains open in this argument. \\\addlinespace[3pt]
Horwitz--Katz (1978), fixed \(N\) thermal sequence \cite[p.~313, Fig.~1]{HorwitzKatz1978}
 & The authors tested the microcanonical entropy variation along the truncated isothermal sequence. Their first minimum of \(E_1=M/N-1\) is a maximum of \(b\). The thermal admissible class and the positive cutoff trace differ from the hypotheses of Theorem~\ref{fp:main}. \\\addlinespace[3pt]
Ipser (1969, III), Maxwell, \(\epsilon=1/2\) \cite[Eqs.~(30), (38), Table~1]{Ipser1969b}
 & In these three Maxwell rows \(f\propto e^{-E/T}\) below \(E_{\max}=m-\epsilon T\), with a jump to zero. Ipser varied the surface temperature at fixed \(\epsilon\) and tested homologous radial motions. The highest \(b=0.0357\) is at \(z=0.516\). The last positive and first negative trials occur at \(0.459,0.516\). \\\addlinespace[3pt]
Ipser (1969, III), Maxwell, \(\epsilon=0.1\) \cite[Table~2, p.~29]{Ipser1969b}
 & The two highest printed values of \(b\), both \(0.0357\), occur at \(z=0.459,0.521\). The restricted trial is positive at the first point and negative at the second. \\\addlinespace[3pt]
Ipser (1969, III), Maxwell, \(\epsilon=0.01\) \cite[Table~3, p.~29]{Ipser1969b}
 & Here \(b=0.0357\) at \(0.471,0.508\), also the last positive and first negative homologous trial samples. \\\addlinespace[3pt]
Ipser (1969, III), pressure inversion, \((n,\Gamma_4)=(2,3/2)\) \cite[Eqs.~(40), (49)--(52), Table~4]{Ipser1969b}
 & In all three cases Ipser fixed the indicated indices, varied \(\alpha\) in \(p=\alpha\tau\theta^{n+1}\), \(\rho=\tau\theta^n+p/(\Gamma_4-1)\), and inverted the pressure law. The largest printed \(b=0.0357\) occurs at \(0.475,0.495,0.515\). The last positive and first negative trials occur at \(0.495,0.515\). \\\addlinespace[3pt]
Ipser (1969, III), pressure inversion, \((3,4/3)\) \cite[Table~5, p.~35]{Ipser1969b}
 & The peak entries \(b=0.0352\) occur at \(0.547,0.567\), the last positive and first negative trials. The gas comparison supplies no weak-field guarantee in this example. \\\addlinespace[3pt]
Ipser (1969, III), pressure inversion, \((3,2)\) \cite[Table~6, p.~36]{Ipser1969b}
 & The highest printed \(b\simeq0.0355\) is at \(0.527\). The last positive and first negative trials occur at \(0.527,0.538\). In Sect.~\ref{ip:sources}, we identify the additional constraints in Ipser's later exact-peak conjecture. \\\addlinespace[3pt]
Ipser (1980), constrained hard-cut isothermal sequences \cite[Eqs.~(44), (64), Sect.~VI(a), p.~1109]{Ipser80}
 & Fix the stellar mass spectrum, the phase density at the cutoff and the variational functional. The conjecture places onset at the first binding maximum on appropriately constructed sequences. The earlier fixed-\(\epsilon\) tables follow different paths. See Sect.~\ref{ip:sources} for the pressure-inverted examples and the sufficient direction of the argument. \\\addlinespace[3pt]
Ipser--Thorne (1968), spherical distributions \(F(m,E,J)\) \cite[Sect.~IV(f), pp.~268--269]{IpserThorne1968}
 & Their neutral-mode condition tests a neighbouring equilibrium variation on each closed stellar orbit. They gave no example locating the first instability at a turning point. \\\addlinespace[3pt]
Kochanek--Shapiro--Teukolsky (1987), Fackerell \(n=4\) \cite[Eq.~(3.1), Fig.~3]{KST1987}
 & The authors varied the central redshift for \((x^{-2}-1)_+^{5/2}\) and minimized the seed-to-core mass ratio in a capture model calibrated to ST simulations. Both this minimum and the binding peak are reported at \(0.41\). The calculation introduces no further near-peak evolution. \\\addlinespace[3pt]
Merafina--Ruffini (1989), lowered sphere, \(\beta_R=1\) \cite[Sect.~7, Table~1, Figs.~1 and~11]{MR1989}
 & The authors varied \(W_0\) at fixed \(\beta_R\). The state \(W_0=0.1\), labelled U by their collisional adiabatic test, has \(\kappa=-\log(0.9)\) on the fixed-$a$ King sequence. Theorem~\ref{mod:king:thm:king-strict-delay-final} bounds accessible radial kinetic perturbations there. See Table~\ref{king:curve-comparison}. \\\addlinespace[3pt]
Occhionero--San Martini (1974), monoenergetic sphere \cite[Eqs.~(9)--(11), Fig.~7, pp.~203--207]{OcchioneroSanMartini1974}
 & For \(K\delta(E-E_0)\) the authors varied the surface compactness. Figure~7 gives \(b_{\max}\simeq0.036\) near \(2M/R=0.3\), \(z\simeq0.5\). The authors extended a binding criterion from other models without evolving this family. The delta distribution fixes the energy and leaves the radius free to vary. \\\addlinespace[3pt]
Oppenheimer--Volkoff (1939), cold neutron fluid \cite[table on p.~378, Fig.~1 and pp.~379--380]{OV1939}
 & The authors varied the central density at a fixed equation of state for a cold ideal neutron gas. A mass maximum near \(0.71\) solar masses separates the lower- and higher-density branches in their discussion of stability. The matter is a perfect fluid. \\\addlinespace[3pt]
Podurets (1969), cut Maxwell, \(\epsilon=1/2\) \cite[pp.~94--96, 99--100, Fig.~3]{Podurets1969}
 & For the Zel'dovich--Podurets sphere his sufficient second-variation test admits perturbations inside the original occupied domain. On the return branch it ceases to guarantee stability between \(T/m=0.15\) and \(0.125\). Failure of this test leaves stability undecided. The density correction is documented below. \\\addlinespace[3pt]
Rasio--Shapiro--Teukolsky (1989), hard-cut Maxwell \cite[Sect.~III, Eq.~(45), Fig.~7]{RST1989kinetic}
 & Same \(E_{\max}=m-T/2\) sequence as ST Table~1. The phase-space evolution reproduces a change near \(z=0.42\). The two tracks correspond to redshifts of about \(0.39\) and \(0.42\), with an uncertainty of about \(0.01\) in \(z\). Independent agreement on a pre-peak collapse weighs against attributing it solely to the ST particle discretization. \\\addlinespace[3pt]
Rasio--Shapiro--Teukolsky (1989), Fackerell \(n=4\) \cite[p.~156, Fig.~11]{RST1989kinetic}
 & Same \((x^{-2}-1)_+^{5/2}\) sequence as ST Table~3. The authors placed the transition at \(0.42\). The discernible tracks stay nearly level at \(0.21,0.41\) and rise at \(0.50,0.73\). The uncertainty in reading the plot is about \(0.01\). \\\addlinespace[3pt]
Rasio--Shapiro--Teukolsky (1989 Letter), core--halo family \cite[Eq.~(5), Figs.~1 and~3]{RST1989}
 & The Newtonian profile of Figure~1 is evaluated at \(13.25(E/m-1+z)/z\). The static binding curve increases out to \(z\sim30\). Six stars remained near equilibrium for more than 15 dynamical times. This leaves the infinite-time question open. \\\addlinespace[3pt]
Shapiro--Teukolsky (1985, II), hard-cut Maxwell \cite[Eqs.~(4), (7), Table~1, pp.~59--63]{ST1985b}
 & ST fixed \(E_{\max}=m-T/2\) and used \(K e^{-E/T}\) below the cutoff. Along the tabulated concentration--temperature sequence their particle simulations showed stability at \(0.391\) and collapse at \(0.423,0.459\). The table maximum is at \(0.517\). The refined static peak is \(0.49289\). ST described the onset of instability as close to the peak. \\\addlinespace[3pt]
Shapiro--Teukolsky, monoenergetic sphere \cite[Eq.~(8), Table~2, Fig.~10]{ST1985b}
 & For \(K\delta(E-E_{\max})\) the authors varied the central concentration. They reported stability at \(0.125,0.236\) and collapse at \(0.592,1.500\). The static peak at \(0.45529\) falls in the unsampled gap. The authors placed the onset of instability at the first peak. \\\addlinespace[3pt]
Shapiro--Teukolsky, Fackerell \(n=4\) \cite[Eq.~(9), Table~3, Fig.~11]{ST1985b}
 & For the fixed shape \((x^{-2}-1)_+^{5/2}\) the authors placed the onset of instability precisely at the first peak. The star with \(\alpha=0.082\), \(z=0.41081\) (printed \(0.411\)) remained stable. The next run at \(0.500\) ended in collapse. Refined static values of \(b\) at the peak \(0.40345\) and at \(0.41081\) are \(0.03020114,0.03017563\), both \(0.0302\) at the table's precision. \\\addlinespace[3pt]
Shapiro--Teukolsky, exponent \(3/2\) in the inverse-square law \cite[Eq.~(9), Table~4, Fig.~12]{ST1985b}
 & For \((x^{-2}-1)_+^{3/2}\) the authors varied the central concentration. Stable samples included \(0.147,0.347\). The next star, at \(0.649\), collapsed. The refined static peak is at \(0.53772\). The extra energy dependence distinguishes this shape from \((1-x)_+^{3/2}\). \\\addlinespace[3pt]
Straub--Wolfschmidt (2024), classifier on fixed-$a$ polytrope, \(k=1\) \cite[Table~1 and Sect.~4]{StraubWolfschmidt2024}
 & On \(f=(1-x)_+\) the released classifier changes label between \(\kappa=0.3246,0.3248\) with its notebook's \(j/999\) grid. With the paper's \(j/1000\) convention the pair is \(0.3242,0.3244\). The floating-point equilibrium peak is \(0.330615\). These intervals locate the change in the network prediction for each discretization. \\\addlinespace[3pt]
Straub--Wolfschmidt, random fixed profiles \cite[Sect.~4]{StraubWolfschmidt2024}
 & About 61\% of 2,000 sampled sequences met the authors' classifier-based peak test. Follow-up PIC simulations classified all 16 stars tested for predicted early instability as stable. In a separate test, rerunning the network reproduced 495 of 500 public reference labels. The five discrepancies occur at indices 64, 194, 242, 357 and 419, counting from zero. \\\addlinespace[3pt]
Suffern--Fackerell (1976), single-mass isothermal surface \cite[Fig.~1, Table~1, pp.~477--479]{SuffernFackerell1976}
 & For \(e^{-E/T_\infty}\) with a sharp cutoff at \(E_{\max}\), the authors varied both the central potential and \(E_{\max}/T_\infty\). The restricted node line \(S\) approaches the fractional-binding ridge \(C\) on the warm part and separates on the cold part. A ridge on this surface needs a specified direction of comparison. \\\addlinespace[3pt]
Thorne (1965), cold catalysed fluid \cite[Figs.~4 and~6, Table~1, pp.~1676--1677]{Thorne1965}
 & On the cold equation-of-state sequence, radial fluid eigenfrequencies and the turning direction identify which mode changes stability at a mass extremum. Thorne thus gave an early dynamical application of the mass criterion to fluid stars. \\\addlinespace[3pt]
Wolfschmidt (2023), fixed-$a$ King \cite[pp.~234--235, Figs.~7.12 and~8.2]{Wolfschmidt2023}
 & For \(a=1\), PIC gives stability at \(0.3325\) and instability at
\(0.335\). Between them lie the peak \(0.33403218\pm10^{-8}\)
and the rigorous lower bound \(0.33408\) for onset. \\\addlinespace[3pt]
Wolfschmidt, fixed-$a$ polytrope, \(k=1\) \cite[p.~241, Fig.~8.6]{Wolfschmidt2023}
 & Along \((1-x)_+\) the displayed finite-dimensional Ritz value crosses zero near \(\kappa=0.338\) (readout about \(\pm0.001\)). Subject to numerical error, a negative value detects a negative direction in the trial space. A positive value gives no lower bound on the infimum over the full space. \\\addlinespace[3pt]
Wu--Most (2026 preprint), monoenergetic sphere \cite[Table~I, Figs.~10--12, Sect.~III.D.1]{WuMost2026}
 & For the ST monoenergetic family the stars at \(z=0.125,0.236\) remained stable through \(300M\). Those at \(0.592,0.817\) formed horizons and the star at \(1.504\) expanded. The static peak near \(0.45529\) lies between the last stable sample and the first collapse. \\\addlinespace[3pt]
Zel'dovich--Podurets (1965; English 1966), hard-cut Maxwell \cite[Eqs.~(1.10)--(1.13), Appendix, pp.~748--749]{ZeldoPodurets1965}
 & The authors varied the equilibrium concentration for \(e^{-E/T}\) below \(m-T/2\). Their proposed neutral configuration is at the first maximum of temperature, \(T/m\simeq0.273\). Their mass argument relied on an analogy with gaseous stars. They gave neither a collisionless neutral mode nor a time evolution. \\
\end{longtable}
\endgroup

\paragraph{Reading the two versions of the ApJ figures.}
\index{binding energy!version differences in numerical figures}
For \(0<i<1000\), the profile \(\Phi_i(s)\) in \cite[Eq.~(4.1)]{GSRbinding2021} vanishes for \(s\leqslant0\), follows \(s/10\) up to \(s=i/1000\), then joins \((1,10)\) linearly. Each row fixes \(i\) and varies the equilibrium redshift. On energies sampled below the join the law is proportional to the profile of the kinetic polytrope with~$k=1$. The authors briefly applied an inward force and followed the system for up to \(1000M\). They tested for a trapped surface in maximal-areal coordinates and monitored the central lapse for collapse in Schwarzschild coordinates. Red and blue symbols in the published Figure~4 record their classifications. Across 56 sampled profiles the journal figure contains 2,234 markers in two coordinate systems. Some stars were evolved in both. The authors' original figure contains two additional crosses. For \(z\leqslant1.2\), the estimated uncertainty in a coordinate read from the published vector graphic is about \(0.0002\). The peak-line vertices supplied in the electronic register were extracted separately from the preprint graphic.

For \(\Phi_{200}\), Section~5.1 of the paper gives \(0.787\) and \(0.806\). The last blue and first red points in the published Figures~4 and~5 give the respective pairs \(0.80545/0.82343\) and \(0.80555/0.82338\). The separation between text and symbols exceeds the readout uncertainty. The text and the figures both report stable samples well beyond the first binding peak at \(z\simeq0.394\). The underlying time series for these particular points are unavailable in the archived material. For \(\Phi_{250}\) the original maximal-areal plot has red crosses near \(0.5177\) and \(0.5302\). The journal plot omits both. For \(\Phi_{270}\) the first sample classified as stable again differs between the two coordinate systems. Both plots indicate renewed instability near \(0.983\). Table~\ref{hist:family-table} gives the published samples. Their colours alone leave open what happens between them~\cite[Figs.~4--6, Sects.~5.1--5.2 and~6]{GSRbinding2021}.

\paragraph{Which errors can be traced?}
\index{binding energy!numerical uncertainty}
Podurets corrected the central number-density column \(\widetilde n\) in the original table of Zel'dovich and Podurets~\cite[Table~1 and Appendix]{ZeldoPodurets1965}. Ipser specified the multiplier \(1/2\)~\cite[p.~25]{Ipser1969b}. At \(T/m=0.10\) the table gives \(5.820\times10^{-6}\), while reintegration gives \(2.9151\times10^{-6}\). At \(0.22\) the ratio is \(1.91\), indicating a residual discrepancy. Podurets' revision of the evaporation argument distinguished the maximal temperature \(T/m\simeq0.273\) from the estimated terminal temperature near \(0.22\)~\cite[p.~94, n.~1, and pp.~95--96]{Podurets1969}. Another traceable discrepancy occurs at \(\alpha=0.20\), \(S/N=1.693\), \(\widetilde\rho_c=3.082\) in the printed BMRV Table~2, which gives \(M=3.3442\times10^{-1}\). Table~3 gives \(3.34430\times10^{-2}\) for the same reference model. The adjacent rows also have exponent \(-2\)~\cite[pp.~226--227]{BMRV1998}. Both discrepancies concern static table entries. Likewise the equality of two rounded binding fractions in the ST \(n=4\) example can be reproduced from the equilibrium equations. The classifier errors in Table~\ref{hist:family-table} compare predictions against PIC labels. These checks leave open whether discretization accounts for discrepancies in independent estimates of the onset of radial linear instability.

\paragraph{Electronic records and reproduction.}
The 228 records in the historical supplement include overlapping parameter groups, diagnostics and readings of different versions of the same figure. The 56 profiles and 2,234 journal markers discussed above belong to a single comparison. For the floating-point peak locations the evidence comes from successive mesh refinements. Theorem~\ref{mod:king:thm:king-strict-delay-final} instead uses the outward-rounded bounds of Appendix~\ref{mod:certificate}. The reproduction guide lists the data and their sources.

\section{Reading Ipser's binding-energy criterion}\label{ip:sources}
\index{Ipser's criterion!original equation numbers}
Ipser derived a constrained variational criterion for collisionless matter and applied it to several equilibrium sequences. Page and equation numbers below refer to his 1980 paper~\cite{Ipser80}.

\begin{description}[leftmargin=1.2em,style=nextline,itemsep=.3em]
\item[Phase volume and the variational question (pp.~1102--1104).]
Equations (1)--(3) specify the invariant measures and integrate over stellar masses. In orthonormal momenta $p^{(0)}=\sqrt{m^2+|p|^2}$. The factors of $m/p^{(0)}$ in the momentum measure and $p^{(0)}/m$ in the slice measure cancel, leaving $dm\,d^3p\,e^\lambda d^3x$ in the mass-resolved integral. Equations (13)--(16) prescribe the phase density at the cutoff and the full mass spectrum $dN/dm$, which the particle count alone cannot determine. Equations (30)--(31) identify the particle energy in the stationarity condition. Section~\ref{ip:variational} gives the single-species reduction and the multipliers for a lowered King star.

\Needspace{6\baselineskip}
\item[Curvature and its sign (pp.~1105--1107).]
Equation (33) imposes the constraints through second order. Equations (39)--(42) retain both field and particle terms. In (43) perturbations with vanishing moments induce no field response and test the sign of~$F_E$. For $\beta>0$, a positive $F_E$ on an occupied open set precludes the negative second variation required for a maximum. For the lowered King law the negative energy derivative gives the required sign of the particle term. The field term requires a separate estimate. For the moving hard cutoff in (44)--(47) see Sect.~\ref{ip:edge}. For the orientation of the turn in (48)--(50) see Sect.~\ref{ip:comparison}.

\item[Physical perturbations and applications (pp.~1107--1110).]
Equations (53)--(59) test a more restricted class of phase-preserving motions. In Sect.~\ref{ip:generators}, we work out the current and metric correction. Section~V(b) gives a sufficient criterion, and Sect.~VI(a) asks whether it is necessary. Sections~VI(b,c) discuss thermodynamic instability and a possible nearly Newtonian core--halo instability. Both depend on the cutoff and admissible perturbations. Here we study radial perturbations of the regular one-species lowered King sequence under the linearized collisionless evolution. In Sects.~\ref{mix:section} and~\ref{mix:mass-law}, we extend the radial bound to mass spectra with a common profile in momentum per unit rest mass and give a conditional transfer for different energy profiles on a given background. When the phase density has a moving jump, one must also control the surface variation of Sect.~\ref{ip:edge} throughout the evolution.
\end{description}

\paragraph{Hypotheses in later formulations.}
For the redshift-family formulation and the historical attribution, see G\"unther, Straub, and Rein~\cite[Sects.~1.1--1.2, pp.~1--2]{GSRbinding2021}. For a fixed-profile statement with an explicit reference to Ipser, see Straub and Wolfschmidt~\cite[Sect.~4, p.~12, ref.~20; profile and normalization in Sect.~2.2, p.~5]{StraubWolfschmidt2024}. For one species of fixed rest mass, Ipser's prescription fixes the particle number along the sequence. On the later fixed-profile sequences this number may vary.

\paragraph{Recovering the six numerical sequences.}
In each of Ipser's three Maxwell tables the distribution has a sharp cutoff at \(E_{\max}=m-\epsilon T\) with \(\epsilon\) fixed. In the 1980 construction the stellar mass spectrum and the phase density at the moving cutoff must both be prescribed for the chosen variational functional. Ipser explained why rescaling the earlier isothermal tables fails to produce the required sequences. For polytropes obtained by pressure inversion, he used the density scale \(\tau\) to fix the rest mass and referred to Tables~4--6 of his earlier paper. His qualification about the weak-field end of the \((3,4/3)\) example remains relevant~\cite[p.~1109, Sect.~VI(a)]{Ipser80}. Table~\ref{hist:family-table} gives the original trial signs. A negative quotient detects a negative direction at the sampled star but does not locate the first zero.

\bibliographystyle{evbook}
\cleardoublepage\phantomsection
\addcontentsline{toc}{chapter}{Bibliography}
\bibliography{references}
\cleardoublepage\phantomsection
\addcontentsline{toc}{chapter}{Subject Index}
\printindex
\par\nobreak\vfill
\vbox{%
  \hsize=\textwidth
  \footnotesize\raggedright
  \hrule width .19\textwidth height .35pt
  \vskip 5pt
  \noindent OpenAI Codex assisted with numerical computations,\\
checks of mathematical arguments and references, English editing, and LaTeX typesetting.\par}
\end{document}